\documentclass[10pt,english,letterpaper]{article}
\usepackage{amsmath,amsfonts,amsthm,amssymb}
\usepackage[mathcal]{euscript}
\usepackage{mathrsfs}
\usepackage{a4wide}
\usepackage{ulem}
\usepackage{caption}
\usepackage{perpage}
\MakePerPage{footnote}
\advance\topmargin by -72pt
\newtheorem{theorem}{Theorem}[section]
\newtheorem{proposition}[theorem]{Proposition}
\newtheorem{lemma}[theorem]{Lemma}
\numberwithin{equation}{section}
\numberwithin{figure}{section}
\let\oldaligned\aligned
\def\aligned{\oldaligned\relax}

\usepackage[english]{babel}
\usepackage{mathtools}
\usepackage[hidelinks]{hyperref}
\makeatletter
\def\toclevel@paragraph{\ifnum\value{subsubsection}>0 4\else 3\fi}
\makeatother
\hypersetup{
  pdftitle={Stability of Minkowski spacetime in wave coordinates with arbitrarily slow decay},
  pdfauthor={Philippe G. LeFloch and Yue Ma}
}

\newcommand{\RR}{\mathbb{R}}
\newcommand{\del}{\partial}
\newcommand{\be}{\begin{equation}}
\newcommand{\ee}{\end{equation}}
\newcommand{\pG}{p_G}
\newcommand{\pA}{p_A}
\newcommand{\gseed}{g_{\mathrm{seed}}}

\begin{document}
\title{\bf Stability of Minkowski spacetime\\in wave coordinates with arbitrarily slow decay}
\author{\large Philippe G. LeFloch\footnote{Laboratoire Jacques-Louis Lions and Centre National de la Recherche Scientifique, Sorbonne Universit\'e, 4 Place Jussieu, 75252 Paris, France. Email: {\sl contact@philippelefloch.org}. \newline $^\dag$ School of Mathematics and Statistics, Xi'an Jiaotong University, Xi'an, 710049 Shaanxi, People's Republic of China. Email: {\sl \mbox{yuemath@mail.xjtu.edu.cn}}. %
} \, \, and Yue Ma$^\dag$}
\date{December 2026}
\maketitle

\begin{abstract}
We prove future stability of Minkowski spacetime in wave coordinates
for small vacuum constraint data on $\mathbb R^3$ satisfying weighted
pointwise bounds on finitely many derivatives. The initial metric
perturbation may decay as slowly as $r^{-p_G}$ for any $0<p_G\le1$.
All future causal geodesics in the development are complete. For
$0<p_G<1$ we obtain metric decay of order $(t+r)^{-p_G}$ and an
inward null margin of the same order. For $p_G=1$ we obtain metric
decay of order $(t+r)^{-4/5}$. Inspired by the localization method of
B.~Le Floch and P.G.~LeFloch, we construct a reference metric from
the data to any prescribed finite order of accuracy at spatial
infinity. The energy estimate for the difference on complete
Euclidean--hyperboloidal leaves uses at most five commutations,
independently of the decay exponent.
\end{abstract}

\setcounter{tocdepth}{2}
\tableofcontents

\section{Introduction}

\subsection{The vacuum stability problem}
\paragraph{The stability problem in wave coordinates.}
The nonlinear stability of Minkowski spacetime was established
by Christodoulou and Klainerman \cite{CK}. The vector-field
estimates of Klainerman \cite{Klainerman85-add}, the radiation
analysis of Klainerman and Nicol\`o \cite{KlainermanNicolo2003},
and the extensions of Bieri and Zipser \cite{BieriZipser,Bieri}
provide foundations for the decay and regularity questions.
In wave coordinates, the weak null condition and global
stability were developed by Lindblad and Rodnianski
\cite{LindbladRodnianski2003,LR1,LR2}. Hintz and Vasy
\cite{HintzVasy2} use a generalized harmonic gauge with constraint
damping and solve successive linearized equations for the
global development. Hintz \cite{Hintz2023} uses a generalized
wave gauge to construct an exterior portion of null infinity.
Here the successive corrections construct the prescribed
reference, and the development is controlled by an energy
estimate in wave coordinates on complete Euclidean--hyperboloidal
leaves.

For data with metric decay $r^{-\pG}$, $0<\pG<1$, we recover
the same power of $t+r$ for the metric perturbation. The error
relative to the reference decays faster in the exterior, where
Theorem~\ref{target:nonlinear} gives a separate rate $\pA>\pG$
through two Cartesian derivatives.

For background on geometric methods for wave equations, see
\cite{Alinhac-book}. Ionescu and Pausader developed Fourier
methods for quasilinear Klein--Gordon systems \cite{IP1}
and coupled wave and Klein--Gordon equations \cite{IP2}.
Their treatment of the Einstein--Klein--Gordon system
\cite{IP3} includes modified scattering. LeFloch and Ma
\cite{LeFlochMa2024} developed another approach to
self-gravitating massive scalar fields.
Lindblad and Taylor \cite{LT2020}
treated the Einstein--Vlasov system in wave coordinates.
Kauffman and Lindblad \cite{KL2023} used generalized wave
coordinates for the Einstein--Maxwell--Klein--Gordon system.
The Einstein--Dirac problem is treated in \cite{LeFlochMaZhang2025}.
Geometric stability results for slowly decaying data include
\cite{Shen,Shen2026Borderline}, and Luk, Oh, and Warnick
\cite{LukOhWarnick2026} work in Newman--Unti gauge. Our objective
is to retain wave-coordinate evolution when the initial
metric decays at an arbitrarily small positive power.

\paragraph{Equations and initial data.}
We work on $[1,+\infty)\times\RR^3$ with coordinates $(t,x)$
and Minkowski metric $m\coloneqq\operatorname{diag}(-1,1,1,1)$.
Greek indices range from $0$ to $3$. Latin indices are spatial
in the initial data, the constraints and the screen projection.
In spacetime contractions such as $g^{ij}\partial_i\partial_j$
they range from $0$ to $3$. We sum repeated indices, set
$r\coloneqq|x|$ and write $\del$ for coordinate differentiation.
The vacuum field equations are
\begin{equation}
 \operatorname{Ric}(g)=0.
\end{equation}

On $\Sigma_0=\{t=1\}$ we prescribe a Riemannian metric
$\gamma$ and a second fundamental form $k$, with the
convention $k=-\tfrac12\mathcal L_n\gamma$, where $n$
is the future unit normal. Writing $D$ for the connection
of $\gamma$, the vacuum constraints are
\begin{equation}
 R(\gamma)+(\operatorname{tr}_\gamma k)^2-|k|_\gamma^2=0,
 \qquad D^jk_{ji}-D_i\operatorname{tr}_\gamma k=0.
\end{equation}
We prescribe zero initial shift and the lapse
$\alpha_b=(1-2b\langle r\rangle^{-\pG})^{1/2}$,
where $\pG$ is the data exponent in Theorem~\ref{target:nonlinear}.
Thus $n=\alpha_b^{-1}\del_t$ initially.

\subsection{The main theorem and the reference metric}
\label{section-1-2}
\paragraph{The weighted class of initial data.}

We define $h^0_{ij}\coloneqq\gamma_{ij}-\delta_{ij}$ and $\langle r\rangle\coloneqq(1+r^2)^{1/2}$. For an integer $N\geq6$ and a fixed exponent $0<p\le1$, the geometric size is
\be
\label{eq:geometric-data-norm}
\mathcal I_{N,p}(\gamma,k)\coloneqq\sum_{|I|\leq N+2}\sup_x\langle r\rangle^{p+|I|}|\del_x^I h^0(x)|+\sum_{|I|\leq N+1}\sup_x\langle r\rangle^{1+p+|I|}|\del_x^Ik(x)|.
\ee
All tensor norms in weighted coordinate estimates are Euclidean component norms. The margin of two derivatives in~\eqref{eq:geometric-data-norm} simplifies the subsequent commutations.

Three features of the data class enter the proof.
\begin{itemize}
\item The geometric norm imposes a pointwise hierarchy
$\partial^I(\gamma-\delta)=O(\langle r\rangle^{-p-|I|})$
and $\partial^Ik=O(\langle r\rangle^{-1-p-|I|})$.
Allowing small $p$ weakens the leading decay, while the
full differentiated hierarchy remains an assumption.
\item In \cite{LeFlochMa2024}, the data are measured as a
weighted Sobolev perturbation of an admissible spacetime
reference satisfying the light-bending condition.
Here we construct the reference from the constraint data.
The energy of $g-\gseed$ on complete leaves uses at
most five boosts for every $\pG>0$. In the continuation
argument the exterior comparison uses only translations
and rotations through order eleven. Extra exterior decay
can lower this order under \eqref{eq:exterior-orders-surplus}.
Integration of the radial
equation recovers the six Lorentz derivatives needed at
the incoming face. The integer $N$ in
\eqref{eq:geometric-data-norm} measures the higher
regularity required to construct $\gseed$. For fixed
$\pA$ a sufficient data order grows like $1/\pG$ as
$\pG$ decreases to zero.

\item The geometric norm permits metric terms of size $r^{-p}$
whose first derivatives have size $r^{-1-p}$. Their ordinary
wave energy can have radial integrand of order $r^{-2p}$,
so it need not be finite when $p\le1/2$. For an exact constraint example pull back the
Euclidean metric by $x\mapsto F(r)x$, with
$F=1+a\langle r\rangle^{-{\pG}}$, $a>0$ small, and take $k=0$.
This is a global diffeomorphism since $F+rF'>0$. Writing
$\omega=x/r$, the metric is $F^2\delta+B\omega\otimes\omega$
with $B=2rFF'+r^2(F')^2$. Its differentiated data norm is
$O_N(a)$, while the spatial derivative energy on the end
is comparable to $a^2\int_1^\infty r^{-2\pG}\,dr$.
Indeed a radial derivative on a tangential unit vector pair
has size $2|FF'|$. The ADM surface integral in this chart
equals $r(B-r(F^2)')/2=r^3(F')^2/2$, by radial differentiation.
It diverges for $\pG<1/2$ and tends to $a^2/8$ at $\pG=1/2$,
although the geometry is flat. We impose no ADM mass hypothesis.
The reference $\gseed$ carries
the slow geometry, while the perturbation $u=g-\gseed$ is measured
by the weighted global currents. The construction must
control the spacetime defect, including time derivatives
and the wave-condition terms. The constraints on the initial slice alone do not control this defect.
\end{itemize}

For the spacetime bounds set $A(t,r)=t+r$,
with the initial slice at $t=1$.

\begin{theorem}[Future stability of Minkowski spacetime with arbitrarily slow metric decay]
\label{target:nonlinear}
Fix $0<\pG\le1$ and an exterior precision exponent $\pA>\pG$.
For $0<\pG<1$ fix $K_{\pG}$ sufficiently large depending on
$\pG$. For $\pG=1$ fix any $K_1>0$.
There exists an integer $N_0(\pG,\pA)\ge24$ with the following property.
For $N\ge N_0(\pG,\pA)$ there is a threshold
$\epsilon_1(N,\pG,\pA,K_{\pG})>0$ such that every vacuum
constraint data set $(\gamma,k)$ on $\mathbb R^3$, with
$\gamma\in C^{N+2}$, $k\in C^{N+1}$ and
\begin{equation}
 R(\gamma)+(\operatorname{tr}_\gamma k)^2-|k|_\gamma^2=0,
 \qquad D^j k_{ji}-D_i\operatorname{tr}_\gamma k=0,
\end{equation}
satisfying
\be
\label{eq:target-smallness}
 \mathcal I_{N,{\pG}}(\gamma,k)\le\epsilon\le\epsilon_1,
\ee
has a future globally hyperbolic vacuum Einstein development
with the following properties.
\begin{enumerate}

\item {\bf Existence of a global development.}
The development is future causally geodesically complete and
admits global wave coordinates with vanishing initial shift
and initial lapse $\alpha_b=(1-2b\langle r\rangle^{-\pG})^{1/2}$,
where $b=K_{\pG}\epsilon$.

\item {\bf Arbitrarily slow decay.} For $0<{\pG}<1$ the metric and its inward null margin
satisfy
\begin{equation}
 |g(t,x)-m|\le C\epsilon A(t,r)^{-{\pG}},\qquad
 g((1,\xi),(1,\xi))\ge c b A(t,r)^{-{\pG}}
                 \quad (|\xi|=1).
\end{equation}
For $\pG=1$ the initial lapse retains exponent one and
the metric satisfies $|g(t,x)-m|\le C\epsilon A(t,r)^{-4/5}$.
The inward null margin above is asserted only for $0<\pG<1$.

\item {\bf Reference metric.} There is a spacetime reference $\gseed$ constructed from
the data, with the same initial metric and first time
derivative as $g$ in these coordinates. There exists $\beta=\beta(\pG)\in(1/2,1)$,
independent of $\pA$, with $\beta=1-\pG$ for $0<\pG<1/2$.
In the exterior region
$1+r-(t-1)\ge C_{\rm e} A(t,r)^\beta$, with a sufficiently
large fixed $C_{\rm e}$, one has
\begin{equation}
 |\partial^d Z_{\mathrm L}^I(g-\gseed)(t,x)|
       \le C\epsilon^2 A(t,r)^{-\pA-d},
       \qquad 0\le d\le2,\quad |I|\le5 .
\end{equation}
Here $\partial^d$ denotes any product of $d$ Cartesian
spacetime derivatives and $Z_{\mathrm L}^I$ any product of spatial
rotations and boosts $(t-1)\partial_i+x_i\partial_t$ acting
on the Cartesian components.

\item {\bf Continuous dependence and uniqueness.}
On each data ball $\mathcal I_{N,{\pG}}\le\epsilon$,
with its common lapse parameter $b=K_{\pG}\epsilon$,
the metric and its first time derivative depend
continuously on $(\gamma,k)$ in
$H^s_{\rm loc}\times H^{s-1}_{\rm loc}$, uniformly on
each finite time interval, for $4\le s\le N$.
The constructed future is isometric to the full future of
the initial hypersurface in the maximal globally hyperbolic
vacuum development. It is unique up to an isometry fixing
the initial data.
\end{enumerate}
The constants may depend on all fixed parameters. Stability means propagation of smallness and quantitative decay for each solution in this class.
\end{theorem}

\paragraph{The role of the endpoint.}
For $\pG=1$ the continuation argument works with any fixed
$0<p<1/2$ and a sufficient number of derivatives, since
$\mathcal I_{N,p}\le\mathcal I_{N,1}$ and the lapse perturbation
of order $\langle r\rangle^{-1}$ satisfies the bounds at $p$.
We use $p=9/20$ for the energy estimate. The subsequent comparison
with the free wave at $p'=4/5$ improves the metric decay without
changing the initial lapse or the solution.

\paragraph{The leading decay and the precision of the reference.}
The data exponent $\pG$ measures the leading spatial decay.
The sufficient number of ordinary derivatives grows at most
like $1/\pG$ as $\pG$ tends to zero, while the commuted energy
is used at a fixed order. The working exponent $p$ in the
cone estimates can be below $\pG$. For $\pG<1$ comparison
with the free wave of the same initial jet recovers the
data exponent. The separate exponent $\pA$ specifies the
accuracy of the Einstein approximation at spatial infinity.
For each fixed $0<\pG\le1$ the natural range for a
strict gain over the data is
\begin{equation}
                    \pG<\pA<\infty .
\end{equation}
In particular $\pA=\pG+\delta$ with any $\delta>0$ is
allowed. At $\pA=\pG$ the comparison gives no gain in
the spatial power. For $\pG=1$ we still require $\pA>1$,
even though the global metric bound uses the exponent $4/5$.

The exterior iteration count for the energy estimate already
gives every $\pG<\pA\le2-2p$ through two translations.
The higher derivative count in the construction does not
enter this interval. On a fixed time slice a radial derivative of size
$r^{-1-\pA}$ at infinity contributes to the squared
energy with weight $r^{2b_{\rm w}}$ an integral of order
\begin{equation}
                \int_R^\infty r^{2b_{\rm w}-2\pA}\,dr .
\end{equation}
For a derivative comparable to this power convergence
requires $\pA>b_{\rm w}+1/2$, with logarithmic divergence
at equality. We therefore first choose enough corrections
for the weighted energy and the matching estimates.
The resulting seed already gives every weaker comparison
on the same exterior. A higher requested precision may
require further corrections and more derivatives of the
data. The assertion concerns each finite precision separately.

The reference and the perturbation are constructed from
the same initial data.
\begin{itemize}
\item A finite exterior approximation starts from the first
Cauchy jet in the prescribed wave coordinates and provides
the profile for the fit near the cone.
\item The mixed corrections and the wave-condition adjustment
give the prescribed sources and coefficients used in the gap.
\item The perturbation evolves by a single reduced Cauchy
problem on the complete leaves. The exterior estimate of
this same solution gives the trace and flux used on the
incoming collar of the gap.
\end{itemize}

\subsection{New points in the proof}

\paragraph{The limiting geometric exponent.}

At $\pG=0$ the data bound alone permits a constant
perturbation of the Euclidean metric. Even if convergence
at infinity is imposed separately, the estimates below
lose two strict inequalities. In the slow range the
transition width on a slab of size $T$ is $B=T^{1-\pG}$.
The radial value estimate gains $B/T=T^{-\pG}$, while
the integral in the wave condition costs
$T^{-1/2}B^{1-b_{\rm w}}$. At zero the latter factor
is $T^{1/2-b_{\rm w}}$, whereas the squared normal
weight requires $\int_1^\infty W^{2b_{\rm w}-2}\,dW<\infty$.
No fixed power satisfies both requirements, even for
boundedness of the first factor. Moreover the exterior
corrections double a positive decay exponent, which
gives no improvement starting at zero. An extension
would require additional asymptotic information and
new estimates for both the exterior defect and the
integrated wave condition.

\paragraph{The slow part of the metric and its energy.}
The decay condition on the data allows a first derivative
of the metric of order $r^{-1-\pG}$. Its contribution to
the square of the ordinary wave energy on the initial
slice can have radial integrand $r^{-2\pG}$. Consequently,
for $\pG\le1/2$ the data norm gives no finite bound on
that energy. This issue concerns the energy of the
metric components in the chosen coordinates. It arises
before any discussion of a mass at spatial infinity.

We therefore write $g=\gseed+u$, where the reference $\gseed$
carries the slowly decaying terms and $u$ is estimated by
the wave energy. The first Cauchy jet of $\gseed$ is obtained
from the given vacuum constraints and the prescribed
wave normalization. The resulting equation for $u$
has a prescribed source. Writing $\mathcal P$ for the
reduced Einstein operator, we solve
\begin{equation}
 \mathcal P(\gseed+u)-\mathcal P(\gseed)=-\mathcal P(\gseed),
 \qquad (u,\partial_tu)|_{t=1}=(0,0).
\end{equation}
The seed metric is fixed before the evolution of $u$.
The initial constraints and the wave condition give zero
Cauchy data for the subsidiary system of the sum $\gseed+u$. A reference with small
initial error, or one controlled only at fixed time
as $r\to\infty$, would leave this source uncontrolled
in the portion of a late leaf near the light cone.
The construction must give good spacetime estimates
on the reference there as well as a decay expansion
at spatial infinity.

\paragraph{Successive corrections and matching near the cone.}
The reference has three pieces on a late leaf.
\begin{itemize}
\item In the exterior, finite linear corrections give
a reference whose reduced defect and wave-condition
error decay at high order. Its value supplies the
profile for the fit. The incoming trace of the
perturbation is estimated by exterior energy for the
Cauchy development.
\item Near the cone, the trace is fitted to a slow metric
in auxiliary coordinates adapted to the region. The
successive reduced Einstein corrections improve the
weighted defect, while a separate adjustment controls
the integral coming from the wave condition.
\item Inside, the reference is the free wave with the
same initial metric data. The matching to this wave
keeps the prescribed source compatible with the
energy estimates on the inner annuli and near the axis.
\end{itemize}
At spatial infinity the successive linearized equations
improve the full Ricci error to any fixed finite order.
The corresponding construction near the cone uses
different estimates. In particular, cutting off a
correction there differentiates it across a region of
sublinear radial width. The coefficient on the two
transverse derivatives has a small factor in that
region. It is the product of this coefficient and
the differentiated cutoff that must be controlled.
This use of the equation explains why an approximation
of high order at spatial infinity alone is insufficient.

The analogy with gravitational localization
\cite{BLF-PLF-long,LeFlochLeFloch2026} is the improvement
of an approximate solution by successive corrections
with the leading asymptotic term fixed. Here the
initial constraint data are already exact. The object
being corrected is a spacetime metric, and the final
step is the global Cauchy evolution. The number of
corrections may increase as $\pG$ decreases, which
accounts for the order $O(1/\pG)$ of the sufficient
ordinary regularity reserve. The energy of the evolving
perturbation is used at a fixed commutation order.

\paragraph{The wave condition in the energy estimate.}
In an auxiliary transverse variable $w$, the coefficient
$g^{-1}(dw,dw)$ multiplies two transverse derivatives.
Estimating each component of the inverse metric separately
would lose the cancellation in this contraction. We use
the divergence of the inverse metric density in the original
wave coordinates. Integrating across the cone gives two terms.
\begin{itemize}
\item For the prescribed metric we integrate its error in
the wave condition. Successive corrections control the
value of this integral at $w=0$. Restoring that value
after the last correction gives a summable contribution
to the source.
\item For the perturbation the integral involves values
and good derivatives, together with the trace on the
incoming face. Even at the highest order all points of
integration lie on the current leaf or on earlier leaves.
On a slab of size $T$ the earlier times extend back by
at most $CT^{1-p}$. Their contributions to the commuted
energy inequality have the factors $T^{-p/8}$ and
$T^{-9p/8}$ for the good derivatives and the ordinary
energy, respectively.
\end{itemize}
This distinction lets us prescribe an approximate metric
while imposing the exact wave condition on $g$.

The remaining quadratic term containing two transverse
first derivatives has a special form. After the wave
condition is used, it is the square of a trace-free
tangential component, with output in the normal
direction. The equation for that tangential component
therefore has no such square. We first estimate the
tangential component by transport and use the resulting
bound to make the coefficient of the square small in the
energy estimate. We integrate a single weighted current
on the complete leaves. Its traces agree across the
matching faces, and the good
derivative terms have a favorable sign in the volume
integral. The interior estimates are part of the same
bootstrap.

\paragraph{Decay in the prescribed wave coordinates.}
The weighted energy first yields global control at the
working exponent $p$. To improve the decay we compare
with the free wave of the same Cauchy jet. In the retarded
integral, the delicate source is the physical normal
coefficient times the normal Hessian. Integration in
the transverse variable in a band about the cone uses
both the displacement of the auxiliary coordinates
and the improved normal coefficient from the wave
condition. Outside that band one can use the stronger
label decay directly. This gives a strict comparison
gain for $\pG<1$ and preserves the inward null margin
supplied by the initial lapse. The derivative bounds also control the change of affine
speed along causal geodesics. Their time integrability
uses the good derivatives near the cone and the improved
ordinary derivatives away from it.

\paragraph{Relation to Lindblad's wave-coordinate asymptotics.}
Lindblad \cite{Lindblad-3} gives precise asymptotics
for vacuum developments in wave coordinates. Three
points specify the relation to the present result.
\begin{itemize}
\item His initial asymptotic conditions \cite[(1.3)]{Lindblad-3}
take the form, for a small $M>0$ and $0<\gamma<1$,
\begin{equation}
 g_{ij}|_{t=0}=(1+M/r)\delta_{ij}+o(r^{-1-\gamma}),
 \qquad
 \partial_tg_{ij}|_{t=0}=o(r^{-2-\gamma}).
\end{equation}
In particular $r^{\pG}(g_{ij}-\delta_{ij})|_{t=0}\to0$
whenever $0<\pG<1$. A nonzero leading term at order
$r^{-\pG}$ in the spatial metric lies outside these
hypotheses. At $\pG=1$ the present symbol bounds allow
general angular dependence and do not require a remainder
of order $o(r^{-1-\gamma})$ after subtraction of a mass term.
\item The mass term leads to the asymptotic radial variable
$r^*=r+M\log r$ near the outgoing cone
\cite[Sections~1.2.1 and 1.6]{Lindblad-3}.
The improved tangential decay and the logarithmic
contribution to the estimate of all components are
described in \cite[Propositions~2 and 3]{Lindblad-3}.
For data of order $r^{-1}$ the free wave estimate in the
present coordinates also allows a logarithm near the cone.
\item Both constructions account for the displacement of
outgoing characteristics before estimating the reduced
wave equations. Here the displacement is determined by
the prescribed slow metric. A speed correction of order
$r^{-p}$ permits a shift of order $r^{1-p}$ for $p<1$,
by integration along an outgoing curve with $r\simeq t$.
The precision $\pA$ measures the error relative to the
reference in the exterior. Lindblad's radiation
asymptotics describe the metric along the outgoing
characteristics \cite[Section~1.5]{Lindblad-3}.
\end{itemize}

\paragraph{Relation to geometric stability results.}
Arbitrarily small positive powers of spatial decay are covered by
Shen \cite{Shen}, using a maximal-null foliation and estimates of
curvature and connection coefficients. Shen also treats a borderline
class of data in this foliation \cite{Shen2026Borderline}.
Luk, Oh, and Warnick \cite[Theorem~1.5]{LukOhWarnick2026} obtain global
stability in centre-normalized Newman--Unti gauge under
weighted Sobolev hypotheses on the initial data.
Their proof estimates a component of the Weyl tensor by a tensorial
wave equation and recovers the remaining geometric quantities by
transport along outgoing null geodesics. In the present approach, the
reduced Einstein equations evolve the metric coefficients in wave
coordinates fixed initially. The reference accounts for the slowly
decaying part of those coefficients, while the perturbation is
estimated on complete Euclidean--hyperboloidal leaves. This formulation
gives metric estimates in the prescribed wave coordinates and extends
the reference-metric method of \cite{LeFlochMa2024} to a setting in which
the slow part of the metric must be constructed from the data.

\paragraph{Vacuum and massive scalar field.}
Table~\ref{tab:decay-comparison} compares selected global results.
The powers describe the leading spatial behavior within each data
class. The weighted norms and the number of derivatives differ
between results. In \cite[Theorems~2.7--2.8]{LeFlochMa2024}, the
exponent $\lambda$ describes the reference metric. Although the
nominal range is $\lambda\in(1/2,1]$, the theorem also requires
\begin{equation}\label{eq:lm-reference-exponent}
 N(1-\lambda)\le c_0\min\{\kappa-\tfrac12,\mu-\tfrac34\}.
\end{equation}
Thus the leading range allowed by this condition is close to one.
The parameters $\kappa\in(1/2,1)$ and $\mu\in(3/4,1)$, with
$\kappa\le\mu$, govern weighted norms of the metric remainder and
scalar data, respectively. The scalar hypothesis permits
noncompact data. The decay range of Theorem~\ref{target:nonlinear}
concerns the vacuum equations.

\begin{table}[tbp]
\centering
\small
\renewcommand{\arraystretch}{1.2}
\begin{tabular}{@{}p{.47\linewidth}@{\hspace{.06\linewidth}}p{.47\linewidth}@{}}
\hline
\textbf{Vacuum} & \textbf{Massive scalar field} \tabularnewline
\hline
\raggedright
\textbf{Lindblad--Rodnianski} \cite{LR1,LR2}.
A leading Schwarzschild term of order $r^{-1}$ and a faster
remainder. Global stability in wave coordinates.
&
\raggedright
\textbf{Ionescu--Pausader} \cite{IP3}.
Metric decay roughly $r^{-1+\varepsilon}$ with small
$\varepsilon>0$ and weighted Fourier hypotheses on the coupled
data. Global stability and modified scattering in wave coordinates.
\tabularnewline[.6ex]
\raggedright
\textbf{Shen} \cite{Shen}.
Arbitrarily small positive metric decay powers.
Global stability by curvature and connection estimates in a
maximal-null foliation. The borderline data class is treated
in \cite{Shen2026Borderline}.
&
\raggedright
\textbf{LeFloch--Ma} \cite{LeFlochMa2024}.
An admissible reference of order $r^{-\lambda}$ with
$\lambda$ subject to \eqref{eq:lm-reference-exponent},
a faster metric remainder and weighted scalar data.
Global existence and future causal geodesic completeness
in wave coordinates.
\tabularnewline[.6ex]
\raggedright
\textbf{Luk--Oh--Warnick} \cite{LukOhWarnick2026}.
Weighted Sobolev bounds on the initial data. Global stability
in centre-normalized Newman--Unti gauge.
& \tabularnewline
[.6ex]
\raggedright
\textbf{This article.} $0<\pG\le1$ with a pointwise hierarchy
for the constraint data. Global stability in wave coordinates
via a spacetime reference and estimates on complete leaves.
& \tabularnewline
\hline
\end{tabular}
\caption{Selected global stability results for slowly decaying
data. The leading spatial powers are accompanied by the smallness,
regularity, and weighted data hypotheses of the respective results.}
\label{tab:decay-comparison}
\end{table}

\subsection{Outline of this paper}

\paragraph{Part I. Construction of the reference.}
\begin{itemize}
\item Section~\ref{sec:reference-infinity} derives the metric Cauchy
jet in wave coordinates from the prescribed constraint data.
Successive linear solves yield an approximate vacuum metric of
arbitrary finite precision at spatial infinity.
\item Section~\ref{sec:reference-cone} obtains the incoming trace
from the exterior approximation. It uses this profile and the
free inner metric to fit the reference across the cone region.
\item Section~\ref{sec:successive-corrections} improves the fitted
metric by successive corrections to the reduced Einstein equations.
It identifies the integral from the wave condition that enters
the perturbation equation.
\item Section~\ref{sec:reference-global} adjusts this integral and
extends the reference to the complete spacetime, with the
prescribed initial jet and the weighted source bounds needed for
the evolution.
\end{itemize}

\paragraph{Part II. Global existence and decay.}
\begin{itemize}
\item Section~\ref{sec:energy-complete} constructs the complete
Euclidean--hyperboloidal leaves and derives the weighted energy
estimate. Transport near the cone and estimates on the inner
annuli control the commuted equations.
\item Section~\ref{sec:global-vacuum} closes the bootstrap and
prolongs the vacuum development in wave coordinates. The bounds
on the connection along causal geodesics give future causal
completeness.
\item Section~\ref{sec:recovery-data-decay} compares the solution with
the free wave of the same initial jet. It recovers the initial
decay rate and an inward null margin for $0<\pG<1$ and gives
the metric decay rate $4/5$ for $\pG=1$.
\end{itemize}

\part{Construction of the reference}
\section{The reference at spatial infinity}
\label{sec:reference-infinity}
\subsection{Localization and initial wave coordinates}
\paragraph{Prescribed geometry at spatial infinity.}
The localization construction of \cite{LeFlochLeFloch2026}
builds on the constraint estimates in
\cite{BLF-PLF-long,BLF-PLF-short,LeFlochLeFlochStability2026}. It
starts at spatial infinity, constructs seed data with a
constraint defect of prescribed order, and then projects
to exact constraint data. The analogy here is the successive
improvement of an approximate solution at spatial infinity.
We start with exact constraint data and preserve their first
Cauchy jet. The corrections improve a spacetime reference
for the reduced Einstein equations. The exact development is
then obtained by estimating its difference from that reference
on complete leaves.

For complete vacuum data on $\mathbb R^3$, equality with
$(\delta,0)$ on the entire complement of a compact set makes
both ADM energy and momentum zero. Positive mass rigidity
then realizes the data as a spacelike hypersurface of Minkowski
spacetime with the prescribed second fundamental form
\cite{HuangLeeRigidity}. Thus a development with nonzero
spacetime curvature requires nontrivial data arbitrarily
far out if it contains an exactly Minkowskian angular sector.
This rigidity statement concerns the exact constraint data.

Suppose the exact data equal $(\delta,0)$ on
$U=\{r>R_0,\ \theta<\alpha\}$, where $\theta$ is the angle
from a fixed axis and $0<\alpha<\pi/2$. By local geometric
uniqueness, the future domain of dependence of $U$ is flat.
In inertial coordinates of the flat development, let $s$ be
elapsed time from the initial plane. The past cone of $(s,x)$
has the closed ball $\overline B(x,s)$ as its causal past on
that plane. For $x\in U$ the distance to the complement is
$\min(r-R_0,r\sin(\alpha-\theta))$. Thus the open region
determined by $U$ on the later slice satisfies
\begin{equation}
 r>R_0+s,\qquad \theta<\alpha-\arcsin(s/r).
\end{equation}
At fixed radius its aperture decreases with time, while for
fixed $s$ it tends to the initial aperture as $r\to\infty$.
This describes the region whose flatness follows from $U$ alone.
The prescribed lapse also gives an explicit description in
wave coordinates. Write $d(x)=\min(r-R_0,r\sin(\alpha-\theta))$
for $x\in U$. In the flat domain the spatial wave coordinates
agree with the inertial ones by their Cauchy data and zero shift.
The time coordinate has initial value one and normal derivative
$\alpha_b^{-1}$. Thus for $0\le s<d(x)$ Kirchhoff's formula gives
\begin{equation}
 t=1+s\,\frac1{4\pi}\int_{\mathbb S^2}
                   \alpha_b(x+s\vartheta)^{-1}\,d\vartheta .
\end{equation}
This radial clock is increasing in $s$ for small $b$: writing
$H(v)=v(\alpha_b(|v|)^{-1}-1)$, one has
$|H'|\lesssim b$ and hence $|\partial_s(t-1-s)|\lesssim b$
by the one-dimensional radial wave formula. By continuity its
boundary time is obtained by setting $s=d(x)$ in the display.
Since $\alpha_b\le1$, the complete wave-time slice at $t$
contains a flat sector wherever $x\in U$ and $t-1<d(x)$.
This gives a sufficient region directly in the coordinates
used for the evolution, including for nonzero lapse bias.

\paragraph{The reduced wave equations.}

Write $m=\operatorname{diag}(-1,1,1,1)$, $r=|x|$,
$q=t-r$, $z=t+r$. We sum Cartesian spacetime indices
from zero through three. Let
$L_g=g^{ij}\partial_i\partial_j$ and
$\mathscr R(g)=L_g g-\mathbb Q(g)(\partial g,\partial g)$,
where the quadratic expression is
\begin{equation}
 \mathbb Q_{\mu\nu}
 =-2\Gamma^\alpha_{\mu\beta}\Gamma^\beta_{\nu\alpha}
 -(\partial_\mu g^{\alpha\beta})(\partial_\alpha g_{\beta\nu})
 -(\partial_\nu g^{\alpha\beta})(\partial_\alpha g_{\beta\mu}).
\end{equation}
Here $Z$ includes translations and the Lorentz fields.
When translations are counted separately, as in $\partial^d Z^I$
with $Z^I$ a Lorentz word, $Z^I$ has the meaning of
$Z_{\mathrm L}^I$ in Theorem~\ref{target:nonlinear}.
We use optical coordinates as auxiliary variables and keep
Cartesian tensor components. For $r>0$ put $\omega=x/r$,
$S_{ij}=\delta_{ij}-\omega_i\omega_j$ and define the screen by
\begin{equation}
 (\mathscr S_\omega H)_{ij}
   =S_i{}^aS_j{}^bH_{ab}-\tfrac12 S_{ij}S^{ab}H_{ab}.
\end{equation}
Here $i,j,a,b$ are spatial. The time components of the
projection vanish. With
$\overline H=H-\tfrac12m\operatorname{tr}_mH$, the
flat wave-condition row is
$\Pi_\omega H=\overline H((dq)^\sharp,\cdot)$, where
$\sharp$ uses $m$. For a development $g$ and a prescribed reference $\gseed$, put
$u=g-\gseed$. Whenever energy notation is used, $F^2$ denotes the weighted current of $Z^{\le N}u$
formed from the Cartesian components. The screen projection enters the low order transport estimates.

\paragraph{The vacuum data and the two initial references.}
Here the initial metric data mean $g|_{t=1}$ and $\partial_tg|_{t=1}$. Higher matching derivatives, when needed on a face, are stated by their orders.

Write $\gamma=\delta+h^0$ and use the sign convention
$k=-\mathcal L_n\gamma/2$ for the future unit normal $n$.
Assume the vacuum constraints and
$\mathcal I_{N,\pG}(\gamma,k)\le\epsilon$ as in the main
theorem. Set $w_{\pG}=\langle r\rangle^{-\pG}$,
$\alpha_b=(1-2b w_{\pG})^{1/2}$ and $E=\epsilon+b$,
with $0\le b<1/4$.
The zero shift and the wave condition
give the initial displacement $H=g-m$ and velocity
$V=\partial_t g$,
\begin{equation}
 \begin{split}
 H_{00}&=2b w_{\pG},\qquad H_{0i}=0,\qquad H_{ij}=h^0_{ij},\\
 V_{ij}&=-2\alpha_b k_{ij},\qquad
 V_{00}=2\alpha_b^3\operatorname{tr}_\gamma k,\\
 V_{0i}&=\alpha_b^2\gamma^{jk}
       (\partial_j h^0_{ki}-\tfrac12\partial_i h^0_{jk})
                           +b\partial_i w_{\pG} .
 \end{split}
\end{equation}
To verify the two gauge components, put
$\mathcal H_\lambda=g^{\mu\nu}(\partial_\mu g_{\nu\lambda}
-\partial_\lambda g_{\mu\nu}/2)$. On the initial slice,
zero shift gives
\begin{equation}
 \begin{split}
 \mathcal H_0&=-\frac{V_{00}}{2\alpha_b^2}
                         -\tfrac12\gamma^{ij}V_{ij},\\
 \mathcal H_i&=-\alpha_b^{-2}
            (V_{0i}-\tfrac12\partial_i g_{00})
       +\gamma^{jk}(\partial_j\gamma_{ki}
                              -\tfrac12\partial_i\gamma_{jk}).
 \end{split}
\end{equation}
Since $\partial_i g_{00}=2b\partial_iw_{\pG}$ and
$V_{ij}=-2\alpha_bk_{ij}$, the displayed formulas for
$V_{00},V_{0i}$ give $\mathcal H=0$. They depend only on
the prescribed initial geometry and lapse.
The weighted bound \eqref{eq:geometric-data-norm} gives
\begin{equation}
 \begin{split}
 |\partial_x^I H|&\le C_{N,\pG} E
        \langle r\rangle^{-\pG-|I|},\qquad |I|\le N+2,\\
 |\partial_x^I V|&\le C_{N,\pG} E
        \langle r\rangle^{-1-\pG-|I|},\qquad |I|\le N+1.
 \end{split}
\end{equation}
Indeed smooth inversion of the small spatial metric
preserves the weighted derivative hierarchy, as does
the positive square root defining $\alpha_b$.
Each term in $V$ contains either $k$, one spatial
derivative of $\gamma$, or one derivative of $w_{\pG}$.
The product rule therefore supplies the second bound.
The identity $V_{ij}=-2\alpha_b k_{ij}$ recovers exactly
the given second fundamental form at zero initial shift.
Thus this wave-compatible first jet is obtained from
the prescribed constraint data with the same leading
decay exponent and a finite derivative reserve.
Let $e=g_b^\sharp$ be the free wave with jet $(m+H,V)$.

\paragraph{Weighted Cauchy jets and Lorentz commutations.}
We distinguish the initial time derivatives from the commutations used in the evolution.
\begin{itemize}
\item For a reduced solution the prescribed first jet and the
equation determine, on the initial slice,
\begin{equation}
 |\partial_t^j\partial_x^I(g-m)|
        \lesssim E\langle r\rangle^{-\pG-j-|I|},
                    \qquad j+|I|\le N+2 .
\end{equation}
To verify the
weight, solve the reduced equation for $\partial_t^2 g$
using the nonvanishing coefficient $g^{00}$.
For a derivative with $j\ge2$ time factors, apply
$\partial_t^{j-2}\partial_x^I$ to this solved equation.
The terms linear in second derivatives have at most
$j-1$ time derivatives on the differentiated metric,
and the same total spacetime order. Each term where
a derivative falls on their coefficients contains a
product of previously controlled jets. A derivative on
an inverse coefficient is a sum of products of metric
jets with bounded inverse factors. The quadratic source
also has at least two jets, with total derivative order
$j+|I|$ and at most $j-1$ time derivatives on each.
Induction in the number of time derivatives gives
the stated estimate. The same induction for the flat
equation applies to the free comparison.

\item At $t=1$ the rotations and centered boosts are affine
coefficient vector fields. In a product of Lorentz
fields the term with $k$ derivatives has polynomial
coefficient of degree at most $k$: every differentiation
of a coefficient reduces its degree by one and also
uses a derivative that would otherwise fall on the
metric. After $j$ further translations the corresponding
degree is at most $k-j$ for terms with $k$ derivatives.
Indeed, a translation either raises the derivative
order by one or lowers the degree of the coefficient
by one. Thus each term is bounded by
$C\langle r\rangle^{k-j}E\langle r\rangle^{-\pG-k}$.
For $j+|I|\le N+2$ this gives
\begin{equation}
 |\partial^j Z^I(g-m)|\lesssim
             E\langle r\rangle^{-\pG-j}\qquad(t=1).
\end{equation}
The same bound holds for the free Cauchy jets.

\item The first free comparison already gains a full geometric
power on the initial slice. For $j+|I|\le N+2$,
\begin{equation}
 |\partial^j Z^I(g-e)|(1,x)
       \lesssim E^2\langle r\rangle^{-2\pG-j}.
\end{equation}
Indeed $g-e$ and its first time derivative vanish there.
Before commuting any Lorentz field write
\begin{equation}
 \Box_m(g-e)=(m^{\mu\nu}-g^{\mu\nu})\partial_{\mu\nu}g+
                         \mathcal Q_*(g).
\end{equation}
After $d$ Cartesian derivatives, $d\le N$, the right hand
side at $t=1$ costs $C E^2\langle r\rangle^{-2\pG-d-2}$.
In the principal term the inverse difference contributes
one factor of $E\langle r\rangle^{-\pG}$ even when
undifferentiated. In the quadratic term each first derivative
supplies such a factor as well as one inverse radial weight.
The flat equation expresses each time derivative of order
at least two by a spatial Laplacian of a jet with two fewer
time derivatives and a differentiated source. Induction
and the polynomial coefficient count above prove the claim.
Thus the free comparison matches the initial metric and
velocity exactly, with a quadratic error in all higher
initial derivatives allowed by the same data norm.

\end{itemize}
\begin{lemma}[Free wave bounds at and away from the cone]
\label{lem:vacuum-free-wave-bounds}
Put $s=t-1$, $A=1+s+r$ and $B=1+|s-r|$.
For any $0<p'\le\pG$ with $p'<1$, the free
comparison satisfies
\begin{equation}
 |Z^I(e-m)|\lesssim E A^{-p'},\qquad
 |\partial^j Z^I(e-m)|\lesssim E A^{-1}B^{1-p'-j}
       \quad(j\ge1).
\end{equation}
If $\pG=1$, the bounds at exponent one are
\begin{equation}
 |Z^I(e-m)|\lesssim E A^{-1}\big(1+\log(A/B)\big),
 \qquad
 |\partial^j Z^I(e-m)|\lesssim E A^{-1}B^{-j}
       \quad(j\ge1).
\end{equation}
Here $|I|\le N$ in the value estimates,
$j+|I|\le N$ in the derivative estimates, and the
boosts are centered at $s=0$.
\end{lemma}
\begin{proof}
The commuted fields solve the free wave equation
since translations, rotations and boosts commute
with $\Box_m$. Their initial displacement and velocity
at order $j$ have decay exponents $a=p'+j$ and $a+1$;
at exponent one use $a=1+j$. The first spatial derivative
of the displacement has exponent $a+1$, by the
weighted jet bounds.

For $r$ and $s$ comparable and large, the spherical
mean of a radial majorant $F$ is
\begin{equation}
 \frac1{2rs}\int_{|r-s|}^{r+s}\lambda F(\lambda)\,d\lambda.
\end{equation}
In Kirchhoff's formula the value is bounded by the
mean of the displacement plus $s$ times the means of
its gradient and of the velocity. Their decay bounds
therefore give
\begin{equation}
 CE\left(
 A^{-2}\int_B^A u^{1-a}\,du
       +A^{-1}\int_B^A u^{-a}\,du\right).
\end{equation}
Indeed $\lambda\le 1+\lambda$ and
$\langle\lambda\rangle\simeq1+\lambda$, with the
substitution $u=1+\lambda$. If $a<1$, the integrals
are bounded by $C_a A^{2-a}$ and $C_a A^{1-a}$.
For $a=1$ the second integral is $\log(A/B)$
and the first is at most $A$. For $a>1$, the first
integral is at most $A B^{1-a}$ and the second is
at most $B^{1-a}/(a-1)$. This gives the desired
bounds in all three cases. Away from the region
where $r$ and $s$ are comparable, every point on
the averaging sphere has $\langle |y|\rangle\simeq A$
for large $A$ and $A\simeq B$. Direct use of the
means, also on bounded sets, gives the same estimates.
\end{proof}

Near the cone the centered radial boost gives
\begin{equation}
 (z-1)\partial_z=\omega^i Z_{0i}+(q-1)\partial_q,
 \qquad Z_{0i}=s\partial_i+x_i\partial_s .
\end{equation}
Together with the rotations, this supplies the radial
factor in estimates for a good derivative of the free
comparison.

For ${\pG}<1$ the sign of the clock contribution can be
checked directly for every direction. Let $f$ be the
free wave with data $(0,w_{\pG})$. Then
\begin{equation}
 f(s,r)=\frac1{2r}\int_{s-r}^{s+r}F(\lambda)\,d\lambda,
 \qquad F(\lambda)=\lambda\langle\lambda\rangle^{-{\pG}}.
\end{equation}
For $r>0$ the two derivatives $f_s+f_r$ and $f_s-f_r$
are $(F(s+r)-f)/r$ and $(f-F(s-r))/r$. Set
$c_*=(1-\pG)A^{-\pG}$. Since
\begin{equation}
 F'(\lambda)
   =\frac{1+(1-\pG)\lambda^2}{(1+\lambda^2)^{1+\pG/2}}
   \ge(1-\pG)\langle\lambda\rangle^{-\pG}\ge c_*
\end{equation}
on the interval, integration gives
$F(s+r)-f\ge rc_*$ and $f-F(s-r)\ge rc_*$.
For example the first difference is the mean of
$F(s+r)-F(\lambda)\ge c_*(s+r-\lambda)$.
The bounds extend to the axis by continuity.
For a unit vector $\xi$, $f_s+\xi\cdot\nabla f$ is a
convex combination of $f_s+f_r$ and $f_s-f_r$.
The free tensor with components $2b f_s,b\partial_i f,0$
in the $00,0i,ij$ slots has the lapse displacement
and the lapse term in the mixed velocity. Its contraction
with $(1,\xi)$ twice is $2b(f_s+\xi\cdot\nabla f)$.
The remaining data have size $C\epsilon$ at $\pG$ by
the first-jet formulas. Lemma~\ref{lem:vacuum-free-wave-bounds}
bounds their free contribution by $C_{\pG}\epsilon A^{-\pG}$.
Consequently
\begin{equation}
 e((1,\xi),(1,\xi))
 \ge \big(2b(1-\pG)-C_{\pG}\epsilon\big)A^{-\pG},
                          \qquad |\xi|=1.
\end{equation}
One may take $C_{\pG}=C/(1-\pG)$ with a universal
$C\ge1$. Indeed the remaining displacement, its gradient
and the velocity use only the first spatial derivative of
$\gamma$ and the value of $k$, with bounded multipliers
for $b\le1/4$. In the spherical means only
$\int_B^A u^{-\pG}\,du$ requires the factor $(1-\pG)^{-1}$.
Thus the choice
\begin{equation}
 K_{\pG}=C/(1-\pG)^2,\qquad b=K_{\pG}\epsilon<1/4
\end{equation}
gives $e((1,\xi),(1,\xi))\ge (1-\pG)b A^{-\pG}$.
In particular $K_{\pG}\le4C$ for $\pG\le1/2$.
This uniformity concerns the lapse alone.
At ${\pG}=1$ the clock lower bound with exponent one
cannot be obtained uniformly from this calculation.
Indeed $F'(\lambda)=\langle\lambda\rangle^{-3}$ in this
case, so at $r=0$ the linear clock contribution to
$e((1,\xi),(1,\xi))$ is exactly
$2b\langle s\rangle^{-3}$, independently of $\xi$.
The loss is directional near the cone. At $\pG=1$ write
$a=s-r$, $d=s+r$. The two endpoint differences above give
\begin{equation}
 f_s+f_r=\frac1{2r^2}\int_a^d(\lambda-a)\langle\lambda\rangle^{-3}\,d\lambda,
 \qquad
 f_s-f_r=\frac1{2r^2}\int_a^d(d-\lambda)\langle\lambda\rangle^{-3}\,d\lambda .
\end{equation}
For $|a|\le M$ and $r\ge2(M+1)$ the first integral is
comparable to one, with constants depending on $M$:
integrate over $[a+1/2,a+1]$ for the lower bound and
use the finite first moment for the upper bound. On the
same subinterval $d-\lambda\simeq r$, and throughout
$[a,d]$ it is at most $2r$. Thus the second integral is
comparable to $r$. In particular the pure clock contraction
in direction $\xi$ is comparable, on this strip, to
\begin{equation}
 b\big((1+\xi\cdot\omega)r^{-2}
              +(1-\xi\cdot\omega)r^{-1}\big).
\end{equation}
Even at $s=r$ it supplies only order $br^{-2}$ in the
outgoing direction. These bounds concern the prescribed
clock contribution before the remaining free data are added.
The proof at exponent one uses the causal speed estimate
and the spacelike foliation bounds.

\begin{lemma}[Propagation of the wave condition]
\label{lem:wave-condition-propagation}
In the chosen coordinates let $C^a=h^{bc}\Gamma^a_{bc}$
and lower the index with $h$. Set
$\mathcal P_{ab}=-2\operatorname{Ric}_{ab}(h)+\nabla_aC_b+\nabla_b C_a$
and $\widehat{\mathcal P}=\mathcal P-
\tfrac12 h\operatorname{tr}_h\mathcal P$. In Cartesian components
$\mathcal P=\mathscr R(h)$ for every metric $h$, and
\begin{equation}
 \nabla^a\nabla_a C_b+\operatorname{Ric}_b{}^a C_a
       =\nabla^a\widehat{\mathcal P}_{ab}.
\end{equation}
On any spacelike initial patch with future unit normal
$n$, vacuum constraint data and a wave-compatible first
jet give $C=0$ and $\nabla_n C_b=n^a\widehat{\mathcal P}_{ab}$.
In particular when $\mathcal P=0$ the metric satisfies
the vacuum equations in wave coordinates on the domain
of dependence of the patch.
\end{lemma}
\begin{proof}
First expand the Ricci tensor using
$\partial_i h^{ij}+\Gamma^i_{ik}h^{kj}=-C^j$. This gives
\begin{equation}
 2\operatorname{Ric}_{ab}
 =h^{ij}(\partial_i\partial_a h_{jb}
       +\partial_i\partial_b h_{ja}-\partial_i\partial_j h_{ab})
 -\partial_b(h^{ij}\partial_a h_{ij})
 -2C_k\Gamma^k_{ab}-2\Gamma^i_{ak}\Gamma^k_{bi}.
\end{equation}
In $\mathcal P$ the term containing $C_k\Gamma^k_{ab}$
cancels the connection terms in the two covariant derivatives.
Insert $C_b=h^{ij}(\partial_i h_{jb}-\tfrac12\partial_b h_{ij})$.
Since $(\partial_b h^{ij})\partial_a h_{ij}$ is symmetric in
$a,b$ by differentiation of the inverse matrix, we obtain
\begin{equation}
 \mathcal P_{ab}=L_h h_{ab}
 +(\partial_a h^{ij})\partial_i h_{jb}
 +(\partial_b h^{ij})\partial_i h_{ja}
 +2\Gamma^i_{ak}\Gamma^k_{bi}=\mathscr R(h)_{ab}.
\end{equation}
Twice the Einstein tensor is
\begin{equation}
 2G_{ab}=\nabla_a C_b+\nabla_b C_a
       -h_{ab}\nabla^c C_c-\widehat{\mathcal P}_{ab}.
\end{equation}
Take its divergence and commute the covariant
derivatives of $C$ to obtain the wave equation.
The initial equality $C=0$ implies vanishing of the
tangential covariant derivatives. Hence
$\nabla_a C_b=-n_a D_b$ on the patch, where
$D_b=\nabla_n C_b$. Contract the displayed identity
with $n^a$. The two terms proportional to $n_b(n^aD_a)$
cancel, giving
$2n^aG_{ab}=D_b-n^a\widehat{\mathcal P}_{ab}$.
The vacuum constraints set the left side to zero.
For an exact reduced solution both Cauchy data for
$C$ vanish, so local wave uniqueness gives $C=0$ on
the indicated domain. Substitution in the reduced
equations gives $\operatorname{Ric}(h)=0$ there.
\end{proof}

\subsection{Successive linear solves at spatial infinity}

\paragraph{The linearized construction in the far exterior.}
The far exterior admits a construction by linearized wave
problems alone. In this statement accuracy refers to the
full Ricci residual, not only to a modified energy source.
The time dependence is included in every derivative estimate.
The finite-order seed construction in
\cite{LeFlochLeFloch2026} cancels the constraint
error degree by degree using radial inverses of
the linearized constraints, including logarithmic
terms at resonant exponents. The leading geometry
exponent and the desired error exponent are fixed
separately before the amplitudes are made small.
The construction here applies this successive
correction principle to the spacetime residual:
each correction solves a linearized reduced Einstein
equation with zero displacement and velocity.
It therefore preserves the prescribed Cauchy data.
The spatial precision is increased by a finite
number of solves, with time derivatives included
in the residual estimates.

\begin{theorem}[Vacuum reference of arbitrary finite precision at spatial infinity]
\label{prop:far-reference-linearized-waves}
Fix $0<p\le1$, integers $m\ge4$ and $J\ge0$. There is a
finite data order $D=D(m,J)$ with the following property;
$D=m+2J+12$ is a sufficient reserve for this local construction.
For vacuum constraint data of size
$\mathcal I_{D,p}\le\epsilon$, with lapse exponent
${\pG}\in[p,1]$ and $E=\epsilon+b$ sufficiently small,
one can construct
$a_J$ on
\begin{equation}
 \mathcal O=\{t\ge1,\ r>R_0+c_{\mathrm{ext}}(t-1)\},\qquad R_0\ge R_{\mathrm{ext}},
\end{equation}
where $c_{\mathrm{ext}}>1$ and $R_{\mathrm{ext}}>0$ are universal
constants fixed by the annular covering, independent of the data
and of $p,m,J$.
The construction uses $J$ successive linearized reduced Einstein equations,
starting from the free comparison $e$. The metric has the
same initial displacement and velocity as $e$. For all Cartesian spacetime derivatives
$\partial^I$ of total order at most $m$,
\begin{equation}
 \begin{split}
 |\partial^I(a_J-m)|&\le C E r^{-p-|I|},\\
 |\partial^I(a_J-e)|&\le C E^2 r^{-2p-|I|},\\
 |\partial^I\operatorname{Ric}(a_J)|
       &\le C E^{2^{J+1}}r^{-2-2^{J+1}p-|I|},\\
 |\partial^I\Gamma_x(a_J)|
       &\le C E^{2^{J+1}}r^{-1-2^{J+1}p-|I|}.
 \end{split}
\end{equation}
Constants and the smallness threshold may depend on $p,m,J$,
but not on $t$ or the annular radius. Thus any prescribed
finite exponent ${\pA}$ can be reached in the last two
bounds by choosing $2^{J+1}p\ge {\pA}$.
An explicit sufficient iteration count is
\begin{equation}
 J=\max\left(0,\left\lceil\log_2({\pA}/p)\right\rceil-1\right),
 \qquad D=m+2J+12 .
\end{equation}
Thus every fixed positive leading exponent and every
fixed finite precision require only finitely many
linear solves and derivatives in this exterior construction.
The leading metric decay remains $r^{-p}$. The construction here applies in the stated exterior region.

\end{theorem}

\begin{proof}
We use the reduced operator $\mathcal P=\mathscr R$ of
Lemma~\ref{lem:wave-condition-propagation} on every iterate.
Its principal part is $h^{ab}\partial_{ab}h$ and the remaining
terms are quadratic in the first derivatives, with coefficients
smooth in $h,h^{-1}$ near $m$. The identity holds before
the wave condition is imposed.

Fix a large annular radius $R$ and rescale
$\sigma=(t-1)/R$, $y=x/R$. Extend the geometric data with
a cutoff supported on $1/4<|y|<4$, equal to the original
data on $1/2\le|y|\le2$. Extend the lapse similarly and
compute the initial time derivatives from the wave
condition. In the rescaled variables all these data have
size $C\delta_R$, $\delta_R=E R^{-p}$, in any Sobolev
order allowed by $D$. The constraints are used only on
the unchanged part. They are not imposed on the extension.
Work on $0\le\sigma\le\theta$, $\theta=1/64$, and use
\begin{equation}
 \begin{split}
 \|v\|_{X_s}&=\sup_{\sigma\in[0,\theta]}
       \sum_{\ell=0}^{s+1}
        \|\partial_\sigma^\ell v\|_{H^{s+1-\ell}(\mathbb R^3_y)},\\
 \|F\|_{Y_s}&=\sup_{\sigma\in[0,\theta]}
       \sum_{\ell=0}^{s}
        \|\partial_\sigma^\ell F\|_{H^{s-\ell}(\mathbb R^3_y)}.
 \end{split}
\end{equation}
Take $S=m+2J+8$. The scaled free solution has
$\|a_{0,R}-m\|_{X_S}\le C\delta_R$ and
$\|\mathcal P(a_{0,R})\|_{Y_{S-2}}\le C\delta_R^2$.
The latter follows because its flat wave part vanishes,
leaving the inverse deviation on its Hessian and products
of its first derivatives.

\emph{The finite linear iteration.}
Given $a_{j,R}$, solve
\begin{equation}
 D\mathcal P[a_{j,R}]v_{j,R}=-\mathcal P(a_{j,R}),
 \qquad v_{j,R}|_{\sigma=0}=0,
 \qquad \partial_\sigma v_{j,R}|_{\sigma=0}=0,
 \qquad a_{j+1,R}=a_{j,R}+v_{j,R}.
\end{equation}
This is a linear hyperbolic Cauchy system with known
coefficients. For $s\ge3$, its zero-data time-current
estimate and differentiated equations give
\begin{equation}
 \|v\|_{X_s}\le C_s\|F\|_{Y_s},
 \qquad D\mathcal P[a]v=F,
\end{equation}
when $\|a-m\|_{X_{s+2}}$ is bounded in a fixed small
ball. The spatial energy estimate first controls $v$ in
$H^{s+1}$ and $\partial_\sigma v$ in $H^s$ uniformly in
$\sigma$. In the linearization the terms with two
derivatives of $a$ are zeroth order in $v$, and
$X_{s+2}$ bounds their coefficients at the required
Sobolev orders. To recover the time derivatives solve
the equation for $\partial_\sigma^2v$ using the coefficient
$a^{00}$, which is bounded away from zero. After
$\ell-2$ time derivatives, the spatial Hessian term
uses $\partial_\sigma^{\ell-2}v$ in $H^{s+3-\ell}$,
and the mixed term uses $\partial_\sigma^{\ell-1}v$
in $H^{s+2-\ell}$. Both are earlier entries of the
$X_s$ array. A derivative on a coefficient leaves
a lower time order on $v$, and the product estimates
are uniform by the $X_{s+2}$ bound for $a$.
The forcing uses at most $\ell-2$ time derivatives,
hence only entries of $Y_s$ for $2\le\ell\le s+1$.
This also determines the higher time jets on the
initial slice. The resulting constant is uniform
in $R$ by the fixed rescaled time interval.
Standard linear Cauchy existence applies \cite{Kato}.
No inverse on an unknown infinite time interval is assumed.

The exact Taylor identity after this solve is
\begin{equation}
 \mathcal P(a_{j+1,R})
  =\int_0^1(1-\eta)
       D^2\mathcal P[a_{j,R}+\eta v_{j,R}]
                         (v_{j,R},v_{j,R})\,d\eta.
\end{equation}
The remainder consists of terms of the types
$v\partial^2v$, $\partial v\partial v$ and products
with two factors $v$ and derivatives of $a_{j,R}$,
with smooth inverse-metric coefficients. For $s\ge3$, the Sobolev product estimate bounds this
remainder in $Y_s$ by $C_s\|v\|_{X_{s+2}}^2$, with the
corresponding bounded reference norm. Set $S_j=S-2j$.
Inductively $a_{j,R}-m$ is $O(\delta_R)$ in $X_{S_j}$
and its residual is $O(\delta_R^{2^{j+1}})$ in
$Y_{S_j-2}$. The linear estimate at order $S_j-2$
gives the correction in $X_{S_j-2}$; the Taylor remainder
is then bounded in $Y_{S_j-4}$. These are exactly the
spaces $X_{S_{j+1}}$ and $Y_{S_{j+1}-2}$ at the next
step. Thus
\begin{equation}
 \|\mathcal P(a_{j,R})\|_{Y_{S_j-2}}
                  \le C_j\delta_R^{2^{j+1}},\qquad
 \|v_{j,R}\|_{X_{S_j-2}}
                  \le C_j\delta_R^{2^{j+1}}.
\end{equation}
There remain $S_J=m+8$ orders at the end, sufficient
for the subsidiary equation and Sobolev embedding below.
The choice of $D$ leaves the initial data margin as well.
No minimal regularity is asserted. Summing the corrections
gives $a_{J,R}-a_{0,R}=O(\delta_R^2)$ at the output orders.
All iterates remain in a fixed Lorentzian neighborhood for
small $E$, so their local speeds are bounded by two.

\emph{Recovering the full Ricci estimate.}
At the final step $h=a_{J,R}$ is bounded in $X_{m+8}$
and $\mathcal P(h)$ is $O(\delta_R^{2^{J+1}})$ in
$Y_{m+6}$. In Lemma~\ref{lem:wave-condition-propagation},
one covariant derivative of the trace-reversed residual
therefore gives a source in $Y_{m+4}$ with the same
size. The displacement of $C$ is zero. Its normal datum is
bounded in $H^{m+4}$ by the initial trace of $\mathcal P(h)$
on the unchanged data region.

In fact the initial time derivatives of the reduced residual
vanish to increasing order. In rescaled variables set
$\nu_0=0$ and $\nu_{j+1}=2\nu_j+2$. Then, within the available
regularity,
\begin{equation}
 \partial_\sigma^a\mathcal P(a_{j,R})(0)=0
                   \qquad(0\le a<\nu_j=2^{j+1}-2).
\end{equation}
To see this, solve the linearized equation for
$\partial_\sigma^2v_{j,R}$. The zero Cauchy data and induction
in the number of time derivatives give
$\partial_\sigma^a v_{j,R}(0)=0$ for $a<\nu_j+2$ up to the
order controlled by $X_{S_j-2}$. These identities persist
under spatial differentiation at the available orders.
In the Taylor remainder the smallest vanishing order is
$(\nu_j+2)+\nu_j$ for $v\partial^2v$, and $2(\nu_j+1)$ for
$\partial v\partial v$. Differentiating a smooth coefficient
preserves the vanishing through the asserted orders.
At step $j+1$ only derivatives through $S_j-4$ of the
remainder are used, so both factors are covered by the
preceding correction estimate. In particular for $J\ge1$
the normal datum of $C$ vanishes on the unchanged data region.
More quantitatively, Taylor integration and the $Y_{S_J-2}$
bound give, for $0\le k\le\min(\nu_J,S_J-2)$,
\begin{equation}
 \|\mathcal P(h)(\sigma)\|_{H^{S_J-2-k}}
       \le C_J\delta_R^{2^{J+1}}\sigma^k/k! .
\end{equation}
Here $\sigma=(t-1)/R$, so the additional small factor is
available close to the initial slice of each annulus.

The finite-time local wave estimate for $C$ now
controls it at order $X_{m+4}$ on the observation
domain, with size $O(\delta_R^{2^{J+1}})$. In particular
the time and spatial derivatives through order $m+1$
are bounded pointwise by local Sobolev embedding.
The errors in the extended
initial constraints cannot enter those domains. The identity
$2\operatorname{Ric}(h)=\nabla C(h)+\nabla C(h)^{\rm T}
-\mathcal P(h)$ now gives the same order for the full
rescaled Ricci tensor. The initial vanishing of the reduced residual passes to the
full Ricci tensor on this same domain. To see the derivative
count, write $\nu=2^{J+1}-2$. For $\nu>0$ the two Cauchy
data of $C$ vanish on the unchanged patch. For $2\le a\le\nu$,
solve the subsidiary equation for $\partial_\sigma^2 C$ and
differentiate $a-2$ times. The source involves at most
$a-1<\nu$ time derivatives of $\mathcal P(h)$, including
the derivative in its divergence. All other terms contain
spatial derivatives of lower vanishing time jets of $C$.
Thus $\partial_\sigma^a C(0)=0$ for $0\le a\le\nu$ within
the available orders. For $\nu=0$ only $C(0)=0$ is needed.
The Ricci identity then gives
$\partial_\sigma^a\operatorname{Ric}(h)(0)=0$ for $a<\nu$
at these orders. These identities are on the open initial
patch and may be differentiated there in $y$.

In particular for $0\le d\le m$ and
$0\le k\le\min\{\nu,m-d\}$ Taylor integration at fixed
$y$ gives on the observation region
\begin{equation}
 |\partial_y^d\operatorname{Ric}(h)(\sigma,y)|
       \le C_J\delta_R^{2^{J+1}}\sigma^k/k! .
\end{equation}
Here the uniform bound on the derivative of order $d+k$
comes from the subsidiary estimate just proved. The vertical
segment back to $\sigma=0$ stays inside the same local
domain of control. Thus the time factor near the initial
slice holds for the geometric residual as well.

\emph{Compatibility and rescaling.}
Take dyadic $R$ and use the iterates on
$3R/4<r<7R/4$, $0\le t-1\le R/64$. On overlapping
annuli the original data agree. The free comparisons agree
on the common speed-two domain of dependence. Inductively,
the known coefficients and sources in each linearized
problem agree there, so local uniqueness gives exactly the
same corrections. The observation regions have a
fixed margin: when $3R/4<r<7R/4$ and $t-1\le R/64$,
their speed-two past reaches radii inside
$[23R/32,57R/32]\subset(R/2,2R)$.
A past cone from a point inside this past remains
inside the original past cone, by addition of the
travel distances. Thus the induction over the
linear solves uses this same domain of dependence
at every stage. Increasing $J$ requires additional
derivatives and smaller data, with this fixed spatial
margin available throughout the iteration.
Consequently the iterates patch without
a partition of unity or a new defect. These domains cover
$\mathcal O$ for a universal $c_{\mathrm{ext}}$: for a dyadic
annulus containing the observation radius, $R>4r/7$, so
the condition $s<r/c_{\mathrm{ext}}$ guarantees $s<R/64$
once $c_{\mathrm{ext}}$ exceeds $64\cdot 7/4$. The inner
radius $R_0$ only excludes the bounded initial region.
Returning to Cartesian variables supplies $R^{-1}$ per
derivative, $R^{-2}$ for Ricci and $R^{-1}$ for $C$.
Since $r\asymp R$ locally, this gives every asserted bound,
including the time derivatives. No optical label occurs.
\end{proof}

\begin{lemma}[Reference estimates on a fixed exterior cone]
\label{lem:strict-exterior-reference}
Fix $c>1$ and the finite orders $m,J$ in
Theorem~\ref{prop:far-reference-linearized-waves}.
After reducing the data threshold depending also on $c$,
the same construction and estimates hold on
\begin{equation}
 \mathcal O_c=\{t\ge1,\ r>R_0+c(t-1)\}.
\end{equation}
All constants may depend on $c$. No uniform bound as
$c\downarrow1$ is asserted.
\end{lemma}
\begin{proof}
Choose a speed $v_*\in(1,c)$ and set
$d=1-v_*/c>0$. At a point with radius $r=R$ in
$\mathcal O_c$, the backward coordinate cone of speed
$v_*$ reaches the initial slice only at radii between
$dR$ and $2R$. After scaling by $R$, extend the data
unchanged on $d/2<|y|<3$, with support in
$d/4<|y|<4$. The extended perturbation is
$O_{c,D}(ER^{-p})$ in the required data norms.
Its cutoff constants and the estimates for the data near
$|y|=d/2$ are finite for each fixed $c>1$.

Run the finite linear iteration on the fixed rescaled
interval $0\le\sigma\le1/c$. This interval need not be
short: the free solution has bounded finite-time Sobolev
norms, and the zero-data linear estimates have finite
Gronwall constants on it. Induction over the fixed number
$J$ of corrections, with the same loss of two orders per
step, therefore gives the bounds proved above, with
constants depending on $c,m,J$. By decreasing $E$, all
iterates remain sufficiently close to Minkowski that
their coordinate propagation speeds are less than $v_*$.
The subsidiary equation has this same characteristic cone.
Thus its initial constraints are sampled entirely inside
the unchanged part of the data, and the full Ricci and
wave-condition estimates follow as before.

The inequalities defining the unchanged annulus have
strict margins. They consequently give a neighborhood
of each chosen point. On intersections, backward cones
stay in regions where the initial data agree; uniqueness
for the free equation and then, inductively, for each
linear correction identifies the constructed metrics.
They patch exactly, without a cutoff. The rescaling
factors for spacetime derivatives, Ricci and the
wave-condition defect are unchanged. This proves the
claimed estimates throughout $\mathcal O_c$.
\end{proof}

The dependence on $c$ matters for the global argument.
This corollary covers every fixed region separated from
the outgoing Minkowski cone by a positive angular slope.
It does not permit replacing $c-1$ by a quantity tending
to zero in time: the data extension then approaches the
origin in the rescaled variables, its Sobolev constants
increase, and the allowed smallness threshold may decrease.
A quantitative estimate for that degeneration is needed
before this construction can enter the near-cone bootstrap.

\paragraph{Comparison with the locally exact exterior.}
On any fixed exterior cone $r>R_0+c(t-1)$, $c>1$,
the approximate metric also approximates the exact exterior
metric with the same Cauchy jet. More precisely, using the preceding construction with a fixed
additional derivative reserve, one has
\begin{equation}
 |\partial^I(g_{\rm out}-a_J)|
      \lesssim_{c,J,I} E^{2^{J+1}}r^{-2^{J+1}p-|I|}.
\end{equation}
Here the comparison refers to an exact exterior on the
same domain. The comparison is local on the rescaled
observation annuli.

Indeed choose the observation radius $R$ as the scaling
radius and a backward comparison cone with speed
$v_*\in(1,c)$. Its initial radii are comparable to $R$
with constants depending on $c-v_*$. After rescaling,
solve the exact reduced equation on the unchanged data
domain used to construct the linear iterates. The reduced
solution has size $O(\delta_R)$ on this fixed finite
domain when the data ball is sufficiently small. Put
$w=g_{\rm out}-a_J$. In the reduced equation for $w$
keep the principal tensor of $g_{\rm out}$. The term
from the inverse difference is a smooth coefficient
times $w\,\partial^2 a_J$. The quadratic difference
has at most one derivative on $w$. Both sets of
coefficients are bounded at the required orders by the
rescaled local estimates. The forcing independent of
$w$ is $-\mathcal P(a_J)$, of size
$O(\delta_R^{2^{J+1}})$ in the rescaled source norms.
The initial displacement and velocity of $w$ vanish.
A local energy estimate on the backward cone, with its
favorable lateral flux, gives the same order for $w$
after Sobolev embedding with the fixed reserve.
Rescaling gives the stated derivative bounds. The
constants in this local comparison can depend on the
separation of the cone speed $c$ from one.

\section{The reference near the cone}
\label{sec:reference-cone}
\subsection{Exterior evolution and data near the cone}
\paragraph{The exterior problem and the matching faces.}
The reference uses the finite exterior approximation on
the negative side, the free wave on the inner side, and
a fitted metric between them. The exterior weighted
estimate extends the linear construction from spatial
infinity to the negative face.

An outgoing optical label replaces the flat retarded time
$q=t-r$ by a function $w$ whose level sets are null for the
slow metric $g_s$ used in fitting the reference:
\begin{equation}
 g_s^{\alpha\beta}\partial_\alpha w\,\partial_\beta w=0.
\end{equation}
We retain $z=t+r$ and the physical angles $\omega=x/r$,
and describe the change by $q=R(z,w,\omega)$. This is an
auxiliary chart for the reference construction. The vacuum Einstein equations remain in the physical wave
coordinates $(t,x)$. Nullity here refers to $g_s$, not
automatically to the corrected reference or to the unknown
metric $g$. In particular no null-frame formulation of the
evolution equations is introduced.

The label is constructed for prescribed reference coefficients;
it is not an optical foliation propagated as an additional
unknown of the Einstein evolution. We keep Cartesian metric
components, the reduced wave operator, and the global energy
currents. In particular no connection coefficients of a moving
null frame or curvature energy hierarchy are introduced in this
construction. The purpose of the label is to account for the
long-range displacement of the reference characteristics.

\paragraph{Construction of the incoming data.}
We now derive the negative face estimates directly from
the vacuum data. The longitudinal projection can be taken
on the round physical face before the optical coordinate
is inverted. This order of the operations also gives
a differentiated estimate without interpolation at this step.

Let $m_{\rm f}\ge6$ be a desired number of derivatives,
$m$ the Minkowski metric, $0<p<1/2$, and set
\begin{equation}
 \beta=1-p,\qquad D=z^\beta,\qquad b_*=p+\beta p,\qquad
 d_{\rm n}=p+b_*=3p-p^2,\qquad h=p+2\beta p .
\end{equation}
Here $2p<h<1$ and $h<d_{\rm n}$. Fix a trace exponent
\begin{equation}
           2p<d_{\rm t}<\min\{1,d_{\rm n}\}.
\end{equation}
It is convenient to use an exponent strictly below one
when integrating the longitudinal equation along the
moving face. We use $q=t-r$, $z=t+r$,
$\omega=x/r$ and the round face $q_-=y_-D$, $y_-<0$ fixed.
The notation $O_j(M)$ on the face includes up to $j$
derivatives $z\,d/dz,\nabla_\omega$ after restriction.
On a collar $|q-q_-|\le cD$ it includes $z\partial_z$,
$D\partial_q$ and angular derivatives. The partial
derivatives in the formulas below precede restriction.
We write $E=\epsilon_b$ for the size including the
initial lapse. In the construction below it suffices to
have $0\le b\le K_{\pG}\epsilon$ with a fixed constant
and $p\le \pG\le1$.

\subsubsection{Weighted energy on exterior observation domains}
Put $s=t-1$, $B_{\rm e}=1+r-s=2-q$, and
$e=g_b^\sharp$. Take any fixed $H>0$ with
$H<2^\beta\beta|y_-|$. For $R_0'$ sufficiently large
the exterior
\begin{equation}
              r\ge R_0'+s+H I_p(s),\qquad
 I_p(s)=\int_0^s(1+\xi)^{-p}\,d\xi ,
\end{equation}
contains a collar of the face at late times. Indeed the
surplus on the face divided by $t^\beta$ tends to
$2^\beta|y_-|-H/\beta$. The incoming segment from
$q=2-z$ to any point of a smaller collar stays in this
exterior by monotonicity at fixed $z$.

We give the estimate for a reduced Cauchy
development $g$ on a finite observation interval.
Let $k$ be the exterior energy order. Retain the far
approximation $a_L$ through $k+3$ derivatives and choose
$2^{L+1}\ge k+3$. Put
\begin{equation}
 e_0=e+\widetilde\chi(r/(R_{\rm b}+s))(a_L-e),
\end{equation}
with $\widetilde\chi$ zero near the inner boundary
of the far construction and one for sufficiently
large ratios. Increase $R'_0$ so $e_0=a_L$ in
a neighborhood of the advanced initial region.
The reduced defect satisfies
\begin{equation}
 |\partial^J Z^I\mathscr R(e_0)|
   \le CE^2r^{-1-p}B_{\rm e}^{-1-p-|J|},
   \qquad |J|+|I|\le k .
\end{equation}
In the free region this follows from the reference
deviation on the free Hessian and from the square
of its gradient. On the transition $B_{\rm e}\simeq r$
and the far comparison gives $O(E^2r^{-2p})$ with
its scaled derivatives. Where $e_0=a_L$ use the
higher-order defect. The same coefficient envelope
holds with the prescribed lapse exponent $\pG\in[p,1]$.
Here $Z$ consists of rotations and boosts centered
at $s=0$.

\emph{Agreement of the initial time derivatives.}
The zero-data linear solves used here satisfy the initial
vanishing calculation of Theorem~\ref{prop:far-reference-linearized-waves}.
For $a_L$ the reduced residual and its time derivatives of
orders less than $d=2^{L+1}-2$ vanish. The exact development
has the same initial value and velocity. Subtract the reduced
equations and solve for the second time derivative of $g-a_L$.
Differentiating $i<d$ times in $s$, every term other than the
residual contains a spatial derivative of a zero restriction
or a time derivative of $g-a_L$ of order at most $i+1$.
Induction gives agreement through order $d+1$, within the
available regularity. Since $2^{L+1}\ge k+3$ and the cutoff
equals one near the initial patch, the derivatives of $g-e_0$
through order $k+2$ vanish there.

Write $u_{\rm e}=g-e_0$. On a finite
exterior interval bootstrap
\begin{equation}
 |\partial^J Z^I u_{\rm e}|\le D_0 E^2
             \varrho^{-p} B_{\rm e}^{-p-|J|},
              \qquad |J|+|I|\le k-2 ,
\end{equation}
where $\varrho$ denotes the source radius. Use
$D_0 E\le1$. The value estimate gives coordinate speeds
at most $1+\upsilon(1+s)^{-p}$ with $\upsilon=C E$,
and we take $\upsilon<H/2$. For any observation $(T,r)$
in the exterior let
\begin{equation}
 q_c=r-T-\upsilon I_p(T),\qquad
 a_c(s)=s+\upsilon I_p(s)+q_c,\qquad
 B_c=1+\varrho-s-\upsilon I_p(s).
\end{equation}
Since $q_c\ge R_0'+(H-\upsilon)I_p(T)$, the entire
domain $\varrho\ge a_c(s)$, $0\le s\le T$, lies in
the advanced exterior and $B_c\le B_{\rm e}\le2B_c$
there. The weight increases towards spatial infinity.
Every future causal vector $V$ satisfies $V(B_c)\le0$.
Thus the weight derivative is nonpositive on the
future energy current, and the flux through the inner
boundary, with outward conormal $-dB_c$, is nonnegative.

Fix $1/2<\nu<1/2+p$. Write $v_{IJ}=\partial^J Z^I u_{\rm e}$,
$j=|J|$ and denote by $\mathfrak F(s)$ the square root
of the sum of the time energies of $v_{IJ}$ with weights
$B_c^{2(\nu+j)}$, $j+|I|\le k$, on $\varrho\ge a_c(s)$.
For each $v_{IJ}$ use its scalar stress tensor for
$g$, with future time multiplier $\partial_s$.
Let $P$ denote the unweighted future energy current
and put $\ell=\nu+j$. Multiplying its divergence identity
by $B_c^{2\ell}$ gives the extra volume term
$2\ell B_c^{2\ell-1} P(B_c)\le0$.
The inner outward flux is
$-B_c^{2\ell}P(B_c)\ge0$ times the positive coordinate
boundary measure. This identification uses the
conormal and remains valid if the boundary is null.
The upper and lower time fluxes have opposite signs;
their densities are uniformly comparable to
$B_c^{2\ell}|\partial v_{IJ}|^2$. The deformation
term is bounded by the same density times
$C|\partial g|$. If the reduced scalar
principal operator is used instead of the scalar
divergence operator, their first order difference
has this same bound after pairing with the time
derivative. Thus, writing $F_{IJ}$ for the commuted
right hand side of the reduced scalar equation, the
signed identity implies the integrated inequality
\begin{equation}
 \mathfrak F(s)^2\le \mathfrak F(0)^2+
 C\int_0^s
 \left(
  \mathfrak F(\sigma)\sum_{I,J}
         \|B_c^{\nu+j}F_{IJ}(\sigma)\|_2
  +\|\partial g(\sigma)\|_\infty
                                      \mathfrak F(\sigma)^2\right)d\sigma .
\end{equation}
The derivative supremum is taken on the observation
domain. There is no inner boundary datum.
The initial commuted energy vanishes since a gradient
of a word of length $k$ uses at most $k+1$ derivatives.
We justify the boundary at infinity separately. Fix
$0\le s\le S$ and take $R$ sufficiently large that
$e_0=a_L$ on $R\le r\le2R$ throughout this interval.
In variables $\sigma=s/R$, $y=x/R$, local existence
on a slightly larger annulus gives uniform bounds
$O(E R^{-p})$ for the derivatives of the rescaled
difference through order $k+3$. Indeed the rescaled
data have this size relative to flat data, the local
time of existence is bounded below independently
of $R$, and the far metric has the same bounds.
Each derivative of order at most $k+1$ and its first
$\sigma$ derivative vanish initially. Integrating twice
on $0\le\sigma\le S/R$ therefore gives
\begin{equation}
 |\partial^j Z^I u_{\rm e}|\le C_S E R^{-p-2-j},
 \qquad j+|I|\le k+1,
\end{equation}
since the rescaled Lorentz fields have bounded
coefficients. The squared weighted gradient energy
on the annulus and the value term at its outer
sphere in the radial Hardy inequality are both
$O_S(E^2R^{2\nu-3-2p})$. This is summable over
dyadic radii even for $\nu<3/2$. The flux error
from a radial cutoff gains a further $R^{-1}$.
Thus the outer limit is taken for each fixed $S$
before deriving bounds independent of $S$.

For clarity we derive the top order estimate. Radial
integration on the observation domain gives
\begin{equation}
 \|B_c^{\ell-1}v\|_2\le
 \frac{2}{2\ell-1}\|B_c^\ell\partial_\varrho v\|_2,
                          \qquad \ell>1/2 .
\end{equation}
Indeed $\partial_\varrho(\varrho^2 B_c^{2\ell-1})\ge
(2\ell-1)\varrho^2 B_c^{2\ell-2}$ and the lower endpoint
has the favorable sign. A sufficient common coefficient
bound on the reference is
\begin{equation}
 |\partial^J Z^I(e_0-m)|\lesssim E\varrho^{-p} B_c^{-j}
                          \qquad (j+|I|\le k+2).
\end{equation}
For $j\ge1$ this follows from
$\varrho^{-1}B_{\rm e}^{1-p}\lesssim\varrho^{-p}$.
The same envelope holds for the perturbation at the
bootstrap orders. In particular deformation and the
first order divergence error cost $C K_c(s)$, with
\begin{equation}
                 K_c(s)=E(s+q_c)^{-p}(1+q_c)^{-1}.
\end{equation}

Subtract the equation of $e_0$, retain $L_{g}v_{IJ}$
on the left and commute after removing the flat operator.
Besides the prescribed defect, every source is a sum
of products containing a perturbation and a further
deviation factor, possibly differentiated, with two
explicit derivatives in total. The Hessian commutator
has this property since $[\Box_m,Z]=0$ and the brackets
with translations are constant combinations of
translations. In the inverse difference use
$g^{-1}-e_0^{-1}=-g^{-1}u_{\rm e}e_0^{-1}$.
Put the perturbation with most commutations in energy.
If it carries $d$ translations and $h=0,1,2$ explicit
derivatives its available weight is $B_c^{\nu+d+h-1}$.
For $h=0$ this is the radial inequality. For $h=2$
at least one field has fallen on another factor or
was used in a bracket, so the extra translation is
available. Every other perturbation uses at most
$\lfloor k/2\rfloor+2\le k-2$ derivatives including
the explicit ones. The remaining factors supply
$C E\varrho^{-p} B_c^{-(j-d+2-h)}$ by the envelope
and smooth inversion. Comparing with $B_c^{\nu+j}$
leaves exactly $C E\varrho^{-p}/B_c$. Thus the entire
field-dependent source in the weighted norm costs
$C K_c(s)\mathfrak F(s)$, uniformly in $D_0 E\le1$.

The squared norm of the differentiated defect is at most
\begin{equation}
 C E^4(s+q_c)^{-2p}\int_{1+q_c}^\infty
                               v^{2\nu-2-2p}\,dv .
\end{equation}
Its square root is integrable up to $T$ with integral
bounded by $C E^2(T+q_c)^{1-p}(1+q_c)^{\nu-1/2-p}$.
Since $\int_0^T K_c(s)\,ds\le E I_p(T)/(1+q_c)
\le E/(H-\upsilon)$, the weighted energy identity and
Gronwall's inequality give
\begin{equation}
 \mathfrak F(T)\lesssim
             E^2(T+q_c)^{1-p}(1+q_c)^{\nu-1/2-p}.
\end{equation}
For $j+|I|\le k-2$, radial integration and angular
Sobolev give
\begin{equation}
 \begin{split}
 |v_{IJ}(T,r\omega)|
 &\lesssim \sum_{|A|\le2}\int_r^\infty
      \|\Omega^A \partial_\varrho v_{IJ}(T,\varrho,\cdot)
                                                \|_{L^2(\mathbb S^2)}
                            \,d\varrho\\
 &\lesssim \left(\int_r^\infty \varrho^{-2}
         (1+\varrho-T-\upsilon I_p(T))^{-2(\nu+j)}\,d\varrho
                   \right)^{1/2}\mathfrak F(T).
 \end{split}
\end{equation}
In the first line the rotations commute with
$\partial_\varrho$. Moving them past Cartesian
translations produces constant linear combinations of
translation words with the same translation count $j$.
Thus the energy in the second line uses at most $k$
fields with the indicated weight. Bounding
$\varrho^{-2}$ by $r^{-2}$ and using $\nu+j>1/2$ gives
\begin{equation}
 |v_{IJ}(T,r\omega)|\lesssim
 r^{-1}(1+q_c)^{1/2-\nu-j}\mathfrak F(T)
 \lesssim E^2 r^{-p} B_{\rm e}(T,r)^{-p-j}.
\end{equation}
Here $r\simeq T+q_c$. The final constant is independent
of the observation and the lifespan. Fix $D_0$ larger
than twice this constant and decrease $E$ last.

\paragraph{Observation domains ending on a complete leaf.}
We give the modification needed when the solution is
available only up to a leaf of the global time function.
On the advanced end write each such leaf as $s=S_\lambda
(\varrho,\omega)$, with $\lambda$ its time parameter
measured from the initial slice. Here $1+s\simeq1+\lambda$,
$\partial_\lambda S_\lambda\simeq1$ and
$|\partial_\varrho S_\lambda|\lesssim E$.
Angular derivatives of $S_\lambda$ through order two
are $O(E B_{\rm e})$, with each radial derivative costing
$B_{\rm e}^{-1}$ on the support of the change of time.
These follow by implicit differentiation of the exterior
collar interpolation. The leaves are horizontal farther out.
One can start this change on the late launch slab, using
a time cutoff with derivatives on the scale of that slab.

Two features of the observation domain enter the trace estimate.
\begin{itemize}
\item \emph{The lower boundary.} For an observation at $s=T$ retain $q_c$ and $B_c$ and
intersect the two domains
\begin{equation}
 \varrho\ge a_c(s),\qquad
 \varrho\ge R'_0+s+H I_p(s)
\end{equation}
below the leaf through the observation. Both lateral
fluxes have the favorable sign. On each leaf the radial
section is a half-line since both defining differences
increase with $\varrho$ at rate at least $1/2$.
The two faces may meet at a corner, which contributes
no boundary measure. Throughout this intersection
$B_c\ge1+q_c$ and $B_{\rm e}\le2B_c$ by the second
inequality and $\upsilon<H/2$, even at points with $s>T$.
Along the leaf $dB_c/d\varrho\simeq1$, so the radial
Hardy estimate holds with a fixed factor, using the
tangential derivative
$\partial_\varrho+(\partial_\varrho S_\lambda)\partial_s$.
The end flux controls all physical first derivatives by
uniform spacelikeness. Integrating the same divergence
identity in $\lambda$ thus gives the preceding energy
inequality with $s+q_c$ replaced in the majorants by
$\lambda+q_c$. The final parameter is $O(1+T)$, so
the coefficient integral is still $O(E)$ since
$q_c\gtrsim 1+I_p(T)$.

\item \emph{Pointwise evaluation.} For pointwise evaluation choose local angular coordinates
$\xi$ centered at the observation and put
$y=(\varrho-r)/(1+q_c)$. On the observation leaf use
the fixed cone
\begin{equation}
             0<y<c,\qquad |\xi|<y .
\end{equation}
It lies in both domains for small fixed $c$ and sufficiently
small $E$. Indeed write either boundary as $\varrho=b(s)$.
Along a straight segment from the vertex to $(y,\xi)$
the derivative of $\varrho-b(S_\lambda)$ is
\begin{equation}
 (1+q_c)y(1-b'\partial_\varrho S_\lambda)
       -b'\xi\cdot\partial_\xi S_\lambda
 \ge (1+q_c)y/2 .
\end{equation}
Here $b'$ is bounded and $B_{\rm e}\simeq1+q_c$ along
the segment. To see the latter, its initial value is
between $1+q_c$ and $2(1+q_c)$ and its derivative is
bounded by $C(1+q_c)y+CE B_{\rm e}|\xi|$.
These estimates hold up to any first exit, which the
strict inequality excludes. Also $\varrho\simeq r$.

Use the $H^2$ to $C^0$ embedding on this single fixed
cone, including its vertex. The chart derivatives on
the restricted word $v_{IJ}$ are represented by
\begin{equation}
 (1+q_c)(\partial_\varrho+S_{\lambda,\varrho}\partial_s),
 \qquad
 \partial_{\xi^A}+S_{\lambda,\xi^A}\partial_s .
\end{equation}
The angular derivative at fixed $s,\varrho$ is a bounded
combination of rotations. The coefficients in the frame
of rotations and $(1+q_c)\partial$ have bounded first
chart derivatives by the graph estimates. Thus no
differentiation of the intersection of the faces occurs.
For each resulting word use the leaf Hardy inequality
with weight exponent $\nu+j+d$, where $d$ counts its
additional translations. The factor $(1+q_c)^d$
is absorbed by the weight and the volume conversion
costs $r^{-1}(1+q_c)^{-1/2}$. This gives exactly
$r^{-1}(1+q_c)^{1/2-\nu-j}$ times the leaf energy
norm through order $k$, since $j+|I|+2\le k$.
Thus the comparison uses only the development up to
the observation leaf. The argument applies unchanged
to the higher precision comparison with $h_J$.

\end{itemize}
\subsubsection{Incoming traces and the wave condition}
\begin{lemma}[Incoming profile of a prescribed exterior metric]
\label{lem:negative-trace-from-initial-data}
For vacuum constraint data with prescribed lapse
$\alpha_b=(1-2b\langle r\rangle^{-{\pG}})^{1/2}$,
$p\le {\pG}\le1$, of size $\mathcal I_{N,p}\le\epsilon$
with $N\ge m_{\rm f}+32$ and $E=\epsilon+b$ sufficiently small,
suppose $h_{\rm e}$ is a prescribed exterior metric on
the incoming segments and their collar, with the
prescribed initial first jet and with
$|\partial^dZ^I(h_{\rm e}-e)|\lesssim
E^2z^{-p}B_{\rm e}^{-p-d}$.
On these segments assume
\begin{equation}
 zB_{\rm e}|\mathscr R(h_{\rm e})|
        + B_{\rm e}|\Gamma_x(h_{\rm e})|\lesssim E^2z^{-2}.
\end{equation}
Both the comparison and the defect bounds are required
through $m_{\rm f}+16$ orders, using the physical
fields $z\partial_z$, $B_{\rm e}\partial_q$ and rotations
for the defects. Here $z\partial_z$ keeps $q$ fixed. A slow metric
$g_s$ and its outgoing optical label $w=Q_s$ can be
chosen from these data so that, with $q=R(z,w,\omega)$,
$w_-=Q_s(q_-,z,\omega)$ and $A=r(h_{\rm e}-g_s)$,
\begin{equation}
 \begin{split}
 R_w&\simeq1,\qquad -w_-\simeq D,\qquad
                  -w_-'\simeq z^{-p},\\
 A|_{q_-}&=O_{m_{\rm f}}(E D^{1-p}),\qquad
 \Pi_\omega A|_{q_-}=O_{m_{\rm f}}(E z^{1-d_{\rm t}}),\\
 (\partial_z A+R_z\partial_q A)|_{q_-}
                  &=O_{m_{\rm f}}(E z^{-d_{\rm t}}).
 \end{split}
\end{equation}
Here $\Pi_\omega$ is the flat wave-condition row on a normal
jet. For the function
$F(w_-,\omega)=A(q_-,z,\omega)$ this gives
\begin{equation}
 \begin{split}
 F&=O_{m_{\rm f}}(E W^{1-p}),\qquad
 \Pi_\omega F=O_{m_{\rm f}}(E W^{(1-d_{\rm t})/\beta}),\\
 \partial_q(F(Q_s,\omega)-A)|_{q_-}
              &=O_{m_{\rm f}-1}(E z^{p-d_{\rm t}}),\qquad W=1+|w|.
 \end{split}
\end{equation}
For profiles use $W\partial_w$ and angular derivatives
at fixed label. After a slow inverse adjustment of order
$O(E z^{-\delta})$, $2p<\delta<1$, the same conclusions
hold with $d_{\rm t}$ replaced in the gains by
$\min(d_{\rm t},\delta)$. The adjustment is assumed
to have the slow symbols through $m_{\rm f}+8$ orders.
\end{lemma}

\begin{proof}
Use $z\partial_z,B_{\rm e}\partial_q,\nabla_\omega$ as
symbol derivatives on this segment. The centered radial
boost is $(z-1)\partial_z-(q-1)\partial_q$, so these
symbols follow from the preceding bounds and the free
symbols by the product rule. In particular, with
$H_{\rm e}=h_{\rm e}-m$ and $V=h_{\rm e}-e$,
\begin{equation}
 \begin{split}
 |H_{\rm e}|&\lesssim E z^{-p},\qquad
 |\partial H_{\rm e}|\lesssim E z^{-1}B_{\rm e}^{-p},\\
 |\partial^2 H_{\rm e}|&\lesssim E z^{-1}B_{\rm e}^{-1-p},
 \qquad |G_{\rm e}\partial H_{\rm e}|
                       \lesssim E z^{-2} B_{\rm e}^{-p},
 \end{split}
\end{equation}
where $G_{\rm e}=(\partial_z,z^{-1}\nabla_\omega)$ at
fixed $q$. These inequalities include $m_{\rm f}+14$
symbol derivatives. For the ordinary derivatives of
$V$ use $z^{1-p}\lesssim B_{\rm e}$.

Put $a_{\rm e}=h_{\rm e}^{-1}(dq,dq)$ and
\begin{equation}
 J_{\rm e}=\partial_z(rV)
             -\tfrac14 a_{\rm e}\partial_q(rH_{\rm e}).
\end{equation}
Let $K=h_{\rm e}^{-1}-m^{-1}$ and $n=dq$. In the
Cartesian Hessian of $H_{\rm e}$, the only pure
label second derivative is
$n_i n_j\partial_q^2 H_{\rm e}$. Every other term
contains a good Hessian slot or a coefficient
$O(z^{-1})$ times a first derivative. Consequently
$K^{ij}\partial_{ij}H_{\rm e}
=a_{\rm e}\partial_q^2 H_{\rm e}+
O(E^2 z^{-2-p}B_{\rm e}^{-p})$, since
$K(n,n)=a_{\rm e}$ and the good Hessian satisfies
the displayed exterior bound. In multiplying by $r$,
replace $r\partial_q^2 H_{\rm e}$ by
$\partial_q^2(rH_{\rm e})+\partial_q H_{\rm e}$,
using $r_q=-1/2$. This extra term has the same size
as the preceding remainder after multiplication by $r$.

The wave equations of $h_{\rm e}$ and $e$ give
$\Box_m V=\mathbb Q(h_{\rm e})(\partial h_{\rm e},
\partial h_{\rm e})-K^{ij}\partial_{ij}H_{\rm e}
+\mathscr R(h_{\rm e})$.
Radial conjugation uses
$r\Box_m V=-4\partial_q\partial_z(rV)+r^{-2}\Delta_\omega(rV)$.
It follows that
\begin{equation}
 -4\partial_q J_{\rm e}
 =r\mathbb Q(h_{\rm e})(\partial h_{\rm e},\partial h_{\rm e})
   +r\mathscr R(h_{\rm e})-r^{-2}\Delta_\omega(rV)
   +(\partial_q a_{\rm e})\partial_q(rH_{\rm e})
   +O(E^2 z^{-1-p}B_{\rm e}^{-p}).
\end{equation}
The first term and the product containing
$\partial_q a_{\rm e}$ are
$O(E^2 z^{-1}B_{\rm e}^{-2p})$.
The angular term is $O(E^2 z^{-1-p}B_{\rm e}^{-p})$
by the bound on $V$ with two rotations. Also
$r|\mathscr R(h_{\rm e})|\lesssim E^2 z^{-2}B_{\rm e}^{-1}$.
Dividing by $E^2z^{-1-p}B_{\rm e}^{-p}$ gives
$(zB_{\rm e})^{p-1}\le1$, also for the symbol bounds.
Here the segment has $r\simeq z$, $B_{\rm e}\gtrsim z^\beta$.
Hence
\begin{equation}
 |\partial_q J_{\rm e}|\lesssim E^2
       (z^{-1}B_{\rm e}^{-2p}+z^{-1-p}B_{\rm e}^{-p}).
\end{equation}
The same inequality holds after $m_{\rm f}+12$ symbol
derivatives since the cancellation precedes differentiation.
At $q=2-z$ one has $J_{\rm e}=O(E^2z^{-2p})$ with
the corresponding tangential derivatives, by the common
first Cauchy jet. Integrating gives
\begin{equation}
                  J_{\rm e}|_{q_-}=O_{m_{\rm f}+12}(E^2z^{-2p}).
\end{equation}
For clarity, after $z\,d/dz$ the upper endpoint costs
the integrand times $O(D)$ and the lower endpoint the
integrand times $O(z)$. These are bounded by the same
power because $2p<1$. Subsequent endpoint differentiations
are scaled derivatives there. Interior terms use
$\int_1^z v^{-2p}dv\lesssim z^{1-2p}$ and
$\int_1^z v^{-p}dv\lesssim z^{1-p}$. In particular no
scaling commutation has been used in the energy.

\subsection{Slow profiles and displacement of the cone}
\paragraph{The slow Taylor terms and their gauge.}
Write $u=r(e-m)$ and use
\begin{equation}
 c_0(z)=u(0,z),\qquad
 c_1(z)=-\int_z^\infty \eta^{-2}\Delta_\omega c_0(\eta)\,d\eta,
 \qquad g_0=m+(c_0+q c_1)/r .
\end{equation}
The free symbols give $c_0=O(E z^{1-p})$ and
$c_1=O(E z^{-p})$. Throughout $|q|\lesssim D$,
\begin{equation}
 |u-c_0|\lesssim E D^{1-p},\qquad
 |\partial_z(u-c_0)|\lesssim E D z^{-1-p}=E z^{-2p}
\end{equation}
by integrating $u_q$ and
$u_{qz}=(z-q)^{-2}\Delta_\omega u$. This includes the
scaled derivatives on the two face collars.
The first estimate has no logarithmic loss: the
free bound $|u_q|\le CE(1+|q|)^{-p}$ gives
\begin{equation}
 |u(q,z)-u(0,z)|
 \le CE\int_0^{|q|}(1+v)^{-p}\,dv
 =\frac{CE}{1-p}\big((1+|q|)^{1-p}-1\big).
\end{equation}
Here the working exponent satisfies $p<1/2$.
On a face collar $|q|\simeq D$, each scaled label
derivative is paired with the corresponding power
of $D$ in the differentiated free bound.
Angular derivatives obey the same estimate.
At fixed collar ratio $q/D$, a $z\partial_z$
derivative of an endpoint contributes $\beta q u_q$,
again bounded by $CE D^{1-p}$.
The differentiated integral and endpoint formula,
iterated through the retained orders, therefore
preserve this same power. Dividing by $r\simeq z$
gives $E z^{-1}D^{1-p}=E z^{-b_*}$ exactly.
For $c_1$
one has $c_1'=z^{-2}\Delta_\omega c_0$, so that
$\Box_m(g_0-m)=O(E z^{-2-2p})$ in the gap.
The cancellation can be written exactly. Radial
conjugation in $(q,z)$ gives
\begin{equation}
 r\Box_m(g_0-m)
 =4\big((z-q)^{-2}-z^{-2}\big)\Delta_\omega c_0
          +4q(z-q)^{-2}\Delta_\omega c_1 .
\end{equation}
On $|q|\le CD=o(z)$ the difference of the two inverse
squares is $O(|q|z^{-3})$. With
$c_0=O(Ez^{1-p})$ and $c_1=O(Ez^{-p})$, division
by $r\simeq z$ gives $O(E|q|z^{-3-p})$.
Since $|q|\lesssim z^{1-p}$, this is
$O(Ez^{-2-2p})$. The same identity after scaled
differentiation preserves the stated bound on the gap
and its face collars. The integral defining $c_1$
converges because its integrand is
$O(E\eta^{-1-p})$; its value is bounded by
$CEz^{-p}/p$. Thus this step is valid for each
fixed $p>0$, with constants allowed to depend on $p$.

For a tensor numerator $v$ put
$\mathcal G(v)_b=r\partial^a(\overline{v/r})_{ab}$
using flat trace reversal. Write
$\mathcal G(v)=\Pi_\omega v_q+\mathcal D(v)$, where
$\mathcal D$ contains a $z$ derivative and terms bounded
by $C r^{-1}(|v|+|\nabla_\omega v|)$. We claim
\begin{equation}
              |\mathcal G(c_0+q c_1)|\lesssim E z^{-2p}.
\end{equation}
To see this put $Y=\mathcal G(u)$. For the initial estimates write $h=e-m$ and
$C^{(1)}_\mu=\partial^\alpha(h_{\alpha\mu}
-\tfrac12 m_{\alpha\mu}\operatorname{tr}_m h)$.
The nonlinear contracted Christoffel symbols vanish
on the initial slice for the prescribed metric jet.
Their difference from the linear expression consists
of a metric deviation times a first derivative.
Thus $C^{(1)}=O(E^2\langle r\rangle^{-1-2p})$
there, with the corresponding differentiated spatial
bounds.

To obtain its velocity, let $G^{(1)}$ be the linearized
Einstein tensor. Its initial components $G^{(1)}_{0\mu}$
are the linearizations of the constraint components
on the flat initial slice. Equivalently, one can expand
the Gauss and Codazzi formulas at the flat data:
the linear terms involve only spatial second derivatives
of the induced metric and spatial first derivatives
of the second fundamental form. The remaining terms
contain a metric deviation times a spatial second
derivative or a product of first jets. The factor
relating the initial coordinate time vector to the normal
is the lapse, with zero shift. The exact constraints
therefore give
$G^{(1)}_{0\mu}=O(E^2\langle r\rangle^{-2-2p})$.
This argument uses only the common first Cauchy jet.
For the free evolution, $\Box_m h=0$ implies
\begin{equation}
 2G^{(1)}_{\alpha\mu}
   =\partial_\alpha C^{(1)}_\mu
       +\partial_\mu C^{(1)}_\alpha
       -m_{\alpha\mu}\partial^\nu C^{(1)}_\nu .
\end{equation}
In particular $2G^{(1)}_{0i}=\partial_t C^{(1)}_i+
\partial_i C^{(1)}_0$ and
$2G^{(1)}_{00}=\partial_t C^{(1)}_0+
\partial_i C^{(1)}_i$. The spatial derivatives already
have the quadratic bound, so the velocity has the
same bound as $G^{(1)}_{0\mu}$. Spatial differentiation
of the constraints and products gives the corresponding
symbol estimates. The flat wave operator commutes with
the Cartesian derivatives, so $C^{(1)}$ solves the flat
wave equation, while $Y=r C^{(1)}$ solves its radially
conjugated equation. In the portion of the incoming segment
where $t-1\simeq r\simeq z$, Kirchhoff's spherical mean
formula bounds $rC^{(1)}$ by a constant times $E^2$ times
\begin{equation}
 z^{-1}\int_{|r-(t-1)|}^{r+t-1}\lambda
         \langle\lambda\rangle^{-1-2p}\,d\lambda
 +\int_{|r-(t-1)|}^{r+t-1}\lambda
         \langle\lambda\rangle^{-2-2p}\,d\lambda .
\end{equation}
The first term is $O(z^{-2p})$ since $2p<1$.
The second is $O((1+|q|)^{-2p})$. Where $t-1$ is
small relative to $r$, all radii in the mean are
comparable to $z$ and the same bound follows directly.
Thus $|Y|\lesssim E^2(1+|q|)^{-2p}$ on $2-z\le q\le0$.
The corresponding symbol estimates follow by the
same calculation on the free gauge commuted by
translations and centered boosts, and by differentiating
the prefactor $r$. In particular the angular derivatives
needed for $\Delta_\omega Y$ obey the same bound.

At fixed $z$ the conjugated equation gives
\begin{equation}
 Y_z(0,z)=Y_z(2-z,z)+
             \int_{2-z}^{0}(z-q)^{-2}\Delta_\omega Y(q,z)\,dq .
\end{equation}
The first term is $O(E^2 z^{-1-2p})$ by the initial
value and velocity bounds. The integral has the same
size since $\int_{2-z}^0(1+|q|)^{-2p}\,dq
\lesssim z^{1-2p}$. Differentiation by $z\partial_z$
at the moving lower limit costs $O(z)$ times the
integrand there, which also has size $O(E^2 z^{-1-2p})$
after multiplication. Further endpoint derivatives
use the scaled segment bounds at $q=2-z$.
Hence
$Y(0,z)-Y(0,\infty)=O(E^2z^{-2p})$.
Also $u_q(0,z)-u_q(0,\infty)=c_1(z)$ and
$\mathcal D(u)(0,z)=\mathcal D(c_0+q c_1)(0,z)\to0$.
Since $\mathcal D(u)(0,z)\to0$, taking the
limit in $Y=\Pi_\omega u_q+\mathcal D(u)$ yields
$Y(0,\infty)=\Pi_\omega u_q(0,\infty)$.
Consequently the slow gauge numerator on $q=0$
satisfies the exact cancellation
\begin{equation}
 \mathcal G(c_0+q c_1)(0,z)=Y(0,z)-Y(0,\infty).
\end{equation}
Its size is $O(E^2z^{-2p})$ even when the limiting
radiation row is nonzero. The explicit $q$ derivative
of the slow gauge numerator is $O(Ez^{-1-p})$.
Integration over $|q|\le CD$ adds at most
$CE D z^{-1-p}=CEz^{-2p}$.
The same reasoning with the retained differentiated
symbols gives the claimed bound on the gap. This proves the claim without
assuming vanishing of the gauge radiation at infinity.
The bounds on the slow symbols and gauge just obtained
hold through $m_{\rm f}+10$ orders.

\emph{A scalar first-order equation for each component.}
Let $A^0=r(h_{\rm e}-g_0)$ and $a_-=a_{\rm e}|_{q_-}$.
Prescribe a tensor $C$ by
\begin{equation}
 C'(z)=\left.(\partial_z A^0-\tfrac14 a_-\partial_q A^0)
                    \right|_{q_-},\qquad
 g_s=g_0+C(z,\omega)/r .
\end{equation}
Use a fixed switch at late radius and zero integration
constant. The right side at late times is exactly
\begin{equation}
 J_{\rm e}|_{q_-}+\partial_z(u-c_0-q c_1)|_{q_-}
                                          +a_-c_1/4 .
\end{equation}
It follows that $C'=O_{m_{\rm f}+9}(E z^{-2p})$ and
$C=O_{m_{\rm f}+9}(E z^{1-2p})$. Only the angular
Laplacian of $C$ enters its flat radial wave equation.
Indeed, after the fixed switch,
\begin{equation}
 |C(z)|\le CE\int_{z_0}^z\eta^{-2p}\,d\eta
          \le \frac{CE}{1-2p}z^{1-2p},\qquad
 \Box_m(C(z,\omega)/r)=r^{-3}\Delta_\omega C .
\end{equation}
The bound also holds with the retained angular
derivatives; derivatives in $z$ follow directly
from the equation for $C'$.
On the gap this gives
$z^2|\Box_m(C/r)|\lesssim_p E z^{-2p}$.
Moreover $\partial(C/r)=O_*(E z^{-1-2p})$ and
$\partial^2(C/r)=O_*(E z^{-2-2p})$ in the slow region.
The linear wave-condition contribution multiplied
by $r$ is therefore $O_*(E z^{-2p})$.
Products with the slow deviation $O_*(E z^{-p})$
have at least this normalized decay.
The fixed switch adds terms supported on a bounded
launch region with the same size factor.
The normalized slow defect and gauge remain
$O(E z^{-2p})$, including the inverse and quadratic
changes. In particular the slow metric has the bounds
$O(E z^{-p})$ for its deviation and its slow symbols
in $q/z,\log z,\omega$. Use the fixed extension supported
in $|q|<z/2$ and equal to the displayed formula in
$|q|<z/4$.

\subsubsection{Coordinates and matching data near the cone}
For $A=A^0-C$ the resulting identity is
\begin{equation}
                 \partial_z A|_{q_-}=(a_-/4)\partial_q A|_{q_-}.
\end{equation}
We have $|A|\lesssim E D^{1-p}$ and
$|A_q|\lesssim E D^{-p}$ there in the same face symbols.
Indeed $z|V|\lesssim E^2 z^{1-p}D^{-p}$, and the free
contribution has the stated bound by the Taylor comparison.
For the projection, use the linearity of the flat gauge
numerator and write
\begin{equation}
  \Pi_\omega A_q+\mathcal D(A)
   =r C^{(1)}(h_{\rm e}-m)-r C^{(1)}(g_s-m).
\end{equation}
Here $C^{(1)}$ denotes the Cartesian linearized gauge
operator applied to the indicated deviation. The first
term on the right is bounded by
$Cr|h_{\rm e}-m|\,|\partial h_{\rm e}|
\lesssim E^2 z^{-p}D^{-p}$ plus $r$ times the
wave-condition defect of $h_{\rm e}$. The latter costs
$CE^2z^{-1}D^{-1}\lesssim E^2 z^{-p}D^{-p}$, again by
$(zD)^{p-1}\le1$.
The second is bounded
by $CEz^{-2p}$ by the slow Taylor bound and the
construction of $C$. The value terms in $\mathcal D(A)$
are bounded by $C z^{-1} E D^{1-p}$. Its good radial
derivative is bounded by $C E z^{-p}D^{-p}$ by the
fitted identity for $A_z$ and the estimate on $A_q$.
The angular terms have the same value cost after
retaining one angular order. Since $D^{1-p}/z=z^{-b_*}$
and $2p>b_*$, this proves
\begin{equation}
                 |\Pi_\omega A_q|\lesssim E z^{-b_*}.
\end{equation}
All these estimates hold with the retained face symbols
since the exact fitted identity is differentiated after
restriction and the products have the stated bounds on
the collar before restriction.
The decisive identity, at fixed physical angle, is
\begin{equation}
 \frac{d}{dz}\big(\Pi_\omega A(q_-(z),z,\omega)\big)
      =(q_-'+a_-/4)\Pi_\omega A_q|_{q_-}.
\end{equation}
The projection depends on angle alone. The right side
is $O(E z^{-d_{\rm n}})$. Estimate this by
$O(E z^{-d_{\rm t}})$ before integration. Since
$d_{\rm t}<1$, the integral gives $O(E z^{1-d_{\rm t}})$.
Logarithmic time derivatives follow from the same
equation and angular derivatives from its differentiated
integrals. This also covers $d_{\rm n}=1$ and
$d_{\rm n}>1$.

The linearized inverse contraction on $dq,dq$ is a
component of the flat row, since the trace term vanishes
on this null covector. Smooth inversion therefore gives
\begin{equation}
 |(h_{\rm e}^{-1}-g_s^{-1})(dq,dq)|
      \lesssim E z^{-d_{\rm t}}+E^2 z^{-p-b_*}
                   \qquad(q=q_-).
\end{equation}
After a slow inverse adjustment, the additional numerator
in $A$ costs $O(E z^{1-\delta})$ and its two first
derivatives cost $O(E z^{-\delta})$. Thus the projected
value retains the smaller of the two exponents, the
incoming identity has an error $O(E z^{-\delta})$,
and the inverse contraction still gains more than $2p$.

\paragraph{The optical graph with its data factor.}
Use the small root $H$ of the slow null equation for
$dq-Hdz-\pi_A d\omega^A$, $\pi=d_\omega R$, with the
smooth angular extension of $r^{-2}$ used in the optical
construction. In this calculation $H$ denotes the root.
Put $N=dq-Hdz-\pi_A d\omega^A$ and
$F(H)=g_s^{-1}(N,N)$. On the small branch,
\begin{equation}
 \partial_H F=-2g_s^{-1}(N,dz)=4+O(Ez^{-p}).
\end{equation}
Here $m^{-1}(dq,dz)=-2$, the flat angular covectors
are orthogonal to $dz$, and
$|\pi|/z+|H|=O(Ez^{-p})$.
Thus $|\partial_H F|\ge2$ after the fixed smallness
choice. Implicit differentiation gives
\begin{equation}
 H_{\pi_A}
    =\frac{2g_s^{-1}(N,d\omega^A)}{\partial_H F}.
\end{equation}
Each physical angular covector contributes $z^{-1}$.
Differentiating once more in $\pi$ gives
$H_{\pi\pi}=O(z^{-2})$ on the branch.
A $q$ derivative at fixed $\pi$ uses the slow
coefficient derivative and the radial derivative
of the angular covectors, giving
$H_{\pi q}=O(Ez^{-2-p})$ when
$|\pi|\lesssim Ez^{1-p}$.
The differentiated formulas have the same bounded
denominator, which supplies the retained scaled
root bounds used below.
We detail the finite-order bounds used for the face
and its later calibration. For $R(z_0,w,\omega)=w$,
$R_z=H(z,R,\omega,d_\omega R)$, we have
\begin{equation}
 \begin{split}
 R-w&=O(E z^{1-p}),\qquad R_z=O(E z^{-p}),\\
 R_w-1&=O(E W^{-p}),\qquad R_{wz}=O(E z^{-1-p}).
 \end{split}
\end{equation}
These estimates include $m_{\rm f}+3$ derivatives in
$z\partial_z$, the angular variables and $W\partial_w$
on each tail, with unscaled label derivatives near zero.
We always use a smooth equivalent of $W$ at zero.

Here are details in an angular chart. Denote the
characteristics by $(\omega,X,P)$, initially
$(\omega_0,w,0)$. Their equations are
\begin{equation}
 \dot\omega=-H_P,\qquad \dot X=H-P\cdot H_P,\qquad
 \dot P=H_\omega+H_qP ,
\end{equation}
where the dot is $d/dz$ and the root is evaluated at
$(z,X,\omega,P)$. In the range $|P|\le C E z^{1-p}$
the part of $H$ coming from the flat inverse is quadratic
in $P/z$, and its remainder is $O(E z^{-p})$ in the
slow variables $q/z,\omega,P/z,\log z$. Thus
$|H_P|+|H_q|\lesssim E z^{-1-p}$,
$|H_{PP}|\lesssim z^{-2}$. The system gives
$|X-w|+|P|\lesssim E z^{1-p}$ and angular displacement
$O(E W^{-p})$, since the solution is flat until
$z\ge cW$ for large $W$. The estimate for $P$ follows
first by continuity, absorbing its quadratic term using
smallness. The angular chart can be chosen from a fixed
finite family with a smaller inner cover.

For completeness let $L$ be the size of a differentiated
angular displacement and $M$ the sum of the corresponding
sizes for $X-w,P$. Differentiate in $\omega_0$ and the
scaled label. Supposing the same bounds at lower orders,
the product rule gives, for the derivatives of these
arrays in $z$, the respective majorants
\begin{equation}
 C_j E z^{-1-p}(1+L)+C_j z^{-2} M,\qquad
 C_j E z^{-p}(1+L)+C_j E z^{-1-p} M .
\end{equation}
Indeed a derivative on the free label $w$ costs $O(W)$
against a $q$ derivative of the root, and $W\lesssim z$
where the equations are active. A derivative on $P/z$
at lower order costs $O(E z^{-p})$. In the equation
for $X$ the $P$ derivative of $H-P\cdot H_P$ is
$-P\cdot H_{PP}$. These facts give the stated bounds
also at first order, with the identity angular derivative
included in the constant term. Integration of the second
bound gives $M\lesssim_j E z^{1-p}(1+\sup L)$.
Inserting it in the first gives
$L\lesssim_j E W^{-p}(1+\sup L)$, which closes by
smallness for the finite list.
At first order choose the data threshold so that the
angular differential differs from the identity by
less than $1/2$ in the fixed atlas. The angular map
is then a local diffeomorphism of $\mathbb S^2$.
It is homotopic to the initial identity through the
characteristic maps. Compactness makes it a covering,
and its degree one makes the covering one-to-one.
Thus it is a global diffeomorphism.
Differentiating its inverse identity gives the same
finite-order bounds for the inverse displacement.
The integral estimates contain constants depending
on $p$, through
$\int_{cW}^\infty z^{-1-p}\,dz=(cW)^{-p}/p$;
the smallness threshold is chosen after these constants. For any initial parameter $a$, set
$\Theta_a=\partial_aX-P\cdot\partial_a\omega$.
Direct differentiation of the characteristic system gives
\begin{equation}
             \dot\Theta_a=H_q\Theta_a .
\end{equation}
For an angular initial parameter $\Theta_a(z_0)=0$,
hence $\Theta_a=0$. Since the angular map is
invertible, its inverse defines a graph $R$ with
$d_\omega R=P$. Differentiating $R$ along a
characteristic then gives $R_z=H$.
For the label parameter $\Theta_w(z_0)=1$.
At fixed final angle the chain rule gives
$R_w=X_w-P\cdot\omega_w=\Theta_w$.
Thus
\begin{equation}
 R_w=\exp\left(\int_{z_0}^z H_q\,d\zeta\right)>0
\end{equation}
along each characteristic. This proves both the graph
equation and its transverse Jacobian identity from
the same characteristic system. With $\mathfrak T=\partial_z-H_P\cdot\nabla_\omega$
one has exactly
\begin{equation}
                \mathfrak T\log R_w=H_q .
\end{equation}
In particular
$|\log R_w|\le C_p E W^{-p}$, since initially $R_w=1$.
Reducing the data ball so that $C_pE\le\log2$ gives
$1/2\le R_w\le2$ uniformly.
The angular estimates give differentiated bounds
for $R_w$ along the flow. To take the limit at
a fixed physical angle, use
\begin{equation}
  \partial_z\log R_w
        =H_q+H_P\cdot\nabla_\omega\log R_w .
\end{equation}
The two root coefficients on the right are
$O(Ez^{-1-p})$, and the angular derivatives
of $\log R_w$ are $O(EW^{-p})$. The same product
bound holds after a retained word in the scaled
label and angle fields, using one extra angular
order on the graph. The right side is integrable
at fixed $(w,\omega)$. Thus the limit
$\lambda(w,\omega)=\lim_{z\to\infty}R_w^{-1}$
exists in those symbols and
\begin{equation}
  R_w^{-1}-\lambda=O(Ez^{-p}).
\end{equation}
In particular this is a limit at fixed angle,
as used in the longitudinal primitive.
The equations give the logarithmic $z$
derivatives by induction, including
$R_{wz}=O(Ez^{-1-p})$.
Since $R_w$ stays bounded below, the inverse
label is differentiable and
$Q_{s,q}=1/R_w$, $Q_{s,z}=-R_z/R_w$
at the corresponding points. In Cartesian components,
\begin{equation}
 N=R_w\,dw=dq-R_z\,dz-R_A\,d\omega^A,\qquad
 |N-dq|\lesssim Ez^{-p},\qquad |N_w|\lesssim E/z .
\end{equation}
The angular part of the last bound uses
$R_{Aw}=O(EW^{-p})$ and $|d\omega^A|\lesssim z^{-1}$
in the gap. These bounds hold throughout the
physical matching collars.

For the energy foliation, in the uncut chart
$\tau=(z+w)/2$ satisfies $d\tau-dt=\tfrac12(dw-dq)$.
The identity for $N$ and the bound on $R_w$ show
that this difference is $O(E)$ in Cartesian norm.
If the label is interpolated to $q$ by a cutoff in
$q/z^\beta$, the new derivative term is the product
of $w-q=O(Ez^\beta)$ and the differential of the
cutoff, bounded by $Cz^{-\beta}$ in Cartesian norm.
Thus the same $O(E)$ bound holds for the time
conormal on both collars. In the uncut chart the
Cartesian volume element transforms as
\begin{equation}
 dt\,dx=\frac12 r^2 R_w\,|dz\,dw|\,d\omega
            =r^2R_w\,d\tau\,|dw|\,d\omega .
\end{equation}
This follows from $dt\,dr=\tfrac12|dz\,dq|$ and
the triangular change from $(z,w,\omega)$ to
$(z,q,\omega)$. In particular the ratio to the
auxiliary Cartesian volume is $(r/\bar r)^2R_w$,
where $\bar r=(z-w)/2$. It is bounded above and
below since $R_w=1+O(E)$ and $r-\bar r=O(Ez^\beta)$
where both radii are comparable to $z$. In the
interpolating charts replace $R_w$ by the
partial derivative of $q$ with respect to the
interpolated label. This derivative remains
$1+O(E)$ by the same cutoff estimate.

\paragraph{The incoming and outgoing faces.}
For either fixed signed face $q_i=y_iD$ choose $E$
small relative to $\beta|y_i|$. Then
$w_i'=(q_i'-R_z)/R_w$ has the sign of $y_i$ and
magnitude comparable to $z^{-p}$. On each late tail
let $Z_i(w,\omega)$ be the inverse of $z\mapsto
w_i(z,\omega)$. Since $W\simeq Z_i^\beta$ and
$|w_i'|\simeq Z_i^{-p}$, the exact identities
\begin{equation}
 \partial_w Z_i=\frac1{w_i'(Z_i,\omega)},\qquad
 \partial_A Z_i
       =-\frac{(\partial_A w_i)(Z_i,\omega)}
                    {w_i'(Z_i,\omega)}
\end{equation}
give $|W\partial_wZ_i|+|\nabla_\omega Z_i|\lesssim Z_i$.
Differentiating $w_i(Z_i,\omega)=w$ at higher order
keeps one factor $w_i'$ multiplying the highest
derivative of $Z_i$. Every other term pairs a
derivative in $z$ of order $j$ of $w_i$ with $j$
lower derivatives of $Z_i$, and hence is $O(Z_i^\beta)$
by the scaled face symbols. Division by $w_i'$ yields
$O(Z_i)$ again. Thus composition with this inverse
transfers the face symbols to the weighted label
and angular symbols through the retained orders.
In the slow null equation the mixed
coefficient is $-2+O(E z^{-p})$ and the angular
covector in physical units is $O(E z^{-p})$.
Hence on the negative face
\begin{equation}
 R_z+a_-/4=O(E z^{-2p}).
\end{equation}
Here we used the inverse contraction proved before
constructing the graph. Multiplication by $A_q$ gives
$O(E^2 z^{-2p}D^{-p})=O(E^2 z^{-d_{\rm n}})$.
Include $O(E z^{-\delta})$ for the adjusted fit.
Finally, differentiating $F(w_-(z),\omega)=A(q_-(z),z,\omega)$
gives
\begin{equation}
 \left.\partial_q(F(Q_s,\omega)-A)\right|_{q_-}
     =\frac{\partial_z A+R_z\partial_q A}{q_-'-R_z}
                                  \bigg|_{q_-}.
\end{equation}
The denominator has a uniform lower bound
$c z^{-p}$ and its normalized inverse has bounded
scaled derivatives. In the numerator use
$\partial_z A=(a_-/4)\partial_q A$ on the face,
so the leading terms combine before estimating and
differentiating. The unadjusted numerator is
$O(E^2 z^{-d_{\rm n}})$, which gives
$O(E^2 z^{p-d_{\rm n}})$ after division. With a
slow adjustment of order $z^{-\delta}$ the extra
term is $O(E z^{p-\delta})$. Thus one can use
$d_{\rm t}<d_{\rm n}$ for the unadjusted fit and
$\min(d_{\rm t},\delta)$ for the adjusted one.
The same computation determines all components of the first
derivative mismatch on the incoming face. Write
$V=F(Q_s,\omega)-A$ and $T_-=\partial_z+q_-'\partial_q$.
The trace $V(q_-(z),z,\omega)$ vanishes identically.
Consequently, in the physical $(q,z,\omega)$ chart,
\begin{equation}
 dV|_{q_-}=V_q(dq-q_-'\,dz),\qquad
 V_{zz}+2q_-'V_{zq}+(q_-')^2V_{qq}=-q_-''V_q
 \quad\text{on }q=q_- .
\end{equation}
These are component identities for the Cartesian tensor
entries. The second follows by differentiating $T_-V=0$
along the face. Since $q_-''=O(z^{-1-p})$, the tangential
Hessian combination on the left costs $O(Ez^{-1-d})$,
where $d=d_{\rm t}$ before adjustment and
$d=\min(d_{\rm t},\delta)$ afterwards. Also
$\partial_A\partial_B V=T_-\partial_A V=0$ there
in any angular chart, as $q_-$ is independent of angle.
These identities use only the differentiated trace and
the first normal mismatch. A bound for the separate
$V_{qq}$ in the collar still requires the profile equation.
Similarly, composing the longitudinal face value
with $Z_-$ gives the unadjusted weight
$W^{(1-d_{\rm t})/\beta}$ with the same tangential
orders. This proves the lemma.
\end{proof}

\subsection{Higher accuracy on the exterior collar}

\paragraph{Successive linear solves up to the incoming face.}
\begin{lemma}[Linearized corrections up to the exterior collar]
\label{prop:advanced-einstein-approximation}
Fix $0<p<1/2$, an output order $m\ge4$ and $J\ge0$.
Let $B_{\rm e}=1+r-(t-1)$, $\beta=1-p$ and $q_J=2^Jp$.
Take sufficiently small vacuum data of order at least
$m+4J+40+2L$, where $L$ is the least nonnegative integer
with $2^{L+1}\ge m+4J+27$, in the symbol class of
exponent $p$, with lapse exponent in $[p,1]$.
There is a reference $h_J$ obtained by $J$ linearized
Einstein solves on the advanced exterior of the negative
face. It has the prescribed first Cauchy jet and
$|h_J-m|\lesssim E r^{-p}$. For $d$ Cartesian translations
and a Lorentz word $Z^I$, $d+|I|\le m$, it satisfies
\begin{equation}
 \begin{split}
 |\partial^d Z^I\operatorname{Ric}(h_J)|
     &\lesssim E^{2^{J+1}}r^{-p}B_{\rm e}^{-2-q_J-d},\\
 |\partial^d Z^I\Gamma_x(h_J)|
     &\lesssim E^{2^{J+1}}r^{-p}B_{\rm e}^{-1-q_J-d}.
 \end{split}
\end{equation}
For $d\le d_0\le m$ these bounds imply the respective
powers $r^{-2-\pA-d}$ and $r^{-1-\pA-d}$ as soon as
$\beta q_J\ge\pA+p(1+d_0)$.
The estimates hold up to an open collar of the negative
face, for the same separation from the physical cone as
in the exterior trace construction. The original decay
exponent of the data is unchanged.
\end{lemma}

\begin{proof}
Use the advanced domain
$r\ge R_0'+s+H I_p(s)$, $s=t-1$, from the preceding
exterior argument.
For the remainder of the construction write
$q_J=2^Jp$ and $m_J=2^{J+1}$. The first exponent measures
decay in $B_{\rm e}$ and the second counts powers of $E$.
Fix the advanced iteration length $J$ and choose
$2^{L+1}\ge m+4J+27$,
retaining the additional finite derivative reserve required
by the far exterior construction. Set
\begin{equation}
 h_0=e+\widetilde\chi\!\left(\frac{r}{R_{\rm b}+s}\right)(a_L-e).
\end{equation}
Choose the support of $\widetilde\chi$ inside the domain of
$a_L$, with $\widetilde\chi=1$ farther out, and increase $R'_0$
so that this equality holds on a neighborhood of the advanced
initial region. The cutoff annulus satisfies $B_{\rm e}\simeq r$.
The bound on $a_L-e$, with the differentiated cutoff bounds,
gives the same coefficient envelope and the same reduced
residual bound at stage zero. The initial agreement
argument above applies on the entire advanced initial region.

At each stage solve
\begin{equation}
 D\mathcal P[h_j]v_j=-\mathcal P(h_j),\qquad
 v_j|_{s=0}=\partial_s v_j|_{s=0}=0,\qquad
 h_{j+1}=h_j+v_j .
\end{equation}
The following estimates are on the advanced exterior,
with $r$ the spatial radius, $B_{\rm e}=1+r-s$,
$q_j=2^j p$, $m_j=2^{j+1}$, and $d$ the number of
translations:
\begin{equation}
 \begin{split}
 |\partial^d Z^I\mathcal P(h_j)|
      &\lesssim E^{m_j}r^{-1-p}B_{\rm e}^{-1-q_j-d},\\
 |\partial^d Z^I v_j|
      &\lesssim E^{m_j}r^{-p}B_{\rm e}^{-q_j-d}.
 \end{split}
\end{equation}
For a desired output order $m$ one may retain the
residual through $s_j=m+8+4(J-j)$ orders at stage $j$,
and the metric coefficient envelope through $s_j+2$.
The exterior energy at order $s_j$ uses that envelope
for the coefficients of the linearization, which
contain up to two metric derivatives. Radial evaluation
with two angular derivatives gives the correction
through $s_j-2$ orders. Forming its new residual costs
two further orders, so $s_{j+1}=s_j-4$ fits within
this reserve and the new coefficients are available
through $s_{j+1}+2$. At the final stage the eight
remaining orders cover the differentiated subsidiary
source, its energy and the Ricci estimate. For these
local exterior comparisons a sufficient data order
is $m+4J+40+2L$, obtained by using the incoming exterior
estimate with $m_{\rm f}=m+4J+8$. For that estimate
take $k=m_{\rm f}+16$ to recover $m_{\rm f}+14$
pointwise derivatives. Thus $k+3=m+4J+27$, and the
far construction uses at most $k+3+2L+12=m+4J+39+2L$
initial orders. A larger order required
by the subsequent fitting is imposed separately.
In the first line at $j=0$ the free portion
has zero flat wave part, so the residual is the inverse
deviation on its Hessian plus quadratic first jets.
The cutoff and far parts have the same bounds by
the finite annular approximation.

Starting with $d=0$ gives $d=2^{L+j+1}-2$ for $h_j$,
since the cutoff defining $h_0$ is identically one
near the advanced initial patch. The same recursion
applied to the difference equation of the Cauchy
development and $h_j$ shows that their time derivatives
agree through order $d+1$ wherever defined. This last
comparison uses only the local Cauchy equation.
In particular, choosing $2^{L+1}\ge s_0+3$ makes
all initial energy terms of the increments vanish
through the retained orders, since a gradient of a
word of length $s_j$ uses at most $s_j+1$ time derivatives.
The same is true of the final subsidiary energy through
order $s_J-1$ by the agreement of the metric derivatives
and the wave condition of the local development.

In particular the weighted initial energy is zero even
for the centered boosts. Expanding a gradient of a commuted
increment on the initial slice gives polynomial coefficients
times derivatives of total order at most $s_j+1$, all of
which vanish there. This uses the open initial patch on
which the far cutoff is constant. A cutoff of the source
at large spatial radius preserves the same vanishing.

Here are the changes in the exterior energy calculation
for the linearized solve. Keep the principal tensor
$h_j^{-1}$ and the observation domains constructed
with a speed allowance $\upsilon$ larger than the
coordinate speed excess of all the iterates.
The accumulated corrections are within the coefficient
envelope $E r^{-p}B_{\rm e}^{-d}$, so for a finite
list the same choice $\upsilon<H/2$ is available by
decreasing $E$. The first and zeroth order terms of
the linearization contain, respectively, a first
derivative and a second derivative or two first
derivatives of $h_j$. The latter terms use the
radial Hardy estimate for the value of $v_j$.
More explicitly, after commuting $d$ translations and
a Lorentz word $Z^I$, $d+|I|\le s_j$, collect the terms
according to the number $a=0,1,2$ of explicit derivatives
on the correction. If $d'$ translations and a word $Z^{I'}$
remain on it, the coefficient of
$\partial^{a+d'}Z^{I'}v_j$ is bounded by
\begin{equation}
 CE r^{-p} B_c^{-(d-d'+2-a)} .
\end{equation}
For $a=0$ this follows by differentiating the inverse
against the background Hessian or the quadratic form
against two background gradients. For $a=1$ the
linearized quadratic form supplies a background gradient.
For $a=2$ commute only the deviation from the flat operator.
A bracket with a Lorentz field replaces a translation by
a translation and consumes one field. Thus after retaining
the principal part on the left, $d'+|I'|\le s_j-1$
in this last case. In all three cases the coefficient uses
at most $s_j+2$ derivatives of $h_j$.
The energy or the radial Hardy inequality supplies
$B_c^{\nu+d'+a-1}$ on the correction. Relative to the
source weight $B_c^{\nu+d}$ the remaining power is
\begin{equation}
 (\nu+d)-(d-d'+2-a)-(\nu+d'+a-1)=-1.
\end{equation}
The coefficient errors therefore cost at most
$CE(s+q_c)^{-p}(1+q_c)^{-1}$ times the energy norm.
For $1/2<\nu<1/2+p$ the residual norm has the factor
$(1+q_c)^{\nu-1/2-q_j}$, since $q_j\ge p$.
The same time integration and radial
evaluation give precisely the second bound. The
linear Cauchy solves can be made on finite slabs
by extension across the moving inner spheres, then
restricted by finite propagation. To justify the
radial Hardy inequality one can first truncate
the initial data for each linear solve and the
source at large radius, with a cutoff at the scale
of that radius. The solutions then have bounded
support on a fixed time slab. The weighted input
bounds are uniform under the truncation, using the
radial-symbol bounds on the cutoff. The signed
identity gives the same estimate on every interior
observation domain. On a given bounded set the
solutions stabilize as the truncation radius
increases by finite propagation. This gives
the untruncated estimates by exhaustion, with
constants independent of the slab endpoint.

For the next residual, Taylor's formula leaves terms
with at least two factors from $v_j$. The largest
products are $v_j\partial^2v_j$ and
$(\partial v_j)^2$, of size
$E^{2m_j}r^{-2p}B_{\rm e}^{-2-2q_j}$.
The products with a differentiated background
coefficient have at least the same decay by the
coefficient envelope. Since
$r^{1-p}\lesssim B_{\rm e}$ in the advanced exterior,
this is bounded by
$CE^{2m_j}r^{-1-p}B_{\rm e}^{-1-2q_j}$.
The product rule adds $B_{\rm e}^{-1}$ per translation,
and does not change the powers for centered Lorentz
fields. This proves the claimed induction. The same pointwise estimate for $v_j$ supplies both
inputs at the next stage. Indeed,
\begin{equation}
 \underbrace{s_{j+1}+2}_{\text{metric coefficients}}
 =\underbrace{s_j-2}_{\text{pointwise correction}},
 \qquad
 \underbrace{s_{j+1}}_{\text{new residual}}=(s_j-2)-2 .
\end{equation}
The Hessian in the Taylor remainder and the Hessian
in the next linearization use the same derivatives
of $h_j+v_j$. Thus four orders per correction suffice.
At $j=J$ the argument stops with $s_J=m+8$, without
solving for another increment.

For the Ricci estimate let
$C_J=\Gamma_x(h_J)$ and use the forced subsidiary
equation obtained by the contracted Bianchi identity.
Its forcing is one covariant derivative of the
trace-reversed reduced residual. Hence through the
retained orders it is bounded by
$CE^{m_J}r^{-1-p}B_{\rm e}^{-2-q_J-d}$.
The additional connection terms in its Cartesian
component equations have coefficients
$O(E r^{-p}B_{\rm e}^{-1})$ in front of a first
derivative and $O(E r^{-p}B_{\rm e}^{-2})$ in front
of a value, with the corresponding differentiated
bounds by smooth inversion. The latter include the
curvature term. These coefficients fit the same
product and Hardy estimates as in the linear
correction equation.

Put $s=s_J$. On the unchanged initial patch the residual
of $h_J$ vanishes through time order $s-1$, since
$2^{L+J+1}-2\ge s$. Apply the initial subsidiary-equation
argument of Theorem~\ref{prop:far-reference-linearized-waves}
on this patch. The constraints give zero normal datum for
$C_J$, and the differentiated divergence of the residual
vanishes through order $s-2$. Hence
\begin{equation}
 \partial_x^\alpha\partial_t^i C_J\big|_{t=1}=0
                \qquad(|\alpha|+i\le s).
\end{equation}
This uses at most $s+1$ derivatives of $h_J$. In particular
the gradient of each commuted field of length at most $s-1$
vanishes, also when a derivative falls on a boost coefficient.
Apply the same
exterior energy inequality to its components, with
source exponent $q_J+1$ in place of $q_J$. The radial
source integral converges for the same fixed $\nu$.
This gives
\begin{equation}
 |\partial^d Z^I C_J|
     \lesssim E^{m_J}r^{-p}B_{\rm e}^{-q_J-1-d}.
\end{equation}
Using $2\operatorname{Ric}(h_J)=\nabla C_J+
(\nabla C_J)^{\rm T}-\mathcal P(h_J)$ and
$B_{\rm e}\lesssim r$ gives
\begin{equation}
 |\partial^d Z^I\operatorname{Ric}(h_J)|
     \lesssim E^{m_J}r^{-p}B_{\rm e}^{-q_J-2-d}.
\end{equation}
One extra source derivative and the derivative for
Ricci are covered by keeping a fixed additional
output reserve.

In terms of $r$ the Ricci exponent after subtracting
$2+d$ is $\beta q_J-p(1+d)$, since $B_{\rm e}\gtrsim r^\beta$.
The corresponding exponent for the wave condition is
$\beta q_J-pd$. This proves the last assertion. For the
weighted current we retain $B_{\rm e}$ in the differentiated
estimates and take
\begin{equation}
                    A_J=p+\beta 2^Jp\ge 2 .
\end{equation}
This choice suffices for the incoming profile, uniformly
in the number of mixed corrections.
Indeed $r\simeq z$ and $B_{\rm e}\gtrsim z^\beta$ on the
entire incoming segment from $q=2-z$, so that
\begin{equation}\label{eq:incoming-defect-orders}
 z B_{\rm e}|\mathscr R(h_J)|+B_{\rm e}|\Gamma_x(h_J)|
 \lesssim E^{m_J} z^{-p} B_{\rm e}^{-q_J}
 \lesssim E^{m_J} z^{-A_J}.
\end{equation}
For derivatives at fixed $q$ use the centered radial boost
and $(q-1)\partial_q$, with $|q-1|\le B_{\rm e}$.
The product rule preserves these bounds in the three
physical fields of the incoming profile lemma.
Take $m\ge m_{\rm f}+16$ for this application.

\end{proof}

The finite exterior $h_J$ obeys the hypotheses of
Lemma~\ref{lem:negative-trace-from-initial-data}.
For use at the incoming face we detail the conversion
of its estimates to scaled derivatives. On a fixed collar
of $q=y_-D$, $D=z^\beta$, one has $r\simeq z$ and
$B_{\rm e}=2-q\simeq D$. The radial boost centered
at $t=1$ satisfies
\begin{equation}
 \omega^i B_i=(z-1)\partial_z-(q-1)\partial_q .
\end{equation}
Thus $z\partial_z$ at fixed $q$ is a bounded combination
of the centered boosts and $D\partial_q$. Angular fields
at fixed $z,q$ are combinations of rotations. Their
coefficients and those of this conversion are bounded
under the same scaled differentiations. In passing to
fixed $w$, a tangential field $Y=z\partial_z,\partial_A$
acquires $(YR)\partial_q$, with $YR=O(ED)$, and
$D\partial_w=R_wD\partial_q$. Consequently an iterated
scaled derivative of order $i$ expands into terms
$D^a\partial^a Z^I$ with bounded coefficients and
$a+|I|\le i$. This follows by the product rule since
$D\partial_q$ is a combination of weighted translations
and the brackets of Lorentz fields with translations
are translations.

In particular, writing $A_J=p+\beta q_J$, through the
retained scaled orders we have
\begin{equation}
 D|\Gamma_x(h_J)|+
 D^2\big(|\mathcal P(h_J)|+|\operatorname{Ric}(h_J)|\big)
 \lesssim E^{m_J} z^{-A_J}.
\end{equation}
For the reduced defect use its sharper bound
$r^{-1-p}B_{\rm e}^{-1-q_J}$ and $D/r\lesssim1$.
Every factor $D^a$ above is paid for by the $a$
translation weights. The comparison with the free wave
follows by summing the far modification and the finitely
many linear corrections, with a gain $z^{-1}$ for good
derivatives by the same boost identity.

\paragraph{How the precision depends on the distance to the cone.}
Keep the lapse, the working exponent $p$, the domains of
the linear solves and the metrics $h_j$ fixed. We retain
a gain in each quadratic remainder by keeping the distance
to the cone in the estimate.

\begin{lemma}[Gain at each exterior correction]
\label{lem:exterior-distance-gain}
Use the construction of Lemma~\ref{prop:advanced-einstein-approximation}
with data order $N_{\rm data}\ge m+4J+40+2L$.
Let $p\le p'\le\pG$, $p'<1$ and $\beta\le\sigma\le1$.
Assume the bound
$\mathcal I_{N_{\rm data},p'}(\gamma,k)\le\epsilon$
at the comparison exponent. The lapse retains exponent $\pG$.
In the advanced exterior restrict the observation to
$B_{\rm e}\ge c r^\sigma$ with any fixed $c>0$. Put
\begin{equation}
 \widehat q_j=2^j p'+(2^j-1)\left(1-\frac{1-p'}{\sigma}\right).
\end{equation}
At the same orders as in the construction one has
\begin{equation}
 \begin{aligned}
 |\partial^dZ^I\mathcal P(h_j)|
       &\lesssim E^{m_j}r^{-1-p'} B_{\rm e}^{-1-\widehat q_j-d},
                       &&0\le j\le J,\\
 |\partial^dZ^I v_j|
       &\lesssim E^{m_j}r^{-p'} B_{\rm e}^{-\widehat q_j-d},
                       &&0\le j<J .
 \end{aligned}
\end{equation}
\end{lemma}
\begin{proof}
At the observation $(T,r\omega)$ put $Q_c=1+q_c$.
On its past domain $B_{\rm e}\simeq B_c\ge Q_c$ and
$\varrho\lesssim T+B_c$, while $T+Q_c\simeq r$.
Consequently
\begin{equation}
 \varrho^\sigma\lesssim T^\sigma+B_c^\sigma
       \lesssim_c Q_c+B_c\lesssim B_{\rm e}.
\end{equation}
Thus the same restriction holds at all source points
with a possibly smaller constant. We prove each step
for every fixed positive $c$, so this change is harmless.

The data bound at $p'$ permits us to apply
Lemma~\ref{lem:vacuum-free-wave-bounds} and, on the support
of the far cutoff, Theorem~\ref{prop:far-reference-linearized-waves}
at $p'$ to the same initial jet. This gives the initial
residual bound. In the free
region the square of a gradient costs
$E^2r^{-2}B_{\rm e}^{-2p'}$, which fits by $B_{\rm e}\lesssim r$.
In the energy estimate keep the coefficient bounds at $p$.
The source norm at elapsed time $s$ is at most
\begin{equation}
 CE^{m_j}(s+Q_c)^{-p'}Q_c^{\nu-1/2-\widehat q_j},
 \qquad 1/2<\nu<1/2+p .
\end{equation}
Indeed $\widehat q_j\ge p$. The initial energies vanish
as before. Integration in time costs at most
$(T+Q_c)^{1-p'}/(1-p')$, and the radial evaluation costs
$r^{-1}Q_c^{1/2-\nu-d}$. This proves the correction estimate.
The differentiated quadratic remainder costs
$CE^{2m_j}r^{-2p'}B_{\rm e}^{-2-2\widehat q_j-d}$.
Using
\begin{equation}
 \frac{r^{1-p'}}{B_{\rm e}}
       \lesssim_c B_{\rm e}^{-1+(1-p')/\sigma}
\end{equation}
gives precisely $\widehat q_{j+1}=2\widehat q_j+1-(1-p')/\sigma$.
This proves the induction. In particular summation of the
increments and the far modification gives
$|\partial^dZ^I(h_J-e)|\lesssim E^2r^{-p'}B_{\rm e}^{-p'-d}$.
\end{proof}

\subsection{Coordinates adapted to the cone}

\paragraph{Variation of the null graphs.}
The preceding construction also supplies the comparison
used in the density calibration. Let the inverse adjustment
be $k\partial_t\otimes\partial_t$ with size $E z^{-\delta}$
in slow symbols, $2p<\delta<1$, using the common slow
extension. Connect the two slow inverses by the straight
segment with parameter $\xi$. Write $U=\partial_\xi R$
at fixed $(z,w,\omega)$ and $H_\xi$ for the partial
derivative at fixed graph arguments. Then
\begin{equation}
 \mathfrak T U=H_q U+H_\xi,\qquad U(z_0)=0,\qquad
                 H_\xi=O(E z^{-\delta}).
\end{equation}
At fixed graph arguments the inverse varies by
$k\partial_t\otimes\partial_t$.
Differentiating its null equation therefore gives
\begin{equation}
 H_\xi=-\frac{k\,N(\partial_t)^2}{\partial_H F}
       =-\frac{k(1-H)^2}{\partial_H F}.
\end{equation}
The root denominator is bounded away from zero,
and $H=O(Ez^{-p})$. Thus
$|H_\xi|\le C|k|\le CEz^{-\delta}$.
Differentiating this explicit quotient in the
retained slow variables gives the same bound at
the required orders, using the corresponding
derivatives of $k$ and the root coefficients.
This identifies the forcing in the linear
variation equation before estimating its solution.
Along an angular characteristic the coefficient
satisfies $|H_q|\le CEz^{-1-p}$. Its integrating
factor is bounded by $\exp(CEz_0^{-p}/p)$, hence
\begin{equation}
 |U(z)|\le CE\exp(CEz_0^{-p}/p)
             \frac{z^{1-\delta}-z_0^{1-\delta}}{1-\delta}.
\end{equation}
This gives $U=O(Ez^{1-\delta})$ for each fixed
$\delta<1$. To obtain the differentiated comparison,
commute angular derivatives and weighted label
derivatives $W\partial_w$ with this linear transport
equation. The graph symbol bounds control the
coefficient derivatives. After the lower orders
have been estimated, the order $m$ array along the
flow satisfies
\begin{equation}
 \frac{d}{dz}|U_m|
       \le C_m E z^{-1-p}|U_m|+C_{m,p,\delta}E z^{-\delta}.
\end{equation}
The term from differentiating the angular velocity
has its derivative on $U$ at the same order and
coefficient $O_m(Ez^{-1-p})$.
At first weighted label order, the relevant chain
rule is
\begin{equation}
 W\partial_w H_P
   =W H_{Pq}R_w+W H_{PP}\nabla_\omega R_w .
\end{equation}
The graph and root bounds give
$R_w=O(1)$,
$H_{Pq}=O(Ez^{-2-p})$,
$H_{PP}=O(z^{-2})$ and
$\nabla_\omega R_w=O(EW^{-p})$.
Since $W\le Cz$,
\begin{equation}
 |W\partial_w H_P|
 \le CE\big(Wz^{-2-p}+z^{-2}W^{1-p}\big)
 \le CEz^{-1-p}.
\end{equation}
Angular differentiation uses the corresponding
slow graph bounds and gives the same integrable
coefficient. The retained scaled root and graph
bounds preserve these estimates at higher orders.
Thus replacement of a label derivative by an angular
derivative in the commuted transport system has the
required coefficient.
All other terms use lower derivatives of $U$.
The retained graph and adjustment reserves provide
the coefficient derivatives in this induction.
The same integrating factor proves the bound at
each of the finitely many orders. Scaled $z$
derivatives follow from the transport equation. In particular $U_z=O(E z^{-\delta})$.
Differentiating the Jacobian equation yields
\begin{equation}
 \mathfrak T(\partial_\xi\log R_w)
  =\dot H_q+\dot H_P\cdot\nabla_\omega\log R_w ,
 \quad
 \dot H_i=H_{i\xi}+H_{iq}U+H_{iP}\cdot\nabla_\omega U ,
                   \qquad i=q,P .
\end{equation}
The right side has the required integrable bound.
The partial coefficient variations satisfy
$H_{q\xi}=O(Ez^{-1-\delta})$ and
$H_{P\xi}=O(Ez^{-1-\delta})$ by the explicit root
variation formula. The root bounds give
\begin{equation}
 \begin{split}
 H_{qq}U+H_{qP}\cdot\nabla_\omega U
                          &=O(E^2z^{-1-p-\delta}),\\
 H_{Pq}U+H_{PP}\nabla_\omega U
                          &=O(Ez^{-1-\delta}).
 \end{split}
\end{equation}
Here $U,\nabla_\omega U=O(Ez^{1-\delta})$.
Also $\nabla_\omega\log R_w=O(EW^{-p})$ is bounded.
Consequently the full forcing is
$O(Ez^{-1-\delta})$, through the retained orders.
Along a characteristic starting in the flat region,
the first-order estimate is
\begin{equation}
 |\partial_\xi\log R_w|
       \le CE\int_{cW}^\infty \zeta^{-1-\delta}\,d\zeta
       \le C_\delta E W^{-\delta},
\end{equation}
with a fixed positive lower limit in place of $cW$
for bounded labels. For an output order $m$, the forcing contains
$\nabla_\omega U$, so retain $U$ through order $m+1$.
The coefficient comparison uses the unvaried graph
through order $m+2$. These orders are below the
$m_{\rm f}+3$ graph reserve when $m=m_{\rm f}$;
the slow adjustment is evaluated at these higher
orders in the calibration reserve.
Commuting a weighted label or angular word with
$\mathfrak T$ leaves first derivatives of shorter
words of $\partial_\xi\log R_w$, with the integrable
coefficient bounds proved above.
At order $m$ these are entries of the same finite
array. The differentiated forcing is
$O_m(Ez^{-1-\delta})$ by the already estimated
order $m+1$ array of $U$. Gronwall along the
angular flow therefore gives
$O_m(EW^{-\delta})$ for the jacobian variation.
This accounts explicitly for the extra derivative
in the forcing before applying the finite calibration. Integrate from the
flat part of the graph and then in $\xi$. Through
$m_{\rm f}$ orders this gives
\begin{equation}
 |\Delta R|+|\nabla_\omega\Delta R|\lesssim E z^{1-\delta},
 \qquad |\Delta R_z|+|\Delta N|\lesssim E z^{-\delta},
 \qquad |\Delta R_w|+|\Delta\lambda|\lesssim E W^{-\delta},
\end{equation}
where $\lambda=\lim R_w^{-1}$. These comparisons
are at the same numerical label. For the differentiated
normal used in the response of the moment, it is useful
to differentiate its Cartesian expression directly:
\begin{equation}
  \dot N=-U_z\,dz-U_A\,d\omega^A-R_A\,\dot{d\omega^A},\qquad
  \partial_w\dot N
    =-\partial_w U_z\,dz-\partial_A U_w\,d\omega^A
                                      -U_A\,\partial_w d\omega^A-\partial_w(R_A\,\dot{d\omega^A}) .
\end{equation}
In this expression $dz=dt+dr$ has no label derivative
at fixed angle, and $\partial_w d\omega^A=O(z^{-2})$
in Cartesian components. The weighted label estimate
for $U_z$ gives $|\partial_w U_z|\lesssim E z^{-\delta}/W$.
Also $U_w=R_w\partial_\xi\log R_w$, so
$z^{-1}|\nabla_\omega U_w|\lesssim Ez^{-1}W^{-\delta}$.
This fits the same bound since $W\lesssim z$ and
$\delta<1$. The term $U_A\,\partial_w d\omega^A$ is
$O(Ez^{-1-\delta})$. For the last product use
$\dot{d\omega^A}=O(Ez^{-1-\delta})$ by
$\dot r=-U/2$ and $d\omega^A=r^{-1}$ times an angular
covector. Its $w$ derivative costs
$O(Ez^{-2-\delta}+Ez^{-2}W^{-\delta})$.
With $R_A=O(Ez^{1-p})$ and
$R_{Aw}=O(EW^{-p})$, the product fits
$O(Ez^{-\delta}/W)$ as well.
Integrating in $\xi$ therefore gives
\begin{equation}
 |\partial_w\Delta N|\lesssim E z^{-\delta}/W
\end{equation}
through the retained symbols, with one additional
weighted label derivative of $U_z$. The analogous
derivatives of the background factors use the graph
reserve already retained. The value comparison of $N$
at fixed physical $q$ then follows by
$N_w=O(E z^{-1})$ and $|\Delta Q_s|\lesssim E z^{1-\delta}$.

\paragraph{Comparison at fixed physical coordinates.}
The conversion follows from an exact inverse identity.
Writing $q=R_\xi(z,w,\omega)$ and
$w=Q_\xi(z,q,\omega)$, differentiation at fixed
physical $(z,q,\omega)$ gives
\begin{equation}
  \partial_\xi Q_\xi=-U/R_w,\qquad
  \partial_q=R_w^{-1}\partial_w .
\end{equation}
For a family of Cartesian component functions $B_\xi$,
with pullback $\widetilde B_\xi(z,w,\omega)
=B_\xi(z,R_\xi(z,w,\omega),\omega)$, one has
\begin{equation}
 (\partial_\xi B_\xi)|_{q}
   =\partial_\xi\widetilde B_\xi
                  -(U/R_w)\partial_w\widetilde B_\xi .
\end{equation}
For the normal, the extra term has size
$CE^2z^{-\delta}$ by $N_w=O(E/z)$.
For a metric first jet with the stated label symbol
bound, the same chain rule supplies the argument
variation used in the response estimates.
All these formulas keep the original Cartesian
tensor components. Differentiated comparisons use
the retained inverse-Jacobian bounds.

The convergence of the inverse Jacobian also has a
differentiated parameter estimate. Set $V=\partial_\xi\log
R_w$. Integrating its transport equation from
$\max(z_0,cW)$ gives $|V|+|\nabla_\omega V|\lesssim
E W^{-\delta}$. At fixed $(w,\omega)$ the difference
between $\mathfrak T V$ and $\partial_z V$ is
$H_P\cdot\nabla_\omega V$, bounded by
$CE^2 z^{-1-p} W^{-\delta}$. Thus one can integrate
$\partial_z V$ to infinity at fixed angular coordinate,
giving
\begin{equation}
 |V(z,w,\omega)-V(\infty,w,\omega)|
       \lesssim E z^{-\delta}+E^2 z^{-p}W^{-\delta}.
\end{equation}
For a limit estimate through order $m$, retain
$V$ through $m+1$ angular and weighted label orders.
This uses $U$ through $m+2$ and the unvaried graph
through $m+3$, within the stated reserve.
At fixed angle the differentiated equation gives,
for each such output word $\mathcal Z^J$,
\begin{equation}
 |\partial_z\mathcal Z^J V|
 \le C_J\big(Ez^{-1-\delta}
                 +E^2z^{-1-p}W^{-\delta}\big),
 \qquad |J|\le m .
\end{equation}
The right side is integrable uniformly along the
parameter segment and uniformly on compact label
intervals. Its two integrals are bounded by
$C_{J,\delta}Ez^{-\delta}$ and
$C_{J,p}E^2z^{-p}W^{-\delta}$, respectively.
This supplies both the differentiated tail bound
and the uniform convergence needed to commute the
parameter derivative with the limiting operation.
Since $\partial_\xi R_w^{-1}=-R_w^{-1}V$ and
$R_w^{-1}-\lambda=O(E z^{-p})$, it follows that
\begin{equation}
 |\partial_\xi(R_w^{-1}-\lambda)|
       \lesssim E z^{-\delta}+E^2 z^{-p}W^{-\delta}.
\end{equation}
Uniform convergence of the parameter derivatives on
compact label intervals justifies differentiating the
limit. This estimate records the variation of the
coefficient difference used when the leading mixed
derivative is compared with the polarized square.
The second tail term must be retained in that comparison.
Its product with $|\mathcal U'|^2=O(E^2W^{-2p})$
in the raw reduced residual has size
$CE^4z^{-2-p}W^{-\delta-2p}$.
The mixed numerator source includes one factor
$r\simeq z$, so this contribution is bounded by
\begin{equation}
 CE^4z^{-1-p}W^{-\delta-2p}
                   \le CE^4 z^{-\delta-p}/W .
\end{equation}
To verify the inequality divide by $z^{-\delta}/W$.
The resulting power is
$z^{\delta-1-p}W^{1-\delta-2p}$.
If $1-\delta-2p\le0$, it is at most $z^{-p}$
because $\delta<1$ and $W\ge1$.
Otherwise use $W\lesssim z^\beta$; its $z$ exponent
is $p(\delta-4+2p)<-p$.
Thus this retained angular-drift tail has an extra
positive power even in the weak source response
$O(Ez^{-\delta}/W)$. The calculation applies in the
retained scaled symbols, with smaller strict margins
if symbol losses are present.
The first tail term $Ez^{-\delta}$ contributes
$CE^3z^{-1-\delta}W^{-2p}$ to the mixed source.
Its ratio to $z^{-\delta}/W$ is
$CE^3z^{-1}W^{1-2p}\lesssim CE^3z^{-p}$.
To vary the profile itself put $A=\mathcal U'$.
The profile comparison gives
$A=O(EW^{-p})$ and
$\dot A=O(EW^{\theta-1})$,
where $\theta=(1-\delta)/\beta$.
Multiplication by the unvaried tail
$O(Ez^{-p})$ thus contributes at most
\begin{equation}
 CE^3z^{-1-p}W^{\theta-1-p}
                     \lesssim CE^3z^{-\delta-p}/W .
\end{equation}
Indeed the ratio to $z^{-\delta}/W$ is
$z^{\delta-1-p}W^{\theta-p}$.
If $\theta-p\ge0$, using $\beta\theta=1-\delta$
bounds this ratio by $Cz^{-p-\beta p}$.
Otherwise it is at most $z^{-p}$.
Finally a variation of the bounded inverse-Jacobian
prefactors costs $O(Ez^{1-\delta}/W)$ against the
unvaried tail-square product, and is bounded by
$CE^4z^{-\delta-p}W^{-1-2p}$.
These estimates control both product-rule terms and
the varying prefactors in this part of the cancellation.
For the geometric factor use $2r/z-1=-R/z$.
Its variation at fixed label is $-U/z=O(Ez^{-\delta})$,
whose product with $A^2$ has the same source bound
as the first tail term above.
The unvaried factor is
$O(W/z+Ez^{-p})$. Its $Ez^{-p}$ part multiplying
$A\dot A$ was already bounded.
Its $W/z$ part gives
\begin{equation}
 CE^2z^{-2}W^{\theta-p}
                      \lesssim CE^2z^{-\delta-p}/W .
\end{equation}
Indeed after division by $z^{-\delta}/W$ its power
is $z^{\delta-2}W^{\theta+1-p}$; using
$\beta\theta=1-\delta$ bounds it by
$Cz^{-1+\beta^2}=Cz^{-p-\beta p}$.
Thus the geometric factor also preserves the strict
response gain in both product-rule terms.
Variations of the radial prefactor cost $O(Ez^{-\delta})$
relative to a bounded prefactor and obey the same
bounds. This controls the full displayed leading
mixed-square cancellation in the weak source response.

On each face $\partial_\xi w_i=-U/R_w$, so the variation
of its inverse radius $Z_i$ costs $O(E Z_i^{1+p-\delta})$.
For the negative profile the change of $A$ at fixed
radius costs $O(E Z_i^{1-\delta})$, and the derivative
along the face costs $O(E Z_i^{-b_*})$. Thus
\begin{equation}
            \Delta F=O_{m_{\rm f}-1}
                      (E W^{(1-\delta)/\beta})
                      \qquad(w<0\text{ on the tail}).
\end{equation}
Here one differentiates the identity for the inverse
radius before estimating the products. The retained
symbol derivatives of the parameter derivative have
the same bounds, since $z^p(q_i'-R_z)$ stays separated
from zero. The construction using a free inner reference needs
this profile comparison only on the negative tail.

\subsection{Cancellation in the quadratic terms}

\paragraph{The normal row and its right inverse.}
Put $n=dq$, $l=-dz/2$ and $N=R_w\,dw$. The right
inverse $R_n$ of the flat wave-condition row and the polarization
projection are defined by
\begin{equation}
 \overline{R_n v}=l\otimes v+v\otimes l
                      -v(n^\sharp)l\otimes l,\qquad
 \mathcal P_\omega=\mathrm{Id}-R_n\Pi_\omega .
\end{equation}
Since $l(n^\sharp)=1$, we have $\Pi_\omega R_n v=v$.
The trace-free screen of $R_n v$ vanishes.

\begin{lemma}[Quadratic cancellation for a normal jet]
\label{lem:polarized-normal-square}
Let $n=dq$ and let $H$ be a symmetric tensor with
$\Pi_\omega H=0$. Then
\begin{equation}
 \mathbb Q(m)(n\otimes H,n\otimes H)
       =-\tfrac12 n\otimes n\,|\mathscr S_\omega H|^2.
\end{equation}
If $H_1,H_2$ both obey the same row condition, the
symmetric bilinear form associated with $\mathbb Q(m)$
satisfies
\begin{equation}
 \mathbb Q(m)(n\otimes H_1,n\otimes H_2)
   =-\tfrac12 n\otimes n\,
          (\mathscr S_\omega H_1):(\mathscr S_\omega H_2).
\end{equation}
In either identity $\mathscr S_\omega$ on the output
slots gives zero.
\end{lemma}
\begin{proof}
Put $L=n^\sharp$, $\alpha=\operatorname{tr}_m H/2$,
$M=m^{-1}H$ and $H_\mu=H_{\mu\cdot}$.
The row condition gives $H(L,\cdot)=\alpha n$, hence
$ML=\alpha L$ and $nM=\alpha n$. The connection matrices are
\begin{equation}
   2\Gamma_\mu=n_\mu M+A_\mu,\qquad
   A_\mu=H_\mu^\sharp\otimes n-L\otimes H_\mu .
\end{equation}
Use $\operatorname{tr}((u\otimes a)(v\otimes b))
=a(v)b(u)$. It gives $\operatorname{tr}(MA_\mu)=0$:
the two terms are $n(MH_\mu^\sharp)$ and
$-H_\mu(ML)$ with equal magnitudes. Also
$\operatorname{tr}(A_\mu A_\nu)=2\alpha^2 n_\mu n_\nu$.
The two cross terms vanish by $n(L)=0$, and each
diagonal term uses $H_\mu(L)=\alpha n_\mu$.
For the inverse derivative part of $\mathbb Q$,
$\partial_\mu g^{ab}=-n_\mu H^{ab}$ at the given jet.
Its contraction with $\partial_a g_{b\nu}$ therefore
contributes $\alpha^2 n_\mu n_\nu$ after its minus
sign, since $H^{ab}n_a=\alpha L^b$.
The term with $\mu,\nu$ interchanged contributes
the same. Together these identities give
\begin{equation}
 \mathbb Q_{\mu\nu}(m)(n\otimes H,n\otimes H)
       =n_\mu n_\nu
           \big(\alpha^2-\tfrac12\operatorname{tr}(M^2)\big).
\end{equation}
Choose a second null vector $L'$ with $m(L,L')=1$
and an orthonormal screen $e_A$. The row condition
gives $H(L,L)=H(L,e_A)=0$ and $H(L,L')=\alpha$.
Since $\operatorname{tr}_m H=2\alpha$, the screen
trace vanishes. In the contraction $H_{ab}H^{ab}$
the terms involving $H(L',L')$ and $H(L',e_A)$
are paired with zeros, leaving
$2\alpha^2+|\mathscr S_\omega H|^2$.
This contraction is $\operatorname{tr}(M^2)$ and proves
the quadratic identity. Apply it to $H_1+H_2$ and
subtract the two diagonal identities to obtain the
bilinear one. In Cartesian components $n_i=-\omega_i$
for the spatial indices. Its two screen projections
therefore vanish, including the trace-free projection.
\end{proof}

The first jet comparison would be insufficient if the
term $z^{-2}W^{-2p}$ were still estimated absolutely.
We retain its cancellation on the entire negative half
of the gap. In the following bounds a factor $z^\varepsilon$
is allowed. Take $2p<d_{\rm f}<d_{\rm t}$ and
$\alpha=d_{\rm f}-p$. Assume the incoming and longitudinal
bounds just obtained with these slightly weakened exponents.
Before exterior matching one has for $w\le0$
\begin{equation}
 z^2|\mathscr R(g_c)|
       \lesssim_\varepsilon z^\varepsilon
          (z^{-p}W^{-p}+z^{-\alpha}).
\end{equation}
Here the aligned primitive $B$ has the normalization
$B'=\lambda|\mathcal U'|^2/4$, with $\mathcal U$ the
trace-free screen of the transverse profile.

Indeed write the fast numerator as
\begin{equation}
 f=\mathcal P_\omega F+\chi(w/D)R_n\Pi_\omega F+
                   (B\log z+J+E)N\otimes N .
\end{equation}
The symbol bounds for the scalar $C=B\log z+J+E$ give
$|C|\lesssim D^{1-2p}$, $|C_w|\lesssim W^{-2p}$,
$|C_z|\lesssim z^{-1}D^{1-2p}$ and $C_{zw}=B'/z$,
up to logarithms. In particular with
$J_0=(\mathcal P_\omega F)'+C_w n\otimes n$ the physical first jet has
the expansion
\begin{equation}
 \partial g_c=(rR_w)^{-1}n\otimes J_0
                         +O(z^{-1-p+\varepsilon}).
\end{equation}
For the cutoff the normalized error is $O(z^{-\alpha})$
since $W\simeq D$ on its support and $\alpha>p$.
Terms differentiating the direction cost $O(z^{-h})$
after normalization, and explicit angular derivatives
cost $O(z^{-1}W^{1-p}+z^{-h})$. The tilt error is
$O(z^{-p}W^{-p})$. The normalized leading jet costs
$O(W^{-p})$ up to logarithms. Polarization therefore gives
\begin{equation}
 \mathbb Q(g_c)(\partial g_c,\partial g_c)
 =-\frac{|\mathcal U'|^2}{2r^2R_w^2}\,n\otimes n
       +O(z^{-2-p+\varepsilon}W^{-p}).
\end{equation}
Here the square of the error fits because $W\lesssim z$.
In this leading flat calculation the aligned jet is
in the direction $n\otimes n$, so its screen vanishes.
The difference from the actual direction $N\otimes N$
is included in the tilt error above.

\paragraph{The normal coefficient and the divergence.}
We give the two cancellations separately. In this
calculation denote the size of the data by $\epsilon_b$,
the scalar in the numerator by $C$ and the leading
tensor jet by $J_0$ as above. Use the covectors and the right inverse just defined. Choose $\chi$ equal to one on a fixed
neighborhood of the range of $w_-/D$ and supported
away from zero on the negative side. Put
\begin{equation}
 b_0=g_s+r^{-1}(\mathcal P_\omega F+\chi R_n\Pi_\omega F),\qquad
 g_c=b_0+(C/r)N\otimes N .
\end{equation}
We work before exterior matching. Let $L=g_s^{-1}N$ and
$P_c=g_c^{-1}(dw,dw)$. Then
$L=n^\sharp+O(\epsilon_b z^{-p})$ and
$\mathcal P_\omega F(n^\sharp,n^\sharp)=0$ by the flat row.
Since $g_s^{-1}(N,N)=0$, expansion of $b_0^{-1}(N,N)$
has linear term $-(b_0-g_s)(L,L)$ and a remainder
bounded by $C_1|b_0-g_s|^2$. The exact identity
\begin{equation}
 R_w^2 P_c=\frac{b_0^{-1}(N,N)}
                    {1+(C/r)b_0^{-1}(N,N)}
\end{equation}
therefore gives
\begin{equation}
 |P_c|\lesssim \epsilon_b
 \big(z^{-1-p}W^{1-p}+z^{-2}W^{2-2p}
              +{\bf1}_{W\simeq D}z^{-d_{\rm f}}\big).
\end{equation}
Here $r^{-1}\chi R_n\Pi_\omega F$ costs
$O(\epsilon_b z^{-d_{\rm f}})$ on its support.
The denominator stays close to one since
$|C|/r\lesssim\epsilon_b^2 z^{-h}(1+\log z)$.
The density obeys the corresponding exact identity.
With $\nu=b_0^{-1}(N,N)$ and $j=C/r$, the determinant
lemma and the inverse formula give
\begin{equation}
 d_{g_c}=d_{b_0}(1+j\nu)^{1/2},\qquad
 \Phi(g_c)(N,N)=d_{b_0}\nu(1+j\nu)^{-1/2}.
\end{equation}
In particular the change of this normal density
from $\Phi(b_0)(N,N)$ is $O(|j|\,|\nu|^2)$.
The identity also controls differentiated changes:
the difference is exactly $d_{b_0}j\nu^2$ times a
smooth bounded function of $j\nu$. In the interior
where $b_0=g_s$, one has $\nu=0$, so the aligned
correction leaves the normal density zero
identically. These formulas preserve the small
normal factor in the fitted inverse and in the
upper endpoint of the calibration moment.

Write $\Phi(b)=\sqrt{|\det b|}\,b^{-1}$. In taking
the divergence subtract the slow part first. We have
\begin{equation}
 z\left|\partial(g_c-g_s)-(rR_w)^{-1}n\otimes J_0\right|
 \lesssim \epsilon_b(1+\log z)
 \big(z^{-p}W^{-p}+z^{-1}W^{1-p}+z^{-h}
               +{\bf1}_{W\simeq D}z^{p-d_{\rm f}}\big).
\end{equation}
Indeed a derivative on the normal costs $O(\epsilon_b/z)$,
the tilt costs $O(\epsilon_b z^{-p})$ and a label
derivative on the longitudinal cutoff costs $O(D^{-1})$.
The linearized divergence on the displayed jet vanishes
since $n_i(D\Phi_m J_0)^{ij}=-(\Pi_\omega J_0)^j=0$.
Replacing $D\Phi_m$ by $D\Phi_{g_c}$ on this jet costs
$O(\epsilon_b^2 z^{-p}W^{-p}(1+\log z))$ in these units.
The other coefficient difference is
$(D\Phi_{g_c}-D\Phi_{g_s})\partial g_s$, whose normalized
size is $O(\epsilon_b^2 z^{-2p})$. Together with the
slow divergence estimate this proves
\begin{equation}
 z|\partial_i\Phi(g_c)^{ij}|\lesssim
 \epsilon_b(1+\log z)(z^{-p}W^{-p}+z^{p-d_{\rm f}}).
\end{equation}
We used $W\lesssim z^{1-p}$ and $h>2p$.
Both cancellations hold under scaled differentiation
by differentiating the contracted identities. A change
of size $O(\epsilon_b z^{-d_{\rm f}})$ in the collar
symbols adds at most this size to the inverse and
$O(\epsilon_b z^{p-d_{\rm f}})$ to the normalized
divergence, with the same allowance for logarithms.

\paragraph{The principal part.}
For the principal operator the mixed derivative of the
numerator satisfies
\begin{equation}
 f_{zw}=\frac{B'}z n\otimes n+
 O\left(z^{-1+\varepsilon}
          (z^{-p}W^{-p}+z^{-\alpha})\right).
\end{equation}
In fact $N_z=O(z^{-1-p})$, $N_w=O(z^{-1})$ and
$N_{zw}=O(z^{-2})$ in Cartesian components. Thus after
multiplication by $z$ the terms with $C_z N_w$ and
$C N_{zw}$ cost $O(z^{-h})$, and the terms with
$C_w N_z$ cost $O(z^{-p}W^{-2p})$. The mixed derivative
of the cutoff costs $O(z^{-1-\alpha})$. The mixed
coefficient is $2g_c^{-1}(dw,dz)=-4/R_w+O(z^{-p})$.
The reduced defect subtracts the quadratic form, whose leading
term is negative. With $B'=\lambda|\mathcal U'|^2/4$, the
sum of the two leading contributions, including their common
tensor direction, is exactly
\begin{equation}
 \frac{|\mathcal U'|^2}{2r^2R_w^2}\,n\otimes n
 \left[(1-2r/z)+(2r/z)R_w(1/R_w-\lambda)\right].
\end{equation}
Here $1-2r/z=R/z$ and $1/R_w-\lambda=O_*(z^{-p}+W/z)$.
Since $W\lesssim z^{1-p}$, both differences cost
$O_*(z^{-p})$. After multiplication by $z^2$ the radial
prefactor is bounded in scaled derivatives, and the screen
square costs $O_*(E^2W^{-2p})$. Thus the differentiated
sum costs $O_*(E^2z^{-p}W^{-2p})$ through the available
orders. In particular an angular derivative on $n\otimes n$
retains the difference in brackets. This argument uses the
polarization identity at each angle before differentiating:
angular derivatives of a polarized tensor need not themselves
satisfy its row condition at that angle. The error in replacing
the mixed coefficient by $-4/R_w$ obeys the same bound.

We next compute the coefficient of $f_w$ in the
equation for $f/r$. This term would have the same radial
order as the square if the two parts of the product rule
were estimated separately. For $x^a=(z,w,\omega^A)$ put
\begin{equation}
 a^{ab}=g_c^{-1}(dx^a,dx^b),\qquad
 b^a=L_{g_c}x^a-\frac2r g_c^{-1}(dr,dx^a).
\end{equation}
The Cartesian chain rule gives, componentwise,
\begin{equation}
 rL_{g_c}(f/r)=a^{ab}f_{ab}+b^a f_a
                         +rL_{g_c}(r^{-1})f .
\end{equation}
In the same formula let $b^q$ denote the drift of $q$.
For the flat inverse both radial drifts vanish since
$\Box_m q=-2/r$, $\Box_m z=2/r$ and
$m^{-1}(dr,dq)=-1$, $m^{-1}(dr,dz)=1$.
Thus $b^q,b^z=O(E z^{-1-p})$, while
$b^A=O(z^{-2})$. Applying the drift operator to
$q=R(z,w,\omega)$ yields the exact identity
\begin{equation}
 R_w b^w=b^q-R_z b^z-R_A b^A-a^{ab}R_{ab}.
\end{equation}
In particular the potentially large second label
derivative occurs with $a^{ww}=P_c$. We obtain
\begin{equation}
 b^w+\frac{R_{ww}}{R_w}P_c=O(E z^{-1-p}).
\end{equation}
Indeed $R_A,R_{AB}=O(E z^{1-p})$,
$R_{zA}=O(E z^{-p})$, and $R_{zz},R_{zw}=O(E z^{-1-p})$.
The remaining mixed term uses $R_{wA}=O(E W^{-p})$
and $a^{wA}=O(E z^{-1-p})$, the latter following from
$R_w\,dw=dq-R_z\,dz-R_A\,d\omega^A$ and flat angular
orthogonality. These bounds persist under scaled
differentiation of the displayed difference.
Consequently the two label terms combine as
\begin{equation}
 P_c f_{ww}+b^w f_w
 =P_c\left(f_{ww}-\frac{R_{ww}}{R_w}f_w\right)
                   +O(E z^{-1-p})f_w .
\end{equation}
After multiplication by $z^2/r$, the last summand and
the angular-label term cost $O(z^{-p}W^{-p})$ up to
the allowed losses. The two good slots and the remaining
drifts cost $O(z^{-1}W^{1-p}+z^{-h})$, using also
$rL_{g_c}(r^{-1})=O(E z^{-2-p})$ from
$\Box_m(r^{-1})=0$ away from the axis.
The fitted slow part costs $O(z^{-2p})$ in the
$z^2$ normalization.
For the pure label and associated
drift terms the bound is
\begin{equation}
 C z |P_c| W^{-1-p}
 \lesssim z^{-p}W^{-2p}+z^{-1}W^{1-3p}
                +\mathbf1_{W\simeq D}z^{-\alpha}W^{-p}.
\end{equation}
Use the polarized coefficient bound with $d_{\rm f}$ in
the last slot. The aligned incoming term with $E$ satisfies
the earlier $O(z^{-h})$ estimate by rank-one inversion.
For the comparison with the target source one has
$z^{-1}W^{1-p}=(W/z)W^{-p}\lesssim z^{-p}W^{-p}$
and $z^{-1}W^{1-3p}\le (W/z)W^{-p}$.
Also $z^{-2p}\le z^{-p}W^{-p}$ and $h>\alpha$.
This leaves the sole collar power $z^{-\alpha}$.
For the differentiated estimate use the
same identities in scaled symbols, taking derivatives
after subtraction of the leading mixed and quadratic
terms. Each occurrence of $\lambda-1/R_w$ and
$2r/z-1$ then retains the factor $O(z^{-p})$.

On the negative collar $z^{-p}W^{-p}\lesssim z^{-b_*}$.
Multiplication of the reduced residual by $zD$ thus costs
$O(z^{-d_{\rm f}+\varepsilon})$, as does the scaled first
jump. In the moment identity the outer endpoint
costs $O(z^{-d_{\rm f}+\varepsilon})$, the interior
integral $O(z^{-p-b_*+\varepsilon})$ and the slow
integral $O(z^{-3p})$. Start calibration between
$d_{\rm f}$ and $d_{\rm t}$.
The change in the fitted incoming comparison costs
$O(z^{-s})$ for an adjustment of exponent $s>d_{\rm f}$.
The root comparison still has error $O(z^{-2p})$ since
$s>2p$, and the change in the normalized slow gauge is
$O(z^{-s})$. Thus the finite calibration preserves the
estimates with this reserve. Its response calculation
uses the comparison of the aligned primitives even when
$s>h$. This last point is essential here.

\subsection{Matching to the free metric inside the cone}

\paragraph{The matching construction.}
We take $e=g_b^\sharp$ throughout the inner region.
Only the negative trace of the optical profile will be
prescribed. This choice is possible because the weighted
estimate tolerates the ordinary reduced error of the
free wave all the way down to $q\simeq z^{1-p}$.

We specify the construction for $0<p<1/2$. Use the
slow metric and graph of Lemma~\ref{lem:negative-trace-from-initial-data}
and their adjusted versions. Write $D=z^\beta$, $W=1+|w|$,
$b_*=p+\beta p$, $h=p+2\beta p$ and let $E=\epsilon_b$.
On a fixed negative tail take $F$ from that lemma.
Multiply by a smooth cutoff to extend it by zero to
$w\ge-1$. The transition is contained in a common
interval of definition of all the tail inverses, chosen
before shrinking the data ball. Put
\begin{equation}
 \begin{split}
 \mathcal U&=\mathscr S_\omega\mathcal P_\omega F,\qquad
 B_0(w)=\int_0^w\lambda(v)|\mathcal U'(v)|^2\,dv/4,\\
 E_0'(z)&=-B_0(w_-(z))/z,\qquad
 J_0(w_-(z))=-B_0(w_-(z))\log z-E_0(z).
 \end{split}
\end{equation}
Here $\mathcal P_\omega$ is the flat polarization projection, $\lambda$
the limiting inverse Jacobian. Use a fixed initial switch
for $E_0'$ and zero initial value. Define $J_0$ by the
displayed identity on the late negative tail and extend
it by a fixed cutoff to zero near and above zero.
For $C=B_0\log z+J_0+E_0$ these choices give the
following identities on the late negative tail, with
$Z_-=Z_-(w,\omega)$ and angles suppressed:
\begin{equation}
 \begin{split}
 C(z,w)&=\int_{Z_-}^z
     \big(B_0(w)-B_0(w_-(\xi))\big)\,\frac{d\xi}{\xi},\\
 C_w(z,w)&=B_0'(w)\log(z/Z_-),\\
 zC_z(z,w)&=B_0(w)-B_0(w_-(z)).
 \end{split}
\end{equation}
At the moving lower limit the two arguments of $B_0$
coincide. Hence the first angular derivative of $C$ has
no endpoint term, although the angular derivative of the
integrand at fixed $\xi,w$ need not vanish there.
Thus $C$ and its full first derivative vanish on the
face, whereas $C_{zw}=B_0'/z$ supplies the quadratic
correction immediately inside it.
For higher derivatives we set
$\log\xi=(1-\sigma)\log Z_-+\sigma\log z$ and
differentiate on the fixed interval $0\le\sigma\le1$,
retaining all derivatives of $Z_-$, including those
in the factor $\log(z/Z_-)$ from $d\xi/\xi$.
On the collar below $Z_-\simeq z$, so $\xi^\beta\simeq D$
throughout the integration interval.

The order of vanishing can be retained after differentiating
along the moving face. Use the signed coordinate
$s=(w-w_-(z,\omega))/D$ on a collar where $|w|\simeq D$.
Taylor's formula at fixed $z,\omega$ gives
\begin{equation}
 C(z,w_-+Ds)=D^2s^2\int_0^1(1-\theta)
           C_{ww}(z,w_-+\theta Ds)\,d\theta .
\end{equation}
Here $C_{ww}=B_0''\log(z/Z_-)-B_0'\partial_w\log Z_-$.
Throughout the integration segment $Z_-\simeq z$, so
the inverse face and trace estimates below give
$C_{ww}=O_*(E^2D^{-1-2p})$ without a logarithmic loss.
At fixed $s$ each scaled $z$ or angular derivative of
$w_-+\theta Ds$ costs $O(D)$ and is paired with a label
derivative costing $D^{-1}$. Hence in face coordinates
$C=s^2 O_*(E^2D^{1-2p})$. This factorization through
$m$ derivatives of the bounded factor requires estimates
of $C_{ww}$ through order $m$. In particular the contribution
$C/r$ is $s^2 O_*(E^2 z^{-h})$ there, and one scaled
transverse derivative retains a factor $s$. Two such
derivatives can use both factors. This accounts explicitly
for the normal second derivative at the face.

More precisely put $\ell=w-w_-(z,\omega)$. On the face,
the Cartesian Hessian is the rank-one tensor
\begin{equation}
 \left.\partial^2(C/r)\right|_{\ell=0}
 =-\frac{B_0'(w_-)}{rz\,\partial_z w_-}\,d\ell\otimes d\ell .
\end{equation}
Indeed $C_{ww}|_{\ell=0}=-B_0'(w_-)/(z\partial_z w_-)$
by inverse differentiation at fixed angle. The vanishing
first derivative eliminates all second derivatives of the
coordinate map as well as derivatives of $1/r$.
For any bounded principal tensor $a$ on this face satisfying
$|a(dw,dw)|\lesssim D/z$ in the normalized coframe,
$|a(d\ell,d\ell)|\lesssim D/z$: here
$\partial_z w_-=O(D/z)$ and $\partial_A w_-=O(D)$.
Since $|z\partial_z w_-|\simeq D$ and
$|B_0'(w_-)|\lesssim E^2 D^{-2p}$, it follows that
\begin{equation}
 z^2\big|a:\partial^2(C/r)\big|_{\ell=0}
 \lesssim E^2 D^{-2p}.
\end{equation}
Tangential face derivatives satisfy the same bound to the
orders for which the coefficient and trace bounds hold.
This estimate uses the interior one-sided Hessian at the
face and concerns the aligned numerator alone.

The same power holds on the full incoming collar for the
cutoff aligned term. Indeed let $V=\chi\,C/r$, with $\chi$
bounded in collar symbols (a bounded tensor polarization
can also be included componentwise). There $V$ and its
scaled derivatives cost $M=E^2D^{1-2p}/z$ by the integral
formula above. For $P_a=a^{ij}\partial_{ij}$ assume the
collar bounds on the principal tensor just used and the
chart drift bounds $|P_a w|+|P_a z|+z|P_a\omega|\lesssim z^{-1}$.
In chart coordinates the $ww$ term costs
$(D/z)M/D^2$, the mixed label terms cost $M/(zD)$,
and all second derivatives in good slots cost $M/z^2$.
The largest first order term is $(P_aw)V_w$, again of
size $M/(zD)$. Thus throughout the collar
\begin{equation}
 z^2|P_a V|\lesssim (z/D)M=E^2D^{-2p}.
\end{equation}
This includes derivatives falling on the cutoff. The same
count after $m$ scaled differentiations uses the symbol
bounds for the coefficients and drifts through $m$ and
for the undivided profile through $m+2$. In particular
this collar estimate uses no division by the distance to
the face.

To estimate these formulas, write the face numerator
as $A_-(z,\omega)=A(q_-(z),z,\omega)$. Then
\begin{equation}
 F_w=\left(\frac{\partial_z A_-}{\partial_z w_-}\right)\circ Z_-,
 \qquad
 \nabla_\omega F=(\nabla_\omega A_-)\circ Z_-
             -F_w(\nabla_\omega w_-)\circ Z_- .
\end{equation}
In each quotient the angular variable is held fixed.
The face bounds give $z\partial_z A_-=O(E D^{1-p})$
and $|z\partial_z w_-|\simeq D$. The derivative count for this composition follows from two
identities. Write $L=z\partial_z$ on the face. Pulling back
$w\partial_w$ and an angular derivative at fixed $w$ by
$w=w_-(z,\omega)$ gives, respectively,
\begin{equation}
 \frac{w_-}{Lw_-}L,\qquad
 \partial_A-\frac{\partial_A w_-}{Lw_-}L .
\end{equation}
Both ratios are bounded in face derivatives through order
$m-1$ if the face symbols are bounded through $m$, since
$|Lw_-|\simeq D$ and $|w_-|\simeq D$. The quotient
$LA_-/Lw_-$ has weight $ED^{-p}$ through order $m-1$
by the product rule for the reciprocal. Applying any word
of length at most $m-1$ in the two displayed operators
preserves this weight. Upon composition with $Z_-$ one has
$D\simeq W$, so $F_w=O_{m-1}(EW^{-p})$, including mixed
label and angular derivatives. For a smooth variation of the adjustment, differentiate
$F(w_-(z,\omega),\omega)=A_-(z,\omega)$ at fixed $z$.
With dots on $F$ taken at fixed numerical label this gives
\begin{equation}
 \dot F\circ w_-=\dot A_--(F_w\circ w_-)\dot w_- ,
 \qquad
 \dot F_w\circ w_-=
 \frac{L\dot A_--(F_w\circ w_-)L\dot w_-}{Lw_-}
       -(F_{ww}\circ w_-)\dot w_- .
\end{equation}
In the second formula the last term comes from evaluating
the unvaried derivative on the moving face. Suppose the
face bounds above hold through $m\ge2$ derivatives and
$\dot w_-=O_{m-1}(Ez^{1-\delta})$. Then
\begin{equation}
 \dot F_w\circ w_- -\frac{L\dot A_-}{Lw_-}
   =O_{m-2}\big(E^2 D^{-p}z^{p-\delta}\big).
\end{equation}
Indeed $F_{ww}=O_{m-2}(ED^{-1-p})$ and
$z^{1-\delta}/D=z^{p-\delta}$. Pullback by the inverse
face preserves this bound with $z=Z_-(w,\omega)$.
Thus the motion of the inverse contributes an explicitly
weighted quadratic error in addition to the variation
of the physical trace. The fixed extension costs
only a constant on bounded labels. In particular
$B_0'=O(E^2W^{-2p})$ and $B_0=O(E^2W^{1-2p})$,
since $2p<1$. The last bound holds also with the
scaled derivatives by differentiation of the integral.
Consequently
\begin{equation}
 |C|\lesssim_p E^2 D^{1-2p},\qquad
 |C_w|+W|C_{ww}|\lesssim_p E^2W^{-2p}
                   (1+\log(z/Z_-))
\end{equation}
on the tail in the gap. For the first bound integrate
$\xi^{\beta(1-2p)-1}$ using $W\lesssim\xi^\beta$
along the segment. For the second use
$W|\partial_w\log Z_-|\lesssim1$. Further scaled
derivatives preserve these bounds within the same
derivative reserve, allowing one additional order for
$C_{ww}$. In particular the logarithm is bounded on
$W\simeq D$. On the fixed interval of extension the value bound persists
since $1+\log z\lesssim_p D^{1-2p}$, and the
direct formula gives $|C_w|+|C_{ww}|\lesssim E^2(1+\log z)$.
The proof of the negative
square cancellation applies with these functions,
since it uses only the mixed derivative, the negative
face identities and their symbol bounds. In particular
$E_0=O(E^2 z^{1-h})$ with logarithmic and angular
derivatives. Keep the longitudinal cutoff on the
negative side. It vanishes near zero.

\paragraph{Agreement with the finite exterior on an open collar.}
Let $\widetilde c$ be the fitted metric just constructed
on the negative half, before matching. We show that
the comparison of its first jet extends to a comparison
of the metrics throughout a collar. This will give a
single matching procedure at every order of calibration.

Put $y=q/D$ and choose a closed interval
$y_-\le y\le y_-+3a<0$, with $a>0$ small enough that
the finite exterior is defined there and the longitudinal
cutoff equals one. This is possible uniformly by the
strict speed allowance and $|w-q|\lesssim E D$.
Use $O_m$ for the symbols with $m$ derivatives in
$z\partial_z$ at fixed $w$, $D\partial_w$ and the angles
at fixed $z,w$. They are equivalent to the corresponding
collar symbols in the physical chart. Choose
$2p<d_{\rm f}<d_{\rm t}$ and keep the total slow adjustment
of order strictly better than $d_{\rm f}$. Write
\begin{equation}
 u_{\rm o}=h_J-\widetilde c,\qquad
 Y_{\rm o}=D\partial_w u_{\rm o},\qquad
 a^{ij}=h_J^{-1}(dx^i,dx^j),\quad x=(z,w,\omega).
\end{equation}
For $m\ge 6$ in the available range we have
\begin{equation}
 u_{\rm o}=O_m(E z^{-b_*}),\qquad
 u_{\rm o}|_{w_-}=0,\qquad
 Y_{\rm o}|_{w_-}=O_{m-1}(E z^{-d_{\rm f}}).
\end{equation}
The last symbols are tangential to the face. The first
estimate follows by comparing both metrics with $g_s$.
For the exterior use the free Taylor bound on the collar
and $z^{-p}D^{-p}=z^{-b_*}$. For the fit use
$D^{1-p}/z=z^{-b_*}$ and $h>b_*$. The trace of $u_{\rm o}$ vanishes because
$F(w_-)=A(q_-,z,\omega)$ and the longitudinal cutoff is one
there. The aligned numerator $C$ and $C_w$ both vanish there,
so differentiating its tensor factor gives zero as well. Hence
the exact entry value for the transport is
\begin{equation}
 Y_{\rm o}|_{w_-}=-\frac{D R_w}{r(q_-'-R_z)}
                  (A_z+R_z A_q)\big|_{q_-}.
\end{equation}
There is no derivative of $r^{-1}$ in this formula because
the numerator difference vanishes on the face. The prefactor
and its scaled tangential derivatives are bounded: $D/r=O(z^{-p})$
and $z^p(q_-'-R_z)$ stays separated from zero. The fitted
identity for $A_z$ and the adjusted trace comparison therefore
give the required entry bound through $m-1$ derivatives whenever
$m-1\le m_{\rm f}-1$. In particular the order-ten collar
argument for the order-five normal Hessian requires only nine
tangential derivatives of this trace.
In the same symbols, allowing small losses,
\begin{equation}
 zD\,\mathscr R(\widetilde c)=O_{m-2}(E z^{-d_{\rm f}}).
\end{equation}
Indeed the two terms in the negative defect give
$z^{-p-b_*}$ and $z^{-d_{\rm f}}$, respectively.

We claim that any bound $u_{\rm o}=O_i(E z^{-d})$,
$i\ge2$, starting at $d=b_*$, implies
\begin{equation}
 u_{\rm o}=O_{i-2}\big(E(z^{-d_{\rm f}}+z^{-d-\beta p})\big).
\end{equation}
The losses in this implication can be arbitrarily
small. Subtract the reduced equations in Cartesian
components. The additional term $zD\mathscr R(h_J)$
is $O_{m-2}(Ez^{-d_{\rm f}})$ by the chosen exterior
precision. In $zD L_{h_J}u_{\rm o}$ retain the
mixed derivative and the entire drift in $w$. The
resulting equation has the form
\begin{equation}
 z\partial_z Y_{\rm o}=
 \left(\beta-\frac{z L_{h_J}w}{2a^{wz}}\right)Y_{\rm o}
       +O_{i-2}\big(E(z^{-d_{\rm f}}+z^{-d-\beta p})\big).
\end{equation}
Here $a^{wz}$ is separated from zero. Since $g_s^{-1}(dw,dw)=0$,
we have $a^{ww}=O(E z^{-b_*})$. Thus the pure term
costs at most $(z/D)|a^{ww}|\,O_i(E z^{-d})$
in the indicated lower orders, gaining $b_*-p=\beta p$.
The coefficient $z L_{h_J}w$ is bounded
since the $R_{ww}$ term has this same contraction.
The angular mixed coefficients satisfy
$z|a^{wA}|\lesssim E z^{-p}$ by the tilt and the
metric bound. Terms with only good derivatives and
the drifts in $z,\omega$ have the factor $D/z=z^{-p}$.
These estimates hold with collar derivatives.

For the inverse difference on the prescribed Hessian use
\begin{equation}
 zD|\partial^2\widetilde c|\lesssim
 E zD(z^{-2-p}+D^{-2}z^{-b_*})
                           \lesssim E z^{-\beta p}.
\end{equation}
For the quadratic difference use
$z|\partial\widetilde c|+z|\partial h_J|
\lesssim E D^{-p}$ and $D|\partial u_{\rm o}|
\lesssim E z^{-d}$. A coefficient difference multiplying
two first jets gains at least as much. These bounds in
the differentiated symbols justify the error above.

At fixed label and angle,
$z\partial_z y=z^pR_z-\beta y$ is uniformly positive
on this collar. Hence the segment from its entrance
$Z_-(w,\omega)$ to $z$ remains there and $Z_-\simeq z$.
The integrating factor for the displayed scalar equation
is bounded on this segment in logarithmic time.
The same is true with $i-2$ derivatives. Indeed one
can parametrize the integral by
$\log \xi=(1-\sigma)\log Z_-+\sigma\log z$,
$0\le\sigma\le1$. All differentiated logarithmic limits
are bounded by the inverse face estimates and
$D(\xi)\simeq D(z)$. This proves the claimed bound for
$Y_{\rm o}$. Integrate it once more using
\begin{equation}
 u_{\rm o}(z,w,\omega)
       =D^{-1}\int_{w_-(z,\omega)}^w Y_{\rm o}(z,v,\omega)\,dv .
\end{equation}
The moving endpoint costs $O(D)$ in the scaled derivatives.
This proves the implication. Two applications suffice
since
\begin{equation}
 b_*+2\beta p= p+3\beta p
          >2p+\beta p=d_{\rm n}>d_{\rm f}.
\end{equation}

For the actual metric difference these two transport steps also
control the separate second transverse derivative. The last step
gives $Y_{\rm o}=O_{m-4}(E z^{-d_{\rm f}+\varepsilon})$
throughout the collar. At fixed $(z,\omega)$ we have
$\partial_q=R_w^{-1}\partial_w$ and $D$ is constant, whence
\begin{equation}
 D^2\partial_q^2 u_{\rm o}
 =R_w^{-2}D\partial_w Y_{\rm o}
      -R_w^{-3}(D R_{ww})Y_{\rm o}.
\end{equation}
Both multipliers have bounded collar symbols since $W\simeq D$.
Two transport steps give
$O_{m-5}(E z^{-d_{\rm f}+\varepsilon})$. When
$d_{\rm f}<b_*+\beta p$, one step suffices and the same
identity gives $O_{m-3}(E z^{-d_{\rm f}+\varepsilon})$.
The same bound holds for $D^2\partial_q^2(\chi(q/D)u_{\rm o})$
for any fixed smooth cutoff: the two additional product terms
are $\chi''u_{\rm o}$ and $2\chi'Y_{\rm o}/R_w$.
In the two-step argument, $m\ge N+5$ suffices for this normal slot through
$N$ collar commutations, provided the transport inputs are
available through $m$. The estimate uses the equation for
the fitted metric difference on the whole collar.
Choose a smooth function $\chi_{\rm o}(y)$ equal to one
up to $y_-+a$ and zero from $y_-+2a$ onwards. Set
\begin{equation}
                  c=\widetilde c+\chi_{\rm o}(q/D)u_{\rm o}
\end{equation}
on the collar, using the finite exterior farther out.
The added term is $O_{m-4}(E z^{-d_{\rm f}})$ up to
losses. It changes $P_c$ by this size and the normalized
divergence by at most $O(E z^{p-d_{\rm f}})$.
For the reduced defect put $v=\chi_{\rm o}u_{\rm o}$.
In the physical collar, the cutoff and $u_{\rm o}$
each cost $D^{-1}$ per label derivative and $z^{-1}$
per good derivative. The pure Cartesian null slot of
$c^{-1}$ has size $O(Ez^{-p})=O(ED/z)$, and
$g_s^{-1}(dw,dw)=0$ gives the same or better bound
in the auxiliary slots. Thus the pure term in $L_cv$
costs $CEz^{-d_{\rm f}}(D/z)D^{-2}$ and the mixed term
costs $CEz^{-d_{\rm f}}(zD)^{-1}$. The good slots
and the chart drifts are bounded by the latter scale.
This gives $zD L_cv=O_{m-6}(E z^{-d_{\rm f}})$.
The inverse difference acting on the old Hessian
and the quadratic difference each retain the
additional factor $D^{-p}$ from the collar estimates
for $\widetilde c$. The scaled derivatives obey the
same orders because the coefficient contractions
are formed before differentiation. Therefore
$zD\mathscr R(c)=O_{m-6}(E z^{-d_{\rm f}})$ up to the
same losses. On returning to the normalized equation
this is $z^2\mathscr R(c)=O_{m-6}(E z^{p-d_{\rm f}})$. The
negative reference coincides with the finite exterior
on the band $y_-\le q/D\le y_-+a$. All cutoffs here can be fixed uniformly
before any of the slow adjustments are made.

The band is common to all the adjusted graphs. Indeed
$R_w\simeq1$, $|R_z|\lesssim E z^{-p}$, and
$z\partial_z(q/D)=z^p R_z-\beta q/D$ remains positive
there for sufficiently small $E$. Hence cutoffs for the
mixed primitives may be chosen at fixed levels of $q/D$
inside this band. Each backward segment at fixed label
and angle from the smaller band stays below its upper
edge until reaching the face. The label segment also
stays in that band. This gives the same nested support
argument on each graph, with one common smaller
physical collar for any fixed finite list. For a graph
variation with $|\partial_\xi R|\lesssim Ez^{1-\delta}$,
differentiating a cutoff $\chi_{\rm o}(R/D)$ costs
$O(Ez^{p-\delta})$ in the collar symbols. Derivatives
of the comparison error composed with the varying
graph use at most one more collar symbol. Thus the
cutoffs and the collar comparison have uniform
differentiated bounds under the slow adjustments.
The estimates for the variation of the moment in the
full corrected reference are treated separately.

\paragraph{Matching to the free metric.}
Consequently the expression already defined on a
neighborhood of zero is
\begin{equation}
                  c_{\rm mid}=g_s+(E_0/r)N\otimes N ,
                    \qquad N=R_w\,dw .
\end{equation}

Fix $0<y_0<y_1<y_+$ and a smooth $\zeta$ zero up to
$y_0$ and one from $y_1$ onwards. For $w\ge0$ put
\begin{equation}
             c=c_{\rm mid}+\zeta(q/D)(e-c_{\rm mid}).
\end{equation}
Choose the graph displacement smaller than $y_0D/4$
and keep the tapers of the negative mixed corrections
in $w<y_0D/2$. This gives the same formula on both
sides of zero and the exact free metric on a full collar
of the positive face and everywhere farther inside.
In particular the auxiliary charts and the current agree
there through all required orders. No positive trace
of $F$ or additional transmitted jet is prescribed.
Rebuilding these formulas changes neither $e$ nor the
physical positions of the cutoffs. The negative moment
only integrates up to zero and is unaffected.

\emph{Bounds on the positive half of the gap.}
The following bounds hold without loss in the displayed
powers. The comparison with $e$ holds pointwise on the
whole positive half and is differentiated only where
$q\simeq D$. The remaining bounds hold in scaled symbols
throughout the positive half.
\begin{equation}
 \begin{split}
 |c-e|&\lesssim E z^{-b_*},\qquad
 z|\partial c|\lesssim E D^{-p},\\
 z^2|\mathscr R(c)|+z|\partial_i\Phi(c)^{ij}|
                    &\lesssim E D^{-p},\\
 |P_c|&\lesssim E\,\mathbf1_{W\simeq D}z^{-b_*}.
 \end{split}
\end{equation}
Indeed, on the whole gap
$|u-c_0|\lesssim E D^{1-p}$ for $u=r(e-m)$,
and $D^{1-p}/z=z^{-b_*}$. The other slow terms have
better powers. For $c_{\rm mid}$ the rank-one formula
gives $P_{c_{\rm mid}}=0$ exactly. The new numerator
has good symbol size $O(E^2 z^{1-h})$ and its first
label derivative costs $O(E^2 z^{-h})$ by $N_w=O(E/z)$.
Its mixed derivative costs $O(E^2z^{-1-h})$.
The pure label Hessian does not enter the contraction,
and the remaining slots give $O(E^2z^{-2-h})$ in the
operator on the added tensor. The inverse change on the
slow Hessian is smaller. Hence the normalized error
and gauge in this part are $O(E z^{-2p})$ by the
slow estimates. These computations use the same symbols
after the inverse adjustments, since their exponents
exceed $2p$.

On $y_0D\le q\le y_+D$ both $W$ and $q$ are comparable
to $D$. There $e-g_s$ costs $O(E z^{-b_*})$ in the
scaled collar symbols by the free Taylor comparison.
The same is true of $c-g_s$. A physical $q$ derivative
of this difference costs $D^{-1}$ relative to its size,
a $z$ derivative $z^{-1}$. On Cartesian components
the reduced principal operator multiplied by $zD$
has bounded coefficients in the collar variables.
In fact the pure $qq$ coefficient is $O(E z^{-p})$
before multiplying by $z/D$. The mixed coefficient
is bounded and the angular and radial terms have
their ordinary radial powers. To estimate the cutoff without loss, put
$d=e-c_{\rm mid}$ and keep $c=c_{\rm mid}+\zeta d$
in the principal coefficient. In Cartesian components,
\begin{equation}
 L_c c=L_c c_{\rm mid}+\zeta L_c d
       +(L_c\zeta)d+2c^{ab}(\partial_a\zeta)\partial_b d .
\end{equation}
Here $c^{ab}$ denotes the inverse. In normalized angular
slots let $G$ denote the good derivatives at fixed $q$.
On the transition we have
\begin{equation}
 |\partial_q^iG^j\zeta|\lesssim D^{-i}z^{-j},
 \qquad
 |\partial_q^iG^j d|\lesssim E z^{-b_*}D^{-i}z^{-j}
 \quad (i+j\le2),
\end{equation}
also after the retained scaled commutations.
The pure normal, mixed and good terms in the last three
summands cost, respectively,
\begin{equation}
 C E z^{-b_*}\frac{z^{-p}}{D^2},\qquad
 C E z^{-b_*}\frac1{zD},\qquad
 C E z^{-b_*}\frac1{z^2}.
\end{equation}
The first uses $|c^{-1}(dq,dq)|\lesssim z^{-p}=D/z$.
Differentiating a radial or angular coefficient costs
$O(z^{-1})$ against a first derivative, which also fits
$CE z^{-b_*}/(zD)$. In the first summand replace $L_c$
by $L_{c_{\rm mid}}$. The change costs at most
$CE^2z^{-b_*-2}$ since the inverse difference is
$O(E z^{-b_*})$ and $|\partial^2 c_{\rm mid}|\lesssim
E z^{-2}$ on $W\simeq D$. The latter uses
$|N_{ww}|\lesssim E/(zD)$ in the aligned term.
All these products retain their powers upon scaled
commutation. Thus the normalized interpolation error is
at most $CE(z/D)z^{-b_*}=CE D^{-p}$.
The quadratic gradient bound follows directly from
$z|\partial c|\lesssim E D^{-p}$. Smooth inversion
gives the stated bound on $P_c$. On this collar the
normal Hessian of the added term costs
$C E z^{-b_*}D^{-2}=C E z^{-1}D^{-1-p}$, while the
remaining slots cost at most $C E z^{-2}$. Away
from the collar use $N_{ww}=O(E/(zW))$ for the
aligned term. This gives the required Hessian bounds
on both parts. In particular the positive matching
exponent in the coefficient and gradient estimates can
be taken to be exactly $d_+=b_*$.

\paragraph{The cost of the free equation.}
Write $B=T^\beta$ and let $Q$ denote an inner annular
scale, $B\lesssim Q\lesssim T$, $r\gtrsim t$. On an
annulus with $q\simeq Q$ the free bounds imply
\begin{equation}
 \begin{split}
 |Z^{\le N}(e-m)|&\lesssim E T^{-p},\\
 |\partial Z^{\le N}e|+Q|\partial^2 Z^{\le N}e|
                &\lesssim E T^{-1}Q^{-p},\\
 |Z^{\le N}\mathscr R(e)|
                &\lesssim E^2(T^{-1-p}Q^{-1-p}+T^{-2}Q^{-2p}).
 \end{split}
\end{equation}
For the last line use the flat wave equation before
commuting the products. The first term is the inverse
deviation on the free Hessian and the second is the
square of the free gradient. We justify the free bounds for arbitrary words
in the auxiliary fields on the transition, where $Q\simeq B$.
Use the physical boosts centered at $t=0$, which differ
from those centered at $t=1$ by translations. Write $v$ for
the auxiliary label and $\bar r=(z-v)/2$. The graph estimates
and the cutoff give $v-q=O(EQ)$ with derivatives in
$Q\partial_q,T\partial_z,\partial_\omega$ on the fixed annulus.
Here $Q,T$ are constant scales.
\begin{itemize}
\item Each auxiliary generator differs from its physical
counterpart by a bounded combination of $Q\partial_\alpha$
and $(Q/T)\Omega_{ij}$, where $\partial_\alpha$ are physical
Cartesian translations. The coefficients remain bounded under
the indicated scaled derivatives. Indeed the change of a
derivative at fixed label adds $-(Yv/v_q)\partial_q$ for
$Y=\partial_z$ or an angular derivative at fixed $q$.
For the boosts the radial difference is therefore $O(Q)$
and the angular difference has coefficient
\begin{equation}
 \frac{z+v}{z-v}-\frac{z+q}{z-q}
       =\frac{2z(v-q)}{(z-v)(z-q)}=O(EQ/T).
\end{equation}
For rotations only the radial difference occurs.
For translations the angular difference is $O(EQ/T^2)$
and the Cartesian coefficients are bounded.
\item Expand a word of length $k$ applied to $e-m$. Besides the physical word, the terms are bounded
coefficient multiples of
\begin{equation}
 Q^a\partial^a Z_{\rm phys}^J(e-m),
 \quad a\ge1,\quad a+|J|\le k,
 \qquad\text{or}\qquad
 (Q/T)Z_{\rm phys}^J(e-m),\quad |J|\le k .
\end{equation}
Indeed physical generators preserve the coefficient bounds
and their brackets with translations are constant combinations
of translations. In the first family a rotation from the
difference can be commuted past the translations, retaining
their number. In the second family differentiation of the
coefficient retains $Q/T$. These observations prove the
expansion by induction.
\end{itemize}
A Cartesian derivative of a coefficient costs at most $C/Q$.
For $d=1,2$ the first family thus contributes at most
$CE T^{-1}Q^{1-p-d}$ after $d$ derivatives. In the second
family the only term needing the free value estimate is
bounded by
\begin{equation}
 CE(Q/T)Q^{-d}T^{-p}\lesssim CE T^{-1}Q^{1-p-d}.
\end{equation}
This explains the need to retain the angular factor $Q/T$.
The same expansion applied to the physical gradients and
Hessians gives the differentiated product estimate above,
using the free estimates through order $N+2$.
On the first overlap one may
start inside the open region where $c=e$.

Let $\gamma=1/2-\kappa$, $p<\kappa<2p$.
The volume of each annulus is $O(T^2Q)$. Consequently
\begin{equation}
 Q^{-\gamma} T R_Q
       \lesssim E^2\big(T^{1-p}Q^{\kappa-1-p}
                                              +Q^{\kappa-2p}\big),
 \qquad R_Q=\|Z^{\le N}\mathscr R(e)\|_{L^2(Q)} .
\end{equation}
Both powers of $Q$ are negative. Summing from $Q\simeq B$
gives $C E^2(B^{\kappa-p}+B^{\kappa-2p})$. This is an
estimate on the ordinary reduced residual, independent
of a gauge equation for the free metric. In the ball
$r\le T/3$ the scaled derivatives $T\partial$ of the
free deviation cost $O(E T^{-p})$ through the three
additional orders in the Cartesian proof. The scaled
defect and its first derivative cost $O(E^2 T^{-2p})$
in the rescaled volume. The ball source in the weighted
inequality is therefore $O(E^2 T^{\kappa-2p})$. The
estimates of this paragraph follow from the free symbols
with a fixed extra derivative reserve independent of any
strip iteration.

\paragraph{Coordinates and differentiated bounds.}
We specify the inputs of the argument for small $p$.
Write $q=t-r$, $z=t+r$, $\omega=x/r$ and $q=R(z,w,\omega)$
in the gap, with $R_w$ bounded above and separated from zero.
Set
\begin{equation}
 D=z^\beta,\quad B=T^\beta,\quad \beta=1-p,\quad
 W=1+|w|,\quad N=R_w\,dw,\quad
 \Phi(h)=\sqrt{|\det h|}\,h^{-1}.
\end{equation}
Here $T$ denotes the dyadic size of the auxiliary time
$\tau=(z+w)/2$. The two faces have labels
$w_-<0<w_+$ with $|w_\pm|\simeq D$. The optical chart is
auxiliary and the metric components remain Cartesian.
Use the translations, rotations and boosts in the
auxiliary coordinates, extended through the positive face.
Write $G$ for $\partial_z$ at fixed label and
$z^{-1}\nabla_\omega$. The scaled derivatives of known
coefficients are taken with $z\partial_z$, $W\partial_w$
on each tail and angular derivatives, with ordinary
label derivatives near zero. In the Cartesian contractions
below the indices $i,j$ range over all four coordinates.
We distinguish the covector
$N$ from the integer energy order by its argument or index.

Let $c$ denote the fitted reference before mixed corrections.
The proof uses the following estimates, with arbitrarily
small losses in strict powers and the finite derivative
reserves used in matching and comparison.
\begin{itemize}
\item The fitted metric agrees with the prescribed
approximation $h_J$ on an incoming collar. The differentiated
residual of $h_J$ on this collar is controlled by its exterior
precision. The mixed sources are cut off within the collar
before integration, as specified below. The graph has the
differentiated bounds of the optical construction, including
the collar comparison and the response to a slow inverse
adjustment.
The negative first jet is fitted with exponent
$2p<d_1<d_{\rm t}<\min(1,3p-p^2)$. The positive transition uses
$d_+=2p-p^2$. Write $\alpha_i=d_i-p$.
\item In the gap $|c-m|+z|Gc|\lesssim z^{-p}$,
$z|\partial c|\lesssim W^{-p}$, and the double-label
and complementary Hessians cost $z^{-1}W^{-1-p}$ and
$z^{-2}$ respectively. With $P_c=c^{-1}(dw,dw)$,
on the half with index $i=1,+$ assume
\begin{equation}
 |P_c|\lesssim z^{-1-p}W^{1-p}+z^{-2}W^{2-2p}
                     +\mathbf1_{W\simeq D} z^{-d_i}.
\end{equation}
The normalized reduced error $z^2|\mathscr R(c)|$
and normalized gauge $z|\partial_i\Phi(c)^{ij}|$
have upper bounds $z^{-p}W^{-p}+z^{-\alpha_1}$
on the negative side. On the positive side they have
the common bound $z^{-\alpha_+}=D^{-p}$.
Both bounds give strict uniform decay of the
normalized reduced error in the low transport. The trace-free screen jet
has the uniform bound used in the triangular current.
\item For the centre moment use the fixed-label graph
and profile comparisons and the following response
estimate. With
$\mu=\int_{w_-}^0 R_w N_j\partial_i\Phi(c)^{ij}\,dw$,
an adjustment $k=O(z^{-s})$ in the slow inverse,
$d_1<s<1$, satisfies
\begin{equation}
 |\Delta\mu-d_- k|
   \lesssim_\varepsilon z^{-p-s+\varepsilon}+z^{-1-p+\varepsilon},
 \qquad d_-=\sqrt{|\det h_J|}\big|_{w_-}\simeq1 .
\end{equation}
The inner reference equals $e$ from an open collar of
the positive face up to the axis. Use the annular and
ball estimates of the free equation and the small
branch on the launch ball.
\end{itemize}
These hypotheses concern the reference and the finite
launch interval. Bounds on the unknown metric in wave coordinates
at later times are to be derived from its current.

\section{Successive Einstein corrections}
\label{sec:successive-corrections}

\subsection{The first correction with the coordinates fixed}
\paragraph{The mixed equation with fixed coordinates.}
We work with $0<p<1/2$. Denote
the fitted reference by $g_c$ and use the original optical
labels throughout this step. Write
$\mathscr R(g_c)=L_{g_c}g_c-\mathbb Q(g_c)(\partial g_c,\partial g_c)$
in Cartesian components. Take $2p<d<d_{\rm t}$,
$\alpha=d-p$, $\sigma=\alpha/\beta$, so
$p<\alpha<p+\beta p$ and $0<\sigma<1$. We use the
differentiated negative defect bound from the tail cancellation,
\begin{equation}
 z^2|\mathscr R(g_c)|\lesssim z^{-p}W^{-p}+z^{-\alpha},
 \qquad w_-(z,\omega)\le w\le0 .
\end{equation}
On the physical matching collar this input follows directly
from $zD\mathscr R(g_c)=O_{m-6}(E z^{-d})$ with $d_{\rm f}=d$.
Indeed $z/D=z^p$ converts that estimate into the second term
$Ez^{-\alpha}$ above. The same conversion holds after each
retained scaled derivative, since logarithmic differentiation
preserves the power $z^p$. On the adjoining negative profile
one uses the differentiated cancellation of the longitudinal
square. Small losses in scaled symbols are implicit in this paragraph.
Let $\chi(w)$ be one below $-2$ and zero above $-1$.
Set $a_c^{wz}=g_c^{-1}(dw,dz)$ and define
\begin{equation}
 S=-\frac{r\chi(w)\eta_0}{2a_c^{wz}}\mathscr R(g_c),\qquad
 U_w(z,w)=\int_{z_0}^{z} S(\eta,w)\,d\eta,\qquad
 U(z,w)=\int_{w_-(z)}^w U_w(z,v)\,dv .
\end{equation}
\emph{A common incoming collar.}
Let $k\ge1$ be the number of mixed corrections.
Fix $a>0$ so that $g_c=h_J$ for $y_-\le q/D\le y_-+a$
and the moment cutoff $\theta$ vanishes there for every
adjustment. Choose $0<h<\min(1,a/(2|y_-|))$ and put
\begin{equation}
 \xi=\frac{w}{y_-D},\qquad
 \lambda_i=1-h+\frac{ih}{4k},\quad 0\le i\le2k .
\end{equation}
At step $j$ take $\eta_{j-1}$ smooth in $\xi$, equal
to one below $\lambda_{2j-1}$ and zero above $\lambda_{2j}$.
Use a fixed switch at $z_0$ and zero extension beyond the
incoming face. Each scaled derivative of the cutoff costs
at most $Ck/h$ per order since $z\partial_z\xi=-\beta\xi$
and $D\partial_w\xi=1/y_-$. Its variation at fixed label
vanishes. Only the transition widths depend on $k$.

Indeed require $|R-w|\le |y_-|hD/8$
uniformly over the adjustments, by the graph bound.
On the gap $\xi\ge\lambda_0$ implies $q/D\le y_-+9|y_-|h/8<y_-+a$.
Conversely $y_-\le q/D\le y_-+|y_-|h/4$ implies
$w/D\le y_-+3|y_-|h/8$, hence $\xi\ge1-h/2=\lambda_{2k}$.
This proves the two inclusions with a physical collar
independent of the number of steps.

Inductively the input at step $j$ equals $h_J$ for
$\xi\ge\lambda_{2j-2}$. Thus the omitted source uses
only the exterior defect there. For $\xi\ge\lambda_{2j}$
the backward segment at fixed negative label has increasing
$\xi$ and stays in the zero set of $\eta_{j-1}$ or the
zero extension. The first primitive vanishes there.
The label interval from $w_-$ to the observation has
the same property, so the second primitive vanishes too.
This proves the induction, including the first step with
the reduced defect. The actual residual of $h_J$ need not
vanish. Both primitives vanish on an open collar of the face.
In particular differentiating the label primitive
in $z$ gives
\begin{equation}
 U_z(z,w)=\int_{w_-(z)}^w S(z,v)\,dv
\end{equation}
because the moving lower endpoint contributes
$-\partial_z w_-\,U_w(z,w_-)=0$. Angular derivatives
of the endpoint also give zero there. These facts
apply through the matching reserve and justify
differentiating the zero extension.
For $w\ge-1$ continue $U$ constantly in the label. Choose
$\zeta(w/D)$ equal to one up to a small positive ratio and
zero above a larger positive ratio strictly below the
positive face. Put $V=\zeta U/r$ and use
$u=g-g_c-V$ as the energy unknown. This choice introduces
no new boundary flux on either face.

On the negative side the estimates are
\begin{equation}
 |U_w|\lesssim W^{-\sigma},\qquad
 |U|+z|U_z|\lesssim z^{1-d},\qquad
 |U_{zw}|\lesssim z^{-1}(z^{-p}W^{-p}+z^{-\alpha}).
\end{equation}
For clarity, let $\mathcal D$ denote any product of the
scaled derivatives $z\partial_z$, $W\partial_w$ and angular
derivatives within the available order. The cutoff derivatives
are bounded since $W\simeq D$ on the support of $\eta_0'$
and $W\simeq1$ on that of $\chi'$. Thus, for any available
loss $0<\delta<p$, the differentiated defect estimate gives
\begin{equation}
 |\mathcal D(zS)|\lesssim
 z^{-p+\delta}W^{-p}+z^{-\alpha+\delta}.
\end{equation}
At fixed label the integrand vanishes unless $z\gtrsim
W^{1/\beta}$. Without a time derivative we integrate this
bound against $dz/z$ from that scale to infinity. With a
time derivative we use $z\partial_z U_w=zS$ at the upper
endpoint. In both cases,
\begin{equation}
 |\mathcal D U_w|\lesssim
 W^{-p-(p-\delta)/\beta}+W^{-(\alpha-\delta)/\beta}
 \lesssim W^{-\sigma+\delta/\beta},
\end{equation}
since $\alpha<p+\beta p$. In fact the first correction has
a limiting transverse profile at each fixed negative label:
\begin{equation}
 U_{w,\infty}(w,\omega)=\int_{z_0}^{\infty} S(\xi,w,\omega)\,d\xi .
\end{equation}
For $0<\delta<\min(p,\alpha)$, subtraction of the tail gives
\begin{equation}
 |U_w(z,w,\omega)-U_{w,\infty}(w,\omega)|
 \lesssim_\delta
 \frac{z^{-p+\delta}W^{-p}}{p-\delta}
 +\frac{z^{-\alpha+\delta}}{\alpha-\delta}.
\end{equation}
The same estimate holds after the retained scaled label and
angular derivatives by dominated convergence on compact label
intervals, using the smooth zero extension at the incoming face.
For example choose $\delta<\min(p,\alpha)/2$. On
$W\le z^{\beta/2}$ the second error relative to
$W^{-\sigma}$ gains $z^{-\alpha/2+\delta}$, since
$\beta\sigma=\alpha$. The first error gains at least $z^{-p/2+\delta}$:
$\sigma>p$ and $\alpha<p+\beta p$. Thus the primitive recovers
its limiting profile with a strict power margin on that region;
near $W\simeq D$ we retain the full integral estimate above.
To estimate $U$ we integrate
over $1\le W\lesssim D$. Each scaled label derivative
acting on the primitive gives an endpoint term bounded by
$W^{1-\sigma+\delta/\beta}$. Hence
\begin{equation}
 |\mathcal D U|\lesssim D^{1-\sigma+\delta/\beta}
 =z^{1-d+\delta}.
\end{equation}
Here $\sigma<1$ excludes a logarithmic loss at the upper
limit. The identity $U_{zw}=S$ retains both source weights.
On the
positive taper $|\partial_w^j\partial_z^k(\zeta U)|
\lesssim z^{1-d-k}D^{-j}$. In particular the transmitted
value need not be small compared with the permitted
perturbation value from the old energy.

We record the cost of the known terms in the equation
for $u$. Put
\begin{equation}
 \mathcal F=\mathscr R(g_c)+L_{g_c} V
  -\mathbb Q(g_c)(\partial(g_c+V),\partial(g_c+V))
  +\mathbb Q(g_c)(\partial g_c,\partial g_c).
\end{equation}
This freezes the principal inverse at $g_c$. In the actual
equation the remaining inverse difference is the full
$g^{-1}-g_c^{-1}$ acting on $\partial^2(g_c+V)$.
It must be estimated with the wave-condition row of $g$.
For $w\le-2$ at late time one has
\begin{equation}
 z^2|\mathcal F|
 \lesssim z^{-d}+z^{-p}W^{-\sigma}
           +W^{-p-\sigma}+\mathbf1_{W\simeq D}z^{-\alpha}W^{-\sigma}.
\end{equation}
For $w\le-2$ after the initial switch the exact cancellation is
\begin{equation}
 \mathscr R(g_c)+2a_c^{wz}U_{zw}/r
       =(1-\eta_0)\mathscr R(g_c).
\end{equation}
The remaining term is supported where $g_c=h_J$ and
$W\simeq D$. We check its size for all the successive
corrections at once. Put $A_J=p+\beta q_J\ge2$ as in the
exterior comparison. For either the reduced or the modified
defect on the corresponding incoming collar,
Appendix~\ref{app:finite-exterior} gives
\begin{equation}
 z^2\big(|\mathscr R(h_J)|+|{\cal E}[h_J]|\big)
 \lesssim E^{m_J} z^{2-A_J}D^{-2}
 = E^{m_J}z^{2p-A_J}.
\end{equation}
The modified defect here uses the prescribed metric up to
the observation label. All earlier corrections vanish
throughout this segment of the collar. For any $0<s<1$,
\begin{equation}
 2p-A_J+\beta(p+s)
 <2p-2+\beta(p+1)=-\beta^2.
\end{equation}
Thus the omitted term, after normalization, costs at most
$CE^{m_J}z^{-\beta^2}W^{-p-s}$. This holds through the
retained scaled orders since $W\partial_w$ differentiates
the cutoff at scale $D$ and $z\partial_z$ at fixed label
acts on $w/(y_-D)$ by multiplication by $-\beta$.
Taking $s=\sigma$ gives the third term in the estimate
for $\mathcal F$. The same bound with $s=s_{j+1}$ retains
the strict gain needed in the subsequent steps.

Two good derivatives, including angular derivatives
and the radial factors, cost $z^{-d}$ after normalization.
The mixed angular-label coefficient and the first label
transport error cost $z^{-p}W^{-\sigma}$ apart from
the pure coefficient terms. The latter cost
$z|P_c|W^{-1-\sigma}$, which fits by the polarized
bound for $P_c$ and $W^{1+p}\lesssim z$.
The quadratic change uses
$z|\partial V|\lesssim W^{-\sigma}+z^{-d}$ against
$z|\partial g_c|\lesssim W^{-p}$ and itself.
All these estimates hold with fixed commutations by the
scaled product rule. On bounded labels the normalized
cost is bounded. On the positive side the additional
normalized cost is $O(z^{-d})$ except on the taper, where
it is $O(z^{-\alpha})$ by the scaled derivative bounds.

For $b=1-1/(2\beta)+\delta$ with $\delta>0$ small,
write $\nu_1=1/2+b-p-\sigma$. In the negative source
norm the term $T^{-p}W^{-\sigma}$ fits the weight
$W^{-p-\sigma}$ because $W\lesssim T$. The shell
term also fits there since $W\simeq B$ on its support
and $\alpha>\beta p$. The square integral of the
remaining label weight is
\begin{equation}
 \int_1^{CB}W^{2\nu_1-1}\,dW
 \lesssim_{\nu_1}
 \begin{cases}
  B^{2\nu_1},&\nu_1>0,\\
  1+\log B,&\nu_1=0,\\
  1,&\nu_1<0 .
 \end{cases}
\end{equation}
The normalized source is therefore bounded, up to
the finite symbol losses, by the square root of
this expression plus $C(1+T^{-d}B^{1/2+b})$.
The volume factor from each slice and the factor
from $\mathcal Y(I)$ cancel the $T^{-2}$ normalizing
the pointwise defect. When $\nu_1>0$ its growth
must be lowered by further corrections. The
iteration below improves the label exponent while
including the known part of the wave-condition row.

\paragraph{The contribution of the mixed correction to the wave condition.}
It would be incorrect to insert this source bound alone
in the energy argument. To see the remaining term define
$\Phi(g)=\sqrt{|\det g|}\,g^{-1}$ and
$D_V=\Phi(g_c+V)-\Phi(g_c)$. Split the full density
difference into $D_V$ and $\Phi(g)-\Phi(g_c+V)$.
In the exact row identity for the full difference the
known divergence is still $-\partial_a\Phi(g_c)^{ab}$.
The additional known term at label zero is precisely
\begin{equation}
 M_V=\int_{w_-}^0
 \left(2D_V^{ab}(\partial_wN_a)N_b
 -R_wN_b(z_a\partial_z D_V^{ab}
             +\omega_a^A\partial_A D_V^{ab})\right)dw .
\end{equation}
Consequently the known centre term is $-\mu+M_V$, with
$\mu$ the old reference moment. In particular it is
unnecessary to differentiate $V$ twice in the transverse
direction in this test. The good symbols just proved give
$|M_V|\lesssim z^{-p-d}$ since $|D_V|\lesssim z^{-d}$
and each integrand costs $O(z^{-1-d})$. Its variation
from zero to any label costs $O(Wz^{-1-d})$.
The latter has a strict margin, but $p+d$ can be below one.
This identifies a specific recalibration problem for the
corrected unknown. The response estimate for $\mu$ alone
does not estimate the change of $M_V$ when rebuilding $V$.

We can, however, estimate this change without recovering
the full decay of each differentiated source. Suppose a
further slow inverse adjustment has exponent $d<s<1$.
Compare the two constructions at the same numerical labels,
including the zero extensions of $S$. We claim, allowing
arbitrarily small power losses, that
\begin{equation}
 |\Delta S|\lesssim z^{-s}/W,\qquad
 |\Delta U|\lesssim z^{1-s},\qquad
 |\Delta M_V|\lesssim z^{-p-s}.
\end{equation}
In this calculation $U$ is the mixed numerator. The first
estimate is only used in the double integral. It need not
be integrable to infinity at a fixed label.

Here are details for the change of independent variables.
Use boxes with derivatives $W\partial_w,z\partial_z,\nabla_\omega$
and put $e_s=z^{1-s}/W$. By the comparison of the profiles
in the calibration proof, including the aligned terms,
$\Delta g_c=O(z^{-s})$ in these boxes. The ordinary first
label derivative of either metric is $O(z^{-1})$ in the
same symbols. The two graph values differ by $O(z^{1-s})$,
the two normals by $O(z^{-s})$ and the label Jacobians by
$O(e_s)$. Denote the two inverse label covectors by
$dw=N/R_w$ in their respective charts. The coefficients
$dw$ are bounded and their difference is $O(e_s)$.
Also $|a_c^{ww}|\lesssim W/z$ and
$|\Delta a_c^{ww}|\lesssim z^{-s}$, since variation of
$R_w^{-2}$ multiplies the small double contraction.

In the operator multiplied by $zW$ the scaled principal
coefficients are bounded and their differences cost
$O(e_s)$. This follows for the pure label slot from the
last two bounds, for the mixed slots from the Jacobian
bounds and for the remaining slots from $r\simeq z$.
For the label drift write exactly
\begin{equation}
 L_{g_c} w=R_w^{-1}g_c^{ab}\partial_a N_b
              -R_w^{-1}g_c^{-1}(dR_w,dw).
\end{equation}
The first term costs $O(z^{-1})$ and its difference costs
$O(e_s/z)$: the label derivative of $N$ costs $O(z^{-1})$
and its difference $O(z^{-s}/W)$, while the other derivatives
use the good slots. In the last term the only derivative
of size $W^{-1}$ is multiplied by $a_c^{ww}$, giving the
same bounds. The $z$ and angular drifts use only Cartesian
derivatives of the radial and angular coordinates and are
$O(z^{-1})$ and $O(z^{-2})$, with differences
$O(z^{-1-s})$ and $O(z^{-2-s})$.

When the coefficient difference acts on a jet with a label
derivative, the scaled jet costs $O(W/z)$, so the resulting
difference costs $O(z^{-s})$. For slots without a label
the scaled coefficient changes by $O((W/z)z^{-s})$
since only $r$ and the metric vary. The operator on the metric difference has the same
bound explicitly. Let $b=O_m(Ez^{-s})$ in the scaled
slots. Its double label, mixed and double good
derivatives have sizes
$Ez^{-s}W^{-2}$, $Ez^{-1-s}W^{-1}$ and
$Ez^{-2-s}$, respectively.
The corresponding normalized principal coefficients
are bounded by $CW/z$, $C$ and $C$.
The label drift is $O(z^{-1})$.
Consequently
\begin{equation}
 |L_{g_c}b|\lesssim E z^{-1-s}/W,\qquad
                  r|L_{g_c}b|\lesssim E z^{-s}/W .
\end{equation}
Here $W\le Cz$ bounds the double good and good drift
terms by the same expression. Differentiated versions
use two further orders of $b$ and the retained
coefficient symbols. Thus $zW L_{g_c}b=O(Ez^{-s})$
at the corresponding output orders. The coefficient variation has a direct check on
the potentially large factor $e_s$.
In normalized slots its double label, mixed and
double good coefficients have bounds
$O(Ez^{-s})$, $O(Ez^{1-s}/W)$ and $O(Ez^{-s})$,
respectively. The reference Hessians in those slots
cost $O(E/(zW))$, $O(E/z^2)$ and $O(E/z^2)$,
up to the retained logarithms. Hence their products
are all bounded by $CE^2z^{-1-s}/W$.
The label drift variation is $O(Ez^{-s}/W)$ and
multiplies a first label derivative of size $O(E/z)$.
It has the same bound. After multiplication by
$r\simeq z$, these contributions fit
$CE^2z^{-s}/W$, with arbitrarily small losses for
the logarithms. Thus this estimate never requires
$e_s$ itself to be small.
The Cartesian gradients differ by $O(z^{-s}/W)$
from the chart and metric comparisons and are each
$O(z^{-1})$. For the quadratic expression, let $J_1,J_2$ be
the Cartesian first jets of the two reference metrics.
They obey $|J_i|\lesssim E/z$ and
$|J_1-J_2|\lesssim Ez^{-s}/W$, with the stated losses.
Smoothness of its metric-dependent coefficients gives
\begin{equation}
 |{\cal Q}(g_1,J_1)-{\cal Q}(g_2,J_2)|
 \lesssim (|J_1|+|J_2|)|J_1-J_2|
                  +|g_1-g_2|(|J_1|^2+|J_2|^2)
 \lesssim E^2z^{-1-s}/W+E^3z^{-2-s}.
\end{equation}
Multiplication by $r\simeq z$ gives
$O(E^2z^{-s}/W)$ since $W\le Cz$.
The same product estimate holds through the retained
scaled orders for these prescribed metrics.
The inverse mixed denominator is uniformly bounded.
Its variation $O(Ez^{1-s}/W)$ multiplies
$S=O(E/z)$, again giving $O(E^2z^{-s}/W)$.
The variation of the radial prefactor is smaller:
$|\Delta r|/r=O(Ez^{-s})$.
Thus $zW$ times the quadratic difference is
$O(E^2z^{-s})$, with the common symbol losses. This proves the claimed source difference
after division by $W$ and use of the mixed denominator,
whose inverse changes by $O(e_s)$ against $S=O(z^{-1})$.
The two advanced endpoints differ by $O(z^{1-s})=o(D)$.
On the intervening segment the extended sources vanish
in the common exterior collar, with all retained derivatives.

Integrate the extended sources at fixed label, then from
a common lower label beyond both faces. One obtains
$|\Delta U_w|\lesssim z^{1-s}/W$ and
$|\Delta U|\lesssim z^{1-s}\log(2z)$. The same value
bound holds for the good scaled derivatives by the
endpoint formulas. Hence $\Delta D_V=O(z^{-s})$ up to
losses. In the integrand of $M_V$ the difference costs
\begin{equation}
 C\left(z^{-1-s}+z^{-s-d}/W\right)
\end{equation}
by the Jacobian and normal estimates. The unmatched
interval costs $O(z^{-s-d})$. This proves the last claim
since $d>p$.

This accounts for the change in the moment of the first
correction. For small $p$ the power $p+d$ may still be
less than one. We therefore retain the contributions of
the successive corrections separately.

\paragraph{Differentiated bounds for the mixed correction.}
We need one estimate without a time loss. Under the
data-size bounds on the commuted reference defect,
\begin{equation}
 T|\partial Z^{\le N}V|\le C_N\epsilon,\qquad
 |Z^{\le N}V|+T|GZ^{\le N}V|
           \lesssim_\varepsilon\epsilon T^{-d+\varepsilon}.
\end{equation}
For the first bound perform the time integral defining
$U_w$ with the small loss still inside it. The integral of
$\eta^{-1-p+\varepsilon}W^{-p}
 +\eta^{-1-\alpha+\varepsilon}$ from $cW^{1/\beta}$,
with fixed lower cutoff, is bounded by
$C_\varepsilon W^{-\sigma+\varepsilon/\beta}$. The
upper endpoint terms obey the same bound. In particular
there is no growing logarithm at bounded label. Derivatives
of $1/r$ and the positive cutoff have strictly decreasing
powers. In addition the Cartesian Hessian of $V$ splits
into a double $dw$ term of size $T^{-1}W^{-1-\sigma}$
and a remainder $O(T^{-2})$, up to small losses. Indeed
the mixed derivative uses $U_{zw}$, the angular-label
slots use $U_w$ and the double-label part of the coordinate
Hessian costs $O(W^{-1})$. The bounds persist on the
positive taper since $B^{-\sigma}=T^{-\alpha}$.

Use the weighted energy of the shifted unknown
and estimate the low derivatives by transport of the
physical metric. In the high inverse commutator a known
pure coefficient $k_0$ with $|Z^j k_0|/W\lesssim T^{-1-\eta}$
is kept in the small coefficient estimate at every order.
Indeed the radial boost inversion against the shorter
words bounds its contribution by
\begin{equation}
 C T^{-\eta}\left(T^{-1}\mathcal D_N u+
                    \sum_{|I|<N}|L_gZ^Iu|\right).
\end{equation}
Here the pure slot and the double-label part of the coordinate
Hessian are contracted before separating any complementary
inverse components. A bracket producing a new pure slot
from a mixed one costs $W/T$. The high unknown terms
continue to use the weighted primitive and good bulk.

\subsection{Successive corrections to the reduced equations}

\paragraph{The bounds to be propagated.}
After the first mixed correction the energy estimate
contains a known term from the wave-coordinate density row.
We include this term in each subsequent source. We work on the negative side for every $0<p<1/2$,
under the differentiated fitted reference and graph estimates.
The conclusion concerns the independent source in the equation
of the difference from a solution in wave coordinates. The corrected
metric need not itself satisfy the wave condition.

\emph{The known equation.}
Normalize the Cartesian wave-condition row by
$(A(h)\partial h)_j=-h_{jk}\partial_i\Phi(h)^{ik}/d_h$.
Thus $A(m)(n\otimes H)=\Pi_\omega H$.
With the right inverse $R_n$ above, put
\begin{equation}
 {\cal J}(h)=\partial h-n\otimes R_n A(h)\partial h,\qquad
 {\cal Q}_*(h)=\mathbb Q(h)({\cal J}(h),{\cal J}(h)).
\end{equation}
For a metric in wave coordinates this is the original quadratic term.
For the comparison write the exact Cartesian splitting
$\partial h=n\otimes h_w/R_w+\mathfrak e(h)$.
The error $\mathfrak e(h)$ is linear in the good
derivatives and in the product of the tilt with $h_w/R_w$.
Using $A(m)(n\otimes H)=\Pi_\omega H$, define
\begin{equation}
 P_h=n\otimes\mathcal P_\omega(h_w/R_w),\qquad
 E_h=(\mathrm{Id}-n\otimes R_n A(m))\,\mathfrak e(h)
      + n\otimes R_n(A(m)-A(h))\partial h .
\end{equation}
Then $\mathcal J(h)=P_h+E_h$ exactly. The leading
quadratic form is $\mathbb Q(m)(P_h,P_h)$.
For an exact subtraction, let $B_h$ denote the symmetric
bilinear form associated with $\mathbb Q(h)$, and
write $J_h=\mathcal J(h)$ and $D_h^B=B_h-B_m$ in this
calculation. After removing the leading flat square,
the remainder for $h$ is
\begin{equation}
 2B_m(P_h,E_h)+B_m(E_h,E_h)+D_h^B(J_h,J_h).
\end{equation}
Its difference for $g$ and $\gseed$ is exactly
\begin{equation}
 \begin{split}
 &2B_m(P_g-P_{\gseed},E_g)+2B_m(P_{\gseed},E_g-E_{\gseed})\\
 &\quad +B_m(E_g+E_{\gseed},E_g-E_{\gseed})\\
 &\quad +D_g^B(J_g+J_{\gseed},J_g-J_{\gseed})
              +(B_g-B_{\gseed})(J_{\gseed},J_{\gseed}).
 \end{split}
\end{equation}
In subtracting the formulas for $g$ and $\gseed$, use
\begin{equation}
 \begin{split}
 P_g-P_{\gseed} &= n\otimes \mathcal P_\omega(u_w/R_w),\\
 E_g-E_{\gseed} &=(\mathrm{Id}-n\otimes R_n A(m))\,\mathfrak e(u)
       +n\otimes R_n(A(m)-A(g))\partial u\\
      &\quad +n\otimes R_n(A(\gseed)-A(g))\partial \gseed .
 \end{split}
\end{equation}
The graph and its tilt are fixed in the subtraction.
Smooth inversion expresses $A(\gseed)-A(g)$ and $B_g-B_{\gseed}$
as smooth coefficients times $u$. In the first
three terms either the error is in the coefficient
of a derivative of $u$, or $E_g-E_{\gseed}$ supplies a good
derivative, the tilt, a small metric factor, or an
undifferentiated $u$. The fourth term has coefficient
$D_g^B=O(g-m)$ and $J_g-J_{\gseed}=(P_g-P_{\gseed})+(E_g-E_{\gseed})$.
The last term has an explicit value of $u$.
These identities apply before commutation, so
differentiating a metric coefficient or a coordinate
factor uses the corresponding bounds on those
coefficients. The difference of the leading flat
squares is given by Lemma~\ref{lem:polarized-normal-square}.
The independent defect of the reference is retained
in $\mathcal E[\gseed]$.

Set $D_h=\Phi(h)-\Phi(c)$ and write
\begin{equation}
 \begin{split}
 I(D)&=2D^{ij}(\partial_w N_i)N_j
     -R_w N_j(z_i\partial_zD^{ij}
                         +\omega_i^A\partial_A D^{ij}),\\
 J[h](w)&=\int_{w_-}^w\big(-R_w N_j\partial_i\Phi(c)^{ij}
                                           +I(D_h)\big)\,dv .
 \end{split}
\end{equation}
Choose a smooth function $\theta(w/D)$ equal to one
near zero and zero near both faces, with its derivatives
supported where $W\simeq D$. For $d_h=\sqrt{|\det h|}$
define
\begin{equation}
 \begin{split}
 \Lambda[h]&=\frac{d_cP_c}{d_h}
          +\frac{J[h](w)-\theta(w/D)J[h](0)}{d_hR_w^2},\\
 C[h]&=h^{-1}+
         \big(\Lambda[h]-h^{-1}(dw,dw)\big)X\otimes X,
              \qquad X=\partial_w\big|_{z,\omega},\\
 {\cal E}[h]&=C[h]^{ij}\partial_i\partial_jh-{\cal Q}_*(h).
 \end{split}
\end{equation}
For the basic commutations of the density primitive, write
$\mathscr P F=\int_{w_-(z,\omega)}^w F(z,v,\omega)\,dv$
and $B_r=z\partial_z-w\partial_w$.
Direct differentiation and integration by parts give
\begin{equation}
 B_r\mathscr P F=\mathscr P(B_rF-F)
                  -(zw_{-,z}+w_-)F|_{w_-},\qquad
 \Omega\mathscr P F=\mathscr P(\Omega F)
                         -(\Omega w_-)F|_{w_-}.
\end{equation}
Also $\partial_w\mathscr P F=F$.
For the evolving density difference use
$\Delta=\Delta_{\rm i}+\Delta_{\rm e}$, with
$\Delta_{\rm e}=\chi_{\rm e}\Delta$ supported on
the incoming collar and equal to $\Delta$ near the
face. For $F=I(\Delta_{\rm i})$ the lower-face terms
vanish through the retained orders. Repeating the
identities then gives integrals of differentiated
inputs and upper endpoint values with at most
$N-1$ fields on the integrand. Since $I$ uses one
good derivative, the endpoint values use at most
$N$ fields on the density. For $I(\Delta_{\rm e})$
the lower-face terms are retained and estimated by the
exterior comparison in Appendix~\ref{app:finite-exterior}. For example the auxiliary time translation is
$z^{-1}B_r+(1+w/z)\partial_w$, hence, when the
lower integrand vanishes,
\begin{equation}
 \bar\partial_t\mathscr P F
   =z^{-1}\mathscr P(B_rF-F)+(1+w/z)F(w).
\end{equation}
Its upper endpoint coefficient is uniformly bounded.
The spatial translations have the same property.
A Cartesian boost is a bounded angular multiple
of $B_r$ plus angular fields with coefficients
smooth in $w/z$ and $1/z$ on the gap.
Commuting a further field differentiates these bounded
coefficients or differentiates the endpoint integrand.
Thus their endpoint coefficients remain bounded at
every retained order. This is the coefficient bound
that permits the output weight $\sqrt f/W$ to be
compared with the good-derivative bulk weight.

The corrected source and the original reduced defect obey
\begin{equation}
 \mathcal E[h]-\mathscr R(h)
  =(C[h]-h^{-1})^{ij}\partial_i\partial_jh
       +\mathbb Q(h)(\partial h,\partial h)-\mathcal Q_*(h).
\end{equation}
Indeed $A(h)\partial h=C_b\,dx^b$ by the divergence
formula for $\Phi(h)$. Thus, with $V=n\otimes R_n A(h)\partial h$,
the last two terms together equal
$2B_h(\partial h,V)-B_h(V,V)$. In particular the wave equation
for the gauge covector of the seed has source
$\nabla^a\widehat{\mathscr R(\gseed)}_{ab}$, with trace reversal
and connection taken for $\gseed$. A bound on $\mathcal E[\gseed]$
alone gives no such estimate.

We apply Lemma~\ref{lem:wave-condition-propagation} first
to the local solution of $\mathscr R(g)=0$ with the prescribed
constraint data. On its domain of dependence $A(g)\partial g=0$.
Only now do we rewrite the equation for the difference.
This order allows us to estimate the corrected source without
differentiating the seed defect in the gauge equation.

The Hessian here is Cartesian. Thus the replacement
includes the label drift, since
\begin{equation}
 X^iX^j\partial_i\partial_jh
                   =h_{ww}-(R_{ww}/R_w)h_w .
\end{equation}
It leaves the mixed coefficient unchanged. The subtraction
at zero is made only for the known metric.

For $u=g-\gseed$ put
$\mathcal B_-=(\Phi(g)-\Phi(c))(N,N)|_{w_-}$.
The prescribed metrics $\gseed$ and $c$ agree on the
incoming collar, so this is also the normal trace
of $\Phi(g)-\Phi(\gseed)$ there. The exact perturbation
equation and its normal row are
\begin{equation}
 \begin{split}
 L_g u={}&-{\cal E}[\gseed]
       -(g^{-1}-C[\gseed])^{ij}\partial_i\partial_j \gseed
                   +{\cal Q}_*(g)-{\cal Q}_*(\gseed),\\
 (g^{-1}-C[\gseed])(dw,dw)
   ={}&\left(\frac{d_{\gseed}}{d_g}-1\right)\Lambda[\gseed]
    +\frac{\displaystyle\mathcal B_-+\int_{w_-}^w I(\Phi(g)-\Phi(\gseed))\,dv
                   +\theta(w/D)J[\gseed](0)}{d_gR_w^2}.
 \end{split}
\end{equation}
For the second identity let $D=\Phi(g)-\Phi(\gseed)$.
On each segment at fixed $(z,\omega)$ the Cartesian
chain rule gives
\begin{equation}
 R_w N_j\partial_i D^{ij}
   =N_iN_j\partial_wD^{ij}
    +R_w N_j(z_i\partial_zD^{ij}+\omega_i^A\partial_A D^{ij}).
\end{equation}
Since $\partial_i\Phi(g)^{ij}=0$, moving the terms
where the derivative falls on the two normals gives
\begin{equation}
 \partial_w(D(N,N))=-R_w N_j\partial_i\Phi(\gseed)^{ij}+I(D).
\end{equation}
Integrating includes the lower value $\mathcal B_-$,
which is zero under exact matching. The definition of
$I$ gives the separate
identity
\begin{equation}
 J[\gseed](w)=
 D_{\gseed}(N,N)(w)-\int_{w_-}^{w}
                         R_w N_j\partial_i\Phi(\gseed)^{ij}\,dv,
 \qquad D_{\gseed}=\Phi(\gseed)-\Phi(c).
\end{equation}
Indeed $\partial_w(D_{\gseed}(N,N))=R_w N_j\partial_i D_{\gseed}^{ij}
+I(D_{\gseed})$ and $D_{\gseed}$ also vanishes on the exterior collar.
Combining these identities yields
\begin{equation}
 d_g R_w^2 g^{-1}(dw,dw)
   =d_c R_w^2 P_c+J[\gseed](w)
                  +\mathcal B_-+\int_{w_-}^w I(D)\,dv .
\end{equation}
Subtract $d_gR_w^2\Lambda[\gseed]$ to obtain the stated row,
including the determinant multiplier and the sign of the
centre term. The first equation follows by subtracting
the equation of $\gseed$ with principal tensor $C[\gseed]$ from
the physical wave equation. The wave condition implies
$\mathcal Q_*(g)=\mathbb Q(g)(\partial g,\partial g)$.
Contractions of the added rank-one tensor in $C[\gseed]$
with a good covector vanish because $Xz=X\omega^A=0$.
The positive sign of $\theta J[\gseed](0)$ can also be
checked directly in the perturbation equation. At fixed
graph and seed define the prescribed scalar
\begin{equation}
 j_\theta=\frac{\theta(w/D)J[\gseed](0)}{d_{\gseed}R_w^2}.
\end{equation}
Adding $j_\theta X\otimes X$ to $C[\gseed]$ restores the
coefficient before subtraction of the centre value.
The source $\mathcal E[\gseed]$ then increases by
$j_\theta X^iX^j\partial_i\partial_j\gseed$, while the
contraction of $g^{-1}-C[\gseed]$ with the same Hessian
decreases by exactly this tensor. Thus their sum is
independent of $\theta$ for fixed seed. In particular
the part of the row involving the determinant difference
must be retained when moving this term between the two
expressions.
The incoming trace is estimated separately by the exterior
comparison. When
$J[\gseed](0)=O(z^{-1-\eta})$, its cost against the normal
Hessian is bounded in the weighted slab norm by $C T^{-\eta}$
up to losses, since $b<1/2$. Against a shorter unknown
Hessian use the same small coefficient estimate as for
$k_0$. No high primitive is evaluated at zero in the
unknown terms.

\paragraph{A formula for the normal coefficient throughout the gap.}
There is a useful way of computing $\Lambda$ which
involves no normal derivative of the fitted metric.
For a prescribed $h$ write
\begin{equation}
 \begin{split}
 D_h^s&=\Phi(h)-\Phi(g_s),\\
 H_h&=I(D_h^s)-R_w N_j\partial_i\Phi(g_s)^{ij},\\
 L_-&=d_-(h_J^{-1}-g_s^{-1})(N_-,N_-),
                       \qquad N_-=N|_{w_-}.
 \end{split}
\end{equation}
The following identities hold for either sign of $w$,
with oriented integration from zero,
\begin{equation}
 \begin{split}
 J[h](0)&=L_-+\int_{w_-}^0 H_h(v)\,dv,\\
 d_h R_w^2\Lambda[h](w)
   &=\int_0^w H_h(v)\,dv+(1-\theta(w/D))J[h](0).
 \end{split}
\end{equation}
In fact the Cartesian product rule gives
\begin{equation}
 \partial_w(D(N,N))=R_wN_j\partial_iD^{ij}+I(D).
\end{equation}
Apply it to $D=\Phi(c)-\Phi(g_s)$. Slow nullity
identifies the contraction with $d_cR_w^2P_c$.
Its lower value is $L_-$ by matching, and its value
at zero vanishes by the aligned inverse formula.
Adding $J[h](w)$ to the contraction leaves exactly
$L_-+\int_{w_-}^w H_h$. Evaluation at zero and
subtraction give the two formulas. In particular
the unknown normal coefficient of the development
is never used in computing the prescribed one.

For $h=c$ or any partial sum of the mixed corrections
we have, up to arbitrarily small losses,
\begin{equation}
 |D_h^s|+z|GD_h^s|\lesssim E z^{-b_*},\qquad
 |H_h|\lesssim E z^{-1-b_*}.
\end{equation}
The first bound uses $D^{1-p}/z=z^{-b_*}$ and the
value and good derivatives of the corrections already
constructed, with $d_i>b_*$. The second uses
$|N_w|\lesssim z^{-1}$ and $2p>b_*$. Thus, even
before the last calibration, if the adjusted face
has exponent $d_1$, then
\begin{equation}
 |J[h](0)|\lesssim E(z^{-d_1}+z^{-p-b_*}),\qquad
 \frac zW|\Lambda[h]|\lesssim E\big(z^{-b_*}
                  +{\bf1}_{W\simeq D}z^{p-d_1}\big).
\end{equation}
Here and below the same losses are understood.
For the integral from zero use
$w\int_0^1 H_h(\sigma w)\,d\sigma$.
A scaled derivative on the argument costs at most
its label weight, since $\sigma W(w)\le W(\sigma w)$.
For the lower integral use the same rule with $w_-$.
Derivatives of $1-\theta$ are confined to $W\simeq D$.
This proves the estimates at every available symbol
order after the derivative in $I$. If a correction
$V$ has value and good symbols of order $E z^{-d}$,
the change in $H_h$ is $O(E z^{-1-d})$.
Consequently $(z/W)|\Lambda[h+V]-\Lambda[h]|$
costs $O(E z^{-d})$, including the change of determinant.
Only a bound for the good derivatives of $V$ and its
value is needed for this step.

\paragraph{Iteration of the mixed derivative.}
Write $V_1=V$, $a_1=c+V_1$ on $w\le0$, and choose
\begin{equation}
 d_1=d,\qquad s_1=(d_1-p)/\beta,\qquad
 s_j<s_{j+1}<\min(1,s_j+p),\qquad d_j=p+\beta s_j .
\end{equation}
The $s_j$ denote decay in the label. We may end at any
prescribed $s_k<1$ above $s_1$ by taking sufficiently
many steps. Let $\chi_0$ vanish up to one and equal one from two
onwards, with a smooth transition. Take $0<\lambda_{\rm c}<\beta$ and set
$\chi_j=\chi_0(-w/(2^j z^{\lambda_{\rm c}}))$.
Keep the incoming cutoffs defined for the first correction.
At this step $1-\eta_j$ is supported at
$\xi\ge\lambda_{2j+1}>\lambda_{2j}$, where $a_j=h_J$.
This uses the fixed physical face $q=y_-D$ and its moving
label $w_-(z,\omega)$ throughout.
For $j=1,\ldots,k-1$ apply the negative mixed primitive
to
\begin{equation}
 S_{j+1}=-\frac{r\chi_j\eta_j}{2a_j^{-1}(dw,dz)}\,{\cal E}[a_j],
 \qquad (U_{j+1})_w=\int_{z_0}^z S_{j+1}(\xi,w)\,d\xi,
 \qquad U_{j+1}=\int_{w_-(z)}^w(U_{j+1})_w(z,v)\,dv .
\end{equation}
Use the fixed initial switch, set $V_{j+1}=U_{j+1}/r$
and $a_{j+1}=a_j+V_{j+1}$. On the positive side use the
same constant extension and taper as for $V_1$.
On the support of $1-\eta_j$ the input equals $h_J$.
The modified defect there includes the wave condition
error estimated in the calibration.

We claim that, with scaled derivatives and small losses,
\begin{equation}
 \begin{split}
 |(U_j)_w|&\lesssim W^{-s_j},\qquad
 |U_j|+z|\partial_z U_j|\lesssim z^{1-d_j},\\
 z^2|{\cal E}[a_j]|&\lesssim W^{-s_j-p}
                  \quad\text{for }-w\ge2^j z^{\lambda_{\rm c}} .
 \end{split}
\end{equation}
On the complementary interval the normalized defect is
bounded up to losses. For $j=1$ the first line has
already been proved. Replacing the quadratic term by
$\mathcal Q_*$ costs at most
\begin{equation}
 C\big(z^{-p}W^{-p}+z^{-(d_1-p)}
                         +W^{-s_1}+z^{-d_1}\big) W^{-p}
 \lesssim W^{-s_1-p},
\end{equation}
after multiplication by $z^2$, since $s_1<p+p/\beta$.
For the inverse replacement relative to the frozen
operator the complementary slots cost $O(z^{-d_1})$
against the normalized complementary Hessian. For the
pure slot use
\begin{equation}
 \frac zW|\Lambda[a_1]-P_c|
   \lesssim z^{-p}W^{-p}+z^{-(d_1-p)}+z^{-d_1}.
\end{equation}
Use the formula for $\Lambda[a_1]$ and the polarized
bound for $P_c$ separately. Indeed $z^{-b_*}\lesssim
z^{-p}W^{-p}$ and $z^{-1}W^{1-2p}\lesssim z^{-p}W^{-p}$.
The pure slot has the further factor $W^{-p}$ from
the known Hessian. Since $z^{-d_1}\lesssim W^{-s_1-p}$,
the first frozen estimate proves the claim without any
prior smallness assumption on the centre moment beyond
the integral bounds.

Suppose the claim holds at $j$. For fixed $w$ the new
integral runs within
$c W^{1/\beta}\le\xi\le C W^{1/\lambda_{\rm c}}$ for large $W$.
The lower bound comes from membership in the gap, and
the upper bound from the support of $\chi_j$. Its
majorant before losses is
\begin{equation}
 C W^{-s_j-p}\int_{c W^{1/\beta}}^{C W^{1/\lambda_{\rm c}}}
                              \frac{d\xi}{\xi}
      \lesssim_{\lambda_{\rm c},\beta} W^{-s_j-p}\log(2W).
\end{equation}
After a loss $\xi^\varepsilon$ in the input, use
$\xi^\varepsilon\lesssim W^{\varepsilon/\lambda_{\rm c}}$.
For the chosen increments $s_{j+1}-s_j\le p(1-p/2)$,
one may bound $\log(2W)$ by $C_pW^{p^2/4}$ and take
$\varepsilon<\lambda_{\rm c} p^2/8$. The estimate for the new
primitive then has at least $p^2/8$ of strict label
decay beyond $s_{j+1}$. Leave this margin for the
remaining symbol losses. The scaled derivatives of
$\chi_j$ remain bounded and supported in the same
time range. Differentiating the upper time endpoint
instead of integrating produces the same power
without the logarithm. The lower-face cutoff extends
smoothly by zero, so it contributes no endpoint term.
For $j\ge1$ this time integral defines an exact profile on the
central negative band. Put
$P_{j+1}(w,\omega)=\int_{z_0}^{\infty}S_{j+1}(\xi,w,\omega)\,d\xi$.
For fixed $w\le0$ the integrand is zero once
$-w\le 2^j\xi^{\lambda_{\rm c}}$. Hence on
$-w\le 2^j z^{\lambda_{\rm c}}$ we have
\begin{equation}
 U_{j+1}(z,w,\omega)=U_{j+1}(z,0,\omega)
                   +\int_0^w P_{j+1}(v,\omega)\,dv .
\end{equation}
Indeed every $v$ between $w$ and zero satisfies the same
cutoff inequality. The profile has the differentiated label
bounds just obtained, and the smooth cutoff makes the identity
valid up to the edge of this band. All mixed $z,w$ derivatives
of the numerator therefore vanish there. Its value at zero
may still vary with $z$ because the lower face in the original
label integral moves; this value is retained in the metric.
For the central value, differentiation of the label integral
gives $\partial_z U_{j+1}(z,0)=\int_{w_-(z)}^0 S_{j+1}(z,v)\,dv$.
The lower endpoint term vanishes by the common incoming collar.
Put $h=s_j+p$. The active support and the differentiated source
bound give
\begin{equation}
 |z\partial_z U_{j+1}(z,0)|
 \lesssim_{\varepsilon,j} z^\varepsilon
 \begin{cases}
 D^{1-h},&h<1,\\
 1+\log z,&h=1,\\
 z^{-\lambda_{\rm c}(h-1)},&h>1 .
 \end{cases}
\end{equation}
Indeed one integrates $W^{-h}$ between $2^j z^{\lambda_{\rm c}}$
and $O(D)$. The same bounds hold after the retained angular
and logarithmic time derivatives by the smooth collar extension.
In particular when $h>1$ one may take
$\varepsilon<\lambda_{\rm c}(h-1)$, and the central numerator
has a finite limit at infinity. For all three cases the displayed
bound fits $z^{1-d_{j+1}}$ by choosing the loss small, since
$s_{j+1}<\min(1,h)$. Integration of $(U_{j+1})_w$ gives
the same bound for its value, using
$D^{1-s_{j+1}}=z^{1-d_{j+1}}$.
In particular $z|\partial V_{j+1}|\lesssim W^{-s_{j+1}}$
and the good gradient costs $O(z^{-1-d_{j+1}})$.
The double-label Hessian costs $O(z^{-1}W^{-1-s_{j+1}})$
and the other slots cost $O(z^{-2})$.

Write $d'=d_{j+1}$ and $s'=s_{j+1}$. The change of $I$
is $O(z^{-1-d'})$ since it involves only good derivatives
and values. Subtracting its integral at zero therefore gives
\begin{equation}
 \frac zW|\Lambda[a_{j+1}]-\Lambda[a_j]|
      \lesssim z^{-d'},\qquad
 \frac zW|\Lambda[a_j]|\lesssim z^{-p}.
\end{equation}
For the first bound the unsubtracted part at $W\simeq D$
uses the length $O(D)$. The second follows from the initial
bound and summation. The change of the other principal
slots is $O(z^{-d'})$. Applied to the old Hessian these
changes cost $O(z^{-d'})$ after normalization. Applying
$C[a_j]$ to $V_{j+1}$ gives the prescribed mixed term
and a remainder bounded after normalization by
\begin{equation}
 C\big(z^{-d'}+z^{-p} W^{-s'}\big).
\end{equation}
Keep the old principal coefficient on the new profile. Indeed,
with $C_j=C[a_j]$ and $V=V_{j+1}$, the exact difference is
\begin{equation}
 C_{j+1}:\partial^2 a_{j+1}-C_j:\partial^2 a_j
 = C_j:\partial^2 V+(C_{j+1}-C_j):\partial^2(a_j+V).
\end{equation}
After the launch switch, $(U_{j+1})_{wz}=S_{j+1}$,
by taking the label derivative first. Since $dz(X)=0$,
$C_j(dw,dz)=a_j^{-1}(dw,dz)$. The mixed term in the first
summand therefore cancels $\chi_j\eta_j{\cal E}[a_j]$
with exactly the coefficient used to define the source.

Apply the radial product identity proved for the fitted
metric with $C=C[a_j]$ in place of its inverse. Its proof
uses only the Cartesian bound $C-m^{-1}=O(z^{-p})$,
the graph bounds and the mixed angular coefficient.
The last coefficient is unchanged by the rank-one
correction since $d\omega^A(X)=0$. Thus, for
$P=C^{ij}\partial_{ij}$, the coefficient of $U_w$ in
$rP(U/r)$ satisfies
\begin{equation}
 Pw-2r^{-1}C(dr,dw)
   =-\frac{R_{ww}}{R_w}\Lambda[a_j]+O(z^{-1-p})
   =O(z^{-1-p}).
\end{equation}
The last equality uses $|R_{ww}|\lesssim W^{-1}$
and $(z/W)|\Lambda[a_j]|\lesssim z^{-p}$.
Hence this drift costs $O(z^{-p}W^{-s'})$ in $z^2PV$.
The remaining good derivatives and radial terms
give $O(z^{-d'})$ or the same smaller label bound.
For the second summand use the same graph for both metrics.
The inverse identity
$a_{j+1}^{-1}-a_j^{-1}=-a_{j+1}^{-1}Va_j^{-1}$
bounds the inverse difference by $O_*(z^{-d'})$. The
rank-one adjustment has the same difference bound: its scalar
coefficient is $\Lambda[a_j]-a_j^{-1}(dw,dw)$ at stage $j$,
since $dw(X)=1$. Thus the full Cartesian coefficient
difference is $O_*(z^{-d'})$, and its contraction with
$dw\otimes dw$ is $O_*(Wz^{-1-d'})$.
In the Hessians of $a_j$ and $V$ the pure slots cost,
respectively, $O_*(z^{-1}W^{-1-p})$ and
$O_*(z^{-1}W^{-1-s'})$, up to the allowed losses.
After multiplication by $z^2$ their combined cost is
$O_*(z^{-d'}(W^{-p}+W^{-s'}))$. Each complementary
Hessian costs $O_*(z^{-2})$ and hence contributes
$O_*(z^{-d'})$ in normalized units. These estimates
apply after the retained scaled derivatives by forming
the scalar normal contraction before differentiation.
Since $W\lesssim z^\beta$, even the latter bound gains
$z^{-p^2}$ relative to $W^{-p-s'}$.
Finally the smooth
quadratic change costs $O(W^{-p-s'}+z^{-d'})$ in
normalized units. Thus
\begin{equation}
 z^2|{\cal E}[a_{j+1}]-(1-\chi_j\eta_j){\cal E}[a_j]|
        \lesssim W^{-p-s'}
\end{equation}
at late time, since $d'/\beta>s'+p$. The difference from $(1-\chi_j)\mathcal E[a_j]$
is supported in the incoming collar, where its
normalized defect is smaller than the required
$W^{-p-s'}$ bound. This uses $W\simeq D$ on that
collar and the fixed high precision of $h_J$.
Explicitly, split $1-\chi_j\eta_j=(1-\chi_j)+
\chi_j(1-\eta_j)$. On the latter support the full modified defect of $h_J$
satisfies the first-correction collar estimate
$z^2|{\cal E}[h_J]|\lesssim E^{m_J}z^{2p-A_J}$.
Since $W\simeq z^\beta$ and $s'<1$, multiplying by
$W^{p+s'}$ leaves at most $CE^{m_J}z^{-\beta^2}$.
Scaled derivatives of $\eta_j$ preserve this bound.
For the other transition, $2^j z^{\lambda_{\rm c}}\le-w\le
2^{j+1}z^{\lambda_{\rm c}}$, put $a_j^*=1/2+b-p-s_j$.
Its weighted slice cost after multiplication by $T$ is at
most $C_{j}E T^\varepsilon T^{\lambda_{\rm c} a_j^*}$: square
the old bound and integrate $W^{2b-2p-2s_j}$ over this
single interval of bounded ratio. Even for $a_j^*=0$
the integral costs only a constant on this strip.
To check the differentiated cutoff terms, on the
support of $\chi_j$ and its derivatives one has
$-w\ge2^j z^{\lambda_{\rm c}}$, exactly the region of the
induction hypothesis. On $-w\ge2^{j+1}z^{\lambda_{\rm c}}$
the factor $1-\chi_j$ and all its derivatives vanish.
On the intervening strip all scaled derivatives of the
cutoff are bounded. Hence the uncancelled old defect
there retains its previous bound and belongs to the
central region at the next step. The new estimate
on the smaller tail uses the two exact comparisons
\begin{equation}
 z^{-d'}W^{p+s'}\lesssim z^{-p^2},\qquad
 z^{-p}W^{p}\lesssim z^{-p^2},
 \qquad W\lesssim z^\beta .
\end{equation}
They follow from $d'=p+\beta s'$ and $\beta=1-p$.

\paragraph{A strict gain on the corrected tail.}
For $j+1\ge2$ and increments at most $p(1-p/2)$ we can
retain part of the gain in the time primitive. More precisely,
on $-w\ge 2^{j+1}z^{\lambda_{\rm c}}$ we have
\begin{equation}
 z^2|{\cal E}[a_{j+1}]|
 \lesssim z^{-\gamma}W^{-p-s'},\qquad
 \gamma=\min\{p^2/2,\lambda_{\rm c} p^2/16\},
\end{equation}
also at the retained scaled orders. Indeed the integral
estimate above gives $W^{-s'-p^2/8}$ for $(U_{j+1})_w$.
For the quadratic difference write the projected form as
$B(h)(\partial h,\partial h)$, with the angular coefficients
understood. Put $V=V_{j+1}$ and $a=a_j$ in this calculation.
Subtracting the two forms gives exactly
\begin{equation}
 B(a+V)(\partial V,2\partial a+\partial V)
 +\int_0^1 DB(a+\theta V)[V](\partial a,\partial a)\,d\theta .
\end{equation}
In the integral term neither derivative falls on $V$. Its
normalized cost before symbol losses is $O(z^{-d'}W^{-2p})$,
which has at least the $z^{-p^2}$ margin above. In the first
term $z|\partial a|$ costs $W^{-p}$ up to losses, and
$z|\partial V|$ costs $W^{-s'-p^2/8}+z^{-d'}$, by the
primitive bound and differentiation of $r^{-1}$. Since
$s'>p$, the same $W^{-p}$ bound applies to the second factor.
The product of two label derivatives therefore gains
$W^{-p^2/8}\lesssim z^{-\lambda_{\rm c} p^2/8}$ on this tail.
The terms involving $z^{-d'}$ have the time margin above.
This splitting persists through the commutations: the integral
term always retains a differentiated or undifferentiated
metric difference, and the first term retains a jet difference.
We keep the original
value bound on the primitive throughout, since
the subsequent estimates only require $s'$. The two comparisons
above absorb the other errors. The omitted incoming term
has the larger gain $\beta^2>p^2/2$ by the collar estimate
for the first correction.

For clarity, the induction asserts the estimates with
a factor $z^\varepsilon$ for every prescribed
$\varepsilon>0$, with constants depending on that
choice. Fix the output loss first. In a step producing
$a_{j+1}$, the estimates for the old coefficients,
old source and prescribed profiles can all be requested
with the same smaller loss $\delta$. To see this,
expand the differentiated products at the retained order,
including smooth inversion on the fixed small metric
neighborhood. Let $m$ bound the number of estimated
factors in a product at this step, counting any fixed
logarithmic polynomial as one factor. This number is finite
by the product and chain rules. Undifferentiated inverses
are uniformly bounded. Choose
\begin{equation}
 0< m\delta<\min\{\varepsilon/2,\ p^2/2,\ \lambda_{\rm c} p^2/16\}.
\end{equation}
Absorb each fixed logarithmic polynomial into $C_\delta
z^\delta$ before integration. The time primitive then
loses at most $W^{m\delta/\lambda_{\rm c}}$ in addition to
$\log(2W)$, so the preceding $p^2/8$ margin gives the
new numerator bounds at $s'$ without a power loss.
The subsequent label integral costs only the fixed
constant from $s'<1$. In forming the new defect,
products with the old coefficients cost at most
$z^{m\delta}$, including on the transition strip.
On the corrected tail this leaves the stated gain $\gamma$. The first step permits an arbitrarily
small output loss by integrating its two powers with
input loss less than $\beta$ times the desired label
loss and less than $p$. Choosing the tolerances backwards
through the finite list proves the claim at fixed $p$.
The constants need not remain bounded as $p$ tends to zero.

\subsection{The final moment and the source norm}
\paragraph{The moment after the last iteration.}
The centre subtraction is made at each stage of the
construction. Its cost after the last stage can be read
off before any adjustment. At fixed slow metric let
$a_0=c$ and put $D_i=\Phi(a_i)-\Phi(a_{i-1})$. Linearity
of $I$ and $J[c](0)=-\mu$ give
\begin{equation}\label{eq:split-prescribed-moment}
 J[a_k](0)=-\mu+\sum_{i=1}^k\int_{w_-}^0 I(D_i)\,dv .
\end{equation}
The $i$-th term costs $O(Ez^{-p-d_i+\varepsilon})$ since
$|D_i|+z|GD_i|\lesssim E z^{-d_i+\varepsilon}$ and
$|w_-|\lesssim z^{1-p}$. Its variation requires only the
first $i$ primitives. The distinction between this integral
and the pointwise normal coefficient is useful for the
regularity of the data.

For example, consider a change of the slow inverse of size
$Ez^{-\delta}$, $d_1<\delta<1$. A dot denotes the derivative
along the straight segment of adjustments, at fixed labels.
Suppose the $i$-th density difference satisfies
\begin{equation}
 |\dot D_i|+z|G\dot D_i|
      \lesssim E z^{-\delta+\varepsilon}W^{-t_i},
 \qquad 0\le t_i<s_i .
\end{equation}
Then through the available orders the graph estimates give
\begin{equation}\label{eq:variation-integrand}
 |\partial_\xi I(D_i)|
 \lesssim_\varepsilon E z^\varepsilon
   \big(z^{-1-\delta}W^{-t_i}+E z^{-\delta-d_i}/W\big).
\end{equation}
Indeed $I(\dot D_i)$ gives the first term. In differentiating
the coefficients of $I$, the factors $N_w$ and $R_w$ cost
$CEz^{-\delta}/W$ and $CEz^{1-\delta}/W$, respectively.
The latter multiplies a good derivative. The remaining
variations of $N$ and the angular covectors have an extra
factor $O(Ez^{-\delta})$ relative to their bounded scales.
The moving lower endpoint contributes zero since $D_i$
vanishes in the common collar. Integration therefore costs
\begin{equation}
 C_\varepsilon E z^{-\delta+\varepsilon}
     \left(\frac{z^{-p-\beta t_i}}{1-t_i}
               + E z^{-d_i}\log(2z)\right).
\end{equation}
Here $d_i=p+\beta s_i>p+\beta t_i$. Retaining the
label exponent thus gives an additional gain $\beta t_i$
in the moment. The proof of the differentiated density
bound must keep this weight during both integrations.

\paragraph{The negative source norm.}
The first correction gives a bound on the entire negative
half which persists through the subsequent cutoffs. Indeed,
for $w\le-2$ the frozen estimate and both replacements in
the first step give $z^2|{\cal E}[a_1]|\lesssim W^{-p-s_1}$
up to symbol losses. Here only the fixed cutoff $\chi$ has
to equal one. On $[-2,0]$ the same assertion follows from
boundedness since $W\simeq1$. For every retained scaled
derivative order $n$, the product rule in the defect
recursion gives, on the whole half,
\begin{equation}
 z^2|{\cal D}^{\le n}{\cal E}[a_{j+1}]|
 \lesssim z^2|{\cal D}^{\le n}{\cal E}[a_j]|
          + E z^\varepsilon W^{-p-s_{j+1}} .
\end{equation}
Indeed the uncancelled factor $1-\chi_j\eta_j$ has bounded
scaled derivatives. The estimates on the new numerator
hold also below the moving cutoff, since the time integral
there retains its earlier values and its upper endpoint
term vanishes. Thus the remainder estimate applies there
even when the mixed derivative is zero. Since $s_j$ increases,
the first power $W^{-p-s_1}$ persists with a constant depending
on the finite list.

Split at $|w|=C_kT^{\lambda_{\rm c}}$ beyond the last transition.
Below this threshold put $\nu_1=1/2+b-p-s_1$. The preceding
bound gives the following cost after removing $CE T^\varepsilon$,
\begin{equation}
 \left(\int_1^{1+C_k T^{\lambda_{\rm c}}}W^{2\nu_1-1}\,dW\right)^{1/2}
 \lesssim
 \begin{cases}
 T^{\lambda_{\rm c}\nu_1},&\nu_1>0,\\
 (1+\log T)^{1/2},&\nu_1=0,\\
 1,&\nu_1<0 .
 \end{cases}
\end{equation}
Above the threshold the last correction gives $W^{-p-s_k}$.
With the weight used in the vacuum current,
\begin{equation}
 \tfrac12+b=\frac{1-11p/8}{\beta},\qquad
 p+s_k-(\tfrac12+b)
 \ge \tfrac p2+\frac{3p}{8\beta}>0.
\end{equation}
The lower bound uses $s_k\ge1-p/2$, including the
case $k=1$ when the first exponent already suffices.
For the tail integral alone the strict gain per iteration
also gives an exact count. Set $s_{\rm crit}=1/2+b-p$.
If $s_1>s_{\rm crit}$ the first correction suffices.
Otherwise the least number of further steps permitted by
the exponent recurrence is
\begin{equation}
 n=1+\left\lfloor (s_{\rm crit}-s_1)/p\right\rfloor .
\end{equation}
Indeed $n$ further gains have sum strictly below $np$.
Conversely choose a terminal exponent strictly between
$s_{\rm crit}$ and $\min(1,s_1+np)$ and interpolate in $n$
equal increments. This interval is nonempty since
$s_{\rm crit}<1$. This count concerns only tail integrability.
The stronger terminal choice above leaves a margin for the
other estimates and fixes the allowable symbol losses.
To see the uniform bound directly, put
$a_-=p+s_k-(1/2+b)>0$. For any $1\le W_0\le W_1$,
\begin{equation}
 \int_{W_0}^{W_1}W^{2b-2p-2s_k}\,dW
       =\frac{W_0^{-2a_-}-W_1^{-2a_-}}{2a_-}
       \le \frac{W_0^{-2a_-}}{2a_-}.
\end{equation}
Thus the weighted tail norm is at most
$(2a_-)^{-1/2}W_0^{-a_-}$, independently of its upper
limit. With $W_0\simeq T^{\lambda_{\rm c}}$ this is
$O(T^{-\lambda_{\rm c} a_-})$. The total normalized negative
source, before symbol losses, is bounded by
$C E(1+T^{\lambda_{\rm c}(1/2+b)}+T^{-\lambda_{\rm c} a_-})$.
A time loss $T^\varepsilon$ changes the tail power to
$T^{-\lambda_{\rm c} a_-+\varepsilon}$, whereas a label loss
$W^\delta$ replaces $a_-$ by $a_--\delta$. For $k>1$ the
strict gain on the corrected tail supplies the additional
factor $T^{-\gamma}$ with $\gamma=\min(p^2/2,\lambda_{\rm c} p^2/16)$
from the mixed equation. For either case it suffices to
choose $\delta<a_-/2$ and $\varepsilon<\lambda_{\rm c} a_-/4$.
In particular the weighted tail costs are summable over
dyadic times, even before division by the growth allowance
$T^l$. We retain the sufficient condition $\lambda_{\rm c}(1/2+b)<l$
for the central part and take its total time loss smaller
than $l-\lambda_{\rm c}(1/2+b)$. This also absorbs the logarithm
at $\nu_1=0$ after reducing the loss.

The estimate of the normal coefficient relative to $c$
on this negative half uses
$(z/W)|\Lambda[a_k]-P_c|\lesssim z^{-p}$ up to the
same losses. On the positive transition one has instead
$(z/W)|P_c|\lesssim z^{p-b_*}=D^{-p}$. We retain this
power there and use the additional label decay of the
free Hessian. The complementary changes cost $O(z^{-d_1})$.
For the
entry bounds keep the correction of size $O(z^{-d_1})$
separate. Its two good
derivatives after radial conjugation cost $O(z^{-1-d_1})$,
and its good gradient fits $O(z^{-2+\rho}D)$ since
$d_1>p$. On a face collar the contribution to the
scaled entry norms is $O(z^{p-d_1})$ up to losses.
Thus this argument no longer requires $d_1>(1+p)/2$.

\subsection{Regularity and the final correction}

\paragraph{Derivative orders and the final primitive.}
One mixed correction costs two derivatives. The point
is to perform the two integrations with the upper limits
still independent in the coordinates $(z,w,\omega)$.

\begin{lemma}[Differentiation of the mixed primitives]
\label{lem:mixed-primitives-count}
Suppose the fitted metric, the graph and their variations
are given in scaled derivatives, including the matching
estimates. For $j\ge 4$ the following two counts suffice.
\begin{itemize}
\item Through $j+2i+1$ input orders one may evaluate
$J[a_i](0)$ and its variation through order $j$ in
$z\partial_z$ and the rotations.
\item Through $j+2k+6$ input orders one obtains the full
metric and its variation at fixed label through order
$j+6$, and the final defect through order $j$.
\end{itemize}
\end{lemma}
\begin{proof}
Use a common lower strip where the source vanishes for
all the adjustments, as in the construction of the
incoming cutoffs. With the fixed initial switch understood,
extend the source $S$ by zero on the exterior side and put
\begin{equation}
 P(z,w)=\int_{z_0}^z S(\xi,w)\,d\xi,\qquad
 U(z,w)=\int_{-\infty}^w P(z,v)\,dv .
\end{equation}
The angles are parameters. The moving lower face is
absent from both integrals because $w_-$ decreases with
$z$ and the extension vanishes on an open collar.
The same formulas apply to the variation of $S$ at fixed
numerical label. Differentiation introduces no surface
term, even when the location of the face varies.

Write $D_z=z\partial_z$ and $D_w=W\partial_w$, with
$W$ smoothed near zero. They commute with each other and
with angular derivatives. For $a,b\ge0$ and angular word
$\Omega^I$ the identities used for the estimates are
\begin{equation}
 \begin{split}
 D_w^b\Omega^I P
    &=\int_{z_0}^z D_w^b\Omega^I S(\xi,w)\,d\xi,\\
 D_z^{a+1}D_w^b\Omega^I P
    &=D_z^a D_w^b\Omega^I(zS),\\
 D_z^a\Omega^I U
    &=\int_{-\infty}^w D_z^a\Omega^I P(z,v)\,dv,\\
 D_z^a D_w^{b+1}\Omega^I U
    &=D_z^a D_w^b\Omega^I(WP).
 \end{split}
\end{equation}
Thus an order $j$ bound on $zS$ gives order $j$
bounds on both $P=U_w$ and $U$, with the respective
integrated weights. The endpoint in the time integral
uses the same majorant as $zS$. In the label integral,
$D_w^b W=O_b(W)$, so an upper endpoint from an input
$W^{-s}$ costs $W^{1-s}$, and one from $W^{-1-t}$
costs $W^{-t}$. The case $t=0$ permits the logarithm
in the integral. The same count applies to $D_z U$,
since $D_zP=zS$. At positive labels the constant
continuation and multiplication by the fixed taper
preserve the count.

For the Hessian of the next profile the distinction between
mixed and angular derivatives matters. One has
$U_{zw}=S$ exactly, whereas
\begin{equation}
 \Delta_\omega U(z,w)
 =\int_{-\infty}^w\int_{z_0}^z
                   \Delta_\omega S(\xi,v)\,d\xi\,dv .
\end{equation}
Thus two angular derivatives of the input are needed when
the new defect is evaluated through $j$ angular derivatives.
The need for these two orders follows already on a fixed
compact rectangle inside the active region. In a regular
angular chart take $S=\psi(z)\phi(w)\eta(\omega)
\cos(L\omega^1)$ with smooth cutoffs, where the two
primitives of $\psi$ and $\phi$ are nonzero at the observation
point and $\eta=1$ on a smaller patch. The supremum norm
of the angular derivatives of $S$ through $j+1$ is
$O(L^{j+1})$. On the smaller patch
$\partial_{\omega^1}^j\Delta_\omega U$ has supremum
bounded below by $cL^{j+2}$, since the $\omega^1\omega^1$
coefficient of the spherical inverse metric is positive.
All radial weights on the rectangle are independent of $L$.
This explains the two-order allowance per primitive when
estimating the next angular Hessian by the indicated
initial derivative bounds.

With $j+2$ input orders the integrand in $J$ uses at
most one derivative of the metric and two of the graph.
The weighted endpoint rule for $J$ follows by writing
the integral on a fixed interval after measuring each
endpoint separately from zero. The normal coefficient,
the Cartesian Hessian and the mixed source therefore
have $j$ orders, including their variations. Applying
the preceding formulas and dividing by $r$ preserves
all $j$ orders. The graph is fixed during these integrations,
with its variation already known.

For the first assertion the metric after the $\ell$-th
primitive has $j+1+2(i-\ell)$ orders. At $\ell=i$ there
is one remaining derivative beyond $j$. Each integrand
in \eqref{eq:split-prescribed-moment} uses at most this
one derivative of the metric, also after taking the
parameter variation at fixed label. The term $N_w$ uses
two graph derivatives, available at the original order
$j+2i+1$ when $i\ge1$. For $i=0$ use
$J[c](0)=-\int_{w_-}^0 R_wN_j\partial_a\Phi(c)^{aj}\,dv$
directly, which uses only first derivatives of the graph
and the fitted metric. The differentiated trace of the
moving endpoint is controlled by the same orders.

For the second assertion the corresponding count after
$\ell$ steps is $j+6+2(k-\ell)$. In particular the
Cartesian Hessian and the density row of the final
metric can be formed before the $j$ commutations.
\end{proof}

To reach the terminal label exponent $1-p/2$, one may use
\begin{equation}
 k=1+\left\lceil\frac{(1-p/2-s_1)_+}{p(1-p/2)}\right\rceil .
\end{equation}
Choose equal increments from $s_1$ to $1-p/2$
when $k>1$. Their size is at most $p(1-p/2)$, leaving at
least $p^2/2$ of the gain at every step for the logarithmic
integral and the symbol losses. For a moment with only $i$ contributions
one stops the calculation at $i$ and uses the first
count of Lemma~\ref{lem:mixed-primitives-count}.
The losses can be fixed before taking any data threshold.
For the first primitive, integration to infinity uses
the two time powers $p$ and $d_1-p$. A time loss
$\varepsilon$ reduces the resulting label exponents
by at most $\varepsilon/\beta$; take it below both
time powers. The first exponent $p+p/\beta$ is strictly
larger than $s_1$, while the other exponent equals $s_1$
before losses. Thus one may start the induction with an
arbitrarily small deficit below $s_1$. For later
primitives the upper integration limit is
$C W^{1/\lambda_{\rm c}}$. A time loss $\varepsilon$ then costs
$\varepsilon/\lambda_{\rm c}$ in the label exponent. For any
$\omega>0$ the additional $\log(2W)$ costs at most
$C_\omega W^\omega$. The gap of at least $p^2/2$ between
$p+s_i$ and $s_{i+1}$ absorbs these costs and the
incoming deficit. At the final step keep the deficit
smaller than $p+s_k-(1/2+b)$, and keep the remaining
time loss smaller than $l-\lambda_{\rm c}(1/2+b)$.
For an explicit simultaneous choice, let $m\ge1$ bound the
number of factors, including logarithmic factors, in all
products at the retained orders. Choose a terminal tolerance
\begin{equation}
 0<e_k<\min\{1,\ p^2/16,\ a_-/4,\ l/4,\ \lambda_{\rm c}a_-/4\},
 \qquad e_i=\frac{\min(\lambda_{\rm c},\beta)}{8m}\,e_{i+1}
 \quad(0\le i<k).
\end{equation}
At step $i+1$ an input factor with losses $z^{e_i}W^{e_i}$
costs at most $Cz^{2e_i}$ since $W\lesssim z^\beta$.
Thus the product costs at most $Cz^{2me_i}$. Its conversion
in a finite time primitive costs a label loss of at most
$2me_i/\lambda_{\rm c}\le e_{i+1}/4$.
For the first primitive the same inequality holds with
$\beta$ in the denominator. The later primitives also cost a
single integration logarithm, bounded by $C_pW^{p^2/4}$;
together these losses leave more than $p^2/8$ of the
increment margin. On an unintegrated product the time loss is
at most $e_{i+1}/4$. Fixed smooth cutoffs have bounded scaled
derivatives. Hence the terminal losses can be prescribed
simultaneously for this finite mixed iteration. Constants may
depend on its length and on the chosen tolerances.

\paragraph{Dependence on the size of the prescribed reference.}
Let $\epsilon$ be the size in the quantitative version
of the common energy argument. Suppose the fitted estimates
for $c-m$, the defect, the divergence and the moment
hold after division by $\epsilon$, including the comparison
for adjustments of size $\epsilon z^{-s}$. The free interior has this normalization by construction.
Require it also for the compact launch bounds. We verify that the finite mixed
construction and the change of weight preserve this
normalization.

In the first primitive divide $S$ by $\epsilon$ before
integrating. In the subsequent ones, for $a_j=m+\epsilon h_j$,
one has
\begin{equation}
 \epsilon^{-1}{\cal E}[a_j]
 = C[a_j]^{\mu\nu}\partial_\mu\partial_\nu h_j
   -\epsilon\,\mathbb Q(a_j)(P_j,P_j),\qquad
 P_j=\partial h_j-n\otimes R_n A(a_j)\partial h_j .
\end{equation}
The density differences divided by $\epsilon$ are integrals
of the differential of $\Phi$ along the segment between
the two metrics, applied to the divided metric differences.
The same representation applies to the determinant and
inverse variations. Thus the change of $I$ in the induction
divided by $\epsilon$ is $O(z^{-1-d_{j+1}})$ and the
normalized pure variation costs $O(z^{-d_{j+1}})$
after multiplication by $z/W$. The new terms involving
a change of coefficient acting on a previous correction
have a further factor $\epsilon$. All the mixed estimates
therefore hold for $V_j/\epsilon$ and for the final
$\mathcal E[\gseed]/\epsilon$. When rebuilding the list the
divided comparison has the same proof since the graph
change is $O(\epsilon z^{1-s})$ and the differentiated
mixed cutoffs are fixed in the numerical labels. The
exterior cutoff is fixed in the physical chart and its
variation is estimated with the collar difference. This
retains the factor also in the final centre moment.

Consequently the independent source has
$\mathcal Y(I)$ norm at most $C\epsilon T^l$.
The weighted estimate gives $F(\tau)\le K\epsilon\tau^l$
for fixed $K$ after choosing the starting time and decreasing
the data size. The annuli and the ball give
$|u|\lesssim K\epsilon T^{-\kappa+l}$ there,
including the quadratic ball term since $\kappa<2p$.
In the gap the new value bound has the same factor
$K\epsilon$ and the known corrections cost
$O(\epsilon T^{-d_1+\varepsilon})$. On the negative side $|c-e|\lesssim
\epsilon T^{-b_*+\varepsilon}$ by the slow Taylor bound
and the numerator bounds with $W\lesssim B$.
On the positive side this is the comparison in the
free inner construction, and $c=e$ throughout the interior.
Thus
\begin{equation}
 |g-e|\le C_K\epsilon T^{-p-\eta}
\end{equation}
for some $\eta>0$. In particular the onset time of the
late causal margin can be chosen independently of the
data size. The strictly positive gap $\kappa-p-\rho$
in this last argument explains the choice of the
positive weight.

\paragraph{The incoming term in the moment.}
Write $h_{\rm e}$ for the metric prescribed on the
incoming collar, and $d_{\rm e}$ for its volume
density at the face. The centred identity gives
\begin{equation}
 \begin{split}
 J[\gseed](0)&=d_{\rm e}(h_{\rm e}^{-1}-g_s^{-1})(N_-,N_-)
          -{\cal M}_s+
             \int_{w_-}^0 I(\Phi(\gseed)-\Phi(g_s))\,dw,\\
 {\cal M}_s&=\int_{w_-}^0
                 R_wN_j\partial_i\Phi(g_s)^{ij}\,dw .
 \end{split}
\end{equation}
It uses the equality of $\gseed,c,h_{\rm e}$ on the
incoming collar and $c^{-1}(N,N)=0$ at the centre.
The latter equality follows from the form
$c=g_s+f_0N\otimes N$ there and $g_s^{-1}(N,N)=0$.
In particular the identity applies also to the
finite approximation $h_{\rm e}=h_J$. The gauge
defect of the approximate exterior is included
in the prescribed integral.

The physical face is fixed throughout the construction.
Only the slow inverse and the normal in the first
contraction vary. In particular $d_{\rm e}=d_-$ is
computed from the prescribed metric $h_J$ at $q=q_-$.

\section{The reference on the whole spacetime}
\label{sec:reference-global}
\subsection{Construction and matching near the cone}

\paragraph{The reference and its derivative bounds.}
We assemble the estimates, keeping separate the number of
commutations of the evolving metric and the regularity of
the prescribed coefficients. The free choice on the inner
side permits a single list of corrections to the central
moment. In particular there is no dependence on the length
of an unknown time interval in the construction.

\begin{figure}[tbp]
\centering
\small
\begin{tabular}{@{}p{.28\linewidth}@{\hspace{.04\linewidth}}p{.30\linewidth}@{\hspace{.04\linewidth}}p{.28\linewidth}@{}}
\hline
\textbf{Exterior} & \textbf{Near the cone} & \textbf{Interior}\tabularnewline[.4ex]
Finite approximation $h_J$ & Fitted and corrected reference $\gseed$ &
Free wave $e$\tabularnewline
$g-h_J$ estimated on exterior domains &
$g-\gseed$ estimated across the cone &
$g-e$ estimated up to the axis\tabularnewline[.7ex]
\hline
\end{tabular}
\par\smallskip
\makebox[.94\linewidth]{Spatial infinity\quad\hrulefill\quad
  increasing retarded time\quad\hrulefill$\rightarrow$\quad Axis}
\caption{The reference and the perturbation on a late leaf.
The exterior and interior references agree with the corrected
metric on their respective open collars.}
\label{fig:reference-regions}
\end{figure}

\begin{proposition}[Construction and calibration of the reference near the cone]
\label{prop:realization-vacuum-reference}
Fix $0<p<1/2$ and an output order $n\ge12$. Put
\begin{equation}
 \beta=1-p,\qquad
 d_{\rm t}=\frac{2p+\min\{1,3p-p^2\}}2,\qquad
 d_1=\frac{2p+d_{\rm t}}2,\qquad d_+=2p-p^2,
\end{equation}
set $s_1=(d_1-p)/\beta$, and take
$k=1+\lceil(1-p/2-s_1)_+/(p(1-p/2))\rceil$ mixed corrections.
Here $x_+=\max(x,0)$. For
the geometric norm of the vacuum data a sufficient
order for the following reference construction is
\begin{equation}
 \begin{split}
 N_{\rm ref}(n,p)&=n+2k+52+\max\{27,22(L-1)\},\\
 L&=2+\left\lceil (1-p/2-\delta_0)_+/(\beta p)\right\rceil,
 \qquad \delta_0=(d_1+d_{\rm t})/2.
 \end{split}
\end{equation}
The integer $k$ counts the mixed corrections and $L-1$
counts the slow adjustments. For small $p$ one has
$d_{\rm t}=(5p-p^2)/2$, hence $s_1=O(p)$ and
$\delta_0=O(p)$. The displayed choices therefore give
$k=1/p+O(1)$ and $L-2=1/p+O(1)$.
Thus this particular sufficient reserve has
$N_{\rm ref}(n,p)-n=24/p+O(1)$ as $p$ decreases
to zero.
An explicit upper bound follows from $s_1>0$ and
$\delta_0>2p$, since $(1-p/2-s_1)_+\le1-p/2$ and $(1-p/2-\delta_0)_+\le\beta$.
\begin{equation}
 k\le2+\frac1p,\qquad L-2\le1+\frac1p,\qquad
 N_{\rm ref}(n,p)\le n+100+\frac{24}p.
\end{equation}
Thus the integer data order
$n+100+\lceil24/p\rceil$ is sufficient for
this construction. For the energy order $5$ and
reference output order $17$, this becomes
$117+\lceil24/p\rceil$. This coarse bound records
the derivative reserve of the reference alone. Use a prescribed lapse with ${\pG}\in[p,1]$ and
assume smallness of the data norm at order
$N_{\rm ref}(n,p)$ and at the additional finite order
required by the exterior approximation. Fix $h_J$ with
$A_J=p+\beta 2^Jp\ge2$.
For sufficiently small $\epsilon$ and $b=O(\epsilon)$
the construction has the following properties.
\begin{itemize}
\item The fitted metric $c$, the
optical chart and $\gseed=c+\sum_{j=1}^k V_j$ exist on the
late gap, with $h_J$ on a common incoming collar
and the matching free wave on the other side. The differentiated fitted
estimates and the mixed source estimates hold through
order $n$, with the size factor $\epsilon_b$ and with
$|J[\gseed](0)|\lesssim\epsilon_b z^{-1-p/2}$ for the finite
calibration. The reference and chart deviations have this
size on each fixed launch cylinder, with a constant
depending on the cylinder. The order displayed here
is only a sufficient reserve for the reference.
\item For $n\ge N+12$ they satisfy the following
reference bounds through $N+4$ scaled coefficient orders:
\begin{equation}
 \begin{split}
 |\gseed-m|+z|G\gseed|&\le CEz^{-p},\qquad
 z|\partial \gseed|\le CEW^{-p}\mathcal L,\\
 z|\partial_w\mathscr S_\omega \gseed|&\le CE,\qquad
 \partial_i\partial_j \gseed=H_2w_iw_j+H_{ij}^{\rm rem},\\
 |H_2|&\le CEz^{-1}W^{-1-p}\mathcal L,\qquad
 |H^{\rm rem}|\le CEz^{-2}\mathcal L,\\
 (z/W)|\Lambda[\gseed]|&\le CEz^{-\eta_a},\qquad
 |J[\gseed](0)|\le CEz^{-1-\eta_a}
 \end{split}
\end{equation}
with $\eta_a=p/2$, $E=\epsilon+b$,
$w_i=\partial_iw$ and $\mathcal L=(1+\log z)^C$.
The moment is differentiated only in $z,\omega$.
\item For the source bound, take
\begin{equation}
 \begin{split}
 0<\rho&\le\min\{p/10,(1/2-p)/(4(1+p))\},\\
 \kappa&=p+\rho+p\rho/2,\qquad \gamma=1/2-\kappa,\\
 b_{\rm w}&=1-\frac1{2\beta}+\frac p{8\beta},\qquad
 l=\beta(\kappa-p)<\rho.
 \end{split}
\end{equation}
For instance, take $\lambda_{\rm c}=l/(1+2b_{\rm w})$. Since
$0<b_{\rm w}<1/2$ and $\kappa-p<1$, this gives $0<\lambda_{\rm c}<\beta$
and $\lambda_{\rm c}(1/2+b_{\rm w})=l/2$. For the chosen terminal
correction $s_k\ge1-p/2$, including the case $k=1$, the
negative tail has margin
\begin{equation}
 a_-=p+s_k-(1/2+b_{\rm w})
 \ge p/2+3p/(8\beta).
\end{equation}
Thus a cumulative label loss at most $a_-/4$ and a cumulative
time loss at most $\min(l/4,\lambda_{\rm c} a_-/4)$ give, on the
negative half, central growth at most $T^{3l/4}$ and a tail
bounded by $C_pT^{-\lambda_{\rm c} a_-/2}$. These are upper limits
on losses; the finite iteration may require smaller ones.
For a smooth positive
weight with tails $f(w)=(1-w)^{2b_{\rm w}}$ on $w\le-1$
and $f(w)=(1+w)^{-2\gamma}$ on $w\ge1$, one has
\begin{equation}
 T\|\sqrt f\,Z^{\le N}\mathcal E[\gseed]\|_{L^2(\mathrm{gap})}
       +\sum_Q Q^{-\gamma}T R_Q\le CE T^l.
\end{equation}
Here $R_Q$ is the differentiated free-reference defect on
the inner annulus of distance $Q$, as defined above. \end{itemize}
\end{proposition}

\begin{proof}
Put $E=\epsilon_b$, fix all face constants and choose
a common small ball for the optical construction. Keep the finite exterior approximation $h_J$ fixed
in the physical coordinates throughout the slow
adjustments.
At any stage let $K$ denote the sum of the slow inverse
adjustments already made. Use a fixed smooth cutoff of
$q/z$ equal to one on the gap to extend each adjustment.
For all stages we use
\begin{equation}
 \delta_0=(d_1+d_{\rm t})/2,\qquad
 |K|\lesssim E z^{-\delta_0}
\end{equation}
in slow symbols. The zero adjustment satisfies this
estimate. We distinguish two evaluations. The first
computes the contribution of the $i$-th correction to
the moment through order $j$, including $i=0$. The
second reconstructs the metric and its source through
order $n$. We take
\begin{equation}
 M=\begin{cases}
     j+2i+1 &\text{for a moment},\\
     n+2k+6 &\text{for the final metric},
   \end{cases}
 \qquad m_{\rm f}=M+11 .
\end{equation}
The graph is rebuilt at each adjustment, whereas the
original data and $h_J$ remain unchanged.

\subsubsection{Profiles and matching at the exterior boundary}
Apply Lemma~\ref{lem:negative-trace-from-initial-data}.
Its three regularity requirements are
\begin{equation}
 \begin{array}{l|c|c|c}
 \text{input}&\text{order}&\text{moment}&\text{final metric}\\ \hline
 \text{slow inverse adjustment}&m_{\rm f}+8 &j+2i+20& n+2k+25\\
 \text{exterior symbols of }h_J&m_{\rm f}+16&j+2i+28&n+2k+33\\
 \text{original data for the fit}&m_{\rm f}+32&j+2i+44&n+2k+49 .
 \end{array}
\end{equation}
The separate cost of constructing $h_J$ is added only
once. We explain why the first line suffices for every
evaluation of the slow adjustment.
\begin{itemize}
\item The graph has $m_{\rm f}+3$ orders. The variation
of the label Jacobian at order $m_{\rm f}$ uses the
variation of the graph through $m_{\rm f}+1$ and the
graph through $m_{\rm f}+2$. For the limit at fixed
angle we keep one additional angular derivative, using
the full graph reserve $m_{\rm f}+3$.
\item The incoming profile and its variation have at least
$m_{\rm f}-1=M+10$ orders. To estimate the defect through
$M+6$ we may differentiate the Cartesian operator twice
on the profile, use one derivative for the formation of
$B_0'$ and one for composition at a moving argument.
This uses at most $M+10$ profile orders. The graph
requires at most $M+6+3+1$ orders, below $m_{\rm f}+3$.
The table gives the actual requirements for the final
metric. We retain three extra orders in the final adjustment
and data bounds below.
\item One improvement of the collar difference uses
two orders and its reduced defect uses two. Starting
with $M+6$ leaves $M+2$ there. The fixed-label comparison
of the metric uses at most one more unvaried derivative
than its output. We retain $M$ orders for the metric and
its variation, and $M-2$ for the first varied source.
Lemma~\ref{lem:mixed-primitives-count} leaves $j+1$
orders after $i$ corrections for a moment, and $n+6$
orders after $k$ corrections for the final metric.
\end{itemize}
For the
unadjusted negative profile one obtains the longitudinal
exponent $d_{\rm t}$ and for the adjusted one at least
$\delta_0$. On a negative collar the first transverse
jump after multiplication by $D$ therefore has size
$O(E z^{-\delta_0})$ in the metric, since
$D z^{-1} z^{p-\delta_0}=z^{-\delta_0}$.
The scalar $B_0\log z+J_0+E_0$ has zero first jet on the face.
Before matching, the normalized negative defect and divergence
of the fitted metric satisfy the estimates at $d_1$ through
$M+6$ scaled derivatives. After matching, the full reduced
defect of the cutoff metric retains $M+2$ derivatives, as
shown below. We first verify the estimates before matching.

Indeed the symbols of $F$, $\Pi_\omega F$ and
$\lambda$ imply those of $B_0,J_0,E_0$ by integration
and the scaled inverse function rule. At most one
additional derivative is taken on $F$ to form $B_0'$.
In the cancellation of the polarized square take the
difference before applying any symbol derivative.
The factor $\lambda-1/R_w$ has the differentiated
$O(E z^{-p})$ bound from the angular graph, and
$2r/z-1=O(z^{-p})$ with the same symbol derivatives.
The projected quadratic identity is an identity of
smooth angular tensors. Consequently the derivatives
of the cancelled expression differentiate only the
coefficient differences and the remainders in that
calculation. For the pure coefficient first use the
inverse identity on the polarizations and the rank-one
identity for the aligned term. All remaining products
have their stated weights in the scaled variables,
including $W^{-1}$ for an additional label derivative
on a tail. This uses at most two derivatives of the
profile and three of the graph in the Cartesian operator.
The logarithms cost arbitrarily small losses. The
positive transition has already been estimated directly
with all these symbols. The normalized defect tends
uniformly to zero at a strict power rate on both halves.

\paragraph{Matching and comparison in the exterior collar.}
Apply the collar argument with $d_{\rm f}=d_1$ and
$m=M+6$. Its starting value and face bounds use
at most $M+7$ profile and graph orders. For this choice one application of the collar
estimate suffices. Indeed $b_*+\beta p=3p-2p^2$ and
\begin{equation}
 3p-2p^2-d_1=
 \begin{cases}
 p(3-7p)/4,&3p-p^2\le1,\\
 (1/2-p)(2p-1/2),&3p-p^2>1 .
 \end{cases}
\end{equation}
The first case has $p\le(3-\sqrt5)/2<3/7$ and the
second has $p>1/4$. Thus both margins are strict.
Choose the losses below this margin and $\delta_0-d_1$.
More explicitly, with $m$ input orders the source for this
single transport step uses $m-2$ derivatives of
$zD\,\mathscr R(\widetilde c)$ and $zD\,\mathscr R(h_J)$.
On the incoming band $W\simeq D$ the two terms in the
normalized fitted defect, multiplied by $D/z=z^{-p}$,
give $z^{-p-b_*}$ and $z^{-d_1}$ up to the allowed loss.
Here $p+b_*=3p-p^2>d_1$. The exterior defect costs
$O(E^2z^{-2})$ in the same normalization since
$B_{\rm e}\simeq D$. These weights persist under the collar
fields. Here $m$ counts the available collar derivatives
of the fitted input. By the differentiated cancellation
above, the first defect uses graph derivatives through
order $m+1$. For the primitive $B_0$, taking $m$ angular
derivatives of $B_0'=\lambda|\mathcal U'|^2/4$ directly
may require $m+1$ derivatives of the incoming profile $F$.
With $m=M+6$ this uses at most $M+7$ of the
$m_{\rm f}-1=M+10$ available profile orders.
A single transport step controls both $Y_{\rm o}$ and
$u_{\rm o}$ through $m-2$ orders, with bound
\[
 E\big(z^{-d_1+\varepsilon}+z^{-b_*-\beta p+\varepsilon}\big)
 \lesssim_\varepsilon E z^{-d_1+\varepsilon}.
\]
The strict margin $b_*+\beta p-d_1$ applies only to the
second term. The first comes from the fitted defect.
Consequently $D^2\partial_q^2 u_{\rm o}$ retains $m-3$
orders using $Y_{\rm o}$, while forming the full reduced
defect of the cutoff metric retains $m-4$ using $u_{\rm o}$.
At energy order five the full defect in this band therefore
requires $m=9$, including the two input defects through
order seven. The wave-coordinate defect on this same band follows by
comparison with $h_J$ throughout the transition. Indeed
$c-h_J=-(1-\chi_{\rm o})u_{\rm o}$. For the density
$\Phi(h)=\sqrt{|\det h|}\,h^{-1}$ write
\begin{equation}
 \Phi(c)-\Phi(h_J)
 =\int_0^1 d\Phi_{h_J+s(c-h_J)}[c-h_J]\,ds .
\end{equation}
The segment stays in the small metric ball, so the density
difference retains the $m-2$ collar orders and size
$CEz^{-d_1+\varepsilon}$. One Cartesian derivative costs
at most $D^{-1}$ on this band. Since the exterior wave
defect controls $D|\partial_i\Phi(h_J)^{ij}|$ by
$CE^2z^{-2}$, we obtain
\begin{equation}
 D|\partial_i\Phi(c)^{ij}|
 \lesssim_\varepsilon E z^{-d_1+\varepsilon}
\end{equation}
through $m-3$ collar orders. In particular at $m=9$ the
divergence retains one order more than the reduced defect.
For the construction with $m=M+6$ the full
defect retains $M+2$ as required.
The stronger power $d_{\rm t}$ in the initial moment
comes from the face projection, independently of this
comparison throughout the collar.

Let the new increment be $k_{\rm c}=O(E z^{-\delta})$,
$\delta_0\le\delta<1$. Use $\Delta$ at equal numerical
labels except in the physical collar comparison.
The optical variation formula gives
\begin{equation}
 |\Delta F|\lesssim E W^{(1-\delta)/\beta},\qquad
 |\Delta\lambda|\lesssim E W^{-\delta}.
\end{equation}
These estimates include the scaled derivatives just
used. Write $\theta=(1-\delta)/\beta$. In comparing
the primitive $B_0$ one has
\begin{equation}
 |\Delta B_0'|\lesssim E^2
       \big(W^{-\delta-2p}+W^{\theta-1-p}\big),
 \qquad |\Delta B_0|\lesssim E^2 W^\theta .
\end{equation}
More precisely, since $\delta=1-\beta\theta$ one has
$1-\delta-2p=\beta\theta-2p<\theta-p$.
Subtracting the squares and integrating from zero therefore
bounds the variation by
\begin{equation}
 CE^2\left(1+\int_1^W v^{\theta-p-1}\,dv\right).
\end{equation}
The integral is $(W^{\theta-p}-1)/(\theta-p)$ for
$\theta\ne p$ and $\log W$ at equality. In particular
for $0<\theta\le p/2$ the integration constant is at most
$2/p$, uniformly as $\delta$ tends to one, relative to
the constants in the differentiated input estimates.
In this range $\Delta B_0$ has a limit on the negative tail
and its difference from the limit is
$O(E^2 W^{\theta-p}/(p-\theta))$. The same conclusion holds
after angular differentiation by the integrable majorant.
The limit includes the contribution from bounded labels.
The change of the argument at $w_-$ costs at most
$C E^2 z^{1-\delta}D^{-2p}$. For $0<\theta\le p/2$ let $L(\omega)$ denote the
negative-tail limit of $\Delta B_0$. Evaluating at the two
respective faces gives $L+O_p(E^2D^{\theta-p})$, since
$z^{1-\delta}D^{-2p}=D^{\theta-2p}$. Subtract the two
equations $zE_0'=-B_0(w_-)$ beyond the fixed switch.
With $\mu=\beta(p-\theta)>0$ this yields
\begin{equation}
 z\partial_z\Delta E_0=-L+O_p(E^2 z^{-\mu}),\qquad
 \Delta E_0=-L\log z+L_0(\omega)+O_p(E^2 z^{-\mu}).
\end{equation}
Indeed the derivative with respect to $\log z$ of
$\Delta E_0+L\log z$ is absolutely integrable at infinity,
with tail bounded by $C_pE^2z^{-\mu}/\mu$. The switch
affects only $L_0$. The differentiated trace bounds give
the same conclusion after the available angular derivatives.
The corresponding limit of $\Delta J_0$ can be recovered
at fixed negative label. Let $Z$ be the old inverse face
radius there. In the new expression
$-B_0^{\rm new}(w)\log Z_{\rm new}-E_0^{\rm new}(Z_{\rm new})$
replace $Z_{\rm new}$ by $Z$. The error is
$O(E^3 W^{\theta-2p})$: the change in $\log Z$ costs
$O(E W^{\theta-1})$, and the derivative of the expression
with respect to $\log Z$ costs $O(E^2 W^{1-2p})$ throughout
the intervening interval. Thus
\begin{equation}
 \Delta J_0=-\Delta B_0(w)\log Z-\Delta E_0(Z)
            +O(E^3 W^{\theta-2p})
 =-L_0+O_p(E^2W^{\theta-p}(1+\log W)).
\end{equation}
In particular at fixed numerical label on a negative collar
with $W\simeq z^\beta$, the numerator variation satisfies
$\Delta C=O_p(E^2W^{\theta-p})$. Indeed its logarithmic
term is $(\Delta B_0(w)-L)\log(z/Z)$ after combining
the three profiles, and $z/Z$ is bounded above and below.
This uses comparisons at equal label. The physical collar
also requires the variation of that label.
For the full range $\delta_0\le\delta<1$, integration of $E_0'$
and comparison at the inverse face radius now give
\begin{equation}
 |\Delta E_0|\lesssim E^2 z^{1-\delta},\qquad
 |\Delta J_0|\lesssim E^2 W^\theta(1+\log W).
\end{equation}
The relative change of the inverse radius is
$O(E z^{p-\delta})$, multiplying a numerator of size
$O(E^2 D^{1-2p})$ up to logarithms. The fixed extensions
preserve the bounds on bounded labels. Thus the preliminary
metrics differ by $O(E z^{-\delta})$ up to logarithms in
the common label symbols.

\emph{Double vanishing on the moving graph.}
On the late incoming collar we can estimate the aligned
numerator $C=B_0\log z+J_0+E_0$ directly at fixed
$y=q/D$. Suppress the angle and let $w=Q_\xi(z,yD)$,
$Z=Z_-(w)$ and $b=\log(z/Z)$. Since $w=w_-(Z)$,
two integrations give the exact formula
\begin{equation}
 C=-b^2\int_0^1(1-s)
      B_0'(w_-(Ze^{sb}))\,
      (u\partial_u w_-)(Ze^{sb})\,ds .
\end{equation}
Indeed subtract $B_0(w_-(Ze^v))$ from $B_0(w_-(Z))$
and integrate in $0\le v\le b$. On this segment
$u\simeq z$ and $|w_-(u)|\simeq D$.

In the scaled variables $z\partial_z|_y,\partial_y,\Omega$,
$b=(y-y_-)b_1$ with $b_1=O(1)$ and
$\partial_\xi^q b_1=O(E D^{\theta-1})$. To see this,
differentiate $w_-(Z)=Q_\xi(z,yD)$ using
$|Z w_-'(Z)|\simeq D$ and the two label variations
$O(E D^\theta)$. Then integrate $\partial_y b$ from
$y_-$, where $b$ vanishes for every adjustment.
The same implicit equation bounds all retained derivatives.
The product under the integral costs $O(E^2D^{1-2p})$.
Its variation costs $O(E^2D^{\theta-p})$ by the estimate
on $\Delta B_0'$ applied infinitesimally. Indeed changing
the argument or the last factor costs at most
$O(E^3 D^{\theta-2p})$. Consequently
\begin{equation}
 \partial_\xi^q C=(y-y_-)^2 O_M(E^2 z^{1-\delta}D^{-p}).
\end{equation}
Here the symbol bound is on the quotient. Forming $b_1$
uses one extra derivative and the differentiated integrand
uses at most two, within the profile reserve. Thus both
traces vanish after variation and the collar bound has
no logarithmic loss.

For the part of the linearized source in which the operator
acts on this variation, take a fixed physical cutoff $\chi(y)$.
Since $r=(z-q)/2$ is independent of $\xi$ at fixed $q,z$,
the varied field $\partial_\xi^q(\chi C/r)$ has size
$M=O(E^2 z^{-\delta}D^{-p})$ in the scaled collar derivatives.
In physical coordinates $q,z,\omega$ the $qq$ slot costs
$O(D/z)M/D^2$, the $qz$ slot costs $O(M/(Dz))$ and
the normalized angular slots satisfy the same or a smaller
bound. The Cartesian Hessians of $q,z$ contribute
$O(M/(zD))$ to the drift. Hence for each fixed $\xi$,
\begin{equation}
 z^2\big|P_{a_\xi}\partial_\xi^q(\chi C/r)\big|
       \lesssim E^2 z^{p-\delta}D^{-p}.
\end{equation}
This holds through $M_0-2$ scaled orders if the varied
field is controlled through $M_0$ and the differentiated
coefficients through $M_0-2$. It applies throughout the
physical collar for every $\delta_0\le\delta<1$.
Differentiating the operator itself supplies the separate term
$(\partial_\xi^q a_\xi^{ij})\partial_{ij}(\chi C/r)$.

We verify uniformity of the preceding estimates on the
entire segment of adjustments, including its effect on
the equation. Let $\xi\in[0,1]$ parametrize
$K_\xi=K+\xi k_{\rm c}$. A dot denotes variation of a
pulled-back quantity at fixed $z,w,\omega$. Write
$\partial_\xi^{\,q}$ for variation at fixed physical
$q,z,\omega$. For a Cartesian component $b$ one has
\begin{equation}
 (\partial_\xi^{\,q} b)\circ R
           =\dot b-(\dot R/R_w)\partial_w b
\end{equation}
where the two terms on the right refer to the pullback.
Throughout the collar $|\dot R|/D\lesssim E z^{p-\delta}$
in symbols. For $\widetilde c$ the scaled label derivative
costs $O(E z^{-b_*})$. Indeed the fast part has this
size and the slow derivative costs $O(E z^{-2p})$.
The change of variables thus costs
$O(E^2 z^{-\delta-\beta p})$. In particular
$\partial_\xi^{\,q}\widetilde c=O_M(E z^{-\delta})$
up to losses. At fixed physical coordinates the prescribed
exterior and the cutoff are independent of $\xi$, so
\begin{equation}
 \partial_\xi^{\,q} c=(1-\chi_{\rm o})\partial_\xi^{\,q}\widetilde c .
\end{equation}
This variation vanishes on the whole matching collar.
In the transition it satisfies
\begin{equation}
 zD\,|\partial_\xi^{\,q}\mathscr R(c)|
       +D\,|\partial_\xi^{\,q}\partial_i\Phi(c)^{ij}|
                 \lesssim_\varepsilon E z^{-\delta+\varepsilon}
\end{equation}
through $M-2$ scaled orders. For the principal term use
the bounded coefficients of $zD L_c$ and
$zD|\partial^2 c|\lesssim E z^{-\beta p}$ up to losses
on the collar. For the aligned field $V=\chi C/r$ one can retain the
quadratic size of its numerator in the coefficient variation.
In physical Cartesian components
$\partial_\xi^q c^{-1}=-c^{-1}(\partial_\xi^q c)c^{-1}
=O_M(Ez^{-\delta+\varepsilon})$. The undifferentiated
collar bound for $V$ in scaled symbols is
$O(E^2D^{1-2p}/z)$. Two Cartesian derivatives cost at
most $D^{-2}$ since $D\le z$. Hence
\begin{equation}
 z^2|(\partial_\xi^q c^{-1}):\partial^2 V|
 \lesssim_\varepsilon E^3 z^{p-\delta+\varepsilon}D^{-2p}.
\end{equation}
The product rule preserves this bound through $M-2$
orders when both input bounds hold through $M$.
Compared with the term in which $L_c$ acts on the varied
field, the additional factor is $E z^\varepsilon D^{-p}$.
Choosing $\varepsilon<\beta p$ retains a strict gain.
This estimates the ordinary inverse in the reduced operator
of the fit. The prescribed rank-one correction in the
modified operator has its own differentiated normal estimate.
For the restored tensor $C_{\rm w}[c]$ this also bounds the
rank-one contribution on the incoming transition. Along the
segment from $y_-D$ to the observation point the profile is
either $h_J$ or the fitted metric $c$. The preceding bounds
give $D|\partial_i\Phi(c)^{ij}|\lesssim E$ there (take the
symbol loss smaller than the positive collar decay).
Use the physical integral formula for $C_{\rm w}[c]$.
The change of the normal costs $O(Ez^{-\delta})$ and
$\partial_\xi^q\log d_c=\tfrac12\operatorname{tr}
(c^{-1}\partial_\xi^q c)=O(Ez^{-\delta+\varepsilon})$.
Thus the normal and determinant variations cost at most
$CE^2z^{-\delta+\varepsilon}$ after integration.
The variation of the divergence costs
$CEz^{-\delta+\varepsilon}$ because the physical interval
has length $O(D)$. At the retained $M-2$ orders the same
integration can be written on a fixed unit interval by
$\sigma=D(y_-+v(y-y_-))$, $0\le v\le1$. Its derivatives
are controlled by the scaled collar symbols. It follows that
\begin{equation}
 |\partial_\xi^q(C_{\rm w}[c]-c^{-1})|_{\rm Cart}
       \lesssim_\varepsilon E z^{-\delta+\varepsilon}.
\end{equation}
Contracting with the unvaried Hessian of $V$ gives the same
cubic bound as for the ordinary inverse. This estimate is
for the fitted metric before the successive mixed additions.
For the quadratic term use
$z|\partial c|\lesssim E D^{-p}$ and put the factor $D$
on the varied gradient. The divergence uses the same
gradient and the inverse rule. On returning to the
optical chart a variation of the argument of the scaled
defect or the scaled divergence costs at most
$C_\varepsilon E^2 z^{p-\delta-d_1+\varepsilon}$.
Here $D|\partial_i\Phi(c)^{ij}|$ and $zD|\mathscr R(c)|$
are both $O(E z^{-d_1})$ in collar symbols up to losses.
For the metric itself the additional term
$(\dot R/R_w)c_w$ costs $O_M(E^2 z^{-\delta-\beta p})$
up to losses, since $D c_w=O_M(E z^{-b_*})$ there.
Consequently $\dot c=O_M(E z^{-\delta})$ and the
bounds for the two defects hold also at fixed label,
with the same convention on losses.
The passage to derivatives of the argument uses only
one additional unvaried order, available since $m=M+6$.
This proof uses the small collar comparison separately
for each graph and does not differentiate an estimate
for an absolute value.

At zero the metric is precisely $c_{\rm mid}$.
Its inverse contraction on $N,N$ vanishes by slow
nullity and the rank-one identity. Thus the upper
endpoint in the moment formula vanishes exactly.
Before any adjustment the lower endpoint costs
$C E z^{-d_{\rm t}}$ by the physical face projection.
The slow integral costs $C E z^{-3p}$, and the density
difference from the slow metric has size $O(E z^{-b_*})$
in value and good symbols up to losses. Its integral
therefore costs $C_\varepsilon E z^{-p-b_*+\varepsilon}$.
Since $d_{\rm t}<p+b_*<3p$, this proves the initial
bound $|\mu_{\rm initial}|\lesssim_\varepsilon
E z^{-d_{\rm t}+\varepsilon}$ for $\mu=-J[c](0)$.
We differentiate the whole moment on a fixed integration
interval below, so that the motion of the lower label
is counted only once.

\paragraph{The cutoff sources for the finite exterior.}
The common incoming collar allows a fixed lower limit
for the density increments $D_i=\Phi(A_i)-\Phi(A_{i-1})$.
Indeed $w_-/D\le y_-+|y_-|h/8$ and every increment vanishes
up to $w/D=y_-+|y_-|h/2$. In each integral defining $T_i$
for $i\ge1$ replace $w_-$ by $(y_-+|y_-|h/4)D$ before varying
the graph. All differentiated endpoint terms vanish,
also under $z$ and angular derivatives. This replacement
does not apply to $T_0$, which retains the exterior defect.

We give the quantitative bound on the omitted source.
Write $A_J=p+\beta q_J$ and retain $A_J\ge2$.
Here and below the index $J$ in the exponent refers
to the exterior approximation. On a collar on which
the input equals $c=h_J$, the following estimate holds
with $M-2$ derivatives in $z\partial_z,D\partial_w$
and the angles, for each $\delta_0\le\delta<1$,
\begin{equation}\label{eq:collar-defect-variation}
 zD\big(|\mathscr E|+z^{\delta-p}|\dot{\mathscr E}|\big)
          \lesssim E^{m_J}z^{-A_J},
 \qquad
 \mathscr E=\mathscr R(h_J)\ \text{or}\ \mathcal E[h_J].
\end{equation}
In the modified expression the entire segment from
$w_-$ to the observation lies in that same collar.
We detail the two differentiations involved.
\begin{itemize}
\item At a fixed physical point $h_J$ is independent
of the adjustment. At a fixed label, differentiating
a physical component composed with the graph amounts
to applying $(\dot R/D)D\partial_q$, with
$\dot R/D=O(Ez^{p-\delta})$. Thus
\eqref{eq:incoming-defect-orders} gives the required
estimate for the reduced defect and the corresponding
estimate for $D\Gamma_x(h_J)$. The same rule applies
to the Cartesian derivatives of $h_J$.
In particular, for $a=1,2$,
\begin{equation}
 |\partial^a h_J|+z^{\delta-p}
           |\partial_\xi((\partial^a h_J)\circ R)|
        \lesssim E z^{-1} D^{1-p-a},
\end{equation}
where the first term is also evaluated on the graph.
These bounds use the exterior comparison with $e$
and $z^{1-p}=D$. The extra derivative of the physical
symbol is available since $m_{\rm f}=M+11$.
\item In the density row the integrand reduces to
$-R_wN_j\partial_i\Phi(h_J)^{ij}$. Use $v=w/D$ as
integration variable. The integrand including the
Jacobian $D$ is $O(E^{m_J}z^{-A_J})$ by the wave
defect bound. Its variation gains $O(Ez^{p-\delta})$,
since $\dot R_w=O(Ez^{p-\delta})$ and
$\dot N=O(Ez^{-\delta})$ there. The lower limit has
variation $-\dot R|_{w_-}/(D R_w|_{w_-})$ and hence
the same gain. The interval has bounded length, with
bounded derivatives of its ends in the collar variables.
Consequently
\begin{equation}
 |J[h_J](w)|+z^{\delta-p}|\dot J[h_J](w)|
          \lesssim E^{m_J}z^{-A_J}.
\end{equation}
At fixed physical $q$ there is a stronger estimate in
this same overlap. Use $\sigma=q'/D$ with lower limit $y_-$
and upper limit $q/D$. The determinant, the Cartesian
direction $\partial_q$, and $\partial_i\Phi(h_J)^{ij}$
are independent of the adjustment. Only $N_j$ varies,
and at fixed $q'$ its variation is
$\dot N_j-(\dot R/R_w)(N_j)_w=O(Ez^{-\delta})$.
The bounds on the wave defect and the interval length give
\begin{equation}
 |\partial_\xi^q(C[h_J]-h_J^{-1})|_{\rm Cart}
       \lesssim E^{m_J+1} z^{-A_J-\delta}.
\end{equation}
Indeed $\theta$ vanishes on an open overlap, so all of its
derivatives vanish there as well. This estimate holds in
the differentiated physical collar symbols through the
common orders of the two factors. Since the Cartesian
Hessian of $h_J$ is fixed, the resulting differentiated
contraction costs $CE^{m_J+2}z^{-A_J-\delta}D^{-p}$
after multiplication by $zD$. The weaker exponent at fixed
label includes the derivative of the observation point.
Here $\theta=0$. Since $X=R_w\partial_q$, the
correction $C[h_J]-h_J^{-1}$ in Cartesian components
is exactly $(J[h_J](w)/d_{h_J})\,\partial_q\otimes\partial_q$.
Its contraction with the Hessian costs at most
$CE^{m_J+1}z^{-A_J}D^{-p}$ after multiplication by $zD$.
The quadratic correction is a sum of products of
$\Gamma_x(h_J)$ with a first derivative or another
wave defect, with smooth bounded coefficients. The
first product has the same bound, and the second
costs $CE^{2m_J}z^{p-2A_J}$. Each varied factor
obeys the preceding bounds with the additional power
$z^{p-\delta}$. This proves \eqref{eq:collar-defect-variation}.
\end{itemize}
The mixed denominator is separated from zero. Its
variation and that of $r/z$ cost $O(E z^{p-\delta})$.
Thus after multiplication by $r/(2a^{wz})$ the omitted
source and its variation, the latter multiplied by
$z^{\delta-p}$, cost at most $CE^{m_J}z^{-A_J}/D$.

When forming the difference of consecutive cutoff
sources, the change in the collar cutoff is
supported in the collar of agreement of the input
to the previous primitive. Thus it multiplies the
high-order residual of that input. The terms in
the difference of the modified operators are still
estimated by subtracting their coefficients and
their metric jets, with the appropriate current
cutoff in front. The collar source bounds absorb
the terms where the cutoffs differ. At the moving
lower limit of the integrals of the density
increments $\Phi(A_i)-\Phi(A_{i-1})$, all endpoint
terms vanish as before, since the increments
vanish on a uniform overlap. The slow divergence
term uses the independent fixed-physical-collar
estimate of Appendix~\ref{app:finite-exterior}.
This accounts for the cutoff and endpoint terms
in the calibration with prescribed exterior.
The interior parameter estimates are the
normalized-slot and label-weight estimates below.

\subsection{The differentiated moment and its corrections}
\paragraph{Variation of the normal coefficient at each step.}
Rebuild the chart and the partial sums
$A_i=c+\sum_{\ell=1}^iV_\ell$ along the segment of slow inverses
\begin{equation}
  g_{s,\xi}^{-1}=g_{s,0}^{-1}+\xi k_{\rm c}
     \partial_t\otimes\partial_t,\qquad
  k_{\rm c}=O(Ez^{-\delta}),\quad \delta_0\le\delta<1 .
\end{equation}
In this calculation a dot denotes differentiation at
fixed $(z,w,\omega)$, except on the fixed physical face
where we differentiate the restriction. Use $O_m$ for
scaled derivatives through order $m$ and allow arbitrarily
small power losses as in the mixed estimates.
For a moment of $A_a$ through order $j$ fix
$M=j+2a+1$. In the following induction $0\le i\le a$
and $w_-\le w\le0$. At step $i$ suppose
\begin{equation}
 \dot A_i=O_m(E z^{-\delta}),\qquad m=M-2i.
\end{equation}
At $i=0$ this is the comparison of the fitted metrics.
We first prove the following two estimates, using only
the partial sum already constructed:
\begin{equation}\label{eq:partial-normal-response}
 \begin{aligned}
 \partial_\xi J[A_i](0)
   &=-d_- k_{\rm c}+O_{m-1}(E z^{-\delta-p+\varepsilon}),\\
 \dot\Lambda[A_i](w)
   &=-\frac{(1-\theta(w/D))d_- k_{\rm c}}{d_{A_i}R_w^2}
       +O_{m-1}(E z^{-\delta-p+\varepsilon}) .
 \end{aligned}
\end{equation}
Only tangential derivatives act on the first line. The
second line concerns the centred coefficient, including
when $i=0$. The operator defining $S_1$ uses $P_c$ instead.

\begin{itemize}
\item \emph{The fixed physical face.}
The metric $h_J$ and $d_-$ are fixed at $q=y_-D$.
The value trace used for $F$ is
$A_-=[r(h_J-g_{s,\xi})]_{q=y_-D}$. Since $r$ and the
evaluation point are fixed in this variation, differentiating
the inverse matrix gives the exact physical trace
\begin{equation}
 \dot A_-=r k_{\rm c}\,
 g_{s,\xi}(\partial_t,\cdot)\otimes g_{s,\xi}(\partial_t,\cdot)
 \quad\text{at }q=y_-D .
\end{equation}
In particular $\dot A_-$ and its available tangential symbols
cost $O(Ez^{1-\delta})$: the face derivative of $r$ has
size $O(z)$ and the covariant metric has bounded face symbols.
In the differentiated inverse-face formula for $F_w$ this
gives $|L\dot A_-/Lw_-|\lesssim E z^{p-\delta}$.
The additional variation from the moving inverse label is
$O(E^2D^{-p}z^{p-\delta})$. Thus on the negative tail,
with $z=Z_-(w,\omega)$ and $\theta_0=(1-\delta)/\beta$,
\begin{equation}
 |\dot F|\lesssim E W^{\theta_0},\qquad
 |\dot F_w|\lesssim E W^{\theta_0-1}.
\end{equation}
The bounds persist through the common $m-2$ scaled orders
of the inverse-face calculation. The second exponent follows
from $\beta(\theta_0-1)=p-\delta$.

Since $\dot w_-=-\dot R/R_w$ there, the estimates
$|\dot w_-|\lesssim E z^{1-\delta}$ and
$|N_w|\lesssim E/z$ give $|dN_-/d\xi|\lesssim E z^{-\delta}$.
The exact derivative of the face term is
\begin{equation}
 \dot L_-=-d_- k_{\rm c}N_-(\partial_t)^2+
 2d_-(h_J^{-1}-g_{s,\xi}^{-1})(N_-,dN_-/d\xi).
\end{equation}
Here $N_-(\partial_t)=1+O(Ez^{-p})$ and the inverse
difference is $O(Ez^{-p})$. Thus $\dot L_-+d_-k_{\rm c}$
is $O(E^2 z^{-\delta-p})$ and $d_-$ stays bounded away
from zero.

\item \emph{The two integrals.}
For each of the two terms in
$H_{A_i}=I(\Phi(A_i)-\Phi(g_s))-R_wN_j\partial_a\Phi(g_s)^{aj}$
use the fixed interval $w=\lambda w_-$, $0\le\lambda\le1$.
For any such integrand $F$,
\begin{equation}
 \frac{d}{d\xi}\int_{w_-}^0 F\,dw
 =(-w_-)\int_0^1\left(
       \dot F+\frac{\dot w_-}{w_-}\partial_w(wF)
                    \right)(z,\lambda w_-,\omega)\,d\lambda
 =\int_{w_-}^0\dot F\,dw-\dot w_-F|_{w_-}.
\end{equation}
The last form avoids an extra derivative of $F$ at top
order. Equivalently one obtains it directly by Leibniz'
rule before the tangential commutations.
For the slow divergence the variation at fixed physical
arguments costs $CEz^{-1-\delta}$. Moving the argument
costs $CE^2 z^{-1-p-\delta}$ by the slow second derivative.
The factor $\dot R_w$ costs at most $CE e_\delta$ with
$e_\delta=z^{1-\delta}/W$, against a divergence of size
$CEz^{-1-2p}$.

For the other integrand the unvaried density difference
and its good derivatives multiplied by $z$ are bounded
by $CE z^{-b_*}$ up to losses. Their variations cost
$CE z^{-\delta}$ by the hypothesis on $\dot A_i$, the
slow inverse rule and $|\dot r|/r\lesssim E z^{-\delta}$.
Apply the product rule of \eqref{eq:variation-integrand}
with label weight one and value exponent $b_*$. Since
$2p>b_*$ we obtain
\begin{equation}
 |\dot H_{A_i}|\lesssim_\varepsilon E z^\varepsilon
        \left(z^{-1-\delta}+E z^{-b_*-\delta}/W\right).
\end{equation}
Consequently the integral of the absolute derivative over
either interval, from $w_-$ to zero or from zero to $w$,
is bounded by
\begin{equation}
 C_\varepsilon E z^{-\delta+\varepsilon}
     \big(D/z+E z^{-b_*}\log(2z)\big).
\end{equation}
The moving endpoint costs $C_\varepsilon E^2z^{-\delta-b_*+\varepsilon}$.
Use $D/z=z^{-p}$ and $b_*>p$. The same bounds hold
through $m-1$ derivatives since the differentiated arguments
of $F(z,\lambda w_-)$ cost $O(|\lambda w_-|)$ on a
label derivative. The endpoint products use the collar
symbols. For the integral from zero to $w$, a scaled
upper derivative uses $W\dot H_{A_i}$ and its derivatives,
which obey the same bound. The formula for $J[A_i](0)$
now gives the first line of \eqref{eq:partial-normal-response}.

\item \emph{Division by the determinant and the Jacobian.}
Differentiate the exact identity
\begin{equation}
 d_{A_i}R_w^2\Lambda[A_i]=
        \int_0^w H_{A_i}(v)\,dv+(1-\theta(w/D))J[A_i](0).
\end{equation}
The cutoff is fixed. Before differentiation the right
hand side is bounded, up to losses, by
$CE((W/z)z^{-b_*}+\mathbf1_{W\simeq D}z^{-d_1})$.
The relative variation of the denominator costs
$CE(z^{-\delta}+e_\delta)$. The product is bounded by
\begin{equation}
 CE^2 z^{-\delta}\big(z^{-b_*}
                  +\mathbf1_{W\simeq D}z^{p-d_1}\big)
\end{equation}
up to losses. Here $d_1>2p$, so this proves the second
line of \eqref{eq:partial-normal-response}. In particular
the leading variation is confined to $W\simeq D$.
\end{itemize}

\paragraph{Variation of the mixed equation.}
For $i<a$ we pass from $A_i$ to $A_{i+1}$. On the negative
side $\partial_w A_i=O_{m-1}(E/z)$ up to logarithms.
The estimates
\begin{equation}
 \dot R_w=O(E e_\delta),\qquad
 \dot N=O(E z^{-\delta}),\qquad
 \partial_w\dot N=O(E z^{-\delta}/W)
\end{equation}
give $O_{m-1}(E z^{-\delta}/W)$ for the variation of
the Cartesian gradient. For $i=0$ differentiation of
$P_c=c^{-1}(N,N)/R_w^2$ uses $|P_c|\lesssim W/z$
and gives $|\dot P_c|\lesssim E z^{-\delta}$.
For $i\ge1$ this bound on $\dot\Lambda[A_i]$ follows
from \eqref{eq:partial-normal-response}. No smallness
of $e_\delta$ is required.

For the operator let $C$ denote $C[A_i]$ for $i\ge1$
and $c^{-1}$ for $i=0$. Multiply the Cartesian operator
by $zW$ and express the second derivatives in scaled
slots. Its coefficients are bounded. In slots containing
a label derivative their variations cost $O(E e_\delta)$,
using $(z/W)\dot\Lambda[A_i]$ for the pure slot
or $(z/W)\dot P_c$ when $i=0$. The variation of the
coefficient of $W\partial_w$ obeys the same bound.
Indeed the chain rule for $q=R$ used in the transport
equation has only one term with $R_{ww}$, multiplied
by $C(dw,dw)=O(W/z)$. Its variation costs
$O(E z^{-\delta}/W)$ before multiplication by $z$.
All the other terms use the mixed and good graph
derivatives displayed there. For slots without a label
derivative the variations cost $O(E(W/z)z^{-\delta})$,
since the supplementary rank-one tensor in $C$
annihilates $dz,d\omega$ and the Cartesian Hessians of
$z,\omega$ in the double radial null direction.
A scaled jet containing a label derivative is
$O(E W/z)$ up to logarithms. A varying jet costs
$O(E z^{-\delta})$. Thus the variation of the scaled
principal expression is $O_{m-2}(E z^{-\delta})$.
The first-jet comparison proves the same for the
scaled quadratic expression, including the row
subtraction when $i\ge1$. Differentiating the mixed
denominator costs $O(E e_\delta)$ against
$S_{i+1}=O(E/z)$ up to losses. The cutoffs are fixed
at the numerical label. Dividing by $W$ in the
scaled equation thus gives
\begin{equation}
 |\dot S_{i+1}|_{m-2}\lesssim_\varepsilon
                  E z^{-\delta+\varepsilon}W^{-1}.
\end{equation}
At $i=a$ we stop after the first line of
\eqref{eq:partial-normal-response}, for which $m-1=j$.

For the two integrations put $S=S_{i+1}$ and $U=U_{i+1}$.
By the common zero extension we have exactly
\begin{equation}
 \dot U_w(z,w)=\int_{z_0}^z\dot S(\eta,w)\,d\eta,\qquad
 \dot U(z,w)=\int_{-\infty}^w\dot U_w(z,v)\,dv .
\end{equation}
For the latter formula the integrand vanishes below
the advanced face since the face moves to smaller labels.
The first integral uses $\delta<1$ and costs at most
$C_\varepsilon E z^{1-\delta+\varepsilon}/W$.
By Lemma~\ref{lem:mixed-primitives-count} this holds
through $m-2$ scaled derivatives.
For $i\ge1$ the cutoff $\chi_i$ gives a sharper
bound near the centre of the transition. A contribution
at $(\eta,w)$ requires $-w\ge 2^i\eta^{\lambda_{\rm c}}$.
This also holds for derivatives of the cutoff and for the
variation at fixed label. Hence, with $a=1-\delta+\varepsilon>0$,
\begin{equation}
 |\dot U_w(z,w)|\lesssim_\varepsilon
    E W^{-1}\min\{z^a,W^{a/\lambda_{\rm c}}\}.
\end{equation}
The same bound holds through $m-2$ scaled orders: an upper
endpoint in $z$ uses $z\dot S$ and its derivatives on the
same support. In particular at bounded negative labels the
derivative is uniformly bounded in $z$. Integrating from
zero at fixed $z$ gives
\begin{equation}
 |\dot U(z,w)-\dot U(z,0)|
 \lesssim_\varepsilon E\,\frac{\lambda_{\rm c}}a
                   (W^{a/\lambda_{\rm c}}-1).
\end{equation}
After division by $r\simeq z$ this oscillation costs
$O(Ez^{-1})$ at bounded labels. The centre value itself
contains the integral over the full negative interval.
For all $i$, integrating $W^{-1}$ over that interval costs
$O(\log(2z))$; a scaled upper derivative cancels $W^{-1}$.
Thus $\dot U=O_{m-2}(E z^{1-\delta})$ up to losses.
Since $\dot r/r=O(E z^{-\delta})$, division
by $r$ proves the induction. In the constant continuation
through zero and the positive taper the multiplier is
fixed in the label coordinates and the same value
comparison holds. In particular at the next step
$\dot A_{i+1}=O_{m-2}(E z^{-\delta})$ up to losses.
This closes the induction for \eqref{eq:partial-normal-response}.
It first estimates the two integrals for $A_i$, then
the equation defining $V_{i+1}$. It never uses the
variation of a later partial sum.

\paragraph{The contribution of each mixed correction.}
A variation of $A_i$ through the common power
$z^{-\delta}$ suffices for the normal coefficient.
To reduce the initial regularity we now keep track of
the label weight in each increment. Put
\begin{equation}
 r_i=2i+20,\qquad t_i=p\big(\lceil r_i/22\rceil-1\big)
           \quad(0\le i\le k).
\end{equation}
Here $r_i$ counts the orders required of the slow
adjustment in the moment calculation, and $22=r_1$.
In particular $t_0=t_1=0$ and $t_2=p$ if $k\ge2$.
The properties needed below are
\begin{equation}\label{eq:label-variation-weights}
     0\le t_i<s_i<1,\qquad
     t_{i+1}<s_i,\qquad t_{i+1}\le p+t_i
\end{equation}
for $1\le i\le k$, omitting the last two inequalities
at $i=k$. Indeed $s_1>p$. For $k>1$ the choice of $k$
gives $s_k\ge s_1+(k-2)3p/4>kp/2$, and affine
interpolation yields $s_i>ip/2$. For $i\ge2$ one has
$\lceil2i/22\rceil\le i/2$ (check $i=2$ separately),
and $t_{i+1}=p\lceil2i/22\rceil$ increases by at most $p$.
In particular at the first step we use the full gain
$p$ even though $p+t_1=t_2$.

For $1\le i\le a\le k$ we claim through $M-2i$
scaled orders, for every $\varepsilon>0$,
\begin{equation}\label{eq:individual-mixed-variation}
 \begin{aligned}
 |\dot S_i|&\lesssim_\varepsilon
            E z^{-\delta+\varepsilon}W^{-1-t_i},\\
 |\dot U_i|+W|\dot U_{i,w}|&\lesssim_\varepsilon
            E z^{1-\delta+\varepsilon}W^{-t_i},\\
 |\dot V_i|&\lesssim_\varepsilon
            E z^{-\delta+\varepsilon}W^{-t_i}.
 \end{aligned}
\end{equation}
The integration behind these weights is explicit.
The time integral of $Ez^{-\delta}W^{-1-t_i}$ is
bounded by $CEz^{1-\delta}W^{-1-t_i}/(1-\delta)$.
On the incoming collar this integral is shorter. For fixed
negative $w$ the extended source vanishes up to the entry
radius $Z_-(w)$ on the late tail. With $W\simeq z^\beta$
and $|w_-(u)|\simeq u^\beta$, one has $Z_-(w)\ge c z$.
For any $0\le\delta\le1$ it follows that
\begin{equation}
 \int_{Z_-(w)}^z \xi^{-\delta}\,d\xi
 \le z^{1-\delta}\log(z/Z_-(w))
 \lesssim z^{1-\delta}\frac{w-w_-(z)}{D}.
\end{equation}
The last comparison follows from $-u w_-'(u)\simeq D$
on this interval. A loss $\xi^\varepsilon$ contributes
at most $z^\varepsilon$. In the subsequent label integral
the same estimate holds with $v$ in place of $w$ for
$w_-(z)\le v\le w$, where $1+|v|\simeq D$.
Consequently the varied numerator satisfies the sharper
collar value bound
\begin{equation}
 |\dot U_i|\lesssim E z^{1-\delta+\varepsilon}D^{-t_i}
              \left(\frac{w-w_-(z)}D\right)^2 .
\end{equation}
This follows by integrating the linear distance factor
against $D^{-1-t_i}\,dv$. The integration constants are
uniform as $\delta$ tends to one relative to the constants
in the source bound. The argument uses the open strip of
zero extension and takes the variation at fixed label.
To retain the distance factor under tangential differentiation,
set $s=(w-w_-)/D$ and change the order of the two integrations.
Equivalently, on the collar write $v=w_-+Dsu$,
$Z=Z_-(v)$ and $\tau=Z+\lambda(z-Z)$. Then
\begin{equation}
 \dot U_i(z,w)=Ds\int_0^1\!\int_0^1
       (z-Z)\dot S_i(\tau,v)\,d\lambda\,du .
\end{equation}
This follows from zero extension before entry. The inverse
face bounds give $z-Z=zsu\,H$, with $H$ bounded in collar
symbols: indeed $z-Z=-Dsu\int_0^1
Z_-'(w_-+\sigma Dsu)\,d\sigma$, and $|Z_-'|\lesssim z/D$.
This representation extends across $s=0$. On the unit square
$\tau\simeq z$, $1+|v|\simeq D$ and all scaled derivatives
of $\tau/z$ and $v/D$ are bounded. Hence
\begin{equation}
 \dot U_i(z,w_-+Ds)=s^2 O_m(Ez^{1-\delta+\varepsilon}D^{-t_i})
\end{equation}
provided the source has $m$ scaled derivatives and the
inverse face has $m+1$. Here tangential fields act at fixed
$s$ and the symbol bound is on the quotient. One $\partial_s$
leaves a factor $s$ and two may remove it within the same
derivative budget. The double integral uses only source
values between entry and observation, including after
commutation.
For the subsequent label integral let
$W_-=1+|w_-(z)|$ and $w_-\le w<0$. The exact weight integral is
\begin{equation}
 \int_W^{W_-}v^{-1-t_i}\,dv
 =W^{-t_i}\int_0^{\log(W_-/W)}e^{-t_i u}\,du
 \le W^{-t_i}\log(W_-/W).
\end{equation}
For $t_i>0$ the last logarithm may be replaced by
$\min(\log(W_-/W),1/t_i)$. Thus on the incoming collar,
where $W\simeq W_-\simeq D$, the integration constant is
bounded uniformly also for $t_i=0$. More precisely the
logarithm is at most $(w-w_-)/W$, so the value estimate
gains the relative distance to the incoming face there.
At fixed numerical label a varied lower limit makes no
contribution, since the integrand vanishes in a neighborhood
of that limit. The estimate concerns the value. A transverse
derivative uses the integrand at the upper endpoint.
For bounded $W$ the first primitive still permits
$\log(W_-/W)=O(\log(2z))$, absorbed by the available power
loss. Thus no extra power loss from label integration is
required on the incoming collar itself.
Here and below we keep all losses as powers of $z$.
In particular the bound on $\dot U_{1,w}$ need not
sacrifice any part of the next label power $p$.

For $i\ge2$ the same source estimate improves the value
at the centre, where $W^{-t_i}$ alone gives no decay.
Indeed $t_i>0$ and the support of $\chi_{i-1}$ gives
$-v\ge 2^{i-1}\eta^{\lambda_{\rm c}}$ on the source
at radius $\eta$. Interchange the two finite integrations
after the zero extension. Then
\begin{equation}
 |\dot U_i(z,0)|\le C_\varepsilon E
  \int_{z_0}^z \eta^{-\delta+\varepsilon}
     \int_{2^{i-1}\eta^{\lambda_{\rm c}}}^\infty
                      (1+s)^{-1-t_i}\,ds\,d\eta
 \le \frac{C_\varepsilon E}{t_i}
       \int_{z_0}^z \eta^{-\delta-\lambda_{\rm c}t_i+\varepsilon}\,d\eta .
\end{equation}
Taking the source loss smaller than the output loss yields,
for each $\varepsilon>0$,
\begin{equation}
 r(z,0)^{-1}|\dot U_i(z,0)|
 \lesssim_{i,\varepsilon} E
 z^{-\min(1,\delta+\lambda_{\rm c}t_i)+\varepsilon}.
\end{equation}
At $\delta+\lambda_{\rm c}t_i=1$ the integral with zero
power loss would be logarithmic. Angular derivatives act
under the integral on its smooth zero extension. Each
$z\partial_z$ derivative after the first acts on the
upper endpoint source and its scaled derivatives, which
satisfy the same label integral bound at $\eta=z$.
Thus the estimate holds at the available tangential orders.
The first mixed correction, with $t_1=0$, retains the
preceding logarithmic estimate.

The source estimate for $i=1$ was proved above.
The differentiated endpoint formulas and
$\dot r/r=O(Ez^{-\delta})$ give the stated bound for
$\dot V_i$ since $d_i>\beta t_i$. In particular the
negative label integral starts at the incoming face.
Reversing the choice of anchor would remove the gain
$W^{-t_i}$ for $i>1$.

On the incoming collar the conversion of this estimate to
fixed physical coordinates preserves the individual gain.
Indeed $W\simeq D$ and, after composition with the graph,
\begin{equation}
 \partial_\xi^q V_i=\dot V_i-(\dot R/R_w)\partial_w V_i .
\end{equation}
The second term costs $C_\varepsilon E^2
z^{-\delta+\varepsilon}D^{-s_i}$ by the unvaried transverse
bound and $|\dot R|\lesssim Ez^{1-\delta}$. Since $s_i>t_i$,
it is bounded by the first majorant in the physical collar
symbols as well. For the actual cutoffs one also retains double vanishing in
the physical variable $y=q/D$. Indeed $R_w\ge1/2$ and
$R(z,w_-)=y_-D$ give $0\le(w-w_-)/D\le2(y-y_-)$.
For $0\le y-y_-\le |y_-|h/8$ it follows that
$w/D\le y_-+3|y_-|h/8$, strictly inside the common zero
strip $w/D\le y_-+|y_-|h/2$. This holds along the whole
adjustment segment, so $\partial_\xi^q V_i$ and its
physical derivatives vanish on this strip. On the rest of
the collar, $(y-y_-)^{-2}$ and its retained derivatives
are bounded by constants depending on the fixed cutoff
width and the order. Consequently, in physical collar
symbols,
\begin{equation}
 \partial_\xi^q V_i=(y-y_-)^2
       O_{M-2i,\varepsilon}(E z^{-\delta+\varepsilon}D^{-t_i}).
\end{equation}
Here the quotient extends by zero across the physical face.
This argument applies to the mixed increments, whose sources
have the common zero strip. The fitted metric itself has
the prescribed exterior trace there.
After summing a finite number of terms,
$\partial_\xi^q A_a=O(Ez^{-\delta+\varepsilon})$ there
through the common retained order. One additional physical
derivative costs at most $D^{-1}$. The density product rule
then gives $D|\partial_\xi^q\partial_j\Phi(A_a)^{j\ell}|
\lesssim E z^{-\delta+\varepsilon}$ through one fewer
order, using the unvaried bounded collar symbols.
Substitution in the fixed-interval integral gives the
same bound $O(Ez^{-\delta+\varepsilon})$ for the variation
of $C_{\rm w}[A_a]-A_a^{-1}$, including the determinant
term. This implication uses the individual variation bounds
only for the terms already constructed on the entire
integration segment. For use at $a=k$ it follows after
the induction below.

To prove the first bound at $i+1$ put
$C_0=c^{-1}$, $C_i=C[A_i]$ and
$\Lambda_i=C_i(dw,dw)$. Let $\mathcal Q_0$ be the
original quadratic term of $c$ and
$\mathcal Q_i=\mathcal Q_*(A_i)$ for $i\ge1$.
For any sequence use $[F]_i=F_i-F_{i-1}$.
On the support of $\chi_i$ at late times the preceding
cutoff is one, including for $i=1$. The defining mixed
equation then gives the identity
\begin{equation}
 \begin{split}
 {\cal E}[A_i]={}&
 C_{i-1}^{ab}\partial_{ab}V_i
       -2 C_{i-1}(dw,dz)U_{i,zw}/r\\
 &+[C^{ab}]_i\partial_{ab}A_i-[{\cal Q}]_i .
 \end{split}
\end{equation}
For the approximate collar let $\eta_{i-1}$ denote
the additional incoming cutoff used to define $V_i$.
The identity on the support of the next numerical
label cutoff has the additional term
\begin{equation}
  (1-\eta_{i-1})\mathscr E_{i-1},
 \qquad
 \mathscr E_0=\mathscr R(c),\quad
 \mathscr E_j=\mathcal E[A_j]\quad(j\ge1).
\end{equation}
Indeed $2C_{i-1}(dw,dz)U_{i,zw}/r$ is
$-\eta_{i-1}\mathscr E_{i-1}$ there, because the
previous tail cutoff is one and the rank-one
modification leaves the mixed coefficient unchanged.
This formula concerns the identity after multiplying
by the next cutoff. At the support of the added term
$A_{i-1}=h_J$ by the choice of the collar used for
the $i$-th primitive. For $i=1$ the same conclusion
uses the reduced defect of $c$ on its initial
approximate collar. Both numerical cutoffs are fixed
under the variation. By \eqref{eq:collar-defect-variation},
multiplication by $zW$ costs at most $CE^{m_J}z^{-A_J}$
for the defect and $CE^{m_J}z^{-A_J+p-\delta}$
for its variation, since $W\simeq D$ on this support.
Divide by $E z^{-\delta}W^{-t_{i+1}}$. The two ratios
are bounded, respectively, by
\begin{equation}
 CE^{m_J-1}z^{-(A_J-\delta-\beta t_{i+1})},\qquad
 CE^{m_J-1}z^{-(A_J-p-\beta t_{i+1})}.
\end{equation}
Since $A_J\ge2$ and $t_{i+1}<1$, the gains exceed
$p$ and $1$, respectively, uniformly for $\delta<1$.
The differentiated reciprocal of the mixed coefficient
costs $O(Ez^{p-\delta})$ and gives the second ratio again.
All scaled derivatives of the numerical cutoffs are bounded
on $W\simeq D$ and their parameter derivatives vanish.

On the bounded initial switching region all asserted
weights are comparable to constants. We estimate the
variation of this identity after multiplication by $zW$.
Below write $e_\delta=z^{1-\delta}/W$ as before.
We use $W/z\lesssim W^{-p}$ and $z^{-d_i}\lesssim W^{-s_i}$.

We estimate the two lines separately.
\begin{itemize}
\item For the first line conjugate by $r$ before varying.
Use the slots $z\partial_z,W\partial_w,\partial_A$
with each resulting jet of $U_i$ divided by $r$.
Once the displayed mixed term is removed, coefficients
of slots with a label derivative are $O(z^{-p})$.
Indeed the pure coefficient costs $z|\Lambda_{i-1}|/W$,
the angular cross term costs $O(z^{-p})$ and the label
drift is estimated by the radial cancellation in the
transport equation. For $C_0$ use the polarized bound
for $P_c$. For $C_j$ the rank-one change enters the
drift through the same pure coefficient, with
$|R_{ww}/R_w|\lesssim W^{-1}$. The coefficients without
a label derivative cost $O(W/z)$, including the radial
zeroth order term. Their respective variations are
$O(E e_\delta)$ and $O(E(W/z)z^{-\delta})$ by the
scaled operator calculation above. In conjugating,
$C^{ab}\partial_a\log r\,\partial_b w$ has variation
$O(E e_\delta/z)$. For the term with no derivatives
on $U_i$ use the Cartesian coefficient of the added
rank-one tensor. Since $X=R_w\partial_q$ at fixed
$z,\omega$, this coefficient on
$\partial_q\otimes\partial_q$ is
\begin{equation}
 R_w^2\Lambda_j-A_j^{-1}(N,N)\qquad(j=i-1).
\end{equation}
Its variation costs $O(E z^{-\delta})$, since
$|\Lambda_j|\lesssim W/z$ absorbs the factor
$e_\delta$ in $\dot R_w$. The Cartesian Hessian of
$r^{-1}$ costs $O(z^{-3})$ and its argument variation
has the additional factor $O(E z^{-\delta})$.
This proves the claimed variation also for the
coefficient $zWr C_j^{ab}\partial_{ab}(r^{-1})$.
Unvaried jets with a label derivative cost
$O(E(W/z)W^{-s_i})$ and the other jets cost
$O(E z^{-d_i})$. All varied jets cost
$O(E z^{-\delta}W^{-t_i})$ by induction.
The varied first line in the scaled equation is thus
bounded by
\begin{equation}
 C E z^{-\delta}(W^{-p-t_i}+W^{-s_i}).
\end{equation}

\item For the second line put $D_i=\Phi(A_i)-\Phi(A_{i-1})$.
The value and good derivative estimates give
\begin{equation}
 \begin{split}
 |D_i|+z|GD_i|&\lesssim E z^{-d_i},\\
 |\dot D_i|+z|G\dot D_i|&\lesssim E z^{-\delta}W^{-t_i},\\
 |\partial_\xi I(D_i)|&\lesssim
 E z^{-1-\delta}W^{-t_i}+E^2z^{-\delta-d_i}/W .
 \end{split}
\end{equation}
Indeed $D_i=\int_0^1D\Phi(A_{i-1}+sV_i)[V_i]\,ds$.
Each varied product contains $\dot V_i$ or an unvaried
$V_i$ times $\dot A_{i-1}$, with the same alternatives
for a good derivative. The second case uses
$z^{-d_i}\lesssim W^{-t_i}$. The last bound is
\eqref{eq:variation-integrand}.
For $i\ge2$ the difference of the numerators
$d_{A_i}R_w^2\Lambda_i$ and $d_{A_{i-1}}R_w^2\Lambda_{i-1}$
is precisely
\begin{equation}
 \int_0^w I(D_i)\,dv+
         (1-\theta)\int_{w_-}^0 I(D_i)\,dv .
\end{equation}
The lower endpoint term vanishes by matching. In the
second integral $W\simeq D$ on the support of $1-\theta$.
Integrating the varied bound, using $t_i<1$, gives
\begin{equation}
 \begin{split}
 |[\Lambda]_i|&\lesssim E(W/z)z^{-d_i},\\
 |\partial_\xi[\Lambda]_i|&\lesssim E\big(
       (W/z) z^{-\delta}W^{-t_i}+z^{-\delta-d_i}\big).
 \end{split}
\end{equation}
Indeed the second term for $\partial_\xi I(D_i)$
integrates to at most
$CE^2 z^{-\delta-d_i}\log(2z)$, absorbed in the
arbitrarily small power loss. For the full integral
the factor $1-\theta$ restricts the observation to
$W\simeq D$.
Differentiating $R_w^{-2}$ costs $O(E e_\delta)$
against a numerator difference of size $O(E(W/z)z^{-d_i})$.
The determinant difference has the bounds for $D_i$,
and $|\dot\Lambda_{i-1}|\lesssim E z^{-\delta}$.
The same calculations hold for all the indicated scaled
derivatives, since the integrations from zero preserve
$W^{1-t_i}$ and the second integrals use the fixed
interval parametrization.

\end{itemize}
For clarity split the Cartesian Hessian as
$\partial^2 A_i=B_i\,dw\otimes dw+P_i$, where
\begin{equation}
 B_i=A_{i,ww}-(R_{ww}/R_w)A_{i,w}.
\end{equation}
The preceding first and second jet calculations yield
\begin{equation}
 \begin{array}{ll}
 |B_i|\lesssim E(zW)^{-1} W^{-p},&
 |\dot B_i|\lesssim E z^{-\delta}/W^2,\\
 |P_i|\lesssim E z^{-2},&
 |\dot P_i|\lesssim E z^{-1-\delta}/W .
 \end{array}
\end{equation}
To verify the variation bounds, let $y^a=(z,\omega^1,\omega^2)$
on an angular chart and denote the Cartesian Hessian by
$\partial^2$. Twice differentiating $q=R(y,w)$ gives
\begin{equation}
 \begin{split}
 R_w\big(\partial^2 w+(R_{ww}/R_w)dw\otimes dw\big)
  ={}&\partial^2q-R_a\partial^2y^a
          -R_{ab}\,dy^a\otimes dy^b\\
    &-R_{aw}(dy^a\otimes dw+dw\otimes dy^a).
 \end{split}
\end{equation}
Denote the tensor in parentheses by $H$. The right side
is $O(z^{-1})$. Indeed $d\omega=O(z^{-1})$,
$\partial^2\omega=O(z^{-2})$, and the Cartesian Hessians
of $q,z$ are $O(z^{-1})$. Their argument variations
gain $O(Ez^{-\delta})$ at fixed numerical labels.
The potentially larger variations are
$\dot{(dw)}=O(E e_\delta)$ and
$\dot R_{aw}\,dy^a=O(E e_\delta/z)$, using
$|\dot R|\lesssim E z^{1-\delta}$ in the scaled derivatives.
Together with the variation of $R_w^{-1}$ these give
$|\dot H|\lesssim E e_\delta/z$. In particular no
variation of $R_{ww}$ occurs in this remainder.

Componentwise the chain rule now reads
\begin{equation}
 \begin{split}
 P_i={}& A_{i,w}H+A_{i,a}\partial^2y^a
      +A_{i,ab}\,dy^a\otimes dy^b\\
      &+A_{i,aw}(dy^a\otimes dw+dw\otimes dy^a).
 \end{split}
\end{equation}
The mixed coefficient $A_{i,aw}dy^a$ is $O(Ez^{-2})$
by the good derivative of the first label derivative.
Its variation costs $O(Ez^{-1-\delta}/W)$.
Varying a covector or $H$ instead costs at most
$CE^2z^{-2}e_\delta$, which fits the same bound.
The purely good terms cost $O(Ez^{-2-\delta})$ after
variation. For $B_i$ the scaled second label derivative
of $\dot A_i$ costs $O(Ez^{-\delta}/W^2)$, and
$\partial_\xi(R_{ww}/R_w)=O(E e_\delta/W)$ multiplies
$A_{i,w}=O(E/z)$. These calculations use at most two
additional scaled derivatives. Finally $dy^a(X)=0$ and
$\partial^2q(X,X)=\partial^2y^a(X,X)=0$ since
$X=R_w\partial_q$ is radial at fixed $z$ and angle.
Thus $H(X,X)=P_i(X,X)=0$ for every adjustment.
Hence
\begin{equation}
 [C^{ab}]_i\partial_{ab}A_i
      =[\Lambda]_i B_i+[A^{-1}]_i^{ab}(P_i)_{ab}.
\end{equation}
The inverse difference has the same bounds as $D_i$.
For $i\ge2$ the two products after differentiation
and multiplication by $zW$ cost in sum at most
\begin{equation}
 C E^2 z^{-\delta}
         \big((W/z)W^{-t_i}+z^{-d_i}\big).
\end{equation}
For example, the factor $W/z$ in $[\Lambda]_i$
cancels the extra $z/W$ in $zW\dot B_i$.
This gives the same weights as for the first line. At $i=1$
use instead $|[\Lambda]_1|\lesssim E(W/z)z^{-p}$
and $|\partial_\xi[\Lambda]_1|\lesssim E z^{-\delta}$.
The first multiplies $\dot B_1$ and the second multiplies
$B_1$, so both terms gain $W^{-p}$.

Finally the Cartesian first jets of $A_i$ and $V_i$
cost $O(E z^{-1} W^{-p})$ and $O(E z^{-1}W^{-s_i})$,
respectively. Their variations cost $O(E z^{-\delta}/W)$
and $O(E z^{-\delta}W^{-1-t_i})$, respectively.
Here the dot acts on the entire Cartesian derivative
evaluated at the moving point. Indeed
\begin{equation}
 \partial V_i=dw\,\partial_w V_i+dz\,\partial_z V_i
                        +d\omega^A\,\partial_A V_i .
\end{equation}
The term from varying $dw$ costs at most
$CE^2 e_\delta z^{-1}W^{-s_i}$, which fits since
$e_\delta=z^{1-\delta}/W$ and $s_i>t_i$.
The angular covector variation costs $O(Ez^{-1-\delta})$.
The derivatives of $\dot V_i$ use the scaled estimate
above and $W\lesssim z$. These arguments hold also
after the retained scaled derivatives.

At $i=1$ estimate $\dot{\mathcal Q}_0$ and
$\dot{\mathcal Q}_1$ separately, since only the
second expression contains the row correction.
In either case differentiation of a first jet costs
$O(E z^{-\delta}/W)$ against $O(E z^{-1}W^{-p})$.
Differentiation of a smooth metric coefficient instead
costs $O(E z^{-\delta})$ against two unvaried jets.
Thus $zW|\partial_\xi[\mathcal Q]_1|\lesssim
E^2 z^{-\delta}W^{-p}$.

For $i\ge2$ write $\mathcal Q_*(h)=B(h)(\partial h,\partial h)$,
absorbing the two row projections into the symmetric
bilinear coefficient. The angle is fixed in the variation,
so $n$ and $R_n$ have zero variation. With
$Y=\partial A_{i-1}$ and $V=V_i$, subtract before varying:
\begin{equation}
 [\mathcal Q]_i=
 B(A_i)(\partial V,2Y+\partial V)
 +\int_0^1 DB(A_{i-1}+sV)[V](Y,Y)\,ds .
\end{equation}
In the first term a varied jet gives, after multiplication
by $zW$, respectively $CE^2z^{-\delta}W^{-p-t_i}$
or $CE^2z^{-\delta}W^{-s_i}$. A varied coefficient
has the additional factor $(W/z)W^{-p}$ relative to
the latter bound, apart from the data factor.
In the integral a varied value $\dot V$ costs at most
$CE^3z^{-\delta}(W/z)W^{-2p-t_i}$. The other terms
retain $V=O(E z^{-d_i})$ and use
$z^{-d_i}\lesssim W^{-s_i}$. Hence in both cases
\begin{equation}
 zW|\partial_\xi[\mathcal Q]_i|
       \lesssim E^2 z^{-\delta}(W^{-p-t_i}+W^{-s_i}).
\end{equation}
The variation of the mixed denominator costs
$O(E e_\delta)$ against $O(E z^{-1}W^{-p-s_i})$
in the source. Collecting all terms gives
\begin{equation}
 W|\dot S_{i+1}|\lesssim_\varepsilon
       E z^{-\delta+\varepsilon}(W^{-p-t_i}+W^{-s_i})
 \lesssim_\varepsilon E z^{-\delta+\varepsilon}W^{-t_{i+1}}
\end{equation}
by \eqref{eq:label-variation-weights}. The second
inequality is valid at equality $t_{i+1}=p+t_i$.
To see that no fixed loss accumulates there, request
each input estimate with loss $\varepsilon/(2a)$,
where $a$ bounds the number of factors in a differentiated
product at this step. Logarithms in the integrations are
absorbed by the remaining $z^{\varepsilon/2}$. The time
integral of $\zeta^{-\delta+\varepsilon}$ up to $z$
is at most $z^{1-\delta+\varepsilon}/(1-\delta)$, and
$W$ is fixed during this integration. No conversion of
a positive power of $z$ into a label weight is made.
The two endpoint formulas in
Lemma~\ref{lem:mixed-primitives-count} preserve the
resulting orders. This proves \eqref{eq:individual-mixed-variation}
by induction, with the losses chosen backwards through
the finite list.

\subsubsection{Choosing the finite correction}
Keep the physical exterior and the cutoff functions
fixed. Write $\mathcal M(K)=J[A_k](0)$ for the moment
at the slow inverse adjustment $K$. We use the
decomposition
\begin{equation}
 \begin{split}
 T_0(K)&=K+d_-^{-1}J[c](0),\\
 T_i(K)&=d_-^{-1}\int_{w_-}^0 I(D_i)\,dv
                                     \qquad(1\le i\le k),\\
 T(K)&=\sum_{i=0}^k T_i(K)=K+d_-^{-1}\mathcal M(K).
 \end{split}
\end{equation}
To evaluate $T_i$ we need only the first $i$ mixed
corrections. In particular $J[A_i](0)$ in the definition
of $\Lambda[A_i]$ uses no later correction. All evaluations
use the same exterior and $d_-$ is independent of $K$.

Put $g_i=p+\beta t_i$. At output order $j\ge n$ we have
\begin{equation}\label{eq:component-response}
 \begin{aligned}
 T_0(0)&=O_j(E z^{-d_{\rm t}+\varepsilon}),\\
 T_i(0)&=O_j(E z^{-p-d_i+\varepsilon}) &&(1\le i\le k),\\
 T_i(K+k_{\rm c})-T_i(K)&=O_j(E z^{-\delta-g_i+\varepsilon})
                                      &&(0\le i\le k)
 \end{aligned}
\end{equation}
provided the two inputs obey the slow bounds through
$j+r_i$ and $k_{\rm c}=O_{j+r_i}(E z^{-\delta})$ with
$\delta_0\le\delta<1$. The first two bounds follow from
the unadjusted face comparison and \eqref{eq:split-prescribed-moment}.
For $i=0$ the term $-d_-k_{\rm c}$ in
\eqref{eq:partial-normal-response} cancels the variation
of $K$ in $T_0$. For $i\ge1$ combine
\eqref{eq:individual-mixed-variation} with
\eqref{eq:variation-integrand}. Integration over the
negative interval costs, up to losses,
\begin{equation}
 \frac{CE}{1-t_i}z^{-1-\delta}D^{1-t_i}
               +CE^2z^{-\delta-d_i}\log(2z).
\end{equation}
The first term has precisely the power $z^{-\delta-g_i}$
and $d_i-g_i=\beta(s_i-t_i)>0$ absorbs the logarithm.
For $i\ge1$ the integrand vanishes throughout a common
exterior collar. Indeed the lower-face displacement is
$O(Ez^{1-\delta})$, while $1/2\le R_w\le2$ gives label
width comparable to $D=z^{1-p}$. Their ratio is
$O(Ez^{p-\delta})$ and $\delta\ge\delta_0>2p$.
Thus every lower endpoint term in the differentiated
integrals vanishes. The order $j+r_i$ is the first
line of the regularity table. The other two lines require
$j+r_i+8$ exterior orders and $j+r_i+24$ data orders,
including the case $i=0$.

The source induction also gives a stronger response for the
later components at the same differentiated orders. Fix
$0<\eta<s_1-p$. In that induction take $t_1=0$ and,
for $i\ge2$, temporarily take
\begin{equation}
 t_i=\min\{(i-1)p,\ s_{i-1}-\eta\}.
\end{equation}
In particular $t_2=p$. Both entries defining $t_{i+1}$
increase by at most $p$ from the preceding pair, since
$s_i-s_{i-1}<p$. Hence $t_{i+1}\le t_i+p$, while
$t_{i+1}\le s_i-\eta<s_i$. These are precisely the two
comparisons used on the differentiated source. Moreover
$s_i-t_i>0$ at every step, as required in the determinant
and moment estimates. With these weights the same proof gives
a gain $p+\beta\min\{(i-1)p,s_{i-1}-\eta\}$ in the last
line of \eqref{eq:component-response} for $i\ge2$.
For each fixed finite construction one can take $\eta$
smaller than all the strict gaps $s_{i-1}-t_i$ for the
original weights. The new gains then dominate the original
ones, since those weights start at zero and increase by at
most $p$ per step. In the update below we retain the original
weights, which record only the gain needed to pay for the
derivatives of each component.

Fix a smooth cutoff $\chi_{\rm c}$ vanishing up to
a sufficiently large $Z_{\rm c}$ and equal to one beyond
$2Z_{\rm c}$. The update $K=\chi_{\rm c}T(K_{\rm old})$ cancels the
moment to leading order, since $T(K)-K=d_-^{-1}\mathcal M(K)$.
Each term gains a different power for a different number
of derivatives. For $m=L-1$ let
\begin{equation}\label{eq:delayed-calibration}
 \begin{aligned}
 h_i&=\min\{m,\lceil r_i/22\rceil\},\qquad K_\ell=0\quad(\ell\le0),\\
 K_\ell&=\chi_{\rm c}
     \sum_{\substack{0\le i\le k\\h_i\le\ell}}
                   T_i(K_{\ell-h_i}),\qquad 1\le\ell\le m .
 \end{aligned}
\end{equation}
Extend each update by zero below the cutoff. The two
terms $T_0,T_1$ use the last available adjustment. For
$m\ge2$ the term $T_2$, when present, uses the preceding
one. Its gain is $p+\beta p$ because $t_2=p$. More
generally the two inequalities that govern the update are
\begin{equation}\label{eq:order-gain-calibration}
 g_i-(h_i-1)\beta p\ge p,\qquad
 r_i\le22h_i\quad\text{if }m\ge2 .
\end{equation}
The first follows from $t_i=p(\lceil r_i/22\rceil-1)$.
For the second we check that $\lceil r_k/22\rceil\le m$
when $m\ge2$. Since $p(1-p/2)\ge3p/4$, all upper
bounds obtained with step $3p/4$ remain valid. Indeed $1-p/2\le\delta_0+(m-1)\beta p$
and $\delta_0<5p/2$ give
\begin{equation}
  k\le 2+\frac43(m+3/2),\qquad
  2k+20\le30+\tfrac83m\le22m.
\end{equation}
If $m=1$, then $\delta_0\ge1-p/2$ implies $p>1/3$
and $s_1\ge\tfrac32(d_1-p)=\delta_0-p/2$.
Hence $k\le2$. All contributions use the zero
adjustment and the largest $r_i$ is at most $24<27$.
This explains the maximum in $N_{\rm ref}(n,p)$.

\paragraph{Decay of the successive adjustments.}
The first evaluation has decay exponent $d_{\rm t}$
before losses. Keep half of its excess over $\delta_0$
at every subsequent step. Put
\begin{equation}
 \begin{split}
 \delta_*&=(d_{\rm t}-\delta_0)/2,\qquad
 j_\ell=n+2k+28+22(m-\ell),\\
 \sigma_\ell&=\delta_*+
     \min\{\delta_0+(\ell-1)\beta p,\ \max(\delta_0,1-p/2)\},
                    \qquad 1\le\ell\le m .
 \end{split}
\end{equation}
The definition of $L$ gives $\sigma_1=\delta_0+\delta_*$
and $\sigma_m=\max(\delta_0,1-p/2)+\delta_*<1$.
Indeed $\delta_0+\delta_*<d_{\rm t}<1$ and
$0<\delta_*=(d_{\rm t}-2p)/8<p/16$.
The input ball still uses the original weight $z^{\delta_0}$.
Each contribution first enters at $\ell=h_i$ with
input zero. We check that the corresponding power in
\eqref{eq:component-response} is at least
$\sigma_{h_i}+\delta_*$. For $i=0$ this is equality.
For $i\ge1$ it suffices to show
\begin{equation}
 p+d_i\ge d_{\rm t}+(h_i-1)\beta p
\end{equation}
since $\delta_0+2\delta_*=d_{\rm t}$. We use
$d_{\rm t}-d_1\le\beta p/4$.
\begin{itemize}
\item For $h_i=1$ use $p+d_1>d_{\rm t}$. For $i=2$
and $h_2=2$ the required difference is $d_2-d_{\rm t}+p^2$.
If $k\ge3$ the equal increments exceed
$\frac{k-2}{k-1}p(1-p/2)\ge3p/8$ by the ceiling formula,
so $d_2>d_1+3\beta p/8>d_{\rm t}$. If $k=2$ then
$p>1/5$. Indeed for $p\le1/5$ one has
$s_1\le p/\beta+p/4\le3p/2$, which forces $k\ge3$.
Thus $p^2>\beta p/4$ when $k=2$.
\item For $i\ge3$ we have $h_i-1\le\lceil2(i-1)/22\rceil
\le(i+1)/4$. The last inequality follows directly at $i=3,4$
and from $1+2(i-1)/22\le(i+1)/4$ for $i\ge5$.
Using the same lower bound $3p/8$ on the increments gives
\begin{equation}
 p+d_i-d_{\rm t}-(h_i-1)\beta p
 \ge p+\beta p\big(3(i-1)/8-1/4-(i+1)/4\big)
 \ge p-\beta p/2>0 .
\end{equation}
\end{itemize}

We specify the bounds on the inputs to the response
estimate, since their available order decreases with
$\ell$. For $E>0$ measure a slow adjustment at order $j$
by the supremum of its scaled derivatives through $j$
multiplied by $z^{\delta_0}/E$. The zero data case
requires no adjustment. Take the response bounds on
the unit ball of this norm at the required input order.
Only the finite set of exponents $\delta=\sigma_a<1$
is needed. Choose a common output loss
\begin{equation}
 0<\varepsilon<\tfrac12\min\left\{
 \delta_*,\ p^2,\ \min_{1\le i\le k}(d_i-g_i)
 \right\}.
\end{equation}
In each mixed variation the label integration uses
$t_i<1$ and the time integration uses $\sigma_a<1$.
Their constants are bounded by the maxima of
$(1-t_i)^{-1}$ and $(1-\sigma_a)^{-1}$ over these
finite lists. For $t_1=0$ reserve half the requested
loss for the logarithm in the negative primitive.
The other input losses can be fixed backwards as for
the unvaried products. In particular we need no
uniform estimate as $\delta$ tends to one.

We prove, with the scaled derivative convention,
\begin{equation}
 |\Delta_\ell|_{j_\ell}\le m^{-1} E z^{-\sigma_\ell},
 \qquad \Delta_\ell=K_\ell-K_{\ell-1}.
\end{equation}
Here the left hand side denotes the pointwise sum
of the absolute values of the scaled derivatives.
Subtract successive updates, including $\ell=1$, to obtain
\begin{equation}
 \Delta_\ell=\chi_{\rm c}\left(
   \sum_{h_i=\ell}T_i(0)+
   \sum_{h_i<\ell}\big(T_i(K_{\ell-h_i})
                         -T_i(K_{\ell-h_i-1})\big)\right).
\end{equation}
For $m\ge2$ the order bound in \eqref{eq:order-gain-calibration}
gives for $\ell\ge h_i$
\begin{equation}
 j_\ell+r_i+24
 \le n+2k+52+22(m-\ell+h_i)\le N_{\rm ref}(n,p).
\end{equation}
For $m=1$ the same conclusion uses $r_i\le27$. The
final metric needs $n+2k+52$ data orders, which also
fit. In the first sum the decay margin over $\sigma_\ell$
is at least $\delta_*$ before losses. In the second sum
$m\ge2$ and the input increment is available through
$j_{\ell-h_i}=j_\ell+22h_i\ge j_\ell+r_i$.
The earlier inputs have at least as many orders.
Since $\sigma_\ell-\sigma_{\ell-h_i}\le h_i\beta p$,
\eqref{eq:order-gain-calibration} gives
$\sigma_{\ell-h_i}+g_i\ge\sigma_\ell+p-\beta p
=\sigma_\ell+p^2$ before losses.
At the input order $j_\ell+r_i$ the two earlier
adjustments and the segment joining them lie in the
unit ball by summing the preceding increments, since
$\sigma_a\ge\delta_0$. Thus the response estimate
applies with a common constant. Take
$\chi_{\rm c}(z)=\chi(z/Z_{\rm c})$ with fixed profile,
so its scaled derivatives are independent of the launch
scale in supremum norm. The response estimates concern
the maps $T_i$ before multiplication by this cutoff.
Increasing $Z_{\rm c}$ once so that
\begin{equation}
 C Z_{\rm c}^{-\min(\delta_*,p^2)+\varepsilon}
                  \le 1/m
\end{equation}
proves the initial and inductive bounds together,
with $C$ including the finite sum and cutoff derivatives.
Below $Z_{\rm c}$ the increments vanish. In particular
the final adjustment lies in the same unit ball at
order $j_m=n+2k+28$. The energy launch can be chosen later.

Finally reconstruct the entire reference with $K_m$,
available through $j_m$. Since $h_i\le m$, the last
update contains $T_i(K_{m-h_i})$ for each $i$. Therefore
\begin{equation}
 \frac{\mathcal M(K_m)}{d_-}
   =(1-\chi_{\rm c})T(K_m)
    +\chi_{\rm c}\sum_{i=0}^k\ \sum_{a=m-h_i+1}^{m}
              \big(T_i(K_a)-T_i(K_{a-1})\big).
\end{equation}
The first term is confined to the bounded launch region
where the divided estimates for $T(0)$ and the increments
give $O_n(E)$, including cutoff derivatives. Beyond
$2Z_{\rm c}$ the cutoff is one. In every summand
$j_a\ge j_m\ge n+r_i$, $m-a\le h_i-1$ and the
sequence $\sigma_a$ increases by at most $\beta p$ per step.
Hence
\begin{equation}
  \sigma_a+g_i
    \ge \sigma_m-(h_i-1)\beta p+g_i
    \ge \max\{\delta_0+p,1+p/2\}+\delta_* .
\end{equation}
This covers $m=1$ as well. Since $\varepsilon<\delta_*/2$,
we obtain, in the tangential symbols of order $n$,
\begin{equation}\label{eq:terminal-moment-margin}
 |\mathcal M(K_m)|_n\lesssim
 E z^{-1-p/2-\delta_*/2-(\delta_0-1+p/2)_+}.
\end{equation}
For $p\ge2/5$ one has $\delta_0>2p\ge1-p/2$.
The schedule then uses a single update ($m=1$): the initial
moment is evaluated at zero adjustment and the residual is
estimated by one application of the response bound to each
component. In particular for $9/20\le p<1/2$ the extra
power $(\delta_0-1+p/2)_+$ is at least $1/8$.
This lower bound concerns the decay exponent; the constants
in the finite response estimates still depend on $p$.
The last strict margin absorbs any fixed power of
$1+\log z$ in the contraction with the prescribed
Hessian, with a constant depending on $p$ and the orders.
Only the moment
updates have used different inputs. All the source,
matching and gauge estimates for the resulting metric
use the complete list computed with $K_m$.

At a given stage bound the input slow symbols divided
by $E z^{-\delta_0}$ by a fixed constant. The same
bound with the larger of the endpoint constants holds
along their straight segment. The graph estimates and
the two collar integrations then have constants depending
only on this bound and the fixed orders, for sufficiently
small $E$. In particular the collar speed and
$|a^{wz}|$ have common positive lower bounds and
$\log(z/Z_-)$ has a common upper bound on the collar
$W\simeq D$. Away from it we use the explicit logarithm.
The response gives the next divided increment bound in terms of
the previous constants. Starting at zero, this defines
a finite list of constants before taking the minimum
of their smallness thresholds. No absorption of the
largest constant into itself is needed. This proves
the uniformity for the data ball and the claimed
regularity bound since $k\le1+\lceil1/p\rceil$
and $L\le2+\lceil1/p\rceil$.

\subsection{The prescribed coefficients and the energy source}

\paragraph{The coefficients of the prescribed metric.}
We verify the bounds for the current with $n\ge N+12$.
After the last primitive we have $n+6$ one-sided
orders, and the zero extensions retain at least
$n$ matching orders. We use $N+4$ scaled derivatives
of each coefficient after forming its indicated
contraction. Below, $O_*(\cdot)$ includes these
derivatives and $\mathcal L=(1+\log z)^C$.
The slow symbols give $g_s-m,zGg_s=O_*(E z^{-p})$.
The positive transition and the negative numerator,
including the collar interpolation, give
\begin{equation}
 c-g_s,\ zG(c-g_s)=O_*(E z^{-b_*}\mathcal L).
\end{equation}
Here $D^{1-p}/z=z^{-b_*}$, $h>b_*$ and $d_1>b_*$.
In particular the value comparison with the free
metric holds also where $q$ is bounded, using only
the undifferentiated free Taylor estimate there.

We separate the estimates according to which derivatives of the metric enter the current.
\begin{itemize}
\item \emph{First derivatives.} For each mixed numerator, including its positive
taper, fix $p<\widehat s_i<s_i$ and put
$\widehat d_i=p+\beta\widehat s_i$. With the losses
chosen sufficiently small we have
\begin{equation}
 \begin{split}
 U_i,\ z\partial_z U_i&=O_*(E z^{1-\widehat d_i}),\\
 (U_i)_w,\ W(U_i)_{ww},\ z(U_i)_{zw}
                      &=O_*(E W^{-\widehat s_i}).
 \end{split}
\end{equation}
For $i=1$ the two source bounds are
$E\xi^{-1-p+\varepsilon}W^{-p}$ and
$E\xi^{-1-(d_1-p)+\varepsilon}$. Their support has
$\xi\ge cW^{1/\beta}$. Integrating each bound gives the
label exponents $p+(p-\varepsilon)/\beta$ and
$s_1-\varepsilon/\beta$. Both exceed $\widehat s_1$
if $\varepsilon<\min\{p,d_1-p,\beta(s_1-\widehat s_1)\}$,
since $d_1<3p-p^2=2p+\beta p$. The same powers bound
$zS_1$ at the upper endpoint. For $i>1$ the source
is supported on $cW^{1/\beta}\le\xi\le C W^{1/\lambda_{\rm c}}$.
Integration against $d\xi/\xi$ therefore costs at most
$C W^{\varepsilon/\lambda_{\rm c}}\log(2W)$ on the
input $E W^{-p-s_{i-1}}$. Choose the effective loss so that
$\varepsilon/\lambda_{\rm c}<p+s_{i-1}-\widehat s_i$
at each of the finitely many steps. The strict margin absorbs
the logarithm. These estimates apply through the retained
orders: label and angular derivatives act under the integral
from fixed $z_0$, while a first $z\partial_z$ gives $zS_i$.
Further scaled derivatives then use the source bounds at the
endpoint. At bounded labels the
first integral converges and the later ones stop at
bounded radius. Integration over the label gives
$D^{1-\widehat s_i}=z^{1-\widehat d_i}$. On the
positive taper a label derivative costs $D^{-1}$
and $z^{1-\widehat d_i}/D=D^{-\widehat s_i}$.
Thus no positive power of $z$ is lost at bounded
labels in the first derivative estimate.

\item \emph{Cartesian Hessian.} Here is the Cartesian Hessian calculation. The chart
bounds imply
\begin{equation}
 \partial_i\partial_j w
   =-(R_{ww}/R_w)w_iw_j+O_*(z^{-1}),\qquad
 R_{ww}=O_*(E W^{-1-p}).
\end{equation}
Indeed twice differentiate $q=R(z,w,\omega)$.
Each mixed angular derivative has a factor $r^{-1}$
and $R_{wA}=O_*(E W^{-p})$. The remaining terms
use $R_{wz}=O_*(E z^{-1-p})$ and the ordinary radial
powers. Write $\gseed=g_s+v/r$. For $v$ the preceding
estimates and the fitted profiles give
\begin{equation}
 \begin{split}
 v,\ z v_z,\ z^2 v_{zz}&=O_*(E z^{1-b_*}\mathcal L),\\
 v_w,\ Wv_{ww},\ z v_{zw}&=O_*(E W^{-p}\mathcal L).
 \end{split}
\end{equation}
For the aligned numerator use $N_w=O_*(E/z)$,
$N_{ww}=O_*(E/(zW))$ and the scalar derivative
bounds. On the positive collar differentiate
$r(e-g_s)$ in the collar symbols. The label
derivative there costs $z^{1-b_*}/D=D^{-p}$.
Hence one may take
\begin{equation}
 H_2=r^{-1}\big(v_{ww}-(R_{ww}/R_w)v_w\big).
\end{equation}
To estimate the remainder componentwise, write $y=(z,\omega)$
and $a=v/r$. After extracting the displayed $H_2$, the chain
rule for $\partial^2 a$ leaves the following terms:
\begin{equation}
 \begin{split}
 &(a_{ww}-v_{ww}/r)\,dw^{\otimes2}
    -(a_w-v_w/r)(R_{ww}/R_w)\,dw^{\otimes2},\\
 &a_w\big(\partial^2 w+(R_{ww}/R_w)dw^{\otimes2}\big)
  +a_{wy^j}(dw\otimes dy^j+dy^j\otimes dw),\\
 &a_{y^iy^j}\,dy^i\otimes dy^j+a_{y^j}\partial^2 y^j .
 \end{split}
\end{equation}
In the first line the $ww$ derivatives of $1/r$ include a term
proportional to $R_{ww}/r^2$. It cancels the corresponding
term in $(R_{ww}/R_w)\partial_w(1/r)$, since
$r=(z-R)/2$. The remaining terms there cost
$C(|v_w|/r^2+|v|/r^3)$.
In the second line the chart remainder costs $O_*(1/z)$,
and each angular covector costs $O_*(1/z)$. In the last
line $\partial^2z=O_*(1/z)$ and
$\partial^2\omega=O_*(1/z^2)$. The bounds on $v$ and its
scaled derivatives thus give $O_*(Ez^{-2}\mathcal L)$ in
each line. Adding the slow Cartesian Hessian preserves this
bound. The same bounds give
$z\partial \gseed=O_*(E W^{-p}\mathcal L)$ and
$\gseed-m,zG\gseed=O_*(E z^{-p})$. In the last estimate the
logarithms are absorbed by $b_*-p>0$.

In the fitted numerator the logarithmic square has
direction $N\otimes N$. Its screen has size $O(z^{-2p})$
in symbols, since the two transverse components of $N$
are $O(z^{-p})$.
More precisely set $T_i=S_i{}^aN_a$. Then
\begin{equation}
 \big(\mathscr S_\omega(N\otimes N)\big)_{ij}
        =T_iT_j-\tfrac12 S_{ij}|T|^2 .
\end{equation}
The graph bounds give $T=O_*(E z^{-p})$.
Since $\partial_w S=0$ at fixed angle and
$N_w=O_*(E/z)$, its label derivative is
$O_*(E^2z^{-1-p})$. This verifies explicitly the
quadratic tilt gain in the screen and the gain when
a label derivative falls on its direction. The same
product identity applies after the retained scaled
commutations. In particular the projected aligned term satisfies
\begin{equation}
 \left|z\partial_w\mathscr S_\omega
           \big((C/r)N\otimes N\big)\right|
 \lesssim E^4\big(z^{-2p}W^{-2p}(1+\log z)
                         +z^{-h-p}+z^{-h-2p}\big).
\end{equation}
The three terms come from $C_w$, differentiation of the
direction and differentiation of $r^{-1}$, respectively,
using $D^{1-2p}=z^{1-h}$. All three are bounded uniformly
in $z$ for fixed $p>0$. For $\mathcal P_\omega F$ the face
derivative estimate gives the bound directly.
The longitudinal and exterior cutoffs
are on $W\simeq D$ and their first jets multiplied by
$z$ have a decreasing power.

\item \emph{Projected derivatives.} For the mixed corrections we need the projected derivative
without a logarithmic loss even at the highest order.
The first integrand vanishes for $w\ge-1$ and the later
ones vanish there by their negative cutoffs. Thus each
numerator is constant in $w$ on a common neighborhood
of zero, including after tangential differentiation.
On the positive side include the taper in $U_i$.
Since $\partial_w r=-R_w/2$ at fixed $z,\omega$,
\begin{equation}
 z\partial_w\mathscr S_\omega V_i
 =\frac zr\mathscr S_\omega (U_i)_w
   +\frac{zR_w}{2r^2}\mathscr S_\omega U_i .
\end{equation}
On the taper the derivative of its cutoff costs
$D^{-1}$ and $z^{1-\widehat d_i}/D=D^{-\widehat s_i}$.
Off the taper the first term vanishes on the constant
extension and has size $O_*(E W^{-\widehat s_i})$
on the negative side. The second costs
$O_*(E z^{-\widehat d_i})$ throughout. Since
$\widehat d_i-\beta\widehat s_i=p$ and $W\lesssim D$,
the sum over the finite list satisfies
\begin{equation}
 z\partial_w\mathscr S_\omega(\gseed-c)
           =O_*(E W^{-p}).
\end{equation}
Here the projection is applied before the scaled
derivatives. Its angular derivatives are bounded and
the estimates on $U_i$ apply to every component.
Together with the fitted bound and $R_w\simeq1$ this gives
\begin{equation}
 |Z^{\le N}(R_w^{-1}\partial_w\mathscr S_\omega\gseed)|
             \le C_N E/z .
\end{equation}
In fact we can keep the full label exponent,
\begin{equation}\label{eq:seed-screen-label}
 \sup_{\rm gap} z W^p
 |Z^{\le N}(R_w^{-1}\partial_w\mathscr S_\omega\gseed)|
 \le C_{N,p} E .
\end{equation}
For the profile use $W^p|F_w|\lesssim E$ and
$|F|/z\lesssim EW^{1-p}/z$. In the aligned term
the weight $W^p$ leaves the factor $W^{-p}$ on
the logarithm with the additional gain $z^{-2p}$
from the two projected normals. The other two terms
have the power $z^{-h}$, with $h>\beta p$.
The slow gradient contributes at most $CEz^{-p^2}$.
On $W\simeq D$ the following estimates avoid placing
a logarithm on the leading collar term.
\begin{itemize}
\item On the incoming collar the value difference
$u_{\rm o}=h_J-\widetilde c$ costs $CEz^{-d_{\rm f}+\varepsilon}$
in scaled derivatives. Its contribution including
differentiation of the cutoff costs
$CEz^{b_*-d_{\rm f}+\varepsilon}$ after multiplying by
$zW^p$, since $zD^{p-1}=z^{b_*}$. Use
$\varepsilon<d_{\rm f}-b_*$. The longitudinal
interpolation contributes zero, since
$\mathscr S_\omega(\chi R_n\Pi_\omega F)=0$ identically
before any angular differentiation.
\item On the free transition the scaled difference
$e-c_{\rm mid}$ is $O(Ez^{-b_*})$ without a loss.
Indeed the free Taylor bound gives precisely this
power, and $2p,h>b_*$. A label derivative of either
the cutoff or the difference costs $D^{-1}$.
The product with $zW^p$ is bounded even at equality.
\end{itemize}
The same reasoning applies to the commuted expressions,
since the projection precedes the commutations and the
derivatives of $R_w^{-1}$ are bounded. In particular
this estimate never differentiates the unprojected
logarithmic term in isolation.

\end{itemize}
Use now the formula for the normal coefficient
throughout the gap. After calibration it gives
\begin{equation}
 \frac zW|\Lambda[\gseed]|
 \lesssim_\varepsilon E
   \big(z^{-b_*+\varepsilon}
        +{\bf1}_{W\simeq D}z^{-\beta-\eta}\big),
 \qquad |J[\gseed](0)|\lesssim E z^{-1-\eta}
\end{equation}
through the same orders. Indeed the only term involving
the moment is supported where $z/W\simeq z^p$.
In fact $\eta=p/2$ by \eqref{eq:terminal-moment-margin}.
Since $b_*>p$ and $\beta>1/2$, taking
$\varepsilon<b_*/2$ gives $\eta_a=p/2$ for the two
bounds together. The characteristic function in the
estimate only records the support of $1-\theta$.
Each differentiated cutoff is estimated before
this restriction.
The identity uses one good derivative of the metric
density, and the two derivatives of the chart needed
for $N_w$ are available with room to spare.

For clarity we assemble the source estimate at the
same orders. On the positive half we can keep the
power of the free transition without loss,
\begin{equation}
 z|\partial(\gseed-c)|\lesssim_\varepsilon E z^{p-d_1+\varepsilon},
 \qquad z^2|{\cal E}[\gseed]|\lesssim E D^{-p}.
\end{equation}
Indeed the free Taylor comparison on the collar is
$O(E z^{-b_*})$ in the scaled symbols without a
logarithm, by integration of the free gradient.
The $q c_1/r$ and $C/r$ terms cost $O(E z^{-2p})$.
The aligned term costs $O(E^2 z^{-h})$ up to logarithms,
where $h>b_*$. Thus the interpolation with $e$ costs
at most $C E(z/D)z^{-b_*}=C E D^{-p}$ in the
normalized equation, also after commutation.
The exponent in this term is exact:
$b_*=p+\beta p$ and $z/D=z^p$, hence
$z^{p-b_*}=D^{-p}$. The other interpolated values
have strict margins. In particular
\begin{equation}
 z^p z^{-2p}=z^{-p}
           =D^{-p}z^{-p^2},\qquad
 z^p z^{-h}=D^{-p}z^{-(h-b_*)}.
\end{equation}
Thus any fixed logarithms in those terms are absorbed
by their positive margins $p^2$ and $h-b_*$.
Likewise the normalized mixed taper has relative
margin $d_1-2p+p^2>p^2$.
Only the free Taylor comparison itself needs its
stated loss-free bound, and that bound is propagated
through the cutoff by the exact first identity.
The part with $c=c_{\rm mid}$ has the better bound
$O(E z^{-2p})$ up to losses. Before the positive taper the numerator of each mixed addition is
$H(z,\omega)=U_j(z,0,\omega)$. This continuation is smooth across
$w=0$: the first source vanishes for $w\ge-1$, and at every later
stage $\chi_j$ vanishes there throughout the time integration
on the late construction ($z_0\ge1$). Thus $U_{j,w}=0$ in a
common neighborhood on the negative side as well. In physical
coordinates the addition is simply $H(t+r,\omega)/r$. Its
flat wave operator is exactly
\begin{equation}
 \Box_m(H/r)=r^{-3}\Delta_{\mathbb S^2}H .
\end{equation}
Indeed the radial part acting on $r(H/r)$ kills every function
of $t+r$ at fixed angle. The central value and its scaled time
and angular derivatives cost $O(Ez^{1-d_j+\varepsilon})$.
Since $r\simeq z$, two Cartesian derivatives of $H/r$ cost
$O(Ez^{-2-d_j+\varepsilon})$, also after the retained scaled
commutations provided the central estimate includes two more
orders. These bounds extend through $w=0$ without a boundary
source. On the taper the scaled
operator $zD L_a$ has bounded coefficients and their
normalized cost is $O(E z^{p-d_1+\varepsilon})$.

For the modified equation put $X=\partial_w|_{z,\omega}$
and split the Cartesian Hessian as
$\partial^2c=B_c\,dw\otimes dw+P^{\rm rem}$ with
$B_c=\partial^2c(X,X)$. Then
\begin{equation}
 (C[\gseed]-c^{-1}):\partial^2c
 =(\Lambda[\gseed]-P_c)B_c+(\gseed^{-1}-c^{-1}):P^{\rm rem}.
\end{equation}
It is important to keep $P_c$ here. The ordinary inverse
of $\gseed$ may contain a mixed addition of size
$O(E z^{-d_1+\varepsilon})$ at $W=1$.
On the positive half $P_c$ vanishes before the free
transition. On the transition and free collar the two
factors satisfy, including the prescribed commutations,
\begin{equation}
 \frac zW|\Lambda[\gseed]-P_c|\lesssim E D^{-p},\qquad
 zW|B_c|\lesssim E D^{-p}.
\end{equation}
Indeed both powers in the normalized $\Lambda$ estimate
strictly exceed $\beta p$ after choosing the loss small.
For $P_c$ we use $z^p z^{-b_*}=D^{-p}$ without loss.
Thus the product in the equation multiplied by $z^2$
costs $CE^2D^{-2p}$. Before the free transition $P_c=0$ and
$zW|B_c|\lesssim E$. In this region the weaker uniform exponent
$\eta_a=p/2$ alone would lose the power $\beta p-p/2>0$
if used over a positive interval of length $O(D)$. Instead
retain the two terms in the integral estimate for $\Lambda$:
\begin{equation}
 z^2|Z^{\le N}(\Lambda[\gseed]B_c)|
 \lesssim_\varepsilon E^2\left(
 z^{-b_*+\varepsilon}
 +{\bf1}_{W\simeq D}z^{-\beta-\eta}\right).
\end{equation}
Indeed the factors $W/z$ and $(zW)^{-1}$ cancel the label
weight in each differentiated product. On a positive slice
the square root of the weighted label volume is $O(D^\kappa)$.
Relative to the allowed power $D^{\kappa-p}$ the two terms
therefore gain $z^{-p+\varepsilon}$ and
$z^{-\beta(1-p)-\eta}$, respectively. Here
$b_*-\beta p=p$. Choosing $\varepsilon<p$ leaves a strict
margin also at the highest retained order.
The complementary Hessian costs $O(E z^{-2})$ up to
losses. For the action on the additions themselves
$C[\gseed]$ is bounded, and $zD C[\gseed]^{ij}\partial_{ij}$
has bounded coefficients on their taper in scaled
coordinates, by the bound on $\Lambda[\gseed]$ there.
Finally the two quadratic terms are bounded separately
by $C E^2 z^{-2}D^{-2p}$ since $d_1-p>\beta p$.
This proves the stated estimate with the exact power.
The taper of a mixed addition has a separate strict
margin. On $W\simeq D=z^\beta$, let
$\chi=\chi(w/D)$ and let $V$ be such an addition, with
$V=O_*(E z^{-d_1+\varepsilon})$.
For the scalar principal operator $P_C=C[\gseed]^{ij}\partial_{ij}$,
the contracted normal bound gives
$|C[\gseed](dw,dw)|\lesssim D/z$ there.
The chart drift and mixed slots then imply
\begin{equation}
 |P_C\chi|\lesssim (zD)^{-1},\qquad
 |[P_C,\chi]V|\lesssim_\varepsilon
                       E z^{-1-d_1+\varepsilon}D^{-1}.
\end{equation}
Indeed for $y=w/D$, with $P_C$ acting on Cartesian components,
\begin{equation}
 \begin{aligned}
 P_C\chi&=\chi''(y)C(dy,dy)+\chi'(y)P_Cy,\\
 P_Cy&=D^{-1}P_Cw-\frac{\beta y}{z}P_Cz
 -\frac{2\beta}{zD}C(dw,dz)
 +\frac{\beta(\beta+1)y}{z^2}C(dz,dz).
 \end{aligned}
\end{equation}
Both drifts are $O(z^{-1})$. In $dy=D^{-1}dw-\beta y\,dz/z$
the double label term costs $D^{-2}O(D/z)$ after contraction.
Thus both coefficients of the cutoff derivatives are
$O((zD)^{-1})$. In $2\chi'(y)C(dy,dV)$ the label derivative
of $V$ costs $O_*(E z^{-d_1+\varepsilon}/D)$ and a good
derivative costs $O_*(E z^{-d_1+\varepsilon}/z)$.
Contracting the two label slots first gives the same
gain $D/z$ through all retained orders. In particular
the calculation also applies to a free interpolation
difference of size $E z^{-b_*}$ in collar symbols,
with $d_1-\varepsilon$ replaced by $b_*$ and no loss.
For the incoming cutoff use the physical argument $y=q/D$.
Since $q=t-r$ and $z=t+r$, their Cartesian Hessians give
\begin{equation}
 P_Cq=-P_Cz=-r^{-1}C^{ij}(\delta_{ij}-\omega_i\omega_j)
\end{equation}
with spatial indices in the contraction. Both drifts are
$O_*(z^{-1})$. For the physical normal coefficient set
$\sigma=R_z\,dz+R_A\,d\omega^A$. The prescribed graph gives
$\sigma=O_*(ED/z)$ in the coframe $dz,z\,d\omega^A$, since
$R_z=O_*(Ez^{-p})$ and $R_A=O_*(ED)$. The definition of
$C=C[\gseed]$ and $dw(X)=1$ give $C(dw,dw)=\Lambda[\gseed]$.
As $dq=R_w\,dw+\sigma$, one has exactly
\begin{equation}
 C(dq,dq)=R_w^2\Lambda[\gseed]
             +2R_w C(dw,\sigma)+C(\sigma,\sigma).
\end{equation}
For the cutoff it suffices to bound the first term by $CE D/z$.
This follows directly from the oriented integral identity, even with
the crude face estimate $|L_-|\lesssim E z^{-p}$ obtained from
the two inverse metrics and boundedness of $N_-$. Indeed the
identity can be written
\begin{equation}
 d_{\gseed} R_w^2\Lambda[\gseed]
   =\int_0^w H_{\gseed}(v)\,dv+
   (1-\theta(w/D))\left(L_-+\int_{w_-}^0 H_{\gseed}(v)\,dv\right).
\end{equation}
Both intervals have length $O(D)$. The value and good derivative
bounds on the density give $|H_{\gseed}|\lesssim E/z$, allowing
a loss smaller than $b_*$ in the stronger estimate above. Each
integral therefore costs $CE D/z$, and $z^{-p}=D/z$ for the
face term. The same calculation through $N$ scaled derivatives
uses the rescaled integral formula above and the face symbol
bounds. The density stays bounded away from zero. The mixed and
final terms in $C(dq,dq)$ cost $CE D/z$ and $CE^2(D/z)^2$
by boundedness of the mixed and tangential coefficients.
This proves $C(dq,dq)=O_*(ED/z)$ for the cutoff without using
the terminal moment gain. That stronger gain is retained for
the normal Hessian term in the equation. Applying the preceding formula for $P_Cy$
with $q$ in place of $w$ now gives
$P_C\chi(q/D)=O_*((zD)^{-1})$. Likewise $C(dy,dV)$
costs $O_*(E z^{-1-d_1+\varepsilon}/D)$: its double label
term gains $D/z$ and every other term contains a good slot.
In particular, after $m$ collar differentiations of the
cutoff defect, the change of variables enters through at
most $m+1$ derivatives of $R$ in $dq$, provided the
contracted coefficients are controlled through $m$.
The Cartesian drift formula eliminates a separate estimate
of the $(m+2)$nd derivatives of $R$ in this calculation.

The flat calculation identifies the leading cutoff error
even when the physical normal contraction vanishes. In fact
$m^{-1}(dq,dq)=m^{-1}(dz,dz)=0$ and $m^{-1}(dq,dz)=-2$.
Writing $r=(z-q)/2$ gives the exact formula
\begin{equation}
 zD\Box_m\chi(y)=4\beta y\chi''(y)
       +\left(4\beta-\frac{2z}{r}
                   -\frac{2\beta yD}{r}\right)\chi'(y).
\end{equation}
On a fixed negative collar interval the limit at fixed $y$
as $z\to\infty$ is $4(\beta y\chi''+(\beta-1)\chi')$.
If this vanished throughout a smooth transition between
two distinct constants, uniqueness for the first order
equation for $\chi'$ away from $y=0$ would force $\chi'=0$
throughout. Thus even the flat cutoff costs order
$(zD)^{-1}$ somewhere on the transition. For a difference $V$ of two profiles there is a shorter
identity for the full flat commutator. Put $U=rV$ and view
$U$ as a function of $z,y,\omega$. Since
$r\Box_m V=-4\partial_z|_q\partial_q U+r^{-2}\Delta_\omega U$
and $\chi$ is radial, one obtains exactly
\begin{equation}
 \frac{rzD}{4}[\Box_m,\chi]V
 =\beta(y\chi')' U
    -\chi'\big(z\partial_z|_y U-2\beta y\partial_y U\big).
\end{equation}
Indeed $\partial_q=D^{-1}\partial_y$ and
$\partial_z|_q=\partial_z|_y-\beta y\partial_y/z$.
The angular Laplacian commutes with the cutoff even for
angularly dependent profiles. This formula identifies the
first derivative combination that must match along with
the numerator $rV$.

For the actual principal tensor the corresponding exact
formula in the same coordinates is
\begin{equation}
 \begin{split}
 rzD[P_C,\chi]V={}&zD\big(\chi'' C(dy,dy)
    +\chi'(P_C y-2 C(dy,dr)/r)\big)U\\
 &+2\chi'\big(D C(dy,dz)\,z\partial_z|_y U
      +zD C(dy,dy)\partial_y U
      +zD C(dy,d\omega^A)\partial_A U\big).
 \end{split}
\end{equation}
This follows by substituting $dV=r^{-1}dU-r^{-2}U\,dr$
in the product rule. In particular
\begin{equation}
 zD C(dy,dy)=\frac zD C(dq,dq)-2\beta y C(dq,dz)
                  +\frac Dz\beta^2 y^2 C(dz,dz).
\end{equation}
Thus the physical normal coefficient enters at scale $z/D$.
For a perturbation $K=C-m^{-1}$ the error relative to the
flat identity is bounded, after normalization by $rzD$, by
\begin{equation}
 C_\chi\big((z/D)|K(dq,dq)|+|K|_{\rm Cart}\big)
  \big(|U|+|z(\partial_z U)_y|+|\partial_y U|
                        +|\nabla_\omega U|\big),
\end{equation}
where $|K|_{\rm Cart}$ is the Euclidean component norm.
Indeed $r\simeq z$, $dr=(dz-dq)/2$, and the Cartesian
Hessians of $q,z$ have size $O(z^{-1})$. The same product
estimate holds after collar differentiations with the orders
distributed between the two factors. This exhibits precisely
which separate derivatives of the profiles enter when the
coefficient differs from the flat one.

Write $g_s^{(0)}=g_0+C(z,\omega)/r$ for the slow metric
before the inverse adjustment and $g_s$ for its adjusted
version. With $u=r(e-m)$ and $c_0=u(0,z,\omega)$, the
numerator of $e-g_s$ at fixed physical coordinates is
\[
 U=r(e-g_s)=u-c_0-qc_1-C-r(g_s-g_s^{(0)}).
\]
Here $C(z,\omega)$ denotes the slow tensor in $g_s^{(0)}$,
whereas the subscript in $P_C$ refers to the principal
tensor $C[\gseed]$. The slow inverse adjustment is
$O_*(E z^{-\delta_0})$, so smooth inversion gives
$r(g_s-g_s^{(0)})=O_*(E z^{1-\delta_0})$.
The preceding commutator estimate therefore yields
\[
 z^2\big|[P_C,\chi](g_s-g_s^{(0)})\big|
 \lesssim E(z/D)z^{-\delta_0}
 = E D^{-p}z^{-(\delta_0-b_*)}.
\]
Since $\delta_0>2p>b_*$, this term retains a strict margin
after all the prescribed collar differentiations.
On either collar put $U_0=u-c_0$. The radial free equation
and the free gradient bound give, at fixed physical $q$,
\begin{equation}
 |\partial_z U_0|\lesssim E D z^{-1-p},\qquad
 |q\partial_q U_0|\lesssim E D^{1-p}.
\end{equation}
Thus the derivative in the flat commutator is exactly
$z\partial_z|_q U_0-\beta q\partial_q U_0$ and costs
$CE(z^{1-2p}+D^{1-p})$. The same two bounds hold in
the differentiated collar symbols by the integral estimates
for $u-c_0$. The terms $qc_1$ and $C$ and their first
scaled derivatives cost $CE z^{1-2p}$. Since
$z^{1-2p}=D^{1-p}z^{-p^2}$, these terms have a strict
margin. Substitution of this numerator into the commutator
gives normalized cost $CE D^{-p}$ for $e-g_s$, including the
variable coefficient error under the stated normal bound.

On the positive collar the aligned numerator defined by
$B_0\log z+J_0+E_0$ reduces to $E_0(z,\omega)$: both label
profiles vanish there. The bound
$|\mathcal U'(v)|\lesssim E\langle v\rangle^{-p}$ gives
$|B_0(w_-)|\lesssim_p E^2 D^{1-2p}$ by direct integration
since $p<1/2$. The same bound holds for the scaled face
derivatives: a derivative of the moving limit costs $O(D)$
and the differentiated integrand there costs $O(E^2 D^{-2p})$
in scaled derivatives. From $zE_0'=-B_0(w_-)$ it follows that
\begin{equation}
 |E_0|+|z\partial_z E_0|\lesssim_p E^2 z^{\beta(1-2p)} .
\end{equation}
The bound persists after angular differentiation under the
integral and after further $z\partial_z$ derivatives within
the orders of the trace. The integration constant from the
fixed switch is absorbed since $\beta(1-2p)>0$. Division by
$r\simeq z$ gives $O_*(E^2z^{-h})$ since
$1-\beta(1-2p)=h$. Thus the positive cutoff acting on this
term contributes $O(E^2 D^{-p} z^{-\beta p})$ in the
normalized equation, with no logarithmic loss. The constant
in the two integrations may grow as $p$ approaches $1/2$.

For the mixed addition the corresponding
positive-side source norm is
therefore at most
\begin{equation}
 CE z^{p-d_1+\varepsilon+\beta\kappa}
   =CE z^{l-(d_1-2p+p^2)+\varepsilon}.
\end{equation}
Since $d_1>2p$, choose
$\varepsilon<d_1-2p+p^2$. The taper contribution
is strictly below the allowed source growth.

\emph{The two equations on the free collar.}
In the mixed construction, on the common collar of the positive face one has
$\gseed=c=e$ and $W\simeq D$. The equality of the metrics
does not imply $C[e]=e^{-1}$, since the density integral
starts at the negative face. We can quantify the difference
without differentiating that lower limit again. With
$X=\partial_w|_{z,\omega}$, the exact identity is
\begin{equation}
 {\cal E}[e]-\mathscr R(e)
 =(\Lambda[e]-P_c)\,X^iX^j\partial_{ij}e
 +\mathbb Q(e)(\partial e,\partial e)-{\cal Q}_*(e).
\end{equation}
Here $\Lambda[e]$ denotes the restriction of $\Lambda[\gseed]$
computed with the entire seed. There are two useful levels of
precision here. For the energy weight alone, the crude integral
bound above gives $|\Lambda[e]|\lesssim E D/z$, and the free
Taylor estimate gives $|P_c|\lesssim E z^{-b_*}\lesssim ED/z$.
The free Hessian is $O(Ez^{-1}D^{-1-p})$ through the auxiliary
commutations. The Cartesian components of $X$ are
$R_w(1,-\omega)/2$ with bounded scaled derivatives. Hence the
product rule at order $N$ gives
\begin{equation}
 z^2\big|Z^{\le N}\big((\Lambda[e]-P_c)
                  X^iX^j\partial_{ij}e\big)\big|
 \lesssim E^2 D^{-p}.
\end{equation}
Indeed each distribution of the derivatives has the same two
weights, whose product is $(D/z)(z^{-1}D^{-1-p})$.
The weighted slice cost is thus $CE^2B^{\kappa-p}=CE^2T^l$,
already admissible for this prescribed source. To obtain the
stronger, decreasing slice bound, use the calibrated estimate:
$W/z\simeq z^{-p}$ and the normalized coefficient gains more
than $\beta p$, so $|\Lambda[e]|\lesssim E z^{-b_*}$.
For the quadratic difference the wave condition need not
hold for $e$. Both $\partial e$ and $\mathcal J(e)$ are
$O_*(E z^{-1}D^{-p})$ by the free gradient estimate
and boundedness of the coefficients of the row projection.
Thus each quadratic term costs $O_*(E^2 z^{-2}D^{-2p})$.
Consequently
\begin{equation}
 z^2|Z^{\le N}({\cal E}[e]-\mathscr R(e))|
 \lesssim E^2 z^{1-b_*}D^{-1-p}=E^2D^{-2p}.
\end{equation}
After multiplication by $T$ in the weighted slice norm
this costs at most $CE^2 B^{\kappa-2p}$, which decreases
since $\kappa<2p$. In the equation for $u$ the change
of the prescribed Hessian contraction cancels the first
term, while the change of the quadratic difference cancels
the other two since $\mathcal Q_*(g)=\mathbb Q(g)(\partial g,\partial g)$. Thus either splitting can be used
on the overlap after commuting the equation of the same
field $u$. No derivative of a characteristic function
of the collar occurs.

On this collar one can identify the part of the free residual
that still costs the limiting power $T^l$. In the physical
variables $(q,z,\omega)$ one has
\begin{equation}
 \mathscr R(e)
  =(e^{-1}-m^{-1})(dq,dq)\,\partial_q^2 e
              +O_*(E^2z^{-2}D^{-2p}).
\end{equation}
Indeed $\Box_m e=0$. Remove $dq\otimes dq\,\partial_q^2e$
from the Cartesian Hessian. Every remaining component costs
$CEz^{-2}D^{-p}$. For a mixed derivative this follows by
writing $(z-1)\partial_z$ as the centred radial boost plus
$(q-1)\partial_q$ and using $|q-1|\lesssim D$.
An angular slot supplies a rotation divided by $r$.
Derivatives of the radial and angular frame contribute
$O(z^{-1})$ times the free gradient. These estimates persist
under the retained collar fields by the differentiated free
bounds. Multiplication by $e^{-1}-m^{-1}=O_*(Ez^{-p})$
and the quadratic gradient estimate give the displayed
remainder. The pure term costs $CE^2z^{-2}D^{-p}$ since
$|\partial_q^2 e|\lesssim Ez^{-1}D^{-1-p}$ and $D=z^{1-p}$.
The critical coefficient can be evaluated at the single label
$w=0$. Indeed, put $\sigma=R_z\,dz+R_A\,d\omega^A$.
The slow null identity $g_s^{-1}(dq-\sigma,dq-\sigma)=0$,
$m^{-1}(dq,dz)=-2$, and $|\sigma|\lesssim Ez^{-p}$ give
$g_s^{-1}(dq,dq)=-4R_z+O_*(E^2z^{-2p})$.
By the free collar comparison the replacement of $e^{-1}$
by $g_s^{-1}$ costs $O_*(Ez^{-b_*})$. Finally,
\begin{equation}
 R_z(z,w,\omega)-R_z(z,0,\omega)
    = w\int_0^1 R_{zw}(z,sw,\omega)\,ds
    =O_*(ED z^{-1-p})=O_*(Ez^{-2p}).
\end{equation}
Scaled label derivatives retain this bound since
$sW(w)\le W(sw)$; tangential derivatives act at fixed label.
As $2p>b_*$ and $z^{1-b_*}D^{-1-p}=D^{-2p}$, it follows that
\begin{equation}
 \mathscr R(e)
 =-4\partial_q\!\left(R_z(z,0,\omega)\,\partial_q e\right)
                      +O_*(E^2z^{-2}D^{-2p}).
\end{equation}
The remainder has decreasing slice weight $B^{\kappa-2p}$.
To estimate the displayed derivative in the current, keep
the transverse derivative on the prescribed field. Indeed its
commuted weighted slice norm is at most $CE^2\tau^{l-1}$,
since $B^{\kappa-p}=T^l$. For $U\ge T$ the corresponding
absolute pairing with the flux obeys
\begin{equation}
 U^{-2l}\int_T^U CE^2\tau^{l-1}F(\tau)\,d\tau
 \le \frac{CE^2}{2l}\big(1-(T/U)^{2l}\big)
                \sup_{T\le s\le U}s^{-l}F(s).
\end{equation}
After Young's inequality this costs any chosen fraction of
the squared weighted supremum plus $C E^4/l^2$, with the
constant depending on that fraction. This uses only first
derivatives of the commuted unknown. Integrating instead in
$q$ at fixed $z,\omega$ would place $\partial_q$ on the
current multiplier $X_* Z^Iu$ as well as on its weight.
At $|I|=N$ the resulting $X_*\partial_q Z^Iu$ has one
derivative beyond the end flux. The absolute pairing above
closes this prescribed collar contribution for every fixed
$l>0$ without estimating that higher derivative.

For the commuted source estimates the coordinate
conversion can be checked directly. Put
$\tau=(z+w)/2$, $\bar r=(z-w)/2$ and
$\bar x=\bar r\omega$. On an angular chart let
$\mathcal A_i=\nabla_{\mathbb S^2}\omega_i\cdot
\nabla_\omega$. The spatial translations and boosts
of these auxiliary Cartesian variables are
\begin{equation}
 \bar\partial_i=\omega_i(\partial_z-\partial_w)
                                     +\bar r^{-1}\mathcal A_i,
 \qquad
 \bar B_i=\omega_i(z\partial_z-w\partial_w)
                                     +(\tau/\bar r)\mathcal A_i .
\end{equation}
Time translation is $\partial_z+\partial_w$ and rotations
have bounded angular coefficients. In the scaled slots
$z\partial_z,W\partial_w,\nabla_\omega$ the coefficients
and their repeated scaled derivatives are bounded.
For example $w/W$ and $1/W$ have these bounds with the
smooth weight used near zero, and $z/\bar r$ is uniformly
bounded on the gap. Induction by the product rule
estimates every word of length $N$ by the scaled
symbol bounds through order $N$. The angular changes
of chart are on a finite covering, so the estimate
is uniform in $\omega$.

For the incoming cutoff one must also differentiate its physical
argument $y=q/D=R(z,w,\omega)/D$ in these auxiliary variables.
On the transition, $|y|\lesssim1$, $W\lesssim D$ and $D=z^\beta$.
In particular the exact boost derivative is
\begin{equation}
 \bar B_i y=\omega_i\left(\frac{zR_z-wR_w}{D}-\beta y\right)
                 +\frac{\tau}{\bar r}\frac{\mathcal A_i R}{D}.
\end{equation}
The characteristic construction supplies these bounds at the
energy order. Indeed $R-w$ and its scaled derivatives are
$O(ED)$ through $m_{\rm f}+3$ orders. Since $|R|/D$ is
bounded on the transition, $|w|/D$ is bounded there too.
All scaled derivatives of $w/D$ are bounded there, using
$W\lesssim D$ and the smooth label weight near zero.
For $(R-w)/D$ the same conclusion follows from the graph
estimate, since each logarithmic $z$ derivative on $D^{-1}$
only multiplies it by $-\beta$. Thus $\chi(R/D)$ has bounded
scaled derivatives through $m_{\rm f}+3$, with every
positive-order derivative supported in the transition.
In the final reconstruction $m_{\rm f}=n+2k+17$ and
$n\ge N+12$. In particular the $N$ commutations of the two
physical cutoff derivatives in $P_C\chi$ lie within the
graph regularity budget. The factor $(zD)^{-1}$ for their
contraction uses the normal coefficient estimate above.

On a slice of constant $\tau$, $z=2\tau-w$ and
$d\bar r=-dw$. Hence the auxiliary volume is exactly
$\bar r^2 |dw|\,d\omega$. The physical volume in the
current is comparable to it by the uniform Jacobian
bounds. As $z\simeq T$ on the gap, the multiplier $T$
in the source norm and the square root of the radial
area supply $T^2$ in total, which cancels the $z^{-2}$
normalization of the pointwise sources.
Thus the positive
cost uses $(\int_0^{CB} f\,dw)^{1/2}\lesssim B^\kappa$.
In particular, the positive gap, including the free
matching collar and the taper of the mixed additions,
contributes at most
\begin{equation}
 T\,(CT)\,(CE T^{-2}B^{-p})\,B^\kappa
       \le CE T^{\beta(\kappa-p)}.
\end{equation}
The loss-free pointwise power is needed on the
part of the positive gap of width $O(B)$.
For the mixed taper the preceding estimate instead
gives the strict factor
$T^{-(d_1-2p+p^2)+\varepsilon}$ relative to $T^l$.
The negative collar requires the estimate for the sum of
the source terms. For example, the bound
$z^2|P_a V|\lesssim E^2D^{-2p}$ for the cutoff aligned
term alone gives only
\begin{equation}
 T\|\sqrt f\,P_a V\|_{L^2(W\simeq B,\,w<0)}
       \lesssim E^2 B^{1/2+b-2p}.
\end{equation}
Indeed the slice measure is comparable to $T^2dw\,d\omega$
and $\sqrt f\simeq B^b$ across a width of order $B$.
For this upper bound to fit $T^l=B^{\kappa-p}$ at
arbitrarily large times one needs $1/2+b\le p+\kappa$.
In particular for $p\le1/6$ this comparison fails, since
$\kappa<2p$ and $b>0$. Smallness of $E$ alone cannot
absorb a positive power of $B$. The required power must
therefore be checked after the normal square is combined
with the aligned correction and the successive mixed
corrections are included. In the combined tail bound the
corresponding integrability condition is
$p+s_k>1/2+b$.
On the negative side use the last mixed source bound
and on the inner annuli use the free estimate. Altogether
\begin{equation}
 \begin{split}
 &T\|\sqrt f\,Z^{\le N}{\cal E}[\gseed]\|_{L^2({\rm gap})}
      +\sum_Q Q^{-\gamma} T R_Q\\
 &\quad\lesssim_\varepsilon E\big(
 T^\varepsilon(1+T^{\lambda_{\rm c}(1/2+b)}+T^{-\lambda_{\rm c} a_-})
                    +B^{\kappa-p}+B^{\kappa-2p}\big).
 \end{split}
\end{equation}
Here $a_-=p+s_k-(1/2+b)>0$ is the tail exponent
computed on the negative half. The decay in the
last label integral is set by its lower limit
$|w|\simeq T^{\lambda_{\rm c}}$.
Keep the cutoff exponent fixed at its value in the reference
construction, $\lambda_{\rm c}=l/(1+2b)$, where $b=b_{\rm w}$.
Thus the central interval costs $T^{l/2}$ before symbol losses.
If the cumulative losses are $W^\delta T^\varepsilon$, the tail
costs $T^{-\lambda_{\rm c}(a_--\delta)+\varepsilon}$.
Taking $\delta\le a_-/4$ and
$\varepsilon\le\min(l/4,\lambda_{\rm c}a_-/4)$ retains at least
half the tail exponent. On the central interval use the bounded
source estimate with time loss at most $l/4$. The choices are
made before constructing the mixed primitives: first the energy
weights, then $\lambda_{\rm c}$, then the smaller losses required
at the preceding steps.
We give the resulting time estimate explicitly, since
the moving cutoff is defined using $z$ while the current
is integrated in $\tau$. At fixed $\tau$ on the negative
half, $z=2\tau+|w|$ and $|w|\le C z^\beta$. For late
launch this implies $2\tau\le z\le3\tau$. Split the
integral at $|w|=2^k(3\tau)^{\lambda_{\rm c}}$. Beyond this value
the last tail estimate applies, including after commutation.
The splitting is made on the already differentiated source.
Denote by $R_-(\tau)$ its full weighted spatial norm on the
negative half, and by $R_{\rm tail}(\tau)$ the restriction
to the outer part of this split. Then
\begin{equation}
 \tau R_-(\tau)\lesssim E\tau^{3l/4},\qquad
 \tau R_{\rm tail}(\tau)\lesssim E\tau^{-\lambda_{\rm c} a_-/2}.
\end{equation}
Indeed the central cost is bounded by
$CE\tau^\varepsilon(1+\tau^{l/2})$. For $k>1$ the tail
has the further gain $\tau^{-\min(p^2/2,\lambda_{\rm c} p^2/16)}$.
In particular, for every $U\ge T$ after launch,
\begin{equation}
 \begin{split}
 \int_T^U \tau^{1-2l}R_-(\tau)^2\,d\tau
 &\lesssim \frac{2E^2}{l}\big(T^{-l/2}-U^{-l/2}\big),\\
 \int_T^U \tau R_{\rm tail}(\tau)^2\,d\tau
 &\lesssim \frac{E^2}{\lambda_{\rm c} a_-}
             \big(T^{-\lambda_{\rm c} a_-}-U^{-\lambda_{\rm c} a_-}\big).
 \end{split}
\end{equation}
For the unweighted energy pairing on the entire interval, Young's
inequality and the pointwise bound on $\tau R_-$ give
\begin{equation}
 \int_T^U R_- F\,d\tau
 \le \frac{l}{8}\int_T^U F^2\,\frac{d\tau}{\tau}
       +\frac{C E^2}{l^2}\big(U^{3l/2}-T^{3l/2}\big).
\end{equation}
Here $F$ is the nonnegative slice flux norm. The difference of
endpoint powers follows by integrating $\tau^{3l/2-1}$ directly.
Consequently, after division by the squared energy weight $U^{2l}$,
the source error is bounded uniformly for $U\ge T$ by
$C E^2 l^{-2}T^{-l/2}$. This gain concerns the negative half
of the matching region.

There are two contributions at the limiting
power $B^{\kappa-p}=T^l$. The positive cutoff costs
$CE T^l$. On the inner annuli the inverse deviation
multiplying the free Hessian costs $CE^2 T^l$ after
summation. More precisely, for $R\ge1$ the free estimate
and $T^{1-p}=B$ give
\begin{equation}
 \sum_{Q\ge RB} Q^{-\gamma} T R_Q
 \lesssim E^2 T^l\big(
       R^{-(1+p-\kappa)}
       +T^{-\beta p}R^{-(2p-\kappa)}\big).
\end{equation}
Indeed the two annular powers are geometric since
$\kappa<2p<1+p$. Only the gradient square gains
$T^{-\beta p}$ uniformly down to $Q\simeq B$.
Taking $R=1$ and including the bounded number of
overlapping annuli with $cB\le Q<B$ proves the required
$CE T^l$ estimate. No symbol loss is taken on either
contribution at the limiting power.
For clarity, let $R_{\rm crit}$ denote the sum of these two slice
norms, including the annular weights above. For $E\le1$ one has
$R_{\rm crit}(\tau)\le CE\tau^{l-1}$. To pair this source
with the flux on $[T,U]$, retain the upper endpoint in the integral:
\begin{equation}
 U^{-2l}\int_T^U R_{\rm crit}(\tau) F(\tau)\,d\tau
 \le \frac{CE}{2l}\big(1-(T/U)^{2l}\big)
       \sup_{T\le s\le U}s^{-l} F(s).
\end{equation}
Thus Young's inequality allocates any fixed fraction $\eta>0$
of the squared weighted supremum to this pairing, at a cost
$C_\eta E^2/l^2$. There is no gain from increasing the launch
time in this estimate. A factor $\tau^\varepsilon$ on either
critical term would cost $U^\varepsilon$.

We record the cost of restoring the subtracted value in
the prescribed source. Use $j_\theta$ from the normal
row identity, with $X=\partial_w|_{z,\omega}$. Since
$dw(X)=1$,
\begin{equation}
 X^iX^j\partial_i\partial_j\gseed
 =\partial_w^2\gseed-\frac{R_{ww}}{R_w}\partial_w\gseed
 =H_2+H^{\rm rem}(X,X).
\end{equation}
The two sides of the last equality cost
$CE(\tau W)^{-1}\mathcal L$ through $N$ fields. For
$j_\theta$ the bound is $CE\tau^{-1-p/2-\delta_*/2}$, since
only $z,\omega$ derivatives act on $J[\gseed](0)$.
The area factor in the spatial norm is $O(\tau)$ and
$\int fW^{-2}\,dw$ is bounded independently of $\tau$.
Thus, abbreviating the norm on the gap by $\|\cdot\|_2$,
\begin{equation}\label{eq:calibrated-moment-energy}
 \int_T^\infty \tau
 \left\|\sqrt f\,Z^{\le N}
    \big(j_\theta X^iX^j\partial_i\partial_j\gseed\big)
           \right\|_2^2\,d\tau
 \lesssim_p E^4 T^{-p-\delta_*/2}.
\end{equation}
Indeed the slice norm is bounded by
$CE^2\tau^{-1-p/2-\delta_*/2}\mathcal L$.
Using $\mathcal L\lesssim_p\tau^{\delta_*/4}$ leaves
the time integral $\int_T^\infty\tau^{-1-p-\delta_*/2}\,d\tau$.
This estimate concerns the prescribed metric alone.
In particular the subtraction at zero can be transferred
to the source without changing either limiting power.

Finally, choose a fixed tail interval for the interpolation
of $F$, then a later common radius on which its tail
identity holds. Define $E_0$ and interpolate $J_0$ in
the same order. Begin the matching and mixed integrations
where both identities hold, using a smooth zero switch
in the mixed sources. Begin the slow adjustments still
later, using the common cutoff $\chi_{\rm c}$ and the
zero extension below $Z_{\rm c}$. These choices depend only on the
uniform face constants. The integrals to infinity in
$c_1$ and $\lambda$ have the uniform differentiated
bounds proved above. Every finite operation on the
resulting launch region preserves the size factor after
subtracting the flat values. This proves the assertion.
\end{proof}

\paragraph{The reference on the initial slice.}
\begin{lemma}[Extension of the reference to complete energy leaves]
\label{lem:reference-complete-leaves}
Use the data and the working exponent of
Proposition~\ref{prop:realization-vacuum-reference},
with the additional finite reserve of the exterior
approximation. The approximate reference extends
to all $t\ge1$ with the prescribed initial metric
and its first time derivative. At output order
$n=N+12$ the extension has at least $N+2$ continuous
Cartesian derivatives across the matching surfaces.
It equals the
finite exterior $h_J$ on the incoming collar and
beyond it at late times, and the free comparison
on the inner side of the positive matching collar.
Writing $e$ for that free comparison, one has
\begin{equation}
 |\gseed-m|\lesssim E(1+t+r)^{-p},\qquad
 |\gseed-e|\lesssim E(1+t+r)^{-p-\beta p/2}.
\end{equation}
The exterior defects satisfy the differentiated
precision bounds of the construction of $h_J$.
In the gap the prescribed source includes the
calibrated wave-condition moment. On the inner
side the source is the reduced defect of $e$.
\end{lemma}

\begin{proof}
Use the fitted metric with the approximate
incoming profile and the calibration based on
that metric. The uniform physical collars
and the support of the corrections, as verified
in Appendix~\ref{app:finite-exterior}, allow the
gap metric to be extended by $h_J$ and by $e$
on its two sides. The equalities hold on open overlaps.
Consequently every Cartesian derivative available on the
pieces agrees on the overlaps. To obtain $N+2$
derivatives of the glued metric one uses the fitted
coefficient bounds through $N+4$ scaled orders,
and the exterior envelope at least through $N+2$
orders. On any compact set the scaled-to-Cartesian
conversion preserves that regularity: the label
Jacobian is separated from zero and all coefficients
through the retained orders are bounded. The inner
piece is the free wave with the original jet.
No differentiations of an interface indicator enter
the commuted equation. The source and moment
bounds on the resulting late gap are those of
the calibrated construction in
Proposition~\ref{prop:realization-vacuum-reference}. In the late exterior region
$B_{\rm e}\gtrsim (1+t+r)^\beta$ by the negative
face and the exterior speed allowance. The seed
comparison and the first linear correction give
$|h_J-e|\lesssim E^2r^{-p}B_{\rm e}^{-p}$ there,
and each subsequent correction has at least
this decay. In the gap the fitted comparison
has exponent $b_*=p+\beta p$ and the corrections
have exponent at least $d_1>2p$, up to the
arbitrarily small losses of the construction.
This yields the stated gain $\beta p/2$ in
the value comparison. The free wave gives
the leading metric bound.

For the bounded-time extension first use $e$
on the inner region and $h_J$ sufficiently
far out. In their overlap on a fixed launch
slab, use a smooth radial switch whose support
where it is nonzero lies inside the domain
of $h_J$. This defines a reference with
the common first Cauchy jet. Interpolate it
in time with the late reference within the
interval where the latter is defined.
The cutoffs can be chosen so the two
references agree with $h_J$ outside a fixed
bounded radius on this time interval.
Consequently all derivatives of the time
switch contribute only on a bounded cylinder,
where the reference deviations and the
interpolation have size $O_S(E)$ at the
retained orders. At larger radii and bounded
times the far comparison supplies the
$O(E^2r^{-2p})$ value gain. These facts give
the initial jet and the pointwise bounds
through the launch without requiring the
late source budget there.
\end{proof}

\part{Global existence and decay}
\section{Energy estimates on complete slices}
\label{sec:energy-complete}
\subsection{The foliation and the energy weights}

\paragraph{Complete energy leaves.}
The unknown metric is a single Cauchy development of the
prescribed data on $\mathbb R^3$. The reference equals $h_J$
on the incoming collar and equals the free comparison on
the inner side. The estimate on each complete leaf combines
the gap and interior current with the exterior comparison.
For the first part, the advanced face contributes the
estimated trace flux. Across the inner interfaces the two
traces are restrictions of one current.

\begin{lemma}[Complete spacelike graphs from a time function]
\label{lem:complete-spacelike-graphs}
Suppose $g$ is uniformly close to $m$ in Cartesian
components and $\tau(1,x)=1$. Assume
$|d\tau-dt|\le \delta$ uniformly on $[1,\infty)\times\RR^3$.
For sufficiently small $\delta$ and metric deviation,
each level is a complete uniformly spacelike graph.
On the full product every inextendible future causal curve
starting on $t=1$ crosses each level $s>1$ exactly once.
On a finite slab the spacelikeness and completeness assertions
apply to the levels whose full graphs are defined there.
\end{lemma}
\begin{proof}
Along each vertical line $\partial_t\tau\ge1-\delta$.
Thus for $s\ge1$ the level is a graph $t=h_s(x)$ with
$|\nabla h_s|\le\delta/(1-\delta)$. The induced quadratic
form on $(dh_s(Y),Y)$ is uniformly comparable to $|Y|^2$.
This proves completeness in the global spatial parametrization.
Likewise $g^{-1}(d\tau,d\tau)=-1+O(\delta+\|g-m\|_\infty)$,
uniformly including the matching regions.

For the crossing assertion parametrize a future causal
curve by $t$. Small metric deviation gives $|dx/dt|\le2$
by the causal vector inequality. Hence $d\tau/dt\ge1-3\delta$
almost everywhere. If $t$ had a finite upper limit, the
spatial Lipschitz bound would give a spatial endpoint in
$\RR^3$. On the full product the curve could then be extended
along the future timelike coordinate line through that point.
Thus $t$ and $\tau$ both tend to infinity, and strict
monotonicity gives the claimed crossing. The graph estimates
on a finite slab use only the metric on that slab.
\end{proof}

The following construction locates the change of slices away
from the cone estimates. Choose a smooth nonincreasing cutoff
$\chi$ on $[0,\infty)$ equal to one on $[0,1]$ and zero
on $[2,\infty)$. For a fixed small $d>0$, set
\begin{equation}
 h(y)=1+\chi(y/d)(\sqrt{1+y^2}-1),
 \qquad t=s h(r/s).
\end{equation}
On $r\le ds$ the leaf is the hyperboloid $t^2-r^2=s^2$.
On $r\ge2ds$ it is the slice $t=s$. The bounds
$|h-1|\le C d^2$ and $|h'|\le Cd$ follow by differentiating
the cutoff on $d\le y\le2d$. Hence
$\partial_s t=h-yh'=1+O(d^2)$ and
$\partial_r t=h'=O(d)$. These graphs form a foliation
and are uniformly spacelike for any metric in a sufficiently
small fixed neighborhood of $m$. In particular the conormal
$dt-h'\,dr$ has inverse metric square bounded above by a
negative constant. The change of time and its inverse have
uniformly bounded first derivatives, with second derivatives
$O(s^{-1})$ in the interpolation region. The same graphs
can be used in the auxiliary coordinates below, which agree
with the physical coordinates where $r\le 2ds$ at late times.

For a scalar wave current $\mathcal P$, use
$\mathcal P^t-h'\omega_i\mathcal P^i$ with the Cartesian
spatial measure and metric volume factor on the graph.
The difference from the constant-time flux is the
integral of the divergence between the graphs, supported
in $r\le 2ds$ with no side flux.

\paragraph{The wave condition for the prescribed metric.}
In constructing the seed we subtracted a value at the
central label to estimate each successive correction.
We now keep the seed fixed and restore this value.
The coefficients for the evolution can then be read
directly from the seed and its wave-condition error.
Let $X=\partial_w|_{z,\omega}$, $N_i=R_w\partial_i w$
and $\Phi(h)=d_h h^{-1}$, with the density in the original
Cartesian coordinates. For a metric $h$ on the gap put
\begin{equation}\label{eq:wave-prescribed-tensor}
\begin{aligned}
 C_{\rm w}[h]&=h^{-1}
 -\frac{X\otimes X}{d_h R_w^2}
       \int_{w_-}^w R_v N_j\partial_i\Phi(h)^{ij}\,dv,
 &\Lambda_{\rm w}[h]&=C_{\rm w}[h](dw,dw),\\
 \mathcal E_{\rm w}[h]&=C_{\rm w}[h]^{ij}\partial_{ij}h-\mathcal Q_*(h).
\end{aligned}
\end{equation}
At fixed physical $q,z,\omega$ the rank-one term has an
equivalent expression with fixed integration limits. Write
$L=(\partial_t-\omega^i\partial_i)/2$, so that $X=R_w L$.
Changing variables $\sigma=R(z,v,\omega)$ in the integral gives
\begin{equation}
 C_{\rm w}[h]-h^{-1}
 =-\frac{L\otimes L}{d_h}
 \int_{y_-D}^{q} N_j(z,\sigma,\omega)
                       \partial_i\Phi(h)^{ij}(z,\sigma,\omega)
                       \,d\sigma .
\end{equation}
Here $N$ is evaluated by the inverse label at $\sigma$.
Both integration limits and $L$ are independent of the
adjustment at fixed physical coordinates. If $I$ denotes
this integral, differentiating its scalar prefactor gives
\begin{equation}
 \partial_\xi^q(I/d_h)=
 \frac1{d_h}\int_{y_-D}^q
 \left((\partial_\xi^q N_j)\partial_i\Phi(h)^{ij}
      +N_j\partial_i(\partial_\xi^q\Phi(h)^{ij})\right)d\sigma
 -\frac{I}{d_h}\,\partial_\xi^q\log d_h .
\end{equation}
In this identity the Cartesian derivatives commute with
variation at the fixed physical point. On the incoming
collar the integration length is $O(D)$. Thus a bound
$O(Ez^{-\delta}/D)$ for the varied integrand gives an
$O(Ez^{-\delta})$ contribution to the varied coefficient.
Applied to the aligned field this costs
$O(E^3 z^{p-\delta}D^{-2p})$ after multiplication by $z^2$,
using its Cartesian Hessian bound. For the centred operator
$C[h]$ one must also differentiate the separate scalar
$\theta(w/D)J[h](0)/d_h$ multiplying $-L\otimes L$.

Here $R_v$ denotes the label derivative at the integration
point. The factors outside the integral are evaluated
at the observation point. If $h$ satisfies the wave
condition, $C_{\rm w}[h]=h^{-1}$ and
$\mathcal E_{\rm w}[h]=\mathscr R(h)$.

\begin{lemma}[From the calibrated reference to the equation of the perturbation]
\label{lem:calibration-to-current}
Let $\gseed$ be the reference of
Proposition~\ref{prop:realization-vacuum-reference},
with $n\ge N+12$. Use the same weights and $l=\beta(\kappa-p)$.
For $z$ sufficiently large the following estimates hold
on the gap:
\begin{equation}\label{eq:restored-row-and-source}
\begin{aligned}
 \frac zW|\mathcal D^{\le N+4}\Lambda_{\rm w}[\gseed]|
    &\lesssim E\big(z^{-p}+W^{-1}z^{-p/2}\big),\\
 T\|\sqrt f\,Z^{\le N}\mathcal E_{\rm w}[\gseed]\|_{L^2({\rm gap})}
       +\sum_Q Q^{-\gamma}T R_Q&\lesssim E T^l.
\end{aligned}
\end{equation}
For a solution $g$ of the reduced equations in wave coordinates,
put $u=g-\gseed$ and $\Delta=\Phi(g)-\Phi(\gseed)$. Then
\begin{equation}\label{eq:wave-perturbation-transfer}
\begin{aligned}
 L_gu&=-\mathcal E_{\rm w}[\gseed]
 -\big(g^{-1}-C_{\rm w}[\gseed]\big)^{ij}\partial_{ij}\gseed
       +\mathcal Q_*(g)-\mathcal Q_*(\gseed),\\
 (g^{-1}-C_{\rm w}[\gseed])(dw,dw)
 &=\left(\frac{d_{\gseed}}{d_g}-1\right)\Lambda_{\rm w}[\gseed]
    +\frac{\mathcal B_-+\mathcal I[\Delta]}{d_gR_w^2}.
\end{aligned}
\end{equation}
Here $\mathcal B_-=\Delta(N,N)|_{w_-}$ and
$\mathcal I[\Delta]=\int_{w_-}^w I(\Delta)\,dv$.
\end{lemma}
\begin{proof}
The density product rule of Section~\ref{sec:successive-corrections}
gives for every $h$
\begin{equation}
 d_hR_w^2\Lambda_{\rm w}[h]=
       \Phi(h)(N,N)|_{w_-}+\int_{w_-}^w I(\Phi(h))\,dv .
\end{equation}
In fact $I$ is linear and
$\partial_w(\Phi(h)(N,N))=R_wN_j\partial_i\Phi(h)^{ij}+I(\Phi(h))$.
Subtract the two identities for $g$ and $\gseed$ before
dividing by $d_gR_w^2$. The wave condition of $g$ gives
the second line of \eqref{eq:wave-perturbation-transfer}.
Subtracting the two metric equations gives the first.

For the seed the formula for $J[\gseed]$ gives exactly
\begin{equation}
 C_{\rm w}[\gseed]=C[\gseed]+j_\theta X\otimes X,\qquad
 \mathcal E_{\rm w}[\gseed]=\mathcal E[\gseed]
                       +j_\theta X^iX^j\partial_{ij}\gseed .
\end{equation}
Equivalently, the numerator of $\Lambda_{\rm w}$ is
$\int_0^w H_{\gseed}(v)\,dv+J[\gseed](0)$. Its first term
is $O(EWz^{-1-b_*+\varepsilon})$ in scaled derivatives.
Take $\varepsilon<b_*-p$. In the second term only
$z,\omega$ derivatives act on the moment, which is
$O(Ez^{-1-p/2-\delta_*/2})$ through order $n$. The factor
$(d_{\gseed}R_w^2)^{-1}$ is bounded at all these
coefficient orders. This proves the first estimate.
By the slice calculation in \eqref{eq:calibrated-moment-energy},
restoring the moment adds at most $C_pE^2T^{-p/2-\delta_*/4}$ to the
second left hand side. In particular it uses no part of
the positive power $T^l$ at the free transition.
Both identities hold before applying any field, and
$C_{\rm w}$ is evaluated only after the finite calibration.
\end{proof}

\paragraph{Bounds on prescribed quantities.}
For the energy estimate we need the graph and collar
bounds, matching through $N+2$ orders and the value
comparison with $e$. In the gap assume the bounds of
Proposition~\ref{prop:realization-vacuum-reference} for
$\gseed-m,G\gseed,\partial\gseed,\partial_w\mathscr S_\omega\gseed$
and the two Cartesian Hessian terms, through $N+4$
scaled derivatives after the indicated contractions.
For the normal coefficient it suffices to have
$(z/W)|\mathcal D^{\le N+4}\Lambda_{\rm w}[\gseed]|
\le CE z^{-\eta_a}$ with any fixed $\eta_a>0$.
Use the second bound of \eqref{eq:restored-row-and-source}
with $0<l<\rho$. The incoming derivative used for transport follows from the
same exterior construction. On its open collar $\gseed=h_J$,
$r\simeq z\simeq T$, $B_{\rm e}\simeq B=T^{1-p}$ and
$\partial_w=R_w\partial_q$. For $h_J-e$ the exterior
derivative estimate, multiplied by $r$, costs
$CE^2 T^{1-p}B^{-1-p}=CE^2 B^{-p}$. For $e-m$ the
corresponding free estimate costs $CE B^{-p}$; differentiating
$r$ instead costs $CE T^{-p}$. These bounds persist for the
$j_0$ fields applied after the contraction: on this collar
$z\partial_z$ at fixed label is a physical radial boost
with bounded coefficient plus translations with coefficients
$O(B)$, while the angular change adds $O(B)\partial_q$.
Each additional physical translation is paid for by $B^{-1}$
in both differentiated estimates. The bounded scaled
derivatives of $R_w$ and $r_w$ therefore give
\begin{equation}
 |\mathcal Z^{\le j_0}\partial_w(r(\gseed-m))|
       \lesssim E(B^{-p}+T^{-p})
\end{equation}
before any estimate for $g-\gseed$ is used. At $N=5$ this
calculation requires at most three physical derivatives
or Lorentz commutations in total.
All constants are uniform on the given
data ball. These conditions can be tested using auxiliary
flat volume before the solution is known.
If $R_a(\tau)$ is the sum of the weighted source
norms, $R_a(\tau)\le CE\tau^{l-1}$. On any truncated
interval $T\le U\le2T$ this gives
\begin{equation}
 \left(\int_T^U \tau R_a(\tau)^2\,d\tau\right)^{1/2}
 \le CE\left(\frac{U^{2l}-T^{2l}}{2l}\right)^{1/2}
 \le C_l E T^l .
\end{equation}

\subsection{The weighted energy estimate}

\paragraph{Dyadic summation of the current.}
\begin{lemma}[Summation of the signed current with a past integral]
\label{lem:dyadic-signed-current}
Let $F$ be a continuous nonnegative slice norm and let
$D(J)^2$ be the integral of a nonnegative locally integrable
function over the interval $J$.
Put $H_J=\int_J F(\tau)^2\,d\tau/\tau$.
Suppose $F(2S)^2+H_{[S,2S]}+D([S,2S])^2\le C_S E^2$.
For each $I=[T,U]$ with $2S\le T\le U\le2T$ in
the interval under consideration, let $J_T\subset[T/2,T]$
be an interval. Suppose that for fixed $p,l,c_0>0$
\begin{equation}\label{eq:dyadic-signed-current}
\begin{aligned}
 F(U)^2+c_0D(I)^2
 &\le F(T)^2+\tfrac l2 H_I+C_l E^2T^{2l}\\
 &\quad +C_l\big(T^{-p/8}D(J_T)^2+T^{-9p/8}H_{J_T}\big).
\end{aligned}
\end{equation}
For $S$ sufficiently large in terms of $C_l,c_0,l,p$,
\begin{equation}
  F(V)^2+H_{[2S,V]}+D([2S,V])^2
               \le C_{S,l}E^2 V^{2l}
\end{equation}
at every time $V\ge2S$ of the interval.
\end{lemma}
\begin{proof}
For $V>2S$ sum \eqref{eq:dyadic-signed-current} with
$T=2^{j+1}S<V$ and $U=\min(2T,V)$, $j\ge0$.
The end fluxes telescope with coefficient one.
The intervals $J_T$ have disjoint interiors and each
lies entirely in the preceding slab, including when
$U=V<2T$. The first lies in $[S,2S]$.
The sum of the forcing powers satisfies
$\sum_j (2^{j+1}S)^{2l}\le V^{2l}/(1-2^{-2l})$.
Choose $S\ge1$ so that
\begin{equation}
 C_l(2S)^{-p/8}\le c_0/2,\qquad
 C_l(2S)^{-9p/8}\le l/2 .
\end{equation}
Put $A=(1+C_l(2S)^{-p/8})C_S+C_l/(1-2^{-2l})$.
The launch interval enters only once. Absorbing the
bulk terms and adding the two contributions to $H$ gives,
for every $2S\le v\le V$,
\begin{equation}
 F(v)^2+\tfrac{c_0}{2}D([2S,v])^2
 \le A E^2 v^{2l}+l H_{[2S,v]} .
\end{equation}
Set $Y(V)=\sup_{2S\le v\le V}v^{-2l}F(v)^2$, finite
by continuity. The factor $l$ is essential since
\begin{equation}
 lH_{[2S,v]}\le \tfrac12 Y(V)(v^{2l}-(2S)^{2l}).
\end{equation}
Dividing by $v^{2l}$ and taking the supremum yields
$Y(V)\le 2AE^2$. Substitution gives
\begin{equation}
 F(V)^2+\tfrac{c_0}{2}D([2S,V])^2\le2AE^2 V^{2l},
 \qquad H_{[2S,V]}\le (A/l)E^2 V^{2l}.
\end{equation}
Thus for $0<l\le1$ the dyadic sum costs at most
$2/l$ in the squared forcing bound, since
$1-2^{-2l}\ge 3l/4$ by concavity. The launch time
and the constants $C_S,C_l$ may themselves depend on $l$.
\end{proof}

\paragraph{Weighted primitives across the cone.}
\begin{lemma}[Weighted primitives across the cone]
\label{lem:vacuum-weighted-primitives}
Let $W=1+|w|$, $B\ge1$, and $L_-,L_+\in[0,CB]$ with
$L_-+L_+>0$. On $J=[-L_-,L_+]$ let $f$ be positive,
with $f\simeq W^{2b}$ on the negative side and
$f\simeq W^{-2\gamma}$ on the positive side,
where $0<b<1/2$ and $\gamma>0$. Assume
$-f'\simeq f/W$. Set $\mathcal VF(w)=\int_{-L_-}^wF(v)\,dv$.
Then
\begin{equation}
 \begin{aligned}
 \|\sqrt f\,\mathcal VF/W\|_{L^2(J)}
    &\lesssim B^{1-b}\|\sqrt{-f'}F\|_{L^2(J)},\\
 \|\sqrt f\,\mathcal VF/W\|_{L^2(J)}
    &\lesssim B^{1/2-b}\|\sqrt f F\|_{L^2(J)}.
 \end{aligned}
\end{equation}
Both inequalities allow a bounded kernel, with the
constant multiplied by its supremum. For the primitive
itself the only contribution requiring these powers of
$B$ is its value at zero. More precisely,
\begin{equation}
 \|\sqrt f\,(\mathcal VF-\mathcal VF(0))/W\|_2
 \lesssim \|\sqrt f F\|_2
 \lesssim B^{1/2}\|\sqrt{-f'}F\|_2 .
\end{equation}
\end{lemma}
\begin{proof}
On either half put $x=|w|$, $P(x)=\int_0^x|F(\pm v)|\,dv$
and $a=b$ or $-\gamma$, respectively on the negative
or positive half. For $L$ the length of that half,
integration by parts gives
\begin{equation}
 (1-2a)\int_0^L(1+x)^{2a-2}P^2\,dx
 \le 2\int_0^L(1+x)^{2a-1}P P'\,dx .
\end{equation}
Indeed $P(0)=0$ and the endpoint at $L$ has favorable
sign. Since $a<1/2$, Cauchy--Schwarz gives the first
centred estimate. The second follows from $f\lesssim B(-f')$.
For the constant part use $\|\sqrt f/W\|_2\lesssim1$ and
\begin{equation}
 |\mathcal VF(0)|\le
 \left(\int_{-L_-}^0\mu^{-1}\,dv\right)^{1/2}\|\sqrt\mu F\|_2 .
\end{equation}
The first factor costs $B^{1-b}$ for $\mu=-f'$ and
$B^{1/2-b}$ for $\mu=f$. Taking absolute values before
this decomposition proves the two original kernel bounds.
These powers cannot be reduced for general inputs on
$[-B,B]$. For $B\ge2$ take $F=\mu^{-1}{\bf1}_{[-B,-B/2]}$.
On $[0,1]$ the output equals the constant integral and
the quotient of norms is bounded below by
$c(\int_{-B}^{-B/2}\mu^{-1})^{1/2}$, giving the same powers.
\end{proof}

\subsection{The commuted energy and normal transport}

\paragraph{The weighted vacuum estimate.}
\begin{proposition}[Weighted vacuum estimate with prescribed reference]
\label{prop:weighted-vacuum-prescribed-reference}
Let $0<p<1/2$, $N\ge5$ and $j_0=\lfloor N/2\rfloor$.
Assume the preceding bounds on the prescribed
quantities and take $E$ sufficiently small. Let $g$
be a vacuum Cauchy development in the prescribed wave
coordinates, and set $u=g-\gseed$. On a common open collar
of the incoming face suppose
\begin{equation}
 |\partial^d Z^Iu|\le CE T^{-A_{\rm e}} B^{-d},
 \qquad B=T^\beta,\quad d+|I|\le N+1,
\end{equation}
in the exterior translation and Lorentz fields,
with $A_{\rm e}\ge2$. Assume also the prescribed exterior derivative
bound $|\mathcal Z^{\le j_0}\partial_w(r(\gseed-m))|
\lesssim B^{-p}+T^{-p}$ at the incoming face,
with $\mathcal Z=\{B_r,\Omega,\partial_w\}$,
$B_r=z\partial_z-w\partial_w$.
Assume on the fixed launch interval
$[S,2S]$ the local metric and reference deviations
are $O_S(E)$ through the required orders and the
launch flux and good derivative norms are $O_S(E)$.
Let
\begin{equation}
 0<\rho\le\rho_*=\min\{p/10,(1/2-p)/(4(1+p))\},
 \qquad 0<l<\rho
\end{equation}
with $l$ as in the prescribed source bound. Write
$F^2$ for the slice energy of $u=g-\gseed$ up to the
incoming face and $D^2$ for its good derivative integral
on the same side. On every interval $[S,V]$
with $V\ge2S$ on which $F(\tau)\le\tau^\rho$ has held,
\begin{equation}
 F(V)^2+\int_{2S}^V F(\tau)^2\,\frac{d\tau}{\tau}
                    +D([2S,V])^2\le C_S E^2 V^{2l}.
\end{equation}
Assume in addition that on the entire advanced end
\begin{equation}
 |\partial^d Z^Iu|\le CE r^{-p}B_{\rm e}^{-q_{\rm e}-d},
 \qquad d+|I|\le N+1,\qquad
 q_{\rm e}=(A_{\rm e}-p)/\beta ,
\end{equation}
and that the launch bounds hold on the complete leaves.
Then the same conclusion holds for the full flux
$F_{\rm all}^2=F^2+F_{\rm e}^2$, including the exterior
bulk with density $B_{\rm e}^{2b-1}|\partial Z^Iu|^2$
in the extended fields, summed through order $N$.
Both estimates are uniform in $V$ and in the data ball.
We work on the branch reached continuously from the
small local solution, with the metric in a fixed
neighborhood of $m$ on which the slice current is
coercive. The estimate strictly improves the assumed
bound for large fixed $S$ and sufficiently small $E$.

\end{proposition}

\begin{proof}
Write $E^{m_J}$ for the size of the incoming error, with
$m_J=1$ under the stated hypothesis and $m_J=2^{J+1}$
when using the exterior comparison. We keep the exponent
$A_{\rm e}$ of the actual comparison throughout the estimate.
The end hypothesis implies the collar bound since
$B_{\rm e}\simeq T^\beta$ and $r\simeq T$ there.

Set
\begin{equation}
 \beta=1-p,\qquad b_0=1-\frac1{2\beta}+\frac{p}{8\beta},
 \qquad \kappa=p+\rho+\frac{p\rho}{2},\qquad
 \gamma=\frac12-\kappa,\qquad d_+=p+\beta p .
\end{equation}
Write $b=b_0$ in the energy weights. The chosen values satisfy
\begin{equation}
  p+\rho<\kappa<\min(1/2,2p),\qquad \rho<\beta\kappa,
  \qquad \gamma=1/2-\kappa .
\end{equation}
For the constructed reference, the positive transition
and the first inner annulus use
$l=\beta(\kappa-p)=\rho-\rho p(1+p)/2$. The negative
transition has $\lambda_{\rm c}(1/2+b)<l$ by the choice in
Proposition~\ref{prop:realization-vacuum-reference}.
Take a smooth positive decreasing weight with
\begin{equation}
 f(w)=
 \begin{cases}
 (1-w)^{2b},&w\le-1,\\
 (1+w)^{-2\gamma},& w\ge1 ,
 \end{cases}
 \qquad -f'\simeq f/W .
\end{equation}
In the interior continue with $f(q)$ after the same
positive collar interpolation. Near the axis use
$q_*=t(1-h(r/t))$, where $h$ is smooth, convex,
constant near zero and equal to $y$ for $y\ge1/2$,
$0\le h'\le1$. Such a function is obtained by integrating
a smooth increasing derivative backwards from $1/2$.
By convexity $h+(1-y)h'\le1$. Thus
$\partial_t q_*\ge|\nabla_x q_*|$, so the derivative
of the decreasing weight has the favorable sign in
flat space, also in the transition. On $r/t\le1/2$
the metric error relative to the weighted current costs
$O(T^{-1}|g-m|)$.

\subsubsection{The energy and the flux across the interfaces}
We specify the currents since their end values enter
the iteration with coefficient one. Keep the physical
angular variable. In the gap use $v=w$. On the inner side
put
\begin{equation}
 v=q+\chi(q/z^\beta)(Q_s-q),\qquad
 \tau=(z+v)/2,\qquad \bar x=(z-v)\omega/2 ,
\end{equation}
where $Q_s$ is the optical label and $\chi$ is one up to
$c_1>y_+$ and zero above $c_2>c_1$. Here $q_+=y_+z^\beta$.
On the exterior side use the same formula with $\chi$
replaced by $\chi_-$, equal to one near $y_-$ and zero
for $q/z^\beta\le y_--\delta$, with $\delta>0$ fixed
within the collar of exterior comparison. Continue $Q_s$
there by the same graph equation. Thus every commutation in $(\tau,\bar x)$ is the same
field on an open neighborhood of each face.
Write ${\bar\partial_t}=\partial_z+\partial_w$ in $(z,w,\omega)$.
Take a smooth cutoff $\chi_+$ in $q/z^\beta$, zero below
$y_+/2$ and one above $3y_+/4$. In the gap set
\begin{equation}
 f_*=(1-\chi_+)f(w)+\chi_+ f(q),\qquad
 X_*={\bar\partial_t}+\chi_+\left(\frac{1-R_z}{R_w}-1\right)\partial_w .
\end{equation}
Indeed $\partial_t z=\partial_t q=1$ at fixed $x$, so
$\partial_t w=(1-R_z)/R_w$. On the inner side use
$X_*=\partial_t$ and $f_*=f(q_*)$. These definitions
coincide on a collar of the face. The graph estimates
give $d\tau=dt+O(\epsilon_1)$ and $X_*=\partial_t+O(\epsilon_1)$
in physical coordinates.

For each Cartesian component $\psi$ of $Z^I u$, $|I|\le N$,
use the same weight $b_\psi=f_*$. In particular the weight
on the inner annuli is $f(q)$ for $r/t\ge1/2$.
Define
\begin{equation}
 \mathbb T^i{}_j[\psi]=g^{ik}\psi_k\psi_j
               -\tfrac12\delta^i_j g^{kl}\psi_k\psi_l,\qquad
 \mathcal P_\psi^i=-b_\psi\mathbb T^i{}_j[\psi]X_*^j,\qquad
 F(\tau)^2=\sum_\psi\int_{\Sigma_\tau}
            \mathcal P_\psi^i\partial_i\tau\,d\mu_\tau ,
\end{equation}
where $dV_g=d\tau\,d\mu_\tau$ and the integral runs from
the axis to the advanced face. In the flat limit the
integrand is $b_\psi(|\partial_t\psi|^2+|\nabla_x\psi|^2)/2$.
Uniform closeness gives equivalence to the weighted
derivative norms with uniform constants.
We use this equivalence only for estimates of errors
and for coercivity.

For $d_g=\sqrt{|\det g|}$ in any chart, the exact identity
is
\begin{equation}
 \partial_i(d_g\mathcal P_\psi^i)
 =-d_g b_\psi(L_g\psi)X_*\psi
 -d_g(\partial_i b_\psi)\mathbb T^i{}_j[\psi]X_*^j
 +\tfrac12 b_\psi\big(\mathcal L_{X_*}(d_g g^{-1})\big)^{ij}
                                      \psi_i\psi_j .
\end{equation}
The Lie derivative acts on a tensor density of weight
one. The scalar wave operator here is the physical
$\Box_g$, equal to $L_g$ in the original wave coordinates.
The identity follows by contracting the divergence of
the scalar stress tensor and differentiating the inverse
and the volume. On $q=q_+$ the traces of $\psi,d\psi$,
the weights, multiplier and volume agree. The two
oriented boundary integrals of this very same current
cancel. On the advanced face the resulting flux is
estimated by the prescribed collar comparison. We
first give the volume estimates with vanishing lower
jets and include the correction terms for the
quantitative trace below. These identities precede every estimate
of the volume terms. In particular no positive part of
a timelike flux is discarded.

For the bulk $D(I)^2$ retain the sum over $\psi$ of
the integrals on $\tau\in I$ of
\begin{equation}
 \frac{b_\psi}{W}\big(|(\partial_z\psi)_w|^2+
                   z^{-2}|(\nabla_\omega\psi)_w|^2\big)
 \quad\text{in the gap},\qquad
 \frac{b_\psi}{1+q}\big(|(\partial_z\psi)_q|^2+
                    r^{-2}|(\nabla_\omega\psi)_q|^2\big)
 \quad\text{inside for }r/t\ge3/4 ,
\end{equation}
with measure $dV_g$. To check the sign, the flat
expression in the auxiliary coordinates is
$\mathbb T^w{}_j {\bar\partial_t}^j=-2|\partial_z\psi|^2
-|\nabla_\omega\psi|^2/(2|\bar x|^2)$.
Thus the decreasing weight contributes negatively to
the divergence. The same formula holds in physical
null coordinates for the inner part. The errors in
this calculation and the deformation are estimated below.

\emph{The independent sources.}
Use the prescribed slice bound for $\mathcal E_{\rm w}[\gseed]$ in the
gap and for $\mathscr R(e)$ on the inner annuli. This
costs $C E T^l$ after integration over the slab.
On the first inner overlap use the free
equation since the reference already equals $e$ there.

\paragraph{Values and the wave-condition row.}
Write $H$ for the square root of the ordinary metric
current with the new weight, so $H\lesssim F$.
On a ray in the gap the square of the radial integration
factor is bounded by
\begin{equation}
 C B^{1-2b}\quad(w\le0),\qquad
 C(B^{1-2b}+W^{1+2\gamma})\quad(w\ge0).
\end{equation}
The integral of these bounds against $-f'$ is $O(B)$.
Consequently the weighted radial inequality with factor
$B$ and the one with output weight $\sqrt{-f'}$ and
factor $B^{1/2}$ both persist. The former follows also
from monotonicity of $f$.

We justify angular evaluation up to the two faces.
On $\tau$ fixed, set $z=2\tau-w$. The physical ratio
$R(z,w,\omega)/z^\beta$ has derivative in $w$ equal to
\begin{equation}
 z^{-\beta}\big(R_w-R_z+\beta R/z\big)\simeq B^{-1}.
\end{equation}
For a fixed $\tau,\omega$, denote the two face labels by
$w_\pm$ and the corresponding values of $z$ by $z_\pm=2\tau-w_\pm$.
Each endpoint is within $CEB$ of its position for $R=w$.
The width of the band admits a sharper comparison:
\begin{equation}
 \big|(w_+-w_-)-(y_+z_+^\beta-y_-z_-^\beta)\big|
 \le C_p E B^{1-p}.
\end{equation}
Indeed, integrate $R_w-R_z-1$ on this same leaf between
the two labels. The transverse Jacobian estimate gives
$|R_w-1|\lesssim_p E(1+|w|)^{-p}$, and
$|R_z|\lesssim E T^{-p}$. Their respective integrals cost
$C_p E B^{1-p}$ and $CEBT^{-p}$. The comparison keeps
the distinct values $z_\pm$ at the physical faces. In
particular, the relative error in their separation is
$O_p(EB^{-p})$, although the displacement of either face
alone may be of order $EB$.
Choose a common interval
beginning below all negative endpoints and ending above
all positive endpoints. At the positive end we can
stay in the overlap where $v=w$, $\gseed=e$ and the
weight is comparable to $f(w)$, since the width of
this overlap is bounded below by a fixed multiple of
$B$. Its energy is included in $F$.

At the negative end multiply an already commuted
component $\varphi=Z^j u$ by $1-\chi_{\rm e}(q/D)$,
where $\chi_{\rm e}$ is one at the face and supported
in the incoming collar. Extend the product by zero
to the left. For $j+2\le N$ the first two angular
derivatives of this product have zero lower trace.
The radial derivative on a leaf is
$\mathfrak D=\partial_w-\partial_z$. The weighted
$L^2(d\mu_\tau)$ norm of $\mathfrak D\Omega^{\le2}$
of the product is at most
\begin{equation}
 C F(\tau)+C E T^{1-A_{\rm e}} B^{b-1/2}.
\end{equation}
Indeed $\mathfrak D$ commutes with the rotations.
An angular derivative of the cutoff is bounded,
and a radial derivative costs $B^{-1}$. On the
support of their derivatives the collar estimate
gives $CE T^{-A_{\rm e}}$ for the values and an
additional $B^{-1}$ for their radial derivatives.
The weighted volume contributes $O(T B^{b+1/2})$
in the norm. This accounts also for the terms in
which only rotations fall on the cutoff. The removed
part is bounded pointwise by the same collar estimate.
Integrating on the common interval and applying
angular Sobolev on whole spheres therefore gives
\begin{equation}
 |Z^j u|\lesssim T^{-1+\rho}
       (B^{1/2-b}+\mathbf1_{w>0} W^{1-\kappa}) .
\end{equation}
Here $F(\tau)\lesssim T^\rho$ and $A_{\rm e}\ge2$.
The bound is $o(T^{-p})$.
We detail how the low row estimate follows before
estimating any ordinary gradient pointwise. Write
$\Delta=\Phi(g)-\Phi(\gseed)$, $Q=\partial_w$,
$B_r=z\partial_z-wQ$, and
$\mathcal Z=\{B_r,\Omega,Q\}$. By the product rule and
the value estimate,
\begin{equation}
 |\mathcal Z^{\le j+1}\Delta|\lesssim U_T(w),\qquad
 U_T(w)=T^{-1+\rho}
       (B^{1/2-b}+\mathbf1_{w>0}W^{1-\kappa}).
\end{equation}
This argument applies whenever $j+3\le N$. Indeed,
the extra field on $\Delta$ is followed by the two
rotations in the estimate of the values. On the auxiliary slices the
same estimate applies through the positive face collar
by angular Sobolev on full spheres. For an observation
at $\tau\ge2S$ the integral at fixed $z$ from $w_-$
to $w$ uses only earlier slices with
$\tau-O(B)\le\tau'\le\tau$, hence $\tau'\ge S$.

In the identity for $(g^{-1}-C_{\rm w}[\gseed])(dw,dw)$ first
write $\Delta=\Delta_{\rm i}+\Delta_{\rm e}$ with the
incoming cutoff of Appendix~\ref{app:finite-exterior}.
Put $\mathcal I=\int_{w_-}^w I(\Delta_{\rm i})\,dv$.
The terms $\mathcal B_-+\mathcal I[\Delta_{\rm e}]$
are bounded by $CE^{m_J}T^{-A_{\rm e}}$, also after
the low commutations. After multiplication by $T/W$
this costs at most $CE^{m_J}T^{1-A_{\rm e}}$. For the radial
estimate used on $\Delta_{\rm i}$, the cutoff transition
adds at most $CE^{m_J}T^{-A_{\rm e}}$ to the commuted pointwise
value estimate: the ordinary derivative of the cutoff
costs $B^{-1}$ and is integrated over a length $O(B)$.
Angular Sobolev uses the same exterior bounds for its
two extra rotations. The hypothesis $A_{\rm e}\ge2$
absorbs this error into the displayed $U_T(w)$.
In the integrand
use $z\partial_z=B_r+v\partial_v$. The terms are
$z^{-1}$ times bounded coefficients multiplying
$\Delta,B_r\Delta,\Omega\Delta,v\partial_v\Delta$.
The coefficients have bounded derivatives under
$B_r,\Omega,Q$ and $v\partial_v$ by the graph estimates.
Commuting $B_r$ or a rotation through the integral
gives the commuted integrand, with the additional
negative of the integrand for $B_r$. The lower
boundary terms of this interior primitive vanish since
$\Delta_{\rm i}$ is zero on a neighborhood of the
incoming face. Integrate the $v\partial_v$ term by parts
after these commutations. For each coefficient $A$,
with $\Delta_{\rm i}$ denoted by $\Delta$ in this calculation,
\begin{equation}
 \int_{w_-}^w A(v)v\partial_v\Delta\,dv
  =A(w)w\Delta(w)
       -\int_{w_-}^w(A(v)+v\partial_vA(v))\Delta(v)\,dv .
\end{equation}
The lower term is zero and
$|A|+|v\partial_vA|\le C$ by the prescribed graph
symbols. This replaces the transverse derivative
in the integral by values of the density difference.
The remaining $B_r$ and angular terms already
contain commuted values covered by $U_T$.
Thus this argument uses the radial value estimate
and its one additional commutation before the
ordinary-gradient inversion. It costs at most a
constant times
\begin{equation}
 T^{-1}\left(W U_T(w)+\int_{w_-}^w U_T(v)\,dv\right).
\end{equation}
For a word containing $Q$, at fixed $(z,\omega)$ the
lower integration limit is independent of the observation
label. Move the $Q$ fields to the left using
$[B_r,Q]=Q$. After the first $Q$ evaluates the
integrand, the remaining word has length at most
$j-1$. The endpoint integrand contains at most one
additional field on $\Delta$, in the form
$B_r\Delta$, $\Omega\Delta$ or $wQ\Delta$.
Thus the endpoint only uses commuted values covered
by $U_T(w)$, with coefficient at most $CT^{-1}W$.
When the remaining fields hit the coefficient $w$,
the result is bounded by the same weight $W$.
For pure boost and angular words the preceding
integration by parts applies after commutation.
The identities for those words follow by extending
the integrand by zero across the incoming face,
so that differentiation of its moving lower limit
gives zero through the retained orders.
Consequently
\begin{equation}
 \frac T W |\mathcal Z^{\le j}\mathcal I|
 \lesssim T^{-1+\rho}B^{3/2-b}/W+U_T(w).
\end{equation}
The negative part of the integral of $U_T$ contributes
$T^{-1+\rho}B^{3/2-b}$ before division by $W$.
For $w>0$ the additional part is bounded by
$CT^{-1+\rho} W^{2-\kappa}$, and after division by
$W$ this is already included in $U_T(w)$. The time
exponents are explicit:
\begin{equation}
 T^{-1+\rho} B^{3/2-b}\le T^{\rho-5p/8},
 \qquad
 U_T(w)\lesssim
 T^{-1+\rho+3p/8}+T^{-p+\rho-\beta\kappa}.
\end{equation}
Both powers in the second estimate improve on $T^{-p}$,
since $1-\rho-11p/8>0$ and $\beta\kappa>\rho$.
The first estimate is a strict negative power since
$\rho\le p/10$.

For the determinant term it is convenient to combine
it with the known coefficient before estimating:
\begin{equation}
 g^{-1}(dw,dw)=\frac{d_{\gseed}}{d_g}\Lambda_{\rm w}[\gseed]+
          \frac{\mathcal I+\mathcal I[\Delta_{\rm e}]+\mathcal B_-}{d_gR_w^2}.
\end{equation}
All multipliers here have bounded low commutations,
using only the value bound and the chart symbols.
The sum of the exterior primitive and the trace contributes
at most $CE^{m_J}T^{1-A_{\rm e}}/W$ after normalization.
We take $\eta_a<A_{\rm e}-1$, reducing the reference gain
if necessary, so this is included in $CT^{-\eta_a}/W$.
The entire prescribed contribution, including the
restored moment, is bounded by $CE T^{-\eta_a}$.
For the constructed reference \eqref{eq:restored-row-and-source}
gives the more precise $CE(T^{-p}+W^{-1}T^{-p/2})$.
More precisely, the estimate before
discarding any label weight is
\begin{equation}
 \frac TW|\mathcal Z^{\le j}(g^{-1}(dw,dw))|
 \lesssim T^{-\eta_a}
       +\frac{T^{\rho-5p/8}}W
       +T^{-1+\rho+3p/8}
       +T^{-p+\rho-\beta\kappa}.
\end{equation}
It follows that any sufficiently small positive $\eta$
below the minimum of $\eta_a$, $5p/8-\rho$,
$1-\rho-3p/8$ and $p+\beta\kappa-\rho$ satisfies
\begin{equation}
          |\mathcal Z^{\le j}(g^{-1}(dw,dw))|
                                  \lesssim W T^{-1-\eta}.
\end{equation}
This derivation uses only metric energies, the prescribed
symbols and the calibrated moment. For $S\le\tau\le2S$
the same bound can be imposed on the fixed launch
cylinder by the final smallness choice.
For the constructed reference one obtains
\begin{equation}
  \frac TW |\mathcal Z^{\le j}(g^{-1}(dw,dw))|
                    \lesssim T^{-p}+T^{-p/2}/W,\qquad j\le N-3 ,
\end{equation}
since $5p/8-\rho>p/2$ and both powers in $U_T(w)$
improve on $T^{-p}$.

\subsubsection{Pointwise estimates near the cone}
Unit interval Sobolev alone would lose $W^\gamma$ here.
We give a preliminary bound sufficient to start transport.
Use words in $B_r,\Omega,\partial_w$ of length $j\le N-3$.
On a positive interval
of length comparable to $Q$, $w\simeq Q\ge1$, the normalized
$L^2(dw/Q)$ norm at each angle of $T\partial Z^j g$ is
bounded by
\begin{equation}
 C_\varepsilon T^\varepsilon(1+T^\rho Q^{-\kappa}).
\end{equation}
For $u$ this follows from $f\simeq Q^{-2\gamma}$
and $d\mu_\tau\simeq T^2\,dw\,d\omega$:
\begin{equation}
 \left(\frac1Q\int_{J\times\mathbb S^2}
                   |T\partial Z^j u|^2\,dw\,d\omega\right)^{1/2}
 \lesssim Q^{\gamma-1/2}
       \|\sqrt f\,\partial Z^j u\|_{L^2(\Sigma_\tau)} .
\end{equation}
Apply angular Sobolev with two rotations, using the
same inequality for the resulting commuted fields.
Since $\gamma=1/2-\kappa$, the coefficient is exactly
$Q^{-\kappa}$. This accounts separately for the radial
interval length, the spherical volume and the energy
weight.
For $\gseed$ use the known symbols. Near the face first choose an angle-independent radial
band $\widetilde J$ of length $O(Q)$ containing the
intervals on the rays being considered.
The common chart and fields extend across the face
and the weight is comparable to $Q^{-2\gamma}$ on
both sides of the band. With $A=T\partial Z^j u$,
angular Sobolev on each full sphere gives
\begin{equation}
 \sup_\omega\frac1Q\int_{J(\omega)} |A(w,\omega)|^2\,dw
 \le \frac C Q\int_{\widetilde J}\int_{\mathbb S^2}
                   \sum_{|I|\le2}|\Omega^I A|^2\,d\omega\,dw .
\end{equation}
This estimates the angle-dependent intervals without
differentiating their endpoints. The two rotations on
$A$ are controlled by the same weighted flux after
commuting with its one Cartesian derivative. One may take a one-sided interval towards
smaller positive labels of length comparable to $Q$,
since the positive face is transverse on these slices.

\paragraph{One radial derivative from the wave equation.}
We give the identity also for the negative entrance,
where it will be used with $|w|\simeq B$. On a band
$1\le |w|\simeq Q\lesssim B$ let $h=g-m$ and use a
fixed chart $x^a=(w,z,\omega^A)$ on the sphere. Put
\begin{equation}
 a^{ab}=g^{-1}(dx^a,dx^b),\qquad
 V_w=z h_w,\qquad V_z=z h_z,\qquad V_A=h_A,
 \qquad B_r=z\partial_z-w\partial_w .
\end{equation}
The components of $h$ are still Cartesian. Since
$\partial_z=(B_r+w\partial_w)/z$, we have
\begin{equation}\label{eq:band-radial-system}
 \begin{aligned}
 z^2 h_{zw}&=(B_r-1)V_w+w\partial_w V_w,&
 z^2 h_{zz}&=(B_r-1)V_z+w\partial_w V_z,\\
 w\partial_w V_z&=(w/z)\big((B_r-1)V_w+w\partial_w V_w\big),&
 w\partial_w V_A&=(w/z)\partial_A V_w .
 \end{aligned}
\end{equation}
Multiplying the reduced equation by $z^2$ gives the
remaining identity
\begin{equation}\label{eq:band-radial-solved}
\begin{aligned}
 \frac zw A_0\, w\partial_w V_w
  ={}& z^2\mathbb Q(g)(\partial g,\partial g)
   -(2a^{wz}+(w/z)a^{zz})(B_r-1)V_w-a^{zz}(B_r-1)V_z\\
  &-2za^{wA}\partial_A V_w-2za^{zA}\partial_A V_z
   -z^2a^{AB}\partial_A V_B\\
  &-z(L_g w)V_w-z(L_g z)V_z-z^2(L_g\omega^A)V_A,\\
 A_0={}&a^{ww}+2(w/z)a^{wz}+(w/z)^2a^{zz}.
\end{aligned}
\end{equation}
On the positive bands, the normal coefficient estimate
and $a^{wz}=-2/R_w+O(T^{-p})$ imply
\begin{equation}
 (z/w)A_0=-4/R_w+O(T^{-\eta}+T^{-p}+Q/T).
\end{equation}
Here $Q/T\lesssim T^{-p}$. Thus the left coefficient
is separated from zero. Its reciprocal and the displayed
linear coefficients are bounded through the same orders
as the normal coefficient estimate. In particular, in
the formula for $R_w L_gw$ obtained by applying $L_g$
to $q=R(z,w,\omega)$, the only second derivative of size
$O(Q^{-1})$ is $R_{ww}$, multiplied by $a^{ww}=O(Q/T)$.
The quadratic term is a sum of products of two $V$'s
with bounded coefficients, since $z\partial h$ is a
bounded linear combination of $V$.

Let $P_i=T\sum_{|I|\le i}|\bar\partial Z^I g|$ with
auxiliary Cartesian translations in the gradient.
On the band this is equivalent to the sum with physical
translations. In the following estimate take the words
in $\mathcal Z=\{B_r,\Omega,\partial_w\}$ and assume
the coefficient bounds through order $j$. For any
$|I|\le j$ we obtain
\begin{equation}\label{eq:band-tame-derivative}
 TQ\big(|\partial_w^2 Z^I g|
       +|(\partial_w-\partial_z)\bar\partial Z^I g|\big)
   \lesssim P_{j+1}+P_{\lfloor j/2\rfloor}P_j .
\end{equation}
Indeed, first solve \eqref{eq:band-radial-solved} and
\eqref{eq:band-radial-system} for $w\partial_w V$.
Apply the word to these first order expressions.
The linear terms contain at most one more radial boost
or rotation. In each quadratic term the orders on the
two gradients add up to at most $j$. To pass to the
slice derivative use
\begin{equation}
 Q(\partial_w-\partial_z)
   =(Q/w)(1-w/z)w\partial_w-(Q/z)B_r .
\end{equation}
The bracket of $w\partial_w$ with $\partial_w$ is
$-\partial_w$ and its other two brackets vanish.
The components $z\bar\partial Z^Ig$ are combinations
of $\mathcal Z^{\le j} V$ with coefficients bounded
also under $w\partial_w$. This follows by commuting
$z\partial_w,z\partial_z,\partial_A$ through the word
and using $z/\bar r=2/(1-w/z)$. Conversely $B_r$ is
$\omega^i\bar B_i$, and rotations span each angular
chart, so the resulting gradients are bounded by the
indicated energy words. When a gradient hits the angular
coefficients in a nonempty word, the factor $z^{-1}$
is paired with the first field of that word. This proves
\eqref{eq:band-tame-derivative} without a prior supremum
bound for any gradient.

At a fixed angle on the slice let $J$ be the chosen
interval of length comparable to $Q$, let
$d\nu=|J|^{-1}dw$, and freeze $T$. The slice tangent in
these variables is $\partial_w-\partial_z$. In the
Cartesian conversion its derivative on each coefficient
costs $O(Q^{-1})$. For any component
$A=T\partial Z^j g$, the interval mean and fundamental
theorem of calculus now give
\begin{equation}
 |A(w)|\le \|A\|_{L^2(d\nu)}
          +C\int_J \big(P_{j+1}+P_j^2\big)\,d\nu .
\end{equation}
This holds at the endpoint of a one-sided interval as
well. In particular if the normalized $L^2$ bounds
through $j+1$ are at most $m$, the right hand side is
$C(m+m^2)$ by Cauchy--Schwarz. This is the reason
that no pointwise gradient estimate is needed to
handle the product of first jets at this step.
With $m\lesssim_\varepsilon T^\varepsilon
(1+T^\rho Q^{-\kappa})$ it gives
$T|\partial Z^j g|\lesssim_\varepsilon T^{2\rho+\varepsilon}$
after reducing the loss in the input estimate.
For bounded and negative labels use a one-sided unit
interval whenever its center is within unit distance
of the incoming face. Equivalently, on an interval
crossing that face extend $(1-\chi_{\rm e})u$ by zero
and retain $\chi_{\rm e}u$ on the collar. The weight
is bounded below on these intervals. For the extended
part use two rotations and a radial derivative along
the slice. At fixed $\tau$ this derivative is
$\partial_w-\partial_z$; it is controlled by the
auxiliary translations. The $L^2(dw\,d\omega)$ bounds
cost $CH/T$ by the radial volume factor. Terms where
a field hits the incoming cutoff, and the collar part
$\chi_{\rm e}u$ itself, use the differentiated exterior
comparison. On a unit interval their pointwise
first-derivative bound is $CE^{m_J}T^{-A_{\rm e}}B^{-1}$,
also after the needed rotations and the radial
derivative. Hence the unit-interval Sobolev bound is
$CH/T+CE^{m_J}T^{-A_{\rm e}}B^{-1}$ uniformly up to the face. The reference first jets cost
$C_\varepsilon E T^{-1+\varepsilon}$ by their symbols.
The auxiliary fields follow by their bounded expansions
in these words.

Choose $2\rho<\rho'<p/2$. The boost identity and the
value bounds give, in the gap,
\begin{equation}\label{eq:vacuum-gap-first-jets}
 |\partial Z^j g|\lesssim T^{-1+\rho'},\qquad
 |G Z^j g|\lesssim T^{-1-p+\rho'} .
\end{equation}
For the perturbation the good bound uses
$T^{-2+\rho}(B^{1/2-b}+W^{1-\kappa})+
T^{-2+\rho'}W$ and the known good symbols.
At positive entry use a one-sided interval of length
$cB$ directed into the gap. The last positive taper
ends strictly before the face. The graph differs from
the unperturbed graph by $O(EB)$, so for fixed small
$c>0$ the interval lies in the common collar where
$\gseed=e$, after reducing $E$. Use the enlarged
angular band only for $u$, and estimate $e$ on each
ray of this collar by its free symbols. This gives
\begin{equation}
 \left(\frac1{|J|}\int_J |T\partial Z^i g|^2\,dw\right)^{1/2}
 \le C_\varepsilon T^\varepsilon
                (B^{-p}+T^\rho B^{-\kappa}),\qquad i\le j+1 .
\end{equation}
The two rotations in the estimate of $u$ bring the order
to $j+3\le N$.
Set $\delta_{\rm in}=\min(\beta p,\beta\kappa-\rho)>0$
and choose $\varepsilon<\delta_{\rm in}/2$.
The entry mean is then at most
$C_\varepsilon T^{-\delta_{\rm in}/2}$.
Increase the fixed launch time so that this is at most
one. The interval variation bound $C(m+m^2)$ is
therefore at most $2Cm$ on this face.
In particular its quadratic term preserves the
decaying entry power. The estimate uses the interval
mean through order $j+1$, while its angular evaluation
uses the two rotations already retained in the low
reserve. The variation proof
therefore gives strictly decreasing entry bounds,
also for the difference from $\gseed$. The scaled value at
entry costs $O(T^\rho B^{-\kappa})$ for $u$.
We now obtain the low estimates needed for the
commuted current directly from the equation of $g$.

\paragraph{Radial and angular regularity at the last two orders.}
For five or six commutations put $j=N-2$. We need an
estimate for the values through order $j+1$ and the
first derivatives through order $j$. Two rotations
after a radial differentiation in both estimates
would cost an extra field. We use the two kinds of
regularity together.

\begin{lemma}[Evaluation on a spherical band]\label{lem:spherical-band}
On a unit interval in $s$ times the unit sphere, let
$A$ be a smooth function. Uniformly up to either endpoint,
\begin{equation}
 \sup_s\|A(s)\|_{H^{3/2}_\omega}
 \lesssim \|A\|_{L^2_sH^2_\omega}
             +\|\partial_s A\|_{L^2_sH^1_\omega}.
\end{equation}
Moreover, for $0<h\le1$,
\begin{equation}
 \|A\|_\infty\lesssim h^{-1/2}\|A\|_{L^2_sH^2_\omega}
             +h^{1/2}\|\partial_s A\|_{L^2_sL^6_\omega}.
\end{equation}
\end{lemma}
\begin{proof}
For a spherical harmonic coefficient $a(s)$ of frequency
$\lambda=(1+\ell(\ell+1))^{1/2}$, integrate the derivative
of $|a|^2$ from a point at which $|a|^2$ is at most its
mean. Then
\begin{equation}
 \lambda^3\sup |a|^2\lesssim
       \lambda^4\|a\|_2^2+\lambda^2\|a'\|_2^2.
\end{equation}
Summation proves the first assertion. For the second,
first take $h=1$. Fix $s$ and average over nested intervals at $s$ of
lengths $a=2^{-j}$, starting with the full interval.
Write $M$ for the right hand side of the second estimate.
The difference $V$ of consecutive averages satisfies
\begin{equation}
 \|V\|_{L^6_\omega}\lesssim a^{1/2}M,\qquad
 \|V\|_{W^{1,6}_\omega}\lesssim a^{-1/2}M .
\end{equation}
Use the fundamental theorem of calculus for the first
bound and $H^2\subset W^{1,6}$ on the sphere for the
second. Averaging $V$ on a spherical disk of radius $a$
and applying Morrey's inequality gives
\begin{equation}
 \|V\|_\infty\lesssim
 a^{-1/3}\|V\|_6+a^{2/3}\|\nabla_\omega V\|_6
 \lesssim a^{1/6}M .
\end{equation}
These differences are summable and the full average
is bounded in $H^2_\omega$ by $M$. Rescale any subinterval
of length $h$ containing $s$ to the unit interval.
The two norms acquire the factors $h^{-1/2}$ and $h^{1/2}$,
respectively, also at the endpoints.
\end{proof}

We apply the lemma with $N=5,6$ and $j=N-2$. Write $\varepsilon$
for an arbitrarily small positive loss, fixed after
$\rho'$ is chosen.
\begin{itemize}
\item \emph{Values at order $j+1$ and the normal coefficient at order $j$.}
For a word of length $j+1$ put
$A=(1-\chi_{\rm e})Z^{j+1}u$ with the same zero extension
as in the radial estimate. One rotation gives
$\|A(w)\|_{H^1_\omega}\lesssim U_T(w)$ on each sphere.
On any band of unit length we also have
\begin{equation}
 \|A\|_{L^2_w H^2_\omega}
       +\|\mathfrak D A\|_{L^2_w H^1_\omega}
                    \lesssim T^\rho B^\gamma .
\end{equation}
Indeed the second rotation of $Z^{j+1}u$ is bounded by
$CT|\bar\partial\Omega Z^{j+1}u|$ since the auxiliary
radius is comparable to $T$. The radial derivative
of $\Omega Z^{j+1}u$ is a combination of the same energy
derivatives. Use $f\gtrsim B^{-2\gamma}$ and the
radial volume factor $T^2$. The lower derivatives
follow from the radial bound. Terms on the cutoff
use the collar comparison. The first estimate of
Lemma~\ref{lem:spherical-band} therefore gives
$\|A(w)\|_{H^{3/2}_\omega}\lesssim T^\rho B^\gamma$.

The angular evaluation costs only a square root of
a logarithm. In fact, for any $M\ge2$,
\begin{equation}
 \|A(w)\|_\infty\lesssim
 \sqrt{\log(2+M)}\,\|A(w)\|_{H^1_\omega}
                       +M^{-1/2}\|A(w)\|_{H^{3/2}_\omega}.
\end{equation}
Expand in orthonormal spherical harmonics and split at
degree $M$. The sum of their squared moduli at degree
$\ell$ is $(2\ell+1)/(4\pi)$ by rotation invariance and
integration on the sphere. The two Cauchy--Schwarz
factors squared are thus bounded by
$C\sum_{\ell\le M}(1+\ell)^{-1}$ and
$C\sum_{\ell>M}(1+\ell)^{-2}$, respectively.
Take $M=\lceil T^4\rceil$. Since
$T^{-2+\rho}B^\gamma\le T^{-1+\rho}\le U_T(w)$, adding
back the exterior part gives
\begin{equation}\label{eq:angular-last-value}
       |Z^{j+1}u|\lesssim \sqrt{\log(2+T)}\,U_T(w).
\end{equation}
All angular decompositions were performed on the
extended spheres at the current leaf parameter.

To apply the integrated wave condition with $j$ fields,
observe that a product in $Z^{\le j+1}\Delta$ contains
at most one field of order $j+1$ on $u$. Its other
values are bounded. The same observation holds for
the terms at the upper limit of the primitive, where
one translation has already been used. With $L=\log(2+T)$,
the resulting bound on the gap is
\begin{equation}\label{eq:last-normal-row}
\begin{split}
 \frac T W\,|\mathcal Z^{\le j}(g^{-1}(dw,dw))|
 &\lesssim T^{-\eta_a}
  +\sqrt L\left(\frac{T^{\rho-5p/8}}{W}
       +T^{-1+\rho+3p/8}
       +T^{-p+\rho-\beta\kappa}\right).
\end{split}
\end{equation}
The integrand at label $v$ only uses
$\tau'=\tau-(w-v)/2$ between $T/2$ and $2T$ and no
larger than $\tau$. Hence the same logarithm applies
over the entire segment. The first exponent inside the
parentheses is at most $-21p/40$ by $\rho\le p/10$.
The other two are strictly below $-p$ by
$1-\rho-11p/8>0$ and $\beta\kappa>\rho$.
For the constructed reference, keeping the label weight
in \eqref{eq:restored-row-and-source} gives
\begin{equation}\label{eq:constructed-last-normal-row}
 \frac TW|\mathcal Z^{\le j}(g^{-1}(dw,dw))|
       \lesssim T^{-p}+T^{-p/2}/W,\qquad j=N-2,\quad N=5,6.
\end{equation}
Indeed the strict margins absorb the square root of the
logarithm in each of the three terms. This estimate
precedes any pointwise gradient bound at order $j$.

\item \emph{The gradient at order $j$ on positive bands.}
On $w\simeq Q\ge1$ rescale a round interval of length
comparable to $Q$ to a unit interval in $s$. Take
$A=T\bar\partial Z^j g$ componentwise. The weighted
current and the reference give
\begin{equation}
 \|A\|_{L^2_s H^2_\omega}
    +\|P_{j+1}\|_{L^2_s L^6_\omega}
       \lesssim_\varepsilon T^\varepsilon(1+T^\rho Q^{-\kappa}).
\end{equation}
For $P_{j+1}$ apply $H^1_\omega\subset L^6_\omega$ to each
component before summing absolute values. Both norms
use at most $j+2=N$ fields. By
\eqref{eq:last-normal-row} the coefficient hypothesis of
\eqref{eq:band-tame-derivative} now holds through order
$j$. With $j=3,4$ the two respective product bounds are
\begin{equation}
 |\partial_s A|\lesssim P_4+P_1P_3,\qquad
 |\partial_s A|\lesssim P_5+P_2P_4 .
\end{equation}
At the upper end one can use the common positive
overlap on the entire sphere. There $w\simeq B$,
the graph differs from the identity by $O(EB)$ in
scaled derivatives, and the metric values through
order $j$ are $O((E+o(1))B/T)$ relative to $m$.
The coefficient to invert in the radial equation is
\begin{equation}
 (z/w)A_0=(z/w)a^{ww}+2a^{wz}+(w/z)a^{zz}.
\end{equation}
On a positive band in the gap, $W\simeq w$ and $z\simeq T$.
For the constructed reference, \eqref{eq:constructed-last-normal-row}
gives $(z/w)a^{ww}=O(T^{-p}+T^{-p/2}/W)$.
For a general prescribed reference, \eqref{eq:last-normal-row}
gives $(z/w)a^{ww}=O(T^{-\eta})$ for some $\eta>0$,
which suffices for the inversion.
On the common overlap, $dw=R_w^{-1}(dq-R_z\,dz-R_A
\,d\omega^A)$, $R_w=1+O(E)$, and the tilt relative to $dq$
in Cartesian components, apart from the factor $R_w^{-1}$,
is $O(EB/T)$. Since $dq$ is flat null, the metric value
bound there gives $a^{ww}=O((E+o(1))B/T)$ even beyond the
face. Thus $(z/w)a^{ww}=O(E+o(1))$ there. The other two
terms have sum $-4/R_w+O(E+o(1))$ by the flat mixed
contraction and $w/z\lesssim B/T$. These estimates give a
uniform lower bound for $|(z/w)A_0|$ across the full
evaluation interval. The differentiated coefficient bounds
and the inverse rule control its reciprocal through $j$;
this step uses the metric values and the normal row before
invoking the pointwise gradient estimate at order $j$.

Let $m=C_\varepsilon T^\varepsilon(1+T^\rho Q^{-\kappa})$
bound the two norms above. The interval estimate at order
two gives $P_2\lesssim m+m^2$ on this band. Hence
$\|\partial_s A\|_{L^2_sL^6_\omega}\lesssim m(1+m)^2$.
Applying Lemma~\ref{lem:spherical-band} with $h=(1+m)^{-2}$ gives
\begin{equation}
  \|A\|_\infty\lesssim m(1+m)
              \lesssim_\varepsilon T^{2\rho+2\varepsilon}.
\end{equation}
On the common positive collar one can retain the decay
of the entry trace also at $j=N-2$. Choose the round band
to contain the face on all rays and to stay in the overlap
where $\gseed=e$. This is possible since the angular spread
of the face is $O(EB)$ and the overlap has width comparable
to $B$. Here $Q\simeq B$, and the two input norms in the
spherical band lemma are bounded by
\begin{equation}
 m_{\rm in}=C_\varepsilon T^\varepsilon
                      (B^{-p}+T^\rho B^{-\kappa}).
\end{equation}
For the free term first commute the auxiliary translation to
the right of the Lorentz fields. Their brackets are translations
with constant coefficients. On the round band $q\simeq w\simeq B$
and $z\simeq T$. Each auxiliary translation is a bounded
combination of physical translations with bounded scaled
coefficient derivatives. By the chain rule, an auxiliary
Lorentz field acting on a physical component is a combination
of the physical slots $z\partial_z|_q$, $B\partial_q$ and
rotations, again with bounded scaled coefficients. Here
$zR_z=O(EB)$ and $\nabla_\omega R=O(EB)$ keep the label
slot bounded after division by $B$. In the physical variables
the radial boost centred at $t=1$ is
$(z-1)\partial_z-(q-1)\partial_q$, so the first slot also
reduces to a physical boost and $B\partial_q$ with bounded
coefficients. The free derivative estimate after $d$ extra
translations costs $CE T^{-1}B^{-p-d}$. This pays for every
factor $B$ introduced by the label slots, including in the
two angular differentiations. Thus the free term costs
$CE B^{-p}$ in both normalized band norms. For $u$, the
flux gives $T^\rho B^{\gamma-1/2}=T^\rho B^{-\kappa}$
after division by the square root of the band length.
For a
sufficiently late launch $m_{\rm in}\le1$. The order-two
estimate then gives $P_2\lesssim m_{\rm in}$ and hence
$\|\partial_s A\|_{L^2_sL^6_\omega}\lesssim m_{\rm in}$
by the product estimate above. Taking $h=1$ gives
$\sup_{\rm face}T|\bar\partial Z^{N-2}g|\lesssim m_{\rm in}$.
The evaluation takes place after the angular estimate on
the round band. At $N=5$ the two input norms use three
commutations and two rotations, or four commutations and
one rotation, respectively. Neither requires a sixth field.
For bounded or negative labels take a unit interval $J$ at
fixed $\tau$, with a one-sided interval at an endpoint.
Put $\mathfrak D=\partial_w-\partial_z$. In the auxiliary
Cartesian variables $\mathfrak D=-\partial_{\bar r}$ and
$\bar r\simeq T$. The ordinary three-dimensional embedding
on $J\times\mathbb S^2$ gives
\begin{equation}
 \|\bar\partial Z^j u\|_{L^\infty(J\times\mathbb S^2)}
 \lesssim \sum_{a+|I|\le2}
 \|\mathfrak D^a\Omega^I\bar\partial Z^j u\|_{L^2(dw\,d\omega)} .
\end{equation}
Apply this first to the part extended using the incoming cutoff.
Each derivative on the field on the right uses at most
$j+2=N$ commutations of the gradient. Indeed radial derivatives
are linear combinations of translations with coefficients
$\omega_i$, constant along the radial lines, and the brackets
of rotations with translations are translations. Since
$f\gtrsim1$ and the volume density is comparable to $T^2$,
the sum for the uncut energy terms costs $CT^{-1}H_{\rm ord}(\tau)$.
Derivatives on the cutoff and the omitted part are bounded by
the differentiated incoming comparison. Thus two rotations
and two radial derivatives are never required in the same word.
\end{itemize}
Choosing the losses with $2\rho+2\varepsilon<\rho'$
proves \eqref{eq:vacuum-gap-first-jets} also at order
$j$. For its good derivative use the order $j+1$ value
bound in the boost identity, with the strict margins
$1-\rho-11p/8>0$ and $\beta\kappa>\rho$.
At the positive entrance the first derivatives through
order $j_0$ were already obtained from the interval means.
The logarithm in \eqref{eq:angular-last-value} does not
enter their estimate.

\paragraph{Transport of the metric in the gap.}
Use the original Cartesian components and put
\begin{equation}
 h=g-m,\qquad U=rh,\qquad Y=U_w,\qquad
 S_{\rm scr}=\mathscr S_\omega Y .
\end{equation}
The transport is applied to the full physical metric.
Thus neither a residual nor a gauge source occurs in
this equation. The reference enters through the row
bound and the interval estimates. The only energy used
in this step is the ordinary metric part of the current
for $u=g-\gseed$, bounded in square root by a fixed multiple
of $\tau^\rho$. We start transport at $\tau=2S$,
requiring $W^\alpha|\mathcal Z^{\le j_0}Y|\le1$ there,
where $\alpha>0$ is fixed below. On $[S,2S]$ we use
the local solution. For the transport through order $j_0$ we shall use the
preceding first derivative estimates through $j_0+1$
and the estimates of the values through $j_0+2$.
For $N\ge7$ these follow from $j_0+4\le N$.
At $N=5,6$ use the two estimates just proved. The
value of order $N-1$ is still $O(T^{-p})$ by the strict margins
in the radial estimate.

In a smooth angular chart let $x^a=(w,z,\omega^A)$,
$a^{ab}=g^{-1}(dx^a,dx^b)$ and put
\begin{equation}
 b^a=L_g x^a-2g^{-1}(dx^a,d\log r),\qquad
 b^0_{\rm rad}=rL_g(r^{-1}).
\end{equation}
Here $L_g$ acts on functions of the original Cartesian
coordinates. The exact conjugated equation reads
\begin{equation}
 a^{ab}U_{ab}+b^a U_a+b^0_{\rm rad}U
                   =r\mathbb Q(g)(\partial g,\partial g).
\end{equation}
The following estimates include $\mathcal Z^{\le j_0}$
derivatives. The graph estimates and $g-m=O(z^{-p})$
give
\begin{equation}
 \begin{split}
 a^{wz}&=-2/R_w+O(z^{-p}),\qquad
 a^{ww}=O(W z^{-1-\eta}),\qquad a^{zz}=O(z^{-p}),\\
 |a^{wA}|+|a^{zA}|&\lesssim z^{-1-p},\qquad
 |a^{AB}|+|b^A|+|b^0_{\rm rad}|\lesssim z^{-2},
 \qquad |b^z|\lesssim z^{-1}.
 \end{split}
\end{equation}
The last coefficient to estimate is $b^w$. With $q=R$
as a function of $x^a$, the chain rule gives
\begin{equation}
 R_w L_g w=L_g q-R_z L_g z-R_A L_g\omega^A-a^{ab}R_{ab}.
\end{equation}
The cancellation of the radial terms holds before differentiation.
Indeed set $g^{rr}=g^{ij}\omega_i\omega_j$,
$g^{tr}=g^{0i}\omega_i$ and $g^\top=g^{ij}(\delta_{ij}-\omega_i\omega_j)$.
For $b^q=L_gq-2g^{-1}(dq,d\log r)$ one has
\begin{equation}
 rb^q=2g^{rr}-g^\top-2g^{tr},\qquad
 rb^z=g^\top-2g^{rr}-2g^{tr},\qquad
 r^2 b^0_{\rm rad}=2g^{rr}-g^\top .
\end{equation}
These follow from $\partial_{ij}r=(\delta_{ij}-\omega_i\omega_j)/r$
and $q=t-r$, $z=t+r$. All three numerators vanish identically
for $m$, including after angular differentiation. The low
commutations therefore give $O(z^{-1-p})$ for $b^q,b^z$ and
$O(z^{-2-p})$ for $b^0_{\rm rad}$. Subtracting the radial
first derivatives in the chain rule gives the exact formula
$R_w b^w=b^q-R_z b^z-R_A b^A-a^{ab}R_{ab}$. The $ww$ term in the sum
costs $O(z^{-1-\eta})$ since $R_{ww}=O(W^{-1})$.
Use $R_{wz}=O(z^{-1-p})$, $R_{wA}=O(1)$,
$R_{zz}=O(z^{-1-p})$, $R_{zA}=O(z^{-p})$ and
$R_{AB}=O(z^\beta)$ for the others. Thus, for
$\eta\le p$,
\begin{equation}
                      |b^w|\lesssim z^{-1-\eta}.
\end{equation}
We keep $b^w Y$ as a linear term. In particular there
is no requirement that $\eta$ exceed $\rho'$.

The crude bounds imply $U=O(z^\beta)$,
$U_z=O(z^{-p+\rho'})$, $Y=O(z^{\rho'})$, also with
the extra low derivatives. In the $zz$ term use
\begin{equation}
 zU_{zz}=\partial_z(B_r U)-U_z+w\partial_z Y .
\end{equation}
The first term on the right is $O(z^{-p+\rho'})$
by the same crude bounds. Thus the coefficient of
$\partial_zY$ becomes
$D_g=2a^{wz}+(w/z)a^{zz}$, separated from zero.
The terms involving $U_{wA}$ cost $O(z^{-1-p+\rho'})$
by one angular derivative of $Y$. The terms with
$U_{zA},U_{AB},U_z,U_A,U$ cost at most this much
by the bounds just obtained. No derivative in the
scaling direction has entered the energy.

\paragraph{The normal square.}
Let $n=dq$ and $H=g_w/R_w$. The Cartesian jet is
$n\otimes H+O(z^{-1-p+\rho'})$. The exact wave gauge
gives $\Pi_\omega H=O(z^{-1-p+\rho'})$ by replacing
the metric in the gauge row by $m$. Set
$H_0=H-R_n\Pi_\omega H$, with the right inverse
defined in the row subtraction. Its screen equals
that of $H$. Lemma~\ref{lem:polarized-normal-square} gives the
leading flat term
$-\tfrac12 n\otimes n\,|\mathscr S_\omega H|^2$,
because $H_0$ has the same screen as $H$.
To keep track of the error after commutation, write
$J=\partial g$, $J_0=n\otimes H_0$. The good derivative estimate
and the wave row give $J-J_0=O(z^{-1-p+\rho'})$, whereas
$J$ and $J_0$ cost $O(z^{-1+\rho'})$. These bounds apply to
the jet differences formed before taking the $j_0$ derivatives.
The exact quadratic error is
\begin{equation}
 [\mathbb Q(g)-\mathbb Q(m)](J,J)
       +\mathbb Q(m)(J-J_0,J+J_0).
\end{equation}
In the first term the coefficient difference and its low
derivatives cost $O(z^{-p})$ by smoothness of inversion.
In the second, the differentiated difference retains the
good power even when an angular derivative hits $n$ or $R_n$,
since the row correction is the product $n\otimes R_n\Pi_\omega H$.
Thus every Leibniz term costs $O(z^{-2-p+2\rho'})$; multiplication
by $r$ gives the asserted $O(z^{-1-p+2\rho'})$.
More explicitly, $rR_w\mathscr S_\omega H
=S_{\rm scr}-r_w\mathscr S_\omega h$. Replacing its squared
norm by $|S_{\rm scr}|^2$ introduces the difference
\begin{equation}
 -2r_w S_{\rm scr}:\mathscr S_\omega h
       +r_w^2|\mathscr S_\omega h|^2 .
\end{equation}
In the equation for $PY$ its multiplier is bounded through
$j_0$ commutations, since $z/r$, $D_g^{-1}$ and $R_w^{-1}$
are bounded symbols. The crude bounds on $Y$ and $h$ give
$O(z^{-p+\rho'}+z^{-2p})$ for the differentiated difference.
In particular the improved transport bound for $S_{\rm scr}$
is not needed to estimate this error. Moreover the entire
difference still multiplies $n\otimes n$, so its screen
projection vanishes even with the scalar multiplier. Applying
any angular word to that projected identity preserves zero.

Consequently, with $P=z\partial_z+c_{\rm tr}Q$,
\begin{equation}
 \begin{split}
 P Y&=b_{\rm tr}Y
      -\frac{z}{2rD_g R_w^2}\,n\otimes n\,|S_{\rm scr}|^2
      +{\cal H}_{\rm tr},\\
 c_{\rm tr}&=za^{ww}/D_g,\qquad b_{\rm tr}=-zb^w/D_g,\\
 W^{-1}|\mathcal Z^{\le j_0}c_{\rm tr}|
    +|\mathcal Z^{\le j_0}b_{\rm tr}|&\lesssim z^{-\eta},\qquad
 |\mathcal Z^{\le j_0}{\cal H}_{\rm tr}|
                                  \lesssim z^{-p+2\rho'} .
 \end{split}
\end{equation}
The $R_{ww}$ contribution to the linear coefficient can also be
removed exactly. At fixed $(z,\omega)$ the physical derivative
of $U$ is $Y/R_w=\partial_q U$. Its transport coefficient is
$b_{\rm tr}-P\log R_w$. Substituting the chain rule for $b^w$
gives
\begin{equation}
 b_{\rm tr}-P\log R_w
 =\frac{z}{D_gR_w}\left(
   -b^q+R_z b^z+R_A b^A+
   \sum_{(a,b)\ne(w,w)}a^{ab}R_{ab}-D_g R_{wz}\right).
\end{equation}
Indeed the omitted summand contributes
$c_{\rm tr}R_{ww}/R_w$ to $b_{\rm tr}$, exactly its
contribution to $P\log R_w$. Every remaining term in parentheses
is $O(z^{-1-p})$ through $j_0$ commutations by the chart and
coefficient bounds above. Consequently the homogeneous factor
along a characteristic from $z_1$ to $z_2$ is the endpoint ratio
$R_w(z_2)/R_w(z_1)$ times $\exp(O(z_1^{-p}/p))$.
The normal inverse estimate remains needed for the speed
$c_{\rm tr}$ and its commutators.
For clarity the remainder in this equation is exactly
\begin{equation}
\begin{aligned}
 \frac{D_g}{z}{\cal H}_{\rm tr}
 ={}&r\mathbb Q(g)(\partial g,\partial g)
   +\frac{n\otimes n}{2rR_w^2}|S_{\rm scr}|^2
   -\frac{a^{zz}}{z}\big(\partial_z(B_rU)-U_z\big)\\
 &-2a^{wA}\partial_A Y-2a^{zA}\partial_A U_z
      -a^{AB}U_{AB}-b^z U_z-b^A U_A-b^0_{\rm rad}U .
\end{aligned}
\end{equation}
The first two terms are estimated together by the
polarization identity. For the other terms one angular
derivative of $Y$ and two angular derivatives of $U$
suffice, in addition to the differentiated radial boost.
More explicitly, after $j_0$ commutations, the term
$\partial_z(B_r U)$ requires a good first derivative
through order $j_0+1$. Writing $z\partial_z=B_r+wQ$
reduces this to values through $j_0+2$ and ordinary
first derivatives through $j_0+1$. The same orders cover
$\partial_A U_z$, $\partial_A Y$ and $U_{AB}$.
In particular the exterior primitive in $a^{ww}$ stays
in the transport speed and in the contraction with
$R_{ww}$ in $b^w$. After $j_0$ commutations its respective
costs in $c_{\rm tr}/W$ and $b_{\rm tr}$ are bounded by
$CE^{m_J}z^{1-A_{\rm e}}/W$, using $|R_{ww}|\lesssim W^{-1}$
with the same differentiated bounds. No transverse
derivative of the top transported component is placed
in the remainder.
In particular $P$ has no angular component. Apply
$\mathscr S_\omega$ before commuting. Since
$\mathscr S_\omega(n\otimes n)=0$ identically, even
the differentiated screen equation has no normal square.

\paragraph{Transport with the approximate exterior.}
The low-order derivation applies to the single Cauchy
development compared with $h_J$ on the incoming collar,
once the exterior comparison holds through $j_0+3$
orders. The split of the density primitive and the
incoming trace have already been included in the low
row bound. Taking $A_{\rm e}>1+\eta$ puts these contributions
within the prescribed decay of $c_{\rm tr}/W$ and
its differentiated coefficients. The normal
square and its differentiated screen cancellation
are identities for the actual Cauchy metric and
its exact wave condition and are unaffected by
the matching of the prescribed reference.

At the negative face $Y=\partial_w(r(g-m))$ has
the part from $h_J$ and the derivative of
$r(g-h_J)$. The direct exterior
profile estimates for $h_J$ give the
$O(B^{-p}+T^{-p})$ entry bound.
The derivative of
$g-h_J$ adds at most
\begin{equation}
 C E^{m_J}(T B^{-1}+1)T^{-A_{\rm e}}
\end{equation}
in the commuted array: a Cartesian derivative
costs $B^{-1}$ and $r_w=O(1)$. The coefficients
of the auxiliary fields on this collar obey
the scaled comparison, so the estimate is
uniform over the entry sphere.
At $A_{\rm e}\ge2$ this is $O(B^{-\alpha})$ since
$p-2<-\beta\alpha$ for $0<\alpha<1$. It therefore neither weakens the
entry bound nor changes the strict incoming
orientation. The positive entry and the
launch estimate use the same local bounds
as before. With these replacements the
integrating-factor estimates for the screen
and full arrays use the traces of the same
Cauchy solution on both faces.

\paragraph{Transport estimates for the commuted equations.}
For each $Z$ among $B_r,\Omega,Q$, the bracket $[Z,P]$
is $d_Z Q$, with coefficients $B_rc_{\rm tr}+c_{\rm tr}$,
$\Omega c_{\rm tr}$ and $Q c_{\rm tr}$, respectively.
The same $O(Wz^{-\eta})$ bound holds for every coefficient
in a commuted equation multiplying $Q$ of a shorter
word. To see the order count, let $S=\mathscr S_\omega Y$.
For a word $I$ of length $m\le j_0$ the inhomogeneous
equation for $Z^I S$ has commutator terms
$c_{IJ}QZ^J S$ with $|J|<m$. On $|w|\le1$ their
coefficients are $O(z^{-\eta})$ and $QZ^J S$ itself
belongs to the array since $|J|+1\le m$. These terms
are therefore bounded entries of the linear system.

On $|w|\ge1$, write
$QZ^J S=(PZ^J S-B_rZ^J S)/(w+c_{\rm tr})$.
The denominator has size comparable to $W$ at late times.
The derivative $PZ^J S$ on the right always has
strictly shorter length than $PZ^I S$. Thus the linear
system for the derivatives along the characteristics can
be solved in increasing order of length. Explicitly, let
$D_m=\max_{|I|\le m}|PZ^I S|$ and set $D_{-1}=0$. On both
regions the preceding equations give
\begin{equation}
 D_m\le C_m\big(z^{-\eta}|\mathbf S|+z^{-p+2\rho'}\big)
           +C_m z^{-\eta}D_{m-1}.
\end{equation}
On bounded labels the last term can be omitted. For
$z\ge1$ iteration yields the first term multiplied by
a constant depending only on the coefficient bounds and
$j_0$. The denominator on the tails is controlled once
$|c_{\rm tr}|\le |w|/2$ there. For the full array the
same induction includes $C_m|\mathbf S|^2$ in the first
parenthesis. In particular at order five, $j_0=2$ and the
highest commuted equation uses just the two substitutions
of lengths one and zero. Consequently
\begin{equation}\label{eq:transport-commuted-arrays}
 \begin{split}
 |P\mathbf S|&\lesssim z^{-\eta}|\mathbf S|+z^{-p+2\rho'},\\
 |P\mathbf Y|&\lesssim z^{-\eta}|\mathbf Y|+z^{-p+2\rho'}+|\mathbf S|^2 .
 \end{split}
\end{equation}
These inequalities hold across $|w|=1$ without differentiating
a cutoff. Every term with a transverse derivative used
a word of length at most $j_0$.

The reduction also controls a differentiated first
jet in the transverse direction without increasing the
order of the transport array. On $|w|\ge1$, for
$|J|\le j_0-1$, it gives the explicit estimate
\begin{equation}
 |Q Z^J S|
 \lesssim W^{-1}\bigl(|\mathbf S|+z^{-p+2\rho'}\bigr).
\end{equation}
Here $B_rZ^J S$ is already a component of $\mathbf S$,
and $P Z^J S$ is bounded by \eqref{eq:transport-commuted-arrays}.
For the full array the corresponding bound is
\begin{equation}
 |Q Z^J Y|
 \lesssim W^{-1}\bigl(|\mathbf Y|+|\mathbf S|^2
                                      +z^{-p+2\rho'}\bigr).
\end{equation}
On bounded labels $W\simeq1$, and $QZ^J S$ and $QZ^J Y$
are themselves entries of the arrays. These two
estimates therefore hold on the entire gap. Together
with $z\partial_z=P-c_{\rm tr}Q$ they give the mixed
derivative estimate using the same arrays.

The characteristics hold $\omega$ fixed and solve
$dw/dz=c_{\rm tr}/z$. In the gap $|c_{\rm tr}|/z
\lesssim W z^{-1-\eta}\lesssim z^{-p-\eta}$.
The physical faces are $q_i=y_i z^\beta$,
$y_-<0<y_+$, so their inverse labels satisfy
\begin{equation}
             w_i'=\frac{\beta y_i z^{-p}-R_z}{R_w}.
\end{equation}
The graph bounds give $|R_z|\le CEz^{-p}$ and
$1/2\le R_w\le2$. Choose the fixed data threshold
so that $CE<\beta\min(|y_-|,y_+)/2$.
Then $w_-'<0<w_+'$ and
$|w_i'|\ge \beta|y_i|z^{-p}/4$.
The transport drift is smaller by the factor
$z^{-\eta}$, so a sufficiently late common launch
time preserves these strict orientations.
Thus at the negative face $d(w-w_-)/dz>0$, and at the
positive face $d(w_+-w)/dz>0$, for sufficiently large
launch time. Both are incoming for the forward
transport in the gap. These strict inequalities also
apply to the commuted system, which uses the same
characteristics. No boundary condition is introduced
by this transport calculation: the entries are traces
of the reduced Cauchy development.

Moreover $d\tau/dz=(1+c_{\rm tr}/z)/2$ is bounded below
by a positive constant. The backwards characteristic
therefore reaches either the launch slice $\tau=2S$
or a face. Indeed on a finite parameter segment the
coefficients are bounded with bounded label derivatives,
so the ordinary differential equation extends up to
the first boundary. For the constructed reference the sharper normal row estimate
gives, since $D_g$ stays separated from zero,
\begin{equation}
 |\mathcal Z^{\le j_0} c_{\rm tr}|
       \lesssim W z^{-p}+z^{-p/2},\qquad j_0=2,\quad N=5 .
\end{equation}
This follows by the product rule from $c_{\rm tr}=za^{ww}/D_g$,
using the bounded low derivatives of $D_g^{-1}$. On an interval
of the characteristic starting at $z_1$, $|W'|\lesssim|w'|$
and hence $|W'|\lesssim z^{-1-p}W+z^{-1-p/2}$.
Integration gives $W(z)\lesssim_p W(z_1)$ for $z\ge z_1$.
Inserting this upper bound in the drift equation gives
\begin{equation}
 |w(z)-w(z_1)|\lesssim_p W(z_1)z_1^{-p}+z_1^{-p/2}.
\end{equation}
Thus on a late launch the relative displacement is small
uniformly up to exit; the slower power carries no factor of
the entry weight. Under the general normal row hypothesis the
weaker inequality $|d\log W/dz|\lesssim z^{-1-\eta}$ likewise
gives comparability with the entry weight.
At the point of entry
$W_{\rm in}\lesssim z_{\rm in}^\beta$ both on the
faces and on the portion of the launch slice in the
gap. Hence $z_{\rm in}\gtrsim W^{1/\beta}$ throughout
the segment. At the advanced face retain the difference of the
Cauchy jet and the prescribed exterior jet. The preceding
estimate for $\partial_w(r(g-h_J))$, multiplied by
$W_{\rm in}^\alpha$, is bounded by
\begin{equation}
 CE^{m_J}T^{\beta\alpha+p-A_{\rm e}}
 \le CE^{m_J}T^{-\beta(p-\alpha)}
 \qquad(A_{\rm e}\ge2).
\end{equation}
Here $B=T^\beta$ and $p+\beta p=2p-p^2<2$.
Thus the error has at least the decay of the weighted
exterior entry itself. The same bound holds for its screen
projection through $j_0$ commutations, since the angular
coefficients have bounded commuted derivatives. On the positive face the interval and value estimates
above give
\begin{equation}
 |\mathcal Z^{\le j_0}Y|_{\rm in}
       \lesssim_\varepsilon T^\varepsilon
                         (B^{-p}+T^\rho B^{-\kappa}).
\end{equation}
Choose $0<\beta\alpha<\min\{\beta p,\beta\kappa-\rho,
p-2\rho'\}$ and then take the symbol losses sufficiently
small. More explicitly take
\begin{equation}
 0<\varepsilon<
 \tfrac12\min\{\beta(p-\alpha),\,
                         \beta(\kappa-\alpha)-\rho\}.
\end{equation}
Both entries in this minimum are positive by the
choice of $\alpha$. On a face $W_{\rm in}\simeq B$,
and therefore
\begin{equation}
 T^\varepsilon(B^{-p}+T^\rho B^{-\kappa})
 \lesssim B^{-\alpha}
   \big(T^{-\beta(p-\alpha)+\varepsilon}
        +T^{-\beta(\kappa-\alpha)+\rho+\varepsilon}\big)
 \lesssim W_{\rm in}^{-\alpha}.
\end{equation}
The advanced entry has the same bound without the
loss. On the fixed launch portion $W_{\rm in}$ is
bounded, so the launch estimate also has this form,
with its finite launch constant.
Thus the launch condition and both entry bounds are
$O(W_{\rm in}^{-\alpha})$. Along the characteristic,
$\left|\log(W/W_{\rm in})\right|\le C z_{\rm in}^{-\eta}/\eta$,
so the weight is equivalent to its entry value by a
constant independent of the exit time. Let $\mathbf S$
be the finite commuted screen array. With the Euclidean
norm on this array the transport inequality reads
\begin{equation}
  \frac{d}{dz}|\mathbf S|
        \le C z^{-1-\eta}|\mathbf S|
                              + C z^{-1-p+2\rho'} .
\end{equation}
This holds in the sense of upper derivatives at zeros
of the norm. The integrating factor is at most
$\exp(C z_{\rm in}^{-\eta}/\eta)$, and the forcing
integral is bounded by
$C z_{\rm in}^{-p+2\rho'}/(p-2\rho')$.
Since $z_{\rm in}\gtrsim W^{1/\beta}$ and
$\beta\alpha<p-2\rho'$, both terms give
$|\mathbf S|\le C_*W^{-\alpha}$.
The variation of the screen array itself is integrable.
Indeed, for two points $\zeta\le z$ on this characteristic,
the bound on $P\mathbf S$ gives
\begin{equation}
 |\mathbf S(\zeta)-\mathbf S(z)|
 \lesssim W^{-\alpha}\zeta^{-\eta}+\zeta^{-p+2\rho'} .
\end{equation}
Here and below $W$ can be evaluated at the observation point.
Thus in the quadratic forcing integral for $\mathbf Y$ one
may replace both screen factors by their values at $z$.
Even with bounded variable coefficients the absolute error
after integration against $d\zeta/\zeta$ is at most
\begin{equation}
 C W^{-2\alpha}z_{\rm in}^{-\eta}
       +C W^{-\alpha}z_{\rm in}^{-p+2\rho'}
 \lesssim W^{-2\alpha}.
\end{equation}
This follows by expanding the difference of the two products
and bounding each undifferentiated array by $CW^{-\alpha}$.
The same estimate holds in the presence of the bounded
integrating factor. Consequently, on every finite interval,
\begin{equation}
 |\mathbf Y(z)|\lesssim W^{-\alpha}
                  +|\mathbf S(z)|^2\log(z/z_{\rm in}).
\end{equation}
In particular the logarithmic term costs at most
$CW^{-2\alpha}\log(z/z_{\rm in})$, and its coefficient
can be estimated using the screen at the observation point.
The low screen bound can be made arbitrarily small
on the unit energy class. To see the order of choices, put
\begin{equation}
 \xi=\min\{\beta(p-\alpha)-\varepsilon,\,
 \beta(\kappa-\alpha)-\rho-\varepsilon,\,
 p-2\rho'-\beta\alpha\}>0 .
\end{equation}
The two face estimates after multiplication by
$W_{\rm in}^\alpha$ cost at most $C S^{-\xi}$, since
$z_{\rm in}\gtrsim S$. The integrated forcing has the
same bound by $W^\alpha\lesssim z_{\rm in}^{\beta\alpha}$.
On the launch slice the weighted array costs $C_S E$
by local existence. The integrating factor and the ratio
of label weights are bounded independently of $S$ above
a fixed threshold. Consequently
\begin{equation}
 \sup_{\tau\ge2S} W^\alpha |\mathbf S|
        \le C S^{-\xi}+C_S E
\end{equation}
on every finite bootstrap interval. Here $C$ is independent
of the eventual launch time and
the upper endpoint. For any prescribed tolerance first
increase $S$ to control the first term, then reduce $E$
to control the second. This uses only the ordinary unit
bound and allows the same choices on all truncated slabs.

\paragraph{Pointwise bounds for second derivatives.}
The screen bound yields a uniform $C/z$ bound on the
low commutations of $\partial_w\mathscr S_\omega h$.
The two smallness factors in the full array can be kept
separate. Write $a=C S^{-\xi}+C_S E$ for the bound just
obtained, with constants enlarged to cover the entry data
of $\mathbf Y$ as well. On a characteristic the integral
of $z^{-1-p+2\rho'}$ costs at most $aW^{-\alpha}$.
The quadratic source costs at most
$C a^2W^{-2\alpha}\log(z/z_{\rm in})$, by comparability
of $W$ along that characteristic. The same bounded
integrating factor applies to both terms. Hence
\begin{equation}
 |\mathbf Y(z)|\lesssim aW^{-\alpha}
                +a^2W^{-2\alpha}\log(z/z_{\rm in}).
\end{equation}
For $|J|<j_0$ the transverse estimate on the tails now gives
\begin{equation}
 |Q\mathcal Z^JY|\lesssim
      aW^{-1-\alpha}
       +a^2W^{-1-2\alpha}\big(1+\log(z/z_{\rm in})\big).
\end{equation}
Indeed $W^\alpha z^{-p+2\rho'}\lesssim S^{-\xi}$, and
$|\mathbf S|^2\lesssim a^2W^{-2\alpha}$. On $|w|\le1$
the translated word belongs to $\mathbf Y$ itself, so the
same estimate holds through $w=0$. At order five this
bounds the transverse derivative after one commutation.
For the projected array the transverse estimate also retains
the small coefficient needed on a late slab. For $|J|<j_0$,
\begin{equation}
 W^{1+\alpha}|Q\mathcal Z^J S_{\rm scr}|
 \lesssim C S^{-\xi}+C_S E .
\end{equation}
Indeed on the tails the shorter-word substitution above,
multiplied by $W^\alpha$, costs the weighted screen supremum
plus $W^\alpha z^{-p+2\rho'}\lesssim S^{-\xi}$.
On $|w|\le1$ the left hand side costs the screen supremum
itself because $Q\mathcal Z^J$ has length at most $j_0$.
In particular at $N=5$ this controls the transverse derivative
after one commutation and uses only the transported array
through order two.
The boost identity, together with the transverse
bound for $Y$, gives the corresponding $z$ derivative
bound $O(z^{-1}W^{-\alpha}(1+\log z))$.
To pass from this array to derivatives of commuted
Cartesian components we use the following identities.
\begin{itemize}
\item For $V=\mathcal Z^I U$, $|I|\le j_0-1$, the brackets
$[Q,B_r]=-Q$ and $[Q,\Omega]=0$ express $QV$ in terms
of $\mathcal Z^{\le |I|}Y$. In particular $Q^2 V$ uses
only $Q\mathcal Z^{\le |I|}Y$. In a mixed slot use a
rotation of $QV$ or $z\partial_z QV=(B_r+wQ)QV$.
For the double outgoing derivative use
\begin{equation}
 z^2\partial_z^2 V=(B_r^2-B_r)V+2w Q B_r V
                              +w^2 Q^2V .
\end{equation}
Indeed $[B_r,wQ]=0$ and $(wQ)^2=wQ+w^2Q^2$.
The right hand side is bounded by $CT(1+\log T)$
using the values of $U$ through $|I|+2$ and $W\lesssim T$.
Angular slots, normalized by $z^{-1}$, use the same
number of fields.
\item Each $Z^J U$ is a sum of these words with coefficients
smooth in $z^{-1},w/z,\omega$. Their first and second
normalized derivatives cost $O(T^{-1})$ and $O(T^{-2})$.
For $r=(z-R)/2$ set $a=Z^I(r^{-1})$. The graph estimates give
\begin{equation}
 |a|\lesssim T^{-1},\quad
 |Qa|+|Ga|\lesssim T^{-2},\quad
 |Q^2 a|\lesssim T^{-2}/W,\quad
 |GQa|+|QGa|+|GGa|\lesssim T^{-3}.
\end{equation}
In fact $QR=R_w$ is bounded with scaled derivatives,
$Q^2R=O(W^{-1})$, and each good derivative of $R_w$
costs $O(T^{-1})$. The same bounds after commuting
follow from the two brackets above and
$[\partial_z,B_r]=\partial_z$.
\end{itemize}
Consequently, for $v=Z^J u$ and $|J|\le j_0-1$,
division by $r$ and subtraction of the prescribed
symbols give
\begin{equation}\label{eq:low-hessian-full-cost}
 TW |Q^2 v|+T^2\big(|GQv|+|QGv|+|GGv|\big)
                     \lesssim (1+\log T)^C .
\end{equation}
The first derivative estimate $T|\partial v|\lesssim
(1+\log T)^C$ holds through $|J|=j_0$ since it needs
no transverse derivative of $Y$.
For $\mathscr S_\omega u$ the leading
first jet uses the screen bound for the full metric
and the uniform reference screen jet. This supplies
the low coefficient in the quadratic energy estimate.

\subsection{The currents in the gap and the interior}
\paragraph{The weight across the positive face.}
On the positive part of the gap $f/(-f')\lesssim W$.
Hence the mixed deformation leaves an integrable
coefficient $C T^{-2+2\rho'}B$. The good block and
the bulk conversion use this same ratio. In the collar
joining $f(w)$ to $f(q)$ the useful bounds are now
\begin{equation}
 -\partial_w f_*\simeq f_*/B,\qquad
 |\partial_z f_*|+T^{-1}|\nabla_\omega f_*|
             \le C\epsilon_1 f_*/T .
\end{equation}
In fact $|q-w|\le\epsilon_1 B$, $|R_z|\le\epsilon_1 B/T$
and $|\nabla_\omega R|\le\epsilon_1 B$ there by the
small graph bounds. The derivative of the interpolation
cutoff multiplies a relative difference $O(\epsilon_1)$.
The last coefficient contributes at most
$C\epsilon_1\int_I F(\tau)^2\,d\tau/\tau$.
We keep it together with the errors on the inner annuli
in the summation of the current. At the face the weights
and the multipliers agree on an open collar.

On the inner annuli the bad weight derivative costs
$C|g-m|/Q$ relative to the energy. The value estimates
below give a coefficient $C\epsilon_1/T+O(T^{-1-\eta})$.
The good part controls the bulk with weight $f/Q$ on
$r/t\ge3/4$.

\subsubsection{Estimates in the interior}
We give a direct argument using the equation of the
total metric for the low derivatives. Freeze $\tau=T$
and use round auxiliary annuli $\mathcal A_Q$ of length
comparable to $Q$ in $v$, where
$v\simeq q\simeq Q$, $B=T^\beta\lesssim Q\lesssim T$
and $r\ge t/5$. They cover the inner region $r\ge t/4$
with a fixed overlap. Choose the lower endpoint of the first annulus
at $v=\lambda_0 T^\beta$ with
$y_1<2^{-\beta}\lambda_0<y_+$. Take
$2^{-\beta}\lambda_0$ also strictly above the upper
support ratios in $w/D$ of all positive mixed tapers.
This is possible since the list is finite and each
taper ends strictly before the face. At the lower
endpoint $z=2T-v$ and hence
\begin{equation}
 v/z^\beta=2^{-\beta}\lambda_0+O(T^{-p}),\qquad
 q/z^\beta=v/z^\beta+O(E).
\end{equation}
Choose $E$ small and $T$ large relative to these fixed
separations. Then the lower sphere lies in the gap
where $\gseed=e$, at every angle. Since $v/z^\beta$
increases with $v$ and $q$ increases along the slice
by the graph bounds, the whole annulus has this
reference. Enlarge its upper endpoint by a fixed
factor to include the full positive face. In particular
the interval estimates below use round spheres even
when the face itself depends on the angle.

Write $H_{\rm ord}$ for the square root of the ordinary
metric current on this slice. Include the incoming
value in the radial bound by setting
\begin{equation}
 H=H_{\rm ord}+ E^{m_J}T^{1-A_{\rm e}}B^{-\kappa},\qquad
 H_Q=Q^\gamma H,\qquad
 m_Q=E Q^{-p}+Q^{-\kappa}H,\qquad
 \delta_Q=\epsilon_1 B/Q+m_Q .
\end{equation}
The unweighted derivative norm of $u$ from the
advanced edge through $\mathcal A_Q$ is at most
$C Q^\gamma H_{\rm ord}$ by the lower bound for
the weight. The radial path has length $O(Q)$,
since the incoming label has size comparable to $B$.
The commuted incoming value is $O(E^{m_J}T^{-A_{\rm e}})$
pointwise. Its contribution to the annular $L^2$
norm is at most $CE^{m_J}T^{1-A_{\rm e}}Q^{1/2}$, by
the radial area factor and the annulus width. This
is bounded by the extra term in $QH_Q$: the
weight relation $\gamma=1/2-\kappa$ gives
$Q^{1/2}/Q^{1+\gamma}=Q^{\kappa-1}\lesssim B^{-\kappa}$
because $0<\kappa<1/2$. Integrating from the incoming
value and using two rotations then gives
\begin{equation}
 \|Z^{\le N}u\|_{L^2(\mathcal A_Q)}\lesssim QH_Q,
 \qquad |Z^{\le N-2}u|\lesssim T^{-1} Q^{1-\kappa}H .
\end{equation}
Here and in the annular proof the $L^2$ measure is
comparable to $T^2\,dv\,d\omega$. Thus the low metric
values satisfy $|Z^{\le N-2}(g-m)|\lesssim (Q/T)\delta_Q$
by the free estimates, taking $E\le\epsilon_1$.
Both $m_Q$ and $Q^{-\kappa}H$ tend uniformly to zero
on the unit class since $\beta\kappa>\rho$.

We verify the coordinate errors in the boost inversion.
The cutoff in $v$ acts strictly inside the positive face,
where the multiplier is already $\partial_t$. Only on
$Q\simeq B$ do the two sets of fields differ.
\begin{itemize}
\item \emph{Derivatives of the inverse map.}
On the support of this change of coordinates write
$w=Q_s(z,q,\omega)$ and $v=q+\chi(q/z^\beta)(w-q)$.
On the fixed annulus use variables $z/T,q/Q,w/Q,\omega$.
In these variables $(R-w)/Q$ is $O(E)$ through $N+2$
orders by the graph estimates, since $|w|\simeq Q$.
The derivative of $R/Q$ in $w/Q$ is $R_w=1+O(E)$.
In each differentiated implicit equation the highest
derivative of $(w-q)/Q$ has this coefficient, and every
remaining term contains a derivative of $(R-w)/Q$.
Induction and the bounded scaled derivatives of $\chi$ give
\begin{equation}
 |\partial_q^i\partial_z^j\nabla_\omega^k(v-q)|
 \lesssim_N E Q^{1-i}T^{-j},\qquad i+j+k\le N+2 .
\end{equation}
The same proof gives the inverse bounds since $v_q=1+O(E)$.
Thus each auxiliary field has bounded coefficients in the
scaled variables through order $N+1$.
\item \emph{Flat operator.}
In physical null coordinates
\begin{equation}
 m^{-1}(dv,dv)=-4v_qv_z+r^{-2}|\nabla_\omega v|^2,\qquad
 \Box_m v=-4v_{qz}+2r^{-1}(v_z-v_q)+r^{-2}\Delta_\omega v .
\end{equation}
In particular $v_{qq}$ drops out of the flat drift.
Subtracting $-2/\bar r$ and using $|r-\bar r|\lesssim E Q$
gives an error $O(E/T)$. Relative to the auxiliary flat
operator the pure coefficient is $O(E Q/T)$, the remaining
normalized principal coefficients are $O(E)$ and the other
normalized drifts are $O(E/T)$. All these estimates hold
through $N$ auxiliary fields.
\item \emph{Metric contribution to the drift.}
The Cartesian Hessian of $v$ costs $O(Q^{-1})$ through
$N$ fields. For $j\le N-2$ the product rule therefore gives
\begin{equation}
 |Z^{\le j}(L_g v-\Box_m v)|
 \lesssim_N Q^{-1}|Z^{\le j}(g-m)|
 \lesssim_N \delta_Q/T .
\end{equation}
At higher orders the same first inequality holds with the
sum of all words on the right, since at most one factor
in the differentiated inverse metric has order above $N-2$.
For the perturbation the required estimate on the annulus is
$Q^{-1}\|Z^{\le N}u\|_2\lesssim H_Q$ by radial integration.
Thus the large second label derivative of the cutoff requires
no extra derivative of the solution.
\end{itemize}
For the nonlinear terms we need the Cartesian commutators.
For any scalar $\varphi$ and $1\le j\le N$,
\begin{equation}\label{eq:inner-cartesian-brackets}
 \begin{split}
 |[Z^j,\partial]\varphi|&\lesssim_N
             |\partial Z^{\le j-1}\varphi|,\\
 |[Z^j,\partial^2]\varphi|&\lesssim_N
 |\partial^2 Z^{\le j-1}\varphi|
              +Q^{-1}|\partial Z^{\le j-1}\varphi|.
 \end{split}
\end{equation}
Here each right side denotes a sum over words. Indeed write
$\partial_\alpha=M_\alpha{}^\mu\bar\partial_\mu$ in terms
of auxiliary Cartesian translations. The Jacobian $M$ and
its inverse have bounded scaled derivatives through $N+1$
orders, and one Cartesian derivative costs $Q^{-1}$.
Since $[Z,\bar\partial_\mu]$ is a constant combination of
auxiliary translations, $[Z,\partial_\alpha]$ is a combination
of physical translations with coefficients bounded through
$N$ scaled orders. In the bracket with two derivatives,
a derivative on such a coefficient costs $Q^{-1}$ through
$N-1$ further fields. Induction gives both estimates.
In particular the first estimate has no term involving
an undifferentiated $\varphi$.

After substituting $z\partial_z=B_r+v\partial_v$
with $B_r=z\partial_z-v\partial_v$, the coefficient
of $\partial_v^2$ is
\begin{equation}
 g^{-1}(dv+(v/z)dz,dv+(v/z)dz)
                 =-4v/z+O((Q/T)\delta_Q).
\end{equation}
Its absolute value is bounded below by $cQ/T$.
The low commutations of the coefficient divided by
$Q/T$ are bounded by the value estimate. Thus for
any scalar $\varphi$, with $G_v$ denoting the good
slots at fixed $v$, one has
\begin{equation}
 Q|\partial^2\varphi|+
 T\big(|G_v\partial_v\varphi|+|G_vG_v\varphi|\big)
 \lesssim |\partial Z^{\le1}\varphi|+T|L_g\varphi| .
\end{equation}
Indeed the mixed slot is $(v/z)\partial_v^2$ up to
first derivatives of one commuted field divided by $z$,
and the double $z$ slot has coefficient $(v/z)^2$.
The angular slots use rotations. For conversion of the
first term back to Cartesian derivatives use the
coordinate Hessian bound.

Apply the solved identity first to $g$, using its
homogeneous reduced equation. For
$P_i=T\sum_{|J|\le i}|\partial Z^J g|$ we have
\begin{equation}
 \sup_\omega\|P_i\|_{L^2(dv/Q)}\lesssim m_Q,\qquad
 TQ|\partial^2 Z^j g|\lesssim P_{j+1}+P_j^2
\end{equation}
for $i,j\le N-2$. For the first estimate use the round
spheres at fixed $(T,v)$. The angular derivatives are
auxiliary rotations, so \eqref{eq:inner-cartesian-brackets}
and angular Sobolev give
\begin{equation}
 \begin{split}
 \sup_\omega\int_J T^2|\partial Z^{\le i}u|^2\,\frac{dv}{Q}
 &\lesssim_N \frac{T^2}{Q}
 \int_J\!\int_{\mathbb S^2}|\partial Z^{\le i+2}u|^2\,d\omega\,dv\\
 &\lesssim_N Q^{-1}H_Q^2=Q^{-2\kappa}H^2 .
 \end{split}
\end{equation}
Here $J$ is the full radial interval of the annulus. Its
spheres lie on the leaf and the volume density is comparable
to $T^2$. The free comparison adds $CEQ^{-p}$ after taking
the square root. In particular this step uses no radial
supremum estimate.

For the second estimate denote by $D_j$ the sum of the
left sides of the scalar inversion for $\varphi=Z^Ig$,
$|I|\le j$, multiplied by $T$. Set $D_{-1}=0$.
Commuting the reduced equation and using the inversion
gives
\begin{equation}
 D_j\lesssim_N P_{j+1}+P_j^2+\delta_Q D_{j-1}.
\end{equation}
To check this recurrence, take $j\le N-2$ and use only
the radial value bound for the coefficients.
\begin{itemize}
\item By \eqref{eq:inner-cartesian-brackets}, each commuted
gradient in the quadratic term is bounded by $C_N P_j/T$.
The smooth metric coefficients are bounded through $j$
fields. Hence the quadratic contribution after multiplication
by $T^2$ is at most $C_N P_j^2$.
\item Split $L_g=\Box_m+(g^{-1}-m^{-1})^{\alpha\lambda}
\partial_{\alpha\lambda}$. For the second summand the
Cartesian brackets and the product rule give, for $j\ge1$,
\begin{equation}
 \begin{split}
 T^2|[Z^j,L_g-\Box_m]g|
 &\lesssim_N TQ\delta_Q
 \left(|\partial^2 Z^{\le j-1}g|
             +Q^{-1}|\partial Z^{\le j-1}g|\right)\\
 &\lesssim_N \delta_Q(D_{j-1}+P_j).
 \end{split}
\end{equation}
Every Hessian here has strictly fewer than $j$ fields.
\item For $\Box_m$ subtract the auxiliary flat operator,
which commutes with $Z$. The difference vanishes off
$Q\simeq B$. On that collar its pure, mixed or good, and
first order coefficients are respectively $O(EQ/T)$,
$O(E)$ and $O(E/T)$. These bounds persist in brackets
since $[Z,G_v]$ has $\partial_v$ coefficient $O(Q/T)$
and a slot derivative of a bracket coefficient costs
$O(T^{-1})$. Thus $T^2|[Z^j,\Box_m]g|$ is bounded by
$C_NE(D_{j-1}+P_j)$ there, with $E\lesssim\delta_Q$.
\end{itemize}
Iterating down to $j=0$ gives
the stated estimate since $\delta_Q$ is bounded and
$P_j$ increases with $j$. This argument uses no
pointwise bound on a first derivative before the
interval estimate.

At fixed $\tau=T$ and fixed angle the radial derivative
is $\partial_v-\partial_z$. In Cartesian components
it is a bounded linear combination of first derivatives.
Hence the total variation of each component of
$T\partial Z^j g$ on an interval $J$ of length comparable
to $Q$ is at most
\begin{equation}
 C \int_J (P_{j+1}+P_j^2)\,\frac{dv}{Q}
    \lesssim m_Q+m_Q^2.
\end{equation}
Here we used Cauchy--Schwarz for the linear term
and the normalized square mean for the quadratic term.
The same mean gives a point where $|T\partial Z^j g|\lesssim m_Q$,
so the supremum is $O(m_Q)$ for late launch. This works
also on a one-sided interval at the first annulus.
Use this bound through $j+1$ in the Hessian estimate
through $j$. Keeping the two ranges separate gives
\begin{equation}
 T|\partial Z^i g|\lesssim m_Q\quad(i+3\le N),\qquad
 TQ|\partial^2 Z^j g|\lesssim m_Q\quad(j+4\le N).
\end{equation}
For the count use the interval estimate once through
$j+1$ and the solved identity through $j$. The first
step needs $P_{j+2}$ in the interval mean, with two
rotations, and commuted values of the coefficients
through $j+1$. The last step requires no more derivatives.
The same estimates hold for $u$ by the free bounds.
In particular $Q\gtrsim T^\beta$ and $H\le T^\rho$
give
\begin{equation}
 |\partial g|\lesssim T^{-1}
    \big(E T^{-\beta p}+T^{-(\beta\kappa-\rho)}\big).
\end{equation}
This estimate is uniform down to the annulus adjoining
the cone. The two positive powers are the ones used
in the exterior-of-the-gap part of the causal completeness
criterion.

For the top orders put
\begin{equation}
 X_Q=Q\|\partial^2 Z^{\le N-1}u\|_2,\qquad
 Y_Q=\sum_{|I|\le N}\|L_g Z^Iu\|_2,\qquad
 R_Q=\|Z^{\le N}\mathscr R(e)\|_2 .
\end{equation}
The scalar inversion gives $X_Q\lesssim H_Q+TY_Q$.
Subtract the equation of $e$ and commute after
subtracting the auxiliary flat principal part. We claim
\begin{equation}
 TY_Q\lesssim_N T R_Q+\delta_Q(H_Q+X_Q+TY_Q).
\end{equation}
On the coordinate collar use the three flat coefficient
bounds above. For a shorter word its mixed and good
slots use the second part of the inversion, and the
pure slot carries $Q/T$. The contribution after
multiplication by $T$ is at most
$C_N\epsilon_1(H_Q+X_Q+TY_Q)$ there. Outside the
collar the flat commutator vanishes. For the inverse
deviation the principal products contain a commuted
coefficient multiplying $\partial^2 Z^j u$ or
$Q^{-1}\partial Z^j u$ for $j<N$, by the coordinate
bounds. A low coefficient costs $C(Q/T)\delta_Q$.
Use this pointwise coefficient estimate through $N-2$
fields. A coefficient with at least $N-1$ fields leaves
at most one field on the Hessian. Thus its pointwise
bound is available even for $N=5$. In a product of two
gradients the lower order is at most $\lfloor N/2\rfloor
\le N-3$. In particular at $N=5$ a term with three fields
on the coefficient and two on the Hessian is estimated
with the Hessian in $L^2$.
For a high coefficient of the free inverse use
$CE B/T$. A high factor from the inverse difference
costs $C QH_Q$ in $L^2$, paired with a low factor
bounded by $C m_Q/(TQ)$. This also controls the
inverse difference on $\partial^2e$, since high
derivatives of the prescribed Hessian have the same
free bound. If derivatives of a smooth coefficient
are distributed, place the highest perturbation value
in $L^2$ and the remaining low values in $L^\infty$.

For the quadratic difference subtract the products
before assigning the high factor. A differentiated
perturbation in $L^2$ costs $CH_Q$, and the low gradient
costs $Cm_Q/T$. If the high derivative is on a prescribed
gradient, the same $Cm_Q/T$ bound follows from the
commuted free estimates and the other factor still
contains a perturbation. A high perturbation value in
a smooth coefficient costs $CQH_Q$, paired with two
low gradients of size $Cm_Q/T$. After multiplication
by $T$, these two kinds of terms cost respectively
$Cm_QH_Q$ and $C(Q/T)m_Q^2H_Q$. The latter fits the
former since $Q\lesssim T$ and $m_Q$ is uniformly small.
For the principal terms a high coefficient paired with
a low Hessian costs $T(QH_Q)(m_Q/(TQ))=m_Q H_Q$.
A low coefficient paired with a high Hessian costs
$T(Q/T)\delta_Q\|\partial^2 Z^{\le N-1}u\|_2
=\delta_Q X_Q$. Together with the coordinate commutator
these bounds prove the claimed inequality. Keep the two estimates at the same annulus scale and
substitute $X_Q\le C_{\mathrm{inv}}(H_Q+TY_Q)$ in the
source inequality. This gives
\begin{equation}
 TY_Q\le C_N T R_Q
      +C_N(1+C_{\mathrm{inv}})\delta_Q(H_Q+TY_Q).
\end{equation}
Choose the launch scale and the metric smallness so
that $C_N(1+C_{\mathrm{inv}})\delta_Q\le1/2$
simultaneously for all $Q\gtrsim B$. This is possible
because
$\delta_Q\lesssim \epsilon_1+E T^{-\beta p}
                        +T^{-(\beta\kappa-\rho)}$
on the unit class. Absorb the last $TY_Q$ term and
multiply by the local weight $Q^{-\gamma}$:
\begin{equation}
 Q^{-\gamma}TY_Q\lesssim_N Q^{-\gamma}T R_Q+\delta_Q H.
\end{equation}
The corresponding estimate for $X_Q$ follows from the
inversion with this bound on $Y_Q$. This uses the
first derivatives at order $N$ and the Hessian only
through order $N-1$. The argument includes the first
annulus since the cutoff-coordinate terms there are
already among the terms with coefficient $\delta_Q$.

\paragraph{Summation on the inner annuli.}
Keep the two local norms
\begin{equation}
 h_Q=Q^{-\gamma}\|\partial Z^{\le N}u\|_{L^2(\mathcal A_Q)},
 \qquad
 v_Q=Q^{-1-\gamma}\|Z^{\le N}u\|_{L^2(\mathcal A_Q)} .
\end{equation}
Then $\sum_Q(h_Q^2+v_Q^2)\lesssim H^2$. The derivative
bound follows by finite overlap. For the values let
$v_0=\lambda_0 B$ be the lower sphere of the first annulus.
For $\varphi=Z^I u$ the radial estimate from the incoming
face gives
\begin{equation}
 T\|\varphi(v_0,\cdot)\|_{L^2_\omega}
 \lesssim E^{m_J}T^{1-A_{\rm e}}+B^{1/2+\gamma}H_{\rm ord}
 \lesssim B^{1/2+\gamma}H .
\end{equation}
Indeed the integration length is $O(B)$ on each ray
and the weight is bounded below by $cB^{-2\gamma}$.
The incoming term fits since $1/2+\gamma-\kappa=1-2\kappa>0$.
Along the leaf write $\mathfrak D=\partial_v-\partial_z$.
Integrating the derivative of $v^{-1-2\gamma}|\varphi|^2$
on $[v_0,V]$ gives
\begin{equation}
 \int_{v_0}^V v^{-2-2\gamma}|\varphi|^2\,dv
 \le 2v_0^{-1-2\gamma}|\varphi(v_0)|^2+
 4\int_{v_0}^V v^{-2\gamma}|\mathfrak D\varphi|^2\,dv .
\end{equation}
Here the upper boundary term is nonpositive and
$1+2\gamma\ge1$. Integrate in angle with the common
factor $T^2$ and use $v\simeq Q$ and finite overlap.
This proves the claim on the whole annular region,
including the first overlap with the gap.

The local form of the source estimate is
\begin{equation}\label{eq:local-annular-commutation}
 Q^{-\gamma}TY_Q\lesssim_N
 Q^{-\gamma}T R_Q+\epsilon_1(B/Q)h_Q+m_Q(h_Q+v_Q).
\end{equation}
Indeed scalar inversion gives $X_Q\lesssim Q^\gamma h_Q+TY_Q$.
The coordinate commutator and the low inverse coefficients
use this bound on the same annulus. For a high perturbation
value use $Q^{1+\gamma}v_Q$ against a low Hessian or two
gradients. After multiplication by $TQ^{-\gamma}$ this
costs at most $C(m_Q+(Q/T)m_Q^2)v_Q$. The same absorption
of $TY_Q$ proves the formula. Its restriction to a part
of an annulus uses the two local norms on that part,
with the low pointwise bounds still taken on full annuli.

Taking the square sum and using $f_*\simeq Q^{-2\gamma}$,
we conclude that
\begin{equation}
 T\|\sqrt{f_*} L_g Z^{\le N}u\|_{L^2(\mathrm{annuli})}
 \lesssim_N
 \left(\sum_Q Q^{-2\gamma}T^2R_Q^2\right)^{1/2}
 +(\epsilon_1+E B^{-p}+B^{-\kappa}H)H .
\end{equation}
The independent term is bounded by the previous sum of
free source norms, hence by $CE^2 T^l$. For the nonlinear
terms only $\sup_Q m_Q$ enters. This avoids the geometric
series factors $(1-2^{-p})^{-1}$ and $(1-2^{-\kappa})^{-1}$
in their summation. On the unit class the two decreasing
coefficients are $O(T^{-\eta})$ for
$0<\eta\le\min(\beta p,\beta\kappa-\rho)$. The incoming
addition in $H$ costs at most $CE^{m_J}T^{1-A_{\rm e}}B^{-\kappa}$
in the normalized source, which fits the independent bound
for $A_{\rm e}\ge2$.
In particular the small coefficient $\epsilon_1 B/Q$
does not multiply an energy accumulated from the advanced face.

\paragraph{The ball about the axis.}
Freeze the leaf parameter $T$ and use $s=t/T$, $y=x/T$
and $D=T\partial$ with the measure $dy$ on $|y|\le1/3$.
The spacetime commutators here are the physical ones.
Restrict to the graph $s=h_{\rm leaf}(y)$, which includes
the flat case $h_{\rm leaf}=1$. Its first two spatial
derivatives are bounded independently of $T$. In the
interpolation the two cutoff derivatives cost $O(d^{-2})$
against $\sqrt{1+|y|^2}-1=O(d^2)$, and near zero the
graph is smooth in $|y|^2$. If $a_i=\partial_{y_i}h_{\rm leaf}$,
the two derivatives of a restricted scalar are obtained
by applying, before restriction,
\begin{equation}
 D_i+a_iD_0,\qquad
 D_iD_j+a_iD_0D_j+a_jD_iD_0+a_ia_jD_0^2
                         +(\partial_{y_i}a_j)D_0 .
\end{equation}
Thus spatial Sobolev on the fixed ball uses only the
ambient derivatives indicated below.
Let $h=g-m$, $n=\lfloor N/2\rfloor$,
\begin{equation}
 b_T=T^{-\kappa}H_{\rm ord}+e_T,\qquad c_T=E T^{-p},\qquad
 e_T=E^{m_J}T^{1/2-A_{\rm e}}B^{-1/2},\qquad
 X_T=\|D^2 Z^{\le N-1}h\|_2 .
\end{equation}
Here $H_{\rm ord}$ denotes the ordinary flux from the
axis to the advanced face. For each commuted field
$Z^I u$ apply homogeneous three-dimensional Sobolev
on the spatial parametrization of the leaf to the
zero extension of $(1-\chi_{\rm e})Z^Iu$.
This field agrees with $Z^Iu$ on the ball. The
undifferentiated cutoff multiplies a derivative with
unweighted norm at most $CT^\gamma H_{\rm ord}$.
When the tangential derivative falls on the cutoff,
its size is $O(B^{-1})$. The collar volume is
$O(T^2 B)$ and the commuted exterior value is at
most $CE^{m_J}T^{-A_{\rm e}}$. Thus the added unweighted
derivative norm is at most $CE^{m_J}T^{1-A_{\rm e}}B^{-1/2}$.
Rescaling to $y=x/T$ multiplies the derivative norm
by $T^{-1/2}$, giving exactly the term $e_T$.
Restriction to the ball and addition of the free
bounds give
\begin{equation}
 \|Z^{\le N}h\|_6+\|D Z^{\le N}h\|_2
             \lesssim b_T+c_T .
\end{equation} We show that $X_T\lesssim_N b_T+c_T$
on the branch issuing from small local data.

In the following inversion use
$B_i=t\partial_i+x_i\partial_t$.
If the commutation list uses the boost centered at
the initial slice, then
$B_i=((t-1)\partial_i+x_i\partial_t)+\partial_i$.
Thus this inversion field is a constant combination
of one permitted boost and one translation.
Applying it to a shorter word uses at most one
additional field in the energy count.
Differentiate $B_i=sD_i+y_iD_0$ in spacetime first.
At a point on the leaf put $v_i=y_i/s$ and
$F_\varphi=|D\varphi|+\sum_i|DB_i\varphi|$. Then
\begin{equation}
 \begin{split}
 D_0D_i\varphi&=-v_iD_0^2\varphi+
                  s^{-1}(D_0B_i\varphi-D_i\varphi),\\
 D_jD_i\varphi&=-v_iD_jD_0\varphi+
                  s^{-1}(D_jB_i\varphi-\delta_{ij}D_0\varphi).
 \end{split}
\end{equation}
For $P_T=b_T+c_T+X_T$ temporarily small, spatial Sobolev
gives $|h|\lesssim P_T$. Substitution in $T^2L_g$ gives
the coefficient
\begin{equation}
 g^{-1}(dt-v_i dx^i,dt-v_i dx^i)=-1+|v|^2+O(P_T)
\end{equation}
on $D_0^2$. Since $|v|\le1/2$ and $s$ is bounded away
from zero, we obtain throughout the ball
\begin{equation}
 |D^2\varphi|\lesssim F_\varphi+|T^2 L_g\varphi|.
\end{equation}
Only the value of the graph enters this inversion.
The graph agrees with the flat slice near the incoming
cutoff, so its contribution to the homogeneous Sobolev
bound remains $O(e_T)$. The free interior symbols hold
uniformly on the graph since $t-r\simeq T$.

The inversion on the ball proceeds in three steps.
\begin{itemize}
\item \emph{Lower orders.} We first estimate the lower Hessians in $L^6$ on
the fixed ball. Put $Y_T=\|D^2 Z^{\le n}h\|_6$.
Restriction to the graph and spatial $H^1$ embedding give
\begin{equation}
 \|D Z^{\le n+1}h\|_6+\|Z^{\le n}h\|_\infty
 \lesssim P_T,\qquad
 \|D Z^{\le n}h\|_\infty\lesssim P_T+Y_T .
\end{equation}
The first inequality uses $n+1\le N-1$. The second
uses $W^{1,6}\subset L^\infty$ applied to the restricted
first derivatives. In particular only the slope of the
graph enters their spatial differentiation.

For $|I|\le n$, commute after subtracting the flat
operator. Each principal commutator is a product of an
inverse deviation or its derivatives with $D^2 Z^J h$,
$|J|<|I|$. Indeed boosts and rotations commute with
the flat wave operator and their brackets with $D$ are
constant combinations of $D$. The coefficient costs
$C_N P_T$ in supremum norm by smooth inversion.
In each quadratic term put one gradient in $L^6$
and the other in $L^\infty$. The scalar inversion
therefore gives
\begin{equation}
 Y_T\le C_N\big(P_T+P_T Y_T+P_T(P_T+Y_T)\big).
\end{equation}
Here the linear term comes from $DB_i Z^I h$ and
$D Z^I h$ in $L^6$. The norm $Y_T$ is finite on
each local leaf by the retained regularity. Smallness
of $P_T$ gives $Y_T\lesssim_N P_T$ by absorption,
without a separate bootstrap on $Y_T$.

\item \emph{Top order.} At the full order we now have
\begin{equation}
 \|T^2 L_g Z^{\le N}h\|_2\lesssim_N P_T^2 .
\end{equation}
Only one factor can carry more than $n$ fields.
A high gradient or Hessian takes $L^2$, with the
Hessian carrying at most $N-1$ fields. If a high
value occurs in a coefficient, place it in $L^6$
and a low Hessian or gradient in $L^3$, using the
finite volume and the preceding $L^6$ bounds.
All remaining values and gradients are bounded in
$L^\infty$. With no high factor use $L^2$ for one
differentiated factor. Applying the scalar inversion
through order $N-1$ yields
\begin{equation}
 X_T\le C_N(b_T+c_T+P_T^2).
\end{equation}
With $a_T=b_T+c_T$ take $C_N\ge1$ large enough
for the preceding absorption on $P_T\le1/(4C_N)$.
If $a_T\le1/(32C_N^2)$ and $X_T\le1/(8C_N)$, then
$X_T\le C_N(a_T+2a_T^2)+X_T/4$ and hence
$X_T\le2C_Na_T\le1/(16C_N)$.
Since $b_T+c_T\lesssim T^{\rho-\kappa}+E T^{-p}$,
late launch and initial smallness exclude a first
crossing by continuity on the moving balls. In particular
$|h|+T|\partial h|\lesssim_N b_T+c_T$ there.

\item \emph{Pointwise recovery.} For the pointwise Hessian use the inversion on $h$
itself, since $DB_i h$ is bounded by the preceding
spatial embedding and the scaled equation is quadratic.
This gives $T^2|\partial^2 h|\lesssim_N b_T+c_T$.
We also retain the sharper value estimate for $u=g-e$.
Since $\Box_m Z^I(e-m)=0$, subtraction costs only
the inverse deviation on the free Hessian, bounded by
$C c_T P_T$ in both source norms below. Thus
\begin{equation}
 \|T^2L_g Z^{\le N}u\|_2+
 \|T^2L_g Z^{\le n}u\|_6\lesssim_N (b_T+c_T)^2 .
\end{equation}
First invert in $L^2$ through $N-1$ fields.
Since $\|D Z^{\le N}u\|_2\lesssim b_T$, spatial Sobolev
embedding gives
\begin{equation}
 \|D Z^{\le n+1}u\|_6
 \lesssim b_T+\|D^2 Z^{\le N-1}u\|_2
 \lesssim_N b_T+c_T^2 .
\end{equation}
 Inversion in $L^6$ through
$n$ fields and then $W^{1,6}$ embedding give
\begin{equation}
 \|D^2 Z^{\le n}u\|_6+\|D Z^{\le n}u\|_\infty
       +\|u\|_\infty\lesssim_N b_T+c_T^2 .
\end{equation}
This includes $DB_i u$ since $n\ge1$.
Also
\begin{equation}
 T^2 L_g u=\mathbb Q(g)(Dg,Dg)
                -(g^{-1}-m^{-1}):D^2(e-m)
\end{equation}
has pointwise size $O((b_T+c_T)^2)$ by the preceding
first derivative and free bounds. The scalar inversion
therefore gives $T^2|\partial^2u|\lesssim_N b_T+c_T^2$,
including at the axis. This application uses one boost
on the uncommuted perturbation.

\end{itemize}
Returning to the weighted slice norm
multiplies the source by $T^{3/2-2-\gamma}=T^{\kappa-1}$.
Thus the contribution to $T$ times the source norm is
bounded by
\begin{equation}
 C_N T^\kappa(b_T+c_T)^2
 \lesssim_N (b_T+c_T)(H_{\rm ord}+T^\kappa e_T)
                          +E^2 T^{\kappa-2p}.
\end{equation}
Here $T^\kappa b_T=H_{\rm ord}+T^\kappa e_T$.
Since $T^\kappa e_T=E^{m_J}T^{\kappa+p/2-A_{\rm e}}$,
the hypotheses $\kappa,p<1/2$ and $A_{\rm e}\ge2$ give
$T^\kappa e_T\le E^{m_J}T^{-5/4}$. Thus the second
factor contributes an independent error bounded by
$C E^{m_J}T^{-5/4}$, using boundedness of $b_T+c_T$
on the bootstrap interval.
The other power margins follow from $\rho<\kappa<2p$.
The ball overlaps the annuli. All estimates restrict
the volume terms of the same identity and introduce
no boundary flux between these regions.

\subsubsection{Commuted equations near the cone}
Let $\Delta=\Phi(g)-\Phi(\gseed)$, with $\Phi(h)=d_h h^{-1}$.
Write $\Delta=\Delta_{\rm i}+\Delta_{\rm e}$ with
$\Delta_{\rm e}=\chi_{\rm e}\Delta$ supported on the
incoming collar and equal to $\Delta$ near the face.
Extend $\Delta_{\rm i}$ by zero across the face.
We first estimate the primitive of this interior part
\begin{equation}
 {\cal I}[\Delta_{\rm i}](z,w,\omega)
       =\int_{w_-}^w I(\Delta_{\rm i})(z,v,\omega)\,dv .
\end{equation}
Let $I=[T,U]$ with $2S\le T\le U\le2T$. Fix a uniform
constant $C_*$ bounding the gap width on these slabs
in units of $B=T^\beta$, and put
\begin{equation}
 J_T=[T-C_*B,T],\qquad I^-=J_T\cup I .
\end{equation}
Take $S$ large enough that $C_*T^{-p}\le1/2$.
Use the ordinary metric flux alone in the enlarged time norm.
The incoming value in the annular estimate is treated separately.
Put
\begin{equation}
 E_N(T)^2=\int_{I^-} H_{\rm ord}(\tau)^2\,\frac{d\tau}{\tau},
 \qquad
 \|P\|_{\mathcal Y(I)}^2=
                   \int_I \tau\,|P(\tau)|^2\,d\tau .
\end{equation}
When $P$ is a spatial field, take its $L^2(d\mu_\tau)$
norm on the indicated region first. Let $\mathcal B_N(T)$
denote the metric good derivative bulk norm on the
enlarged gap. The time measure for this bulk is
$d\tau$. Weights are $\sqrt f$ in the derivative norm
and $\sqrt{-f'}$ in the bulk. They are equivalent to the
actual gap weights in the collar, with fixed equivalence
constants. All the norms use volumes comparable to
$T^2dw\,d\omega$ on slices and $T^2dz\,dw\,d\omega$ in
spacetime. At fixed $z$ an integral from $w_-$ to $w$
uses only $\tau'=\tau-(w-v)/2\le\tau$ and
$\tau-\tau'\le C_*B$. Thus the entire integration
segment stays in $I^-$ up to the last leaf.

To preserve the number of boosts in the density estimate,
keep both null translations in the expansion. With
$B_r=z\partial_z-w\partial_w$ and $Q=\partial_w$ we have
\begin{equation}
 2\partial_z=\bar\partial_t+\omega^i\bar\partial_i,
 \qquad 2Q=\bar\partial_t-\omega^i\bar\partial_i,
 \qquad B_r=\omega^i\bar B_i .
\end{equation}
A spatial translation is a combination of $\partial_z,Q$
and rotations with angular coefficients and the factor
$1/\bar r$ on its angular part. A boost is a combination
of $B_r$ and rotations with bounded coefficients depending
on $w/z$ and $\omega$. Thus a word with $j$ boosts expands
into words of no greater length with at most $j$ radial
boosts. All coefficient derivatives are bounded on the gap.
Move the $Q$ factors to the left using $[B_r,Q]=Q$ and
$[\partial_z,Q]=[\Omega,Q]=0$. For
$\mathcal V F=\int_{w_-}^w F\,dv$ the rules are
\begin{equation}
 \begin{aligned}
 B_r\mathcal V F&=\mathcal V(B_r F-F),&
 \Omega\mathcal V F&=\mathcal V(\Omega F),\\
 \partial_z\mathcal V F&=\mathcal V(\partial_z F),&
 Q\mathcal V F&=F .
 \end{aligned}
\end{equation}
In the first three formulas $F$ must vanish at the lower
endpoint. Here that holds through the required orders
because every integrand is linear in $\Delta_{\rm i}$
and its derivatives. The derivative of the collar
cutoff in the good derivative of $\Delta_{\rm i}$
is controlled by the prescribed exterior comparison.
A derivative of $\chi_{\rm e}(q/D)$ in a good slot
costs $O(T^{-1})$ there, using the graph bounds.
If tangential commutations differentiate this cutoff,
the resulting coefficients remain bounded in the
scaled collar symbols. For the interior integrand these commutations also have an
exact formula at arbitrary order. With $k,j\ge0$ one has
\begin{equation}
 Q^k B_r^j\mathcal V F=
 \begin{cases}
   \mathcal V (B_r-1)^jF,& k=0,\\
   (B_r-k)^j Q^{k-1}F,& k\ge1 .
 \end{cases}
\end{equation}
Indeed $B_r\mathcal V=\mathcal V(B_r-1)$ on inputs
vanishing near the incoming face, and
$Q^k B_r=(B_r-k)Q^k$. Apply the identities before
restricting the time interval. Rotations commute with
$Q,B_r,\partial_z$, and $[\partial_z,B_r]=\partial_z$.
Thus reordering any word into these slots preserves its
length in the leading term and lowers the length in each
bracket term. The only terms with an integral at the
highest order have no normal translation. For them
$I(\Delta_{\rm i})$ gives $GZ^{\le N}\Delta_{\rm i}$ or
$T^{-1}Z^{\le N}\Delta_{\rm i}$, since $N_w=O(T^{-1})$.
The brackets of the radial boost and rotations with good
derivatives remain good, and
$[\partial_z,z^{-1}\partial_A]=-z^{-2}\partial_A$.
An angular coefficient differentiated in a good slot
costs $O(T^{-1})$. All these terms retain at most the
original number of boosts.
For an endpoint term the first $Q$ removes the
primitive, leaving at most $N-1$ commutations on the
integrand. In the slots $G=(\partial_z,z^{-1}\partial_A)$
at fixed $(z,w,\omega)$, $Q$ commutes with both good
derivatives. Thus the remaining endpoint commutations
retain a good derivative or a value with coefficient
$O(T^{-1})$. This also controls the converse use of the basis
$B_r,\Omega,Q$, since $B_r$ and $Q$ are bounded angular
combinations of the auxiliary boosts and translations.

We first record the norms of the density difference
on the part $\mathcal D$ of the gap with $\tau\in I^-$. Set
\begin{equation}
 V_N=\|\sqrt f\,Z^{\le N}\Delta_{\rm i}\|_{L^2(\mathcal D)},
 \qquad
 P_N=\|\sqrt{-f'}\,G Z^{\le N}\Delta_{\rm i}\|_{L^2(\mathcal D)} .
\end{equation}
Then
\begin{equation}
 \begin{split}
 V_N&\lesssim T^{1/2}B E_N(T)
                       + E^{m_J}T^{3/2-A_{\rm e}}B^{b+1/2},\\
 P_N&\lesssim\mathcal B_N(T)
        + T^{-1-p+\rho'}(TB)^{1/2}E_N(T)
        + E^{m_J}T^{1/2-A_{\rm e}}B^b .
 \end{split}
\end{equation}
Indeed write
$\Delta_{\rm i}=\int_0^1 D\Phi_{\gseed+\sigma u}(1-\chi_{\rm e})u\,d\sigma$.
The factor $(1-\chi_{\rm e})u$ has zero lower trace.
When its first derivative falls on the cutoff, the high
precision comparison bounds the resulting term by
$CE^{m_J}T^{-A_{\rm e}}B^{-1}$ in an ordinary slot and by
$CE^{m_J}T^{-A_{\rm e}-1}$ in a good slot. These estimates
also hold after the scaled collar differentiations.
On the cutoff support one has $W\simeq B$, so its
weighted spacetime volume is $O(T^3B^{2b+1})$ for $f$
and $O(T^3B^{2b})$ for $-f'$. The first cutoff error
uses the ordinary derivative bound with the radial
factor $B$, and the second uses the good derivative
bound directly. This gives the two independent terms
displayed above.
For any commuted value of $u$ the two radial inequalities
on a slice give the respective factors $B$ and $B^{1/2}$
with output weights $\sqrt f$ and $\sqrt{-f'}$.
For the second factor integrate by parts along
the radial segment. Its lower trace is zero and
the upper boundary contribution has favorable sign:
\begin{equation}
 \int -f'|\varphi|^2\,dw
 \le 2\int f|\varphi|\,|\mathfrak D\varphi|\,dw
 \le CB\int f|\mathfrak D\varphi|^2\,dw ,
 \qquad \mathfrak D=Q-\partial_z .
\end{equation}
The last step uses the first radial value inequality.
On the gap the radial volume factor is comparable
to $T^2$, so the result extends to the spatial
volume norm with a uniform constant.
Thus the two output factors are $B$ and $B^{1/2}$,
respectively, in exactly the weights used here.
Here the primitive starts from the zero trace, along
$z=2\tau-w$, with derivative $Q-\partial_z$.
A high value on a coefficient of the product is either
a bounded prescribed symbol or a commuted value of $u$.
In the latter case all other values are of low order.
If no high value occurs, keep the explicit factor
from $u$ in the radial estimate.

Apply the good derivative last. A good derivative of
a perturbation with bounded accompanying factors is
measured directly by the bulk. If another perturbation
carries more than half the fields, put its value in
the second radial inequality and the low good derivative
in the bound $CT^{-1-p+\rho'}$. A good derivative on
the prescribed metric has this bound at every order
used here. Indeed the commutator with a good derivative
can introduce $O(W/T)Q$, and
$T^{-2}W^{1-p}\mathcal L\lesssim T^{-1-p+\rho'}$.
Integrating the radial bound in time gives $(TB)^{1/2}$.
This proves both estimates without a slice supremum
of the highest good derivative.

At fixed $z,\omega$ apply
Lemma~\ref{lem:vacuum-weighted-primitives} on $[-CB,CB]$.
Extend the differentiated inputs by zero outside $\mathcal D$
only for this norm estimate. Indeed $w_-\le v\le w$
at any observation on $T\le\tau\le U$, and
\begin{equation}
 \tau_v=(z+v)/2=\tau-(w-v)/2,\qquad
 0\le \tau-\tau_v\le C_*B,\qquad T-C_*B\le\tau_v\le U ,
\end{equation}
since $B/T=T^{-p}$. Thus the extension preserves the
whole integration segment even on the last leaf.
An endpoint term with a good derivative is controlled
by $P_N$ since $\sqrt f/W\lesssim\sqrt{-f'}$.
For an endpoint value use $V_N$ with coefficient
$O(T^{-1})$. Integrating first in $z,\omega$ with
the common radial volume factor comparable to $T^2$
therefore gives
\begin{equation}
 \|\sqrt f\,Z^{\le N}\mathcal I[\Delta_{\rm i}]/W\|_{L^2(\mathcal D_I)}
 \lesssim B^{1-b}P_N+T^{-1}B^{1/2-b}V_N ,
\end{equation}
where $\mathcal D_I$ is the observed gap and
$dz\,dw=2\,d\tau\,dw$ in absolute value. Here we used
$B^{1/2}\le B^{1-b}$ and $1\le B^{1/2-b}$.
In fact, for each integral remaining after commutation
we can separate a term independent of the observation label.
At fixed $z,\omega$ denote its extended integrand by $F$.
Then
\begin{equation}
 \int_{-CB}^w F(v)\,dv
 =\int_{-CB}^0 F(v)\,dv+\int_0^w F(v)\,dv .
\end{equation}
This is a norm estimate after differentiation. In particular
if $(z+0)/2>U$, the first integral stops at $v=2U-z$
by zero extension. For $w<0$ the two terms cancel on
the part above $w$. No value beyond the last leaf and
no derivative of the truncation enter the calculation.
By the centred estimate, the second integral together
with the local endpoint terms costs at most
$C(B^{1/2}P_N+T^{-1}V_N)$ in the displayed norm.
For the part centred at zero the dependence on the negative
weight can also be tracked. On the negative half set
$x=\log(1+|w|)$ and
$h(x)=e^{(b+1/2)x}F(1-e^x)$. For the model weight $W^{2b}$
the input norm $\|\sqrt f F\|_2$ becomes $\|h\|_2$, and the
output in the centred inequality becomes, up to sign,
\begin{equation}
 x\longmapsto\int_0^x e^{-(1/2-b)(x-y)}h(y)\,dy .
\end{equation}
Young's inequality on $[0,\log(1+CB)]$ gives the factor
$\min\{\log(1+CB),(1/2-b)^{-1}\}$, up to the weight
comparison constants. On the positive half the same
calculation replaces $1/2-b$ by $1/2+\gamma$. Thus the
centred term is bounded on every finite slab even as the
negative weight approaches its critical value. For the chosen
$b=(4-7p)/(8(1-p))$ the long-interval factor on the negative
half is $8(1-p)/(3p)$.

In the time norm the centred contribution, including the local
endpoint terms, is bounded at fixed $p$ by
\begin{equation}
 C_p\big(T^{-p/2}\mathcal B_N(T)+T^{-p}E_N(T)
             +E^{m_J}T^{-A_{\rm e}}B^{b+1/2}\big).
\end{equation}
Indeed its two multipliers on $P_N,V_N$ are
$T^{-1/2}B^{1/2}$ and $T^{-3/2}$. The first sends the
ordinary energy in $P_N$ to $T^{-2p+\rho'}E_N(T)$,
which fits the displayed bound. Both cutoff terms have
the same power of $B$. Only the value at zero requires
the weaker powers below.
With the normal Hessian factor the result is
\begin{equation}
 \left\|\frac{\sqrt f}{TW}\,
        Z^{\le N}\mathcal I[\Delta_{\rm i}]\right\|_{\mathcal Y(I)}
       \lesssim T^{-p/8}\mathcal B_N(T)+T^{-5p/8}E_N(T)
                  +E^{m_J}T^{-A_{\rm e}}B .
\label{eq:vacuum-weight-differentiated-row}
\end{equation}
Indeed conversion to $\mathcal Y(I)$ with the factor
$T^{-1}$ costs $CT^{-1/2}$. Now
$T^{-1/2}B^{1-b}\le T^{-p/8}$ and
$T^{-1}B^{3/2-b}\le T^{-5p/8}$. The additional coefficient
in $P_N$ is $T^{-3p/2+\rho'}$ with $\rho'<p/2$.
The two cutoff contributions yield at most
$CE^{m_J}T^{-A_{\rm e}}B$ after multiplication by $T^{-1/2}$.
They are independent source terms of size
$O(E^{m_J}T^{-1})$ for $A_{\rm e}\ge1+\beta$. With a
logarithmic factor in the Hessian bound take the same
inequality with a strict margin.
For the lowest admissible negative weight
$b_0=1-1/(2\beta)+p/(8\beta)$ these exponents
follow from the exact identities
\begin{equation}
 -\tfrac12+\beta(1-b_0)=-p/8,\qquad
 -1+\beta(3/2-b_0)=-5p/8 .
\end{equation}
Increasing $b$ improves both powers. Multiplication by
$(1+\log T)^C\le C_{p,C}T^{p/16}$ leaves the respective
coefficients $C_{p,C}T^{-p/16}$ on $\mathcal B_N(T)$ and
$C_{p,C}T^{-9p/16}$ on $E_N(T)$. The cutoff term then
costs $C_{p,C}E^{m_J}T^{1-A_{\rm e}-15p/16}$. The endpoint evaluation above
has used one field, so it requires at most $N-1$
fields on the density before its explicit good
derivative. The corresponding terms for
$\Delta_{\rm e}$ are evaluated with the exterior
comparison through $N+1$ orders. An interior
integrand uses one good derivative. Differentiating a limit
uses one of the $N$ fields before the trace is taken. They do not use
another derivative of the unknown in the gap. The corresponding
time integral of the spatial norm is bounded by the
right hand side times $\sqrt{\log(U/T)}$.

The two powers of $B$ on the negative side are sharp
for these input norms. For a fixed nonzero nonnegative
smooth function $\chi$ supported in $(-3/4,-1/2)$,
use $B^{-b}\chi(v/B)$ for the good derivative input
and $B^{-1/2-b}\chi(v/B)$ for the value input.
The weighted norms are comparable to one, while
the primitives on $[-1,0]$ have respective sizes
$B^{1-b}$ and $B^{1/2-b}$ for large $B$.

\subsection{Principal commutators and quadratic terms}
\paragraph{The commutator in the principal part.}
Work in the normalized slots $Q,G$ on the gap and
subtract the auxiliary flat scalar operator, which
commutes with the auxiliary fields. Use $C_{\rm w}[\gseed]$ for
the known principal coefficients. Its double label
coefficient is $\Lambda_{\rm w}[\gseed]$, and
$T|\Lambda_{\rm w}[\gseed]|/W\lesssim T^{-\eta}$, through order $N$.
In the mixed and good slots the difference from the
auxiliary flat operator is $O(\epsilon_1)$, including
the derivatives. Its first order coefficients differ
by $O(\epsilon_1/T)+O(T^{-1-\eta})$. For the label
drift write $P_{\gseed}=C_{\rm w}[\gseed]^{ij}\partial_{ij}$ in Cartesian
coordinates. The exact chain rule gives
\begin{equation}
 P_{\gseed} w=\frac{P_{\gseed} q-R_z P_{\gseed} z-R_A P_{\gseed}\omega^A
                  -C_{\rm w}[\gseed](dx^\alpha,dx^\beta)R_{\alpha\beta}}
                {R_w},\qquad x^\alpha=(z,w,\omega).
\end{equation}
Since $|C_{\rm w}[\gseed]-m^{-1}|=O(E)$, the first numerator term
is $-2/r+O(E/T)$. The next two terms are $O(E/T)$
using $R_z=O(E T^{-p})$, $R_A=O(E T^\beta)$ and the
Cartesian Hessians of $z$ and $\omega$. The $ww$ slot
of the final sum is exactly $\Lambda_{\rm w}[\gseed]R_{ww}$,
bounded by $CT^{-1-\eta}$.
For the mixed angular slot use
$|C_{\rm w}[\gseed](dw,d\omega)|\lesssim E T^{-1-p}$ and
$R_{wA}=O(1)$. The remaining terms are $O(E/T)$
by $R_{wz}=O(E T^{-1-p})$, $R_{zz}=O(E T^{-1-p})$,
$R_{zA}=O(E T^{-p})$ and $R_{AB}=O(E T^\beta)$,
with $d\omega$ of size $O(T^{-1})$. Finally
$R_w=1+O(E)$ and $r/\bar r=1+O(E)$ give
\begin{equation}
 P_{\gseed} w-(-2/\bar r)=O(E/T)+O(T^{-1-\eta}).
\end{equation}
All bounds here use the differentiated symbols of the
contracted slots. In particular differentiation of
$\Lambda_{\rm w}[\gseed]R_{ww}$ preserves the pairing of $W/T$
with $W^{-1}$.
The $z$ and angular drifts have only the ordinary
radial factors. These estimates apply throughout the positive
interpolation by the same prescribed bounds on
$\gseed-m$ and $\Lambda_{\rm w}[\gseed]$.

For the remaining operator write
$K=g^{-1}-C_{\rm w}[\gseed]$ and $k=K(dw,dw)$. The complementary
coefficients depend only on $g^{-1}-\gseed^{-1}$.
To keep the gain available on $k$, use the second line of
\eqref{eq:wave-perturbation-transfer} directly. In the first
term the determinant difference contains a factor of $u$.
In the second the integral contains only $\Delta$ and its
good derivatives. Consequently, with $i\le\lceil N/2\rceil$,
\begin{equation}\label{eq:pointwise-evolving-normal}
 \frac T W|Z^{\le i}k|
 \lesssim \sqrt{\log(2+T)}
    \left(\frac{T^{\rho-5p/8}}W
        +T^{-1+\rho+3p/8}+T^{-p+\rho-\beta\kappa}\right)
   + \frac{E^{m_J}T^{1-A_{\rm e}}}W
 \lesssim_p T^{-p/2}.
\end{equation}
Indeed, through order $i$ the first term costs
$CE T^{-\eta_a}U_T(w)$ after normalization. The integral
uses the value estimate through $i+1$ as in the low
wave condition. For $i\le N-3$ the square root of the
logarithm can be dropped. For the only extra case
$N=5$, $i=3$, use \eqref{eq:angular-last-value} in that
integral. The coefficient $T^{-\eta_a}$ alone in
\eqref{eq:last-normal-row} came from the prescribed term
in $g^{-1}(dw,dw)$ and is absent from $k$. The inequality
$5p/8-\rho-p/2\ge p/40$ absorbs the logarithm.
In passing from $\mathcal Z$ to $Z$ use
$\partial_z=z^{-1}B_r+(w/z)Q$ on the scalar contraction.
No derivative of an individual normal is estimated in
this conversion.

Write $P_N^{\rm loc}=\sum_{|J|\le N}|Z^J u|$. Radial
integration on each auxiliary slice, retaining the incoming
value, gives
\begin{equation}
 \|\sqrt f\,P_N^{\rm loc}/T^2\|_{\mathcal Y(I)}
 \lesssim (B/T) E_N(T)+E^{m_J}T^{-A_{\rm e}}B^{b+1/2}.
\end{equation}
Indeed the trace costs $CE^{m_J}T^{1-A_{\rm e}}B^{b+1/2}$
in the spatial norm. Passing to $\mathcal Y(I)$ costs at
most $CT$, and division by $T^2$ yields the displayed term.
At $A_{\rm e}\ge2$ this is $O(E^{m_J}T^{-1-11p/8})$,
since $\beta(b+1/2)=1-11p/8$.
In the first term of $k$ use the product rule on
$d_{\gseed}/d_g-1$, which contains a factor of $u$. Its
commutations are bounded by $C P_N^{\rm loc}$.
The prescribed bound on $(T/W)\Lambda_{\rm w}[\gseed]$ thus gives
a bound for $\sqrt f\, Z^{\le N} k/(TW)$ from this term
by $CT^{-\eta_a}$ times the preceding right hand side
in $\mathcal Y(I)$.

With low local multipliers, use
\eqref{eq:vacuum-weight-differentiated-row} for
$\Delta_{\rm i}$. The incoming comparison through
$N+1$ orders gives
\begin{equation}
 |Z^{\le N}(\mathcal B_-+\mathcal I[\Delta_{\rm e}])|
       \lesssim E^{m_J}T^{-A_{\rm e}},\qquad
 \int \frac{f(w)}{W^2}\,dw
 \le C\left(\frac1{1-2b}+\frac1{1+2\gamma}\right).
\end{equation}
The two tails of the integral have powers $2b-2$
and $-2\gamma-2$. In the spatial norm with weight
$\sqrt f/(TW)$ the radial area cancels $T^{-1}$.
Thus the incoming terms cost at most
$CE^{m_J}T^{1-A_{\rm e}}$ in $\mathcal Y(I)$.
If a local perturbation from $1/d_g$ carries more
than half the fields, put it in $P_N^{\rm loc}$.
All other perturbation values are bounded, and the
primitive now has low order, so that
\begin{equation}
 \frac T W
  |Z^{\le\lfloor N/2\rfloor}(\mathcal I[\Delta]+\mathcal B_-)|
                          \lesssim T^{-\eta}.
\end{equation}
This term costs $CT^{-\eta}$ times the radial bound
$(B/T) E_N(T)+E^{m_J}T^{-A_{\rm e}}B^{b+1/2}$.
Keep the latter expression until combining the incoming
terms, using $B^{b+1/2}\le T$.
In particular no product
requires both a high multiplier and a high primitive.
The resulting bound is
\begin{equation}\label{eq:evolving-normal-coefficient}
 \left\|\frac{\sqrt f}{TW}Z^{\le N} k
                                 \right\|_{\mathcal Y(I)}
 \lesssim T^{-p/8}\mathcal B_N(T)
      +T^{-5p/8}E_N(T)+E^{m_J}T^{1-A_{\rm e}}.
\end{equation}
Indeed, the high determinant terms cost at most
$C T^{-p}E_N(T)$ plus the incoming error, and the
interior primitive has precisely the two displayed
powers by \eqref{eq:vacuum-weight-differentiated-row}.
In particular the only independent term in this
estimate comes from the incoming comparison.

For the prescribed Hessian set $L=g^{-1}-\gseed^{-1}$ and
recall that the rank-one correction in $C_{\rm w}[\gseed]$ uses
$X=\partial_w|_{z,\omega}$. Thus $dw(X)=1$ and
$dz(X)=d\omega(X)=0$. The energy multiplier
$\bar\partial_t=\partial_z+\partial_w$ has $dz(\bar\partial_t)=1$.
Keeping the former direction in the contraction gives
\begin{equation}
 K:\partial^2\gseed =
 k\big(H_2+H^{\rm rem}(X,X)\big)
 + L:\big(H^{\rm rem}
                  -H^{\rm rem}(X,X)\,dw\otimes dw\big).
\end{equation}
The two prescribed tensors on the right are formed
before commuting. In the first, the bound for $H_2$
uses $W^{-p}\le1$ and the $H^{\rm rem}(X,X)$ term
fits the same weight because $W\lesssim T$.
In the second, both $X$ and $dw$ have bounded
Cartesian components and scaled derivatives. Thus
with the retained commutations these tensors cost,
respectively, $CE(TW)^{-1}\mathcal L$ and
$CE T^{-2}\mathcal L$.
Apply \eqref{eq:evolving-normal-coefficient} to the first
and the radial value bound to the second. Since
$\mathcal L\lesssim_p T^{p/16}$, we obtain
\begin{equation}\label{eq:seed-hessian-transfer}
 \|\sqrt f\,Z^{\le N}(K:\partial^2\gseed)\|_{\mathcal Y(I)}
 \lesssim E\left(
       T^{-p/16}\mathcal B_N(T)
      +T^{-9p/16}E_N(T)+E^{m_J}T^{1+p/16-A_{\rm e}}\right).
\end{equation}
Here $T^{-p}\mathcal L$ from the complementary
Hessian is at most $C_pT^{-9p/16}$. The incoming
term is integrable over dyadic times since $A_{\rm e}\ge2$.
The factor $E$ outside the parentheses comes from
the prescribed Hessian at every order, including $N$.
On either matching collar $W\simeq B$ one can retain the
extra $W^{-p}$ in the first prescribed tensor. Indeed
$W^{1+p}\lesssim T^{(1-p)(1+p)}\lesssim T$, so that
the $T^{-2}$ remainder also fits $(TW)^{-1}W^{-p}$.
Moreover the noncentred density primitive on these collars
obeys the same estimate as its centred part. To see this,
split at zero after all commutations, with the input extended
by zero as in \eqref{eq:vacuum-weight-differentiated-row}.
The output norm of the constant part on $W\simeq B$ has
factor $\|\sqrt f/W\|_2\lesssim B^{b-1/2}$ in the label.
This holds on the positive collar as well, since there
$f\simeq B^{-2\gamma}$. At fixed $z,\omega$ the integral
up to zero costs $B^{1-b}$ on the good derivative input
and $B^{1/2-b}$ on the value input. Their products with
the output factor are $B^{1/2}$ and $1$, respectively.
The centred and endpoint terms already obey these bounds.
Consequently the part of the Hessian source containing
$\mathcal I[\Delta_{\rm i}]$ with its bounded prefactor
undifferentiated, or with only bounded low derivatives on it,
costs on the collars at most
\begin{equation}
 C_p E\mathcal L B^{-p}\left(
 T^{-p/2}\mathcal B_N(T)+T^{-p}E_N(T)
       +E^{m_J}T^{-A_{\rm e}}B^{b+1/2}\right).
\end{equation}
In particular this covers the term with all $N$ fields on
the interior density primitive. The estimate on the whole
gap above retains the weaker powers near bounded labels.

We give the commutator calculation at arbitrary order.
Use $Q=\partial_w$ and the good slots
$G=(\partial_z,z^{-1}\partial_A)$ in angular charts.
Put $y=w/z$, $x=1/z$, and write
$\mathcal A_i=\nabla_{\mathbb S^2}\omega_i\cdot\nabla_\omega$.
In these coordinates the auxiliary spatial translations
and boosts are
\begin{equation}
 \bar\partial_i=\omega_i(\partial_z-Q)
                      +\frac{2x}{1-y}\mathcal A_i,\qquad
 \bar B_i=\omega_i(z\partial_z-wQ)
                      +\frac{1+y}{1-y}\mathcal A_i .
\end{equation}
Time translation is $\partial_z+Q$ and rotations act
only on the angle. Thus every bracket of $Z$ with
a slot has coefficients smooth in $(x,y,\omega)$.
In $[Z,G]$ the coefficient of $Q$ is a sum of
$x$ and $y$ times smooth coefficients. For instance
$[\,\bar B_i,z^{-1}\partial_A\,]$ has $Q$ coefficient
$y\partial_A\omega_i$. The coefficient class used here is the ideal generated
by $x$ and $y$ in the smooth functions of
$(x,y,\omega)$. Its preservation can be checked directly:
\begin{equation}
 \begin{array}{ll}
 (\partial_z+Q)x=-x^2,&
 (\partial_z+Q)y=x(1-y),\\
 \bar\partial_i x=-\omega_i x^2,&
 \bar\partial_i y=-\omega_i x(1+y),\\
 \bar B_i x=-\omega_i x,&
 \bar B_i y=-2\omega_i y .
 \end{array}
\end{equation}
Rotations annihilate $x,y$. The angular parts of the
other fields act only on the smooth angular coefficients.
On $|y|\le1/2$ all denominators $1-y$ and their
derivatives are bounded. Hence any fixed finite word
preserves the ideal, with constants depending on the word.
This proves the factor $O(W/T)$ after repeated
commutation, including translations, since
$|x|+|y|\lesssim W/T$. A slot derivative of any smooth
coefficient costs $O(T^{-1})$, also after further
commutations. These statements hold on a finite
collection of smaller angular charts.

For a scalar $\varphi$ put $\mathcal K\varphi
=K^{ij}\partial_i\partial_j\varphi$ in Cartesian
coordinates. Define pointwise sums
\begin{equation}
 L_i=\sum_{|J|\le i}|Z^J(g^{-1}-\gseed^{-1})|,\qquad
 H_i=\sum_{|J|\le i}|Z^J k| .
\end{equation}
The following bound holds for $m=|I|\ge1$, with
$v=Z^J\varphi$, $j=|J|$ in each summand,
\begin{equation}
 \begin{split}
 |[Z^I,\mathcal K]\varphi|\lesssim_N
 \sum_{j<m,\ |J|=j}\Big(&
 (H_{m-j}+(W/T)L_{m-j})|Q^2v|\\
 &+(L_{m-j}+H_{m-j})(|GQv|+|QGv|+|GGv|)\\
 &+(H_{m-j}/W+L_{m-j}/T)|\partial v|\Big).
 \end{split}
\end{equation}
To verify the initial coefficient bounds, write
$L=g^{-1}-\gseed^{-1}$ and keep $X=\partial_w|_{z,\omega}$.
By the definition of $C_{\rm w}[\gseed]$,
\begin{equation}
 K=L+\big(k-L(dw,dw)\big)X\otimes X .
\end{equation}
In Cartesian coordinates the curve at fixed $z,\omega$ is
$\big((z+R)/2,(z-R)\omega/2\big)$. Its acceleration
is $(R_{ww}/R_w)X$. Applying the chain rule twice to
$\varphi$ along this curve gives the exact splitting
\begin{equation}
 \begin{split}
 \mathcal K\varphi={}&k\left(Q^2\varphi-
                   \frac{R_{ww}}{R_w}Q\varphi\right)\\
 &+L^{ij}\left(\partial_{ij}\varphi-
      w_iw_j\left(Q^2\varphi-\frac{R_{ww}}{R_w}Q\varphi\right)\right),
 \qquad w_i=\partial_i w .
 \end{split}
\end{equation}
Two features of this formula are useful at the highest order.
\begin{itemize}
\item In the second line the pure $Q^2$ slot cancels.
The coefficient of $Q$ inside the parentheses is
$\partial_{ij}w+(R_{ww}/R_w)w_iw_j$, of size $O_*(T^{-1})$
by the differentiated matching estimates. The other drifts
are $\partial_{ij}z$ and $z\partial_{ij}\omega^A$, of the
same size. Writing the Hessian in ordered normalized slots
adds only derivatives of the factor $z^{-1}$, with the
same drift bound.
\item In the first line we differentiate the scalar $k$ after
contraction. For $a\le N$ the product rule gives
\begin{equation}
 \left|Z^{\le a}\left(k\,\frac{R_{ww}}{R_w}\right)\right|
 \lesssim_N W^{-1}H_a .
\end{equation}
Indeed, every auxiliary field is a bounded combination of
$z\partial_z,W\partial_w,\partial_A$ with coefficients
bounded under these same derivatives. Applying $W\partial_w$
to $R_w$ uses one additional scaled derivative, available
within the $N+4$ orders of the matching estimates.
\end{itemize}
For the induction, at word length $m$ and remaining
length $j$ put $i=m-j$. Record the following coefficient
bounds, including $a$ further field derivatives for
$0\le a\le N-m$:
\begin{equation}
\begin{array}{c|c}
 \text{slots on }Z^J\varphi & \text{bound after } a \text{ fields}\\ \hline
 QQ & H_{i+a}+(W/T)L_{i+a}\\
 GQ,\ QG,\ GG & H_{i+a}+L_{i+a}\\
 Q,\ G & W^{-1}H_{i+a}+T^{-1}L_{i+a}.
\end{array}
\end{equation}
The Cartesian chain rule just proved gives the initial
row bounds at $m=j=0$ for the operator itself, using
$Z^{\le N}(R_{ww}/R_w)=O(W^{-1})$. To pass to a
commutator use
\begin{equation}
 [Z Z^I,\mathcal K]=Z[Z^I,\mathcal K]+[Z,\mathcal K]Z^I,
 \qquad
 [Z,D_1D_2]=[Z,D_1]D_2+D_1[Z,D_2].
\end{equation}
A field reaching the argument raises both $m$ and $j$.
A field reaching the coefficient raises $i$ and uses one
of the reserved derivatives. In a bracket, the only
transition into $QQ$ from another pair removes a good
slot and hence supplies $W/T$, including after the $a$
further fields. When $D_1$ differentiates a bracket
coefficient it supplies $T^{-1}$, sufficient for either
entry of the last row since $W\lesssim T$. The last
row itself is closed under first order brackets.
The second term of the first identity starts with the
one-field bounds and has remaining length $m$.
Thus every commutator term satisfies $j<m$ at its
own order and $i+a\le N-j$. In particular no derivative
falls on an absolute-value majorant in this induction.
For the known operator
minus the auxiliary flat one the corresponding three
bounds are
\begin{equation}
 C_N(\epsilon_1+T^{-\eta})\,W/T,\qquad
 C_N(\epsilon_1+T^{-\eta}),\qquad
 C_N(\epsilon_1+T^{-\eta})/T
\end{equation}
by the preceding calculation and the same brackets.

\paragraph{Distribution of derivatives in the principal terms.}
We divide the principal products according to the number
$j$ of fields on the Hessian. We can place one more field
on the coefficient than on a transported gradient when
$N$ is odd.
Let $j_0=\lfloor N/2\rfloor$. The estimates used here are
\begin{equation}
 \begin{array}{c|c}
 \text{pointwise quantity in the gap}&
              \text{maximum number of commutations}\\ \hline
 g-m,\ u\ \text{in the principal products} & N-2\\
 g-m,\ u\ \text{for transport and the normal row} & j_0+2\\
 (T/W)k & \lceil N/2\rceil\\
 \text{preliminary first derivatives}&j_0+1\\
 Y,\ S_{\rm scr}&j_0\\
 QY,\ QS_{\rm scr}\ \text{with the gain }W^{-1}&j_0-1 .
 \end{array}
\end{equation}
For $N=5,6$ the second row requires values through order
$j_0+2=N-1$, namely order four and order five, respectively.
Estimate \eqref{eq:angular-last-value} supplies these values of $u$
before the gradient estimate at order $j_0+1$, and the prescribed
bounds control $\gseed-m$. For $N\ge7$ we have $j_0+2\le N-2$.
In the bound for $k$ the factor $T/W$ is applied after
commutation. Subtracting $\Lambda_{\rm w}[\gseed]$ from the
normal contraction of the full inverse gives the bound on
$k$ without using $QY$. The commutations in the last
two lines are in $\mathcal Z$.

\begin{itemize}
\item \emph{Hessians through $j_0-1$ fields.}
Apply \eqref{eq:low-hessian-full-cost} to $v=Z^J u$.
The three rows of the commutator bound are consequently
bounded in sum by
\begin{equation}
 C_N(1+\log T)^C
              \left(\frac{H_N}{TW}+\frac{L_N}{T^2}\right).
\end{equation}
In particular the factor $W/T$ in the first row cancels
the extra $T/W$ in the pure Hessian. Since
$L_N\lesssim P_N^{\rm loc}$, radial integration gives
\begin{equation}
 \|\sqrt f\,L_N/T^2\|_{\mathcal Y(I)}
 \lesssim T^{-p}E_N(T)+E^{m_J}T^{1-A_{\rm e}}.
\end{equation}
For $H_N/(TW)$ use \eqref{eq:evolving-normal-coefficient}.
The sum over $0\le j<j_0$ therefore costs
\begin{equation}
 C_N\left(T^{-p/16}\mathcal B_N(T)
       +T^{-9p/16}E_N(T)+E^{m_J}T^{1+p/16-A_{\rm e}}\right).
\end{equation}
Here too we use $(1+\log T)^C\lesssim_p T^{p/16}$.
This is the only range where the coefficient may carry
all $N$ fields.

\item \emph{Hessians with $j_0\le j<N$ fields.}
The number $i$ of fields on the coefficient satisfies
\begin{equation}
       i\le N-j\le N-j_0=\lceil N/2\rceil\le N-2 .
\end{equation}
By the radial value estimate and
\eqref{eq:pointwise-evolving-normal},
\begin{equation}
  L_i\lesssim T^{-p},\qquad H_i/W\lesssim T^{-1-p/2}.
\end{equation}
This covers in particular the pair $(i,j)=(3,2)$ at $N=5$.
For the known operator the corresponding normalized
bounds are $C_N(\epsilon_1+E T^{-\eta_a})$.
\end{itemize}

Apply the algebraic boost inversion
\begin{equation}\label{eq:vacuum-boost-inversion-shorter-word}
 W|Q^2v|+T\big(|QGv|+|GQv|+|GGv|\big)
       \lesssim \mathcal D_1 v+T|L_gv|
\end{equation}
to the shorter word $v=Z^J u$ in the second range.
Here $\mathcal D_1v$ sums the
first derivatives of $v$ and of its one-field words. Differentiating
$z\partial_z v=B_rv+wQv$ once gives
\begin{equation}
 \begin{split}
 z\partial_z Qv&=Q B_rv+Qv+wQ^2v,\\
 z^2\partial_z^2 v&=z\partial_z B_rv-z\partial_z v
                       +w(Q B_rv+Qv)+w^2 Q^2v .
 \end{split}
\end{equation}
Angular second slots are controlled by an angular derivative
of a rotation, divided by $z$, with bounded coefficients in
a finite number of angular charts. Thus mixed angular slots
introduce no further pure $Q^2v$. After substitution in
$L_g v$ the pure coefficient is
\begin{equation}
 A_0=g^{-1}(dw,dw)+2(w/z)g^{-1}(dw,dz)
                                  +(w/z)^2g^{-1}(dz,dz).
\end{equation}
We record how the derivatives of the matching map enter
this inversion. In the following estimates $z\simeq T$.
\begin{itemize}
\item For the drift in the $w$ direction use the chain rule
for $q=R(w,z,\omega)$ before estimating any second derivative
of the inverse map. The only term with two normal derivatives
of $R$ satisfies
\begin{equation}
 |a^{ww}R_{ww}|\lesssim (WT^{-1-\eta}) W^{-1}
                  =T^{-1-\eta}.
\end{equation}
The $wz,wA,zz,zA,AB$ terms in $a^{ab}R_{ab}$ are bounded,
respectively, by a constant times
\begin{equation}
 T^{-1-p},\quad T^{-1-p},\quad T^{-1-2p},
 \quad T^{-1-2p},\quad T^{\beta-2}.
\end{equation}
Since $\beta=1-p$ and $R_w\simeq1$, the radial term
$L_g q=O(T^{-1})$ and the remaining first derivatives
give $|L_g w|\lesssim T^{-1}$. Here $v$ is unconjugated,
so we retain the radial term.
\item In the mixed and double outgoing slots, removing the
multiples of $Q^2v$ in the two boost identities leaves
\begin{equation}
 \left|Q\partial_z v-\frac wz Q^2v\right|
 +\left|\partial_z^2 v-\frac{w^2}{z^2}Q^2v\right|
 \lesssim T^{-1}\mathcal D_1v .
\end{equation}
Indeed $B_r$ is a bounded angular combination of boosts,
$|w|/z\lesssim1$, and the terms with $Q B_r v$ and
$\partial_z B_r v$ are first derivatives of one-field words.
\end{itemize}
Together with the angular bounds this proves
$|L_g v-A_0 Q^2v|\lesssim T^{-1}\mathcal D_1v$.
For $|w|\ge1$, the low row and the mixed slot estimate
give, with the same calculation on either sign of $w$,
\begin{equation}
  \frac zw A_0
   =-\frac4{R_w}
       +O(T^{-\eta}+T^{-p}+W/T).
\end{equation}
Indeed $W/|w|\le2$, so the normalized pure normal slot
is $O(T^{-\eta})$. The double outgoing slot contributes
$O(W/T)$ after normalization. Since $R_w$ is bounded
above and below and $W/T\lesssim T^{-p}$, the modulus
of $A_0$ is bounded below by $cW/T$ for large $T$.
It follows that
\begin{equation}
 W|Q^2v|\lesssim \mathcal D_1v+T|L_gv|.
\end{equation}
Substitution into the two differentiated boost identities
yields the good-slot bounds since $|w|\lesssim W$ and
$W\lesssim T$. The angular slots follow by writing their
normalized derivatives as $O(T^{-1})$ times rotations
and differentiating once, with bounded angular coefficients.
On $|w|\le1$
use the exact auxiliary Cartesian identities
\begin{equation}
 Q=\tfrac12\left(\bar\partial_t-
                           \sum_i\omega_i\bar\partial_i\right),
 \qquad B_r=\sum_i\omega_i\bar B_i,\qquad Q\omega_i=0.
\end{equation}
Consequently
\begin{equation}
 Q^2v=\tfrac12 Q\bar\partial_t v
                 -\tfrac12\sum_i\omega_i Q\bar\partial_i v .
\end{equation}
This bounds $Q^2v$ by first derivatives of translated
words uniformly across $w=0$. Since $W$ is bounded
on this band, no division by $w$ is required.
The two differentiated boost identities then control the
mixed and double good slots. Differentiating the angular
coefficients of $B_r$ in a good slot costs $O(T^{-1})$
and leaves a single commuted word, which has the same
bound. The vector $B_r$ is a bounded angular combination
of auxiliary boosts.
At most one extra field is used on the shorter word
in either region.

For the pair $(i,j)=(3,2)$ at $N=5$, put $v=Z^Ju$,
$|J|=2$. The value estimate gives $L_3\lesssim T^{-p}$
by smooth inversion. In \eqref{eq:pointwise-evolving-normal}
the first term with the logarithm costs $T^{-p/2}/W$
since $5p/8-\rho>p/2$; the two other powers absorb the
logarithm with a strict margin at $T^{-p}$. As $A_{\rm e}\ge2$,
we obtain the more precise bound
\begin{equation}
 L_3+(T/W)H_3\lesssim T^{-p}+W^{-1}T^{-p/2}.
\end{equation}
Indeed the ordinary value bound involves at most three fields;
only the primitive in $H_3$ uses the fourth-order value
estimate. The three rows of the commutator then cost the
right hand side of this display times $W/T$, $1$, and $1/T$,
respectively, since $W\lesssim T$. The shorter-word inversion
\eqref{eq:vacuum-boost-inversion-shorter-word} consequently gives
\begin{equation}
 C(T^{-p}+W^{-1}T^{-p/2})
             \left(T^{-1}\mathcal D_1v+|L_gv|\right).
\end{equation}
In particular the coefficient is $O(T^{-p})$ already on
$W\ge T^{p/2}$. The uniform $O(T^{-p/2})$ bound suffices
when integrating on the complete gap.
Here $\mathcal D_1v$ contains gradients through three
fields and $L_gv$ is an equation of order two. After
multiplication by $\sqrt f$ the first term costs
$CT^{-p/2}H_I^{1/2}$ in $\mathcal Y(I)$, using exactly
$\int_I F^2\,d\tau/\tau=H_I$. The second is included
in the shorter equations at the same time. This
pair requires neither an estimate for the pointwise
Hessian at order two nor a differentiated equation
beyond order five.

Consequently the low and known
terms are bounded pointwise by
\begin{equation}
 C_N(\epsilon_1+T^{-\eta})
       \left(T^{-1}\mathcal D_N u+
                       \sum_{|J|<N}|L_gZ^J u|\right).
\end{equation}
Here $\mathcal D_N$ sums the first derivatives of the
commuted fields. We combine the differentiated matching estimates with
the principal commutator before estimating the sources
of the shorter equations. For the constructed reference,
on $I=[T,U]$ with $2S\le T\le U\le2T$,
\begin{equation}\label{eq:principal-commutator-transfer}
\begin{split}
 \|\sqrt f\,[L_g,Z^{\le N}]u\|_{\mathcal Y(I)}
 &\le C_N(E+T^{-p/2})
       \big(H_I^{1/2}
          +\|\sqrt f\,L_g Z^{\le N-1}u\|_{\mathcal Y(I)}\big)\\
 &\quad +C_N\left(T^{-p/16}D(I^-)
     +T^{-9p/16}H_{I^-}^{1/2}+E^{m_J}T^{1+p/16-A_{\rm e}}\right).
\end{split}
\end{equation}
All spatial source norms here are on the gap.
To see the powers directly, distinguish three terms.
\begin{itemize}
\item In the known operator the ordinary coefficients
differ from the auxiliary flat coefficients by $O(E)$.
For the pure coefficient and its drift use
$(T/W)|Z^{\le N}\Lambda_{\rm w}[\gseed]|\lesssim E T^{-p/2}$
and $Z^{\le N}(R_{ww}/R_w)=O(W^{-1})$ after taking
the contraction. The same three coefficient bounds
for the unknown part at low orders cost $O(T^{-p/2})$
after normalization by \eqref{eq:pointwise-evolving-normal}
and the value bound.
Inserting the shorter-word inversion gives the first
line since the time norm of $F/\tau$ is $H_I^{1/2}$.
\item With a high coefficient and a low Hessian,
the complementary terms have the factor $B/T=T^{-p}$
from radial integration. For the normal term
\eqref{eq:vacuum-weight-differentiated-row} gives
$T^{-p/8}$ on the good derivatives and $T^{-5p/8}$
on the ordinary energy. The trace costs
$E^{m_J}T^{1-A_{\rm e}}$, with $A_{\rm e}\ge2$.
After absorbing the low Hessian logarithms this gives
the second line. For the prescribed Hessian the
additional factor $E$ is displayed in
\eqref{eq:seed-hessian-transfer}.
\item At the largest word length the coefficient term
uses $GZ^N\Delta_{\rm i}$ in the past integral. Its
highest derivative of $u$ is $GZ^Nu$, measured by
$D(I^-)$. An endpoint evaluation has already used
one translation. In the first line the extra field
in the inversion falls on a word of length at most
$N-1$. Thus neither line involves the Hessian of
an $N$-field word. At $N=5$ the last pointwise Hessian
in the gap has one field. The prescribed coefficient
and comparison orders are $9$ and $6$, respectively.
\end{itemize}
For general prescribed bounds use
$\epsilon_1+E T^{-\eta_a}+T^{-p/2}$ in place of
$E+T^{-p/2}$ in the first line. The second line
is unchanged.

\paragraph{Absorption with the full list of fields.}
The shorter equations in \eqref{eq:principal-commutator-transfer}
can be eliminated on the same slab before pairing with the flux.
Let $a=C_N(E+T^{-p/2})$, and denote the second line of that
estimate, including its constant, by $R_I$. For $0\le m\le N$
put $C_m=\|\sqrt f\,[L_g,Z^{\le m}]u\|_{\mathcal Y(I)}$ and
$P_N=\|\sqrt f\,Z^{\le N} L_g u\|_{\mathcal Y(I)}$.
Keeping the upper order $N$ in the bounds on the coefficients
and the bulk gives $C_0=0$ and, for $1\le m\le N$,
\begin{equation}
 C_m\le a\big(H_I^{1/2}+P_N+C_{m-1}\big)+R_I .
\end{equation}
Indeed the only equation on the right has at most $m-1$ fields.
Iteration terminates after $m$ substitutions. For $a\le1/2$
the geometric sum is at most two, and hence
\begin{equation}
 \|\sqrt f\,L_g Z^{\le N}u\|_{\mathcal Y(I)}
 \le (1+2a)P_N+2aH_I^{1/2}+2R_I .
\end{equation}
Thus the full differentiated source keeps its own coefficient,
which tends to one as $a$ tends to zero. The term proportional
to the energy retains a small coefficient, and the good derivative
of the highest density in $R_I$ is still measured on $I^-$.
This substitution takes place before the signed current identity.

\paragraph{The quadratic terms in the metric equation.}
By the exact row subtraction defining $\mathcal Q_*$,
the normalized jet for either metric has leading
polarization $P_h=n\otimes\mathcal P_\omega(h_w/R_w)$, with an error
linear in $Gh$, the tilt times $\partial h$, and
$(h-m)\partial h$, with bounded smooth coefficients.
Use the flat polarized quadratic formula on the
two leading jets. Put $A_h=R_w^{-1}\partial_w(\mathscr S_\omega h)$.
The flat polarization satisfies
$\mathscr S_\omega\mathcal P_\omega=\mathscr S_\omega$
since the correction $R_n$ has zero trace-free screen.
Also $\partial_w$ commutes with the screen at fixed
angle, and $P_g-P_{\gseed}=P_u$ because this normal-jet
projection is linear at the fixed graph. The bilinear
identity gives for the difference of the two squares
\begin{equation}
       -\tfrac12 n\otimes n\, (2A_{\gseed}+A_u):A_u .
\end{equation}
To pass from the transported array to the low factor,
use $r_w=-R_w/2$ and $\mathscr S_\omega m=0$. Thus
\begin{equation}
 A_g=\frac{S_{\rm scr}}{rR_w}
              +\frac{\mathscr S_\omega(g-m)}{2r}.
\end{equation}
In particular no derivative of the angular projection
of the logarithmically growing part of $Y$ is needed.
Indeed apply the fields to this identity as written.
The auxiliary fields are bounded combinations of
$B_r,Q,\Omega$ since $\partial_z=z^{-1}B_r+(w/z)Q$,
with bounded differentiated coefficients on each chart.
The transport estimate on $S_{\rm scr}$ and the low
value estimate for $g-m$ therefore give
$T|Z^{\le\lfloor N/2\rfloor} A_g|\le C S^{-\xi}+C_S E$.
The corresponding prescribed bound is $C_NE$ for
$T|Z^{\le N} A_{\gseed}|$, so subtraction gives the
same small low order bound for $A_u$.
Since $Q\omega=0$, one has $A_u=R_w^{-1}\mathscr S_\omega Q u$.
In auxiliary Cartesian coordinates $2Q=\bar\partial_t-
\omega^i\bar\partial_i$. The differentiated coefficients
are bounded, and commuting the translations through a word
produces translations of shorter words. Thus
\begin{equation}
 \sum_{|J|\le N}\|\sqrt f\,Z^J A_u\|_2
 \lesssim_N \sum_{|J|\le N}\|\sqrt f\,\bar\partial Z^J u\|_2
 \lesssim_N H_{\rm ord}(\tau).
\end{equation}
The low factor now costs at most
$T^{-1}(C S^{-\xi}+C_S E)$, by the sharpened transport
bound and $|Z^{\le\lfloor N/2\rfloor}(g-m)|\lesssim T^{-p}$
with $\xi<p$. In each differentiated product at most one
factor has order above $\lfloor N/2\rfloor$. Place the
higher derivative of $A_u$ in the slice norm for the square.
For the mixed product keep $A_u$ in this norm at every
order since the reference estimate holds through $N$.
The derivatives of $n$ are bounded. Hence
\begin{equation}
 \|\sqrt f\,Z^{\le N}[n\otimes n\,(2A_{\gseed}+A_u):A_u]\|_2
 \le (C_N S^{-\xi}+C_{N,S}E)H_{\rm ord}(\tau)/T .
\end{equation}
For the remainder, view the normalized first derivatives
at a fixed point as a linear function of the slots
$(Qh,Gh)$ with coefficients depending on the metric.
Let $\mathcal B_h$ be the symmetric bilinear form of
$\mathcal Q_*$ on two slot arrays after subtracting
the flat polarized form on their two $Q$ slots.
The graph is fixed in this definition. Writing
$D h=(Qh,Gh)$ temporarily, the exact difference of
the remainders is
\begin{equation}
 \mathcal B_g(Du,Dg+D\gseed)
 +\int_0^1
   (\mathrm d_h\mathcal B)_{\gseed+s u}[u]
                   (D\gseed,D\gseed)\,ds .
\end{equation}
Here $\mathrm d_h$ differentiates only the metric argument.
The coefficients with a good slot are bounded. For the
two $Q$ slots the coefficient vanishes at $h=m$ and
$dw=n/R_w$ for every admissible $R_w$, by the definition
of the polarized form. Subtracting first at $h=m$ and
then at $dw=n/R_w$ expresses it as a sum of smooth
multiples of $h-m$ and $dw-n/R_w$. The latter equals
$-(R_z\,dz+R_A\,d\omega^A)/R_w$ and costs $O(E T^{-p})$
in Cartesian components through the retained orders.
Thus when derivatives exhaust the small metric factor
one retains either a prescribed differentiated deviation
or a commuted value of $u$. In the integral term that
value is already explicit. This decomposition also
covers derivatives on the wave-condition row.

Place the factor with more than $\lfloor N/2\rfloor$
commutations, if present, in the indicated norm.
All remaining unknown factors are controlled
pointwise by the low-order estimates. The
contributions are as follows.
\begin{itemize}
\item For a good derivative of a commuted
perturbation use $\tau f\lesssim TB(-f')$.
Against a low first jet of size
$O(T^{-1}(1+\log T)^C)$ this costs
$C(B/T)^{1/2}(1+\log T)^C\mathcal B_N(T)$.
If a bracket converts the good derivative
to a normal derivative, its coefficient
has the factor $W/T\lesssim B/T$.
The resulting cost is
$C(B/T)(1+\log T)^C E_N(T)$.
\item For a high ordinary derivative the other
derivative has the good bound $O(T^{-1-p+\rho'})$,
or the tilt or metric deviation gives the
factor $T^{-p}$ on a low ordinary jet.
Since $\|\sqrt f\,\partial Z^{\le N}u\|_{\mathcal Y(I)}
\lesssim T E_N(T)$, these costs are bounded
by $CT^{-p+\rho'}(1+\log T)^C E_N(T)$.
\item For a high value of $u$ use the radial
estimate with factor $B$ and the quantitative
incoming value. The two low first jets then
cost $C(B/T)(1+\log T)^C E_N(T)$, plus the
decaying collar error. For a high reference
factor, use its prescribed symbol in supremum
norm and place the accompanying perturbation
in the same radial, derivative or bulk norm
at its lower order.
\end{itemize}
Differentiated smooth coefficients are products
of metric jets with bounded smooth factors.
Their differentiation preserves the derivative
split above. In products with an explicit $u$
one may place that factor in the radial norm
also if no factor is above the low threshold.
The sum of the three costs is bounded by
\begin{equation}
 C(1+\log T)^C\left[
 (B/T)^{1/2}\mathcal B_N(T)
      +\big(B/T+T^{-p+\rho'}\big)E_N(T)\right]
\end{equation}
with the additional decaying collar error.
All the norms here may be restricted to $I$: the products
are evaluated on the current leaf, and their radial value
estimate starts at the incoming trace on that leaf. In
particular the high value error in the slice norm is bounded
by $CE T^{1-A_{\rm e}}B^{b+1/2}$ times
$T^{-2}(1+\log T)^C$ from the two low jets. Conversion
to $\mathcal Y(I)$ costs at most $CT$. Since
$\beta(b+1/2)=1-11p/8$ and $A_{\rm e}\ge2$, this error
costs $CE T^{-1-11p/8}(1+\log T)^C$ independently of the flux.
Using $B/T=T^{-p}$ and $\rho'<p/2$, the remaining terms
cost at most
\begin{equation}
 C_p T^{-p/4}\big(D(I)+H_I^{1/2}\big).
\end{equation}
Indeed each raw coefficient gains at least $p/2$ before
the logarithms. Multiplication by $H_I^{1/2}$ in the
current and $2D(I)H_I^{1/2}\le D(I)^2+H_I$ therefore
allow these terms to be absorbed on the same slab for
large $T$. Projection of the output preserves the bounds
by bounded angular commutations.
The radial value estimate used here follows directly
from the chosen decreasing weight. On a fixed auxiliary
slice the radial tangent is $\mathfrak D=\partial_w-\partial_z$.
For a commuted perturbation $\varphi$, integrate
from the incoming point $w_{\rm left}$ of a radial
segment of length at most $CB$. Since $f$ is decreasing,
\begin{equation}
 \sqrt{f(w)}\,|\varphi(w)|
 \le \sqrt{f(w)}\,|\varphi(w_{\rm left})|
       +\int_{w_{\rm left}}^w
             \sqrt{f(v)}\,|\mathfrak D\varphi(v)|\,dv .
\end{equation}
Young's inequality on the radial interval and the
comparability of the radial area to $T^2$ give
\begin{equation}
 \|\sqrt f\,\varphi\|_2
 \le CB\|\sqrt f\,\mathfrak D\varphi\|_2
    +CT B^{b+1/2}
         \|\varphi(w_{\rm left},\cdot)\|_{L^2(\mathbb S^2)} .
\end{equation}
Under the incoming trace assumption the added term
is bounded by $CE T^{1-A_{\rm e}}B^{b+1/2}$.
Since $\beta(b+1/2)=1-11p/8$, the term is
$O(E T^{-11p/8})$ for $A_{\rm e}\ge2$. When used with
a complementary Hessian in the time norm it gains
a further $T^{-1}$.

On the positive interpolation collar,
$q,w\simeq B$ and $|q-w|\le CE B$. The explicit
positive tail of the weight gives
\begin{equation}
 \left|\log\frac{f(q)}{f(w)}\right|
   =2\gamma\left|\log\frac{1+q}{1+w}\right|
                         \le C_\gamma E .
\end{equation}
Since $f_*=(1-\chi_+)f(w)+\chi_+f(q)$,
this proves $e^{-CE}f\le f_*\le e^{CE}f$
there. Elsewhere in the gap $f_*=f$.
The same radial value inequality therefore holds
with $f_*$ on both sides, by uniform norm equivalence.
The comparison uses no derivative of the interpolation.
Apply it to each commuted component of $u$.
For the inverse use the exact identity
$g^{-1}-\gseed^{-1}=-g^{-1}u\,\gseed^{-1}$.
Differentiation and smooth inversion expand its
order $N$ words into products containing a derivative
of $u$, with total commutation order at most $N$.
At most one factor can have order greater than
$\lfloor N/2\rfloor$. Put that unknown factor in the
weighted $L^2$ norm and the lower factors in the
already controlled pointwise norms. If the high
factor belongs to the prescribed reference, use its
symbol bound and place one of the perturbation factors
in weighted $L^2$. The radial estimate then gives
\begin{equation}
 \|\sqrt f\,Z^{\le N}(g^{-1}-\gseed^{-1})\|_2
                                      \lesssim_N B F(\tau)+E^{m_J}T^{1-A_{\rm e}}B^{b+1/2}.
\end{equation}
The same argument applies to
$\Phi(g)-\Phi(\gseed)$, since the determinant and inverse
are smooth on the fixed small metric neighborhood.
The weight is applied only after this product
expansion, so this step differentiates no weight.
In particular a high inverse difference paired with
the $O(ET^{-2}\mathcal L)$ remainder of the prescribed
Hessian contributes at most
\begin{equation}
 CE\mathcal L\big((B/T)H_I^{1/2}
                      +E^{m_J}T^{-1-p}\big),
 \qquad H_I=\int_I F(\tau)^2\,d\tau/\tau ,
\end{equation}
in the weighted time norm. The first coefficient gains
$T^{-p}$ before the logarithmic loss. The second term
is summable on dyadic intervals independently of the
unknown energy.

\subsubsection{The centre value and the incoming trace in the current}
For the constructed reference we can now estimate together
the two boundary values of the normal integral. In
\eqref{eq:wave-perturbation-transfer} the prescribed source
contains $-j_\theta X^iX^j\partial_{ij}\gseed$. The part of
$-k$ due to the same restoration is
$-(d_{\gseed}/d_g-1)j_\theta$. Adding before commuting gives
the following contribution to $L_gu$ when the incoming
terms are included:
\begin{equation}
 -\frac{\theta(w/D)J[\gseed](0)+\mathcal B_-+
                    \mathcal I[\Delta_{\rm e}]}{d_gR_w^2}
                      X^iX^j\partial_{ij}\gseed .
\end{equation}
Denote this expression by $\mathcal R_{\rm bd}$. This
grouping uses the centred coefficient for the remaining
determinant difference. It leaves $\mathcal I[\Delta_{\rm i}]$
unchanged.

\begin{itemize}
\item Through $N$ fields the numerator costs at most
$C(E T^{-1-p/2-\delta_*/2}+E^{m_J}T^{-A_{\rm e}})$.
Since $1+p/2+\delta_*/2<2\le A_{\rm e}$ and $m_J\ge1$,
the first bound suffices for both terms. The contracted Hessian costs
$CE\mathcal L/(TW)$. When $d_g^{-1}$ carries only low
perturbation factors we use $\int fW^{-2}\,dw\le C$ and
the area factor $CT$ in the slice norm.
\item With one high perturbation factor in $d_g^{-1}$ use
the radial estimate above for the smooth difference
$d_g^{-1}-d_{\gseed}^{-1}$, and $W^{-1}\le1$. In place
of the area factor we obtain
\begin{equation}
 C\big(B F(\tau)+E^{m_J}T^{1-A_{\rm e}}B^{b+1/2}\big)
       \lesssim T^{1-p+\rho}.
\end{equation}
Indeed $B F(\tau)\lesssim T^{1-p+\rho}$. The trace term
is $O(E^{m_J}T^{-11p/8})$ since $A_{\rm e}\ge2$ and
$\beta(b+1/2)=1-11p/8$. Thus placing the high derivative
on the determinant gains a factor $T^{-p+\rho}$ relative
to the area bound in the first case. All derivatives falling
on $d_{\gseed}^{-1}$ are covered by the prescribed symbols.
\end{itemize}
Absorbing $\mathcal L$ by $C_p\tau^{\delta_*/4}$ gives the
slice bound $C_pE^2\tau^{-1-p/2-\delta_*/4}$ in both cases.
In particular the combined boundary source is controlled
before pairing with the current. For $I=[T,U]$, $U\le2T$,
\begin{equation}
 \int_T^U \tau\|\sqrt f\,Z^{\le N}\mathcal R_{\rm bd}\|_2^2\,d\tau
 \lesssim_p E^4 T^{-p-\delta_*/2}
   \frac{1-(T/U)^{p+\delta_*/2}}{p+\delta_*/2}.
\end{equation}
The quotient is bounded by $\log(U/T)$, including on the
last truncated slab. Cauchy--Schwarz with $H_I$ gives
\begin{equation}\label{eq:moment-incoming-pairing}
 \int_I\|\sqrt f\,Z^{\le N}\mathcal R_{\rm bd}\|_2 F(\tau)\,d\tau
 \lesssim_p E^2 T^{-p/2-\delta_*/4}H_I^{1/2}.
\end{equation}
Coercivity bounds the absolute contribution to the signed
current by a constant times the left hand side. Summing
from $T$ up to any last leaf costs at most
$C_p E^2 T^{\rho-p/2-\delta_*/4}$ even before improvement
of the energy. This calculation needs no flux on the
preceding interval.

\subsubsection{Bulk terms and the energy inequality}
Use the scalar stress tensor for each Cartesian component.
The wave-coordinate condition gives $L_g=\Box_g$ on these scalar functions.
In the gap take ${\bar\partial_t}=\partial_w+\partial_z$, as above,
and use $X_*$ and $f_*$ on the positive collar. In
the unmodified part of the gap the weight derivative
contributes $-f'\mathbb T^w{}_{j}{\bar\partial_t}^j$ per unit
spacetime volume. Since $-f'>0$, the flat contribution
is negative on the good block and vanishes on the
double label block.
For the actual metric write $\psi_a=\partial_a\psi$ and
$a^{ab}=g^{-1}(dx^a,dx^b)$ in the $(w,z,\omega)$ chart.
The exact contractions are
\begin{equation}
 \begin{split}
 \mathbb T^w{}_{w}
   &=\tfrac12 a^{ww}\psi_w^2
     -\tfrac12(a^{zz}\psi_z^2+
                2a^{zA}\psi_z\psi_A+a^{AB}\psi_A\psi_B),\\
 \mathbb T^w{}_{z}
   &=a^{ww}\psi_w\psi_z+a^{wz}\psi_z^2+
                                      a^{wA}\psi_A\psi_z .
 \end{split}
\end{equation}
After scaling the angular slots by $r^{-1}$ the terms
involving only the good derivatives are a small perturbation
of the negative flat quadratic form. The other terms cost
$C|a^{ww}|\,|\partial\psi|^2$. Multiplication by
$|f'|\lesssim f/W$ and the low row estimate therefore bound
their energy coefficient by $CT^{-1-\eta}$. This calculation
also applies with $X_*={\bar\partial_t}+sQ$, since $s$ is small and the
additional contraction is $s\mathbb T^w{}_{w}$.

On the positive collar, $q,w\simeq B$, $f(q)\simeq f(w)$,
$R_w=1+O(E)$, and $|q-w|\lesssim E B$. Put
$\chi=\chi_+(q/z^\beta)$. Differentiating the interpolated
weight in the label gives
\begin{equation}
 \partial_w f_*=(1-\chi)f'(w)+\chi R_w f'(q)
                              +(\partial_w\chi)(f(q)-f(w)).
\end{equation}
The two main terms have size comparable to $f_*/B$
and are negative, while the last is $O(E f_*/B)$ by
the mean value theorem. The good derivatives of $q$
satisfy $|\partial_z q|+r^{-1}|\nabla_\omega q|
\lesssim E B/T$ there. Since
$|\partial_z\chi|+r^{-1}|\nabla_\omega\chi|\lesssim T^{-1}$,
the good derivatives of $f_*$ cost $C E f_*/T$.
Their stress contractions are bounded by the energy
density. This supplies the collar weight estimate
without requiring a sign for the cutoff derivative.

For the deformation we differentiate the normalized
density. Let $\mu_0$ denote the auxiliary flat volume
density and use the chart $(w,z,\omega)$. Up to a
constant its radial factor is $\bar r^2$, where
$\bar r=(z-w)/2$, hence ${\bar\partial_t}\mu_0=0$. The $ww$ entry
of the inverse density relative to $\mu_0$ is
\begin{equation}
             \frac{(r/\bar r)^2}{R_w}\Phi(g)(N,N).
\end{equation}
Here the density $\Phi$ and the covector $N$ in the
contraction have Cartesian components. We give the
two derivative estimates separately. Write
$D_s=\Phi(g)-\Phi(g_s)$, where $g_s$ is the slow metric
defining the graph. The identity $\Phi(g_s)(N,N)=0$
and the exact gauge give
\begin{equation}
 \partial_w(\Phi(g)(N,N))
       =-R_w N_j\partial_i\Phi(g_s)^{ij}+I(D_s).
\end{equation}
Indeed the term with $\partial_w D_s$ follows by
splitting the Cartesian divergence in $w,z,\omega$,
and the two derivatives of the normal are included
in $I$. The slow physical gradient is $O(T^{-1-p})$,
$|D_s|\lesssim T^{-p}$, $|G D_s|\lesssim T^{-1-p+\rho'}$
and $|\partial_w N|\lesssim T^{-1}$. Thus the right
side is $O(T^{-1-p+\rho'})$. For $\partial_z$ at fixed
label, differentiate $D_s(N,N)$ directly, using
$|\partial_z N|\lesssim T^{-1}$, with the same result.
The radial prefactor has derivatives $O(W^{-1})$
and $O(T^{-1})$, respectively. The low row bound
on $\Phi(g)(N,N)$ therefore gives $O(T^{-1-\eta})$
for both derivatives of the normalized entry after
decreasing $\eta$. In particular this estimate does
not lose a second factor of $W$ from the boost identity.
The mixed entries of the normalized density have no factor $1/R_w$, since
the $R_w$ of the volume cancels the one of the single
label covector. Their deformation costs $O(T^{-1+\rho'})$
using the ordinary first-jet bound and
$\partial_w N=O(T^{-1})$. For the good block the
same estimate holds with the possible extra term
$\partial_w R_w=O(E W^{-1-p})$. After division by
$|f'|/f$ the ordinary part has small supremum since
$T^{-1+\rho'}B=o(1)$, and the extra term costs $O(E)$.
Absorb this block into the good term. Mixed deformation
is estimated by Cauchy--Schwarz using the good term
and the integrable coefficient $C T^{-2+2\rho'}B$.
Here the summability margin is explicit. Write
$|\psi_{\rm good}|$ for the normalized good slots.
The mixed error, including the weight, is bounded by
\begin{equation}
 C f T^{-1+\rho'}|\partial\psi|\,|\psi_{\rm good}|
 \le \delta\,\frac fW|\psi_{\rm good}|^2
       +C_\delta f W T^{-2+2\rho'}|\partial\psi|^2 .
\end{equation}
Since $W\le CB=CT^{1-p}$, the second coefficient
relative to the energy density is at most
$C_\delta T^{-1-(p-2\rho')}$.
Its integral on $[T,2T]$ is bounded by
$C_\delta T^{-(p-2\rho')}$, and the sum over successive
dyadic intervals converges because $2\rho'<p$.
The coefficient of the ordinary good block, relative
to its positive bulk, is at most
$CT^{-1+\rho'}W\le CT^{-(p-\rho')}$.
Thus a fixed sufficiently late launch absorbs this
part uniformly. The extra graph term has relative
coefficient $CE W^{-p}\le CE$ and is absorbed by
the smallness of the data. These choices precede
the sum over commuted components.
All statements hold for the commuted scalars, since
the deformation acts on the coefficients of their
common principal operator.

In the interpolating collar, write $X_*={\bar\partial_t}+sQ$ and
$A^{ij}=d_g g^{ij}$ in the common chart, with $Q=\partial_w$.
The density formula gives
\begin{equation}
 (\mathcal L_{sQ}A)^{ij}
   =s\partial_w A^{ij}+(\partial_w s)A^{ij}
        -\delta_w^i A^{kj}\partial_k s
        -\delta_w^j A^{ik}\partial_k s.
\end{equation}
After contracting with $b_\psi\psi_i\psi_j/2$,
the terms containing $ds$ are exactly
$-d_g b_\psi(\partial_k s)\mathbb T^k{}_w$.
In particular the label derivative of $s$ multiplies
$\mathbb T^w{}_w$, whose displayed formula has only
a pure label block and a good block. To estimate $s\partial_w A$, write
$A=\mu_0\widehat A$ in this chart. The estimates for
$\partial_w\widehat A$ established above give an
integrable pure label coefficient and the same mixed
and good block bounds as for the deformation by ${\bar\partial_t}$.
There is also a volume term:
\begin{equation}
  \mu_0^{-1}s\partial_w A
      =s\partial_w\widehat A
           +s(\partial_w\log\mu_0)\widehat A .
\end{equation}
At fixed $(z,\omega)$, $\partial_w\log\mu_0=-1/\bar r$,
since the only label dependence of $\mu_0$ is in
$\bar r^2$. The second term therefore costs
$C\epsilon_1 T^{-1}b_\psi|\partial\psi|^2$ in the
normalized divergence identity. It is included in the
small borderline coefficient.
In fact the deformation due to $sQ$ has a power gain.
On the support of $\chi_+$ in the gap, $W\simeq B$ and
$s=-\chi_+(R_z+R_w-1)/R_w$. The differentiated graph
bounds give
\begin{equation}
 |s|+B|\partial_w s|+T|Gs|
 \lesssim E(T^{-p}+B^{-p})\lesssim E T^{-\beta p}.
\end{equation}
Indeed $B\partial_w$ and $TG$ preserve the bounds on
$R_z$ and $R_w-1$ there and have bounded action on
$q/z^\beta$. Thus the volume term above and the good
derivatives of $s$ cost $CE T^{-1-\beta p}$ relative
to the energy. The label derivative contributes at most
\begin{equation}
 CE T^{-\beta p} b_\psi
 \left(B^{-1}|\psi_{\rm good}|^2+
                  T^{-1-\eta}|\partial\psi|^2\right)
\end{equation}
per unit metric volume, since
$|g^{-1}(dw,dw)|\lesssim (B/T)T^{-\eta}$.
The first term is absorbed by the negative good bulk.
The good derivatives of the interpolated weight still
cost $C\epsilon_1 b_\psi|\partial\psi|^2/T$, since the
displacement $q-w$ can have size $EB$.

\paragraph{The transverse derivative on the inner annuli.}
We now use the same coefficient for the error in the
weight term and the principal commutator. On any annulus
meeting the inner region $r/t\ge1/2$ we have
$q\simeq Q\gtrsim B$ and $z\simeq T$. The cost of the
transverse derivative is thus controlled by the time
integral of the ordinary energy. More precisely, with
$H_I=\int_I F(\tau)^2\,d\tau/\tau$, we have
\begin{equation}\label{eq:transverse-by-time-energy}
 \sum_\psi\int_{\substack{\tau\in I,\ q\ge y_+z^\beta\\ r/t\ge1/2}}
 f(q)\frac{z^{\beta-1}}{1+q}|(\partial_q\psi)_z|^2\,dV_g
 \le C H_I .
\end{equation}
Indeed $z^{\beta-1}/(1+q)\le 1/(y_+z)$,
$|(\partial_q\psi)_z|\le C|\partial\psi|$ and the
leaf flux controls the weighted derivative square.
This argument works on every truncated slab. We
detail the two uses of the bound.
\begin{itemize}
\item In physical $(q,z,\omega)$ the stress identity
for the derivative of $f(q)$ has the same two
contractions as in $(w,z,\omega)$ with $X_*=\partial_t$.
Write $P=|(\partial_q\psi)_z|$ and let $G$ denote the
norm of the good derivatives at fixed $q$. Since
$|g^{-1}(dq,dq)|\le C|g-m|$, its contribution per unit
volume is at most
\begin{equation}
     -c\frac{f(q)}{Q}G^2+
             C f(q)\frac{|g-m|}{Q}P^2 .
\end{equation}
Here the small error multiplying $G^2$ is included in
the first term. By the annular value bound
\begin{equation}
 \frac{|g-m|}{Q}\lesssim
      \frac{\epsilon_1 B}{TQ}+\frac{m_Q}{T},\qquad
 \sup_Q m_Q\lesssim T^{-\beta p}+T^{\rho-\beta\kappa}.
\end{equation}
Thus the positive contribution is at most
$C(\epsilon_1+T^{-\eta})H_I$ by
\eqref{eq:transverse-by-time-energy}. The deformation
of $\partial_t$ costs $C m_Q/T$ by the derivative estimate.
For $r/t\le1/2$ use $q_*$ and the favorable flat sign.
There the error in that sign costs $C|g-m|/T$, and the
deformation is integrable by the annular and ball bounds.
\item In \eqref{eq:local-annular-commutation} the terms
$\epsilon_1(B/Q)h_Q$ are already square summable, since
\begin{equation}
 \sum_Q \big(\epsilon_1(B/Q)h_Q\big)^2
 \le C\epsilon_1^2 H_{\rm ord}^2
\end{equation}
by finite overlap and $Q\gtrsim B$. Restoring $T^{-1}$
and pairing with the multiplier costs at most
$C_N\epsilon_1 H_I$. We include this term once in the
source norm below. Both costs can be made smaller than
any fixed multiple of $l H_I$ by choosing $\epsilon_1$
after $l$ and then taking $S$ sufficiently large.
\end{itemize}
On a band with $q\simeq B$ the transverse weight in
\eqref{eq:transverse-by-time-energy} is comparable to
$f(q)/T$. The good derivatives have the stronger weight
$f(q)/B$. Only this latter gain is needed from the sign
of the divergence on these annuli.

On the positive face the scalar, its first derivatives,
the multiplier, the weight and the volume are the
same in both formulas. For example, write the interface as
$H=q-y_+z^\beta=0$. In a common coordinate chart its
unnormalized directed flux density is
$d_g\mathcal P_\psi^i\partial_i H$ times the common
coordinate surface measure. The two adjacent
integration domains induce opposite signs on this
same density. The fields $Z$ agree on a neighborhood,
so both $\psi$ and $d\psi$ have identical traces.
Together with the common $f_*$ and $X_*$, this gives
identical currents component by component.
The two directed fluxes therefore sum to zero before
any absolute value estimate or normalization of the
conormal. This cancellation also holds on truncated
slabs, whose intersection with the interface is the
same from either side. For the identity with vanishing
incoming jets the advanced flux is zero. For the actual
perturbation, the advanced face contributes the
quantitative trace term estimated below.

\subsection{The signed inequality on complete leaves}
\paragraph{The passage from source norms to the energy inequality.}
For a time interval $J$ put
\begin{equation}
 H_J=\int_J F(\tau)^2\,\frac{d\tau}{\tau},\qquad
 \mathfrak R(\tau)^2=\sum_\psi
          \|\sqrt{b_\psi}L_g\psi\|_{L^2(d\mu_\tau)}^2 .
\end{equation}
Here $F$ is the square root of the flux up to the advanced face. Thus
$E_N(T)\lesssim H_{I^-}^{1/2}$ and
$\mathcal B_N(T)\lesssim D(I^-)$ by coercivity and the
equivalence of the gap weights. The annular value estimate
also contains an incoming term which is independent of this
flux. Indeed, by \eqref{eq:local-annular-commutation} and
the squared radial estimate,
\begin{equation}
 \left(\sum_Q m_Q^2(h_Q+v_Q)^2\right)^{1/2}
 \lesssim (T^{-\beta p}+T^{\rho-\beta\kappa})
 \left(H_{\rm ord}+E^{m_J}T^{1-A_{\rm e}}B^{-\kappa}\right).
\end{equation}
Here the local terms $\epsilon_1(B/Q)h_Q$ involve only
derivatives and hence only $H_{\rm ord}$ in their square sum.
For the incoming term, $A_{\rm e}\ge2$ gives, uniformly up to the
last leaf,
\begin{equation}
 \left\|E^{m_J}\tau^{-A_{\rm e}-\beta\kappa}\right\|_{\mathcal Y(I)}
 \le (\log 2)^{1/2}E^{m_J}T^{1-A_{\rm e}-\beta\kappa}.
\end{equation}
It therefore enters the independent forcing, even when
the ordinary flux vanishes on a slice.
For some $\eta>0$ the source on $I=[T,U]$ satisfies
\begin{equation}\label{eq:vacuum-full-source-norm}
\begin{aligned}
 \|\mathfrak R\|_{\mathcal Y(I)}
 &\le (C_N S^{-\xi}+C_{N,S}E+C_N\epsilon_1+C_N T^{-\eta})
                     H_I^{1/2}+C_{N,l} E T^l\\
 &\quad +C_N\big(T^{-p/16}D(I^-)+T^{-9p/16}H_{I^-}^{1/2}\big).
\end{aligned}
\end{equation}
The three contributions come from the equation
\eqref{eq:wave-perturbation-transfer} and its commutators.
\begin{itemize}
\item The prescribed defect $\mathcal E_{\rm w}[\gseed]$ in the gap and
$\mathscr R(e)$ inside contribute a slice norm at most
$CE\tau^{l-1}$. For the constructed seed the restored
moment and its determinant factor can equivalently be
grouped with the incoming values as in
\eqref{eq:moment-incoming-pairing}. Their combined norm
is $O_p(E^2 T^{-p/2-\delta_*/4})$ in $\mathcal Y(I)$.
This replaces the corresponding terms in the two source
bounds. The operator acting on $u$ is still estimated by
\eqref{eq:principal-commutator-transfer}.
\item The polarized square costs $(C_N S^{-\xi}+C_{N,S}E)F/\tau$.
In the source norm the collar errors and
the local $\epsilon_1 B/Q$ terms cost $C_{N}\epsilon_1 F/\tau$.
The time norm of
$F/\tau$ is exactly $H_I^{1/2}$.
\item The prescribed Hessian and the principal commutator
use \eqref{eq:seed-hessian-transfer} and
\eqref{eq:principal-commutator-transfer}, respectively.
For these two terms the coefficients on $D(I^-)$ and
$H_{I^-}^{1/2}$ are $O(T^{-p/16})$ and $O(T^{-9p/16})$.
The term $E^{m_J}T^{1+p/16-A_{\rm e}}$ fits the independent
forcing.
\end{itemize}
On $I$ the quadratic remainder costs
$C_pT^{-p/4}(D(I)+H_I^{1/2})$, apart from the incoming
trace contribution already included in the independent forcing.
Since $I\subset I^-$, its bulk term is bounded by
$C_pT^{-p/16}D(I^-)$. The annuli and ball use
the current leaf alone. Decrease $\eta$ below
$\min(p/4,\beta p,\beta\kappa-\rho,\kappa-\rho)$.
This includes the ordinary gradient term since
$\rho'<p/2$. Only the density integral requires $J_T$.

For the source term in the signed divergence identity,
coercivity and boundedness of the multiplier give
\begin{equation}
 \left|\sum_\psi\int_I\!\int_{\Sigma_\tau}
 b_\psi(L_g\psi)X_*\psi\,d\mu_\tau\,d\tau\right|
 \le C\int_I \mathfrak R(\tau)F(\tau)\,d\tau
 \le C\|\mathfrak R\|_{\mathcal Y(I)}H_I^{1/2}.
\end{equation}
The two time weights in the last Cauchy--Schwarz
inequality are $\tau$ and $\tau^{-1}$.
The signed weight and deformation estimates give for
the other two terms an upper bound
\begin{equation}
 -c_0D(I)^2+C_N\epsilon_1 H_I
               + C T^{-\eta}(H_I+D(I)^2).
\end{equation}
We detail the absorption in order to separate the two
past contributions. Denote the initial bulk constant
by $c_0$ in this calculation.
\begin{itemize}
\item Choose $\epsilon_1$ small, then $S$ large and finally
$E$ small, so that the local terms proportional to
$\epsilon_1,S^{-\xi},C_{N,S}E,T^{-\eta}$ together cost
at most $(l/4)H_I+(c_0/4)D(I)^2$, including the fixed
coercivity and multiplier constants.
\item Pair the remaining three terms of
\eqref{eq:vacuum-full-source-norm} with $CH_I^{1/2}$.
Young's inequality bounds the result by
\begin{equation}
 \tfrac l8 H_I+C_l\big(E^2T^{2l}
      +T^{-p/8}D(I^-)^2+T^{-9p/8}H_{I^-}\big).
\end{equation}
Since $I^-=I\cup J_T$ with disjoint interiors, the
parts on $I$ cost at most $(c_0/4)D(I)^2+(l/8)H_I$
after increasing $S$. This last choice depends only
on the fixed constants, so it precedes the choice of $E$.
\end{itemize}
Renaming $c_0/2$ as $c_0$ gives, after including the
incoming flux estimated below,
\begin{equation}\label{eq:vacuum-current-truncated}
 \begin{split}
 F(U)^2+c_0D(I)^2
 &\le F(T)^2+\tfrac l2 H_I+C_l E^2 T^{2l}\\
 &\quad +C_l\big(T^{-p/8}D(J_T)^2+T^{-9p/8}H_{J_T}\big).
 \end{split}
\end{equation}
This holds at $N=5$. For dyadic $T\ge4S$, choose $S$
so that $C_*T^{-p}\le1/2$. Then $J_T\subset[T/2,T]$.
These preceding intervals have disjoint interiors, including when
the last current slab is truncated. Hence the sum of the two
history terms over $T\ge4S$ costs at most
\begin{equation}
 C_l(4S)^{-p/8}D([2S,V])^2+
 C_l(4S)^{-9p/8}H_{[2S,V]} .
\end{equation}
Increasing $S$ makes the coefficients at most $c_0/2$ and
$l/2$, respectively. The initial interval $J_{2S}$ lies in
$[S,2S]$ and is covered by the launch estimate.

\paragraph{The signed estimate with an approximate incoming collar.}
The following estimates use only the collar assumption
until the current is extended to spatial infinity.
Here $F^2$ denotes the end flux up to the advanced face.
The positive interface currents are still restrictions of
one current and their contributions cancel. On the
advanced face the additional flux integrated on $I$
is bounded in absolute value by
$CE^{2m_J}((U-T)/T)T^{2-2A_{\rm e}}B^{2b-1}$
by \eqref{eq:incoming-directed-flux} with $A_{\rm e}$ in place
of $A_J$. This is an incoming contribution to the inner energy.

In the estimates on a unit interval near the negative
face, use $(1-\chi_{\rm e})u$ for the smooth zero
extension and estimate $\chi_{\rm e}u$ by the exterior
comparison. This keeps the same gradient and value
bounds on the unit interval. In the annular radial
argument the face value supplies at most
$CE^{m_J}T^{1-A_{\rm e}}Q^{1/2}$ in the annular
$L^2$ norm and $CE^{m_J}T^{-A_{\rm e}}$ pointwise, since
the sphere has radius comparable to $T$ on
$r\ge t/5$ and the label interval has length $O(Q)$.
These are added to the two inequalities anchored
at the advanced face. For the gap primitive use
the cutoff density with vanishing lower jets,
and put its complement and the incoming trace
in the separately estimated normal-row input.
Their normalized source bound is
$CE^{m_J}T^{1-A_{\rm e}}$ and their low coefficient
bound after multiplication by $T/W$ is of the
same order. The preceding low-order transport
argument with this trace gives the required
pointwise estimates of the actual metric.

For the radial value estimates a single enlargement of
the ordinary slice norm suffices. On $I^-$ use
\begin{equation}
 H_{\rm ord}(\tau)+C E^{m_J}T^{1-A_{\rm e}}
                    (B^{b-1/2}+B^{-\kappa}).
\end{equation}
Indeed on the gap split each already commuted value
$\varphi$ into $(1-\chi_{\rm e})\varphi$ and
$\chi_{\rm e}\varphi$. The first has zero incoming
trace. The derivative of the cutoff costs $C/B$ and
the weighted square root of the collar volume is
$O(TB^{b+1/2})$. Their product times the exterior
value bound gives the first added term. The second
piece itself costs at most this term times $B$ in
$L^2(f\,d\mu_\tau)$ or times $B^{1/2}$ in
$L^2(-f'\,d\mu_\tau)$, since $-f'\lesssim f/B$ there.
These are exactly the two radial factors for zero trace.
On the inner annuli the second added term is the one
already included in $H$, since
$Q^{1/2}\lesssim Q^{1+\gamma}B^{-\kappa}$ for $Q\gtrsim B$.

Thus in the source bounds linear in the ordinary value
norm the extra input in $L^2(d\tau/\tau)$ costs at most
$CE^{m_J}T^{1-A_{\rm e}}$, since $\int_{I^-}d\tau/\tau\le\log 4$.
The same input in a low coefficient is bounded pointwise
by this quantity before the additional factor $Q^{-\kappa}$.
The good derivative of the density cutoff is accounted
for separately in $P_N$. No cutoff is applied to the
principal equation or to the signed end flux. At
$A_{\rm e}=2$ the two powers of $B$ give the extra factors
$T^{-3p/8}$ and $T^{-\beta\kappa}$, respectively. They
absorb any fixed logarithmic loss, leaving at most
$CE^{m_J}T^{-1}$.
These independent contributions are included in
$C_{N,l} E T^l$ before applying Young's inequality.
Since $\beta(2b-1)=-3p/4$ and $A_{\rm e}\ge2$,
the advanced face flux costs at most
$CE^{2m_J}T^{-2-3p/4}$, which fits the independent term
of \eqref{eq:vacuum-current-truncated}. No preceding
leaf is needed to bound that flux.

Use the exterior coordinates defined above. With the same $\chi_-$ take the multiplier
$\chi_- {\bar\partial_t}+(1-\chi_-)\partial_t$ and the weight
$\chi_- f(w)+(1-\chi_-)B_{\rm e}^{2b}$. They agree with
the gap expressions near the incoming face.

To compare the commutations, write $v=q+e$ on this collar.
Inverting $q=R(z,w,\omega)$ gives $e=O(ED)$ under
$z\partial_z|_q,D\partial_q$ and angular differentiations
through order $N+2$. Indeed $R_w=1+O(E)$, and each
implicit differentiation isolates the highest derivative
with coefficient $R_w$. The cutoff has bounded derivatives
in these variables. In particular $v_q=1+O(E)$.
Here compare $\bar B_i$ to the physical boost
$B_i^0=t\partial_i+x_i\partial_t=B_i+\partial_i$,
where $B_i$ is centred on $t=1$. Put
$\mathcal A_i=\nabla_{\mathbb S^2}\omega_i\cdot
\nabla_{\mathbb S^2}$. In physical null coordinates,
\begin{equation}
 \bar B_i-B_i^0=
 \omega_i\left(q-\frac{z e_z+v}{v_q}\right)\partial_q
 +\left(\frac{\tau}{\bar r}-\frac tr\right)\mathcal A_i
 -\frac{\tau}{\bar r}\frac{\mathcal A_i e}{v_q}\partial_q .
\end{equation}
This follows by replacing $\partial_v$ by $v_q^{-1}\partial_q$
and subtracting $(Ye/v_q)\partial_q$ from each derivative
$Y$ at fixed $q$ when passing to fixed $v$.
The coefficients of $D\partial_q$ and $\mathcal A_i$
are respectively $O(E)$ and $O(ED/z)$.
For rotations only the change of angular derivative occurs.
For translations the chain rule gives bounded coefficients
of physical translations since $|\partial e|\lesssim E$.
These coefficient bounds persist through $N+1$ scaled
orders. Physical boosts and rotations preserve them since
$|q|\simeq D$ and $r\simeq z$, while each physical
translation costs $D^{-1}$. Thus repeated product rules
give bounded combinations of words in physical fields
and $B_{\rm e}\partial$, using $B_{\rm e}\simeq D$
and expressing $\mathcal A_i$ by rotations.
The extra translation from $B_i^0$ uses one field
and gains $B_{\rm e}^{-1}$. On the rest of the end the
fields are physical. Consequently for every extended
word $\psi$, $|I|\le N$, the comparison through $N+1$
orders gives
\begin{equation}
 |\psi|+B_{\rm e}|\partial\psi|
 \lesssim_N E^{m_J}r^{-p}B_{\rm e}^{-q_{\rm e}} .
\end{equation}
On the face, $(\partial_t+\partial_r)\psi$ and
$r^{-1}\nabla_\omega\psi$ gain $T^{-1}$ relative to
the value by the radial boost and rotations, also through
this same order. The weight is comparable to $B_{\rm e}^{2b}$.

\emph{The signed exterior integral.}
Let $\Phi_-(I)$ denote the flux out of the region
$r\le r_-(t)$ through the moving face on $I$.
Let $\mathscr B_{\rm e}(I)$ be the sum of the signed
divergence integrals of the extended currents over
$r\ge r_-(t)$, taken by exhaustion. With
$F_{\rm e}^2$ the exterior part of the end flux,
\begin{equation}\label{eq:signed-exterior-balance}
 \mathscr B_{\rm e}(I)=F_{\rm e}(U)^2-F_{\rm e}(T)^2-\Phi_-(I).
\end{equation}
Indeed first truncate at $r=R$. For fixed $I$, the
cylinder flux is
$O_I(E^{2m_J}R^{2b-2p-2q_{\rm e}})$ by the preceding
first derivative estimate. It tends to zero.
The two face integrals have opposite signs and identical
integrands, also at the truncated upper endpoint, since
the commutations, weight and multiplier agree on an open
collar. Adding \eqref{eq:signed-exterior-balance} to the
inner identity cancels $\Phi_-(I)$ and leaves coefficient
one on both complete end fluxes.

The radial integrals and directed flux calculation in
Appendix~\ref{app:finite-exterior} give
\begin{equation}\label{eq:exterior-current-costs}
\begin{aligned}
 \sup_{\tau\in I}F_{\rm e}(\tau)^2+|\Phi_-(I)|
       +|\mathscr B_{\rm e}(I)|
 &\lesssim E^{2m_J}T^{2-2A_{\rm e}-3p/4},\\
 \sum_\psi\int_{\mathrm{exterior},\,\tau\in I}
      B_{\rm e}^{2b-1}|\partial\psi|^2\,dV_g
 &\lesssim E^{2m_J}\frac{U-T}{T}\,T^{2-2A_{\rm e}+p/4}.
\end{aligned}
\end{equation}
The first line estimates the absolute value of the
integral. Estimating the integral of the absolute
divergence would require an additional derivative on
the end. The second line follows by multiplying the
slice bound by $(U-T)/B$. Both errors are summable
already for $A_{\rm e}=2$. The lower value of the
density primitive is still present in the equation
for $u$ and has been included in the normal row.

\paragraph{The current estimate on the interpolated foliation.}
Use the parameter of the interpolated leaves in $F$, $H_I$
and $\mathcal Y(I)$, with the spacetime commutators and
multiplier kept fixed. Choose $d$ so small that the change
of slices is confined to the inner ball, strictly below its
overlap with the annuli. In the gap and the annuli the time
parameter is unchanged. The gap volume estimates, the
cancellation of the interface fluxes and the past
enlargement $I^-$ in the density estimate therefore use
the same time intervals. In particular the upper endpoint
of the enlarged interval is still $U$.

Inside the ball the end flux is the integral with conormal
$dt-h'\,dr$. Its coercivity can also be checked directly.
For a scalar in the flat metric the contraction with
this conormal is
\begin{equation}
 b_\psi\left(\tfrac12(|\partial_t\psi|^2+|\nabla_x\psi|^2)
                         +h'\partial_t\psi\,\partial_r\psi\right).
\end{equation}
It lies between
$\tfrac12(1-|h'|)b_\psi|\partial\psi|^2$
and $\tfrac12(1+|h'|)b_\psi|\partial\psi|^2$.
Since $|h'|\le Cd$, the small fixed choice of $d$
and the metric threshold preserve uniform positive
bounds. For $t=\tau h(r/\tau)$ the exact volume
Jacobian at fixed $x$ is $h(r/\tau)-(r/\tau)h'(r/\tau)$,
which is $1+O(d^2)$. In the divergence formula the
factor from the end conormal $d\tau$ cancels this
Jacobian, leaving $dt-h'\,dr$ as above. The flux on
the actual graph is therefore used with coefficient
one in the signed identity.

Use $b_T=T^{-\kappa}H_{\rm ord}+e_T$ formed from
the flux of that graph and the already estimated
incoming value term $e_T$. Then the ball estimate is
\begin{equation}
 T\|\sqrt{f_*} L_g Z^{\le N} u\|_{L^2(\mathrm{ball})}
 \lesssim (b_T+c_T)F+E^2 T^{\kappa-2p}
                     +(b_T+c_T)T^\kappa e_T .
\end{equation}
The term involving $e_T$ is independent of the
commuted source. On the unit class $b_T+c_T$ is bounded,
and the exterior precision bounds this term by
$CE^{m_J}T^{-1}$. The cutoff producing $e_T$ is
outside the region where the slices change.
Here the weight in the ball satisfies $f_*\simeq
T^{-2\gamma}$. In rescaled spatial variables the
volume factor in the $L^2$ norm is $T^{3/2}$ and
the two derivatives contribute $T^{-2}$.
Multiplying by the weight and by $T$ therefore gives
$T^{3/2-2-\gamma+1}=T^\kappa$, as on the
uninterpolated slices.

For an interval $I=[T,U]$ with $U\le2T$, the
field-dependent source in the ball has $\mathcal Y(I)$
norm at most
\begin{equation}
 C(T^{\rho-\kappa}+E T^{-p}) H_I^{1/2},
\end{equation}
since the displayed slice estimate is divided by the
leaf parameter before integration against $\tau\,d\tau$.
The independent free-wave term has norm at most
$C(E^2 T^{\kappa-2p}+E^{m_J}T^{-1})
(\log(U/T))^{1/2}$, including the term from the
cutoff. In the field-dependent source and deformation
estimates the extra $e_T$ in $b_T$ is a decaying
coefficient, bounded by the same power allowance
as $ET^{-p}$. These bounds are uniform up to $U=T$. The deformation
term and the metric error in the signed weight term
are at most $C(b_T+c_T)F^2/T$ in the slice integral,
so their spacetime integral is bounded by
$C(T^{\rho-\kappa}+E T^{-p})H_I$.
The flat signed weight term retains its sign, since
its divergence is computed with the physical weight
and multiplier before restricting to the slab.
The estimates use $\rho<\kappa<2p$ and involve the
flux and the ball branch at the same leaf parameter.
Thus the derivation of \eqref{eq:vacuum-current-truncated}
applies with the interpolated end fluxes, decreasing
$\eta$ and increasing the fixed launch time if necessary.
The ball contributes no extra past enlargement. The
subsequent integration in $V$ is in the leaf parameter.

Under the additional end hypothesis define
\begin{equation}
 D_{\rm all}(I)^2=D(I)^2+
 \sum_\psi\int_{\mathrm{exterior},\,\tau\in I}
        B_{\rm e}^{2b-1}|\partial\psi|^2\,dV_g .
\end{equation}
Both terms are additive in the leaf interval.
By \eqref{eq:signed-exterior-balance} and
\eqref{eq:exterior-current-costs} the exterior integral
and the added bulk cost at most $CE^{2m_J}T^{-2+p/4}$.
They fit the independent forcing $C_l E^2T^{2l}$.
In the terms on the right of
\eqref{eq:vacuum-current-truncated} enlarge $H_J$ to
$\int_J F_{\rm all}^2\,d\tau/\tau$ and $D(J_T)$ to
$D_{\rm all}(J_T)$. All coefficients of these terms are
nonnegative, and no enlargement is made in the end fluxes.
In particular, writing $H_J^{\rm all}=\int_J F_{\rm all}^2\,d\tau/\tau$,
we obtain
\begin{equation}
\begin{split}
 F_{\rm all}(U)^2+c_0D_{\rm all}(I)^2
 &\le F_{\rm all}(T)^2+\tfrac l2 H_I^{\rm all}+C_l E^2T^{2l}\\
 &\quad+C_l\big(T^{-p/8}D_{\rm all}(J_T)^2
                         +T^{-9p/8}H_{J_T}^{\rm all}\big).
\end{split}
\end{equation}
Thus Lemma~\ref{lem:dyadic-signed-current} applies to the
full flux and bulk. For the estimate up to the incoming
face alone apply it directly to
\eqref{eq:vacuum-current-truncated}. The local launch
bound supplies all initial terms in either case. We get
\begin{equation}
 F(V)^2+H_{[2S,V]}+D([2S,V])^2
            \le K_{S,l}^2 E^2 V^{2l},
\end{equation}
also with the full flux and bulk under the end hypothesis.
Equation~\eqref{eq:transverse-by-time-energy} gives the
same estimate for the weighted integral of the transverse
derivative through the last leaf.
The bootstrap uses only the bound on $F(\tau)$ up to $V$.
For $E\le(2S)^{\rho-l}/(2K_{S,l})$ this improves the
bootstrap to $F(V)\le V^\rho/2$ since $l<\rho$.
The launch bounds are imposed before this last choice.
Coercivity persists since the gap and annular value
estimates and the ball inversion give
$|g-m|\lesssim T^{-p}+T^{\rho-\kappa}$ on the unit class.
The constants may depend on $\rho$ but are independent of $V$.
\end{proof}

\paragraph{Time integrability of the projected equation.}
For the constructed reference the interaction with its second
derivatives has a finite time integral even at order five.
Write $R(\tau)$ for the slice $L^2(d\mu_\tau)$ norm in the gap
of $\sqrt f\,Z^{\le N}(K:\partial^2\gseed)$.
For $a\ge0$, $a+l<p/8$ and $2S\le T\le V$ we have
\begin{equation}
 \int_T^V \tau^a R(\tau)\,d\tau
 \lesssim_{\delta,S} E^2 T^{a+l-p/8+\delta},
 \qquad 0<\delta<p/8-l-a .
\end{equation}
Indeed on $I=[T,\min(2T,V)]$ return to
\eqref{eq:evolving-normal-coefficient} before estimating
the logarithms in \eqref{eq:seed-hessian-transfer}.
Use $\mathcal L\lesssim_\delta T^\delta$ and
$D(I^-)+H_{I^-}^{1/2}\lesssim_S ET^l$, including the launch
portion. The complementary Hessian has the stronger factor
$T^{-p}$ and $A_{\rm e}\ge2$. Hence
$\|R\|_{\mathcal Y(I)}\lesssim_{\delta,S}E^2T^{l-p/8+\delta}$.
Cauchy--Schwarz with $\int_I d\tau/\tau\le\log 2$
and geometric summation give the assertion.
In particular $a=0$ is allowed since $l<\rho\le p/10$.
For the energy pairing at its natural weight, the same dyadic
estimate suffices throughout the stated range of $\rho$. Indeed,
under the flux bound $F(\tau)\lesssim_S E\tau^l$, on
$I=[Q,\min(2Q,V)]$ one has
\begin{equation}
 \int_I \tau^{-2l} F R\,d\tau
 \lesssim_S E Q^{-l}(\log 2)^{1/2}\|R\|_{\mathcal Y(I)}
 \lesssim_{\delta,S} E^3 Q^{-p/8+\delta}.
\end{equation}
Summing from $Q=T$ yields a bound
$C_{\delta,S}E^3 T^{-p/8+\delta}$ for the weighted tail,
uniformly in $V$. This implication uses the flux and good
derivative bounds on the enlarged intervals stated above.
For the choice $\rho\le p^2/64$ we can also take $a=l$,
so $\int_T^V F R\,d\tau\lesssim_{\delta,S}
E^3 T^{2l-p/8+\delta}$. We can retain the same integrability for the full interaction
after projection. More precisely, the preceding bound for
$\int_T^V\tau^aR(\tau)\,d\tau$ also holds with
\begin{equation}
 R(\tau)=\big\|\sqrt f\, Z^{\le N}
    \big[\mathscr S_\omega(L_gu+\mathcal E_{\rm w}[\gseed])\big]
                          \big\|_{L^2({\rm gap},d\mu_\tau)} .
\end{equation}
Indeed project \eqref{eq:wave-perturbation-transfer} before
commuting. The polarized square then vanishes identically.
For instance for a rotation $\Omega$ the two terms
$(\Omega\mathscr S_\omega)(n\otimes n)$ and
$\mathscr S_\omega\Omega(n\otimes n)$ sum to zero.
The same cancellation holds for every word by differentiating
the identity $\mathscr S_\omega(n\otimes n)=0$.
We never commute the projection through $L_g$.

For the other quadratic terms retain the size of the low
factor. The interval argument with $F\lesssim_S ET^l$
gives $T|\partial Z^{\le j_0}u|\lesssim_S ET^{\rho'}$
and $T|GZ^{\le j_0}u|\lesssim_S ET^{-p+\rho'}$.
Indeed the normalized means are $O_\varepsilon(ET^{l+\varepsilon})$
and the variation costs the mean plus its square, with
$2l+2\varepsilon<\rho'$. The prescribed factors obey the
same bounds. In the three remainder estimates above, a low
gradient next to a high good derivative therefore costs
$CE T^{-p/2+\rho'}$ after using the bulk. A high ordinary
derivative costs $CE T^{-p+\rho'}$ and a high value costs
$CE^2 T^{-p+2\rho'}$ by radial integration. With the chosen
$\rho'=4\rho\le p^2/16$ each power gains more than $p/8$.
The incoming radial term has the additional factor
$T^{-1-11p/8}$ before the low gradient losses.
Thus the remainder costs $O_S(E^2 T^{l-p/8})$ in
$\mathcal Y(I)$. The projected Hessian satisfies the
previous estimate since all derivatives of the projection
are bounded in the commutation fields. This argument uses
the closed energy estimate only after summing the current.

\section{Global existence and causal completeness}
\label{sec:global-vacuum}
\subsection{A criterion for causal completeness}

\paragraph{A geodesic criterion in the prescribed coordinates.}
\label{sec:vacuum-causal-criterion}
\begin{lemma}[Transverse causal speed near the cone]
\label{lem:transverse-speed-near-cone}
On a dyadic time interval $[T,2T]$, let the gap be
contained in $|q|\le C B$, where $q=t-r$ and $B>0$.
Assume $|g-m|\le\mathcal H$ on a larger region
$|q|\le C'B$, with $C'>C$ and $C'B<T/2$.
For any future causal curve parametrized by $t$
on a subinterval $J\subset[T,2T]$, let $\mathcal A$
be the set of times spent in the gap. If $v=dx/dt$
and $\omega=x/r$, then
\begin{equation}
  \int_{\mathcal A}(|q'|+|v-\omega|^2)\,dt
                  \lesssim B+T\mathcal H.
\end{equation}
Here $\mathcal H$ is sufficiently small to compare
the causal cone with the Minkowski cone on the larger region.
\end{lemma}
\begin{proof}
For any causal curve with $V=(1,v)$ parametrized by
$t$, the causal inequality on the larger region gives
$|v|^2-1\le C\mathcal H(1+|v|^2)$ and hence
$|v|^2\le1+C'\mathcal H$. On this same region,
$q'=1-\omega\cdot v$, so
\begin{equation}
 |v-\omega|^2=|v|^2-1+2q'\le 2q'+C'\mathcal H.
\end{equation}
Since $q'\ge1-|v|\ge-C\mathcal H$, we obtain
$|q'|+|v-\omega|^2\le3q'+C\mathcal H$ on the larger region.
For a nonnegative continuous weight $b$ supported there,
integrate against $b(q(t))$. The signed term is the difference
of a primitive of $b$ at the two endpoint labels, giving
\begin{equation}
 \int_J b(q)(|q'|+|v-\omega|^2)\,dt
 \le 3\int_{\mathbb R}b(q)\,dq+C\mathcal H\int_J b(q)\,dt .
\end{equation}
This holds also for $b={\bf1}_I$ on any label interval in
the region: its primitive is Lipschitz and $q'=0$ almost
everywhere on the endpoint level sets. Taking $I=[-CB,CB]$
and $|J|\le T$ proves the assertion for any number of crossings.
\end{proof}

\begin{lemma}[Dyadic criterion for future causal completeness]
\label{lem:dyadic-causal-completeness}
Let $g$ be a $C^2$ metric in wave coordinates on
$[1,\infty)\times\RR^3$, with uniformly spacelike time
levels, uniformly bounded inverse metric coefficients,
and uniformly bounded causal coordinate speeds. On each dyadic
interval $[T,2T]$ put the gap inside $|q|\le C B(T)$
with $B(T)=o(T)$, and use $|q|\le C'B(T)$ with $C'>C$
to bound the speed error. Let $\mathcal H(T)$
bound $|g-m|$ on this larger set, with $\mathcal H(T)$
sufficiently small for large $T$. Let $\mathcal N(T)$
bound $|\partial g|$ on the gap, and let
$\mathcal G(T)$ bound the physical outgoing and
angular derivatives of $g$ there. Off the gap let
$\mathcal N_{\rm out}(T)$ bound $|\partial g|$.
A sufficient condition for future causal completeness
is the dyadic summability of
\begin{equation}
 T\mathcal N_{\rm out}(T)+T\mathcal G(T)
  +\mathcal N(T)\big(B(T)+T\mathcal H(T)\big) .
\end{equation}

\end{lemma}
\begin{proof}
In the gap put $L=(1,\omega)$, $n=dq$ and
$V=(1,v)=L+Y$. Write $\partial g=n\otimes A+E$
with $A=\partial_tg$. The radial component of $E$ is
$(\partial_t+\partial_r)g$, and the angular components
are physical tangential derivatives. Hence
$|E|\lesssim\mathcal G$ and $|A|\le\mathcal N$.
The only term in the connection which requires the wave
condition is the second contraction in
\begin{equation}
 \Gamma^\mu(V,V)=q'g^{\mu\nu}A_{\nu\alpha}V^\alpha
       -\tfrac12(g^{-1}n)^\mu A(V,V)+O(\mathcal G).
\end{equation}
Indeed, $|q'|$ is integrable on the portion of the slab
in the gap with integral $O(B+T\mathcal H)$, whereas
the speed estimate alone gives no such control of $A(L,L)$.
To estimate the second contraction define the covector
\begin{equation}
 C_\nu=g^{\alpha\beta}\big(\partial_\alpha g_{\beta\nu}
                  -\tfrac12\partial_\nu g_{\alpha\beta}\big).
\end{equation}
In the original wave coordinates $C=0$. Substitution of
the decomposition of $\partial g$ gives
$A(g^{-1}n,\cdot)=C+\tfrac12 n\operatorname{tr}_g A
+O(\mathcal G)$. Since $g^{-1}n=-L+O(\mathcal H)$,
$n(V)=q'$ and $n(L)=0$, polarization yields
\begin{equation}
 \begin{aligned}
 A(V,V)&=2A(L,V)-A(L,L)+A(Y,Y)\\
 &= -C(2V-L)-q'\operatorname{tr}_g A+A(Y,Y)
        +O(\mathcal G+\mathcal H\mathcal N).
 \end{aligned}
\end{equation}
Thus no term linear in the angular velocity error remains.
In particular, on the times $\mathcal A$ spent in the gap,
Lemma~\ref{lem:transverse-speed-near-cone} gives
\begin{equation}
 \int_{\mathcal A}|\Gamma(V,V)|\,dt
 \lesssim T\mathcal G+\mathcal N(B+T\mathcal H)
                 +\int_{\mathcal A}|C(2V-L)|\,dt .
\end{equation}
The last integral vanishes for the development. This uses
the wave condition of the full metric, irrespective of the
defect of the prescribed reference. Off the gap the ordinary
derivative bound gives $O(T\mathcal N_{\rm out})$.

For an affinely parametrized future causal geodesic put
$u=dt/d\lambda>0$ and $V=(1,dx/dt)$. The time component
of the geodesic equation gives the exact identity
\begin{equation}
 \log\frac{u(t)}{u(t_0)}
    =-\int_{t_0}^t\Gamma^0_{\alpha\beta}V^\alpha V^\beta\,d\sigma.
\end{equation}
For late $t_0$ let $M$ be the sum of the dyadic majorants,
including the constant in the connection estimate. They also
bound the integral over any truncated final slab. Integration
of $d\lambda/dt=1/u$ therefore gives
\begin{equation}
 e^{-M}(t-t_0)\le u(t_0)(\lambda(t)-\lambda(t_0))
                       \le e^M(t-t_0)
\end{equation}
uniformly for null and timelike geodesics. On a bounded time
interval the speed bound confines the curve to a compact
spatial cylinder. Smoothness bounds the connection there, so
the same logarithmic identity bounds $u$ above and away from
zero. A finite time endpoint would thus have finite affine
length, bounded tangent $uV$, and bounded affine acceleration
by the geodesic equation. The limiting position and tangent
supply data for local extension. Every future-inextendible
geodesic consequently reaches arbitrarily large $t$, and the
lower affine bound gives completeness. Absolute convergence
in the logarithmic identity also gives a positive limit for $u$.

\end{proof}

\begin{lemma}[Identification of a complete future]
\label{lem:complete-future-image}
Let a spacetime containing an initial hypersurface
$\Sigma$ embed isometrically, preserving time orientation,
into a spacetime of the same dimension. Assume future
timelike geodesics starting on or to the future of
$\Sigma$ are complete. Then the image contains all points
timelike to the future of the image of $\Sigma$.
\end{lemma}
\begin{proof}
Join a point in that future to the image of $\Sigma$
by a future timelike curve. Subdivide the compact
curve into finitely many segments contained in convex
normal neighborhoods. Their endpoints can be joined
by future timelike geodesic segments within these
neighborhoods. Starting with the point on $\Sigma$,
lift the initial tangent of each segment by the inverse
differential of the embedding and solve the geodesic
equation in the source. Completeness gives the lift
on the entire finite affine interval. Its image is the
chosen segment by geodesic uniqueness. Its endpoint
and tangent lie in the image and allow the next lift.
Induction places the final point in the image.
\end{proof}

\subsection{Prolongation of the vacuum development}

\paragraph{The comparison on the end with translations and rotations.}
Both the incoming trace and the signed exterior balance
use one derivative beyond the commuted words. Estimating a boost by $r|\partial u|$
would lose $r/B_{\rm e}$, of order $T^p$ on the collar.
We recover the outgoing derivative from the wave equation
before restricting to the face.

\begin{lemma}[Exterior comparison without commuting boosts]
\label{lem:comparison-no-boost}
Let $h_J$ be the prescribed advanced exterior metric
of Lemma~\ref{prop:advanced-einstein-approximation}, with
$A_J=p+\beta q_J\ge2$. Take $8\le k\le s_J$ energy
derivatives and the corresponding regularity of the data.
On a finite interval of existence use only translations
and spatial rotations in this comparison energy. Then
\begin{equation}
 |\partial^d\Omega^I(g-h_J)|\lesssim
       E^{m_J}r^{-p}B_{\rm e}^{-q_J-d},
          \qquad d+|I|\le k-2 .
\end{equation}
For a Lorentz word $Z^I$ containing $i$ boosts we have
\begin{equation}\label{eq:exterior-recovered-boost}
 |\partial^d Z^I(g-h_J)|\lesssim
 E^{m_J}r^{-p}B_{\rm e}^{-q_J-d},
 \qquad d+|I|+\lceil i/2\rceil\le k-2 .
\end{equation}
All these estimates hold up to the last leaf of the interval.
\end{lemma}
\begin{proof}
Restrict the exterior energy argument to the indicated
words, including in the preliminary pointwise assumption.
We detail the closure under this restriction.
\begin{itemize}
\item The translations and rotations commute with the
flat wave operator and their brackets with translations
are translations. Each principal commutator contains
a Hessian of a shorter word. In its energy norm the
additional field is a Cartesian translation. A value
uses the radial Hardy inequality. The other perturbation
factors have at most $\lfloor k/2\rfloor+2\le k-2$
fields and use the pointwise assumption in this same
list. Thus the integrated coefficient remains bounded by
$CE Q_c^{-1}\int_0^{\lambda_*}(\lambda+Q_c)^{-p}d\lambda$.
\item The initial cancellations and the estimate on
distant rescaled annuli hold for this subfamily.
The source is unchanged. The resulting square root of
the energy is bounded by
$CE^{m_J}(T+Q_c)^{1-p}Q_c^{\nu-1/2-q_J}$.
On the observation graph, the two derivatives for
pointwise evaluation are combinations of rotations and
$Q_c\partial$, with bounded differentiated coefficients
in the rescaled chart. Hardy's inequality pays for the
values. Hence evaluation costs $r^{-1}Q_c^{1/2-\nu-d}$
and closes the restricted assumption by the same strict
improvement on each finite interval.
\end{itemize}

\emph{The outgoing derivatives.}
Put $u=g-h_J$, $q=t-r$, $z=t+r$ and $D=z\partial_z$
at fixed $(q,\omega)$. Set $c_j=j+\lceil j/2\rceil$.
We prove by induction
\begin{equation}\label{eq:exterior-longitudinal}
 |D^j\partial^a\Omega^Iu|
 \lesssim E^{m_J}z^{-p} B_{\rm e}^{-q_J-a},
 \qquad a+|I|+c_j\le k-2 .
\end{equation}
Only the integration of the equation uses $D$.
The case $j=0$ was proved above. For $j\ge1$ put
$v=\partial^a\Omega^Iu$, $V=D^{j-1}(rv)$ and abbreviate
the right hand side of \eqref{eq:exterior-longitudinal}
by $M$. On the end $r\simeq z$ and
$z^{1-p}\lesssim B_{\rm e}=2-q\lesssim z$.
We have $|V|\lesssim zM$ and
$|\partial V|\lesssim zM/B_{\rm e}$ since
$c_{j-1}+1\le c_j$. Induction applies equally with
rotations and translations in either order. The
brackets of $D$ with translations are translations
with bounded coefficients, with each further Cartesian
derivative costing $O(1/z)$, and $[D,\Omega]=0$.

\emph{The radial principal part.}
Write $a^{ij}=g^{-1}(dx^i,dx^j)$ for $x^i=q,z$.
We claim that
\begin{equation}
 |a^{qq} V_{qq}+2a^{qz} V_{qz}+a^{zz} V_{zz}|
                            \lesssim M/B_{\rm e} .
\end{equation}
Apply $D^{j-1}$ to $zr L_gv$ and divide by $z$.
In the flat part use
$zr\Box_m v=-4\partial_q D(rv)+(z/r)\Delta_{\mathbb S^2}v$,
so there is no commutator with the radial mixed term.
We give the derivative count for the other terms.
\begin{itemize}
\item In $L_g v$ the independent source is obtained from
$-\mathcal P(h_J)$. With the factor $r$ its cost is
$O(M/B_{\rm e})$ by the prescribed symbols, since $D$ is
a bounded combination of the radial boost and
$B_{\rm e}\partial$. All other products contain a factor
from $u$ and at least one further perturbation factor,
with $a+2$ translations in total. The term with two
derivatives of $v$ is already on the left. Thus each
unknown factor uses at most $a+|I|+1$ ordinary fields
before the $j-1$ outgoing derivatives. Indeed the flat
operator commutes with the fields of $v$, and a bracket
of a rotation with a Cartesian derivative leaves one
translation. These products, multiplied by $r$, cost at
most $CEz^{1-p}M/B_{\rm e}^2\lesssim M/B_{\rm e}$.
\item In the radial second derivatives of $rv$ with
coefficients from $g^{-1}-m^{-1}$, the terms with all
$j-1$ derivatives on the unknown give the stated principal
part. Every remaining Hessian has at most $j-2$ outgoing
derivatives, with $2+c_{j-2}\le c_j$ for $j\ge2$.
Its coefficient, including differentiated coefficients
and the brackets $[D,\partial_z]=-\partial_z$, costs
$O(Ez^{-p})$. This gives the preceding product bound.
First derivatives of $rv$ with coefficients $O(z^{-1})$
and values with coefficients $O(z^{-2})$ also fit.
\item The angular terms acting on $rv$ have coefficients
$O(z^{-2})$ for two angular derivatives and
$O(Ez^{-1-p})$ for one angular and one radial derivative.
The bounds persist under $D$ up to the orders used here.
At $j=1$ two fields are available since $c_1=2$.
For $j\ge2$ estimate one $D$ by a Cartesian derivative
times $Cz$, leaving $j-2$ outgoing derivatives. This
costs at most $z/B_{\rm e}$ and uses
$3+c_{j-2}=c_j$. Hence the two terms cost at most
\begin{equation}
 C\frac{M}{z}\frac{z}{B_{\rm e}},\qquad
 CE z^{-p}\frac{M}{B_{\rm e}}\frac{z}{B_{\rm e}} .
\end{equation}
Both fit the claim. This is the saving of one derivative
for each pair of outgoing differentiations.
\end{itemize}

\emph{Integration to the observation point.}
Set $d=a^{qz}-\sqrt{(a^{qz})^2-a^{qq}a^{zz}}$,
$\lambda=a^{zz}/d$, $\sigma=a^{qq}/d$. Then $d$ is
close to $-4$, and $\lambda,\sigma=O(Ez^{-p})$ with
first derivatives $O(Ez^{-p}/B_{\rm e})$. Factoring the
radial principal part gives
\begin{equation}\label{eq:incoming-ray-exterior}
 \left|(\partial_q+\lambda\partial_z)
              (\partial_z+\sigma\partial_q)V\right|
 \lesssim M/B_{\rm e}.
\end{equation}
Indeed $d(1+\lambda\sigma)=2a^{qz}$ and the derivative
of $\sigma$ times $V_q$ costs at most
$CEz^{1-p}M/B_{\rm e}^2$. The same bound on $\sigma$
gives $|\sigma V_q|\lesssim M$.

Integrate at fixed angle along $dz/dq=\lambda$. Since
$dt/dq=(1+\lambda)/2$ and $dr/dq=(\lambda-1)/2$,
backwards integration decreases $s=t-1$ and increases $r$.
The advanced boundary $R'_0+s+H I_p(s)$ is increasing in
$s$, so the segment stays in the comparison region. Also
$d\tau/dq>0$ by the closeness of $d\tau$ to $dt$ and the
bounded coordinate tangent. Thus the segment uses only
leaves available at the observation. Its $q$ length is
comparable to $s$, and $|\lambda|\ll1$ gives $z'\simeq z$
along the segment.

Put $q_0$ for the initial label and $n=q_J+a>0$.
The initial trace of $(\partial_z+\sigma\partial_q)V$
is zero: its differential order on $u$ is at most
$a+|I|+j\le k-2$, within the initial agreement on this
open patch. The source integral has the exact weight
\begin{equation}
 \int_{q_0}^{q}(2-q')^{-1-n}\,dq'
 =\frac{B_{\rm e}^{-n}}{n}
       \left[1-\left(1+\frac{q-q_0}{B_{\rm e}}\right)^{-n}\right]
 \le B_{\rm e}^{-n}\min\{1/n,(q-q_0)/B_{\rm e}\}.
\end{equation}
In particular the transported combination is
$O(M\min\{1/n,s/B_{\rm e}\})$ with a fixed comparison
constant. Adding the algebraic term $|\sigma V_q|\lesssim M$
gives $|\partial_z V|\lesssim M$ on the entire segment.
Dividing $D^j(rv)$ by $r$
and using the preceding levels proves
\eqref{eq:exterior-longitudinal}.

Finally, the radial boost centered at $t=1$ is
$(z-1)\partial_z-(q-1)\partial_q$, and the angular part
of each boost is a combination of rotations with coefficients
of size $O((t-1)/r)$. These coefficients and the normalized
radial coefficients have bounded derivatives under
$z\partial_z$, rotations and $B_{\rm e}\partial$.
Move the $d$ exterior translations through $Z^I$ first,
using the constant brackets. In the expansion of the
remaining fields move $z\partial_z$ to the left. Its
brackets with translations are translations with bounded
coefficients, by $\partial_z=(\partial_t+\partial_r)/2$
and $z/r=O(1)$. Differentiating a coefficient by a
translation costs at most $C/B_{\rm e}$. With $a$ weighted translations,
$j$ outgoing derivatives and $b$ rotations we have
$a+j+b\le |I|$ and $j\le i$, before counting the $d$
exterior translations. Each translation introduced by
a boost carries at most $CB_{\rm e}$. Thus
$a+c_j+b\le |I|+\lceil i/2\rceil$, which proves
\eqref{eq:exterior-recovered-boost}.
\end{proof}

\paragraph{The continuation estimate.}
We use the same weighted energy on the inner annuli for
continuation and for the estimates along causal geodesics.
The gain in the comparison with the free solution will
also give the inward margin for slowly decaying data.

\begin{lemma}[Bootstrap continuation and causal completeness at the working exponent]
\label{cor:small-p-vacuum-implication}
Fix $0<p<1/2$. Use the construction of
Proposition~\ref{prop:realization-vacuum-reference}
at order $n=N+12$ for an energy order $N\ge5$.
For $p\le\pG\le1$ prescribe the lapse
$\alpha_b=(1-2b\langle r\rangle^{-\pG})^{1/2}$
with $0\le b\le C_b\epsilon$ for fixed $C_b$.
Assume vacuum constraint data satisfying
$\mathcal I_{D,\pG}(\gamma,k)\le\epsilon$ for a sufficiently
large finite data index $D$, as specified in the proof.
For sufficiently small $\epsilon$ these data admit a future
causally geodesically complete development in this wave
normalization. For $e$ the free wave with
the same initial data, $A=t+r$ and $\eta_0=p(\kappa-p)>0$,
the estimates are
\begin{equation}
 |g-m|\le C\epsilon A^{-p},\qquad
 |g-e|\le C\epsilon A^{-p-\eta_0},
 \qquad \kappa=p+(1+p/2)\rho .
\end{equation}
Here $\rho$ is chosen as in the proof.
The constants can depend on the exponents and the fixed
regularity orders. For the zero data with $b=0$ the
development is flat.
\end{lemma}

\paragraph{Boosts and ordinary regularity.}
The current uses words of length at most $N$ in
translations, rotations and boosts. At $N=5$ this permits
five boosts for every $\pG,\pA$. No scaling field enters
the energy. Lemma~\ref{lem:comparison-no-boost} removes
boosts from the exterior comparison. The higher order
$N_{\rm ref}(N+12,p)$ concerns the construction of
the reference from the ordinary derivatives of the data.

The density integral preserves the number of boosts.
In the ball the restricted estimate covers every fifth
order word containing a translation. The rotation in
$\Omega B_1^4$ presents a different difficulty, even
for a constant metric. We give a test of the slice
estimate. Fix $T$ large, set $\delta=\epsilon T^{-p}$
and freeze the operator
\begin{equation}
 P=\Box_m+2\delta\partial_1\partial_2,\qquad
 \Omega=x_1\partial_2-x_2\partial_1 .
\end{equation}
On the flat slice $t=T$ prescribe for $P\phi=0$ the data
$(a(x/T)e^{ir},0)$, with $a$ nonzero and smoothly supported
in a small ball about $(1/4,0,0)$ in the $y=x/T$ variables.
Use $D=T\partial$ and $L^2(dy)$ as in the ball estimate.
For words of length at most five containing at most four
boosts we have
\begin{equation}
 \sum_I\|D Z^I\phi\|_2\lesssim T^5,\qquad
 \|T^2[P,\Omega B_1^4]\phi\|_2\gtrsim\delta T^6 .
\end{equation}
Indeed each time derivative on the slice is either zero
or obtained by a power of $\Delta+2\delta\partial_{12}$.
Thus all ordinary derivatives have the same radial phase
and uniformly smooth amplitudes in $y$. Move the rotations
to the left by the constant brackets. Each boost costs
at most $T$ and the rotations differentiate only amplitudes.

On the other hand $[P,\Omega]=2\delta(\partial_{22}-\partial_{11})$.
Writing $B_1=t\partial_1+x_1\partial_t$, the leading
amplitude of $T^{-4}B_1^4\phi$ on this slice is
\begin{equation}
 a(y)\big(\omega_1^4+6y_1^2\omega_1^2 c+y_1^4 c^2\big),
 \qquad c=1+2\delta\omega_1\omega_2 .
\end{equation}
Derivatives on coefficients give $O(T^{-1})$ errors.
The displayed factor times $\omega_1^2-\omega_2^2$
is separated from zero relative to $|a|$ on the support.
The other contribution $\Omega[P,B_1^4]\phi$ is
$O(\delta T^3)$ since $[P,B_1]=2\delta\partial_2\partial_t$.
This proves the lower bound. The test rules out a uniform
estimate of this commutator by the restricted slice norm
alone. For this frozen example there is a rotation which removes
the leading term exactly. Let $A$ be the constant spatial
inverse metric, and let the skew matrix $J$ generate $\Omega$,
so $\Omega=(Jx)\cdot\nabla$. Set $Y=(AJx)\cdot\nabla$.
The spatial principal coefficient of $[P,Y]$ is
$(AJ)A+A(AJ)^t=0$. All first order coefficients vanish.
Thus $[P,Y B_1^4]=Y[P,B_1^4]$. Since $Y-\Omega$ has
coefficients of size $O(\delta T)$ on the test data, applying
it to the oscillatory source of size $O(\delta T^3)$ costs
at most $O(\delta^2 T^4)$ in addition to the original
$O(\delta T^3)$ term. Using the adapted boost
$t(Ae_1)\cdot\nabla+x_1\partial_t$ also removes this
last commutator for constant $A$, by direct differentiation.

For a spatial block $A(t,x)$ in $P=-\partial_t^2+
A^{ij}\partial_{ij}$ the same choice has an explicit cost.
With $b=AJx$, its spatial second derivative coefficient is
\begin{equation}
 A^{ki}(\partial_k A^{j\ell})(Jx)_\ell+
 A^{kj}(\partial_k A^{i\ell})(Jx)_\ell-b^k\partial_k A^{ij}.
\end{equation}
It also gives $-2(\partial_t b^i)\partial_{ti}$ and
$(P b^i)\partial_i$. In particular the variable spatial
coefficient is $O(r|\partial A|)$, which can still be
of order $\epsilon T^{-p}$ in the ball. The radial contraction can attain this order. Take
$A=\mathrm{Id}+f(r)S$ with $S$ constant symmetric and
$|f|\ll1$. Write $s=\omega\cdot S\omega$ and
$d=\omega\cdot SJ\omega$. Contracting the displayed spatial
coefficient twice with $\omega$ gives exactly
\begin{equation}
 2r f'(1+fs)d-r f'f ds=r f'(2+fs)d .
\end{equation}
Indeed $A\omega\cdot\omega=1+fs$ and $b\cdot\omega=rfd$.
For $f=\epsilon r^{-p}$ on $r\simeq T$ this coefficient
has size comparable to $p\epsilon T^{-p}$ wherever
$|d|$ is bounded below. Testing on $e^{ikr}$ at such a
point isolates it as the coefficient of $-k^2e^{ikr}$.
Thus the adapted rotation still produces a radial Hessian
at first order in the variable anisotropy, even for a
coefficient independent of time. This test is for the
scalar principal operator. A spacetime estimate for the
vacuum equations may use additional relations on its coefficients.

For the same model add a radial field $c(r,\omega)\partial_r$
to $Y$. Its contribution to the radial principal coefficient
is exactly $2(A\omega)\cdot\nabla c-f'sc$. Indeed the
derivatives of the unit vector in $c\omega$ are perpendicular
to $\omega$, and the derivative of $A$ along $c\omega$ is
$cf'S$. Thus the full coefficient vanishes if
\begin{equation}
 2(1+fs)\partial_r c+
 \frac{2f}{r}(S\omega-s\omega)\cdot\nabla_{\mathbb S^2}c
 -f'sc=-rf'(2+fs)d .
\end{equation}
On each annulus $R\le r\le2R$ this is a transport equation
with smooth angular coefficients and $1+fs$ bounded below.
With zero inner value, integration along its characteristics
gives $|c|\lesssim_p\epsilon R^{1-p}$ for $f=\epsilon r^{-p}$:
the forcing is $O_p(\epsilon R^{-p})$ and the integral
of the zeroth order coefficient is $O_p(\epsilon R^{-p})$.
A single solution starting at $r=1$ has
$|c|\lesssim_p\epsilon r^{1-p}$ for $0<p<1$ and
$|c|\lesssim\epsilon\log(2r)$ at $p=1$, since
$\int_1^\infty|f'|\,dr$ is finite. This removes the
radial second derivative exactly in the stationary spatial
model. For $f=f(t,r)$ the mixed radial coefficient of the
full corrected rotation is $-2\partial_t u_r$, where
$u_r=c+rfd$ denotes its radial component here. Indeed the
radial component of $(\partial_t A)Jx$ is $r f_t d$.
Put $V=S\omega-s\omega$. Substitution of $c=u_r-rfd$
in the transport equation gives the exact identity
\begin{equation}
 2(1+fs)\partial_r u_r+
 (2f/r)V\cdot\nabla_{\mathbb S^2}u_r-f_r s u_r
 =2(1+fs)fd+2f^2 V\cdot\nabla_{\mathbb S^2}d .
\end{equation}
In particular the forcing contains no radial derivative of
$f$. For a fixed inner radius $R$ one may impose $u_r(R)=0$
by choosing $c(R)=-Rf(t,R)d$. Linearization at $f=0$ on
this annulus gives $u_r^{(1)}=d\int_R^r f(t,\rho)\,d\rho$,
where $f$ in the last expression denotes the first variation.
Consequently a time dependent profile with
$f_t$ of one sign and size $\epsilon R^{-1-p}$ on $[R,2R]$
produces a mixed radial coefficient of order
$\epsilon R^{-p}$ at $2R$ to first order wherever $|d|$
is bounded below. Thus cancellation of the pure spatial
radial coefficient still leaves a mixed coefficient at
the original decay order for such profiles. The calculation
concerns the scalar model with time independent temporal
principal coefficient and zero mixed time-space coefficients.

On the initial slice write $H=A-\mathrm{Id}$, $\omega=x/r$,
and let $v$ be the commuted datum on which the rotation acts.
The radial part of $Y-\Omega$ is exactly
$r(\omega\cdot HJ\omega)\partial_r$. The tangential part is
a combination of the ordinary rotations with coefficients
$O(|H|)$, since $r\nabla_{\rm tan}$ is generated by rotations.
On an annulus $R<r<2R$, $R\ge1$, suppose
$|H|+R|\nabla H|\le\epsilon R^{-\pG}$. For any spatial
derivative the product rule gives
\begin{equation}
 \|\nabla(Y-\Omega)v\|_2
 \lesssim \epsilon R^{-\pG}
     \left(\|\nabla v\|_2+\sum_\Omega\|\nabla\Omega v\|_2\right)
   + \|r(\omega\cdot HJ\omega)\nabla\partial_r v\|_2 .
\end{equation}
All norms are on the same annulus. Derivatives of $\omega$
cost $R^{-1}$ and $|\Omega v|\lesssim R|\nabla v|$.
Thus the extra initial weight on the radial derivative
is at most $\epsilon R^{1-\pG}$. This power is attained
at the coefficient level: for $H=\epsilon r^{-\pG}S$ with
$S$ constant symmetric, $\omega\cdot SJ\omega$ can be
nonzero on an open angular set. For radial $v$ supported
there in radius, the tangential derivatives vanish and
the adapted rotation still differentiates its radial profile.
For a leading coefficient satisfying $H\omega\parallel\omega$
the radial term vanishes identically. For the spatial inverse block $A=(g^{ij})$ of the
physical metric, zero initial shift and
$\partial_t g_{ij}=-2\alpha_b k_{ij}$ give
\begin{equation}
  \partial_t A^{ij}=2\alpha_b\gamma^{ia}k_{ab}\gamma^{bj}
\end{equation}
on the initial slice. Indeed, the terms with a temporal
index in the derivative of the inverse vanish there.
Hence $R|\partial_t A|\lesssim\epsilon R^{-\pG}$.
For $v_1=\partial_t v$ the exact product rule is
\begin{equation}
 \partial_t((Y-\Omega)v)=(HJx)\cdot\nabla v_1
                 +((\partial_t A)Jx)\cdot\nabla v .
\end{equation}
The latter term costs at most
$C\epsilon R^{-\pG}\|\nabla v\|_2$ on the annulus. The
first costs at most $C\epsilon R^{-\pG}\sum_\Omega
\|\Omega v_1\|_2+\|r(\omega\cdot HJ\omega)\partial_r v_1\|_2$.
Thus the same radial coefficient multiplies the radial
derivative of the velocity datum. If $| \nabla^2 v|+
|\nabla v_1|\lesssim M R^{-s-2}$ and
$|\nabla v|+|v_1|\lesssim M R^{-s-1}$, the spatial and
temporal corrections together are bounded pointwise by
$C\epsilon M R^{-s-1-\pG}$. For a seed remainder these
bounds must be applied at its own differentiated decay rate.

\paragraph{The width of the transition region.}
The continuation lemma allows any $0<p<1/2$ with
$p\le\pG$. For the main theorem we fix the width
$T^{1-p}$ by taking
\begin{equation}
 p=\begin{cases}
 \pG,&0<\pG<1/2,\\
 \tfrac12\big(\tfrac12+\tfrac{\pG}{1+\pG}\big),&1/2\le\pG<1,\\
 9/20,&\pG=1.
 \end{cases}
\end{equation}
The annular energy uses $p<\kappa<1/2$. For $\pG<1$
the final comparison also needs
$\pG<\pG+(1-\pG)p<2p$. The second inequality amounts
to $p>\pG/(1+\pG)$, which explains the intermediate
choice. For $\pG=1$ we use $p=9/20$ for continuation
and keep this width when comparing with the free wave
at $p'=4/5$ in Section~\ref{sec:recovery-data-decay}.
Once the width is fixed, increasing $\pA$ beyond the
precision already attained may require more exterior
corrections and ordinary derivatives.

\paragraph{Compatible parameters for the general construction.}
For each fixed $0<p<1/2$ one possible choice is
\begin{equation}
 \rho=\min\left\{\frac{p^2}{64},
                      \frac{1/2-p}{8(1+p)}\right\},
 \qquad \rho'=4\rho,\qquad
 \kappa=p+(1+p/2)\rho .
\end{equation}
Then $0<\rho\le\rho_*$,
$3\rho<\rho'<p^2/2<p/2$, $\kappa<\min(2p,1/2)$
and $\beta\kappa>\rho$. With $b_{\rm w}$ the negative
weight from the reference proposition, put
\begin{equation}
 l=\beta(\kappa-p)=\rho\big(1-p(1+p)/2\big),\qquad
 \lambda_{\rm c}=\frac{l}{2(1/2+b_{\rm w})}.
\end{equation}
The negative weight has the explicit range
\begin{equation}
 b_{\rm w}=\frac{4-7p}{8(1-p)},\qquad
                   \tfrac18<b_{\rm w}<\tfrac12 .
\end{equation}
Moreover
\begin{equation}
 \kappa-\rho=p+(p/2)\rho>p,\qquad
 \beta\kappa-\rho
         =p\big(\beta-(1+p)\rho/2\big)>0,\qquad
 \tfrac58\rho<l<\rho .
\end{equation}
For $0<p\le1/4$ this choice gives $\rho=p^2/64$ and
$\rho-l=p^3(1+p)/128$. In particular the growth of the
source is strictly below the bootstrap power even in this
range. In Lemma~\ref{lem:dyadic-signed-current} the geometric
sum then costs $O(p^{-2})$ in the squared flux, before
accounting for the constants in the single interval estimate.
The normal coefficient uses $5p/8-\rho>p/2$
and $1-\rho-11p/8>0$. The derivative comparison
after continuation uses $p-2\rho'\ge p-p^2/8>\beta p$.
All these margins are taken at fixed $p$ before
choosing the data threshold.

\begin{proof}
\emph{The choice of orders and the launch.}
Take the parameters just specified, $N\ge5$,
$j_0=\lfloor N/2\rfloor$ and $n=N+12$.
We give the count of derivatives for the current.
For $N\ge7$ we used $j_0+4\le N$ in transport and
$N-j_0+3\le N$ in the normal row. The estimates on
spherical bands cover $N=5,6$. Here are the details
at $N=5$ with $j_0=2$.
\begin{itemize}
\item Two rotations give values through order three.
Lemma~\ref{lem:spherical-band} gives the fourth value
with the factor $\sqrt{\log(2+T)}$ in
\eqref{eq:angular-last-value}. For our constructed reference,
the third-order wave condition gives the bound
$T^{-p}+T^{-p/2}/W$ in \eqref{eq:constructed-last-normal-row}
before the third-order gradient estimate.
For a general reference the corresponding estimate is
\eqref{eq:last-normal-row}.
The second band estimate gives the gradient after three fields
with growth $T^{\rho'}$ for $2\rho<\rho'<p/2$. On positive bands the
fifth field may be taken to be a rotation. For the
fourth value we use $\bar\partial\Omega Z^4u$, and for the
third gradient we use $\bar\partial\Omega^2 Z^3u$ and
one rotation on $P_4$ componentwise. On negative bands the
two additional derivatives of a third gradient are
translations or rotations. Hence four boosts suffice in
the slice norms for the pointwise transport argument in the gap.
\item Transport through order two controls the lower
gradient in every product of two gradients and the
pointwise pure Hessian through order one. For a Hessian
with two to four fields use the inversion in the energy
and the pointwise normal row through order three.
\item On the inner annuli use two fields on the
pointwise gradient and one on the pointwise Hessian.
In the ball the $L^6$ estimates use three fields on
the gradient and two on the Hessian. The $L^2$
inversions require one further field on a word of
length at most four.
\end{itemize}
Thus five commutations suffice in this argument.
With four fields the polarized square can still have
two on each factor. Transport through order two as
used here would then ask for the gradient with three
fields. Its spherical estimate uses a total of five.
This gives a restriction on the proof, with no claim
of minimality.

Here $N=5$ is the energy order, $n=17$ the reference order
and $D$ the data index in the main theorem.
\begin{itemize}
\item The prescribed coefficients are used through
$N+4=9$ scaled orders. In particular the pure
Hessian slot is formed before commutation, and the
moment is differentiated only tangentially in
$(z,\omega)$. The differentiated fitted bounds of
Proposition~\ref{prop:realization-vacuum-reference}
are stated at these orders for $n\ge N+12$.
\item The commuted normal row and the incoming flux
use the comparison with $h_J$ through $N+1=6$
orders. Take exterior order $N+3+\lceil(N+1)/2\rceil=11$ in the
exterior energy with translations and rotations. Two
orders give pointwise evaluation and the remaining nine
cover six successive outgoing derivatives in
\eqref{eq:exterior-longitudinal}. The coefficient bounds
through order thirteen are available from the exterior construction.
\item In the general construction the largest input
order for the fit and the moment is bounded by
$N_{\rm ref}(17,p)$. Indeed a contribution is evaluated only for
$\ell\ge h_i$, hence
$j_\ell+r_i+24\le17+2k+52+\max\{27,22(L-1)\}$.
Here $k$ counts the mixed primitives. In particular,
for the nine differentiated orders required by the energy,
Lemma~\ref{lem:mixed-primitives-count} asks for $15+2k$
orders of the fitted input. After $\ell$ corrections the
remaining order is $15+2(k-\ell)$. Forming the next source
through $13+2(k-\ell)$ orders uses at most two of these
derivatives, including the angular Hessian. Integration gives
the next profile through the same order, equal to
$15+2(k-\ell-1)$. At $\ell=k$ there are fifteen metric
orders, enough for the final Cartesian Hessian through nine
commutations. This count assumes the differentiated weighted
bounds on the fitted input at the stated orders.
The terminal evaluation needs $17+2k+28$ orders of the
adjustment and $17+2k+52$ orders of the data. The exterior output
order must dominate both the needs of that fit
and the trace orders just listed. Add the separate
reserves of the exterior and far linear solves
after taking this maximum.
\end{itemize}
For general energy order $N\ge5$, first set the exterior
energy order $k=N+3+\lceil(N+1)/2\rceil$ and choose the
exterior output order
\[
 m\ge\max\{N_{\rm ref}(N+12,p),\,k-8\}.
\]
Then $s_J=m+8\ge k$. Taking the data reserve of
Lemma~\ref{prop:advanced-einstein-approximation} at this $m$,
we see that \eqref{eq:exterior-recovered-boost} gives
$q_{\rm e}=q_J$ and $A_{\rm e}=A_J$ for the incoming trace,
the directed flux and the signed exterior integral.
At $N=5$ we have $s_J=m+8$ with $m=N_{\rm ref}(17,p)\ge98$.

\paragraph{Using the excess exterior decay at order five.}
For the same $h_J$, an order $8\le k\le11$ is admissible
for continuation provided $A_J\ge 2+2(11-k)p$.
In a word of length at most six, expand enough boosts in physical translations
to leave at most $2(k-8)$ boosts. Each expansion costs at most
$Cz/B_{\rm e}$. Indeed the boost coefficients are linear in
$(t-1,x)$, and each derivative falling on them reduces
both their degree and the number of translations by one.
Equivalently, move the boosts to be expanded to the left
using the Lorentz brackets, which lower the word length.
There are at most $2(11-k)$ expansions. In every remaining
term the order in \eqref{eq:exterior-recovered-boost}
is at most $6+(k-8)=k-2$. Since
$z/B_{\rm e}\lesssim B_{\rm e}^{p/\beta}$, we may use
\begin{equation}\label{eq:exterior-orders-surplus}
 q_{\rm e}=q_J-2(11-k)p/\beta,\qquad
 A_{\rm e}=A_J-2(11-k)p,\qquad A_{\rm e}\ge2 .
\end{equation}
In particular, expanding all boosts at $k=8$ requires
$A_J\ge2+6p$. If the available precision only guarantees
$A_J\ge2$, we retain $k=11$. This choice concerns the
exterior comparison during continuation alone.

Take the theorem's $N_0(\pG,\pA)$ to dominate these numbers
with the exterior precision chosen for $\pA$. Every
$D\ge N_0(\pG,\pA)$ then suffices by monotonicity of
$\mathcal I_{D,\pG}$ in $D$.
Thus increasing the stated data index does not require
increasing the energy order and reconstructing the
reference at an even higher order.
All the higher products place one factor in the
current or in its good derivative integral. Thus
the reference is needed through $N+4$ scaled
coefficient orders and $N+2$ matching orders.

By \eqref{eq:geometric-data-norm} we have
$\mathcal I_{D,p}\le\mathcal I_{D,\pG}\le\epsilon$.
Apply Proposition~\ref{prop:realization-vacuum-reference}
with the original lapse and the finite $h_J$.
The common collars give matching through $N+2$ orders.
Lemma~\ref{lem:calibration-to-current} supplies the
$N+4$ orders of $\Lambda_{\rm w}[\gseed]$ and the
bound $CE T^l$ for the gap source and the annular
sum, with $b=b_{\rm w}$ and $\gamma=1/2-\kappa$.
The exterior and trace estimates of
Appendix~\ref{app:finite-exterior} apply to the evolution.
All prescribed quantities have been fixed independently
of its lifespan.

The outward speed allowance in the exterior construction
uses only the small envelope $E=\epsilon+b$. The choice of
$K_{\pG}$ for the inward null margin will enter the proof of
Theorem~\ref{target:nonlinear} when $\pG<1$. Fix the two
faces, the finite cutoffs and the optical extension
before reducing the data ball. The graph estimates
give a single spacelike foliation for the energy
argument. In fact on the gap
$d\tau=dt+O(E)$ with $E=\epsilon_b$, by
$dw=N/R_w$, and on the two extension collars a derivative
of the cutoff multiplies $Q_s-q=O(E z^\beta)$.
Thus the same bound holds there. The spatial change
of variables has uniformly bounded Jacobian and inverse
Jacobian. Outside these regions use $\tau=t$ and the
original spatial coordinates. In the inner ball replace the time levels by
the interpolated graphs. The local launch and bootstrap fluxes
below are taken on these complete leaves. Every slice in a bounded
range of $\tau$ meets the nonexterior region in a bounded
physical cylinder.

The late time function also extends to the initial
slice. Denote it temporarily by $\tau_{\rm late}$,
and take $t_*$ beyond the start of the reference and
chart. In the gap and the two extension collars
$|\tau_{\rm late}-t|\lesssim E t^\beta$ and
$|d\tau_{\rm late}-dt|\lesssim E$; in the inner
interpolation the corresponding bounds are $Cd^2t$
and $Cd$. Elsewhere the functions agree.
Let $\zeta_*(t)$ be zero near $t_*$ and one from
$2t_*$ onward, with $|\zeta_*^{(j)}|\le C_j t_*^{-j}$
for $j=1,2$. Use
\begin{equation}
 \tau=t+\zeta_*(t)(\tau_{\rm late}-t)
\end{equation}
once the late function is defined, and $\tau=t$
before that time. The derivative of the cutoff times
the difference of the functions is $O(E+d^2)$
on its support. Thus $d\tau=dt+O(E+d)$ in Cartesian components.
On the advanced end write $\delta\tau=\tau-t$. Where the
time change is active, $B_{\rm \delta\tau}\simeq z^\beta$ since
the advanced boundary keeps $-q$ above a fixed positive
multiple of $z^\beta$ and the outer cutoff bounds it
from above. Hence $W\simeq B_{\rm \delta\tau}$ by the small
graph displacement. The differentiated inverse graph
and the two cutoffs give
\begin{equation}
 |\partial_{s,r}^j\nabla_\omega^k \delta\tau|
 \lesssim E B_{\rm \delta\tau}^{1-j},\qquad j+k\le2 .
\end{equation}
Indeed each derivative of the launch cutoff costs at
most $C/t_*\lesssim B_{\rm \delta\tau}^{-1}$ on its support.
For the level $S_\lambda+\delta\tau(S_\lambda,r,\omega)=\lambda$
one has $S_{\lambda,i}=-(\delta\tau)_i/(1+(\delta\tau)_s)$ for a spatial
index $i$, and
\begin{equation}
 (1+(\delta\tau)_s)S_{\lambda,ij}
 =-(\delta\tau)_{ij}-(\delta\tau)_{si}S_{\lambda,j}-(\delta\tau)_{sj}S_{\lambda,i}
                         -(\delta\tau)_{ss}S_{\lambda,i}S_{\lambda,j}.
\end{equation}
Thus two angular derivatives cost $O(E B_{\rm \delta\tau})$,
a mixed derivative costs $O(E)$, and two radial
derivatives cost $O(E/B_{\rm \delta\tau})$. These are precisely
the graph bounds used on the exterior observation cone.
The time function equals $t$ at spatial infinity for
each bounded time interval, and $\tau/t$ is bounded
above and below by uniform positive constants.
Lemma~\ref{lem:complete-spacelike-graphs} gives the
complete spacelike levels on the small metric branch.
Choose $S$ so late that every level
used in the energy estimate lies in the region where
$\tau=\tau_{\rm late}$. The finite-time local evolution
supplies the launch bound across the interpolation.

The constants are chosen in the following order.
Fix the coefficient threshold $\epsilon_1$ using the growth
exponent $l$. The ordinary energy on the unit class gives
the low screen coefficient $C S^{-\xi}+C_S E$. Impose
the smallness of its first term when fixing $S$.
Choose $S$ large enough for the fixed power remainders,
the graph and metric thresholds and the absorptions
in the signed current estimate. The finite-time local
constants on the launch cylinder may depend on $S$.
Reduce $E$ last so that $C_S E$ meets both the entrance
bound and the smallness condition for the quadratic term.

\subsection{Launch, continuation and completeness}
\paragraph{Launch with a prescribed approximate exterior.}
Use the extension of Lemma~\ref{lem:reference-complete-leaves}
on the launch interval.

We construct the development on a fixed time interval and then estimate it on the launch leaves.
\begin{itemize}
\item Take a physical interval $[1,T_{\rm L}]$ containing
all leaves with $S\le\tau\le2S$. Choose a radius $R_{\rm L}$
larger than $4(T_{\rm L}-1)$. About each center extend
the Cartesian reduced data by a cutoff equal to one on
the ball of radius $R_{\rm L}$ and zero outside radius
$2R_{\rm L}$, applied to the perturbation of the flat
jet. The ordinary local Sobolev norms of the extended
data are uniformly $O_S(E)$, by the weighted data
bounds and the fixed cutoff derivatives. For sufficiently
small $E$ the local reduced theorem, iterated on this
fixed time interval, gives solutions with speed bound
two. If an observation lies in the half-radius ball
about a center, its past down to $t=1$ stays in that
center's unmodified ball. If two half-radius balls
contain the observation, its past stays in both
unmodified domains, and uniqueness gives agreement.
The half-radius balls cover every time slice, so the
local solutions glue over the whole interval. This gives
one Cauchy development on the entire launch
slab and the wave condition propagates from its
prescribed data. In particular no additional
data are given at the incoming face.

\item The perturbation on the compact part of a launch
leaf and its derivatives have size $O_S(E)$.
At large radius the a priori comparison with
$h_J$ gives the faster derivative bound, uniformly
on the bounded launch interval. One can also
obtain this tail estimate directly by rescaling
the observation annuli and using their common
initial first jet in the difference equation.
On the far end of this fixed slab $B_{\rm e}\simeq r$
and recovering each boost from translations costs at
most a bounded factor $r/B_{\rm e}$. For a first derivative of a
commuted difference the resulting squared weighted
radial integral is bounded by
\begin{equation}
  C_SE^{2m_J}\int_{R_{\rm L}'}^\infty
                    r^{2b-2p-2q_J}\,dr
\end{equation}
for a sufficiently large bounded launch radius
$R_{\rm L}'$. The factor $r^2$ in the volume cancels
the two derivative powers. This integral converges
when $p+q_J>b+1/2$, which follows from the chosen
exterior precision. The exterior bulk weight is
smaller than the slice weight and the launch interval
has finite length. Therefore the full squared launch
fluxes and the launch spacetime integral are $O_S(E^2)$. The normal-trace and face-flux bounds
from Appendix~\ref{app:finite-exterior}
apply to this same solution at later times.

\end{itemize}
\emph{Regularity of the local development.}
We take $s_*=N+8$ and use the local Cauchy theorem
in uniformly local $H^{s_*+1}\times H^{s_*}$ for the
Cartesian components of the metric perturbation.
This gives continuous derivatives through $s_*-1$ on
compact sets, by Sobolev embedding and the reduced
equations for the time derivatives. This suffices for the current at order $N$ since the
reference has $N+2$ continuous derivatives.

For $k\le N+3+\lceil(N+1)/2\rceil$ the exterior energy
may use higher Cartesian regularity on closed subintervals of existence.
Here is the persistence argument. Propagate successively
$H^{s+1}_{\rm loc}\times H^s_{\rm loc}$ through $s=k+3$
in physical coordinates. At each step $s>s_*$, products
in the commuted equations have total order at most $s+2$,
with at most one factor above $s-2$ and none above $s+1$.
Local control at the preceding order bounds all but that
factor in supremum norm. The local energy inequality on
shrinking physical balls is therefore linear in the higher
energy. On a bounded leaf interval the distant annuli already
have this regularity by the rescaled Cauchy construction.
A first failure would occur on a compact set. At a first
point take a short backward cone of constant speed strictly
larger than the local wave speed, chosen so that $\tau$
decreases strictly on its backward generators. Its base
lies on an earlier constant $t$ slice in the regular region.
The preceding lower norms are locally bounded across the
point. The energy inequality and local continuation on
this cone propagate the higher regularity to the point.
For a neighborhood one may slightly enlarge the base and
use the same lower bounds and uniqueness. This excludes a
first failure. No high derivative of the leaf is used.
The constants in this local argument may depend on the
subinterval. Only the weighted comparison is required
uniformly up to its last leaf. We retain $s_*=N+8$ for
extension across a complete leaf.

All weights and volumes on the remaining launch region
are bounded in terms of $S$. The reference estimates
therefore give
\begin{equation}
 F(2S)+\sup_{S\le\tau\le2S}F(\tau)+D([S,2S])
                          \le C_S\epsilon .
\end{equation}
They also give the small branch on the ball and the
weighted entrance data at $\tau=2S$ for the arrays of
$\partial_w(r(g-m))$. Indeed the maximum label on the launch section
is $O(S^\beta)$, the low fields have bounded coefficients
on that compact region, and the reference and the local
vacuum solution each have the size factor $\epsilon$
with constants depending on the fixed $S$.
On a finite bootstrap interval impose a single flux bound
on the complete leaves,
\begin{equation}
 F_{\rm all}(\tau)=\big(F(\tau)^2+F_{\rm e}(\tau)^2\big)^{1/2}
          \le K\epsilon\tau^\rho,\qquad K\epsilon\le1 .
\end{equation}
Here $F_{\rm e}$ uses the same extended fields, weight and
multiplier as in the signed identity. Positivity on the
spacelike graphs gives $F\le F_{\rm all}$. For continuity
fix any compact interval of leaf parameters in the development.
For $R$ sufficiently large depending on this interval, the
leaves are flat on $r\ge R$ and $B_{\rm e}\simeq r$. The
exterior comparison bounds the squared flux there uniformly by
\begin{equation}
 C E^{2m_J}\frac{R^{1+2b-2p-2q_J}}{2p+2q_J-2b-1}.
\end{equation}
It tends to zero by the launch integrability condition.
The truncated flux is continuous by local regularity
and matching of the currents, hence the full flux is
continuous as a uniform limit. This argument uses the
exterior estimate only on the current existence interval.
For coercivity initially restrict to the open set where
$|g-m|$ is below a fixed small constant and $X_T$ is
on its small branch. The gap value estimate, the
annular primitive and the ball inversion, with the unit
bound alone, give $|g-m|\le C(T^{-p}+T^{\rho-\kappa})$.
Their constants use only the fixed coercivity threshold.
In the gap this follows already from the unit energy
bound, since the larger radial value term obeys
\begin{equation}
 T^{-1+\rho}B^{1-\kappa}
                 =T^{-p-(\beta\kappa-\rho)} .
\end{equation}
The other radial term is smaller because
$\kappa<1/2$ and $b_{\rm w}>0$.
Thus $\beta\kappa>\rho$ gives the gap gain before
the improved energy estimate is invoked.
In the ball the choice $\kappa=p+(1+p/2)\rho$ gives
$T^{\rho-\kappa}=T^{-p-p\rho/2}$. Hence the bound on the
unit energy class simplifies to $|g-m|\le C T^{-p}$
throughout the gap, the annuli and the ball, including the
free contribution $O(ET^{-p})$. On the remaining exterior
use $|h_J-m|\lesssim E A^{-p}$ and the comparison with $h_J$
on the same finite existence interval. Since $A\gtrsim T$
there, the same metric threshold holds on the complete leaf.
If its fixed radius is $\delta_g$, it suffices to impose
$C(2S)^{-p}<\delta_g/2$ before reducing the data size.
The ball inversion likewise improves the bound for $X_T$.
The initial
conditions on $[S,2S]$ are ensured by the final reduction
of $\epsilon$. Thus no metric smallness condition can
fail first while the energy bound holds. The preceding low transport argument
does not impose a separate bound at intermediate times.
It derives the bound for all characteristics from the
launch section or the two faces.

\emph{Uniformity of the improvement.}
We apply Proposition~\ref{prop:weighted-vacuum-prescribed-reference}
up to any time $V$ of the bootstrap interval. Its
hypotheses on the reference are independent of $V$.
Use the signed estimate with an approximate incoming
collar. The exterior comparison closes on the same
finite existence interval by its advanced-domain energy
estimate. The launch bounds are those of the preceding
local construction. Hence the complete-leaf estimate gives
\begin{equation}
 F_{\rm all}(V)^2+D_{\rm all}([2S,V])^2+
   \int_{2S}^V F_{\rm all}(\tau)^2\,\frac{d\tau}{\tau}
                  \le C_{S,l}\epsilon^2 V^{2l}.
\end{equation}
Here $E\lesssim\epsilon$ with a fixed lapse constant.
With $S$ fixed, choose $K$ larger than twice the energy
and launch constants (increasing the launch constant
if needed for the fixed lapse). Reduce the data size
to ensure $K\epsilon\le1$ and the local requirements.
For $V\ge2S$, the improved bound gives
\begin{equation}
  \frac{F_{\rm all}(V)}{K\epsilon V^\rho}
      \le \frac{\sqrt{C_{S,l}}}{K}V^{l-\rho}<\frac12
\end{equation}
for nonzero data size. Zero size gives the flat
solution. The same choice covers the launch interval.
The bound $T^{-\kappa}F_{\rm all}(T)+ET^{-p}$ improves
the small-branch threshold uniformly, and the metric
value estimate improves the coercivity threshold.
Continuity excludes a first crossing of any of these
three bounds on the interval of existence.

\emph{The exterior at the working exponent.}
On $B_{\rm e}\simeq r$ the far correction to $e$ is
$O(E^2r^{-2p})$. The successive corrections are bounded
by $CE^2r^{-p}B_{\rm e}^{-p}$ throughout the exterior,
with a factor $B_{\rm e}^{-1}$ per Cartesian derivative.
The exterior comparison consequently gives
\begin{equation}
 |g-e|\lesssim E^2r^{-p}B_{\rm e}^{-p},
 \qquad
 |\partial(g-e)|\lesssim E^2r^{-p}B_{\rm e}^{-1-p}.
\end{equation}
In particular, $r^\beta\lesssim B_{\rm e}$ turns
the derivative bound into $CE^2r^{-1}B_{\rm e}^{-p}$.
Together with the free first jets this supplies
the exterior contribution $O(ET^{-1-\beta p})$
to the supremum of the first derivatives on
physical time slabs at the working exponent.
Indeed $r\gtrsim T$ there, including the unbounded
end. The same working growth bound is used in the gap
and interior estimates.
This comparison does not yet recover the
original data exponent when it exceeds the
working exponent.

\paragraph{Continuation.}
The improved flux bound gives a strict comparison
with the free metric on complete leaves. Put
$\eta_0=\kappa-p-l=p(\kappa-p)>0$.
Since $\kappa-p=(1+p/2)\rho$ and $\rho\le p/10$,
we have $\eta_0<\beta p/2$.
The estimates in the three regions are as follows.
\begin{itemize}
\item In the gap retain the incoming value in the radial
estimate. Restoring the part removed by the incoming cutoff gives
\begin{equation}
 |g-\gseed|\lesssim
 E T^{-A_{\rm e}}+
 T^{-1}\big(F(T)+E T^{1-A_{\rm e}}B^{b_{\rm w}-1/2}\big)
      (B^{1/2-b_{\rm w}}+B^{1-\kappa})
\end{equation}
at the observation parameter $T$. The first term bounds the
removed value itself; the second occurrence of the exterior
error comes from differentiating the cutoff. Since
$A_{\rm e}\ge2$ and $b_{\rm w}<1/2$, the latter flux error
is at most $E/T$. Insert the improved flux
$F(T)\lesssim K\epsilon T^l$. The larger radial factor is
$B^{1-\kappa}$, and $l=\beta(\kappa-p)$ gives exactly
$T^{-1+l}B^{1-\kappa}=T^{-p-\beta p}$.
The removed value obeys the same bound since $p+\beta p<2$.
Thus the two exterior errors fit the comparison even on a
leaf with vanishing perturbation flux. Lemma~\ref{lem:reference-complete-leaves} gives the
remaining comparison $|\gseed-e|\lesssim E T^{-p-\beta p/2}$.
\item On the inner annuli and in the ball the value
bound is $|g-e|\lesssim K\epsilon T^{-\kappa+l}
 +CE^2T^{-2p}$. This yields the common gain $\eta_0$.
\item In the advanced exterior $r\simeq 1+t+r$ and
$B_{\rm e}\gtrsim r^\beta$. The preceding comparison
gives $|g-e|\lesssim E^2 r^{-p-\beta p}$, including
the far end of each bounded launch slice.
\end{itemize}
Outside the advanced exterior $T$ is comparable to
$1+t+r$ on the late leaves. On the bounded part of
the launch use the finite-time estimate. Therefore
throughout the development up to the bootstrap time,
\begin{equation}
 |g-e|(t,x)\le C_{p,\rho,K}\epsilon
                       (1+t+r)^{-p-\eta_0}.
\end{equation}
In particular $g^{-1}(dt,dt)=-1+O(E A^{-p})$
is bounded above by a strictly negative constant.
The causal speed estimate also follows quantitatively:
if $V=(1,v)$ is causal, then
\begin{equation}
 |v|^2-1\le |(g-m)(V,V)|
                   \le CE A^{-p}(1+|v|^2).
\end{equation}
Absorbing the last term gives $|v|\le1+C'E A^{-p}$.
These estimates apply for every ${\pG}\in[p,1]$.
On the interpolated part of the auxiliary levels the
conormal is uniformly timelike by the graph estimates.
In particular no strict inward comparison with the flat
cone is needed to continue the reduced equations on these
levels at the data endpoint.

\paragraph{Ordinary derivatives on the complete leaves.}
Suppose the maximal interval of existence in the leaf
parameter has a finite upper endpoint $\tau_*$. Write the
levels as $t=t_\tau(x)$ in the physical spatial coordinates.
On $2S\le\tau<\tau_*$ the height and its derivatives through
$s_*+2$ are uniformly bounded. Indeed the graph construction
retains at least $n=N+12$ orders of the label map, the
interpolation in the ball is smooth, and the change of
time is supported in a bounded spatial set on this
interval. Implicit differentiation uses
$\partial_t\tau$ bounded away from zero.
In particular $\partial_\tau t_\tau$ is bounded above
and below by positive constants.

We first commute the reduced equations in the original
coordinates and only then restrict the derivatives to
the leaves. Choose $L$ larger than the speed $|dx/d\tau|$
of every causal curve on this interval. For any center
$y\in\mathbb R^3$ set $B_\tau(y)=\{|x-y|<1+L(\tau_*-\tau)\}$.
With $h=g-m$ and spacetime translations $\partial$, put
\begin{equation}
 \mathcal E_s(\tau,y)=
 \sum_{|I|\le s}\int_{B_\tau(y)}
 \big(|\partial\partial^I h|^2+|\partial^I h|^2\big)
                       (t_\tau(x),x)\,dx .
\end{equation}
We claim that $\sup_{\tau,y}\mathcal E_s(\tau,y)<\infty$
for $N\le s\le s_*$.
\begin{itemize}
\item At $s=N$ the weights have a positive lower bound
on the bounded part up to the advanced face. There the
translations in the current, converted by the bounded
chart and its inverse, control the spacetime derivatives
of $u$ through $N+1$. Add the derivatives of $\gseed$
and use the value estimate for $h$. On the end the
comparison with $h_J$ through $N+1$ and the corresponding
bounds for $h_J$ give the same local control. The balls
have uniformly bounded volumes, even for centers tending
to spatial infinity.
\item Let $N<s\le s_*$ and assume the claim at $s-1$.
Sobolev embedding on balls of radius at least one gives
uniform pointwise bounds for $\partial^a h$, $1\le a\le s-2$.
Indeed two derivatives of the restriction involve at most
$s$ spacetime derivatives and two derivatives of $t_\tau$.
For $|I|\le s$, the equation for $\partial^Ih$ with principal
operator $g^{\alpha\beta}\partial_\alpha\partial_\beta$
has products of derivatives of $h$ with smooth bounded
coefficients depending on $g$. Their total order is at most
$s+2$, and each factor has order at most $s+1$, since in
a principal commutator a derivative hits the coefficient.
At most one factor can have order exceeding $s-2$, as
$2(s-1)>s+2$. Taking a factor of highest order in $L^2$
on the ball bounds the source norm by
$C_{s,\tau_*}\mathcal E_s(\tau,y)^{1/2}$.
\item Use the wave current with multiplier $\partial_t$
for each derivative. Its flux is equivalent to the
derivative part of $\mathcal E_s$, and the errors from
the multiplier, the volume and the first order terms
are bounded by $C_{\tau_*}\mathcal E_s$ on each leaf.
The outward lateral conormal
$L\,d\tau+d|x-y|$ is positive on all future causal vectors,
so the lateral flux can be dropped. Integrate the value
terms along the vertical lines using the nested balls
and the bound on $\partial_\tau t_\tau$. The result is
\begin{equation}
 \mathcal E_s(\tau,y)\le C_{\tau_*}\mathcal E_s(2S,y)
    +C_{s,\tau_*}\int_{2S}^{\tau}\mathcal E_s(\lambda,y)\,d\lambda .
\end{equation}
The launch norms are uniform in $y$. Gronwall's inequality
proves the induction.
\end{itemize}
At the highest order one can justify this calculation
directly at the local Sobolev regularity. For
$v=\partial^I h$, use the wave equation and the curl
identities for the four components of $\partial v$.
The time block of this first order system in $(\tau,x)$
is invertible by spacelikeness. After solving for the
time derivative, mollify in $x$ on a slightly larger
patch. For a Lipschitz coefficient $a$ and a spatial
mollifier $J_\delta$, integration by parts in the kernel
gives
$\|[a,J_\delta]\partial_i V\|_2
\le C\|\nabla_x a\|_\infty\|V\|_2$.
The commutator tends to zero by density. The energy
identity for the mollified gradient uses the same wave
current, with the errors in the wave and curl equations
paired with the gradient. These errors tend to zero on
each compact subinterval. Discard the lateral flux before
passing to the limit and use local $L^2$ continuity for
the end traces. This argument requires no approximation
of the constraint data.

\paragraph{Extension across a complete leaf.}
For a launch graph $f=t_\tau$ the tangential derivatives
are $\partial_i+f_i\partial_t$. The preceding bounds
through $s_*+1$ and the bounds on $f$ therefore give
uniformly local $H^{s_*+1}\times H^{s_*}$ bounds on
$(h,\partial_t h)$ restricted to the graph. Use
$\sigma=t-f(x)$ and keep the original Cartesian metric
components as unknowns. The coefficient of
$\partial_\sigma^2$ is $g^{-1}(d\sigma,d\sigma)$, bounded
away from zero, and the spatial second derivatives
produce the drift $-g^{ij}f_{ij}\partial_\sigma$.
Thus $s_*+2$ bounded derivatives of $f$ suffice for the
local theorem. Localize on balls of fixed radius with
a cutoff on a larger ball, keeping the data unchanged on
the smaller ball. A smooth extension of the graph can
be chosen with the same strict spacelike bound up to
a fixed enlargement of its slope, by cutting off
$f-f(y)$ on a wider annulus. Indeed the slope is
$O(E+d)$ uniformly, and $|f(x)-f(y)|\le
\|\nabla f\|_\infty |x-y|$. The local existence time
is bounded below independently of the center and
the launch parameter.

In the flattened coordinates $(\sigma,x)$ with
$\sigma=t-t_{\rm graph}(x)$ the conormal $d\sigma$
is uniformly timelike and the spatial coordinate
speeds of causal curves parametrized by $\sigma$ are
uniformly bounded by a constant $L$. This follows
from the uniform bounds on the coefficients and the
strict timelike bound for $d\sigma$. These inequalities
hold on a common local time step by local existence
with uniform data bounds. Use balls of radius $R$
as the unmodified initial domains, with their
concentric balls of radius $R/2$ covering the leaf.
For $0\le\sigma<\min\{\sigma_{\rm loc},R/(4L)\}$,
the past of a point with $x$ in a half-radius ball
meets the launch graph within distance $R/4$ of $x$.
If two such balls contain $x$, this past lies in both
unmodified initial domains. Local uniqueness gives
agreement there, including on balls meeting the
compact cylinder. This constructs a common slab for
the original reduced development. The uniform upper bound for the derivative of the
graph height in the leaf parameter ensures that this slab contains
a later complete leaf when the launch leaf is
sufficiently close to the finite endpoint.

The reduced equations on the graph were obtained by the
chain rule with $\partial_t=\partial_\sigma$ and
$\partial_i|_t=\partial_i|_\sigma-f_i\partial_\sigma$.
The contracted Christoffel symbols in the subsidiary
equation are evaluated in the original coordinates.
On the unmodified patch the inherited metric and first
derivatives give $C=0$, and the induced data satisfy the
constraints because the preceding slab is vacuum.
Lemma~\ref{lem:wave-condition-propagation} therefore gives
$\nabla_n C=0$ and then $C=0$ on the local domain of
dependence. The overlap argument applies unchanged across
the incoming face, which supplies no Cauchy data for $C$.
This extends the
vacuum solution past the putative finite endpoint,
a contradiction. The comparison and the free bound give
the first asserted metric estimate.

The leaves exhaust the future since $\tau$ and $t$ are
comparable. On every bounded interval of physical time
the same argument now propagates the remaining ordinary
orders of the data. Use the complete slices $t=\mathrm{const}$
and the preceding shrinking balls with time parameter $t$.
For the data index $D$ the initial energies are uniformly
bounded through $s=D+1$ by the data norm and the equation
for the higher time derivatives. Start the local solution
at this order and identify it by uniqueness with the
development at order $s_*$. Up to any finite endpoint
of the higher regularity interval, the lower norms at
$s_*$ are bounded by local continuation and a finite
covering in time. Induction and the local theorem extend
the higher norms across this endpoint. This last step
requires no derivatives of the auxiliary foliation.
\paragraph{Causal completeness.}
Use physical time $t\in[T,2T]$ in the completeness
criterion. The gap and its matching collars satisfy
$|q|\lesssim z^{1-p}$, because the auxiliary labels are
$O(z^{1-p})$ there and their shift from $q$ is
$O(E z^{1-p})$. On this region $z\simeq t$ and
$\tau\simeq t$. Hence the slice estimates apply pointwise
on the entire physical time slab with comparable dyadic
scales. Take $B(T)=T^{1-p}$ and put the region where we
use the gap derivative estimates inside $|q|\le C B(T)$.
On the enlarged strip the global metric bound gives
$\mathcal H(T)\lesssim T^{-p}$. The cutoff in
Lemma~\ref{lem:transverse-speed-near-cone} uses only
this value bound on its support.

We check the coefficient bounds on the two regions of the slab.
\begin{itemize}
\item \emph{Near the cone.} For $2\rho<\rho'<p/2$, the two bounds in
\eqref{eq:vacuum-gap-first-jets} control the ordinary
and good derivatives, respectively. For conversion to physical good derivatives, use
$q=R(z,w,\omega)$. At fixed $(q,\omega)$ the
outgoing derivative in $z$ is
$\partial_z|_{w,\omega}-(R_z/R_w)\partial_w$.
At fixed $(q,z)$ the normalized angular derivative
is $z^{-1}(\partial_A|_{z,w}-(R_A/R_w)\partial_w)$.
The graph bounds put both correction coefficients
in $O(ET^{-p})$, since $z\simeq T$ on the gap.
Hence the auxiliary good bound and the conversion
error each cost $O(T^{-1-p+\rho'})$ in the
physical good derivatives. The uniform metric
value bound also provides the bounded inverse
coefficients required in the criterion.

\item \emph{Away from the cone.} Off the gap the gradient is $O(T^{-1-\eta_1})$ for
some $\eta_1>0$. Indeed on the annuli the perturbation
costs $C T^{-1}(E B^{-p}+B^{-\kappa}T^\rho)$, on the ball
it costs $C T^{-1}(T^{-\kappa+\rho}+E^2T^{-2p})$,
and the exterior and free gradients have the extra
power $T^{-\beta p}$ or better.
Thus one may take
$\eta_1=\tfrac12\min\{\beta p,\beta\kappa-\rho,\kappa-\rho,2p\}>0$,
allowing for fixed logarithmic losses.
\end{itemize}
Lemma~\ref{lem:dyadic-causal-completeness} applies with
$B=T^{1-p}$, $\mathcal H\lesssim T^{-p}$,
$\mathcal N\lesssim T^{-1+\rho'}$,
$\mathcal G\lesssim T^{-1-p+\rho'}$, and
$\mathcal N_{\rm out}\lesssim T^{-1-\eta_1}$.
Its dyadic bound is
$O(T^{-\eta_1}+T^{\rho'-p})$, which is summable.
The coordinate speed bound makes each constant-$t$ slice Cauchy:
a causal curve with a finite interior endpoint in $t$ has a
spatial limit and extends by a timelike segment. The auxiliary
levels are Cauchy by Lemma~\ref{lem:complete-spacelike-graphs}
applied to the global time function constructed above.
Local uniqueness, continuous dependence
in local Sobolev norms on each finite interval, and
persistence of higher regularity follow by the reduced
Cauchy theorem on a finite covering of each compact
domain of dependence. The auxiliary chart is used
only in the estimates.
\end{proof}

\section{Recovery of the decay rate of the data}
\label{sec:recovery-data-decay}
\subsection{First derivative estimates}

\paragraph{Decay on the complete leaves.}
We keep $0<p<1/2$ and $\beta=1-p$. For the following
comparison fix $0<\rho\le\rho_*$ small enough that
$2\rho<\rho'<p^2/2$. This choice precedes the choice
of cutoffs and of the size of the data. Recall that
$H(T)\lesssim E T^l$ with $l\le\beta(\kappa-p)$.
Thus on every inner annulus
\begin{equation}
 Q^{-\kappa}H(T)\lesssim E Q^{-p}
 \qquad(Q\gtrsim T^\beta).
\end{equation}
In particular the annular inversion gives
\begin{equation}
 T|\partial Z^i g|\lesssim E Q^{-p}\quad(i\le j_0),\qquad
 TQ|\partial^2 Z^j g|\lesssim E Q^{-p}\quad(j<j_0)
\end{equation}
since $j_0+3\le N$. The ball
estimate has the same bound at $Q\simeq T$ by
$\kappa-l>p$. There we need only the uncommuted
Hessian. In the exterior use the differentiated
profile estimate and $B_{\rm e}\gtrsim z^\beta$.

In the gap we return to the transport of $Y$.
At the positive face the annular estimate has no
power to spare in the general construction. More precisely,
\begin{equation}
 T^l B^{-\kappa}=B^{-p}T^{l-\beta(\kappa-p)}
                         \le B^{-p},\qquad B=T^\beta .
\end{equation}
For $l=\beta(\kappa-p)$ this is an equality. We therefore
use the annular derivative estimate without any additional
power of $T$. Indeed at fixed $z,\omega$,
\begin{equation}
 Y=\partial_w(rh)=R_w(r\partial_q h-h/2),
 \qquad h=g-m .
\end{equation}
For a commuted estimate use $Y=r\partial_w h-R_wh/2$
before applying the transport words. On this collar
$W\simeq B$. The radial boost and rotations are energy
fields with bounded angular coefficients, and
$\partial_w$ is a bounded angular combination of
auxiliary translations. Commuting through $\partial_w$
leaves first derivatives of shorter words. Derivatives
of $r/T$ and $R_w$ remain bounded by the collar symbols.
The commuted first term thus costs $CE B^{-p}$ and
the value term costs $CE T^{-p}$. The negative face
uses the corresponding exterior first derivatives.
This gives $CE W^{-p}$ at both entrances.
The launch bound is $C_S E$ on a fixed bounded
range of labels. All constants in this paragraph may
depend on $S$. To retain the size factor in the transport
remainder repeat the preliminary interval estimate
with $H\lesssim E T^l$. The normalized first jet norms
are at most $C_\varepsilon E T^{\rho+\varepsilon}$
by the prescribed symbols and the current. Their
interval variation costs at most this bound plus
its square. Together with the boost formula this gives
\begin{equation}
 |\partial Z^j g|\lesssim E T^{-1+\rho'},\qquad
 |G Z^j g|\lesssim E T^{-1-p+\rho'}
\end{equation}
through the extra low orders of the transport proof.
At $N=5,6$ both norms in each application of
Lemma~\ref{lem:spherical-band} have a factor $E$.
For the value of order $N-1$ the angular frequency
split preserves this factor in both sums. For the gradient
of order $N-2$ take $m=C_\varepsilon E T^{\rho+\varepsilon}$
and $h=(1+m)^{-2}$ in the interval argument. This gives
$C(m+m^2)\lesssim E T^{\rho'}$ for $2\rho+2\varepsilon<\rho'$.
The entry bound is unchanged.
Thus the commuted forcing there is bounded by
$C E z^{-p+2\rho'}$. Its integral against $dz/z$
from the entrance is bounded by $C E W^{-p}$ since
$z_{\rm in}\gtrsim W^{1/\beta}$ and $p-2\rho'>\beta p$.
First integrate the screen equation, then the full
equation with its normal square. We obtain
\begin{equation}
 |\mathcal Z^{\le j_0} S_{\rm scr}|\lesssim E W^{-p},
 \qquad |\mathcal Z^{\le j_0}Y|\lesssim E\,L(z,W),
 \qquad L(z,W)=W^{-p}+E\log(2+z) W^{-2p}.
\end{equation}
The second term retains both factors of the screen
bound. For $|w|\ge1$ use the transport equation in
$Q=(P-B_r)/(w+c_{\rm tr})$ once more, with $P=z\partial_z+c_{\rm tr}Q$ the transport field. On bounded
labels use a translation. This gives
$|\partial_w\mathcal Z^{\le j_0-1}Y|\lesssim E L/W$.
The boost identity gives
$|\partial_z\mathcal Z^{\le j_0-1}Y|\lesssim E L/z$.

In physical coordinates put $h=g-m$, $n=dq$ and
$v=\partial_q h$ at fixed $z,\omega$. In the gap,
\begin{equation}
 \begin{split}
 |\partial h|+|\nabla_\omega v|_{z,w}
                  +W|\partial_q v|&\lesssim E z^{-1}L,\\
 \partial_{ij}h&=n_i n_j\partial_q v+\mathcal T_{ij},
 \qquad
 |\mathcal T|\lesssim E(1+\log z)(z^{-2}+z^{-1-p}W^{-1}).
 \end{split}
\end{equation}
Indeed $r_w=-R_w/2$ and $h_w=R_wv$, so
\begin{equation}
 v=\frac{Y}{rR_w}+\frac{h}{2r},\qquad
 \partial_q v=\frac{\partial_w Y}{r R_w^2}
       -\frac{\partial_w(rR_w)}{r^2R_w^3}Y
       +\frac{v}{2r}+\frac{h}{4r^2}.
\end{equation}
The term with $R_{ww}=O(E/W)$ costs $CE^2 L/(zW)$.
The remaining radial factors contribute $CE L/z^2$
or less, using $|h|\lesssim E z^{-p}$ and $W\lesssim
z^\beta$. Together with the transport bound on $Y_w$,
this yields $W|\partial_q v|\lesssim Ez^{-1}L$.
Angular differentiation of the first formula at fixed
label uses the corresponding graph and transport bounds.
The value estimates give $|\mathcal Z^j h|\lesssim
E z^{-p}$ at low orders. The good first derivatives
then cost $C E z^{-1-p}(1+\log z)$ by the boost formula,
which fits the first bound since $W\lesssim z^\beta$.
The mixed and good Hessian slots cost at most
$C E z^{-2}(1+\log z)$ by the preceding estimates for
$Y$ and the formula for $zU_{zz}$. The exceptional term in the coordinate Hessian of
$w$ is $-(R_{ww}/R_w)dw\otimes dw$. Its contribution
to the Hessian of $h$ combines with the pure label
derivative by the exact identity
\begin{equation}
 h_{ww}-(R_{ww}/R_w)h_w
       =\partial_w(R_wv)-R_{ww}v
       =R_w^2\partial_q v.
\end{equation}
Thus the combined term is $N_iN_j\partial_q v$
with $N=R_w\,dw$. Replacing it by $n_in_j\partial_q v$
has error bounded by
$C|N-n||\partial_q v|
 \lesssim E^2 z^{-1-p}L/W$.
The remaining chart Hessian terms and the mixed
and good slots give the $z^{-2}$ contribution.

\paragraph{Exterior bounds from the same reference.}
Let $p\le p'\le\pG$ with $p'<1$. At the data index
$N_{\rm data}$ required for the exterior construction we have
$\mathcal I_{N_{\rm data},p'}\le\mathcal I_{N_{\rm data},\pG}
\le\epsilon$. On the advanced side of the gap,
$B_{\rm e}\gtrsim r^\beta$. Apply Lemma~\ref{lem:exterior-distance-gain}
with $\sigma=\beta$ and the original lapse. Since
$1-(1-p')/\beta\ge0$, each $\widehat q_j\ge p'$.
Summing the increments and the far modification gives
\begin{equation}
 |\partial^dZ^I(h_J-e)|\lesssim
             E^2r^{-p'}B_{\rm e}^{-p'-d}.
\end{equation}
For the solution we only need the low orders
$d+|I|\le7$. After continuation take $k=13$ in
Lemma~\ref{lem:comparison-no-boost}. Since
$7+\lceil7/2\rceil=11$, this gives
$|\partial^dZ^I(g-h_J)|\lesssim
 E^{m_J}r^{-p}B_{\rm e}^{-q_{\rm e}-d}$ at those orders.
The latter bound fits the former, since $q_{\rm e}>p'$,
$(1+\beta)p'<2$ and
\begin{equation}
 r^{p'-p}B_{\rm e}^{p'-q_{\rm e}}
 \lesssim r^{(1+\beta)p'-A_{\rm e}},\qquad A_{\rm e}=p+\beta q_{\rm e}\ge2 .
\end{equation}
Consequently
\begin{equation}\label{eq:exterior-free-at-comparison-rate}
 |\partial^d Z^I(g-e)|\lesssim E^2r^{-p'}B_{\rm e}^{-p'-d}.
\end{equation}
This gives the improved value on the negative face, with
no further bootstrap on the development. The working
derivative bounds remain available on the whole exterior
since $B_{\rm e}\gtrsim r^{1-p}$.

\subsection{Comparison with the free metric}

\paragraph{Comparison on bounded time intervals.}
On any fixed bounded cylinder the past of the
observation stays in a larger fixed cylinder by
the causal speed bound. The local Cauchy estimate
on that domain gives $O(E)$ bounds at the reserved
orders after decreasing the data size for that
time interval. Writing $h=g-m$ and $v=g-e$,
the exact reduced equation gives
\begin{equation}
 \Box_m v=(m^{ij}-g^{ij})\partial_{ij}h
                   +\mathbb Q(g)(\partial g,\partial g),
 \qquad v|_{t=1}=\partial_t v|_{t=1}=0 .
\end{equation}
Both terms have size $O(E^2)$ in the local source
norms by the product estimates and the ordinary
derivative reserve. The flat finite-time estimate
and Sobolev embedding give $v=O(E^2)$ on the
observation cylinder. We use this estimate for
the bounded portions of the retarded comparison.

\begin{lemma}[Recovery of the initial decay rate by retarded comparison]
\label{prop:vacuum-timelike-comparison}
Let $0<p<1/2$ and let $p\le p'\le\pG$ with $p'<1$. Put
\begin{equation}
 a=1-p',\qquad d_*=p'+ap,\qquad d_*<2p.
\end{equation}
Assume the hypotheses of Lemma~\ref{cor:small-p-vacuum-implication}
at data index $N_{\rm data}$. We use the energy weights at $p$
and the geometric data bound
$\mathcal I_{N_{\rm data},p'}\le
\mathcal I_{N_{\rm data},\pG}\le\epsilon$
for the comparison. If $e$ is the free evolution of the
actual wave-compatible metric data, then
\begin{equation}\label{eq:retarded-comparison-value}
 |g-e|(t,x)\le C_{p,p'} E^2 A^{-p'}(1+E A^a)^{-p}
 \le C_{p,p'} E^{2-p}A^{-d_*},\qquad A=t+r .
\end{equation}
More precisely, with $Q_0=t-1-r$,
\begin{equation}\label{eq:distance-retarded-comparison}
 |g-e|\le C_{p,p'}E^2 A^{-p'}
 \big(1+E A^a+\min\{|Q_0|,A^a\}\big)^{-p}.
\end{equation}
In particular $|g-e|\lesssim E^2 A^{-d_*}$ for $|Q_0|\ge A^a$.
The exponent of the initial lapse remains $\pG$.
For $p'=p$ one has $d_*=2p-p^2$. For $1/2\le p'<1$
one may take $p'/(1+p')<p<1/2$.
\end{lemma}

\begin{proof}
Assume $0<E\le1$. Write $T=t-1$, $r=|x|$,
$Z_0=T+r$, $Q_0=T-r$, $A=1+Z_0$. At a source point
$(1+s,y)$ write $R=|y|$, $z=s+R$, $q=s-R$,
$Q=1+|q|$. The constant translation of the physical
null coordinates in the graph and face formulas is
understood. We use $D=z^\beta$ and
\begin{equation}
                       B_z=E z^a .
\end{equation}
All source powers are written for large $z$.
Off the gap we have
\begin{equation}
 |\partial h|+Q|\partial^2h|\lesssim E z^{-1}Q^{-p},
                      \qquad Q\gtrsim D ,
\end{equation}
by the preceding estimates. In the gap use $v,L$
and the Hessian decomposition just established.

\paragraph{The normal coefficient and the displacement.}
Let $K=g^{-1}-m^{-1}$ and $k=K(n,n)$. With
$q=\mathcal R(z,w,\omega)$ in the translated variables,
we claim in the gap that
\begin{equation}
 |k|\lesssim E z^{-{p'}},\qquad
 |q-w|\lesssim 1+B_z,\qquad
 |\nabla_\omega\mathcal R|+|\nabla_\omega^2\mathcal R|
                      \lesssim B_z .
\end{equation}
Indeed the free Taylor coefficients in the slow metric
satisfy $c_0=O(E z^{1-{p'}})$ and $c_1=O(E z^{-{p'}})$
by the free wave bounds at ${p'}$ and the defining integral
for $c_1$. The integrated correction $C/r$ costs
$O(E z^{-2p})$ and the inverse adjustments cost
$O(E z^{-\delta_0})$ with $\delta_0>2p$. These estimates
include the slow symbols and the fixed slow extension.
In the small root equation the flat angular term costs
$O(E^2 z^{-2p})$, also after two angular derivatives
at fixed label by the original graph estimates.
The remaining perturbation of the root costs
$O(E z^{-{p'}})$ with these derivatives, since
$\mathcal R/z$ and $d_\omega\mathcal R/z$ have bounded
angular symbols. Integrate at fixed label from the flat
initial graph to obtain the displacement estimates.
On the negative face $r\simeq z$ and $B_{\rm e}\simeq D$.
Lemma~\ref{lem:vacuum-free-wave-bounds} gives
$|e-m|\lesssim E z^{-p'}$, and
\eqref{eq:exterior-free-at-comparison-rate} gives
$|g-e|\lesssim E^2 z^{-p'}D^{-p'}$.
Smooth inversion gives the asserted starting bound for $k$.

For the propagation across the gap write
$\Phi^{ij}=\sqrt{|\det g|}\,g^{ij}$ and
$D_i=\partial_i-n_i\partial_s$. Since $\partial_s n=0$,
the wave-coordinate identity reads
\begin{equation}
 \partial_s\big(\sqrt{|\det g|}\,k\big)
                    =-n_jD_i\Phi^{ij}.
\end{equation}
Here $D_0=0$ and the spatial operators are exactly
\begin{equation}
 D_i=\omega_i(\partial_s+\partial_R)
                   +R^{-1}\mathcal A_i,\qquad 1\le i\le3,
\end{equation}
where $\mathcal A_i=\nabla_{\mathbb S^2}\omega_i\cdot
\nabla_\omega$. To pass to the transverse derivative at
fixed $(z,\omega)$, let $d_g=\sqrt{|\det g|}$ and
$L=\partial_s+\partial_R$. Then
\begin{equation}
 \partial_q k=-d_g^{-1}n_jD_i\Phi^{ij}
               -\tfrac12 Lk-k\,\partial_s\log d_g .
\end{equation}
In $Lk$ the covector $n$ is constant along $L$.
The angular derivative of $k$ differentiates the
covector only against $K$, since the corresponding
flat contraction is identically zero. Writing
$G_{\rm ph}=(L,R^{-1}\nabla_\omega)$ at fixed
physical null labels therefore gives the general bound
\begin{equation}
 |\partial_q k|+z^{-1}|\nabla_\omega k|_{z,q}
 \lesssim |G_{\rm ph}g|+|k|\,|\partial g|
                                +z^{-1}|g-m|.
\end{equation}
For the middle term the original envelope
$|k|\lesssim E z^{-p}$ suffices. The conversion of
the good derivatives to physical coordinates costs
the tilt $O(Ez^{-p})$ times the ordinary gradient.
The right hand side is consequently bounded by
$CE z^{-1-p}(1+\log z)$ in the working range.
The integral across the gap costs
$O(E z^{-2p}(1+\log z))$, since its physical
label width is $O(z^{1-p})$. Put $\delta_{p'}=2p-{p'}>0$.
Then
\begin{equation}
 z^{-2p}(1+\log z)
   =z^{-{p'}}z^{-\delta_{p'}}(1+\log z)
   \le C_{\delta_{p'}}z^{-{p'}}.
\end{equation}
Together with the negative-face bound this proves
$|k|\le C_{{p'},p}Ez^{-{p'}}$ throughout the gap.
This propagation uses the previously established
working-exponent first jets and the exact wave
condition. Its constants are fixed before the
retarded improvement of the full inverse metric.

\paragraph{The retarded integral.}
The Cauchy jet of $g-e$ vanishes and
\begin{equation}
 \Box_m(g-e)=\mathbb Q(g)(\partial g,\partial g)
                             -K^{ij}\partial_{ij}h .
\end{equation}
On the past cone $y=x+(T-s)\vartheta$ put
$\omega=y/R$ and denote by $\varphi$ the azimuth about
$x/r$. For $r>0$ and zero Cauchy data the exact formula for
$\Box_m v=F$, with $\Box_m=-\partial_t^2+\Delta$, is
\begin{equation}
 v(1+T,x)=-\frac1{8\pi r}
 \int_{|Q_0|}^{Z_0}\!\int_{-z}^{Q_0}\!\int_0^{2\pi}
 R F(1+s,y)\,d\varphi\,dq\,dz .
\end{equation}
Indeed $d\vartheta=R\,dR\,d\varphi/(r(T-s))$ at fixed $s$,
and $ds\,dR=\tfrac12\,dq\,dz$ in absolute value. The radial
triangle inequalities give precisely the displayed limits.
For $0<h_1<1$ the ensuing average satisfies
\begin{equation}
 \frac1r\int_{|Q_0|}^{Z_0}(1+z)^{-h_1}\,dz
 \le C_{h_1} A^{-h_1}\min(1,T/r).
\end{equation}
For $r<T/2$ or $r>2T$, the interval has length
$2\min(r,T)$ and $1+z\simeq A$ throughout. On the
remaining region $T/2\le r\le2T$, integrate the power up
to $Z_0$ when $r\ge1$ and use the interval length otherwise.
In particular the bound stays uniform when the lower endpoint
reaches zero at $r=T$, and retains the vanishing time factor
on the far exterior of a short slab.
The constants are uniform as $r\downarrow0$.
In particular at the axis the bound follows by
continuity of the original spherical mean formula.
There the past cone has $z=T$ and the apparent
factor $1/r$ is exactly compensated by the length
of the incoming interval in the radial reduction.
For a source supported where $z\le Z_{\rm c}$, the
intersection with the past cone is empty unless
$|Q_0|\le Z_{\rm c}$, so for large $A$ one has
$r\simeq A$. The $q$ and $z$ ranges then have bounded
length and $R$ is bounded as well. A source
$O(E^2)$ on this bounded region contributes
$O(E^2 A^{-1})$ by the same Kirchhoff measure.
At bounded observation scales the local spherical
mean formula gives the $O(E^2)$ bound without
division by $r$.

At fixed $(z,\varphi)$ the angle $\psi$ of $\omega$
with $x/r$ satisfies the cosine rule. Factoring
$1-\cos^2\psi$ gives
\begin{equation}
 \begin{aligned}
 \cos\psi&=\frac{r^2+(z-T)(T-q)}{r(z-q)},\\
 \sin\psi&=\frac{
  \sqrt{(z-Q_0)(Z_0-z)(Q_0-q)(Z_0-q)}}{r(z-q)}.
 \end{aligned}
\end{equation}
In the interior of a nondegenerate ray,
$\partial_q(\cos\psi)=(z-Q_0)(Z_0-z)/(r(z-q)^2)$.
Dividing by $\sin\psi$ yields the angular speed
\begin{equation}
 |\omega_q|=|\psi_q|=
 \frac{\sqrt{(z-Q_0)(Z_0-z)}}
 {(z-q)\sqrt{(Q_0-q)(Z_0-q)}}
 \lesssim \frac1{\sqrt{z(Q_0-q)}}
\end{equation}
in the gap. The inequality uses $0\le z-Q_0\le2z$,
$Z_0-z\le Z_0-q$, and $z-q\simeq z$.
Along that curve
\begin{equation}
 \frac{dw}{dq}=\frac{J}{\mathcal R_w},\qquad
 J=1-\mathcal R_A\omega_q^A .
\end{equation}
\emph{Observations outside the displacement interval.}
Take $|Q_0|\ge C_0 E A^a$ with $C_0$ fixed sufficiently
large. We estimate the integrals in $q$ with factor $R$,
before the integration in $z$ with factor $1/r$.
Fix $0<c<1/4$ small enough that $|q|\le c z^a$ lies in the
gap at large $z$, since $a\le\beta$. Set
\begin{equation}
 M_z=\min\{|Q_0|/4,c z^a\},\qquad M_A=\min\{|Q_0|/4,c A^a\}.
\end{equation}
Take $C_1$ larger than four times the displacement constant.
For $C_0\ge4C_1$ and $E\le c/C_1$ we have $M_z\ge C_1B_z$.
When $M_z\ge1$ use the central interval $|q|\le M_z$.
It is absent for $Q_0<0$ and entirely present for $Q_0>0$,
since $M_z\le z/4$ and $|Q_0|\ge4M_z$. In the latter
case $Q_0-q\gtrsim M_z$.
The angle formula and its derivative give
\begin{equation}
 |\omega_q|\lesssim(z M_z)^{-1/2},\qquad
 |\nabla_q\omega_q|\lesssim(z M_z)^{-1/2}M_z^{-1}.
\end{equation}
Indeed at fixed azimuth the angle runs along a great
circle. On the nondegenerate rays the exact speed
formula gives
\begin{equation}
 \partial_q\log|\omega_q|
 =\frac1{z-q}+\frac1{2(Q_0-q)}+\frac1{2(Z_0-q)} .
\end{equation}
On the central interval $z-q\simeq z$ and
$Z_0-q\ge Q_0-q\gtrsim M_z$, so this is $O(M_z^{-1})$.
If the numerator in the speed formula vanishes, the
ray has constant angle in the interior of this interval
and the derivative bounds hold directly. The endpoint cases follow by
limits. The two angular graph bounds and
$|\nabla_\omega\mathcal R_w|\lesssim E$ imply
\begin{equation}
 |J-1|\lesssim (M_z/z)^{1/2},\qquad
 |dJ/dq|\lesssim(z M_z)^{-1/2}.
\end{equation}
The first bound gives $1/2\le J\le3/2$ for
sufficiently large $z$, so that $dw/dq=J/\mathcal R_w$
is uniformly bounded above and separated from zero.
Differentiation at fixed $z$ along the ray now gives
\begin{equation}
 \frac{dJ}{dq}
 =-\frac{dw}{dq}\,d_\omega\mathcal R_w(\omega_q)
   -\nabla_\omega^2\mathcal R(\omega_q,\omega_q)
   -d_\omega\mathcal R(\nabla_q\omega_q).
\end{equation}
The three terms cost
$C(E|\omega_q|+M_z|\omega_q|^2+M_z|\nabla_q\omega_q|)$.
Since $M_z\lesssim z$, each is $O((zM_z)^{-1/2})$.
The bound for $d(J^{-1})/dq$ follows with the same
power, by the lower bound for $J$.

On the rest of the gap $W\simeq Q$ by displacement.
If $M_z<1$, use this comparison everywhere, with
constants independent of $E$. If the central interval
is present with $M_z\ge1$, the bounds on $J$ and
$\mathcal R_w$ give $dq\lesssim dw$ and $|w|\lesssim M_z$
there. Thus for $0<h_1\le1$ the integral of $W^{-h_1}$
over the gap is bounded by
$C\int_0^{CD}(1+v)^{-h_1}dv$, including the central
interval. The constants are uniform in the truncation
of the gap by the Kirchhoff cone.
Consequently the gradient
square and the Hessian remainder with $|K|\lesssim E z^{-p}$
together cost at most
\begin{equation}
 C E^2(1+\log z)^2
 \big(z^{-1}D^{1-2p}+z^{-2p}\big)
                  \lesssim E^2 z^{-d_*}.
\end{equation}
Here $1-\beta(1-2p)>2p>d_*$. For the normal term
on the complement of the central interval, use
$|k|\lesssim E z^{-{p'}}$ and the bound for $\partial_q v$.
Its cost is at most
\begin{equation}
 C E^2 z^{-{p'}}\big((1+M_z)^{-p}
           +E\log(2+z)(1+M_z)^{-2p}\big)
                       \lesssim E^{2-p} z^{-d_*}.
\end{equation}
This covers the entire gap if $M_z<1$. We used
the uniform estimate
\begin{equation}
 E\log(2+z)(1+M_z)^{-p}
 \le E\log(2+z)M_z^{-p}
 \le E^{1-p}z^{-ap}\log(2+z)
 \le C_{p,{p'}}E^{1-p},\qquad a=1-{p'}>0 .
\end{equation}
This includes $M_z<1$. The same logarithmic estimate
holds with $M_z$ replaced by $B_z=Ez^a$ even at observations
inside the displacement interval.

\paragraph{Integration of the normal term.}
On the central interval when present,
$dv/dq=J\partial_q v+\omega_q\cdot\nabla_\omega v|_{z,w}$.
Consequently
\begin{equation}
 \int Rk\,\partial_q v\,dq
 =\left[\frac{Rkv}{J}\right]
  -\int\frac{d}{dq}\left(\frac{Rk}{J}\right)v\,dq
  -\int\frac{Rk}{J}\,\omega_q\cdot\nabla_\omega v\big|_{z,w}\,dq .
\end{equation}
Both endpoints have $W\simeq M_z$ by $M_z\ge C_1B_z$ and the displacement bound, so the boundary
term is at most $C E^2 z^{-{p'}}M_z^{-p}$ by the same
logarithmic inequality. Also
\begin{equation}
 \int_{|q|\le M_z} L(z,W)\,dq
             \lesssim M_z^{1-p}+E\log(2+z)M_z^{1-2p}
             \lesssim M_z^{1-p}.
\end{equation}
For the differentiated coefficient use the product rule
before taking absolute values. The derivative of $R$
gives a contribution bounded by $CEz^{-{p'}}$. The
derivative of $k$ at fixed physical angle, together
with its angular derivative along the Kirchhoff curve,
gives $CE z^{-p}(1+\log z)(1+z|\omega_q|)$ before
division by the radial scale in $v$. The derivative
of $J^{-1}$ costs $C(z M_z)^{-1/2}$ against
$|Rk|\lesssim E z^{1-{p'}}$. Finally, the angular derivative
term has the same bound as the latter term by the
symbol estimate on $\nabla_\omega v$. Thus, using
$|v|+|\nabla_\omega v|_{z,w}\lesssim E z^{-1} L(z,W)$
and integrating in $q$, the sum of interior contributions
is bounded by
\begin{equation}
 C E^2 (1+\log z) M_z^{1-p}z^{-p}
                    \big(z^{-1}+(zM_z)^{-1/2}\big).
\end{equation}
Relative to the boundary scale $E^2 z^{-{p'}}M_z^{-p}$,
this costs at most
\begin{equation}
 C(1+\log z) z^{{p'}-p}
       \big(M_z/z+\sqrt{M_z/z}\big)
 \lesssim C(1+\log z) c^{1/2}z^{{p'}/2-p}.
\end{equation}
Here $M_z/z\le c z^{-{p'}}\le1$ and ${p'}<2p$.
The gain of the interior terms persists after the last radial
integration. Fix $0<\nu<\min(p-p'/2,1-d_*)$. On the central
interval $M_z\ge1$, the logarithm in the preceding line costs
at most $C_\nu z^{p-p'/2-\nu}$. Consequently the integrated
interior terms at fixed $z$ are bounded by
$C_\nu E^2 z^{-p'-\nu}(1+M_z)^{-p}$. Since
$1+M_A\le(A/z)^a(1+M_z)$, their contribution to the
retarded solution is at most
\begin{equation}
 C_\nu E^2 A^{-p'-\nu}(1+M_A)^{-p}
 \frac1r\int_{\substack{|Q_0|\le z\le Z_0\\z\ge1}}
                  (A/z)^{d_*+\nu}\,dz
 \lesssim_\nu E^2 A^{-p'-\nu}(1+M_A)^{-p}.
\end{equation}
The radial estimate applies since $d_*+\nu<1$.
Thus among the terms in this integration by parts only the
endpoint values require the full boundary scale.

\emph{The remaining source and the incoming segment.}
Off the gap we retain the dependence on the distance
$Q=1+|q|$ in the undifferentiated coefficient. We claim
\begin{equation}
 |K|\lesssim E\big(z^{-p'}+z^{-1}Q^{1-p}\big),
                       \qquad Q\gtrsim D .
\end{equation}
On the exterior side the first term suffices by the refined
exterior comparison and the free value bound. On the inner
face $\gseed=e$, and the radial energy estimate there gives
\begin{equation}
 |g-e|\lesssim E z^{-1+l}D^{1-\kappa}
                 \le E z^{-1}D^{1-p},
 \qquad l\le\beta(\kappa-p).
\end{equation}
At fixed $z$ and angle, integrate the inner derivative
estimate $|\partial_q h|\lesssim E z^{-1}Q^{-p}$
from this face to the observation label. The integral is
bounded by $CEz^{-1}Q^{1-p}$, also up to the axis by
continuity. Adding the free value at the face and using
smooth inversion proves the claim. This integration is
performed at fixed physical angle before restricting the
coefficient to the Kirchhoff cone.

Consequently, using $R\le z$ and the off-gap Hessian bound,
\begin{equation}
 \begin{split}
 \int_{\rm off\ gap} R\big(
       |\mathbb Q(g)(\partial g,\partial g)|+|K|\,|\partial^2h|
                      \big)\,dq
 &\lesssim E^2\left(
 z^{-1}\int_{-z}^{z}Q^{-2p}\,dq
 +z^{-p'}\int_{Q\ge cD}Q^{-1-p}\,dq\right)\\
 &\lesssim E^2(z^{-2p}+z^{-p'-\beta p})
 \lesssim E^2 z^{-d_*}.
 \end{split}
\end{equation}
Here $2p>d_*$ and $p'+\beta p-d_*=p(p'-p)\ge0$.
In particular the equality case $p'=p$ produces no
logarithm since $p>0$ and $2p<1$. We retain the dependence on the displacement in the
incoming integral. For $z\ge1$ all the preceding source
integrals are bounded by
\begin{equation}
 CE^2 z^{-p'}(1+M_z)^{-p}.
\end{equation}
Indeed $z^{-d_*}$ fits this weight up to $2^p$ since
$M_z\le z^a$. In the central interval $M_z\ge1$ the boundary
scale uses $M_z^{-p}\le2^p(1+M_z)^{-p}$. On its complement
the first normal term has the stated weight and the
second is absorbed by the logarithmic inequality above.
For $1\le z\le A$,
\begin{equation}
 \frac{z^{-p'}(1+M_z)^{-p}}
      {A^{-p'}(1+M_A)^{-p}}
 \le (A/z)^{d_*}.
\end{equation}
Indeed $M_A\le(A/z)^a M_z$ by the minimum formula.
The incoming integral of the right hand side divided by
$r$ is bounded by the radial estimate with $h_1=d_*<1$.
The bounded source region costs $O(E^2 A^{-1})$, which
also fits. Since $1+M_A\simeq1+EA^a+\min\{|Q_0|,A^a\}$ in this case,
we obtain \eqref{eq:distance-retarded-comparison} for
$|Q_0|\ge C_0 E A^a$.

For $|Q_0|<C_0 E A^a$ keep $Z_0$ and the physical
angle fixed and integrate from $Q_0=-C_0 E A^a$.
For large $A$ this segment lies in the physical
domain and has length at most $2C_0B$, $B=EA^a$.
On its gap portion $dq=\mathcal R_w\,dw$, with
$\mathcal R_w$ bounded above and separated from zero;
on the complement use the physical label directly.
For either weight $W^{-h}$ or $(1+|q|)^{-h}$,
$h=p,2p$, the integral on the relevant portion
is bounded by $C\min(B,B^{1-h})$. This follows
by integrating the decreasing weight over a
centered interval of the same length and also
using that the weight is at most one. The first
derivatives of $g$ and of the free wave therefore
give for the variation of $g-e$ the bound
\begin{equation}
 CE A^{-1}
  \left(\min(B,B^{1-p})+
      E\log(2+A)\min(B,B^{1-2p})\right).
\end{equation}
When $B\ge1$, the logarithmic term is absorbed
using $E B^{-p}\log(2+A)\le C_{p,p'}E^{1-p}$.
When $B<1$, use $A^a<E^{-1}$ and
$E\log(2+A)\le C_a E(1+|\log E|)\le C_a$.
Thus the transfer costs at most
\begin{equation}
 CE A^{-1}\min(B,B^{1-p})
 \le C 2^p E^2 A^{-p'}(1+B)^{-p},
 \qquad B=E A^a .
\end{equation}
This follows from $\min(B,B^{1-p})=B\max(1,B)^{-p}$.
The starting point has the same $A$ as the observation.
Throughout this last interval $\min\{|Q_0|,A^a\}\le C_0 B$,
so this proves \eqref{eq:distance-retarded-comparison}.
For bounded $A$ use the finite-time quadratic bound.
Finally $(1+B)^{-p}\le B^{-p}$ gives the second assertion.
\end{proof}

\subsection{Proof of the stability theorem}

\paragraph{Choice of the working exponent.}
For each $\pG$ we use one reference and a single solution
of the reduced equations. The choices of the working
exponent and of the lapse depend only on $\pG$. The
precision $\pA$ enters the number of linear corrections
at spatial infinity. We give the data order below.

\begin{proof}[Proof of Theorem~\ref{target:nonlinear}]
For each data order $N_{\rm data}\le N$ used below and
$p\le p'\le\pG$, monotonicity of \eqref{eq:geometric-data-norm}
and \eqref{eq:target-smallness} give
\[
 \mathcal I_{N_{\rm data},p}\le
 \mathcal I_{N_{\rm data},p'}\le
 \mathcal I_{N_{\rm data},\pG}\le
 \mathcal I_{N,\pG}\le\epsilon .
\]
We keep the exponent $\pG$ in the initial lapse throughout.
For $\pG<1$ fix $K_{\pG}$ by the free wave estimate, so
that $b=K_{\pG}\epsilon$ gives, for $|\xi|=1$,
\begin{equation}
 e((1,\xi),(1,\xi))\ge (1-\pG)b A^{-\pG}.
\end{equation}
For $\pG=1$ fix any positive $K_1$. With the corresponding
initial lapse, Proposition~\ref{prop:realization-vacuum-reference}
and Lemma~\ref{lem:reference-complete-leaves} give the prescribed
reference on the whole future domain. Apply
Lemma~\ref{cor:small-p-vacuum-implication} with the choices
below. This gives global existence and future causal
geodesic completeness. For $\pG<1$ put $p'=\pG$ in
Lemma~\ref{prop:vacuum-timelike-comparison}. Indeed
\begin{equation}
 2p-\big(\pG+(1-\pG)p\big)=
 \begin{cases}
 \pG^2,&0<\pG<1/2,\quad p=\pG,\\
 (1-\pG)/4,&1/2\le\pG<1,\quad
 p=\tfrac12(\tfrac12+\pG/(1+\pG)).
 \end{cases}
\end{equation}
Thus $|g-e|\le CE^2 A^{-\pG}$ on the whole development.
Together with the free bound this gives $|g-m|\le CE A^{-\pG}$.
Since $E=(1+K_{\pG})\epsilon$, taking
$4C(1+K_{\pG})^2\epsilon\le(1-\pG)K_{\pG}$ preserves
at least half the free margin in every null direction.
For $\pG=1$ use $p=9/20$ in the continuation argument.
On this same development take $p'=4/5$ in
Lemma~\ref{prop:vacuum-timelike-comparison}. Indeed,
\[
 d_*=p'+(1-p')p=\frac{89}{100}<\frac9{10}=2p .
\]
The first bound in \eqref{eq:retarded-comparison-value}
and Lemma~\ref{lem:vacuum-free-wave-bounds} at $p'=4/5$ yield
\[
 |g-m|\le |g-e|+|e-m|
 \le C(E^2+E)A^{-4/5}\le C_{K_1}\epsilon A^{-4/5}.
\]
The factor $1-\pG$ in the free null margin vanishes at
$\pG=1$, so this argument gives no positive margin there.

\paragraph{The physical light cones.}
For $0<\pG<1$ fix a point and put
$\delta=\tfrac12(1-\pG)bA^{-\pG}$. For every unit $\xi$
the quadratic $g((1,\lambda\xi),(1,\lambda\xi))$ is at least
$\delta$ at $\lambda=1$. Its derivative lies between $1/2$
and $5$ for $1/2\le\lambda\le2$ by uniform metric smallness.
Consequently every causal vector $(1,v)$ with $|v|\ge1/2$
satisfies
\begin{equation}
 |v|\le1-\delta/5=1-\tfrac1{10}(1-\pG)bA^{-\pG}.
\end{equation}
This holds trivially for smaller speeds. The corresponding covector bound follows directly by duality.
Write the metric at this point as
$-\alpha^2dt^2+\gamma_{ij}(dx^i+s^i dt)(dx^j+s^j dt)$.
The maximum of $\xi\cdot v$ on the causal velocity ellipsoid is
$-s\cdot\xi+\alpha|\xi|_{\gamma^{-1}}$. The speed bound therefore
gives $1+s\cdot\xi-\alpha|\xi|_{\gamma^{-1}}\ge\delta/5$.
For $n_\xi=dt-\xi_i dx^i$ the exact inverse formula yields
\begin{equation}
 g^{-1}(n_\xi,n_\xi)
 =-\alpha^{-2}(1+s\cdot\xi-\alpha|\xi|_{\gamma^{-1}})
               (1+s\cdot\xi+\alpha|\xi|_{\gamma^{-1}})
 \le -c\delta ,
\end{equation}
where $c>0$ is universal on the small metric ball. This includes
$dq$ for $r>0$ and requires only the covariant margin already
proved. The bootstrap uses the separately estimated coefficient
in the auxiliary label. Hence along
every future causal curve from $(t_0,x_0)$,
writing $A_0=t_0+|x_0|$ and $q=t-r$, we have
\begin{equation}
 q(t)-q(t_0)\ge\frac b{20}
 \left((A_0+2(t-t_0))^{1-\pG}-A_0^{1-\pG}\right).
\end{equation}
Indeed $A\le A_0+2(t-t_0)$ and $q'\ge1-|v|$ almost
everywhere, including for curves meeting the axis.
At $\pG=1$ the metric bound gives $|v|\le1+CE A^{-4/5}$
for causal vectors $(1,v)$.

\paragraph{The exterior precision and the regularity of the data.}
At energy order five the regularity count in the
continuation lemma gives $m=N_{\rm ref}(17,p)$ for
the exterior construction. This order is bounded uniformly
for $1/2\le\pG\le1$ since $5/12\le p<1/2$.
In physical symbols
the comparison power is $p+\beta 2^Jp$. In the
collar the change to scaled symbols uses
$z\partial_z$ as a radial boost plus $O(D)\partial_q$,
$D\partial_w$ as $O(D)\partial_q$, and angular
derivatives with the same scaled bounds. Since the
exterior estimate pays one $B_{\rm e}^{-1}$ per
translation and $B_{\rm e}\simeq D$ on the collar,
these changes of fields do not lower the value
power. On the exterior in Theorem~\ref{target:nonlinear}
one has $\gseed=h_J$, $r\simeq t+r$ and
$B_{\rm e}\gtrsim (t+r)^\beta$. On the bounded launch slab the same exterior inclusion
holds after enlarging $C_{\rm e}$, since both choices
of reference equal $h_J$ outside a fixed radius.
The exterior comparison uses $k=11$ in
Lemma~\ref{lem:comparison-no-boost} during continuation.
After continuation we may take $k$ up to $m+2$ since
$s_J=m+8$. In particular $k=13$ is available for
\eqref{eq:exterior-free-at-comparison-rate}.
For $i$ boosts among the Lorentz fields,
\eqref{eq:exterior-recovered-boost} gives
\begin{equation}
 |\partial^d Z^I(g-\gseed)|\lesssim E^{m_J}
        A^{-A_J-\beta d},\qquad d+|I|+\lceil i/2\rceil\le k-2 .
\end{equation}
The available exponent after subtracting $d$ is
$A_J-pd$. Thus for $d\le d_0$ the interval is
\begin{equation}
             \pG<\pA\le p+\beta 2^Jp-pd_0
\end{equation}
whenever nonempty. The theorem uses $d_0=2$, $|I|\le5$,
so $d+|I|+\lceil i/2\rceil\le10$ and $k=12$ always suffices.
One can also test whether the same exterior energy order
used in continuation gives the stated precision without a
further estimate. For $9\le k\le12$ put
$n_k=\max\{0,5-2(k-9)\}$. Expand at most $n_k$ boosts
into translations as in \eqref{eq:exterior-orders-surplus}.
The total differential order stays at most seven, and the
remaining boost count is at most $2(k-9)$, so the cost in
\eqref{eq:exterior-recovered-boost} is at most $k-2$.
Each expansion costs at most $C A/B_{\rm e}\lesssim A^p$:
a translation on a linear coefficient reduces both its
degree and the number of translations on the field. Thus
\begin{equation}
 A_J-2p-n_kp\ge\pA
\end{equation}
suffices at exterior energy order $k$. In particular the
order-eleven comparison already pays for two translations
and five boosts if $A_J\ge\pA+3p$. With only the
precision $A_J\ge\pA+2p$ the order-twelve argument above
retains the endpoint. Neither choice increases the number
of boosts commuted in the energy on the complete leaves.

\emph{The cost of differentiating the curvature.}
Write both curvature tensors in covariant Cartesian
components. Their difference consists of second derivatives
of the perturbation and differences of contractions of an
inverse metric with two first derivatives. Expand the
inverse difference as $-g^{-1}(g-\gseed)\gseed^{-1}$.
Each term contains a difference, and the total number of
translations is $d+2$ since the Lorentz brackets preserve
it. Each further factor with $a$ translations costs at most
$CB_{\rm e}^{-a}$ by smooth inversion and the exterior
bounds. Hence
\begin{equation}
 |\partial^d Z^I(\operatorname{Riem}(g)-
                    \operatorname{Riem}(\gseed))|
 \lesssim E^{m_J} A^{-2-d-(\beta q_J-p(1+d))},
 \qquad d+|I|+\lceil i/2\rceil\le m-2 .
\end{equation}
In particular the curvature error through five Lorentz
fields with $d=0$ has size $O(\epsilon^2 A^{-2-\pA})$
at the precision of the theorem. To retain the same
precision through $d_0$ translations on the curvature
it suffices to take $\beta q_J\ge\pA+p(1+d_0)$.
This distinguishes the number of translations in the
conclusion from the larger regularity reserve for the fit.

To choose the iteration lengths, let $J_{\rm vac}$ be the
least nonnegative integer for which
\begin{equation}
           p+\beta 2^{J_{\rm vac}}p\ge2 .
\end{equation}
The prescribed metric needs only $A_J\ge2$ for the
incoming profile by \eqref{eq:incoming-defect-orders} and
for the mixed cutoffs by \eqref{eq:collar-defect-variation}.
For the perturbation the signed flux and the exterior
bulk have respective powers at most $-2-3p/4$ and
$-2+p/4$ on a dyadic slab. The largest incoming term in
the commutator norm costs $T^{1+p/16-A_{\rm e}}$, which remains
summable at equality.
For the metric through two translations it suffices to
impose $\beta q_J\ge\pA+p$. Thus we take
\begin{equation}\label{eq:count-advanced-precision}
 J=\max\left\{J_{\rm vac},
   \left\lceil\log_2\frac{\pA+p}{\beta p}\right\rceil
       \right\},
 \qquad
 L_{\rm far}(J)=\left\lceil
     \log_2(m+4J+27)\right\rceil-1 .
\end{equation}
Every $\pG<\pA\le2-2p$ is already covered by $J_{\rm vac}$.
For fixed $J_{\rm vac}$ the exact upper end of the interval
given by this calculation is $\beta 2^{J_{\rm vac}}p-p$.
The far and advanced estimates then allow the data order
\begin{equation}
 N_0(\pG,\pA)=m+4J+40+2L_{\rm far}(J).
\end{equation}
For fixed $\pA>0$ this count can be made more precise in
the slow regime $p=\pG\downarrow0$. The reference order at
output order $17$ is $m=24/p+O(1)$. The two lower bounds
on $\beta 2^Jp$ have maximum $\max(2-p,\pA+p)$, bounded
above and below by positive constants. Hence
$J=\log_2(1/p)+O_{\pA}(1)$. Since $m+4J+27$ is then
comparable to $1/p$, one also has
$L_{\rm far}(J)=\log_2(1/p)+O_{\pA}(1)$. Substitution gives
the sufficient initial data order
\begin{equation}
 N_0(p,\pA)=24/p+6\log_2(1/p)+O_{\pA}(1).
\end{equation}
The term of order $1/p$ comes from the matching construction;
the exterior and far solves contribute only the logarithmic
term at fixed precision. The energy remains at order five.
For variable precision we keep the integer counts.
Writing $j=J-J_{\rm vac}$ and using
$\beta 2^{J_{\rm vac}}p\ge2-p$, we have
\begin{equation}
 0\le j\le
 \max\left\{0,\left\lceil\log_2
 \frac{\pA+p}{2-p}\right\rceil\right\},\qquad
 0\le L_{\rm far}(J)-L_{\rm far}(J_{\rm vac})
 \le \left\lceil\log_2\left(1+\frac{4j}{m+4J_{\rm vac}+27}\right)\right\rceil .
\end{equation}
The second inequality follows by taking the ratio of
the two arguments of the logarithm. Thus the extra
ordinary derivatives beyond the vacuum construction
are bounded by $C(1+\log(1+\pA))$ uniformly as
$\pG\downarrow0$. The sufficient data order is
$O(\pG^{-1}+\log(1+\pA))$. The constants in the estimates
and the smallness threshold may depend on both exponents.
For larger data orders apply the lower-order
bounds by monotonicity and propagate the
additional derivatives locally.

\paragraph{Identification of the future development.}
We give the uniqueness argument at finite regularity.
First extend the solution to a slab $1-\delta<t\le1$
by the same local reduced Cauchy construction as on
the launch interval, now backwards in time. The
uniform local initial norms give a common $\delta>0$,
and finite propagation and uniqueness give agreement
on the overlaps. The wave condition propagates in
this direction as well. In the resulting spacetime
$(1-\delta,\infty)\times\mathbb R^3$, the function $t$
is temporal and the coordinate speeds of causal
curves are uniformly bounded. If an inextendible
causal curve had a finite upper or lower $t$ endpoint
strictly inside $(1-\delta,\infty)$, its spatial
coordinates would have a finite limit by this speed
bound. The curve then has an endpoint in the
spacetime and extends there by a short causal
segment, a contradiction. Thus every inextendible
causal curve crosses $t=1$ exactly once, making this
slice Cauchy. We use the finite-regularity version of the
Choquet-Bruhat--Geroch theorem \cite{CBG} proved by
Chru\'sciel \cite[Theorem~1.1 and Definition~2.1]{ChruscielMGHD}.
Take $s=8$. The data lie in
$H^8_{\rm loc}\times H^7_{\rm loc}$ and satisfy the vacuum
constraints. In local time cylinders the propagated translation
bounds and the reduced equations give
$\partial_t^j g\in C_t H^{8-j}_{\rm loc}$ for $0\le j\le8$.
Indeed, the Cauchy theory gives this for $j=0,1$, and solving
for $\partial_t^2g$ and differentiating successively gives the
remaining orders. The same argument applies on the backward slab.
Thus the metric belongs to the required $H^8_{\rm space,loc}$
class. Our development embeds isometrically, with its initial
embedding and time orientation preserved, into the unique maximal
globally hyperbolic vacuum development of the data.

The future constructed here is timelike geodesically
complete by the continuation lemma. Apply
Lemma~\ref{lem:complete-future-image} to the embedding:
its image contains the whole chronological future of the
initial slice in the maximal development. No point of
the past extension can be in that chronological future:
its vertical timelike segment reaches the initial
slice from below, and a Cauchy hypersurface is
achronal in the maximal development. Conversely
each point with $t>1$ is reached by the vertical timelike
line from its initial point, since $g$ is uniformly
close to $m$. This identifies the future development
up to an isometry fixing the data. In the prescribed
gauge the coordinate functions have common wave data,
so scalar wave uniqueness also identifies the charts.

\paragraph{Continuous dependence in wave coordinates.}
For continuous dependence on a compact cylinder,
use the radius $\epsilon$ of the given data ball in
$b=K_{\pG}\epsilon$ for every datum in that ball.
The same smallness and margin estimates apply since
the geometric norm of each datum is at most $\epsilon$.
The initial jet then depends continuously on the geometric
data in local Sobolev norms. A variation of the lapse
parameter can also be included as a separate scalar
input; the local topology does not require prescribing
this parameter as a function of a global norm.

For a cylinder $1\le t\le T_0$, $|x|\le R$,
take $v_*$ larger than the common coordinate speed bound
on the data ball, which exists by uniform metric smallness.
Use the nested balls $B(t)=B_{R+1+v_*(T_0-t)}$.
Let $u=g_1-g_2$ for two developments
in the wave normalization. Its difference equation has
principal operator $L_{g_1}$, with source
\begin{equation}
 -(g_1^{-1}-g_2^{-1})^{ij}\partial_{ij}g_2
 +\mathbb Q(g_1)(\partial g_1,\partial g_1)
       -\mathbb Q(g_2)(\partial g_2,\partial g_2).
\end{equation}
For an integer $4\le s\le N$ the inverse identity
$g_1^{-1}-g_2^{-1}=-g_1^{-1}u g_2^{-1}$ and the
Sobolev product estimate give
\begin{equation}
 \|(g_1^{-1}-g_2^{-1})\,\partial^2g_2\|_{H^{s-1}}
 \le C\|u\|_{H^s}\|\partial^2g_2\|_{H^{s-1}}
\end{equation}
on the bounded spatial domains. The coefficient $C$
is uniform there because both inverse metrics have
bounded $H^s$ norms and the metrics stay in a fixed
Lorentzian neighborhood. The two differentiated
quadratic products are controlled by
$\|\partial u\|_{H^{s-1}}$, and the difference of the
quadratic coefficients is controlled by $\|u\|_{H^s}$,
with bounded finite-time constants. For the Hessian
term use the $H^{s+1}\times H^s$ bound on
$(g_2,\partial_tg_2)$ and solve the reduced equation
for its second time derivative. This gives
$\|\partial_t^2 g_2\|_{H^{s-1}}\le C$ since
$g_2^{00}$ is separated from zero. For $s\le N$
these bounds follow on bounded cylinders from the
ordinary translation estimates and the propagated
initial regularity. The same product estimates
bound the differentiated coefficient terms in the
local energy inequality. Use shrinking balls with
slope $v_*$; their lateral flux has the favorable sign.
The local energy estimate and Gronwall give, with
$R_0=R+v_*(T_0-1)+1$,
\begin{equation}\label{eq:common-ball-dependence}
 \sup_{1\le t\le T_0}
 \big(\|u(t)\|_{H^s(B_R)}+
      \|\partial_tu(t)\|_{H^{s-1}(B_R)}\big)
 \le C_{R,T_0,s}\big(
       \|u(1)\|_{H^s(B_{R_0})}
       +\|\partial_tu(1)\|_{H^{s-1}(B_{R_0})}\big).
\end{equation}
To check uniformity in \eqref{eq:common-ball-dependence},
consider either solution $g$ on the same balls $B(t)$.
Write $h=g-m$ and
\[
 X_j(t)=\|h(t)\|_{H^{j+1}(B(t))}
             +\|\partial_t h(t)\|_{H^j(B(t))}.
\]
The initial jet bounds give a common bound for $X_j(1)$
through $j=N$. The first derivative estimates in the proof
of Lemma~\ref{cor:small-p-vacuum-implication}, including the
local launch estimate, bound $\partial g$ uniformly on this
finite cylinder. Divide the reduced equation by $g^{00}$
before commuting spatial translations. In every commuted
source or principal commutator through order $j$, the
differentiated factors are spatial derivatives of $\partial h$
of total spatial order at most $j$, multiplied by smooth
functions of $g$. Indeed, a principal commutator places at
least one derivative on a coefficient, and the remaining
second derivative contains a spatial derivative.
For $j\le5$ the Sobolev product estimate with the common bound on
$\|\partial h\|_\infty$ bounds these terms in $L^2(B(t))$
by $C X_j(t)$. The constants are uniform since the radii
range over a compact subinterval of $(0,\infty)$.
The energy estimate with outward lateral flux, including the
value term by integration in time, therefore gives
\[
 X_j(t)^2\le C X_j(1)^2+C\int_1^t X_j(\tau)^2\,d\tau .
\]
For $5<j\le N$ proceed by induction. In terms of derivatives
of $h$ the total order in each product is at most $j+2$.
Since $2(j-1)>j+2$, at most one factor has order greater
than $j-2$. Place a highest derivative in $L^2$ and use
$X_{j-1}$ and Sobolev embedding for the other factors in
$L^\infty$. This gives the same inequality, now with a
constant depending on the preceding uniform bound. Gronwall's
inequality at each order gives the required common bound for
$X_s$, including $s=N$. The equation then bounds
$\partial_t^2g$ uniformly in $H^{s-1}(B(t))$ as used above.

The first-jet formulas are continuous in
$H^s_{\rm loc}\times H^{s-1}_{\rm loc}$ for the
geometric data at these orders, including the spatial
derivatives of $\gamma$ in the metric velocity.
This proves local Lipschitz dependence at these
integer orders on each fixed data ball and compact
cylinder. For noninteger $s$ with $4<s<N$, apply
the estimate at $\lfloor s\rfloor$ and interpolate
on the fixed ball $B_R$ with the uniform local bound
at $\lceil s\rceil$. Apply the same interpolation
to the time derivatives with both orders decreased
by one. This proves continuity in every stated
local Sobolev topology in the original wave coordinates.
This completes the proof.
\end{proof}

\section*{Acknowledgments}
\addcontentsline{toc}{section}{Acknowledgments}
Philippe G. LeFloch acknowledges support from the Agence Nationale
de la Recherche through grant ANR-23-CE40-0010-02 and from the
Marie Sk{\l}odowska-Curie Staff Exchanges project 101131233.
Yue Ma acknowledges support from the Shaanxi Provincial Basic
Science Research Fund (Mathematics and Physics), grant 22JSZ003.

{\sl A.I. use:} In preparing this article, we benefited from the assistance of ChatGPT 6.2 in organizing our research notes and improving the presentation of our results. We take full responsibility for the content of the final manuscript.

\appendix

\small

\section{Estimates for the approximate exterior}
\label{app:finite-exterior}
\subsection{The exterior defect and the incoming trace}
\paragraph{The exterior source and the incoming value.}
On the collar where $\gseed=c=h_J$ the difference $u=g-h_J$
solves
\begin{equation}
 \mathcal P(h_J+u)-\mathcal P(h_J)=-\mathcal P(h_J),\qquad
 (u,\partial_tu)|_{t=1}=(0,0)
\end{equation}
with the initial conditions on the advanced initial patch.
By \eqref{eq:incoming-defect-orders}, on a Euclidean end
with $r\gtrsim T$ and $B_{\rm e}\gtrsim r^\beta$ the
squared norm of the independent source with weight
$B_{\rm e}^{2b}$ is bounded by
\begin{equation}
 C E^{2m_J}\int_{cT}^\infty
      r^{2-2p-\beta(2q_J+4-2b)}\,dr.
\end{equation}
The norm is time integrable if
$\beta(q_J+2-b)>5/2-p$. At $A_J\ge2$ the margin is
at least $1-9p/8>0$.
The integrated wave condition also contains the lower
value $\mathcal B_-=\Delta(N,N)|_{w_-}$. Its coefficient
has no factor $D/z$. For instance, integration by parts of
$z^{-1}A(v)v\partial_v\Delta$ gives a boundary term
$-z^{-1}A(w_-)w_-\Delta|_{w_-}$ which has this gain,
whereas $\mathcal B_-$ is present even before integration
by parts. We therefore estimate $u$ on the same interval
as the current.

\paragraph{Exterior comparison on a finite interval of existence.}
Keep $k\le s_J$ source orders and $k+2$ coefficient
orders. For the energy of Lemma~\ref{lem:comparison-no-boost}
take only rotations in $Z^I$ below. Assume provisionally
\begin{equation}
 |\partial^dZ^I u|\le A E^{m_J}r^{-p}B_{\rm e}^{-q_J-d},
 \qquad d+|I|\le k-2.
\end{equation}
We justify the start and the boundary at infinity
independently of this bootstrap. For a dyadic radius $R$
use $\sigma=s/R$, $y=x/R$, writing $u_R$ for the
rescaled components. Take $1/2<|y|<3$ and
$0\le\sigma\le c$ with $c>0$ small and fixed.
Here $B_{\rm e}\simeq R$. The rescaled metric data
differ from the flat data by $O(E R^{-p})$ through
the required orders. Local existence on a slightly
larger annulus and finite propagation give uniform
coefficient bounds on this strip wherever the original
development is being compared. The local solution
agrees there by uniqueness. The rescaled source satisfies
\begin{equation}
 \big|\partial_{\sigma,y}^{\le k}
       (R^2\mathcal P(h_J)(1+R\sigma,Ry))\big|
           \lesssim E^{m_J} R^{-p-q_J}.
\end{equation}
Indeed each physical derivative costs $B_{\rm e}^{-1}$.
The difference equation has zero first data, and its
remaining terms are linear in $(u_R,\partial u_R)$
with uniformly bounded coefficients obtained by smooth
subtraction. The local energy inequality on annuli
shrinking at speed two, with the value norm added, gives
\begin{equation}
 \|u_R\|_{H^{k+1}}+\|\partial_\sigma u_R\|_{H^k}
       \lesssim E^{m_J}R^{-p-q_J}
                \qquad (1\le |y|\le2).
\end{equation}
Here one commutes spatial derivatives through order $k$.
Solving for $\partial_\sigma^2u_R$ and differentiating
recovers all mixed derivatives through order $k+1$
in $L^2$, using source derivatives through $k-1$.
One may keep a slightly larger final annulus for Sobolev
embedding. The Lorentz fields in these variables have
bounded coefficients and derivatives. Hence the desired
pointwise bootstrap holds through $k-2$ on $s\le cR$,
with a constant independent of the finite endpoint.
On the remaining compact part it starts by continuity
from the initial derivatives determined by the equation.

On any fixed bounded time interval all sufficiently
distant annuli lie in this strip and the leaves there
are flat. The squared weighted derivative energy on
one annulus is at most
\begin{equation}
 C E^{2m_J} R^{\,1+2\nu-2p-2q_J}.
\end{equation}
Indeed a commuted gradient with $d$ translations
contributes $R^{-1-d}$, the weight gives $R^{\nu+d}$
and the volume gives $R^3$ before taking square roots.
Thus $p+q_J>\nu+1/2$ gives a summable tail.
A radial cutoff on $[R,2R]$ costs a further factor
$C/R$ in the divergence integral, so its contribution
vanishes on each finite interval. The same tail bound
controls the squared weighted value with one extra
inverse radial factor in the Hardy inequality.

We close the comparison in the parameter of the complete
leaves. Fix the observation $(T,r\omega)$ in elapsed physical
time and let $\lambda_*$ be its leaf parameter measured
from the initial slice. Put $Q_c=1+q_c$. For
$0\le\lambda\le\lambda_*$ use the portion of the graph
$s=S_\lambda(\varrho,\omega')$ satisfying
\begin{equation}
 \varrho\ge\max\{a_c(s),R_0'+s+H I_p(s)\}.
\end{equation}
The second restriction is needed since part of the last
graph can have $s>T$. On each angular ray,
$B_{\rm e}\simeq B_c\ge Q_c$,
$dB_c/d\varrho\simeq1$ and
$\varrho\gtrsim\lambda+Q_c$. The graph volume density
in the spatial parametrization is comparable to
$\varrho^2\,d\varrho\,d\omega'$. The spacetime integral
uses in addition the bounded factor $\partial_\lambda S_\lambda$.

With $A E^{m_J-1}$ small, the coefficient and speed
estimates of the advanced region hold. Apply the weighted
identity with multiplier $\partial_s$, principal tensor
$g^{-1}$ and independent source $-\mathcal P(h_J)$.
Both inner fluxes have favorable sign, since their defining
functions decrease on future causal vectors. The initial
energy vanishes by agreement through order $k+1$.
For a commuted word with $d$ translations the weighted
source on the graph is bounded by
\begin{equation}
 CE^{m_J}(\lambda+Q_c)^{-p}
 \left(\int_{Q_c}^\infty v^{2\nu-2-2q_J}\,dv\right)^{1/2}
 \lesssim E^{m_J}(\lambda+Q_c)^{-p}Q_c^{\nu-1/2-q_J}.
\end{equation}
Indeed the factor $B_c^d$ cancels the translation cost
and $v=B_c$ is an admissible radial variable on the graph.
The terms involving $u$ obey the same product and tangential
Hardy bounds as in the advanced energy estimate. Their
integrated coefficient satisfies
\begin{equation}
 \frac{CE}{Q_c}\int_0^{\lambda_*}(\lambda+Q_c)^{-p}\,d\lambda
 \lesssim \frac{E(1+I_p(T))}{Q_c}
 \lesssim E\big(1+(H-\upsilon)^{-1}\big),
\end{equation}
since $1+\lambda_*\simeq1+T$ and
$q_c\ge R_0'+(H-\upsilon)I_p(T)$. Gronwall's inequality
therefore bounds the square root of the weighted graph
energy by
\begin{equation}
 C E^{m_J}(T+Q_c)^{1-p}Q_c^{\nu-1/2-q_J}.
\end{equation}
The fixed cone in the final graph used for pointwise
evaluation costs $r^{-1}Q_c^{1/2-\nu-d}$ and two further
fields, including the translations from differentiating
the graph. At the vertex $Q_c\simeq B_{\rm e}(T,r)$
and $T+Q_c\simeq r$.
Consequently
\begin{equation}
 |\partial^dZ^I u(T,r\omega)|
 \lesssim E^{m_J}r^{-p}B_{\rm e}(T,r)^{-q_J-d},
 \qquad d+|I|\le k-2.
\end{equation}
Choose $A$ larger than twice both the resulting constant
and the annular strip constant, then reduce $E$. To justify
the first crossing argument on any finite range of leaf
parameters, take a radius so large that all points beyond
it lie in $s\le c\varrho$. The strip estimate there already
improves the bootstrap by a factor two. In the remaining
compact cylinder the normalized derivatives are continuous.
The inner radial endpoint varies continuously with the leaf
and angle by strict radial monotonicity. Hence a first
crossing would be attained on a leaf, possibly on the
inner boundary. The graph estimate at that point contradicts
equality, including at the boundary by the one-sided cone
estimate. Only the truncation radius depends on the finite
range of leaf parameters.
The signed identity needs no data at the inner face.
In the restricted comparison, \eqref{eq:incoming-ray-exterior}
now recovers the Lorentz fields on the same interval.

\subsection{The incoming trace in the commuted current}
\paragraph{The integration constant and the primitive.}
Apply \eqref{eq:exterior-recovered-boost} at $k=N+3+\lceil(N+1)/2\rceil$,
so that $d+|I|+\lceil i/2\rceil\le k-2$ whenever $d+|I|\le N+1$.
When using \eqref{eq:exterior-orders-surplus} at $N=5$,
first check $A_{\rm e}=A_J-2(11-k)p\ge2$. Under this
condition replace $A_J$ by $A_{\rm e}$ in the trace and
flux estimates for $g-h_J$ below.
On the common collar $B_{\rm e}\simeq D\simeq B$ and
$r\simeq z\simeq T$. The fields $z\partial_z$ at fixed
$w$, $D\partial_w$ and the rotations in the graph are
bounded combinations of the physical Lorentz fields and
$B_{\rm e}\partial$. Indeed $zR_z,\Omega R=O(D)$ and
$R_w\simeq1$, with the same scaled bounds. Consequently
$\Delta=\Phi(g)-\Phi(h_J)$ is $O(E^{m_J}T^{-A_J})$
through $N+1$ scaled derivatives. Restriction to $w_-$
preserves this estimate since $z\partial_z w_-,\Omega w_-=O(D)$
and $D\partial_w N=O(D/z)$. In particular the bound
holds for $\mathcal B_-$ through $N$ tangential derivatives.
For its extension at fixed $(z,\omega)$ into the gap
the same estimate holds in the fields of the current.

Let $\chi_{\rm e}(q/D)$ equal one near the face and zero
off the common collar, and write
\begin{equation}
  \Delta_{\rm e}=\chi_{\rm e}\Delta,\qquad
  \Delta_{\rm i}=(1-\chi_{\rm e})\Delta .
\end{equation}
Then $\Delta_{\rm i}$ extends smoothly by zero and
has the lower-endpoint property used in the gap
commutations. Derivatives on the cutoff in estimates
of $\Delta_{\rm i}$ use the high-precision exterior
estimate, with at most $B^{-1}$ per physical
derivative. For the other piece use the rescaled label $y=w/D$.
In these variables the good differentiation at fixed
$w$ has the form
\begin{equation}
  (\partial_z)_w=(\partial_z)_y-\frac{\beta y}{z}\partial_y,
  \qquad
  \partial_w=D^{-1}\partial_y.
\end{equation}
Moreover $z(\partial_z)_y(R/D)$, $\partial_y(R/D)$
and the angular derivatives of $R/D$ are bounded
on the support of $\chi_{\rm e}$, with the corresponding
bounds on differentiated symbols. Thus differentiating
$\chi_{\rm e}$ in a good normalized direction costs
$O(z^{-1})$. Combined with the bounds on $N$ this gives
$I(\Delta_{\rm e})=O(E^{m_J} T^{-A_J-1})$ in the scaled
symbols through order $N$, using at most $N+1$ derivatives
of $\Delta$.

In the same variables the primitive is
\begin{equation}
  D(z)\int_{w_-(z,\omega)/D(z)}^{y}
        I(\Delta_{\rm e})(z,D(z)v,\omega)\,dv .
\end{equation}
All differentiated lower endpoints are bounded in
$z(\partial_z)_y$ and the rotations. Differentiation
in $y$ takes a trace of the integrand. Thus through
order $N$ the primitive is $O(E^{m_J}T^{-A_J}B/T)$,
including beyond the support of the integrand. For
$I=[T,U]$, $U\le2T$, the two bounds give
\begin{equation}\label{eq:incoming-trace-current}
 \left\|\frac{\sqrt f}{TW}\,
          Z^{\le N}\big(\mathcal B_-+\mathcal I[\Delta_{\rm e}]\big)
             \right\|_{\mathcal Y(I)}
       \lesssim E^{m_J} T^{1-A_J}.
\end{equation}
Indeed $\int f W^{-2}\,dw$ is bounded, the slice norm
costs $T$ and the time norm at most another $T$. At fixed
$z$ the integration uses $\tau'=\tau-(w-v)/2$ with
$0\le w-v\le 2C_*B$, hence only $[T-C_*B,U]$.
When the high derivatives fall on a determinant factor,
the undifferentiated trace or primitive multiplied by
$T/W$ is bounded by the same right hand side. This gives
the low coefficient required in the normal row.

\paragraph{Flux and radial anchoring.}
The face $t-r=y_-(t+r)^\beta$ is a graph $r=r_-(t)$.
The outward directed flux from $r\le r_-(t)$ has density
\begin{equation}
 d_g r_-^2(\mathcal P_\psi^r-r_-' \mathcal P_\psi^t)
        \,dt\,d\omega,\qquad
 r_-'=\frac{1-\beta y_-(t+r_-)^{-p}}
            {1+\beta y_-(t+r_-)^{-p}}=1+O(B/T).
\end{equation}
Here $d_g$ is computed in Cartesian coordinates. Pullback
of the divergence form requires no normalization of the
conormal. Since $d\tau/dt=1+O(E)$ on the face, the time
length is comparable to $U-T$. For $\psi=Z^Iu$, $|I|\le5$, the comparison through
order six bounds $B|\partial\psi|$, $|\Omega\psi|$ and
$|L_r\psi|$ by $CE^{m_J}T^{-A_{\rm e}}$, where
$L_r=r\partial_t+(t-1)\partial_r$ is the radial combination
of the boosts. Since $|t-1-r|\lesssim B$ and $r\simeq T$,
the identity
\begin{equation}
 r(\partial_t+\partial_r)\psi=L_r\psi-(t-1-r)\partial_r\psi
\end{equation}
gives the outgoing derivative bound
$CE^{m_J}T^{-A_{\rm e}-1}$. The angular derivative divided
by $r$ satisfies the same bound. At general order $N$ the
identical argument uses the comparison through $N+1$.
In fact the sign can be read off before applying the comparison.
Write $\nu=dr-r_-'dt=-dq-\theta\,dt$ with
$\theta=r_-'-1\simeq B/T>0$, since $y_-<0$.
In physical coordinates $X_*=\partial_t+s\partial_q$ with
$s=R_z+R_w-1=O(E)$ on this face. Denote by $\mathcal P_m$
the current with $g$ replaced by $m$, keeping $X_*$ and $b_\psi$.
Since $m^{-1}(dq,d\psi)=-2\partial_z\psi$,
\begin{equation}
 -\nu_i\mathcal P_m^i
 =b_\psi\left(2|\partial_z\psi|^2+
       \frac{1+s}{2r^2}|\nabla_\omega\psi|^2\right)
       +\theta\mathcal P_m^t,\qquad
 \mathcal P_m^t\simeq b_\psi|\partial\psi|^2 .
\end{equation}
The mixed derivatives cancel in the contraction with $dq$.
On the face $|g-m|\lesssim ET^{-p}$ by the reference
and comparison estimates. Thus the change of current costs
$CE(B/T)b_\psi|\partial\psi|^2$, absorbed by the last term.
Using $r_-\simeq T$ and $b_\psi\lesssim B^{2b}$ gives
\begin{equation}\label{eq:incoming-directed-flux}
 0\le -\int_{\tau\in I}d_g r_-^2\nu_i\mathcal P_\psi^i\,dt\,d\omega
 \lesssim E^{2m_J}\frac{U-T}{T}\,T^{2-2A_J}B^{2b-1}.
\end{equation}
On the complete leaves the exterior domain induces the
opposite conormal. The fields, weights and multipliers
agree in a neighborhood, so the two signed fluxes cancel
on precisely the same portion of the graph, including at a
truncated upper endpoint. This cancellation leaves the
integration constant in \eqref{eq:incoming-trace-current}.

The face value in a radial primitive for
$\|\sqrt f\,Z^{\le N}u/T^2\|_{\mathcal Y(I)}$ costs
$CE^{m_J}T^{-A_J}B^{b+1/2}$ in the gap and
$CE^{m_J}T^{1/2-A_J}$ inside. Indeed the weighted slice
volume costs at most $TB^{b+1/2}$ and $T^{3/2}$,
respectively, in the norm, and the time norm costs $T$.

\paragraph{Sources supported in the incoming collar.}
Suppose that on an incoming collar of width comparable to $D$
the fitted reference $\gseed$ and the comparison $c$ both equal $h_J$.
Choose the collar adjacent to $w_-$ and disjoint from the support
of $\theta$. Assume the exterior symbol estimates for $h_J$,
including two additional derivatives. In this collar $D_{h_J}=0$
and the modified row of the known metric satisfies
\begin{equation}
 J[h_J](w)=-\int_{w_-}^w R_wN_j\partial_i\Phi(h_J)^{ij}\,dv,
 \qquad
 |J[h_J](w)|\lesssim E^{m_J}z^{-p}D^{-q_J}.
\end{equation}
Indeed $\partial_i\Phi(h_J)^{ij}=-d_{h_J}\Gamma_x(h_J)^j$
is $O(E^{m_J}z^{-p}D^{-q_J-1})$. The integral gains one
factor of $D$. Derivatives with $D\partial_w$ or with the
scaled tangential fields preserve this bound, including the
lower-limit terms, since the width and all its scaled
derivatives are $O(D)$. It follows that
\begin{equation}
 \big|C[h_J]-h_J^{-1}\big|
   \lesssim E^{m_J}z^{-p}D^{-q_J}.
\end{equation}
The Hessian of $h_J$ is $O(E z^{-p}D^{-2})$ on the collar.
The difference between $\mathcal Q_*(h_J)$ and
$\mathbb Q(h_J)(\partial h_J,\partial h_J)$ is bounded by
$C(|\partial h_J|+|\Gamma_x(h_J)|)|\Gamma_x(h_J)|$.
This follows from the linear right inverse of the normal
wave-condition map in the definition of the corrected first jet.
Combining these estimates with the reduced residual gives
\begin{equation}
 |\mathcal E[h_J]|\lesssim E^{m_J}z^{-p}D^{-q_J-2}
\end{equation}
in scaled symbols. Here the reduced residual itself is bounded
using both the Ricci and the differentiated wave-condition estimate.

To keep the corrections zero near $w_-$, multiply their input
sources by a cutoff that is zero on a smaller incoming collar
and one outside the larger collar. The differentiated cutoff
costs $D^{-1}$ per label derivative and preserves the scaled
estimates. On the cutoff support the reference equals $h_J$,
so the part of its modified defect omitted from the correction
has the preceding bound. With $f\simeq B^{2b}$ and collar
volume $O(T^2 B)$ on a leaf, its normalized source norm is bounded by
\begin{equation}
 T\|\sqrt f\,Z^{\le N}\mathcal E[h_J]\|_{L^2(\mathrm{collar})}
   \lesssim E^{m_J}T^{2-p}B^{-q_J-3/2+b}.
\end{equation}
In particular $\beta(q_J+3/2-b)>2-p$ makes this contribution
decay in the normalized source norm.

\paragraph{Variation of the exterior contribution to the moment.}
Let $\chi_{\rm e}(q/D)$ be supported in the common
physical collar and equal to one near its incoming edge.
Write $R_\xi$ for an adjusted graph, $Q_\xi$ for its
inverse in the label, and
\begin{equation}
 N_\xi^{\rm phys}=N_\xi(z,Q_\xi(q,z,\omega),\omega).
\end{equation}
Since $R_{\xi,w}\,dw=dq$ at fixed $(z,\omega)$, the
contribution of this cutoff to $J[\gseed](0)$ is exactly
\begin{equation}
 M_{\rm e}(\xi)
   =-\int_{q_-}^{q_-+aD}
       \chi_{\rm e}(q/D)(N_\xi^{\rm phys})_j
                        \partial_i\Phi(h_J)^{ij}\,dq .
\end{equation}
The term $I(D_{\gseed})$ vanishes in this contribution
because $\gseed=c=h_J$ there. The limits and the cutoff
are independent of the graph variation. In particular
the lower endpoint terms from differentiating
$w_{-,\xi}$ and the label Jacobian cancel upon writing
the integral in physical variables.

For an adjustment of size $E z^{-\delta}$ assume the
graph comparison
$\partial_\xi R_\xi=O(E z^{1-\delta})$ in the scaled
collar symbols. Differentiating the implicit equation
for $Q_\xi$ gives
$\partial_\xi Q_\xi=-(\partial_\xi R_\xi)/R_{\xi,w}$.
At fixed physical arguments the Cartesian covector
in the integral is
\begin{equation}
 N_\xi^{\rm phys}
   =dq-(R_{\xi,z}\circ Q_\xi)\,dz
         -(R_{\xi,A}\circ Q_\xi)\,d\omega^A .
\end{equation}
On the collar the graph bounds give
$\partial_w R_{\xi,z}=O(z^{-1})$ and
$\partial_w R_{\xi,A}=O(1)$. The direct variation
of the first coefficient is $O(E z^{-\delta})$
and that of the second is $O(E z^{1-\delta})$.
The terms from $\partial_\xi Q_\xi$ satisfy the
same bounds. In Cartesian components $d\omega^A$
carries $z^{-1}$, so
$\partial_\xi N_\xi^{\rm phys}=O(E z^{-\delta})$
in the physical collar symbols. The metric $h_J$
is fixed physically. The exterior wave-condition
estimate therefore gives, also after the retained
tangential differentiations,
\begin{equation}
 |M_{\rm e}|\lesssim E^{m_J}z^{-p}D^{-q_J},
 \qquad
 |\partial_\xi M_{\rm e}|
      \lesssim E^{m_J+1}z^{-p-\delta}D^{-q_J}.
\end{equation}
For $p+\beta q_J>1+\eta$ the exterior contribution
fits the required $z^{-1-\eta}$ bound for the
moment. Its variation gains the full power of the
graph adjustment. This calculation covers the
piece of the moment supported where the fitted
metric equals the prescribed exterior; the
interior moment still includes the variation of
the mixed corrections.

\paragraph{The exterior energy on a complete leaf.}
The slice integral has the same power as
\eqref{eq:incoming-directed-flux}. Retain $B_{\rm e}$
as the radial variable near the cone. On $\tau=T$ the bound
$d\tau=dt+O(E)$ gives $dB_{\rm e}/dr=1+O(E)$ along
each ray. For $r\le CT$, with $C$ large and fixed, one gets
\begin{equation}
 \int r^{2-2p} B_{\rm e}^{2b-2q_J-2}\,dr
 \lesssim T^{2-2p}\int_{cT^\beta}^\infty
             y^{2b-2q_J-2}\,dy
 \lesssim T^{2-2A_J-\beta(1-2b)} .
\end{equation}
Here $q_J>b-1/2$. For $r>CT$ one has $t=T$ and
$B_{\rm e}\simeq r$, giving $O(T^{1-2p-2q_J+2b})$
since $p+q_J>b+1/2$. This exponent is smaller by
$(1-\beta)(1+2q_J-2b)$. Since $\beta(1-2b)=3p/4$,
the full bound is $CE^{2m_J}T^{2-2A_J-3p/4}$.
The same estimates hold with $q_{\rm e},A_{\rm e}$
in place of $q_J,A_J$ under the comparison hypothesis.
For the extra bulk weight use $B_{\rm e}^{-1}\lesssim
T^{-\beta}$ and integrate over $[T,U]$. Together with
\eqref{eq:incoming-directed-flux} this gives
\eqref{eq:exterior-current-costs}. Only the boundary
values enter the estimate of the signed integral
in \eqref{eq:signed-exterior-balance}.


\begin{thebibliography}{99}
\setlength{\itemsep}{4.8pt plus .4pt minus .25pt}
\setlength{\parskip}{0pt}
\setlength{\parsep}{0pt}
\addcontentsline{toc}{section}{References}

\bibitem{Alinhac-book}
S. Alinhac,
\textit{Geometric analysis of hyperbolic differential equations: an introduction,} London Math. Soc. Lecture Note Ser. 374, Cambridge University Press, Cambridge, 2010.

\bibitem{Bieri}
L. Bieri,
An extension of the stability theorem of the Minkowski space in general relativity, J. Differential Geom. 86 (2010), 17--70.

\bibitem{BieriZipser}
L. Bieri and N. Zipser,
\textit{Extensions of the stability theorem of the Minkowski space in general relativity}, AMS/IP Studies Adv. Math. 45, Amer. Math. Soc., Providence, RI, and International Press, Somerville, MA, 2009.

\bibitem{Bourguignon}
J.-P. Bourguignon,
Stabilit\'e par d\'eformation non-lin\'eaire de la m\'etrique de Minkowski [d'apr\`es D. Christodoulou et S. Klainerman], S\'eminaire Bourbaki, Exp. No. 740, Ast\'erisque 201--203 (1991), 321--358.

\bibitem{YCB}
Y. Choquet-Bruhat,
\textit{General relativity and the Einstein equations}, Oxford Math. Monograph, Oxford Univ. Press, 2009.

\bibitem{CBG}
Y. Choquet-Bruhat and R. Geroch,
Global aspects of the Cauchy problem in general relativity, Commun. Math. Phys. 14 (1969), 329--335.

\bibitem{Ch1986}
D. Christodoulou,
Global solutions of nonlinear hyperbolic equations for small initial data, Comm. Pure Appl. Math. 39 (1986), 267--282.

\bibitem{CK}
D. Christodoulou and S. Klainerman,
\textit{The global nonlinear stability of the Minkowski space,} Princeton Math. Ser. 41, Princeton University Press, Princeton, NJ, 1993.

\bibitem{ChruscielMGHD}
P.T. Chru\'sciel,
On maximal globally hyperbolic vacuum space-times,
\href{https://arxiv.org/abs/1112.5779v2}{arXiv:1112.5779v2} (2013).

\bibitem{Foures}
Y. Four\'es-Bruhat,
Th\'eor\`eme d'existence pour certains syst\`emes d'\'equations aux d\'eriv\'ees partielles non-lin\'eaires, Acta Math. 88 (1952), 141--225.

\bibitem{Friedrich81}
H. Friedrich,
On the regular and the asymptotic characteristic initial value problem for Einstein's vacuum field equations, Proc. R. Soc. London Ser. A 375 (1981), 169--184.

\bibitem{Friedrich83}
H. Friedrich,
Cauchy problems for the conformal vacuum field equations in general relativity, Commun. Math. Phys. 91 (1983), 445--472.

\bibitem{Hintz2023}
P. Hintz,
Exterior stability of Minkowski space in generalized harmonic gauge, Arch. Ration. Mech. Anal. 247 (2023), 99. \href{https://doi.org/10.1007/s00205-023-01931-3}{doi:10.1007/s00205-023-01931-3}.

\bibitem{HintzVasy1}
P. Hintz and A. Vasy,
The global non-linear stability of the Kerr-de Sitter family of black holes, Acta Math. 220 (2018), 1--206.

\bibitem{HintzVasy2}
P. Hintz and A. Vasy,
Stability of Minkowski space and polyhomogeneity of the metric, Ann. PDE 6 (2020), Paper No. 2, 146 pp.

\bibitem{HuangLeeRigidity}
L.-H. Huang and D.A. Lee,
Equality in the spacetime positive mass theorem II,
\href{https://arxiv.org/abs/2302.06040}{arXiv:2302.06040}.

\bibitem{IP1}
A.D. Ionescu and B. Pausader,
Global solutions of quasilinear systems of Klein--Gordon equations in 3D, J. Eur. Math. Soc. 16 (2014), no. 11, 2355--2431. \href{https://doi.org/10.4171/JEMS/489}{doi:10.4171/JEMS/489}.

\bibitem{IP2}
A.D. Ionescu and B. Pausader,
On the global regularity for a wave-Klein--Gordon coupled system, Acta Math. Sin. (Engl. Ser.) 35 (2019), no. 6, 933--986. \href{https://doi.org/10.1007/s10114-019-8413-6}{doi:10.1007/s10114-019-8413-6}.

\bibitem{IP3}
A.D. Ionescu and B. Pausader,
The Einstein-Klein-Gordon coupled system: global stability of the Minkowski solution, Ann. of Math. Stud. 213, Princeton University Press, Princeton, NJ, 2022.

\bibitem{Kato}
T. Kato,
The Cauchy problem for quasi-linear symmetric hyperbolic systems, Arch. Ration. Mech. Anal. 58 (1975), 181--205.

\bibitem{KL2023}
C. Kauffman and H. Lindblad,
Global stability of Minkowski space for the Einstein--Maxwell--Klein--Gordon system in generalized wave coordinates, Ann. Henri Poincar\'e 24 (2023), no. 11, 3837--3919. \href{https://doi.org/10.1007/s00023-023-01331-z}{doi:10.1007/s00023-023-01331-z}.

\bibitem{Klainerman80}
S. Klainerman,
Global existence for nonlinear wave equations, Comm. Pure Appl. Math. 33 (1980), 43--101.

\bibitem{Klainerman85-add}
S. Klainerman,
Uniform decay estimates and the Lorentz invariance of the classical wave equation, Comm. Pure Appl. Math. 38 (1985), 321--332.

\bibitem{Klainerman85}
S. Klainerman,
Global existence of small amplitude solutions to nonlinear Klein-Gordon equations in four space-time dimensions, Comm. Pure Appl. Math. 38 (1985), 631--641.

\bibitem{Klainerman86-add}
S. Klainerman,
The null condition and global existence to nonlinear wave equations, in Nonlinear Systems of Partial Differential Equations in Applied Mathematics, Part 1, Lectures in Appl. Math. 23, Amer. Math. Soc., Providence, RI, 1986, 293--326.

\bibitem{KlainermanNicolo2003}
S. Klainerman and F. Nicol\`o,
\textit{The evolution problem in general relativity}, Progress in Mathematical Physics 25, Birkh\"auser, Boston, 2003.

\bibitem{KRimproved}
S. Klainerman and I. Rodnianski,
Improved local well-posedness for quasilinear wave equations in dimension three, Duke Math. J. 117 (2003), 1--124.

\bibitem{BLF-PLF-long}
B. Le Floch and P.G. LeFloch,
Optimal localization for the Einstein constraints, \href{https://arxiv.org/abs/2312.17706}{arXiv:2312.17706} (2023).

\bibitem{BLF-PLF-short}
B. Le Floch and P.G. LeFloch,
Optimal shielding for Einstein gravity, Class. Quantum Grav. 41 (2024), 13LT02. \href{https://doi.org/10.1088/1361-6382/ad5137}{doi:10.1088/1361-6382/ad5137}.

\bibitem{LeFlochLeFlochStability2026}
B. Le Floch and P.G. LeFloch,
Harmonic, radial, and shell stability of the weighted Einstein constraints on the sphere at infinity, \href{https://arxiv.org/abs/2607.28599}{arXiv:2607.28599} (2026).

\bibitem{LeFlochLeFloch2026}
B. Le Floch and P.G. LeFloch,
The seeds and silhouettes of optimal gravitational shielding, \href{https://arxiv.org/abs/2610.39262}{arXiv:2610.39262} (2026).

\bibitem{PLF-YM-book}
P.G. LeFloch and Y. Ma,
\textit{The hyperboloidal foliation method,} World Scientific, Singapore, 2014.

\bibitem{LeFlochMa2024}
P.G. LeFloch and Y. Ma,
Nonlinear stability of self-gravitating massive fields, Ann. PDE 10 (2024), no. 2, Paper No. 16. \href{https://doi.org/10.1007/s40818-024-00172-1}{doi:10.1007/s40818-024-00172-1}.

\bibitem{LeFlochMaZhang2025}
P.G. LeFloch, Y. Ma, and W. Zhang,
The global nonlinear stability of Minkowski spacetime with self-gravitating massive Dirac fields, \href{https://arxiv.org/abs/2510.20626}{arXiv:2510.20626} (2025).

\bibitem{Lindblad-global}
H. Lindblad,
Global solutions of quasilinear wave equations, Amer. J. Math. 130 (2008), 115--157.

\bibitem{Lindblad-3}
H. Lindblad,
On the asymptotic behavior of solutions to the Einstein vacuum equations in wave coordinates, Commun. Math. Phys. 353 (2017), no. 1, 135--184. \href{https://doi.org/10.1007/s00220-017-2876-z}{doi:10.1007/s00220-017-2876-z}.

\bibitem{LindbladRodnianski2003}
H. Lindblad and I. Rodnianski,
The weak null condition for Einstein's equations, C. R. Math. Acad. Sci. Paris 336 (2003), 901--906.

\bibitem{LR1}
H. Lindblad and I. Rodnianski,
Global existence for the Einstein vacuum equations in wave coordinates, Commun. Math. Phys. 256 (2005), 43--110.

\bibitem{LR2}
H. Lindblad and I. Rodnianski,
The global stability of Minkowski space-time in harmonic gauge, Ann. of Math. 171 (2010), 1401--1477.

\bibitem{LT2020}
H. Lindblad and M. Taylor,
Global stability of Minkowski space for the Einstein--Vlasov system in the harmonic gauge, Arch. Ration. Mech. Anal. 235 (2020), no. 1, 517--633. \href{https://doi.org/10.1007/s00205-019-01425-1}{doi:10.1007/s00205-019-01425-1}.

\bibitem{LukOhWarnick2026}
J. Luk, S.-J. Oh, and C. Warnick,
Stability of the Minkowski spacetime in Newman--Unti gauge, \href{https://arxiv.org/abs/2606.31090}{arXiv:2606.31090} (2026).

\bibitem{Shen}
D. Shen,
Global stability of Minkowski spacetime with minimal decay, \href{https://arxiv.org/abs/2310.07483}{arXiv:2310.07483} (2023).

\bibitem{Shen2026Borderline}
D. Shen,
Global stability of Minkowski spacetime with borderline decay, \href{https://arxiv.org/abs/2611.36865}{arXiv:2611.36865} (2026).

\end{thebibliography}
\end{document}